\documentclass[11pt,a4paper]{article}

\usepackage{amssymb}
\usepackage{amsmath}
\usepackage{amsthm}
\usepackage{txfonts}
\usepackage{enumitem}
\usepackage[top=24mm,bottom=24mm,left=21mm,right=21mm]{geometry}
\usepackage{longtable,array}
\usepackage[hidelinks,hyperfootnotes=false]{hyperref}
\hypersetup{
  pdftitle={Infinite-dimensional integration by parts for conditioned diffusions and applications to barrier option Greeks},
  pdfauthor={Kensuke Ishitani}
}
\newcolumntype{P}[1]{>{\raggedright\arraybackslash}p{#1}}
\newtheorem{thm}{Theorem}[section]
\newtheorem{lem}[thm]{Lemma}
\newtheorem{glem}[thm]{General Lemma}
\newtheorem{qlem}[thm]{Semi-general Lemma}
\newtheorem{cor}[thm]{Corollary}
\newtheorem{prop}[thm]{Proposition}
\newtheorem{fact}[thm]{Fact}
\theoremstyle{definition}
\newtheorem{rem}[thm]{\normalfont REMARK}
\newtheorem{defn}[thm]{Definition}
\newtheorem{notation}[thm]{Notation}
\newtheorem{assumption}[thm]{Assumption}
\newtheorem{setting}[thm]{Setting}
\newtheorem{example}[thm]{Example}

\newcommand{\PathSp}[1]{\mathcal C_{#1}}
\newcommand{\supnorm}[2]{\|#1\|_{\infty,#2}}
\newcommand{\Surv}[2]{K_{#1}(#2)}
\newcommand{\cat}[1]{\mathbin{\oplus_{#1}}}
\newcommand{\kG}{k_G}
\newcommand{\pfree}{p^{\mathrm{free}}}
\newcommand{\rhoF}[1]{\rho^{\mathrm{fwd}}_{#1}}
\newcommand{\rhoB}[1]{\rho^{\mathrm{bwd}}_{#1}}
\newcommand{\Zae}{\mathcal Z_{a,e}}
\newcommand{\nin}{\mathbf n_{\mathrm{in}}}
\newcommand{\nout}{\mathbf n_{\mathrm{out}}}
\newcommand{\dnin}{\partial_{\mathbf n_{\mathrm{in}}}}
\newcommand{\latG}{\partial_{\mathrm{lat}}\mathcal D_G}
\newcommand{\Qtouch}[1]{Q^{\mathrm{touch},#1}}
\newcommand{\Lam}{\Lambda^{\rm dir}}
\newcommand{\Cent}{\mathrm{Cent}}
\newcommand{\Kpair}{\Delta_{\rm pair}}
\newcommand{\Pw}{{\mathcal P^{\rm int}}}
\newcommand{\dbV}{\delta b}
\newcommand{\cell}{c_{\mathrm{ell}}}
\newcommand{\E}{\mathbb{E}}
\title{\vspace{-25pt}{\huge Infinite-dimensional integration by parts\\
for conditioned diffusions\\
and applications to barrier option Greeks}}
\author{Kensuke Ishitani
\thanks{Department of Mathematical Sciences, Tokyo Metropolitan University, Hachioji, Tokyo 192-0397, Japan}
\thanks{E-mail: \href{mailto:k-ishitani@tmu.ac.jp}{k-ishitani@tmu.ac.jp}
\qquad \url{https://orcid.org/0000-0001-8400-0654}}}
\date{}

\begin{document}
\setlength{\abovedisplayskip}{7pt plus 2pt minus 2pt}
\setlength{\belowdisplayskip}{7pt plus 2pt minus 2pt}
\setlength{\abovedisplayshortskip}{3pt plus 2pt}
\setlength{\belowdisplayshortskip}{5pt plus 2pt minus 1pt}
\setlist[enumerate]{itemsep=2pt,parsep=1pt,topsep=4pt}
\setlist[itemize]{itemsep=2pt,parsep=1pt,topsep=4pt}

\maketitle

\begin{abstract}
We study integration by parts for diffusions and diffusion bridges restricted to moving domains.
We express the expectation of a path derivative of any finite order as a limit of symmetric differences.
Under additional hypotheses, each boundary term is an integral over a single contact time and position.
For covariance-preserving fields supported away from the endpoints, the geometric conditions may vary from one boundary patch to another.
For Brownian motion and Brownian bridges between two sufficiently smooth curves, we also give a second-order formula with two contact times.
Up to reflection, the segment joining opposite walls has the law of Brownian house-moving.

In a second formula we deform the path in both the survival indicator and the observations.
For finitely many observation times, we give conditions under which the resulting measure
is differentiable in total variation and its derivative has an integrable density
with respect to the original measure. The same weight thus works for all bounded Borel payoffs of these observations.
We treat uniformly elliptic and possibly degenerate diffusions separately.
For flows that preserve the covariance, a condition on the drift gives a weight for functionals of the entire path.
We apply these formulae to barrier option Greeks in the Black--Scholes, positive Heston and shifted SABR models.

\end{abstract}

\section{Introduction}\label{sec:intro}

A double knock-out option can expire worthless even when its terminal payoff is positive.
Let $T>0$ be the maturity and $X^\lambda_t$ the log price at time $t$ for a model parameter $\lambda$.
The contract specifies two continuous barriers $\ell(t)<u(t)$ for $0\le t\le T$.
Write $G(t)=(\ell(t),u(t))$ and
\[
 K(G)=\{w\in C([0,T];\mathbb R):w(t)\in G(t)\text{ for all }t\in[0,T]\}.
\]
For a real-valued Borel observation $\mathcal O$ on this path space and a bounded Borel payoff
$f:\mathbb R\to\mathbb R$, the undiscounted payment is
\[
\mathbf1_{K(G)}(X^\lambda)\,f\bigl(\mathcal O(X^\lambda)\bigr).
\]
For $f\equiv1$, its expectation is the survival probability $P(X^\lambda\in K(G))$.
For $f(y)=\mathbf1_{(c,\infty)}(y)$, $c\in\mathbb R$, payment also requires
$\mathcal O(X^\lambda)>c$.
The barriers stay fixed as $\lambda$ varies, but the survival event changes.
This change contributes to the price derivatives, or Greeks.

Ishitani~\cite{GR91Ishitani2017} computed first-order Greeks for terminal and path-dependent
payoffs in a Black--Scholes type model by differentiating Wiener integrals restricted to two moving barriers.
This motivates our extension to higher derivatives and to more general diffusions.
For smooth path functionals in the Black--Scholes model we identify the boundary contribution.
For smooth payoffs at finitely many positive times in the two stochastic volatility models,
we obtain a contact integral and an interior source term.
The compensated formula also covers bounded Borel payoffs under the hypotheses specified below.
For instance, when the payoff depends only on the path from a fixed time $t_*>0$ onward,
a weight for the spot derivative can be evaluated at the state at $t_*$.
Fourni\'e et al.~\cite{FLLLT} used Malliavin integration by parts to express sensitivities as weighted expectations.
Gobet and Kohatsu-Higa~\cite{Gobet_Kohatsu_2003} applied this method to barrier and lookback options.
Bernis, Gobet and Kohatsu-Higa~\cite{BGK2003} derived Monte Carlo weights for payoffs depending on coordinatewise extrema.
Nakatsu~\cite{comb:Nakatsu17} decomposed vega for payoffs depending on an extremum and the terminal value of a perturbed one-dimensional diffusion.
For stopping-time payoffs, Nakatsu~\cite{NakStop} computed delta by changing measure and tracking whether the stopping time had occurred.

Yasuda~\cite{Yasuda2012} studied sensitivities for equations with long memory.
Kohatsu-Higa and Yasuda~\cite{KYdensity} used the Malliavin--Thalmaier formula to estimate densities
in Heston-type models and compute Greeks in a two-asset Black--Scholes model.
Crisan and Kohatsu-Higa~\cite{CKH1_394,CKH2_394} used reflected diffusions to differentiate killed semigroups with respect to the initial point.
Their half-space result assumes uniform ellipticity and a condition on the cross components of the volatility matrix at the boundary.

A likelihood ratio on path space need not exist when the volatility changes.
For a standard Brownian motion $W$, $x\in\mathbb R$ and $\sigma>0$, let $X^\sigma_t=x+\sigma W_t$ for $0\le t\le T$.
Along dyadic partitions we have
\[
 \sum_{j=1}^{2^k}(X^\sigma_{jT2^{-k}}-X^\sigma_{(j-1)T2^{-k}})^2
 \longrightarrow \sigma^2T\quad\text{a.s.}
\]
The sum has mean $\sigma^2T$ and variance $2\sigma^4T^2\,2^{-k}$.
The variances are summable, so the assertion follows from Chebyshev's inequality and the Borel--Cantelli lemma.
Distinct volatilities give mutually singular path laws even after restriction to a survival event of positive probability.

We therefore retain the survival event and observe the path at finitely many times.
Let $X$ take values in $\mathbb R^d$, let $\{(t,x):0\le t\le T,\ x\in G(t)\}$ be relatively open in $[0,T]\times\mathbb R^d$,
and define $K(G)$ as above for $\mathbb R^d$-valued paths.
For $0<t_1<\cdots<t_m\le T$, set $\pi w=(w(t_1),\ldots,w(t_m))$.
For a path flow $\Phi$, we differentiate the measure
\[
 \nu^\Phi(B)=P\big(\Phi X\in K(G),\ \pi(\Phi X)\in B\big),
 \qquad B\in\mathcal B((\mathbb R^d)^m),
\]
at the identity. The transformation acts on both the continuously monitored path and the observations.
We call the density of the derivative with respect to $\nu^{\mathrm{id}}$ a compensated weight.
Theorems~\ref{dir397:main} and~\ref{hyp397:main} give conditions for its existence.
A commutator cancels derivatives of the approximating killing rate.
Only the directions active at a given time enter this commutator at that time.
In the degenerate case we also impose a bracket condition and a bound near the boundary.
For conditionally independent components, Proposition~\ref{cond397:main} counts the directions separately in each component.
Theorem~\ref{path397:main} gives a weight for the whole path.
For model derivatives we first match the initial point and covariance by a flow.
Theorems~\ref{par397:main} and~\ref{par397:ratio} account for the remaining change in drift.

The contact formula describes the boundary contribution directly.
Funaki and Ishitani~\cite{FIibpf57} identified the wall and time of contact in first-order formulae
for Brownian motion and Brownian bridges between two curves.
Hariya~\cite{HariyaIbpf57} treated Brownian bridges in fixed multidimensional domains
using the exit times and positions of independent Brownian motions started at the two endpoints.
We compare these formulae with ours in Subsections~\ref{subsec:Hariya} and~\ref{subsec:FI}.

Zambotti~\cite{Zambotti2002} studied integration by parts on convex sets of paths and its applications to reflected stochastic partial differential equations.
Bonaccorsi and Zambotti~\cite{BonaccorsiZambotti2004} obtained a formula for the Brownian meander.
For cylindrical tests we also compute the boundary term from the killed kernel.
We use the meander and the three-dimensional Bessel bridge as reference laws for the pieces meeting at a moving wall.
Otobe~\cite{Otobe2009} used local nondegeneracy of the minimum to treat a fixed lower wall $-a$, $a>0$.
The boundary term evaluates the direction at the time of the minimum.

We consider diffusions and diffusion bridges in moving domains in several dimensions.
For an endpoint on the boundary, we use a weak limit along a prescribed sequence of interior endpoints
when such a limit exists (Assumption~\ref{as:law}).
For smooth moving domains and an interior start, a local Green formula relates
the joint exit law to the inward derivative of the future weight
(Semi-general Lemmas~\ref{lem:flux262} and~\ref{lem:green}).
At each step of the higher-order formula we specify one contact point and leave
the remaining derivatives on the test functional.
For Brownian motion and Brownian bridges between two sufficiently smooth curves, \eqref{eq:FI-second} and \eqref{eq:FI-two}
give second-order representations with one and two contacts, respectively.
Between contacts on opposite walls the path has, up to reflection, the law of Brownian house-moving
constructed by Ishitani, Hatakenaka and Suzuki~\cite{audit:IHS}.
Ishitani and Nishino~\cite{IshitaniNishino2025} constructed the corresponding diffusion law as a weak limit of restricted bridges.

To iterate the first-order formula, we must evaluate a stochastic integral on a path touching a wall.
For a fixed contact time $r$, the derivative of the mean path can grow like $|t-r|^{-1/2}$.
Its product with a square-integrable velocity need not be integrable (Subsection~\ref{subsec:FI}).
For a path $Y$ with integrable coordinates, take an independent copy $\widetilde Y$.
We use
\begin{equation}\label{eq:intro-center}
 Y_t-\E[Y_t]=\E\bigl[Y_t-\widetilde Y_t\mid Y\bigr]\qquad(0\le t\le T)
\end{equation}
to define the centered integral and recover the mean contribution after integration over the contact time.
Funaki, Hariya and Yor~\cite{comb:FHY1,comb:FHY2} used this centering principle
for Wiener integrals with respect to Bessel processes and their bridges.

Section~\ref{sec:notation} introduces the common notation.
Sections~\ref{sec:ibpf} and~\ref{sec:comp} give the distribution, contact and compensated formulae.
Section~\ref{sec:link} relates the contact and compensated formulae, and Section~\ref{sec:greeks} applies them to barrier options.
Section~\ref{sec:ibpf-lemmas} collects the auxiliary results.
Sections~\ref{sec:ibpf-proofs}, \ref{sec:comp-proof} and~\ref{sec:link-proof} give the proofs.
Section~\ref{sec:greeks-lemmas} derives the formulae for the Greeks.

\section{Notation}\label{sec:notation}
\begin{notation}[Dimensions, norms and matrices]\label{nt:basic}
Let $T\in(0,\infty)$ be the time horizon, $d\in\mathbb N=\{1,2,\ldots\}$ the dimension of the
state space, and $d_{\mathrm W}\in\mathbb N$ the dimension of the driving Brownian motion.
We do not assume any order relation between $d_{\mathrm W}$ and $d$ (each of
$d_{\mathrm W}<d$, $d_{\mathrm W}=d$ and $d_{\mathrm W}>d$ is allowed).
For $x,y\in\mathbb R^d$, let $x\cdot y=\sum_{j=1}^d x_jy_j$ and $|x|=(x\cdot x)^{1/2}$;
vectors are column vectors. For $k\in\mathbb N$ and $M\in\mathbb R^{d\times k}$ we write
\[
 \|M\|_{\mathrm{HS}}=\Bigl(\sum_{j=1}^d\sum_{l=1}^k M_{jl}^2\Bigr)^{1/2},\qquad
 \|M\|_{\mathrm{op}}=\sup_{v\in\mathbb R^k,\ |v|\le1}|Mv|.
\]
Let
$\mathbb S^d_+=\{M\in\mathbb R^{d\times d}:M^{\mathsf T}=M,\ v^{\mathsf T}Mv\ge0\ (v\in\mathbb R^d)\}$.
For a metric space $H$, write $\mathcal B(H)$ for its Borel $\sigma$-algebra.
For a normed space $V$, $C(H;V)$ denotes the continuous maps from $H$ to $V$.
We omit $V$ from function spaces when $V=\mathbb R$.
For a set $B$, $\mathbf 1_B$ denotes its indicator function; for example,
$\mathbf 1_{(c,\infty)}(y)=1$ for $y>c$ and $\mathbf 1_{(c,\infty)}(y)=0$ for $y\le c$.
\end{notation}

\begin{defn}[Outer domain and sections]\label{def:domain}
A set $\mathcal D_G\subset[0,T]\times\mathbb R^d$ is called a \emph{space-time outer domain},
and its \emph{section} at time $t$ is $G(t)=\{x\in\mathbb R^d:(t,x)\in\mathcal D_G\}$.
We assume that $\mathcal D_G$ is relatively open in $[0,T]\times\mathbb R^d$, that is,
$\mathcal D_G=([0,T]\times\mathbb R^d)\cap U'$ for some open set $U'\subset\mathbb R^{1+d}$.
Then each $G(t)$ is an open subset of $\mathbb R^d$. 
A fixed domain is the special case $G(t)=D$ for all $t\in[0,T]$, where $D\subset\mathbb R^d$ is open.

\end{defn}

\begin{defn}[Path spaces and surviving paths]\label{def:path}
For $0\le t_1<t_2\le T$, let
\[
 \PathSp{[t_1,t_2]}=C([t_1,t_2];\mathbb R^d),\qquad
 \supnorm{w}{[t_1,t_2]}=\sup_{t_1\le t\le t_2}|w(t)|,
\]
and equip $\PathSp{[t_1,t_2]}$ with the topology of this norm and the Borel $\sigma$-algebra
$\mathcal B(\PathSp{[t_1,t_2]})$. The $\sigma$-algebra $\mathcal B(\PathSp{[t_1,t_2]})$
is generated by the coordinate maps $X_t(w)=w(t)$ ($t_1\le t\le t_2$).
Indeed, the coordinates are continuous. Conversely, each closed ball is determined
by the coordinates on a countable dense set of times, and separability gives
a countable base of open balls.
We denote the set of paths staying in the outer domain $G$ by
\[
 \Surv{[t_1,t_2]}{G}=\{w\in\PathSp{[t_1,t_2]}:\ w(t)\in G(t)\ \text{for all }t\in[t_1,t_2]\}.
\]
If $\mathcal D_G$ is relatively open, then $\Surv{[t_1,t_2]}{G}$ is an open subset of
$\PathSp{[t_1,t_2]}$, and in particular a Borel set. Indeed, for $w\in\Surv{[t_1,t_2]}{G}$,
the graph $\{(t,w(t)):t_1\le t\le t_2\}$ is compact and contained in a relatively open neighborhood in
$\mathcal D_G$, so there exists $\delta>0$ such that $v\in\Surv{[t_1,t_2]}{G}$ whenever
$\supnorm{v-w}{[t_1,t_2]}<\delta$. 
For a continuous process $X:\Omega\to C([0,T];\mathbb R^d)$ write
\[
 K(G)=\Surv{[0,T]}{G},\qquad
 \mathcal A(X;G)=\{\omega\in\Omega:X(\omega)\in K(G)\}.
\]
Thus $K(G)$ is a set of paths and $\mathcal A(X;G)$ is an event. In particular,
\[
 \mathbf1_{K(G)}(X(\omega))=\mathbf1_{\mathcal A(X;G)}(\omega)
 \qquad(\omega\in\Omega).
\]
When $X=X^\lambda$ depends on a parameter $\lambda$, the sections $G(t)$ remain fixed.
For a bounded Borel functional $F$, $\E[\mathbf1_{K(G)}(X)F(X)]$ denotes the unnormalized integral.
\end{defn}

\begin{defn}[Function spaces and norms]\label{def:functionspaces391}
Take a metric space $H$ with the Borel $\sigma$-algebra of Notation~\ref{nt:basic}.
For $f:H\to V$ taking values in a normed space $(V,\|\cdot\|_V)$, we write
\[
 \|f\|_{\infty;H}=\sup_{x\in H}\|f(x)\|_V,\qquad
 \begin{aligned}
 B_b(H;V)&=\{f:H\to V:\ f\ \text{is Borel measurable},\ \|f\|_{\infty;H}<\infty\},\\
 C_b(H;V)&=\{f\in B_b(H;V):\ f\text{ is continuous}\}.
 \end{aligned}
\]For $0<\alpha\le1$ put
\[
 [f]_{\alpha;H}=\sup_{\substack{x,y\in H\\x\ne y}}
 \frac{\|f(x)-f(y)\|_V}{d_H(x,y)^\alpha},
\]
where $d_H$ is the metric and the empty supremum is zero.
A finite value means that $f$ is H\"older continuous of order $\alpha$.
\end{defn}

\begin{defn}[Laws, image measures, expectations and signed measures]\label{def:measures}
The law of a random variable $Y:\Omega\to H$ on a probability space $(\Omega,\mathcal F,P)$ is
denoted by $\mathcal L(Y)(B)=P(Y\in B)$ ($B\in\mathcal B(H)$).
For a measurable map $\Phi:H\to H'$ and a measure $\nu$, the image measure is
$(\Phi_\#\nu)(B')=\nu(\Phi^{-1}(B'))$. For a probability measure $Q$ on $H$ and a
$Q$-integrable $F:H\to\mathbb R$, we write
\[
 \mathbb{E}_Q[F]=\int_H F(w)\,Q(dw).
\]
The expectation on a probability space is denoted by $\E$.
For a finite signed measure $\nu$ on $H$, its total variation measure and norm are
\[
 |\nu|(B)=\sup_{\substack{n\in\mathbb N,\ B_1,\ldots,B_n\in\mathcal B(H)\\
                   B=\bigsqcup_{j=1}^n B_j}}\sum_{j=1}^n|\nu(B_j)|,\qquad
 \|\nu\|_{\mathrm{TV}}=|\nu|(H)\quad(B\in\mathcal B(H)).
\]

For probability measures $P,Q$ on $H$ we use the distance
\[
 d_{\mathrm{TV}}(P,Q):=\sup_{B\in\mathcal B(H)}|P(B)-Q(B)|
 =\tfrac12\|P-Q\|_{\mathrm{TV}} .
\]
Indeed, the positive and negative parts of $P-Q$ have equal mass, and a Hahn decomposition attains the supremum.
We use the norm for derivatives of measures.
\end{defn}

\begin{notation}[Derivatives on Banach spaces and integration against a measure]\label{not:Banach355}
Let $E,V$ be real Banach spaces and let $U\subset E$ be open. For $j\ge1$ write $\mathcal L^j(E;V)$ for the bounded $j$-linear maps with norm
\[
 \|L\|_{\mathcal L^j(E;V)}
 =\sup_{\substack{(h_1,\ldots,h_j)\in E^j\\ \max_{1\le i\le j}\|h_i\|_E\le1}}
 \|L[h_1,\ldots,h_j]\|_V .
\]
For a nonnegative integer $m$, $C_b^m(U;V)$ consists of functions with continuous Fr\'echet derivatives through order $m$ and
\[
 \sum_{j=0}^m\sup_{x\in U}\|D^jF(x)\|_{\mathcal L^j(E;V)}<\infty,
 \qquad D^0F=F,\quad\mathcal L^0(E;V)=V .
\]
In particular, $DF(x)[h]$ is the value of a bounded linear map at $h\in E$. For a finite signed measure $\nu$ on a measurable space $(S,\mathcal S)$, and a probability kernel $K$ from $(B,\mathcal B)$ to $(S,\mathcal S)$, write
\[
 \nu(f)=\int_S f(w)\,\nu(dw),\qquad
 K_b(f)=\int_S f(w)\,K(b,dw)\quad(b\in B)
\]
whenever the indicated integrals are absolutely convergent.
\end{notation}

\begin{defn}[Coefficients and generator of the physical diffusion]\label{def:coeff}
A \emph{physical diffusion} is a solution of the stochastic differential equation
\begin{equation}\label{eq:physSDE}
 X_v-X_s=\int_s^v b(t,X_t)\,dt+\int_s^v\sigma(t,X_t)\,dW_t\qquad(0\le s\le v\le T)
\end{equation}
with drift and volatility
\[
 \begin{aligned}
 b&:[0,T]\times\mathbb R^d\to\mathbb R^d,&(t,x)&\mapsto b(t,x)=(b_j(t,x))_{j=1}^d,\\
 \sigma&:[0,T]\times\mathbb R^d\to\mathbb R^{d\times d_{\mathrm W}},&(t,x)&\mapsto\sigma(t,x)=(\sigma_{jl}(t,x))_{1\le j\le d,\,1\le l\le d_{\mathrm W}}.
 \end{aligned}
\]
Here $W=(W^1,\ldots,W^{d_{\mathrm W}})$ is a $d_{\mathrm W}$-dimensional standard Brownian
motion. A solution on $[s,T]$ is continuous and adapted to a filtration for which $W$ is Brownian.
The integrands are progressively measurable and satisfy
\[
 \int_s^T\bigl(|b(t,X_t)|+\|\sigma(t,X_t)\|_{\mathrm{HS}}^2\bigr)\,dt<\infty
 \quad\text{a.s.}
\]
The noise entering the $j$th component is
$\sum_{l=1}^{d_{\mathrm W}}\sigma_{jl}(t,X_t)\,dW^l_t$. The instantaneous covariance matrix satisfies
\[
 \sigma(t,x)\sigma(t,x)^{\mathsf T}\in\mathbb S^d_+,\qquad
 (\sigma\sigma^{\mathsf T})_{jk}(t,x)=\sum_{l=1}^{d_{\mathrm W}}\sigma_{jl}(t,x)\sigma_{kl}(t,x),
\]
and we define the generator $L_t$ by
\begin{equation}\label{eq:generator}
 (L_tf)(x)=\sum_{j=1}^d b_j(t,x)\,\partial_{x_j}f(x)+\frac12\sum_{j,k=1}^d (\sigma\sigma^{\mathsf T})_{jk}(t,x)\,\partial_{x_j}\partial_{x_k}f(x)
\end{equation}
for $f\in C^2(\mathbb R^d;\mathbb R)$. For a vector-valued function
$\mathsf V(t,x)=(\mathsf V^j(t,x))_{j=1}^d$ of class $C^2$ in $x$ we set
$(L_t\mathsf V)^j(t,x)=(L_t\mathsf V^j(t,\cdot))(x)$ for $1\le j\le d$.
When the coefficients are used only on a set
$\mathcal N\subset[0,T]\times\mathbb R^d$, we read them as the restrictions
$b:\mathcal N\to\mathbb R^d$ and $\sigma:\mathcal N\to\mathbb R^{d\times d_{\mathrm W}}$.
We use $(\sigma\sigma^{\mathsf T})(t,x)$ for $\sigma(t,x)\sigma(t,x)^{\mathsf T}$. If this product is independent of $x$, we also write $(\sigma\sigma^{\mathsf T})(t)$.

The matrix $\sigma(t,x)$ defines the linear map
$\mathbb R^{d_{\mathrm W}}\ni u\mapsto\sigma(t,x)u\in\mathbb R^d$, and the dimension of its
image $\operatorname{Im}\sigma(t,x)\subset\mathbb R^d$ is
$\operatorname{rank}\sigma(t,x)\le\min\{d,d_{\mathrm W}\}$.
For $(t,x)\in[0,T]\times\mathbb R^d$ and $\xi\in\mathbb R^d$ we have
\[
 \xi^{\mathsf T}(\sigma\sigma^{\mathsf T})(t,x)\xi=|\sigma(t,x)^{\mathsf T}\xi|^2,
 \qquad
 \ker[(\sigma\sigma^{\mathsf T})(t,x)]=\ker[\sigma(t,x)^{\mathsf T}].
\]
Taking orthogonal complements gives
$\operatorname{Im}[(\sigma\sigma^{\mathsf T})(t,x)]=\operatorname{Im}\sigma(t,x)$.

\end{defn}

\begin{defn}[Uniform ellipticity]\label{def:ellipticity}
The diffusion matrix is said to be \emph{uniformly elliptic} on a set
$\mathcal N\subset[0,T]\times\mathbb R^d$ if there exists a constant $\cell>0$ such that
\begin{equation}\label{eq:ellipticity}
 \xi^{\mathsf T}(\sigma\sigma^{\mathsf T})(t,x)\,\xi\ \ge\ \cell\,|\xi|^2\qquad((t,x)\in\mathcal N,\ \xi\in\mathbb R^d).
\end{equation}
On a nonempty $\mathcal N$, \eqref{eq:ellipticity} implies
$\operatorname{rank}\sigma(t,x)=d$ at every $(t,x)\in\mathcal N$ by Definition~\ref{def:coeff}.
Thus $d_{\mathrm W}\ge d$ follows from this condition alone.
\end{defn}

\begin{defn}[Differentiability and Sobolev spaces]\label{def:spaces}

Let $(\mathcal E,\|\cdot\|_{\mathcal E})$ be a real Banach space and $m\in\mathbb N$. For the spaces $C_b^m(\mathcal E;\mathbb R)$ use Notation~\ref{not:Banach355} with $U=\mathcal E$ and $V=\mathbb R$. For $0\le k\le m$ write $\|D^kF\|_{\infty}=\sup_{w\in\mathcal E}\|D^kF(w)\|_{\mathcal L^k(\mathcal E;\mathbb R)}$ and $\|F\|_{C_b^m}=\sum_{k=0}^m\|D^kF\|_{\infty}$.
The first-order Fr\'echet derivative $DF(w)$ is the continuous linear map
$DF(w):\mathcal E\to\mathbb R$ satisfying
\[
 \lim_{\|v\|_{\mathcal E}\to0,\ v\ne0}\frac{|F(w+v)-F(w)-DF(w)[v]|}{\|v\|_{\mathcal E}}=0.
\]
On a relatively open $\mathcal N\subset[0,T]\times\mathbb R^d$ we write
$f\in C^{1,2}(\mathcal N)$ if $f,\partial_tf,\partial_{x_j}f$ and
$\partial_{x_j}\partial_{x_k}f$ are continuous on $\mathcal N$ for $1\le j,k\le d$.
Time derivatives at $0$ and $T$ are one-sided. For $1\le p\le\infty$, let
\[
 W^{1,p}(0,T)=\left\{f:[0,T]\to\mathbb R:
 \begin{array}{l}
 \exists\,g\in L^p((0,T),ds),\\
 f(t)=f(0)+\int_0^t g(s)\,ds\quad(0\le t\le T)
 \end{array}\right\}
\]
and write $f'=g$ almost everywhere. This identifies each class with its absolutely continuous representative. For $\mathbb R^d$-valued functions the definition applies componentwise.
For a measure space $(H,\mathcal H,\nu)$ and measurable $f:H\to\mathbb R$ use
\[\begin{aligned}
 \|f\|_{L^p(\nu)}&=\left(\int_H|f(x)|^p\,\nu(dx)\right)^{1/p}\quad(1\le p<\infty),
 \\
 \|f\|_{L^\infty(\nu)}&=\inf\{c\ge0:\nu(\{x\in H:|f(x)|>c\})=0\}.
\end{aligned}\]
\end{defn}

\begin{defn}[Basic notions of stochastic analysis]\label{def:stoch}
A filtration $(\mathcal F_t)_{t_1\le t\le t_2}$ is a family of $\sigma$-algebras satisfying
$\mathcal F_u\subset\mathcal F_v$ ($u\le v$). An adapted process $M$ is a \emph{martingale} if
$\E|M_t|<\infty$ and $\E[M_v\mid\mathcal F_u]=M_u$ ($u\le v$), and a \emph{local martingale}
if there is a sequence of stopping times $\tau_n\uparrow t_2$ ($P(\tau_n=t_2)\to1$) such that
$M_{\cdot\wedge\tau_n}$ is a martingale. For continuous local martingales $M^i,M^j$, the
bracket $\langle M^i,M^j\rangle$ is the unique continuous adapted process of finite
variation starting at zero for which
\[
 (M^i_t-M^i_{t_1})(M^j_t-M^j_{t_1})-\langle M^i,M^j\rangle_t,\qquad t_1\le t\le t_2,
\]
is a local martingale. A continuous semimartingale has the form
$Y_t=Y_{t_1}+M_t+V_t$, where $Y_{t_1}$ is $\mathcal F_{t_1}$-measurable,
$M$ is a continuous local martingale, $V$ is continuous, adapted and of finite variation,
and $M_{t_1}=V_{t_1}=0$. For its components we write
$\langle Y^i,Y^j\rangle_t=\langle M^i,M^j\rangle_t$.
\end{defn}
\begin{defn}[Direction fields, deformations of paths and ordered directional derivatives]\label{def:direction}
Let $m\in\mathbb N$. A map $\mathsf V:[0,T]\times\mathbb R^d\to\mathbb R^d$,
$(t,x)\mapsto\mathsf V(t,x)$, is called a \emph{direction field of order $m$} if $\mathsf V$
is continuous, $x\mapsto\mathsf V(t,x)$ is of class $C^m$ for each $t$, and
$\sup_{(t,x)\in[0,T]\times\mathbb R^d}|\partial_x^\gamma\mathsf V(t,x)|<\infty$ for all multi-indices $\gamma$ with
$|\gamma|\le m$. For $h\in C([0,T];\mathbb R^d)$, the field $\mathsf V(t,x)=h(t)$ is called a
\emph{deterministic direction}. The \emph{flow} of a direction field $\mathsf V$ is defined by
\[
 \partial_v\phi^v_{\mathsf V,t}(x)=\mathsf V\bigl(t,\phi^v_{\mathsf V,t}(x)\bigr),\qquad \phi^0_{\mathsf V,t}(x)=x\qquad(v\in\mathbb R),
\]
and the deformation of paths $\Phi^v_{\mathsf V}:\PathSp{[0,T]}\to\PathSp{[0,T]}$ by
$(\Phi^v_{\mathsf V}w)(t)=\phi^v_{\mathsf V,t}(w(t))$. For a deterministic direction,
$\Phi^v_{\mathsf V}w=w+vh$. The derivative of $F\in C^1_b(\PathSp{[0,T]};\mathbb R)$ in the
direction $\mathsf V$ is
\begin{equation}\label{eq:DV}
 D_{\mathsf V}F(w)=DF(w)\bigl[\mathsf V(\cdot,w(\cdot))\bigr]=\frac{d}{dv}F\bigl(\Phi^v_{\mathsf V}w\bigr)\Big|_{v=0},
\end{equation}
where $\mathsf V(\cdot,w(\cdot))\in C([0,T];\mathbb R^d)$ maps $t$ to $\mathsf V(t,w(t))$.
For a sequence $\boldsymbol{\mathsf V}=(\mathsf V_1,\ldots,\mathsf V_m)$ of fields of order $m$
and $\boldsymbol v=(v_1,\ldots,v_m)\in\mathbb R^m$, we set
\[
 \Phi_{\boldsymbol v}=\Phi^{v_m}_{\mathsf V_m}\circ\cdots\circ\Phi^{v_1}_{\mathsf V_1},\qquad
 D_{\mathsf V_1}D_{\mathsf V_2}\cdots D_{\mathsf V_m}F=D_{\mathsf V_1}\bigl(D_{\mathsf V_2}(\cdots(D_{\mathsf V_m}F))\bigr).
\]
If $F\in C^m_b(C([0,T];\mathbb R^d);\mathbb R)$, then
$\partial_{v_1}\cdots\partial_{v_m}F(\Phi_{\boldsymbol v}w)|_{\boldsymbol v=0}=(D_{\mathsf V_1}\cdots D_{\mathsf V_m}F)(w)$.
Set
$F_{>j}=D_{\mathsf V_{j+1}}\cdots D_{\mathsf V_m}F$ for $0\le j<m$ and $F_{>m}=F$.
For example, take $d=1$, $t_0\in[0,T]$, $f\in C_b^2(\mathbb R;\mathbb R)$ and
$F(w)=f(w(t_0))$. With $x=w(t_0)$ we have
\[
 \begin{aligned}
 (D_{\mathsf V_1}D_{\mathsf V_2}F)(w)
 &=\mathsf V_1(t_0,x)\mathsf V_2(t_0,x)f''(x)\\
 &\quad+\mathsf V_1(t_0,x)\partial_x\mathsf V_2(t_0,x)f'(x).
 \end{aligned}
\]
The second term may depend on the order. It vanishes for deterministic directions.
\end{defn}

\section{Distribution and contact formulae on path space}\label{sec:ibpf}
For a closed interval $J\subset[0,T]$ we use the path space and survival set of Definition~\ref{def:path},
\[
 \PathSp J=C(J;\mathbb R^d),\qquad \Surv JG=\{w\in\PathSp J:w(t)\in G(t)\ \forall t\in J\},\quad K(G)=\Surv{[0,T]}G.
\]
\begin{defn}[Line integrals used in the contact formula]\label{def:strat397}
Let $Y$ be a continuous semimartingale as in Definition~\ref{def:stoch}.
For a space-time $C^{1,2}$ function $\alpha(t,x)\in\mathbb R^d$, the
\emph{Stratonovich line integral} is the limit in probability of symmetric sums over
partitions $\pi=\{t_1=s_0<\cdots<s_N=t_2\}$ with $|\pi|=\max_{0\le l<N}(s_{l+1}-s_l)$:
\begin{equation}\label{eq:strat}
 \int_{t_1}^{t_2}\alpha(t,Y_t)\circ dY_t=\lim_{|\pi|\to0}\sum_{l=0}^{N-1}\frac{\alpha(s_l,Y_{s_l})+\alpha(s_{l+1},Y_{s_{l+1}})}{2}\cdot(Y_{s_{l+1}}-Y_{s_l}).
\end{equation}
If, moreover,
$d\langle Y^j,Y^k\rangle_t=(\sigma\sigma^{\mathsf T})_{jk}(t,Y_t)\,dt$, then its relation to the It\^o integral is
\[
 \int_{t_1}^{t_2}\alpha(t,Y_t)\circ dY_t=\int_{t_1}^{t_2}\alpha(t,Y_t)\cdot dY_t+\frac12\int_{t_1}^{t_2}\sum_{j,k=1}^d(\sigma\sigma^{\mathsf T})_{jk}(t,Y_t)\,\partial_{x_j}\alpha_k(t,Y_t)\,dt.
\]
\end{defn}

We first specify the diffusion, geometry and path laws used to describe boundary terms. The distribution formula in Subsection~\ref{subsec:distribution} can be read directly from Definition~\ref{def:direction} for an arbitrary path law. Only the hypotheses cited in each result are imposed.

\begin{defn}[Distances and time variation of the outer domain]\label{def:motion368}
Let $G(t)$ be the sections of the space-time outer domain $\mathcal D_G$ in Definition~\ref{def:domain}. We use the following notation for $s,t\in[0,T]$ and $x\in\mathbb R^d$.

\emph{(i) Sections and boundaries.}
\[
 \begin{aligned}
 \mathcal D_G&=\{(t,x):0\le t\le T,\ x\in G(t)\},\\
 \mathcal D_G^{\mathrm{cl}}&=\{(t,x):0\le t\le T,\ x\in\overline{G(t)}\},\\
 \latG&=\{(t,x):0<t<T,\ x\in\partial G(t)\}.
 \end{aligned}
\]
Closure and boundary here refer to the spatial sections. In particular, $\mathcal D_G^{\mathrm{cl}}$ may differ from the space-time closure of $\mathcal D_G$.

\emph{(ii) Spatial distances.}
Use $\inf\varnothing=+\infty$. The signed distance and quantities defined through it below are used for nonempty proper open sections.
\[
 \begin{aligned}
 \delta_G^{\rm in}(t,x)&=\operatorname{dist}(x,G(t)^c),\qquad
 \delta_G^{\rm bdry}(t,x)=\operatorname{dist}(x,\partial G(t)),\\
 \delta_G^{\rm sgn}(t,x)&=\delta_G^{\rm in}(t,x)-\operatorname{dist}(x,G(t)).
 \end{aligned}
\]
Thus $\delta_G^{\rm in}(t,x)=(\delta_G^{\rm sgn}(t,x))_+$ and $\delta_G^{\rm bdry}(t,x)=|\delta_G^{\rm sgn}(t,x)|$.

\emph{(iii) Change between two times.}
The subscript $\mathbb R^d$ indicates that the supremum is over all spatial points. For $0\le h\le T$ set
\[
 \begin{aligned}
 d_{G,\mathbb R^d}^{\rm sgn}(s,t)
 &=\sup_{x\in\mathbb R^d}|\delta_G^{\rm sgn}(t,x)-\delta_G^{\rm sgn}(s,x)|,\\
 \omega_G(h)&=\sup_{\substack{0\le s,t\le T\\|s-t|\le h}}d_{G,\mathbb R^d}^{\rm sgn}(s,t).
 \end{aligned}
\]
Both suprema may be infinite. If $G(s)=G(t)$, then $d_{G,\mathbb R^d}^{\rm sgn}(s,t)=0$ even if the domain moves between $s$ and $t$.

\emph{(iv) Integrated speed bound.}
Choose a nonnegative $m_G\in L^1(0,T)$. The letter $I$ stands for \emph{integral}, and the superscript $(m)$ identifies the chosen speed bound $m_G$. Extend $m_G$ by zero outside $(0,T)$ and put
\[
 \begin{aligned}
 I_G^{(m)}(s,t)&=\int_{s\wedge t}^{s\vee t}m_G(u)\,du,\\
 (\mathcal M m_G)(t)&=\sup_{h>0}\frac1{2h}\int_{t-h}^{t+h}m_G(u)\,du,\qquad
 \overline{M}_G(t)=1+2(\mathcal M m_G)(t)\quad(0<t<T).
 \end{aligned}
\]
Here $\mathcal M$ is the centered Hardy--Littlewood maximal operator. Each result specifies which distance $m_G$ controls. The bound $d_{G,\mathbb R^d}^{\rm sgn}(s,t)\le I_G^{(m)}(s,t)$ implies the same bound for the uniform change of $\delta_G^{\rm in}$ because the positive part is $1$-Lipschitz.

For example, if $G(t)$ is a fixed half-space and $m_G=1$, then $d_{G,\mathbb R^d}^{\rm sgn}(s,t)=0$ whereas $I_G^{(m)}(s,t)=|t-s|$.

\emph{(v) Pathwise distances.}
For $w\in C([0,T];\mathbb R^d)$ put
\[
 d_G^{\rm path}(w)=\inf_{0\le t\le T}\delta_G^{\rm in}(t,w(t)),\qquad
 \rho_G(w)=1\wedge d_G^{\rm path}(w).
\]
When $t\mapsto\delta_G^{\rm sgn}(t,w(t))$ is continuous, set
\[
 \begin{aligned}
 \Delta_G^{\rm min}(w)&=\min_{0\le t\le T}\delta_G^{\rm sgn}(t,w(t)),\\
 \mathcal M_G(w)&=\{t\in[0,T]:\delta_G^{\rm sgn}(t,w(t))=\Delta_G^{\rm min}(w)\},\qquad
 \tau_G^{\min}(w)=\min\mathcal M_G(w).
 \end{aligned}
\]
Then $d_G^{\rm path}(w)=(\Delta_G^{\rm min}(w))_+$.
\end{defn}

\paragraph{Guide to the contact formulae.}
For a first-order surface representation the main result is Theorem~\ref{thm:mixed343}. For product observations, an interior start, a free end and directions supported in interior time, the geometry can be chosen locally. The proof uses exterior-ball decay and local energy. For general path functionals, repeated differentiation and laws of touching paths see the hypotheses and conclusions of Theorem~\ref{thm:onecontact}. Theorem~\ref{thm:common336} separately treats the construction of path measures for directional terms.

Uniform ellipticity is used in Proposition~\ref{prop:flow} on flows preserving the local
covariance and in the one-contact formula on smooth outer domains.
The symmetric differences in Theorem~\ref{thm:distribution} themselves do not need this
condition.

\begin{defn}[Boundary geometry]\label{def:geometry}
Let
$\partial G(t)=\overline{G(t)}\setminus G(t)$ be the boundary of the section, and call
\[
 \mathcal D_G^{\mathrm{cl}}=\{(t,x):0\le t\le T,\ x\in\overline{G(t)}\},\qquad
 \latG=\{(r,z):0<r<T,\ z\in\partial G(r)\}
\]
the \emph{closed tube} and the \emph{lateral boundary}, respectively.
Here the closed tube is the collection of the closures of the sections; for a general
relatively open space-time outer domain, it may differ from the closure in the space-time
topology. The distance from $x\in\mathbb R^d$ to $\partial G(t)$ is denoted by
$\delta_G^{\rm bdry}(t,x)=\operatorname{dist}(x,\partial G(t))=\inf_{z\in\partial G(t)}|x-z|$.
\begin{enumerate}[label=(\roman*)]
\item \emph{Fixed outer domain}: $G(t)=D$ ($0\le t\le T$) for some open set
$D\subset\mathbb R^d$. Then $\latG=(0,T)\times\partial D$.
\item \emph{Smooth moving outer domain}: $G(t)=\Theta_t(D)$, where $D$ is a bounded connected
open set with smooth boundary (reference domain), the map $(t,x)\mapsto\Theta_t(x)$ is
$C^\infty$ in a neighborhood of $[0,T]\times\overline D$, each $\Theta_t$ is a $C^\infty$
diffeomorphism from a neighborhood of $\overline D$ onto its image, and
$(t,y)\mapsto\Theta_t^{-1}(y)$ is also $C^\infty$. A smooth bounded connected fixed outer
domain is the case $\Theta_t(x)=x$.
\item \emph{Two curves}: $d=1$, the continuous functions $g^-,g^+:[0,T]\to\mathbb R$ satisfy
$\min_{0\le t\le T}(g^+(t)-g^-(t))>0$, and $G(t)=(g^-(t),g^+(t))$.
Then $\partial G(t)=\{g^-(t),g^+(t)\}$.
\end{enumerate}
\end{defn}

\begin{defn}[Inward unit normal, inward normal derivative and surface measure]\label{def:normal}
Let $G(t)$ be the section of a smooth moving outer domain (Definition~\ref{def:geometry}(ii)).
For $0\le r\le T$ and $z\in\partial G(r)$, take a $C^\infty$ function $\varrho$ such that
$G(r)=\{y:\varrho(r,y)>0\}$ near $(r,z)$ and $\nabla_y\varrho(r,z)\ne0$, and call
\[
 \nin(r,z)=\frac{\nabla_y\varrho(r,z)}{|\nabla_y\varrho(r,z)|},\qquad \nout(r,z)=-\nin(r,z)
\]
the \emph{inward unit normal} and the \emph{outward unit normal}, respectively (they do not
depend on the choice of $\varrho$). For a function $f(r,\cdot)$ defined in a neighborhood of
$\overline{G(r)}$, the \emph{inward normal derivative} is defined by
\[
 \dnin f(r,z)=\lim_{u\downarrow0}\frac{f(r,z+u\,\nin(r,z))-f(r,z)}{u}.
\]
For a function $\kG(s,x;t,y)$ of two space variables, the inward normal derivative with
respect to the initial variable $x$ is written as $\partial^{(1)}_{\mathbf n_{\mathrm{in}}}$,
and that with respect to the terminal variable $y$ is written as
$\partial^{(2)}_{\mathbf n_{\mathrm{in}}}$. The surface measure on $\partial G(r)$ is the
restriction to $\partial G(r)$ of the $(d-1)$-dimensional Hausdorff measure
$\mathcal H^{d-1}$; when $\partial G(r)$ is locally a graph $z=(y',\psi(y'))$
($y'\in\mathbb R^{d-1}$), we have $\mathcal H^{d-1}(dz)=\sqrt{1+|\nabla\psi(y')|^2}\,dy'$.
For $d=1$, we read
$\int_{\partial G(r)}f(z)\,\mathcal H^{0}(dz)=\sum_{z\in\partial G(r)}f(z)$.
For two curves (Definition~\ref{def:geometry}(iii)), $\nin(r,g^-(r))=+1$ and
$\nin(r,g^+(r))=-1$.
\end{defn}

\begin{defn}[Concatenation and stopping]\label{def:cat400}
For $0\le t_1<r<t_2\le T$ and $w_-\in\PathSp{[t_1,r]}$,
$w_+\in\PathSp{[r,t_2]}$ with $w_-(r)=w_+(r)$, the \emph{concatenation} is defined by
\[
 (w_-\cat r w_+)(t)=\begin{cases}w_-(t),&t_1\le t\le r,\\ w_+(t),&r<t\le t_2.\end{cases}
\]
For $w\in\PathSp{[0,T]}$ and $t\in[0,T]$, the path stopped at time $t$ is denoted by
$w^t(s)=w(s\wedge t)$ ($0\le s\le T$).
\end{defn}

\begin{defn}[Weak convergence]\label{def:weak400}
Let $Q_n$ ($n\in\mathbb N$) and $Q$ be Borel probability measures on a metric space $H$.
We say that $Q_n$ \emph{converges weakly} to $Q$
($Q_n\Rightarrow Q$) if $\mathbb{E}_{Q_n}[F]\to \mathbb{E}_Q[F]$ for all $F\in C_b(H;\mathbb R)$.
\end{defn}

\begin{assumption}[Existence of weak solutions and uniqueness in law for the physical diffusion]\label{as:weak}
For each $0\le s<T$ and $x\in\mathbb R^d$, there exists a weak solution of \eqref{eq:physSDE}
with $X_s=x$, and its law on $\PathSp{[s,T]}$ is unique.

In particular, for two such solutions on possibly different spaces,
\[
 P(X\in B)=P' (X'\in B)
 \quad\bigl(B\in\mathcal B(\PathSp{[s,T]})\bigr).
\]
\end{assumption}

\begin{rem}[Independence of the noise dimension]\label{rem:noise-dimension}
Under Assumption~\ref{as:weak}, let the coefficients in Definition~\ref{def:coeff} be Borel measurable and satisfy the local integrability bound in Fact~\ref{fact:MP}. By the same fact the law of the state process is the unique solution of the martingale problem for \eqref{eq:generator}. The same law is obtained with any Borel measurable factor
\[
 \widetilde\sigma:[0,T]\times\mathbb R^d\to\mathbb R^{d\times\widetilde d_{\mathrm W}},\qquad
 \widetilde\sigma(t,x)\widetilde\sigma(t,x)^{\mathsf T}=(\sigma\sigma^{\mathsf T})(t,x).
\]
Indeed, the generator is unchanged with the drift fixed, and $\|\widetilde\sigma(t,x)\|_{\rm HS}^2=\operatorname{tr}[(\sigma\sigma^{\mathsf T})(t,x)]$ gives the same local integrable bound. Thus the killed kernels as measures and the conditioned laws defined from the state law are unchanged. This argument does not identify derivatives with respect to the driving noise.
Necessarily $\widetilde d_{\mathrm W}\ge\operatorname{rank}[(\sigma\sigma^{\mathsf T})(t,x)]$ at every point. Where $(\sigma\sigma^{\mathsf T})(t,x)$ is positive definite, $\widetilde d_{\mathrm W}\ge d$ suffices for the dimension constraint, and a right inverse is
\[
 Q(t,x)=\widetilde\sigma(t,x)^{\mathsf T}[(\sigma\sigma^{\mathsf T})(t,x)]^{-1},\qquad
 \widetilde\sigma(t,x)Q(t,x)=I_d .
\]
For example, let $d=2$. The single column $\sigma(t,x)=(0,1)^{\mathsf T}$ gives
$(\sigma\sigma^{\mathsf T})(t,x)=\operatorname{diag}(0,1)$.
Both $\sigma(t,x)=I_2$ and $\sigma(t,x)=(I_2\ \ 0)$ with one extra zero column
give $(\sigma\sigma^{\mathsf T})(t,x)=I_2$.
\end{rem}

\begin{defn}[Physical law, exit time and killed kernel]\label{def:kernel}
Under Assumption~\ref{as:weak}, for $0\le s<T$ and $x\in\mathbb R^d$, we denote by $P_{s,x}$
the law on $\PathSp{[s,T]}$ of a weak solution of \eqref{eq:physSDE} with $X_s=x$, and call it
the \emph{physical law}. The \emph{exit time} of $w\in\PathSp{[s,T]}$ from the outer domain is
\[
 \tau^G_s(w)=\inf\{v\in[s,T]:\ w(v)\notin G(v)\}\qquad(\inf\varnothing=+\infty).
\]
For $x\in G(s)$ and $s<t\le T$, if the Borel measure $B\mapsto P_{s,x}(X_t\in B,\ t<\tau^G_s)$
($B\in\mathcal B(G(t))$) has a density with respect to the Lebesgue measure $dy$, then its
nonnegative measurable version $y\mapsto\kG(s,x;t,y)$ is called the \emph{killed kernel}:
\begin{equation}\label{eq:killed}
 \int_B \kG(s,x;t,y)\,dy=P_{s,x}\bigl(X_t\in B,\ t<\tau^G_s\bigr)\qquad(B\in\mathcal B(G(t))).
\end{equation}
When the unrestricted transition law has a Lebesgue density, write it as $\pfree(s,x;t,y)$, so for $B\in\mathcal B(\mathbb R^d)$,
$\int_B\pfree(s,x;t,y)\,dy=P_{s,x}(X_t\in B)$. For the $d$-dimensional standard Brownian
motion ($b=0$, $\sigma=I_d$), $\pfree(s,x;t,y)=(2\pi(t-s))^{-d/2}\exp(-|y-x|^2/(2(t-s)))$.
We use the Markov property at deterministic times. To see this, disintegrate the joint law of the state and the driving Brownian motion at time $r$ given their past. Under almost every conditional law, the future Brownian increments are still Brownian in the joint filtration, by independence tested at rational times. The equation persists under disintegration. Indeed, localize when the integral of $|b|+\|\sigma\|_{\rm HS}^2$ after $r$ reaches an integer. The state minus its drift and the Brownian increments are then martingales with respective bracket rates $\sigma\sigma^{\mathsf T},I$ and cross rate $\sigma$ before stopping. The stopped martingale and product identities pass to the conditional laws by a countable class of past tests. Subtracting the stochastic integral leaves zero bracket. Remove the stops and use Assumption~\ref{as:weak} at $(r,X_r)$. Here, as usual for an SDE, the coefficients are taken to be Borel measurable. Consequently the killed kernel satisfies
\begin{equation}\label{eq:CK}
 \kG(s,x;t,y)=\int_{G(r)}\kG(s,x;r,z)\,\kG(r,z;t,y)\,dz\qquad(s<r<t,\ dy\text{-a.e.\ }y);
\end{equation}
in arguments where the terminal point is specified, we assume and use a measurable version of
the kernel for which the composition rule holds at the endpoints used.
In the smooth case, we take the continuous version described later.
\end{defn}

\begin{defn}[Conditioned diffusion processes and conditioned diffusion bridges]\label{def:conditioned}
Let $0\le t_1<t_2\le T$, and choose an initial point $a$ and a terminal specification $e$.
Here $e=\star$ means that the terminal point is not specified (free terminal point), and
$e=c\in\overline{G(t_2)}$ means that the terminal point is specified to be $c$.
In this definition $P_{t_1,a}$ on $\PathSp{[t_1,t_2]}$ means its image under restriction to $[t_1,t_2]$.
\begin{enumerate}[label=(\roman*)]
\item \emph{Interior case} ($a\in G(t_1)$, and $e=\star$ or $e=c\in G(t_2)$).
We denote by $Q^{a,\star}_{[t_1,t_2]}$ and $Q^{a,c}_{[t_1,t_2]}$ the probability measures on
$\PathSp{[t_1,t_2]}$ whose finite-dimensional distributions are given by
\begin{align}
 &Q^{a,\star}_{[t_1,t_2]}\bigl(X_{s_1}\in B_1,\ldots,X_{s_n}\in B_n\bigr)\notag\\
 &\quad=\frac{1}{\mathcal Z^{a,\star}_{[t_1,t_2]}}\int_{B_1\times\cdots\times B_n}\prod_{j=0}^{n-1}\kG(s_j,x_j;s_{j+1},x_{j+1})\Bigl(\int_{G(t_2)}\kG(s_n,x_n;t_2,y)\,dy\Bigr)dx_1\cdots dx_n,\label{eq:fdd-free}\\
 &Q^{a,c}_{[t_1,t_2]}\bigl(X_{s_1}\in B_1,\ldots,X_{s_n}\in B_n\bigr)\notag\\
 &\quad=\frac{1}{\mathcal Z^{a,c}_{[t_1,t_2]}}\int_{B_1\times\cdots\times B_n}\prod_{j=0}^{n}\kG(s_j,x_j;s_{j+1},x_{j+1})\,dx_1\cdots dx_n\qquad(x_{n+1}=c)\label{eq:fdd-bridge}
\end{align}
for $t_1=s_0<s_1<\cdots<s_n<s_{n+1}=t_2$, $x_0=a$ and $B_j\in\mathcal B(G(s_j))$,
respectively. Here the normalizing constants are
\[
 \mathcal Z^{a,\star}_{[t_1,t_2]}=\int_{G(t_2)}\kG(t_1,a;t_2,y)\,dy=P_{t_1,a}(\Surv{[t_1,t_2]}{G}),\qquad
 \mathcal Z^{a,c}_{[t_1,t_2]}=\kG(t_1,a;t_2,c).
\]
By the Markov property,
$Q^{a,\star}_{[t_1,t_2]}(B)=P_{t_1,a}(B\cap\Surv{[t_1,t_2]}{G})/P_{t_1,a}(\Surv{[t_1,t_2]}{G})$
($B\in\mathcal B(\PathSp{[t_1,t_2]})$). For a prescribed terminal point use \eqref{eq:fdd-bridge}.
The event $\{X_{t_2}=c,\ t_2<\tau^G_{t_1}\}$ has probability zero by \eqref{eq:killed}.
\item \emph{Boundary endpoint case} ($a\in\partial G(t_1)$ or $c\in\partial G(t_2)$).
For an endpoint $a$ on the boundary, we fix a sequence $a_n\to a$ in $G(t_1)$, which we call
an \emph{approach sequence} (similarly, $c_n\in G(t_2)$ with $c_n\to c$ for $c$).
For smooth outer domains we use $a_n=a+u_n\nin(t_1,a)$ ($u_n\downarrow0$) along the inward
unit normal $\nin$ (Definition~\ref{def:normal}). Interior endpoints are kept fixed, and we
define
\[
 Q^{a,e}_{[t_1,t_2]}\ =\ \text{weak limit}\ \lim_{n\to\infty}Q^{a_n,e_n}_{[t_1,t_2]}
\]
whenever the weak limit exists along the specified approach sequence. Independence of the approach sequence is a separate property; unless it is established or assumed, the sequence is part of the endpoint specification.
If $e=\star$, then $e_n=\star$ for all $n$.
\end{enumerate}
A continuous process with law $Q^{a,e}_{[t_1,t_2]}$ is denoted by $X^{a,(G)}_{[t_1,t_2]}$
(\emph{conditioned general diffusion process}) if $e=\star$, and by $X^{a,c,(G)}_{[t_1,t_2]}$
(\emph{conditioned general diffusion bridge}) if $e=c$. We also write both as
$X^{a,e,(G)}_{[t_1,t_2]}$ ($X^{a,\star,(G)}_{[t_1,t_2]}=X^{a,(G)}_{[t_1,t_2]}$).
For an interior initial point, $X_{t_1}=a$, and if an interior terminal point is specified,
then $X_{t_2}=c$. For a free terminal point with an interior initial point,
$X_{t_2}\in G(t_2)$ because of the restriction to the survival event.
For weak limits to boundary endpoints, the values at the specified endpoints are preserved by
the continuity of the evaluation at the endpoints, and a free terminal point belongs to
$\overline{G(t_2)}$. The endpoint conditions alone do not imply survival at interior times.

\end{defn}

\begin{assumption}[Existence of conditioned path laws]\label{as:law}
In addition to Assumption~\ref{as:weak}, we assume the following.
\begin{enumerate}[label=(\roman*)]
\item In the interior case, $0<\mathcal Z^{a,e}_{[t_1,t_2]}<\infty$ for the pairs $(a,e)$
used, there exists a probability measure on $\PathSp{[t_1,t_2]}$ whose finite-dimensional
distributions are given by \eqref{eq:fdd-free} or \eqref{eq:fdd-bridge}, and, under this law,
$X_{t_1}=a$ and, if $e=c$, also $X_{t_2}=c$ hold almost surely.
The killed kernel used is a version consistent with the composition rule in
Definition~\ref{def:kernel}.
\item In the boundary endpoint case, $Q^{a_n,e_n}_{[t_1,t_2]}$ converges weakly on
$\PathSp{[t_1,t_2]}$ along the fixed approach sequence.
\end{enumerate}

In (ii), weak convergence means
\[
 \lim_{n\to\infty}\mathbb{E}_{Q^{a_n,e_n}_{[t_1,t_2]}}[\phi]
 =\mathbb{E}_{Q^{a,e}_{[t_1,t_2]}}[\phi],
 \quad \phi\in C_b(\PathSp{[t_1,t_2]};\mathbb R).
\]
\end{assumption}

\begin{assumption}[Existence of interior bridges and continuity in the endpoints]\label{as:bridge-cont}
Weak continuity here means convergence as in Definition~\ref{def:weak400} along every sequence converging to an interior pair of endpoints.
In addition to Assumption~\ref{as:weak}, for all $0<s<u<T$ and $(x,y)\in G(s)\times G(u)$,
Assumption~\ref{as:law}(i) holds for the interval $[s,u]$ and the pair $(x,y)$ of interior
endpoints, and the map
\[
 G(s)\times G(u)\ni(x,y)\longmapsto Q^{x,y}_{[s,u]}
\]
is weakly continuous; that is, if $(x_m,y_m)\to(x,y)$ in $G(s)\times G(u)$, then
$\mathbb{E}_{Q^{x_m,y_m}_{[s,u]}}[\Phi]\to \mathbb{E}_{Q^{x,y}_{[s,u]}}[\Phi]$ for all
$\Phi\in C_b(\PathSp{[s,u]};\mathbb R)$.

Equivalently, for $\phi\in C_b(\PathSp{[s,u]};\mathbb R)$,
\[
 G(s)\times G(u)\ni(x,y)\longmapsto \mathbb{E}_{Q^{x,y}_{[s,u]}}[\phi]
 \ \text{is continuous}.
\]
\end{assumption}

\noindent Assumption~\ref{as:bridge-cont} requires that a conditioned diffusion bridge
connecting two points in the interior of the outer domain changes only slightly as a law when
the endpoints are moved slightly. This is a property of the interior alone and is unrelated to
the treatment of boundary endpoints.

\begin{rem}[Interior endpoints and Markovian bridges]\label{lit:interior}
Assumption~\ref{as:weak} concerns the physical law $P_{s,x}$. To see what is added by Assumptions~\ref{as:law}(i) and~\ref{as:bridge-cont}, consider a fixed domain $G(t)=D$ and a time-homogeneous diffusion killed on leaving $D$. For $x\in D$, a free terminal point only requires conditioning on survival of positive probability. For $s<r<u$ the Markov property gives
\[
 Q^{x,\star}_{[s,u]}(X_r\in dz)
 =\frac{\kG(s,x;r,z)\int_D\kG(r,z;u,y)\,dy}
 {\int_D\kG(s,x;u,y)\,dy}\,dz,\qquad z\in D .
\]
For a prescribed $y\in D$ with $0<\kG(s,x;u,y)<\infty$, the corresponding bridge formula is
\[
 Q^{x,y}_{[s,u]}(X_r\in dz)
 =\frac{\kG(s,x;r,z)\kG(r,z;u,y)}{\kG(s,x;u,y)}\,dz .
\]
The second identity follows directly from the bridge hypothesis and the pointwise composition rule. It has the form of the Markovian bridge construction of Fitzsimmons, Pitman and Yor~\cite[Proposition 1]{FPY93}, whose setting also includes duality and density hypotheses and, for their presentation, infinite lifetimes. We do not apply that proposition directly to a killed process. Iterating the bridge transition rule gives \eqref{eq:fdd-bridge}. In particular, the pointwise choice in \eqref{eq:CK} matters when $y$ is specified.

For a Feller family on a locally compact space with a countable base and transition densities relative to a sigma-finite measure, Chaumont and Uribe Bravo~\cite[Theorem 1 and Corollary 1]{CU11} construct bridges and establish joint weak continuity at endpoints with positive finite density under joint continuity of the transition densities at positive times and the pointwise composition rule (their (H1$''$) and (H2)). If the killed family satisfies the corresponding Feller and density hypotheses with the cemetery state included as needed, and the limiting bridge is supported on continuous physical paths, their conclusion at fixed times reads
\[
 (x_n,y_n)\to(x,y)\quad\Longrightarrow\quad
 Q^{x_n,y_n}_{[s,u]}\Rightarrow Q^{x,y}_{[s,u]}
 \quad\text{on }\PathSp{[s,u]}=C([s,u];\mathbb R^d)
\]
wherever the densities in the denominators are positive. At continuous limiting paths Skorokhod convergence on a fixed interval implies uniform convergence. Assumption~\ref{as:bridge-cont} asks for this continuity on $G(s)\times G(u)$ also for time-dependent data. It does not impose a Feller condition on every physical diffusion in this paper.
\end{rem}

\begin{rem}[Classes of coefficients and outer domains mainly treated in this paper]\label{rem:classes}
We list the classes to which the results of this paper apply, as pairs of coefficients and
outer domains.
\begin{center}\small\setlength{\tabcolsep}{4pt}
\begin{tabular}{|l|P{.33\linewidth}|P{.24\linewidth}|P{.2\linewidth}|}\hline
 & Coefficients $b(t,x),\sigma(t,x)$ & Outer domain $G(t)$ & Used in\\\hline
(C1) & any path law, including those in Assumption~\ref{as:law} & relatively open space-time domain & Theorem~\ref{thm:distribution}\\
(C2) & $C^\infty$ near the closed tube, bounded derivatives, uniformly elliptic & smooth moving outer domain & Theorem~\ref{thm:onecontact}(I)\\
(C3) & as in (C2), $(\sigma\sigma^{\mathsf T})$ independent of $x$, $b=(\sigma\sigma^{\mathsf T})\nabla_x\mathcal U_b$ & smooth moving outer domain & Theorem~\ref{thm:onecontact}(II)\\
(C4) & $d=1$ ($d_{\mathrm W}$ arbitrary), $(\sigma\sigma^{\mathsf T})>0$, $C^{1,2}$ Lamperti coordinate near the band & two curves of class $W^{1,p}$ ($p>2$) & Theorem~\ref{thm:onecontact}(III)\\
(C4a) & smooth bounded coefficients, bounded derivatives, uniform ellipticity & mixed boundary patches & Theorem~\ref{thm:onecontact}(IV)\\
(C5) & Black--Scholes, positive Heston, shifted SABR & two curves for the log-price & Section~\ref{sec:greeks}\\\hline
\end{tabular}
\end{center}
The precise conditions in (C2)--(C4) are given in Assumptions~\ref{as:smooth},
\ref{as:gradient} and~\ref{as:scalar}. In (C1), no regularity of the boundary of the outer
domain is imposed. For (C4a), see \eqref{eq:inner344} and Theorems~\ref{thm:mixed343} and~\ref{thm:pin345}. In (C4a) the directions have compact support in $(0,T)$ in the time variable.
\end{rem}

For a probability measure $\mu$ on the path space $\PathSp{[0,T]}$, we state
identities (infinite-dimensional integration-by-parts formulae) that express the expectation
$\mathbb{E}_\mu[D_{\mathsf V_1}\cdots D_{\mathsf V_m}F]$ of path derivatives of a test functional
$F:\PathSp{[0,T]}\to\mathbb R$ by integrals of the values of $F$.
The proofs are given in Section~\ref{sec:ibpf-proofs}. Throughout this section we fix an outer
domain $\mathcal D_G$ (Definition~\ref{def:domain}), and the conditioned path laws are those of
Definition~\ref{def:conditioned}:
\[
 Q^{a,e}_{[0,T]}=\mathcal L\bigl(X^{a,e,(G)}_{[0,T]}\bigr)\qquad\bigl(a\in\overline{G(0)},\ e\in\{\star\}\cup\overline{G(T)}\bigr).
\]
The distribution-type formula in Subsection~\ref{subsec:distribution} holds not only for
$Q^{a,e}_{[0,T]}$ but for any probability measure $\mu$, and imposes no regularity on the
boundary of the outer domain. The one-contact-type formula in
Subsection~\ref{subsec:onecontact} decomposes the same quantity into the expectation of the
product with an interior weight and an integral over paths touching the boundary exactly once.

\begin{defn}[Directions preserving the endpoints]\label{def:endpoint-preserving}
A direction field $\mathsf V$ is said to \emph{preserve the initial point} if
$\mathsf V(0,a)=0$ and $\phi^v_{\mathsf V,0}(a)=a$ ($v\in\mathbb R$), and to \emph{preserve
the terminal point $c$} if $\phi^v_{\mathsf V,T}(c)=c$ ($v\in\mathbb R$).
For deterministic directions these are equivalent to $h(0)=0$ and $h(T)=0$, respectively.
If $\mu=Q^{a,e}_{[0,T]}$, then the deformation $\Phi^v_{\mathsf V}$ by a direction preserving
the initial point (and, if $e=c$, also the terminal point) does not change the prescribed endpoints of
$\mu$-almost every path.
\end{defn}

\begin{defn}[Distributional derivatives, centering and independent copies]\label{def:distribution}
For a probability measure $\mu$ on $\PathSp{[0,T]}$ and a direction field $\mathsf V$, the
\emph{distributional derivative} $\mathfrak d_{\mathsf V}\mu$ of $\mu$ is defined by its
action on test functionals:
\[
 \langle\mathfrak d_{\mathsf V}\mu,F\rangle=-\mathbb{E}_\mu[D_{\mathsf V}F]\qquad(F\in C^1_b(\PathSp{[0,T]};\mathbb R)).
\]
For fields of order $m$ in Definition~\ref{def:direction} and
$F\in C_b^m(C([0,T];\mathbb R^d);\mathbb R)$, put
\[
 \langle\mathfrak d_{\mathsf V_m}\cdots\mathfrak d_{\mathsf V_1}\mu,F\rangle
 =(-1)^m\mathbb{E}_\mu[D_{\mathsf V_1}\cdots D_{\mathsf V_m}F].
\]
This agrees with $\langle\nu',f\rangle=-\int_{\mathbb R} f'(x)\,\nu(dx)$ on the real line.
A finite signed measure $\nu$ represents $\mathfrak d_{\mathsf V}\mu$ if
$\langle\mathfrak d_{\mathsf V}\mu,F\rangle=\int_{\PathSp{[0,T]}}F(w)\,\nu(dw)$
for every bounded $C_b^1$ test above.
For the unit mass $\delta_0$ at the zero path and $h(t)=e_1$, the first coordinate vector,
no such measure exists. Indeed,
\[
 F_n(w)=\sin(nw_1(0)),\qquad \|F_n\|_\infty\le1,\qquad
 \langle\mathfrak d_h\delta_0,F_n\rangle=-n\qquad(n\in\mathbb N).
\]
The \emph{centering} of a finite signed measure $M$ with respect to $\mu$ is
\[
 \Cent_\mu M=M-M(\PathSp{[0,T]})\,\mu,\qquad (\Cent_\mu M)(\PathSp{[0,T]})=0.
\]
Two random variables $Y,\widetilde Y$ on a probability space are called \emph{independent
copies} of $\mu$ if $\mathcal L(Y,\widetilde Y)=\mu\otimes\mu$.
For real-valued measurable functionals $\Psi_1,\Psi_2$, we write
\begin{equation}\label{eq:Kpair}
 \Kpair[\Psi_1,\Psi_2](w,\widetilde w)=\tfrac12\bigl(\Psi_1(w)-\Psi_1(\widetilde w)\bigr)\bigl(\Psi_2(w)-\Psi_2(\widetilde w)\bigr).
\end{equation}
If $\Psi_1,\Psi_2,\Psi_1\Psi_2$ are $\mu$-integrable, then
$\E[\Kpair[\Psi_1,\Psi_2](Y,\widetilde Y)]=\mathbb{E}_\mu[\Psi_1\Psi_2]-\mathbb{E}_\mu[\Psi_1]\mathbb{E}_\mu[\Psi_2]$
(Lemma~\ref{lem:center}).
\end{defn}

\noindent The law for boundary endpoints (Definition~\ref{def:conditioned}(ii)) was defined as
a weak limit along approach sequences. The next proposition gives a necessary and sufficient
condition for this weak limit to exist and to be concentrated in the interior of the outer
domain at each interior time, splitting it into a condition on the position distributions at
interior times and a condition on the motion of paths near the end times.

\begin{prop}[Necessary and sufficient condition for weak limits at boundary endpoints and survival at interior times]\label{prop:law-NS}
Impose Assumption~\ref{as:bridge-cont}, which includes Assumption~\ref{as:weak}.
Consider a pair $(a,e)$ of endpoints at least one of which lies on the boundary
($a\in\partial G(0)$ or $e=c\in\partial G(T)$). This consists of the following three cases:
\emph{Case 1}, a conditioned general diffusion process with the initial point on the boundary
and a free terminal point ($a\in\partial G(0)$, $e=\star$; $e_n=\star$ for all $n$);
\emph{Case 2}, a conditioned general diffusion bridge with the initial point on the boundary
and an interior terminal point ($a\in\partial G(0)$, $e=c\in G(T)$; $c_n=c$); \emph{Case 3}, a
conditioned general diffusion bridge with the terminal point on the boundary
($e=c\in\partial G(T)$; the initial point $a$ may be interior or on the boundary).
In each case, fix the pair $(a,e)$ and the pairs $(a_n,e_n)$ of interior endpoints formed from
the approach sequences in Definition~\ref{def:conditioned}(ii), and assume that
Assumption~\ref{as:law}(i) holds for $(a_n,e_n)$ for each $n$.
Let $Q_n=Q^{a_n,e_n}_{[0,T]}$, and, for $0<s<u<T$, write the law of $(X_s,X_u)$ under $Q_n$ as
\[
 \pi^{s,u}_n(B)=Q_n\bigl((X_s,X_u)\in B\bigr)\qquad\bigl(B\in\mathcal B(\mathbb R^d\times\mathbb R^d)\bigr)
\]
(this is the two-time case of \eqref{eq:fdd-free} and \eqref{eq:fdd-bridge}, and it has a
density on $G(s)\times G(u)$). Then the following (1) is equivalent to ``(A) and (B)''.
\begin{enumerate}[label=(\arabic*)]
\item $Q_n$ converges weakly to some probability measure $Q$ on $\PathSp{[0,T]}$, and
$Q(X_t\in G(t))=1$ ($0<t<T$).
\end{enumerate}
\begin{enumerate}[label=(\Alph*)]
\item \emph{Convergence of the position distributions in the middle}: for each $0<s<u<T$,
$\pi^{s,u}_n$ converges weakly to a probability measure $\pi^{s,u}$, and
$\pi^{s,u}(G(s)\times G(u))=1$.
\item \emph{Uniform continuity at the end times}: for each $\epsilon>0$,
\[
 \lim_{\delta\downarrow0}\limsup_{n\to\infty}Q_n\Bigl(\sup_{0\le t\le\delta}|X_t-X_0|+\sup_{T-\delta\le t\le T}|X_t-X_T|>\epsilon\Bigr)=0 .
\]
\end{enumerate}
Moreover, if (1) holds, then for $0<s<t_1<\cdots<t_k<u<T$ and bounded continuous
$f_j:\mathbb R^d\to\mathbb R$,
\begin{equation}\label{eq:law-NS-fdd}
 \mathbb{E}_Q\Bigl[\prod_{j=1}^kf_j(X_{t_j})\Bigr]=\int_{G(s)\times G(u)}\mathbb{E}_{Q^{x,y}_{[s,u]}}\Bigl[\prod_{j=1}^kf_j(X_{t_j})\Bigr]\,\pi^{s,u}(dx\,dy).
\end{equation}
In this case, $Q\bigl(X_t\in G(t)\ \text{for all }0<t<T\bigr)=1$ also holds.
The proof is given in Subsection~\ref{subsec:proof-dist}.
\end{prop}

\begin{rem}[Meaning of the conditions in Proposition~\ref{prop:law-NS}]\label{rem:law-NS}
Under Assumption~\ref{as:bridge-cont}, (A) and (B) together are equivalent to the existence of
the weak limit along the given sequence combined with interiority at each interior time.
Since one cannot take an uncountable union of null sets at the individual times, we use the
mixture representation by the bridges in the middle for survival at all interior times.
Condition (A) means that \emph{the positions at interior times converge in distribution
without escaping to the boundary}, and (B) means that \emph{paths do not move abruptly near
the endpoints}. Analytically, the density of $\pi^{s,u}_n$ is written as a product of killed
kernels $\kG$ by the two-time case of \eqref{eq:fdd-free} and \eqref{eq:fdd-bridge}; hence (A)
can be verified from the behavior of the killed kernel near the endpoints (convergence of
ratios of killed kernels as the endpoints approach the boundary), and (B) from uniform
estimates of fourth moments of increments of paths. For smooth moving outer domains, these two
conditions are verified from estimates of the killed kernel in
Subsection~\ref{subsec:lem-contact}. The criterion concerns the chosen approach sequence.
Independence of the sequence requires comparing the limits.
\end{rem}

\subsection{Distribution-type infinite-dimensional integration-by-parts formula}\label{subsec:distribution}

Theorem~\ref{thm:distribution} requires no regularity of the boundary or of the diffusion coefficients.
Proposition~\ref{prop:flow} imposes additional hypotheses to express the difference by a change of law.
On a fixed probability measure $\mu$, we consider
signed sums of the values of a test functional whose argument is shifted by $\pm\epsilon$
along direction fields.

\begin{defn}[Symmetric difference quotients]\label{def:symdiff}
Let $m\in\mathbb N$ and $\mathcal S_m=\{-1,+1\}^m$, and assign
$\pi(\boldsymbol s)=s_1s_2\cdots s_m$ to $\boldsymbol s=(s_1,\ldots,s_m)\in\mathcal S_m$.
For a probability measure $\mu$ on $\PathSp{[0,T]}$, direction fields
$\boldsymbol{\mathsf V}=(\mathsf V_1,\ldots,\mathsf V_m)$ of order $m$,
$F\in B_b(\PathSp{[0,T]};\mathbb R)$ and $\epsilon>0$, we set
\begin{equation}\label{eq:symdiff}
 \Delta^{\mathrm{sym}}_{\epsilon,\boldsymbol{\mathsf V}}[\mu;F]
 =\frac{1}{(2\epsilon)^m}\sum_{\boldsymbol s\in\mathcal S_m}\pi(\boldsymbol s)\,\mathbb{E}_\mu\bigl[F\circ\Phi_{\epsilon\boldsymbol s}\bigr]
 =\frac{1}{(2\epsilon)^m}\sum_{\boldsymbol s\in\mathcal S_m}\pi(\boldsymbol s)\int_{\PathSp{[0,T]}}F(\Phi_{\epsilon\boldsymbol s}w)\,\mu(dw).
\end{equation}
Since $\sum_{\boldsymbol s\in\mathcal S_m}\pi(\boldsymbol s)=0$ for $m\ge1$, the value does
not change if a constant independent of $\boldsymbol s$ (for example, $\mathbb{E}_\mu[F]$) is
subtracted from each term of \eqref{eq:symdiff}. That is, centering the image measures
$(\Phi_{\epsilon\boldsymbol s})_\#\mu$ by $\Cent_\mu$, we can also write
\[
 \Delta^{\mathrm{sym}}_{\epsilon,\boldsymbol{\mathsf V}}[\mu;F]
 =\frac{1}{(2\epsilon)^m}\sum_{\boldsymbol s\in\mathcal S_m}\pi(\boldsymbol s)
 \int_{C([0,T];\mathbb R^d)} F(w)\,
 \bigl[\Cent_\mu((\Phi_{\epsilon\boldsymbol s})_\#\mu)\bigr](dw).
\]
Similarly, terms independent of the $j$th component $s_j$ cancel in the sum over $s_j=\pm1$.
\end{defn}

\begin{thm}[Distribution-type infinite-dimensional integration-by-parts formula]\label{thm:distribution}
Use the symmetric differences of Definition~\ref{def:symdiff}.
Let $m\in\mathbb N$, $F\in C^m_b(C([0,T];\mathbb R^d);\mathbb R)$, and let
$\boldsymbol{\mathsf V}=(\mathsf V_1,\ldots,\mathsf V_m)$ be direction fields of order $m$
(Definition~\ref{def:direction}).
\begin{enumerate}[label=(\roman*)]
\item For every probability measure $\mu$ on $C([0,T];\mathbb R^d)$,
\begin{align}
 \mathbb{E}_\mu\bigl[D_{\mathsf V_1}\cdots D_{\mathsf V_m}F\bigr]
 &=(-1)^m\bigl\langle\mathfrak d_{\mathsf V_m}\cdots\mathfrak d_{\mathsf V_1}\mu,F\bigr\rangle
 =\lim_{\epsilon\downarrow0}\Delta^{\mathrm{sym}}_{\epsilon,\boldsymbol{\mathsf V}}[\mu;F]\notag\\
 &=\lim_{\epsilon\downarrow0}\frac{1}{(2\epsilon)^m}\sum_{\boldsymbol s\in\mathcal S_m}\pi(\boldsymbol s)\,
 \E\bigl[F(\Phi_{\epsilon\boldsymbol s}Y)-F(\widetilde Y)\bigr],\label{eq:distribution}
\end{align}
where $(Y,\widetilde Y)$ are independent copies of $\mu$.
\item In particular, under Assumption~\ref{as:law}, one can take $\mu=Q^{a,e}_{[0,T]}$ (with
interior or boundary endpoints, and with a free or specified terminal point).
If each $\mathsf V_i$ preserves the initial point and, when $e=c$, also the terminal point,
then each $\Phi_{\epsilon\boldsymbol s}Y$ in \eqref{eq:distribution} has the same prescribed endpoints as
$Y$.
\item For a sequence of probability measures $\mu_n\Rightarrow\mu$ (for example, the law
$Q^{a,e}_{[0,T]}$ for boundary endpoints and the laws $Q^{a_n,e_n}_{[0,T]}$ along approach
sequences) and $\epsilon_n\downarrow0$, we have
$\lim_{n\to\infty}\Delta^{\mathrm{sym}}_{\epsilon_n,\boldsymbol{\mathsf V}}[\mu_n;F]=\mathbb{E}_\mu[D_{\mathsf V_1}\cdots D_{\mathsf V_m}F]$.
\end{enumerate}
\end{thm}

\noindent The next proposition shows that, for direction fields preserving the local
covariance, derivatives of test functionals can be transferred to derivatives of probability
densities and differences of the boundary of the survival event.
When all the direction fields preserve the survival event, the boundary differences vanish.

\begin{defn}[Preservation of the local covariance]\label{def:CP}
A direction field $\mathsf V$ of class $C^1$ is said to \emph{preserve the local covariance}
on a set $\mathcal N\subset[0,T]\times\mathbb R^d$ if
\begin{equation}\label{eq:CP}
 \sum_{l=1}^d\mathsf V^l(t,x)\,\partial_{x_l}(\sigma\sigma^{\mathsf T})_{jk}(t,x)
 =\sum_{l=1}^d\Bigl(\partial_{x_l}\mathsf V^j(t,x)\,(\sigma\sigma^{\mathsf T})_{lk}(t,x)+(\sigma\sigma^{\mathsf T})_{jl}(t,x)\,\partial_{x_l}\mathsf V^k(t,x)\Bigr)
\end{equation}
for $(t,x)\in\mathcal N$ and $1\le j,k\le d$. In matrix form,
$(\mathsf V\cdot\nabla_x)(\sigma\sigma^{\mathsf T})=(D_x\mathsf V)(\sigma\sigma^{\mathsf T})+(\sigma\sigma^{\mathsf T})(D_x\mathsf V)^{\mathsf T}$.
Whenever $(t,\phi^u_{\mathsf V,t}(x))\in\mathcal N$ for every $u$ between $0$ and $v$, integration along the flow gives
$D_x\phi^v_{\mathsf V,t}(x)\,(\sigma\sigma^{\mathsf T})(t,x)\,D_x\phi^v_{\mathsf V,t}(x)^{\mathsf T}=(\sigma\sigma^{\mathsf T})(t,\phi^v_{\mathsf V,t}(x))$,
so that the local covariance of the deformed path coincides with $(\sigma\sigma^{\mathsf T})$ at the deformed position.
For example, if $(\sigma\sigma^{\mathsf T})(t,x)=(\sigma\sigma^{\mathsf T})(t)$, then the deterministic direction $\mathsf V(t,x)=h(t)$
satisfies \eqref{eq:CP}. For $d=1$, \eqref{eq:CP} reads
$\mathsf V\,\partial_x(\sigma\sigma^{\mathsf T})=2(\sigma\sigma^{\mathsf T})\,\partial_x\mathsf V$, and if $(\sigma\sigma^{\mathsf T})>0$, then
$\mathsf V(t,x)=[(\sigma\sigma^{\mathsf T})(t,x)]^{1/2}h(t)$ satisfies it (if $d_{\mathrm W}=1$ and $\sigma>0$, then
$(\sigma\sigma^{\mathsf T})^{1/2}=\sigma$). The \emph{time support} of a direction field is
$\operatorname{supp}_t\mathsf V=\overline{\{t\in[0,T]:\ \mathsf V(t,x)\ne0\ \text{for some }x\}}$.
\end{defn}

\begin{prop}[Boundary differences for covariance-preserving flows]\label{prop:flow}
Take an interior point $a\in G(0)$, and let $Q_0$ be the physical law $P_{0,a}$ or the law of
the free bridge to an interior point $c\in G(T)$ (the bridge of $P_{0,a}$ normalized by
$\pfree(0,a;T,c)>0$). Let $Q_0(K(G))>0$ be the survival probability,
and let $Q=\mathbf1_{K(G)}(X)Q_0/Q_0(K(G))$. Assume that $b$ and $(\sigma\sigma^{\mathsf T})$ are $C^\infty$ on
$[0,T]\times\mathbb R^d$ with all derivatives bounded, and that $(\sigma\sigma^{\mathsf T})$ is uniformly elliptic on
$[0,T]\times\mathbb R^d$. Assume that the direction fields $\mathsf V_1,\ldots,\mathsf V_m$
are $C^\infty$ with bounded derivatives, their time supports are contained in a compact subset
of $(0,T)$, and they preserve the local covariance on $[0,T]\times\mathbb R^d$.
For $y=\phi^{\boldsymbol v}_t(x)$
($\phi^{\boldsymbol v}_t=\phi^{v_m}_{\mathsf V_m,t}\circ\cdots\circ\phi^{v_1}_{\mathsf V_1,t}$),
set $d_{\boldsymbol v}(t,y)=((\partial_t+L_t)\phi^{\boldsymbol v}_t)(x)-b(t,y)$, and let
\begin{equation}\label{eq:flowdensity}
 \begin{aligned}
 \log\rho_{\boldsymbol v}&=\int_0^T d_{\boldsymbol v}(t,X_t)^{\mathsf T}[(\sigma\sigma^{\mathsf T})(t,X_t)]^{-1}\bigl(dX_t-b(t,X_t)\,dt\bigr)
 -\frac12\int_0^T\bigl(d_{\boldsymbol v}^{\mathsf T}(\sigma\sigma^{\mathsf T})^{-1}d_{\boldsymbol v}\bigr)(t,X_t)\,dt,\\
 \mathcal W_m&=\partial_{v_1}\cdots\partial_{v_m}\rho_{\boldsymbol v}\big|_{\boldsymbol v=0}
 \end{aligned}
\end{equation}
(since $d_{\boldsymbol v}$ vanishes outside the time support, the integrals are taken only
over the time support, also in the case of bridges). Then, for
$F\in C^m_b(C([0,T];\mathbb R^d);\mathbb R)$,
\begin{equation}\label{eq:flowdiff}
\begin{aligned}
 &
 \mathbb{E}_Q\bigl[D_{\mathsf V_1}\cdots D_{\mathsf V_m}F\bigr]
 =\mathbb{E}_Q[F\,\mathcal W_m]\\
 &\quad+\lim_{\epsilon\downarrow0}\frac{1}{Q_0(K(G))\,(2\epsilon)^m}\sum_{\boldsymbol s\in\mathcal S_m}\pi(\boldsymbol s)\\
 &\qquad\qquad\times
 \mathbb{E}_{Q_0}\bigl[F\,\rho_{\epsilon\boldsymbol s}\,(\mathbf1_{\Phi_{\epsilon\boldsymbol s}K(G)}(X)-\mathbf1_{K(G)}(X))\bigr].
\end{aligned}
\end{equation}
Here $\Phi_{\boldsymbol v}K(G)=\{\Phi_{\boldsymbol v}w:w\in K(G)\}$ and
$\mathbf 1_{\Phi_{\boldsymbol v}K(G)}(w)=\mathbf1_{K(G)}(\Phi_{\boldsymbol v}^{-1}w)$.
In particular, if all the $\Phi^v_{\mathsf V_i}$ map $K(G)$ into $K(G)$, then the second term on the
right-hand side vanishes for each $\epsilon$.

In particular, the ellipticity condition and the covariance condition are
\[
 \inf_{t\in[0,T],\,x\in\mathbb R^d,\,|\xi|=1}\xi^\top (\sigma\sigma^{\mathsf T})(t,x)\xi>0
 \qquad \eqref{eq:CP}.
\]
\end{prop}

\subsection{One-contact-type infinite-dimensional integration-by-parts formula}\label{subsec:onecontact}

In this subsection, we rewrite $\mathbb{E}_\mu[D_{\mathsf V_1}\cdots D_{\mathsf V_m}F]$
($\mu=Q^{a,e}_{[0,T]}$) of Subsection~\ref{subsec:distribution} as the sum of the expectation
of the product with an interior weight $\Pw_m$ and a term obtained by integrating, with
respect to $(r,z)$, the expectation over paths touching the boundary exactly once at a
boundary point $z\in\partial G(r)$ at time $r$. We first prepare the notation needed to state
the conclusion in a form common to the four cases.

\begin{defn}[Entrance factor, exit factor and connection mass]\label{def:factors}
For a pair $(a,e)$ of endpoints, the functions of $0<t<T$ and $x\in G(t)$ given by
\[
 \rhoF a(t,x)=\begin{cases}
 \kG(0,a;t,x),&a\in G(0),\\[2pt]
 \partial^{(1)}_{\mathbf n_{\mathrm{in}}}\kG(0,a;t,x)=\displaystyle\lim_{u\downarrow0}\frac{\kG(0,a+u\nin(0,a);t,x)}{u},&a\in\partial G(0),
 \end{cases}
\]
\[
 \rhoB e(t,x)=\begin{cases}
 \displaystyle\int_{G(T)}\kG(t,x;T,y)\,dy,&e=\star,\\[4pt]
 \kG(t,x;T,c),&e=c\in G(T),\\[2pt]
 \partial^{(2)}_{\mathbf n_{\mathrm{in}}}\kG(t,x;T,c)=\displaystyle\lim_{u\downarrow0}\frac{\kG(t,x;T,c+u\nin(T,c))}{u},&e=c\in\partial G(T)
 \end{cases}
\]
are called the \emph{entrance factor} and the \emph{exit factor}, respectively (in the
boundary cases, they are defined when the inward normal is determined and the above limits
exist). For an interior initial point, $\rhoF a(t,x)\,dx$ is the position distribution before
exit. For an interior specified terminal point, $\rhoB c(t,x)$ is the density at the terminal
point, and for a free terminal point, $\rhoB\star(t,x)$ is the survival probability.
For boundary endpoints, these factors are limits of kernels normalized by the distance.
The \emph{connection mass} is
\[
 \Zae=\int_{G(r)}\rhoF a(r,x)\,\rhoB e(r,x)\,dx\qquad(0<r<T).
\]
For interior endpoints, independence of $r$ follows from \eqref{eq:CK}.
For interior endpoints, $\Zae=\mathcal Z^{a,e}_{[0,T]}$ (Definition~\ref{def:conditioned}).
\end{defn}

\begin{assumption}[Kernel product representation]\label{as:kernelproduct}
For the pair $(a,e)$ of endpoints, $\rhoF a$ and $\rhoB e$ are nonnegative functions defined
for all $0<t<T$ and $x\in G(t)$ and satisfy
\[
 \rhoF a(t,y)=\int_{G(s)}\rhoF a(s,x)\,\kG(s,x;t,y)\,dx,\qquad
 \rhoB e(s,x)=\int_{G(t)}\kG(s,x;t,y)\,\rhoB e(t,y)\,dy
\]
for $0<s<t<T$, and $0<\Zae<\infty$. Moreover, for $0<s_1<\cdots<s_n<T$ and
$f_j\in B_b(G(s_j);\mathbb R)$,
\begin{multline}\label{eq:kernelproduct}
 \mathbb{E}_{Q^{a,e}_{[0,T]}}\Bigl[\prod_{j=1}^nf_j(X_{s_j})\Bigr]\\
 =\frac{1}{\Zae}\int_{G(s_1)\times\cdots\times G(s_n)}\rhoF a(s_1,x_1)\prod_{j=1}^{n-1}\kG(s_j,x_j;s_{j+1},x_{j+1})\,\rhoB e(s_n,x_n)\prod_{j=1}^nf_j(x_j)\,d\boldsymbol x,
\end{multline}
where we have written $d\boldsymbol x=dx_1\cdots dx_n$.
\end{assumption}
For boundary endpoints the two factor identities in Assumption~\ref{as:kernelproduct} imply independence of $r$. Indeed, for $0<s<t<T$, Tonelli's theorem gives the same value for $\Zae$ at $r=s$ and $r=t$, namely
\[\iint_{G(s)\times G(t)}\rhoF a(s,x)\kG(s,x;t,y)\rhoB e(t,y)\,dx\,dy .\]

\noindent For interior endpoints, under Assumption~\ref{as:law}, \eqref{eq:kernelproduct} is
precisely the finite-dimensional distribution in Definition~\ref{def:conditioned}.
By \eqref{eq:kernelproduct}, the joint density of $(X_s,X_u)$ for $0<s<u<T$ is
$\rhoF a(s,x)\kG(s,x;u,y)\rhoB e(u,y)/\Zae$.
For almost every $(x,y)$ under this density, conditioning on $(X_s,X_u)=(x,y)$ makes the three pieces
on $[0,s]$, $[s,u]$ and $[u,T]$ independent. The middle piece has the bridge law $Q^{x,y}_{[s,u]}$ in the sense of Lemma~\ref{lem:cut}(ii).

\begin{defn}[Laws of contact paths]\label{def:touch}
Use the concatenation of Definition~\ref{def:cat400} and the bounded Borel tests of Definition~\ref{def:functionspaces391}.
Let $(r,z)\in\latG$, and assume $\dnin\rhoF a(r,z)>0$ and $\dnin\rhoB e(r,z)>0$.
Suppose that the two continuous path laws specified below exist.

The left piece $Q^{a,z}_{[0,r]}$ is the probability measure on $\PathSp{[0,r]}$ satisfying
$X_r=z$ whose finite-dimensional distributions are given, for $0<s_1<\cdots<s_n<r$ and
$f_j\in B_b(G(s_j);\mathbb R)$, by
\begin{multline*}
 \mathbb{E}_{Q^{a,z}_{[0,r]}}\Bigl[\prod_{j=1}^nf_j(X_{s_j})\Bigr]\\
 =\frac{1}{\dnin\rhoF a(r,z)}\int_{\prod_{j=1}^nG(s_j)}\rhoF a(s_1,x_1)\prod_{j=1}^{n-1}\kG(s_j,x_j;s_{j+1},x_{j+1})\,\partial^{(2)}_{\mathbf n_{\mathrm{in}}}\kG(s_n,x_n;r,z)\\
 \times\prod_{j=1}^nf_j(x_j)\,dx_1\cdots dx_n,
\end{multline*}
and the right piece $Q^{z,e}_{[r,T]}$ is the probability measure on $\PathSp{[r,T]}$
satisfying $X_r=z$ whose finite-dimensional distributions are given, for $r<s_1<\cdots<s_n<T$ and $f_j\in B_b(G(s_j);\mathbb R)$,
by
\begin{multline*}
 \mathbb{E}_{Q^{z,e}_{[r,T]}}\Bigl[\prod_{j=1}^nf_j(X_{s_j})\Bigr]\\
 =\frac{1}{\dnin\rhoB e(r,z)}\int_{\prod_{j=1}^nG(s_j)}\partial^{(1)}_{\mathbf n_{\mathrm{in}}}\kG(r,z;s_1,x_1)\prod_{j=1}^{n-1}\kG(s_j,x_j;s_{j+1},x_{j+1})\,\rhoB e(s_n,x_n)\\
 \times\prod_{j=1}^nf_j(x_j)\,dx_1\cdots dx_n
\end{multline*}
(here $\dnin\rhoF a(r,z)$ and $\dnin\rhoB e(r,z)$ are the inward normal derivatives of
$x\mapsto\rhoF a(r,x)$ and $x\mapsto\rhoB e(r,x)$, respectively, and not derivatives moving
the endpoints $a,e$). The \emph{law of contact paths} is defined by
\[
 \Qtouch{a,e}_{r,z}=(\cat r)_\#\bigl(Q^{a,z}_{[0,r]}\otimes Q^{z,e}_{[r,T]}\bigr),\qquad
 \mathbb{E}_{\Qtouch{a,e}_{r,z}}[F]=\int_{\PathSp{[r,T]}}\!\!\int_{\PathSp{[0,r]}} F(w_-\cat r w_+)\,Q^{a,z}_{[0,r]}(dw_-)\,Q^{z,e}_{[r,T]}(dw_+).
\]
Under $\Qtouch{a,e}_{r,z}$, the path is at $z\in\partial G(r)$ at time $r$, and $X_t\in G(t)$ for
$t\in(0,r)\cup(r,T)$. The indices $a,e$ specify the initial and terminal data.
\end{defn}
To see why survival holds simultaneously at all the indicated times,
fix a closed interval $[s,u]$ strictly inside either piece.
Denote by $L(s,x)$ and $R(u,y)$ the first and last density factors in its displayed formula
and by $Z$ the normalizing denominator. Extend $R(u,\cdot)$ by zero outside $G(u)$.
For bounded Borel $F$ on $\PathSp{[s,u]}$ the expectation on this interval is
\[
 \frac{1}{Z}\int_{G(s)} L(s,x)\,
 \mathbb E_{P_{s,x}}\!\left[\mathbf1_{\Surv{[s,u]}{G}}(X|_{[s,u]})\,F(X|_{[s,u]})\,R(u,X_u)\right]dx .
\]
Indeed, for cylinder tests this is the killed Markov property. The two finite measures
therefore agree on the Borel sets by Definition~\ref{def:path}. The displayed measure
is carried by surviving paths. Exhaust each open piece by countably many such intervals.

Lemma~\ref{lem:smooth-sufficient}(vi) establishes existence in the smooth case.

\begin{defn}[Signed contact measure]\label{def:contact}
For a direction field $\mathsf V$, provided the displayed density is absolutely integrable, the finite signed measure on the lateral boundary $\latG$
\begin{equation}\label{eq:contact}
 \Lam_{\mathsf V}(dr,dz)=\frac{\bigl(\mathsf V(r,z)\cdot\nin(r,z)\bigr)\,(\nin^{\mathsf T}\sigma\sigma^{\mathsf T}\nin)(r,z)}{2\,\Zae}\,
 \dnin\rhoF a(r,z)\,\dnin\rhoB e(r,z)\,\mathcal H^{d-1}(dz)\,dr
\end{equation}
is called the \emph{signed contact measure}, and we write $\Lam_i=\Lam_{\mathsf V_i}$.
Here $\nin(r,z)^{\mathsf T}(\sigma\sigma^{\mathsf T})(r,z)\nin(r,z)$ is the instantaneous variance in the
normal direction. The sign is carried only by the inward normal component $\mathsf V\cdot\nin$
of the direction. For example, at the upper wall $z=g^+(r)$ of two curves in $d=1$, $\nin=-1$,
so that, for a deterministic direction with $h(r)>0$, $\Lam_h$ is negative on the upper wall
and positive on the lower wall.

In particular, whenever $\Lam_i$ is finite, a bounded Borel test $g$ satisfies
\[
 \left|\int_{\latG}g(r,y)\,\Lam_i(dr,dy)\right|
 \le \|g\|_{\infty;\latG}\|\Lam_i\|_{\mathrm{TV}} .
\]

\end{defn}

For a smooth moving domain and an interior starting point, one can read
\eqref{eq:contact} as an integral against the first exit distribution.
For $e=\star$ or $e\in G(T)$, under Assumption~\ref{as:smooth}(a),(b), Lemma~\ref{lem:flux262} gives
\begin{equation}\label{eq:split262}
 \Lam_{\mathsf V}(dr,dz)
 =\frac{(\mathsf V(r,z)\cdot\nin(r,z))\,\dnin\rhoB e(r,z)}{\Zae}
 \,P_{0,a}(\tau^G_0\in dr,X_{\tau^G_0}\in dz).
\end{equation}
Thus the exit distribution accounts for one normal derivative and the normal
variance factor. The remaining derivative describes the continuation after
contact. For a boundary start we retain the trace definition \eqref{eq:contact};
starting the original process on the wall would not give this interpretation.

\begin{defn}[Change of drift, score and recursive weights]\label{def:score}
For a direction field $\mathsf V$ of class $C^1$ in time and $C^2$ in space, assume that the coefficients and the direction are sufficiently regular for the following expressions, in particular that $(\sigma\sigma^{\mathsf T})(t,x)$ is invertible and $\alpha_{\mathsf V}(t,\cdot)$ defined below is continuously differentiable. Set
\begin{align}
 \dbV_{\mathsf V}(t,x)&=(\partial_t+L_t)\mathsf V(t,x)-\bigl(\mathsf V(t,x)\cdot\nabla_x\bigr)b(t,x)\in\mathbb R^d,\notag\\
 \alpha_{\mathsf V}(t,x)&=[(\sigma\sigma^{\mathsf T})(t,x)]^{-1}\dbV_{\mathsf V}(t,x)\in\mathbb R^d,\label{eq:alpha}\\
 \alpha^0_{\mathsf V}(t,x)&=-b(t,x)\cdot\alpha_{\mathsf V}(t,x)-\frac12\sum_{k,l=1}^d(\sigma\sigma^{\mathsf T})_{kl}(t,x)\,\partial_{x_k}(\alpha_{\mathsf V})_l(t,x)\in\mathbb R\notag
\end{align}
($(\sigma\sigma^{\mathsf T})^{-1}$ is defined under uniform ellipticity). Here $\dbV_{\mathsf V}$ is the first-order
change of the drift when paths are deformed by the flow $\Phi^v_{\mathsf V}$, and
$\alpha_{\mathsf V}$ is paired with the martingale part of the state process. For the physical diffusion in \eqref{eq:physSDE}, the corresponding Brownian integrand is
\[
 \begin{aligned}
 u_{\mathsf V}^{\rm W}(t,x)&=\sigma(t,x)^{\mathsf T}\alpha_{\mathsf V}(t,x)\in\mathbb R^{d_{\mathrm W}},\\
 \sigma(t,x)u_{\mathsf V}^{\rm W}(t,x)&=(\sigma\sigma^{\mathsf T})(t,x)\alpha_{\mathsf V}(t,x)=\dbV_{\mathsf V}(t,x).
 \end{aligned}
\]
Indeed $dX_t-b(t,X_t)\,dt=\sigma(t,X_t)\,dW_t$. This identification concerns the physical diffusion before conditioning.

The \emph{score} of $\mathsf V$ is
\begin{equation}\label{eq:score}
 S_{\mathsf V}(w)=\int_0^T\alpha_{\mathsf V}(t,w(t))\circ dw(t)+\int_0^T\alpha^0_{\mathsf V}(t,w(t))\,dt.
\end{equation}
For the Stratonovich line integral $\int_0^T\alpha(t,w(t))\circ dw(t)$, we take a Borel version, common under
$Q^{a,e}_{[0,T]}$ and under the contact measures $|\Lam_i|(dr,dz)\,\Qtouch{a,e}_{r,z}(dw)$
corresponding to the directions, as the limit of the symmetric sums \eqref{eq:strat} along a
fixed sequence of deterministic partitions. Existence will be proved under each set of hypotheses.
For a sequence $\mathsf V_1,\ldots,\mathsf V_m$ of direction
fields, let $S_i=S_{\mathsf V_i}$, and define the \emph{recursive weights} by
\begin{equation}\label{eq:weights}
 \Pw_0=1,\qquad \Pw_j=S_j\,\Pw_{j-1}-D_{\mathsf V_j}\Pw_{j-1}\quad(1\le j\le m).
\end{equation}
For example, $\Pw_1=S_1$ and $\Pw_2=S_2S_1-D_{\mathsf V_2}S_1$.
\end{defn}

The following three assumptions are used in (I), (II) and (III) of
Theorem~\ref{thm:onecontact}, respectively. Immediately after Assumption (I), we state, as a
remark, the relationship between its condition (c) and conditions (a), (b).

\begin{assumption}[(I) Smooth moving outer domains and interior directions]\label{as:smooth}
\begin{enumerate}[label=(\alph*)]
\item $G(t)=\Theta_t(D)$ is a smooth moving outer domain (Definition~\ref{def:geometry}(ii)).
\item On a neighborhood $\mathcal N\subset[0,T]\times\mathbb R^d$ of the closed tube
$\mathcal D_G^{\mathrm{cl}}$, $b(t,x)$ and $\sigma(t,x)$ are of class $C^\infty$, all the
derivatives $\partial_t^j\partial_x^\gamma b(t,x)$, $\partial_t^j\partial_x^\gamma\sigma(t,x)$
are bounded on $\mathcal N$, and $(\sigma\sigma^{\mathsf T})$ is uniformly elliptic on $\mathcal N$
(Definition~\ref{def:ellipticity}).
\item The pair $(a,e)$ of endpoints satisfies Assumptions~\ref{as:law} and~\ref{as:kernelproduct}.
\item The direction fields $\mathsf V_1,\ldots,\mathsf V_m:\mathcal N\to\mathbb R^d$ are of
class $C^\infty$, $\operatorname{supp}_t\mathsf V_i\subset J$ for some closed interval
$J\subset(0,T)$, and they preserve the local covariance on $\mathcal D_G^{\mathrm{cl}}$
(Definition~\ref{def:CP}).
\end{enumerate}

In (b) and (d) the ellipticity and preservation conditions read, respectively,
\[
 \begin{aligned}
 &\xi^{\mathsf T}(\sigma\sigma^{\mathsf T})(t,x)\xi\ge c|\xi|^2
 \quad ((t,x)\in\mathcal N,\ \xi\in\mathbb R^d,\ c>0\ \text{uniform}),\\
 &\sum_{l=1}^d\mathsf V_i^l(t,x)\partial_{x_l}(\sigma\sigma^{\mathsf T})(t,x)
 =D_x\mathsf V_i(t,x)(\sigma\sigma^{\mathsf T})(t,x)+(\sigma\sigma^{\mathsf T})(t,x)D_x\mathsf V_i(t,x)^{\mathsf T}
 \quad ((t,x)\in\mathcal D_G^{\mathrm{cl}}).
 \end{aligned}
\]
\end{assumption}

\begin{rem}[Relationship between (c) and (a), (b) in Assumption (I)]\label{rem:endpoint-law}
Fix the physical law in Assumption~\ref{as:weak}. When the coefficients are specified only in
a neighborhood of the closed tube, we extend them to globally Lipschitz coefficients by using
a smooth cutoff equal to $1$ near the closed tube. By local uniqueness up to the exit time,
the killed kernel and the laws below do not depend on the choice of the extension.
Under (a) and (b) of Assumption~\ref{as:smooth}, Lemma~\ref{lem:smooth-sufficient} gives the
following two facts. First, by the weak continuity of interior bridges and (A), (B) of
Proposition~\ref{prop:law-NS}, the weak limit exists also for boundary endpoints and survives
at interior times. Second, identifying the finite-dimensional distributions by using the
positive entrance and exit factors of Lemma~\ref{lem:boundary-factors}, we obtain
Assumption~\ref{as:kernelproduct}. Combining these two facts yields (c).

The weak limit of the laws and the kernel product representation by first-order normal
derivatives are to be decided separately. Section~\ref{supp:contact-results} gives a square-corner example of this distinction. 
Corner endpoints and one contact on open faces for moving rectangular boxes are treated in
Corollary~\ref{cor:product-faces}. Note that the first-order boundary trace of the killed
kernel at positive time differences follows from (a) and (b) (Lemma~\ref{lem:trace}), and
hence it is not included in the assumption. The assumption obtained by adding this trace
condition to (a)--(d) is equivalent to (a)--(d), and the scope of
Theorem~\ref{thm:onecontact}(I) does not depend on whether this condition is imposed.

\end{rem}

\begin{assumption}[(II) Gradient-type drifts and directions reaching the end times]\label{as:gradient}
Fix the physical law as in Remark~\ref{rem:endpoint-law}. Let $a\in\overline{G(0)}$ and $e\in\{\star\}\cup\overline{G(T)}$. For the formula in (II) we require (a), (b) and (f).
We record (c) and (d) as consequences and (e) as a sufficient condition for the It\^o interpretation.
\begin{enumerate}[label=(\alph*)]
\item $G(t)=\Theta_t(D)$ is a smooth moving outer domain.
\item Assumption~\ref{as:smooth}(b) holds, and, moreover, there exist constants
$0<\cell\le C_{\mathrm{ell}}$ and a
function $\mathcal U_b:\mathcal N\to\mathbb R$ (potential of the drift) of class $C^\infty$
with all derivatives bounded on a neighborhood $\mathcal N$ of the closed tube, such that
\[
 (\sigma\sigma^{\mathsf T})(t,x)=(\sigma\sigma^{\mathsf T})(t),\qquad \cell|\xi|^2\le\xi^{\mathsf T}(\sigma\sigma^{\mathsf T})(t)\xi\le C_{\mathrm{ell}}|\xi|^2,\qquad
 b(t,x)=(\sigma\sigma^{\mathsf T})(t)\nabla_x\mathcal U_b(t,x)
\]
for $(t,x)\in\mathcal N$ and $\xi\in\mathbb R^d$.
\item The pair $(a,e)$ of endpoints ($a\in\overline{G(0)}$,
$e\in\{\star\}\cup\overline{G(T)}$; they may be interior or on the boundary) satisfies
Assumptions~\ref{as:law} and~\ref{as:kernelproduct} (for the physical law fixed above, this
follows from (a) and (b) by the smooth-domain criterion below).
\item \emph{Short-time kernel estimates} (a consequence of (a) and (b); used in the proofs
below when boundary endpoints are involved): there exist constants
$C_{\mathrm G},c_{\mathrm G}>0$ such that, for $0\le s<t\le T$, $\ell=t-s$, $x\in G(s)$ and
$y\in G(t)$,
\begin{align*}
 |\nabla_x\kG(s,x;t,y)|&\le C_{\mathrm G}\,\ell^{-(d+1)/2}\min\Bigl\{1,\frac{\delta_G^{\rm bdry}(t,y)}{\sqrt\ell}\Bigr\}e^{-c_{\mathrm G}|x-y|^2/\ell},\\
 |\nabla_y\kG(s,x;t,y)|&\le C_{\mathrm G}\,\ell^{-(d+1)/2}\min\Bigl\{1,\frac{\delta_G^{\rm bdry}(s,x)}{\sqrt\ell}\Bigr\}e^{-c_{\mathrm G}|x-y|^2/\ell},\\
 \|D_xD_y\kG(s,x;t,y)\|_{\mathrm{op}}&\le C_{\mathrm G}\,\ell^{-(d+2)/2}e^{-c_{\mathrm G}|x-y|^2/\ell}
\end{align*}
(values on the boundary are read as traces from the inside).
\item \emph{Optional decomposition of path pieces}: under $Q^{a,e}_{[0,T]}$ and under each of the
pieces $Q^{a,z}_{[0,r]}$ and $Q^{z,e}_{[r,T]}$, if $[t_1,t_2]$ denotes the interval of the
piece, then the coordinate process decomposes as
\[
 X_t-X_{t_1}=M_t+\int_{t_1}^t\beta_v\,dv,\qquad \langle M^j,M^k\rangle_t=\int_{t_1}^t(\sigma\sigma^{\mathsf T})_{jk}(v)\,dv\qquad(t_1\le t\le t_2),
\]
where $M$ ($M_{t_1}=0$) is a continuous local martingale with respect to the filtration
generated by the coordinate process, and $\beta:[t_1,t_2]\times\Omega\to\mathbb R^d$ is a
measurable adapted process with $\int_{t_1}^{t_2}|\beta_v|\,dv<\infty$ almost surely.
\item The directions are deterministic, $\mathsf V_i(t,x)=h_i(t)$, with
$h_i\in C^2([0,T];\mathbb R^d)$ and $h_i(0)=h_i(T)=0$.
\end{enumerate}
\end{assumption}

\begin{assumption}[(III) One-dimensional diffusions between two curves of Sobolev regularity in time]\label{as:scalar}
Fix $m\in\mathbb N$. Let $d=1$ ($d_{\mathrm W}\in\mathbb N$ arbitrary), and write the length
of the row vector $\sigma(t,x)\in\mathbb R^{1\times d_{\mathrm W}}$ as
$\bar\sigma(t,x)=[(\sigma\sigma^{\mathsf T})(t,x)]^{1/2}=\bigl(\sum_{l=1}^{d_{\mathrm W}}\sigma_{1l}(t,x)^2\bigr)^{1/2}$.
We assume the following.
\begin{enumerate}[label=(\alph*)]
\item For some $p_0>2$, $g^\pm\in W^{1,p_0}(0,T)$, $g^-(t)<g^+(t)$ ($0\le t\le T$), and
$G(t)=(g^-(t),g^+(t))$. The initial point is $a\in G(0)$, and the terminal specification is
$e=\star$ or $e=c\in G(T)$.
\item On a neighborhood $\mathcal N$ of the closed band $\mathcal D_G^{\mathrm{cl}}$,
$b:\mathcal N\to\mathbb R$ and $\bar\sigma:\mathcal N\to(0,\infty)$, and there exists
$\mathsf s\in C^{1,2}(\mathcal N)$ (\emph{Lamperti coordinate}) satisfying
$\partial_x\mathsf s(t,x)=1/\bar\sigma(t,x)$. At each $t$ use the component of the spatial section
of $\mathcal N$ containing $[g^-(t),g^+(t)]$. On its image let $y\mapsto\mathsf g(t,y)$ be the inverse of $x\mapsto\mathsf s(t,x)$.
\item For the transformed drift
$\beta(t,\mathsf s(t,x))=\partial_t\mathsf s(t,x)+b(t,x)/\bar\sigma(t,x)-\frac12\partial_x\bar\sigma(t,x)$,
the functions $\beta,\partial_t\beta,\partial_y\beta,\partial_y^2\beta$ are continuous on a
neighborhood of the transformed closed band. Moreover, let
\[
 \mathcal U_\beta(t,y)=\int_0^y\beta(t,z)\,dz,\qquad
 \mathcal V_\beta(t,y)=\partial_t\mathcal U_\beta(t,y)+\tfrac12\bigl(\partial_y\beta(t,y)+\beta(t,y)^2\bigr).
\]
Here we first extend $\beta$ outside by a smooth cutoff preserving it near the closed band,
and then define the integral from the base point $0$ (independence of the extension is shown
in Appendix~\ref{app:scalar}). Then $\partial_y^j\mathsf g$, $\partial_y^j\mathcal U_\beta$
and $\partial_y^j\mathcal V_\beta$ ($0\le j\le m$) are continuous on a neighborhood of the
transformed closed band.
\item The directions are $\mathsf V_i(t,x)=\bar\sigma(t,x)h_i(t)$, where $h_i$ is absolutely
continuous, $\dot h_i\in L^2(0,T)$, $h_i(0)=0$, and, if $e=c$, also $h_i(T)=0$.
\end{enumerate}
For $d_{\mathrm W}\ge2$ the same reduction as in Remark~\ref{rem:noise-dimension} holds locally.
For any weak solution define the row vector
$\theta(v,x)=\sigma(v,x)/\bar\sigma(v,x)$ on the neighborhood used, and set it equal to the
unit row vector $(1,0,\ldots,0)$ outside. Then $\bar W_t=\int_0^t\theta(v,X_v)\,dW_v$ is a
continuous local martingale with $\langle\bar W\rangle_t=t$, hence a one-dimensional Brownian
motion by L\'evy's characterization, and $dX_t=b(t,X_t)\,dt+\bar\sigma(t,X_t)\,d\bar W_t$
holds (on the neighborhood of the band where $\bar\sigma>0$, up to the exit time).
Uniqueness in law up to exit follows in the Lamperti coordinate, where the diffusion coefficient is one and the drift $\beta$ is locally Lipschitz in space.
Conversely, for a scalar solution driven by $\bar W$, use an independent $d_{\mathrm W}$-dimensional Brownian motion $W'$ and put
$dW=\theta^{\mathsf T}d\bar W+(I_{d_{\mathrm W}}-\theta^{\mathsf T}\theta)dW'$ along the path.
The bracket rate is $I_{d_{\mathrm W}}$ and $\theta\,dW=d\bar W$, which realizes the given row coefficient up to exit.
Thus in Appendix~\ref{app:scalar} we take $d_{\mathrm W}=1$ and $\sigma=\bar\sigma$.
\end{assumption}

\begin{rem}[Path representation of the score under Assumption~\ref{as:gradient}]\label{rem:score-gradient}
Assume (a), (b) and (f) of Assumption~\ref{as:gradient}. Write $\mathsf V(t,x)=h(t)$.
Since $L_th=0$ and $(D_xb)h=(\sigma\sigma^{\mathsf T})(t)D_x^2\mathcal U_b\,h$, we have
$\dbV_h=h'-(\sigma\sigma^{\mathsf T})(t)D^2_x\mathcal U_b\,h$. Setting $f_h(t)=[(\sigma\sigma^{\mathsf T})(t)]^{-1}h'(t)$ and
$P_h(t,x)=-h(t)\cdot\nabla_x\mathcal U_b(t,x)$, we obtain $\alpha_h=f_h+\nabla_xP_h$ and
$\alpha^0_h=-b\cdot\alpha_h-\frac12\sum_{j,l=1}^d(\sigma\sigma^{\mathsf T})_{jl}(t)\partial_{x_j}(\alpha_h)_l$.
Define the score by
\begin{multline}\label{eq:score-gradient}
 S_h(w)=f_h(T)\cdot w(T)-f_h(0)\cdot w(0)-\int_0^Tf_h'(t)\cdot w(t)\,dt\\
 +P_h(T,w(T))-P_h(0,w(0))+\int_0^T\bigl\{\alpha^0_h(t,w(t))-\partial_tP_h(t,w(t))\bigr\}\,dt.
\end{multline}
Extend $P_h$ and $\alpha_h^0-\partial_t P_h$ by multiplying by a smooth cutoff supported in $\mathcal N$ and equal to one near the closed tube, and setting the products to zero outside $\mathcal N$.
The right-hand side is continuous on $\PathSp{[0,T]}$.
Step~3 of the proof of Theorem~\ref{thm:onecontact} identifies it with \eqref{eq:score}
by symmetric sums under $Q^{a,e}_{[0,T]}$ and every $\Qtouch{a,e}_{r,z}$.
With (e), the same identity follows from the Stratonovich chain rule and integration by parts in time.
\end{rem}

\noindent Under Assumption~\ref{as:scalar}, we do not assume the existence of normal
derivatives at the boundary. In this case, the contact measures and the laws of contact paths
are given by transferring the formula of Funaki and Ishitani (Fact~\ref{fact:FI} in the
appendix) by the Lamperti coordinate and the Girsanov density.

\begin{defn}[Contact measures and contact paths for two curves in one dimension]\label{def:scalar-contact}
Under Assumption~\ref{as:scalar}, let $Y_t=\mathsf s(t,X_t)$,
$g^\pm_{\mathsf s}(t)=\mathsf s(t,g^\pm(t))$, $\bar a=\mathsf s(0,a)$, and, if $e=c$,
$\bar c=\mathsf s(T,c)$. Let $\mathbb W_e$ be the law of the one-dimensional standard Brownian
motion starting from $\bar a$ (if $e=c$, the law of the standard Brownian bridge from $\bar a$
to $\bar c$), let
$K^Y=\{w\in C([0,T];\mathbb R):g^{-}_{\mathsf s}(t)\le w(t)\le g^{+}_{\mathsf s}(t)\ (0\le t\le T)\}$,
and
\[
 \begin{aligned}
 \ell^\beta(w)&=\mathcal U_\beta(T,w(T))-\mathcal U_\beta(0,w(0))-\int_0^T\mathcal V_\beta(t,w(t))\,dt,\\
 \mathcal D^\beta_{r,q}(w)&=\exp\Bigl(\mathcal U_\beta(q,w(q))-\mathcal U_\beta(r,w(r))-\int_r^q\mathcal V_\beta(t,w(t))\,dt\Bigr)\qquad(0\le r\le q\le T)
 \end{aligned}
\]
($\beta$ is extended boundedly outside a neighborhood of the transformed closed band;
$\ell^\beta=\log\mathcal D^\beta_{0,T}$ is the logarithm of the Girsanov density in the
transformed coordinate). Let $(\mathsf G w)(t)=\mathsf g(t,w(t))$ and
\[
 \mathcal M_e(F)=c_e\,\mathbb{E}_{\mathbb W_e}\bigl[\mathbf1_{K^Y}(w)e^{\ell^\beta}\,F(\mathsf Gw)\bigr],\qquad c_\star=1,\quad c_c=\frac{(2\pi T)^{-1/2}e^{-(\bar c-\bar a)^2/(2T)}}{\bar\sigma(T,c)}.
\]
Then $Q^{a,e}_{[0,T]}(F)=\mathcal M_e(F)/\mathcal M_e(1)$ (see the proof of
Theorem~\ref{thm:B-first} in the appendix). For $\eta\in\{+,-\}$ and $0<r<T$, let
$\lambda^\eta_e(r)$ be the contact density of the Brownian law for the two curves
$g^{-}_{\mathsf s},g^{+}_{\mathsf s}$ in Fact~\ref{fact:FI}, let
$\mathbb W^\eta_{{\rm L},r},\mathbb W^\eta_{{\rm R},r}$ be the probability laws of the left
and right pieces connected at the contact point $g^\eta_{\mathsf s}(r)$, and let
\[
 m^\eta_L(r)=\mathbb{E}_{\mathbb W^\eta_{{\rm L},r}}[\mathcal D^\beta_{0,r}],\quad m^\eta_R(r)=\mathbb{E}_{\mathbb W^\eta_{{\rm R},r}}[\mathcal D^\beta_{r,T}],\quad
 \nu^\eta_e(r)=c_e\,\lambda^\eta_e(r)\,m^\eta_L(r)\,m^\eta_R(r).
\]
The law of contact paths is defined by
\[
 \Qtouch{a,e}_{r,g^\eta(r)}=(\cat r)_\#\Bigl(\mathsf G_\#\bigl(\mathcal D^\beta_{0,r}\mathbb W^\eta_{{\rm L},r}/m^\eta_L(r)\bigr)\otimes\mathsf G_\#\bigl(\mathcal D^\beta_{r,T}\mathbb W^\eta_{{\rm R},r}/m^\eta_R(r)\bigr)\Bigr),
\]
and, with $\varepsilon_+=+1$ and $\varepsilon_-=-1$, the contact measure by
\begin{equation}\label{eq:scalar-contact}
 \Lam_i(dr,dz)=-\frac{1}{\mathcal M_e(1)}\sum_{\eta\in\{+,-\}}\varepsilon_\eta\,h_i(r)\,\nu^\eta_e(r)\,\delta_{g^\eta(r)}(dz)\,dr.
\end{equation}
The score is $S_i=I_i-D_{\mathsf V_i}\ell^\beta(\mathsf s(\cdot,X_\cdot))$.
Here, in the interior, $I_i=\int_0^T\dot h_i(t)\,dY_t$ is the version of the integral under
the reference Wiener law $\mathbb W_e$ transferred to the absolutely continuous weighted law,
and, under $\Qtouch{a,e}_{r,z}$, it is the sum of the centered integrals on the pieces with the
contribution of the mean restored. Precisely, it is the version with respect to the integral
over time and paths given by \eqref{hi136:center} and \eqref{hi136:moment} in
Appendix~\ref{app:scalar}.
\end{defn}

\begin{thm}[One-contact-type infinite-dimensional integration-by-parts formula]\label{thm:onecontact}
Let $m\in\mathbb N$ and $F\in C^m_b(C([0,T];\mathbb R^d);\mathbb R)$, and assume one of the
following cases (I)--(IV).
\begin{enumerate}[label=(\Roman*)]
\item Assumption~\ref{as:smooth}. Use the score $S_i$ of Definition~\ref{def:score}, the signed contact
measure $\Lam_i$ of Definition~\ref{def:contact} and the law in Definition~\ref{def:touch}
(see \eqref{eq:score} and \eqref{eq:contact}). In this case the derivatives of line integrals in \eqref{eq:weights} are the limits of differentiated symmetric sums in Lemma~\ref{lem:grid}.
\item Assumption~\ref{as:gradient}(a), (b), (f), with the physical law fixed as in Remark~\ref{rem:endpoint-law}.
Use \eqref{eq:score-gradient} for $S_i$ and its ordinary directional derivatives, and the same $\Lam_i$ and $\Qtouch{a,e}_{r,z}$ as in (I).
Condition (c) follows from Lemma~\ref{lem:smooth-sufficient} and (d) from the proof of Lemma~\ref{lem:tails}.
\item Assumption~\ref{as:scalar}. The quantities $S_i$, $\Lam_i$ and $\Qtouch{a,e}_{r,z}$ are given
by Definition~\ref{def:scalar-contact}. Here the derivatives on the closed band are local. At $\mathsf G w$ they are the mixed derivatives at zero of $F(\mathsf G(w+\sum_{i=1}^m u_i h_i))$ in the indicated parameters. Indeed $\partial_y\mathsf g=\bar\sigma(\cdot,\mathsf g)$ gives the specified fields by the chain rule. This uses derivatives of $\mathsf g$ only through order $m$.
\item Assume \eqref{eq:inner344}, either local alternative of Theorem~\ref{thm:mixed343} at each boundary patch, and the tube, coefficient and endpoint hypotheses of Theorem~\ref{thm:pin345}. Assume $Z_e>0$. The start is interior and the end free or pinned in the interior. Each field is smooth as in that theorem, has compact interior time support and satisfies \eqref{eq:CP}. Use \eqref{eq:score} and, in the notation of Theorem~\ref{thm:join345}, set
\[
 Q^{a,e}_{[0,T]}=Q_e,\qquad d\Lam_i=(\mathsf V_i\cdot n)\,d\Lambda^{\rm base}_e,
 \qquad \Qtouch{a,e}_{r,z}=K^e_{r,z}.
\]
Here $n$ points inward. Differentiate line integrals in \eqref{eq:weights} by \eqref{eq:pull350}. In this case $Z_\star$ is the survival probability and $Z_c=\kG(0,a;T,c)$ is the killed transition density. Only the restriction of $\Lambda^{\rm base}_e$ to a compact subinterval of $(0,T)$ containing all the time supports is used.
\end{enumerate}
Define $\Pw_j$ by \eqref{eq:weights}.
Write $F_{>m}=F$ and $F_{>j}=D_{\mathsf V_{j+1}}\cdots D_{\mathsf V_m}F$ for $0\le j<m$. Thus the derivative indexed by $m$ acts first on $F$, whereas the indices are transferred to the weights in the order $1,\ldots,m$. The following assertions hold.
\begin{enumerate}[label=(\alph*)]
\item (First order) For $1\le i\le m$, $S_i\in L^1(Q^{a,e}_{[0,T]})$, $|\Lam_i|(\latG)<\infty$, and
\begin{equation}\label{eq:first}\begin{aligned}
 \mathbb{E}_{Q^{a,e}_{[0,T]}}[D_{\mathsf V_i}F]&=\mathbb{E}_{Q^{a,e}_{[0,T]}}[S_iF]-\int_{\latG}\mathbb{E}_{\Qtouch{a,e}_{r,z}}[F]\,\Lam_i(dr,dz),\\
 \mathbb{E}_{Q^{a,e}_{[0,T]}}[S_i]&=\int_{\latG}\Lam_i(dr,dz).
\end{aligned}\end{equation}
Hence

\[\begin{aligned}\mathbb{E}_{Q^{a,e}_{[0,T]}}[D_{\mathsf V_i}F]&=\mathbb{E}_{Q^{a,e}_{[0,T]}}\bigl[(S_i-\mathbb{E}_{Q^{a,e}_{[0,T]}}[S_i])F\bigr]\\
&\quad-\int_{\latG}\bigl(\mathbb{E}_{\Qtouch{a,e}_{r,z}}[F]-\mathbb{E}_{Q^{a,e}_{[0,T]}}[F]\bigr)\Lam_i(dr,dz).\end{aligned}\]
\item (Arbitrary order) For $1\le j\le m$, $\Pw_{j-1}$ has a version common to $Q^{a,e}_{[0,T]}$ and to the
mixture of contact paths by $|\Lam_j|$; $\Pw_m$ is evaluated in the interior term.
Then
\begin{multline}\label{eq:higher}
 \mathbb{E}_{Q^{a,e}_{[0,T]}}\bigl[D_{\mathsf V_1}\cdots D_{\mathsf V_m}F\bigr]
 =\mathbb{E}_{Q^{a,e}_{[0,T]}}[\Pw_mF]\\
 -\sum_{j=1}^m\int_{\latG}\mathbb{E}_{\Qtouch{a,e}_{r,z}}\bigl[\Pw_{j-1}F_{>j}\bigr]\,\Lam_j(dr,dz).
\end{multline}
Each term on the right-hand side is absolutely integrable. More precisely,
\[
 \mathbb{E}_{Q^{a,e}_{[0,T]}}[|\Pw_mF|]<\infty,\qquad
 \int_{\latG}\bigl|\mathbb{E}_{\Qtouch{a,e}_{r,z}}[\Pw_{j-1}F_{>j}]\bigr|\,|\Lam_j|(dr,dz)<\infty.
\]
\item (Centering) Replacing $F$ by $F-\mathbb{E}_{Q^{a,e}_{[0,T]}}[F]$, we have
\begin{multline}\label{eq:higher-centered}
 \mathbb{E}_{Q^{a,e}_{[0,T]}}\bigl[D_{\mathsf V_1}\cdots D_{\mathsf V_m}F\bigr]
 =\mathbb{E}_{Q^{a,e}_{[0,T]}}\bigl[(\Pw_m-\mathbb{E}_{Q^{a,e}_{[0,T]}}[\Pw_m])F\bigr]\\
 -\sum_{j=1}^m\int_{\latG}\Bigl\{\mathbb{E}_{\Qtouch{a,e}_{r,z}}\bigl[\Pw_{j-1}F_{>j}\bigr]-\mathbf1_{\{m\}}(j)\mathbb{E}_{\Qtouch{a,e}_{r,z}}[\Pw_{m-1}]\,\mathbb{E}_{Q^{a,e}_{[0,T]}}[F]\Bigr\}\Lam_j(dr,dz).
\end{multline}
In terms of independent copies, let $(Y,\widetilde Y)$ be independent copies of $Q^{a,e}_{[0,T]}$, and let
$(Y^{r,z},\widetilde Y^{r,z})$ be independent copies of $\Qtouch{a,e}_{r,z}$ (independent of
$(Y,\widetilde Y)$ for each $(r,z)$). Then the right-hand side is equal to
\begin{multline*}
 \E\bigl[\Kpair[\Pw_m,F](Y,\widetilde Y)\bigr]\\
 -\sum_{j=1}^m\int_{\latG}\E\Bigl[\Kpair[\Pw_{j-1},F_{>j}](Y^{r,z},\widetilde Y^{r,z})\\
 +\Pw_{j-1}(\widetilde Y^{r,z})\bigl\{F_{>j}(Y^{r,z})-\mathbf1_{\{m\}}(j)F(\widetilde Y)\bigr\}\Bigr]\Lam_j(dr,dz).
\end{multline*}
\end{enumerate}
\end{thm}

\begin{rem}[Relationship among the four cases]\label{rem:three-routes}
Cases (I)--(III) derive the higher-order formula from \eqref{eq:first} using
the telescoping identities of Lemma~\ref{lem:iteration}, with passage to limits
where needed. Case (I) treats general coefficients and multidimensional
moving outer domains, but restricts the time supports of the directions to the interior of
$(0,T)$. Case (II) allows deterministic directions reaching the end times $0$ and $T$ when the
covariance is independent of space and the drift has the potential in Assumption~\ref{as:gradient}(b). In (II), the endpoints may be interior or on the
boundary, and the mixed derivative estimates used for boundary endpoints are derived from the
composition rule of the killed kernel in the proof of Lemma~\ref{lem:tails}.
Case (III) is restricted to one dimension, but weakens the smoothness of the walls to
$W^{1,p_0}$ ($p_0>2$) and allows the velocities of the directions to be in $L^2$.
Case (IV) allows different local boundary conditions with interior time support. The paragraph following Theorem~\ref{thm:repeat350} identifies the kernels on the overlap with (I).
\end{rem}

For comparisons with exit distributions and moving-wall derivatives, see Remark~\ref{lit:exit}.

\subsubsection{Five steps in the contact formula and Gaussian perimeter}
\label{subsec:layers331}
Steps 1--3 give a one-contact representation. Independence in Step 4 and a density in Step 5 are separate conclusions. Neither generally implies the other. In this subsection we use the outward sign.

\paragraph{Step 1. Differentiating the reference law.}
Let $E$ be continuous path space incorporating any pinned ends, $\mu$ the unconstrained law and $K(G)$ the open survival set. Let $D_h$ be a derivation. The reference identity $\mu(D_hF)=\mu(FS_h)$ with $S_h\in L^1(\mu)$ follows in the Gaussian case by differentiating the Cameron--Martin formula. This step does not involve $K(G)$.

\paragraph{Step 2. Variation of the set.}
Write $\mu_{K(G)}=\mathbf1_{K(G)}\mu$. Use the sign convention
\begin{equation}\label{eq:sign331}
 B_h(F)=\mu_{K(G)}(D_hF-FS_h),\qquad B_h=-D_h^\mu\mathbf1_{K(G)}
\end{equation}
The second equality is distributional. Finiteness needs proof. For example let $0\le u_n\le1$ converge in $L^1$ to $\mathbf1_{K(G)}$, with the reference identity applicable to $Fu_n$. If $|D_hu_n|\mu$ are uniformly tight with bounded masses, extract weakly convergent subsequences of both parts of $-D_hu_n\,\mu$. By the product rule and absolute continuity of integration, the difference of the limits represents the left side for bounded continuous tests with integrable $D_hF$. Smooth cylindrical tests suffice for uniqueness. This is one test only. Convex sets below need no such approximation.

\paragraph{Step 3. Concentration and contact kernels.}
If variations concentrate in shrinking neighborhoods of $\partial K(G)$, both limiting parts are carried by $\partial K(G)$, by testing away from it. With a unique contact time use $\pi(w)=(r,w(r))$. Given $B_h=b_h\Gamma$ for a common finite positive measure, put $\gamma=\pi_\#\Gamma$ and disintegrate $\Gamma(dw)=\int_{\latG} Q_y(dw)\gamma(dy)$. For all bounded Borel tests,
\[
 B_h(F)=\int_{\latG} Q_y(F)\,(\pi_\#B_h)(dy)
 \quad\Longleftrightarrow\quad
 b_h=\mathbb{E}_\Gamma[b_h\mid\pi]\quad\Gamma\text{-a.e.}
\]
Indeed the measure in the integral has the conditional expectation as density. Separate signed disintegrations alone do not give a common kernel. Below we prove that the contact point and time determine $b_h$.
\paragraph{Step 4. Splitting paths.}
Extend each piece constantly beyond its time interval under $Q_{r,z}$. Independence follows by checking $Q_{r,z}(UV)=Q_{r,z}(U)Q_{r,z}(V)$ for countable determining cylinder tests on the pieces. The unconditioned Markov property alone cannot be invoked on a null contact event. The two-curve argument following Theorem~\ref{thm:edge330} checks this factorization before imposing the restrictions on the remaining coordinates.
\paragraph{Step 5. Density in time and position.}
Use a density only after proving absolute continuity relative to time and surface area. Inputs include \eqref{eq:contact} in the smooth case and \eqref{eq:fact-FI} for two curves. The inward convention in \eqref{eq:first} gives $\Lam_h=-\pi_\#B_h/\mu(K(G))$. Once versions and integrability of the weights have been secured at Step 3, iteration by Lemma~\ref{lem:iteration} needs neither Step 4 nor Step 5.

\paragraph{Relation to Gaussian BV theory.}
For Gaussian BV theory see Ambrosio et al.~\cite{AMMP331}. Caselles et al.~\cite[Proposition 9]{CLMN331} proved Gaussian nullity of the boundary and finite perimeter for open convex sets. Hino~\cite[Theorem 2.11]{Hino331} related perimeter to Hausdorff--Gauss measure on the measure-theoretic boundary. Addona et al.~\cite{AMM331} gave integration by parts using the Minkowski functional of a convex set. See also Bonaccorsi et al.~\cite[Sections 3, 4]{BDT331} for surface integration involving extrema of Brownian motion and bridges. Finite perimeter and first-order Gaussian integration by parts for open convex sets are thus known. We identify the path normal by time evaluation and estimate the measure after removing the evaluation norm, including traces of the weights.

\begin{thm}[Continuous convex sections and the contact measure]\label{thm:convex331}
Use the reference laws and endpoints of Theorem~\ref{thm:edge330} or Corollary~\ref{cor:linear330}. Let $G(t)$ be the interior of a compact convex body with nonempty interior, its closure continuous in Hausdorff distance. Put $K(G)=\{w:w(t)\in G(t)\ \forall t\}$. There exists a finite positive measure $\Gamma$ on $\partial K(G)$ under which almost every path has a unique contact time $r$ and a unique spatial outward supporting unit normal $n$ there. In the Cameron--Martin space $\mathcal H$ of the centered path let $k_{t,v}$ represent $h\mapsto v\cdot h(t)$. Then
\begin{equation}\label{eq:polar331}
 B_h(dw)=n\cdot h(r)\,\Gamma(dw),\qquad
 D^\mu\mathbf1_{K(G)}=-k_{r,n}\Gamma,\qquad
 |D^\mu\mathbf1_{K(G)}|=\|k_{r,n}\|_{\mathcal H}\Gamma .
\end{equation}
In the arbitrary-order formula of Theorem~\ref{thm:edge330} replace each sum over faces by $\int_{\partial K(G)} n\cdot h_j(r)P_{j-1}^*F_{>j}\,d\Gamma$. No initial derivative or Steps 4 and 5 are asserted here.
\end{thm}

The argument does not cover nonconvex moving annuli or state dependent covariance. Theorem~\ref{thm:onecontact} retains its scope. Examples and comparison with boxes are given in Section~\ref{supp:contact-results}.

\subsubsection{Contact measures for non-Gaussian laws along covariance preserving directions}
\label{subsec:slice332}
We derive Steps 2 and 3 from Step 1 for a free terminal point.

See Lemma~\ref{glem:slice332} in Section~\ref{subsec:lem-contact}.

\begin{thm}[Projected normals and a common contact kernel]
\label{thm:project332}
Let $\mu$ be a continuous path law starting at $x\in G(0)$ with the convexity and continuity of the sections defining $K(G)$ as in Theorem~\ref{thm:convex331}. For a nonzero linear subspace $V\subset\mathbb R^d$ put
\[
 H_V=\{h(t)=\textstyle\int_0^t v(s)\,ds:v\in L^2(0,T;V)\},\qquad
 \|h\|_{H_V}=\|\dot h\|_2 .
\]
Assume the reference identity of Lemma~\ref{glem:slice332} for all $h\in H_V$, with $\|S_h\|_2\le C\|h\|_{H_V}$. Suppose $[X]_\alpha=\sup_{s<t}|X_t-X_s|/(t-s)^\alpha$ has all finite moments for some $\alpha\in(0,1)$. Then there is a finite positive measure $\Gamma_V$ almost everywhere under which the contact time $r$ is unique and all outward supporting unit normals $n$ there satisfy
\[
 P_Vn\ne0,\qquad N_V(r,w(r))=\frac{P_Vn}{|P_Vn|},\qquad
 B_h(dw)=N_V(r,w(r))\cdot h(r)\,\Gamma_V(dw).
\]
Here $P_V$ is orthogonal projection and $N_V$ is independent of the normal chosen. Thus Step 3 gives a common conditional kernel.
\end{thm}

\paragraph{A coefficient criterion.}
For time Borel, uniformly spatially $C_b^1$, uniformly elliptic diffusions with $(\sigma\sigma^{\mathsf T})(t,x)$ invariant under translations in $V$, put $M_t=X_t-x-\int_0^t b(s,X_s)\,ds$. Then
\[
 S_h=\int_0^T(\dot h-b_x h)^{\mathsf T} (\sigma\sigma^{\mathsf T})^{-1}\,dM
\]
where coefficients are evaluated at $(t,X_t)$. Indeed the directional test shift $X+\epsilon h$ has the same local covariance and drift increment $d_\epsilon=b(t,X_t-\epsilon h(t))-b(t,X_t)+\epsilon\dot h(t)$ in canonical coordinates. By Girsanov's theorem and uniqueness in law its density is the stochastic exponential of $\int_0^T d_\epsilon^{\mathsf T}(\sigma\sigma^{\mathsf T})^{-1}dM$. Since $|d_\epsilon|\le C|\epsilon|(|h|+|\dot h|)$, the bracket is bounded by $C\epsilon^2\|h\|_{H_V}^2$ and the density process tends to one uniformly in time in $L^2$. Divide its stochastic integral increment by $\epsilon$ and use isometry and dominated convergence to get $L^2$ convergence to $S_h$ and the required bound. Increment estimates of all finite orders give the stated moments for $0<\alpha<1/2$.
\paragraph{Sections and differentiation of measures.}
Bogachev~\cite[Example 3.1]{Bog333} treats Skorohod differentiability under restriction to sets with interval sections in the chosen direction and also notes the case of uniformly finitely many intervals. With $\int_{\PathSp{[0,T]}} F\,d(d_h\mu)=-\mu(D_hF)$ we have
\[
 d_h\mu=-S_h\mu,\qquad d_h(\mathbf1_K\mu)=\mathbf1_Kd_h\mu-B_h .
\]
Thus Lemma~\ref{glem:slice332} uses the known slicing argument to bound the boundary term alone. Its proof requires only openness and empty or interval sections parallel to $h$. Global convexity is unnecessary. In contrast take the standard normal law and $K=\bigcup_{j\ge1}(1/(2j+1),1/(2j))$. Local tests isolate every nonzero endpoint and the absolute atomic masses tend to the normal density at zero. Thus arbitrary open sets need not give a finite measure.

\paragraph{Contact identification versus local flux.}
If $\lambda=0$ in Theorem~\ref{thm:project332}, take $\Gamma_V=0$. Otherwise, for each direction in the countable family the relevant positive or negative part vanishes on the set violating the slice sign, so its density vanishes there $\lambda$-almost everywhere. Comparing all contact pairs therefore requires no uncountable union of null sets. The final extension uses $\|B_h-B_k\|_{\rm TV}\le C\|h-k\|_{H_V}$ and $\|h-k\|_\infty\le\sqrt T\|h-k\|_{H_V}$. Existence of $\Gamma_V$ does not imply a space-time density. Lemmas~\ref{qlem:tube333} and~\ref{qlem:flux333} below separate interior passage from extension of flux across singularities.

\subsubsection{Local graphs of nonconvex sections and directional variation}
\label{subsec:local334}
With the sign of Lemma~\ref{glem:slice332}, put $B_h^K(F)=\int_K(D_hF-FS_h)\,d\mu$ for any Borel set $K$. Finiteness means representation by a finite signed Borel measure.

See Lemma~\ref{glem:jumps334} in Section~\ref{subsec:lem-contact}.

See Section~\ref{sec:ibpf-proofs} for the proof. For $\mathbb R\setminus\{0\}$ the two contributions at zero cancel. Removing a closed Lebesgue null set on a line leaves the indicator class unchanged. This test does not count topological components.

\begin{thm}[A finite local graph criterion]
\label{thm:atlas334}
Retain the reference identity, $H_V$, score bound and path moments of Theorem~\ref{thm:project332}. Replace convexity and section continuity as follows. Let $\mathcal D_G$ be relatively open with compact closure and $X_0=x\in G(0)$. In a relatively open neighborhood of each point of the closure, membership is automatic or a finite conjunction of conditions
\begin{equation}\label{eq:chart334}
 z\cdot e>g(t,z-(z\cdot e)e),\qquad |e|=1,\quad e\in V ,
\end{equation}
or open conditions on $t,P_{V^\perp}z$ alone, allowing both types together. Each $g$ is continuous and uniformly spatially Lipschitz, and needs to be defined only locally. For the survival set $K(G)$,
\[
 |B_h^{K(G)}|(E\setminus\partial K(G))=0,\qquad
 \|B_h^{K(G)}\|_{\rm TV}\le C_{\mathcal D_G,\mu,V}\|h\|_{H_V}\qquad(h\in H_V).
\]
The proof is in Section~\ref{sec:ibpf-proofs}. This is Step 2 and does not assert uniqueness of contact.
\end{thm}

Section~\ref{supp:contact-results} illustrates the scope of this criterion.

\subsubsection{A one-contact formula from one-sided face derivatives}
\label{subsec:face334}
Here we start directly from the killed forward and backward factors without path slicing. Start at $a\in G(0)$ with a free end. Write $\tau^G_0$ for first exit, infinite if there is none, $Z_\star=P_{0,a}(\tau^G_0>T)>0$ and $Q_\star=P_{0,a}(\cdot\mid\tau^G_0>T)$. Assume smooth coefficients with bounded derivatives and uniform ellipticity. Let $\mathsf V$ be smooth with compact time support in $(0,T)$ and satisfy \eqref{eq:CP}.

\begin{thm}[Representation by area-almost everywhere traces]
\label{thm:face334}
Let the bounded relatively open tube have finitely many smooth space-time faces and a closed singular part $S$, locally lying on one side of a smooth spatial graph at regular points. At interior times assume that the space-time boundary has sections $\partial G(t)$ of locally bounded area, with $\mathcal H^{d-1}(S(t))=0$. Near $S$ impose the volume and cutoff conditions of Lemma~\ref{qlem:flux333} with $k\ge2$, also $|D_x^2\chi_\rho|\le C/\rho^2$ for the same cutoffs. For example, the convolution following that lemma works for nonempty compact singular sections varying $1/2$-H\"older continuously in Hausdorff distance. No cutoff is needed for empty $S$.

Take $F=\prod_j f_j(X_{s_j})$ with $0<s_1<\cdots<s_m\le T$, $f_j\in C_b^\infty$. Between observations let $R_F=\rhoF F$ be the density at $t$ weighted by past factors and survival through $t$, and $H_F=\rhoB F$ the expectation of future factors with survival starting at $(t,x)$. Include the empty product and assume the following.
\begin{enumerate}
\item The factors are smooth inside with $\partial_tR_F=L_t^*R_F,\ \partial_tH_F=-L_tH_F$, bounded on compact interior time strips and extending continuously to zero at spatial boundaries between observations. On compact strips avoiding observations their spatial gradients are bounded. Along the inward normal $n$ on regular faces their gradient limits are $n\partial_n R_F,n\partial_n H_F$ for $dt\,d\mathcal H^{d-1}$-almost every point.
\item Immediately before each interior observation assume a uniform bound on $\nabla R_F$ and immediately after it on $\nabla H_F$. In the interior assume the one-sided limits $R_{F,+}=R_{F,-}f_j,\ H_{F,-}=f_jH_{F,+}$, with continuous interior limits of the gradients on the $R_{F,-},H_{F,+}$ sides continued without the observation.
\end{enumerate}
Then with $S_{\mathsf V}$ as in \eqref{eq:score} on surviving paths,
\begin{equation}\label{eq:face334}
 \mathbb{E}_{Q_\star}[D_{\mathsf V}F]=\mathbb{E}_{Q_\star}[FS_{\mathsf V}]
 -\frac1{2Z_\star}\int_0^T\!\!\int_{\partial G(t)\setminus S(t)}
 (\mathsf V\cdot n)(n^\top (\sigma\sigma^{\mathsf T}) n)\partial_n R_F\,\partial_n H_F\,
 d\mathcal H^{d-1}\,dt .
\end{equation}
Writing $R_0,H_0$ for the unobserved factors, the product in the face integral equals
\[
 (\partial_n R_0)(\partial_n H_0)
 \frac{\partial_n R_F}{\partial_n R_0}
 \frac{\partial_n H_F}{\partial_n H_0}
\]
with ratios set to zero at zero denominators. At positive denominators the ratios are normal limits of the respective conditional expectations from inside. This cylinder formula does not assert continuous path laws at every prescribed contact or versions of higher weights.
\end{thm}

\begin{cor}[Translating boxes]
\label{cor:box334}
Let $G(t)=c(t)+\prod_{j=1}^d(l_j,r_j)$ with $l_j<r_j$ and smooth $c$. For the smooth uniformly elliptic diffusions of Theorem~\ref{thm:face334} with bounded coefficients, \eqref{eq:face334} holds from an interior start with a free end.
\end{cor}
Proofs are in Section~\ref{sec:ibpf-proofs}. For correlated constant positive definite covariance the coefficient on each face is still $n^\top (\sigma\sigma^{\mathsf T}) n$. Correlation also remains in both factors.

\subsubsection{Directional measures and surface formulae for finite intersections}
\label{subsec:scope335}
\paragraph{Which variation is controlled?}
Bogachev, Pilipenko and Shaposhnikov~\cite[\S3]{BPS335} use disintegration along lines for differentiable measures and distinguish semivariation from variation. Lemma~\ref{glem:jumps334} specializes this method to indicators in one direction, spelling out the jump sum off the zeros of the density. We claim no priority for slicing. Hino and Uchida~\cite[Theorems 2.4 and 5.1]{HU335} prove BV membership of survival indicators under pinned and free Wiener measures for fixed domains satisfying a uniform exterior ball condition. Theorem~\ref{thm:atlas334} uses moving local graphs and scores along an admissible subspace without Gaussianity of the state. Its vector measure conclusion concerns semivariation.

\begin{cor}[Simultaneous representation of directional boundary terms]
\label{cor:semi335}
Under Theorem~\ref{thm:atlas334} there is a unique countably additive $H_V$-valued measure $M_{K(G)}$ such that for Borel $D$
\[
 B_h^{K(G)}(D)=\langle M_{K(G)}(D),h\rangle_{H_V},\qquad
 \sup_{\|h\|_{H_V}\le1}\|B_h^{K(G)}\|_{\rm TV}<\infty .
\]
It suffices in both results that $\mathbb{E}([X]_\alpha^p)<\infty$ for some $0<\alpha<1/2$ and $p>2/\alpha$.
\end{cor}

For instance masses $e_j/j$ at $j\in\mathbb N$ in the standard basis of $\ell^2$ give finite semivariation and infinite variation. This bound alone cannot yield a finite common contact measure with unit normal.

\paragraph{Why use analytic hypotheses?}
Equation~\eqref{eq:sign331} specifies a signed path functional. Integration over contact time and location with separate past and future observations requires information on the decay of surviving mass near a face. The forward and backward factors measure the past and future masses. Zero boundary values remove the velocity term, and the two first-order coefficients give the surface density. Covariance preservation cancels an interior second-order term independently of boundary conditions. A boundary contribution already occurs for Brownian bridges on fixed domains in Hariya~\cite[Theorem 1.1]{HariyaIbpf57} and for smooth moving domains in \eqref{eq:contact}. Below we obtain the observation estimates from the geometry and coefficients in the presence of corners.

Ozawa~\cite[Theorem 1, (1.5)]{Oza335} also expresses the shape derivative of the Dirichlet heat kernel of a smooth fixed domain through a product of two normal derivatives. There the domain varies. Equation~\eqref{eq:face334} differentiates a path test at fixed tube and requires the interior score and the sign for the inward normal. The product structure alone is not new.

\paragraph{A criterion intrinsic to the tube.}
For a bounded relatively open tube $\mathcal D_G$ let $\Sigma_G$ be its relative space-time boundary and put ${\delta_G^{\rm in}}(t,x)=\operatorname{dist}(x,G(t)^c)$. We use the following exterior ball condition. There are $\rho>0,L\ge0$ such that at each $(t,z)\in\Sigma_G$ some unit vector $\nu$ satisfies
\begin{equation}\label{eq:ball337}
 B(z+\rho\nu,\rho-L|s-t|)\subset G(s)^c
 \quad(0\le s\le T,\ L|s-t|<\rho/2).
\end{equation}
No unique or time-dependent selection of directions is required. Including boundary points beyond slice boundaries guards against sudden creation of interior regions. Write $\Sigma_G^{\rm reg}$ for interior-time points where the tube locally lies on and fills one side of a smooth space-time graph in one spatial coordinate. Let $S_G$ be the remaining interior-time boundary.

\begin{thm}[Exterior balls with time variation and the single-contact formula]
\label{thm:intrinsic337}
Use the diffusion, initial point, free end, $Z_\star>0$, directions and product tests of Theorem~\ref{thm:face334}. Suppose the bounded relatively open tube satisfies \eqref{eq:ball337} and
\[
 \mathcal H^{d-1}(S_G(t))=0\quad\text{for a.e. }0<t<T,
 \qquad S_G(t)=\{z:(t,z)\in S_G\}.
\]
Then \eqref{eq:face334} holds on the regular part. No further hypotheses on the number of faces, volumes near the singular set or gradients of observed factors are imposed.
\end{thm}
Section~\ref{supp:contact-results} gives an example with infinitely many corners.

\begin{cor}[Finite intersections of smooth moving domains]
\label{thm:inter335}
Use the diffusion, directions, interior start, free end, $Z_\star>0$ and cylinder tests of Theorem~\ref{thm:face334}. Let $G(t)=\bigcap_{i=1}^m D_i(t)$ with smooth moving domains as in Definition~\ref{def:geometry}(ii). Suppose for almost every interior time
\[
 \mathcal H^{d-1}\!\left(
 \bigcap_{\ell=1}^m\overline{D_\ell(t)}
 \cap\bigcup_{i<j}\big(\partial D_i(t)\cap\partial D_j(t)\big)\right)=0 .
\]
Then \eqref{eq:face334} holds with the sum of the integrals on $\partial D_i(t)\cap\bigcap_{j\ne i}D_j(t)$. No separate gradient or transmission conditions on observed factors or transversality of faces are required.
\end{cor}

\begin{cor}[Boxes with individually moving faces]
\label{cor:walls335}
The conclusion of Corollary~\ref{cor:box334} holds for $G(t)=\prod_i(l_i(t),r_i(t))$ with smooth real functions $l_i(t)<r_i(t)$.
\end{cor}
The local graphs of Theorem~\ref{thm:atlas334} allow reentrant corners, which generally fall outside this intersection argument.

\subsubsection{Local graphs and a common contact measure}
\label{subsec:common336}
The reference law determines which translations are available. Within that space the local one-sided geometry determines how the measures depend on the direction.
\begin{thm}[Single contact in a finite system of local graphs]
\label{thm:common336}
Assume the hypotheses of Theorem~\ref{thm:atlas334}, with the path moment condition replaced by the finite moment condition of Corollary~\ref{cor:semi335}. Then there is a unique finite positive measure $\Gamma_V$ on $\partial K(G)$ such that almost every path for this measure has exactly one time $r(w)\in(0,T]$ with $w(t)\notin G(t)$ at $t=r(w)$, and a measurable unit vector $N_V(w)\in V$, unique up to null sets, satisfies
\begin{equation}\label{eq:common336}
 B_h^{K(G)}(dw)=h(r(w))\cdot N_V(w)\,\Gamma_V(dw),\qquad
 |M_{K(G)}|(dw)=\sqrt{r(w)}\,\Gamma_V(dw).
\end{equation}
This holds for every $h\in H_V$. If the right side of an active constraint \eqref{eq:chart334} is differentiable along $V\cap e^\perp$, then $N_V$ is its outward unit normal within $V$.
\end{thm}
Put $\pi(w)=(r(w),w(r(w)))$. Disintegration of $\Gamma_V$ given $(\pi,N_V)$ gives a common conditional path law for all directions. Conditioning on $\pi$ suffices when $N_V$ is a function of $\pi$. By conditional variance this measurability is equivalent to its conditional mean having unit length. Visibility means nonzero projection of the normal onto $V$.

\begin{cor}[Identification of the surface density for moving boxes]
\label{cor:identify336}
In Corollary~\ref{cor:walls335} let $V$ be spanned by a nonempty subset of the coordinate axes and let $(\sigma\sigma^{\mathsf T})$ be invariant under translations along $V$. Assume bounded coefficients with all derivatives bounded. On visible open faces at interior times, for product tests $F$ and factors $R_F,H_F$ of Theorem~\ref{thm:face334},
\begin{equation}\label{eq:identify336}
 \pi_\#(F\Gamma_V)=L_F\,dt\,d\mathcal H^{d-1},\qquad
 L_F=\tfrac12(n^\top (\sigma\sigma^{\mathsf T}) n)\partial_n R_F\,\partial_n H_F .
\end{equation}
Thus the conditional expectation of $F$ given $\pi$ equals $L_F/L_1$ almost everywhere for $L_1\,dt\,d\mathcal H^{d-1}$ for each $F$.
\end{cor}
Both proofs are in Section~\ref{sec:ibpf-proofs}. The analytic hypotheses identify the boundary flux of the two killed factors and test for residual contributions at intersections. The construction of directional measures does not presuppose this identification.

\paragraph{Null sets for contact locations.}
Hino and Uchida~\cite[Theorem 2.4 and the discussion preceding Theorem 5.1]{HU335} also address concentration on single contacts for Wiener measures in fixed domains. We ask in addition whether contact locations avoid sets of zero spatial surface measure.
\begin{thm}[Absolute continuity of contact locations]
\label{thm:avoid337}
In Theorem~\ref{thm:common336} let the law be that of a uniformly elliptic diffusion with smooth bounded coefficients and bounded derivatives, and suppose \eqref{eq:ball337}. No nullity of $S_G$ is assumed. For example, invariance of $(\sigma\sigma^{\mathsf T})$ under translations along $V$ gives the preceding score criterion. If a Borel set $D$ has $\mathcal H^{d-1}$-null slices at almost every time, then
\[
 (\pi_\#\Gamma_V)(D)=0,\qquad \Gamma_V\{r=T\}=0 .
\]
Moreover $N_V$ can be chosen as a measurable function of $\pi$.
\end{thm}
Thus no additional conditioning on a normal is needed here. This alone does not give normal derivatives of the killed factors.

\subsubsection{Decay and contact at moving planar vertices}
\label{subsec:vertex338}
The decay estimate requires no choice of direction field. Let $d=2$, with smooth bounded $b(t,x),\sigma(t,x)$, bounded derivatives and uniformly elliptic $(\sigma\sigma^{\mathsf T})(t,x)$. Start inside a bounded relatively open tube with a free terminal point. Use the empty-product factors $R_0,H_0$ of Theorem~\ref{thm:face334}.

On an open interior time interval $I$ let $v(t)\in\partial G(t)$ be locally absolutely continuous with $\dot v\in L^2_{\rm loc}(I)$. Near each $t_0\in I$ suppose there are a common open planar sector $C$ with vertex zero and aperture less than $2\pi$, and $a>0$, such that
\begin{equation}\label{eq:sector338}
 x\in G(s),\quad |x-v(s)|<a
 \quad\Longrightarrow\quad x-v(s)\in C .
\end{equation}
This leaves an exterior cone of positive aperture without prescribing edge velocities. Measure the angle $\omega_0$ through the interior of $C$ using the inner product $p^\top [(\sigma\sigma^{\mathsf T})(t_0,v(t_0))]^{-1}q$. For a reentrant sector this is the larger angle.

\begin{thm}[Two-sided decay at a moving vertex]
\label{thm:vertex338}
Under \eqref{eq:sector338}, for every
\[
 \tfrac12<\alpha<\min\{1,\pi/\omega_0\}
\]
uniformly for $t$ in a sufficiently small neighborhood of $t_0$ and $x\in G(t)$,
\begin{equation}\label{eq:vertex338}
 R_0(t,x)+H_0(t,x)\le C_\alpha |x-v(t)|^\alpha .
\end{equation}
Use the interior continuous version of the past density. A common exponent $\alpha>1/2$ and constant work on each compact strip $J\Subset I$. Absolute observed factors obey the bound multiplied by the corresponding product of suprema.
\end{thm}

\begin{cor}[Approach to a vertex and nonconcentration]
\label{cor:vertex338}
Under the same hypotheses, with $J,\alpha$ as above,
\[
 \mu\{w\in K(G):\min_{t\in J}|w(t)-v(t)|\le a\}
 \le C_J a^{2\alpha}\qquad(0<a<1).
\]
If Theorem~\ref{thm:common336} applies, then $\Gamma_V\{r\in I,\ w(r)=v(r)\}=0$. Condition \eqref{eq:ball337} is not used.
\end{cor}

\begin{cor}[Edges of smoothly moving polygons]
\label{cor:edge338}
Suppose the boundary on $I$ consists of finitely many disjoint simple polygons with smoothly moving vertices, fixed incidence, positive edge lengths and interior angles in $(0,2\pi)$. Holes are allowed. Here a polygonal boundary means that locally $G(t)$ occupies one side of each open edge and one of the two sectors at each vertex. On $J\Subset I$ use a common exponent $\alpha>1/2$ from Theorem~\ref{thm:vertex338} for slightly enlarged interior sectors. On either adjacent open edge, for small $r=|z-v(t)|$, uniformly on $J$ except at observation times,
\[
 |\partial_n R_F(t,z)|+|\partial_n H_F(t,z)|\le C_F r^{\alpha-1},
 \quad
 \int_{0<|z-v(t)|<a}|\partial_n R_F\,\partial_n H_F|\,d\mathcal H^1(z)
 \le C_F' a^{2\alpha-1},
\]
where integration is along the boundary. No edge trace is asserted from the $L^2$ vertex speed alone.
\end{cor}

 The geometric exponent is illustrated in Section~\ref{supp:contact-results}. No uniform exponent up to degeneracy is claimed. See Kozlov and Nazarov~\cite{KN338} for critical exponents in fixed wedges with time-dependent coefficients. Our bound gives admissible subcritical exponents without identifying the optimum.

\paragraph{Joining conditional laws.}
\begin{cor}[Past and future independence on visible open faces]
\label{cor:join338}
For the moving boxes of Corollary~\ref{cor:identify336}, disintegrate $\Gamma_V$ given $\pi$ as $Q_{t,z}$. At $L_1\,dt\,d\mathcal H^{d-1}$ almost every interior time and visible open face point, $Q_{t,z}$ is concentrated on $w(t)=z$ and the two restrictions are independent. For bounded smooth product tests $F_-,F_+$ before and after $t$, respectively, and $x_\varepsilon=z+\varepsilon n$,
\begin{equation}\label{eq:join338}
 \begin{aligned}
 Q_{t,z}(F_-F_+)
 &=\lim_{\varepsilon\downarrow0}
 \frac{R_{F_-}(t,x_\varepsilon)}{R_0(t,x_\varepsilon)}
 \ \lim_{\eta\downarrow0}
 \frac{H_{F_+}(t,x_\eta)}{H_0(t,x_\eta)} .
 \end{aligned}
\end{equation}
The equality holds for each fixed test almost everywhere. Thus any continuous conditioned diffusion bridge on the first interval and conditioned diffusion on the second with these finite-dimensional limits from the same killed kernels give $Q_{t,z}$ when joined independently.
\end{cor}
This does not establish joining at polygonal holes or existence of path limits at every prescribed boundary point. Proofs are in Section~\ref{sec:ibpf-proofs}.

\subsubsection{Square-integrable variation in time of the entire tube}
\label{subsec:time339}
Use smooth bounded coefficients with bounded derivatives, uniform ellipticity, an interior start and a free end in any dimension. Assume nonempty slices of a bounded relatively open tube. We use the signed distance and the integrated speed bound of Definition~\ref{def:motion368}(ii)--(iv). Assume an exterior ball of common radius $\rho>0$ at every boundary point of every slice. In time assume
\begin{equation}\label{eq:time339}
 d_{G,\mathbb R^d}^{\rm sgn}(u,t)\le I_G^{(m)}(u,t),\qquad
 0\le u<t\le T,\quad 0\le m_G\in L^2(0,T).
\end{equation}
No speeds of ball centers or boundary parametrizations are specified. For $f\in L^1_{\rm loc}(\mathbb R)$ define the centered Hardy--Littlewood maximal operator by
\[
 (\mathcal M f)(t):=\sup_{h>0}\frac{1}{2h}\int_{t-h}^{t+h}|f(s)|\,ds
 \quad(t\in\mathbb R).
\]
For a function defined on $(0,T)$ we use its zero extension to $\mathbb R$ before applying $\mathcal M$. The denominator is the full interval length $2h$, even when the interval crosses an endpoint. Set
\[
 \overline{M}_G(t):=1+2(\mathcal M m_G)(t)\qquad(0<t<T).
\]
The factor two accounts for one-sided intervals. For $0<t<T$ with $\overline{M}_G(t)<\infty$ and $0\le s\le T$, $s\ne t$, put $h=|s-t|$. Then
\[
 I_G^{(m)}(s,t)
 \le\int_{t-h}^{t+h}m_G(u)\,du
 \le (\overline{M}_G(t)-1)|s-t|.
\]

\begin{thm}[Time integrability of linear boundary decay]
\label{thm:time339}
On every compact interior strip $J$, for all $t\in J$ with $\overline{M}_G(t)<\infty$ and all $x\in G(t)$,
\begin{equation}\label{eq:linear339}
 R_0(t,x)+H_0(t,x)\le C_J \overline{M}_G(t){\delta_G^{\rm in}}(t,x),\qquad
 \|\overline{M}_G\|_2\le\sqrt T+C\|m_G\|_2 .
\end{equation}
Here $C_J$ depends only on the coefficients, ellipticity, an enclosing ball, $\rho,T,J$. Moreover for all $t\in J$ and each $0<\gamma<1$,
\begin{equation}\label{eq:holder339}
 R_0(t,x)+H_0(t,x)\le C_{J,\gamma,m_G}{\delta_G^{\rm in}}(t,x)^\gamma .
\end{equation}
Both bounds extend to absolute observed factors with the product of observation suprema.
\end{thm}

\begin{thm}[Normal derivatives on slices and the single-contact formula]
\label{thm:trace339}
Under Theorem~\ref{thm:time339}, at a nonobservation time with $\overline{M}_G(t)<\infty$ let $z$ also admit an interior tangent ball, whose radius may depend on the point. With inward unit normal $n$, both $U=R_F,H_F$ satisfy
\begin{equation}\label{eq:trace339}
 \lim_{\varepsilon\downarrow0}\nabla U(t,z+\varepsilon n)
 =n\lim_{\varepsilon\downarrow0}\frac{U(t,z+\varepsilon n)}{\varepsilon}
 =n\partial_n U(t,z),\quad
 |\partial_n U(t,z)|\le C_{J,F}\overline{M}_G(t).
\end{equation}
Suppose further that at almost every interior time, except for a surface-null set, the slice locally coincides with one side of a $C^2$ graph. With $Z_\star>0$, fields and tests as in Theorem~\ref{thm:face334}, formula \eqref{eq:face334} holds on these slice-regular points. In particular,
\[
 \int_J\int_{\partial G(t)}|\partial_nR_F\,\partial_nH_F|\,
 d\mathcal H^{d-1}\,dt\le C_{J,F}'\|\overline{M}_G\|_2^2 .
\]
Surface integration omits the exceptional part. Neither smooth space-time graphs nor a uniform interior radius are required.
\end{thm}

\begin{cor}[Null sets of contact times and positions]
\label{cor:null339}
If Theorem~\ref{thm:common336} also applies under Theorem~\ref{thm:time339}, the conclusions of Theorem~\ref{thm:avoid337} hold without the $C^2$ slice assumption.
\end{cor}

Examples with square-integrable temporal motion are given in Section~\ref{supp:contact-results}.
These are separate sufficient conditions alongside Theorem~\ref{thm:intrinsic337}. An exterior ball can fail at a reentrant corner of a hole. Vertex speed and variation of the entire tube are distinct assumptions. Proofs are in Section~\ref{sec:ibpf-proofs}.

\subsubsection{Uniform slices and boundary energy on fixed domains}
\label{subsec:energy340}
We now dispense with exterior balls. Impose \eqref{eq:time339} on a bounded tube and require the following description in rigid coordinates centered at each boundary point of each slice:
\[
 |y|<r,\quad |z|<2(1+L)r,\qquad
 G(t):\ z>g_t(y),\quad g_t(0)=0,\quad {\rm Lip}(g_t)\le L .
\]
The constants $r>0,L<\infty$ are uniform. Call this the slice condition. The common chart condition additionally permits the same box and coordinates near each reference time, allowing smaller boxes and nonzero central heights at other times.
See Lemma~\ref{qlem:geom340} in Section~\ref{subsec:lem-contact}.

For an open set $O\subset\mathbb R^d$ use weak spatial derivatives and put
\[
 H^1(O)=\{u\in L^2(O):\partial_j u\in L^2(O),\ 1\le j\le d\},\quad
 \|u\|_{H^1(O)}^2=\int_O (|u|^2+|\nabla u|^2)\,dx .
\]
Write $H_0^1(O)$ for the closure of $C_c^\infty(O)$ in this norm.

Now fix a bounded Lipschitz domain $D$ in dimension $d\ge2$, outward unit normal $\nu$, $n=-\nu$, $dS=d\mathcal H^{d-1}$, $B_tu=\operatorname{div}((\sigma\sigma^{\mathsf T})\nabla u)$. Define the weak inward normal derivative $N_tu$ by
\begin{equation}\label{eq:weak340}
 -\int_{\partial D}(\nu^{\mathsf T}\sigma\sigma^{\mathsf T}\nu) N_tu\,\phi\,dS
 =\int_D(\phi B_tu+\nabla\phi^\top (\sigma\sigma^{\mathsf T})\nabla u)\,dx,\qquad \phi\in H^1(D).
\end{equation}
It agrees with $\partial_nu$ for smooth functions vanishing on the boundary.
\begin{thm}[Contact formula on a fixed Lipschitz domain]
\label{thm:energy340}
Assume smooth bounded coefficients with bounded derivatives, uniform ellipticity, an interior start, a free end and $Z_\star>0$. Use the observation product $F$ and factors $R_F,H_F$ of Theorem~\ref{thm:face334}. On each piece $I$ of a compact interior strip split at observations, both $U=R_F,H_F$ satisfy
\[
 U\in L^\infty(I;H_0^1(D)),\quad
 \partial_tU,B_tU\in L^2(I\times D),\quad N_tU\in L^2(I\times\partial D,dt\,dS).
\]
For smooth fields $\mathsf V$ supported in interior time and satisfying \eqref{eq:CP}, the boundary product is absolutely integrable and
\begin{equation}\label{eq:fixed340}
 \mathbb{E}_{Q_\star}[D_{\mathsf V}F]=\mathbb{E}_{Q_\star}[FS_{\mathsf V}]
 -\frac1{2Z_\star}\int_0^T\int_{\partial D}
 (\mathsf V\cdot n)(\nu^{\mathsf T}\sigma\sigma^{\mathsf T}\nu) N_tR_F\,N_tH_F\,dS\,dt .
\end{equation}
\end{thm}
Corollary~\ref{cor:move341} treats the moving formula. We do not assert pointwise gradient limits or bridge concatenation.

\subsubsection{Energy on moving domains using slice-wise coordinates}
\label{subsec:move341}
Use the preceding slice condition and \eqref{eq:time339}. Neither common charts nor tangent balls are required. Write $dS_t=d\mathcal H^{d-1}|_{\partial G(t)}$.
See Lemma~\ref{qlem:inner341} in Section~\ref{subsec:lem-contact}.

For elapsed time $0\le l\le h$, $t=t_0\pm l$, use the forward adjoint evolution for the plus sign and the backward evolution for the minus sign. Denote the killed evolution from $v$ by $U(l)$, its spatial zero extension by $\widetilde U$ and the weak normal derivative on $G(t)$ in \eqref{eq:weak340} by $N_t$. Measure volume and boundary terms together by
\[
\begin{aligned}
 \mathcal E_w(U)={}&\sup_{0<l\le h}w(l)\|\widetilde U(l)\|_{H^1(\mathbb R^d)}^2\\
 &+\int_0^h w(l)\big(\|\partial_l\widetilde U\|_{L^2(\mathbb R^d)}^2
 +\|B_tU\|_{L^2(G(t))}^2+\|N_tU\|_{L^2(\partial G(t),dS_t)}^2\big)\,dl .
\end{aligned}
\]
\begin{thm}[Moving-domain estimates in both time directions]
\label{thm:move341}
Under the coefficient assumptions of Theorem~\ref{thm:energy340}, $U(l)\in H_0^1(G(t))$ for $l>0$ and
\begin{equation}\label{eq:energy341}
\begin{aligned}
 \mathcal E_1(U)&\le C_G\|v\|_{H^1(G(t_0))}^2 &&(v\in H_0^1(G(t_0))),\\
 \mathcal E_{w_1}(U)&\le C_G\|v\|_{L^2(G(t_0))}^2,\quad w_1(l)=l &&(v\in L^2(G(t_0))).
\end{aligned}
\end{equation}
One may take $C_G=C\exp(C\|m_G\|_2^2)$ with $C$ depending only on dimension, the time horizon, coefficient and ellipticity bounds and slice chart constants.
\end{thm}

\begin{cor}[Single-contact formula for moving Lipschitz slices]
\label{cor:move341}
For the moving evolution of Theorem~\ref{thm:move341}, with its coefficient assumptions, retain the start, end, positive survival, observation and field assumptions of Theorem~\ref{thm:energy340}. Then
\begin{equation}\label{eq:contact341}
 \mathbb{E}_{Q_\star}[D_{\mathsf V}F]=\mathbb{E}_{Q_\star}[FS_{\mathsf V}]
 -\frac1{2Z_\star}\int_0^T\!\int_{\partial G(t)}
 (\mathsf V\cdot n)(\nu^{\mathsf T}\sigma\sigma^{\mathsf T}\nu) N_tR_F\,N_tH_F\,dS_t\,dt .
\end{equation}
Here $n=-\nu$ is the inward unit normal of each slice.
\end{cor}
Constant positive definite covariance matrices allow all translation directions. This weak trace representation entails neither pointwise gradient limits at every boundary point nor a decomposition into path laws.

\subsubsection{Local boundary measures and the single-contact formula}
\label{subsec:local343}
Use the coefficient, endpoint, positive survival, observation and field assumptions of Theorem~\ref{thm:energy340}. For nonempty slices of a bounded relatively open tube take $0\le m_G\in L^2(0,T)$ and assume
\begin{equation}\label{eq:inner344}
 \sup_{x\in\mathbb R^d}|\delta_G^{\rm in}(s,x)-\delta_G^{\rm in}(t,x)|
 \le I_G^{(m)}(s,t)\qquad(s,t\in[0,T]).
\end{equation}
Here the bound in Definition~\ref{def:motion368}(iv) is required only for the interior distance. On exterior-ball patches require a center $c$ at each slice boundary point $z$ with $|c-z|=\rho$ such that
\begin{equation}\label{eq:persist344}
 B(c,\rho-I_G^{(m)}(s,t))\subset G(s)^c\qquad(I_G^{(m)}(s,t)<\rho/2).
\end{equation}
Under \eqref{eq:time339}, taking positive parts gives \eqref{eq:inner344}, and comparison at the center gives \eqref{eq:persist344} from the exterior ball at time $t$ alone.
Localize the scalar test measuring the action of the field while keeping the field itself fixed. Set $P=\mathsf V\cdot\nabla H_F$. For smooth compactly supported tests $\phi$ in interior time put
\begin{equation}\label{eq:bulk343}
\begin{aligned}
 \mathcal I_F(\phi)
 &=\int_0^T\!\int_{G(t)}\{\phi R_F\,\dbV_{\mathsf V}\cdot\nabla H_F
\\
 &\qquad + R_F P\partial_t\phi +P\,\mathcal C_{R_F}(\phi)\}\,dx\,dt ,\\
 \mathcal C_{R_F}(\phi)
 &=(bR_F-\operatorname{div}((\sigma\sigma^{\mathsf T})R_F))\cdot\nabla\phi
 -\tfrac12 R_F (\sigma\sigma^{\mathsf T}):D_x^2\phi ,\\
 \mathcal O_F(\phi)
 &=\sum_{s_j<T}\int_{G(s_j)}\phi(s_j,x)R_{F,-}H_{F,+}
          \mathsf V(s_j,x)\cdot\nabla f_j(x)\,dx .
\end{aligned}
\end{equation}
Volume integrals are taken between observations. The term $\mathcal O_F$ records observations.
\begin{thm}[Main theorem for the first-order contact surface formula]
\label{thm:mixed343}
Near each $(t,z)\in\Sigma_G$ with $0<t<T$ assume either of the following on a space-time neighborhood, with constants local to that neighborhood.
\begin{enumerate}
\item At each slice boundary point in the neighborhood require \eqref{eq:persist344} with common radius. For almost every time the domain locally lies on one side of a $C^2$ graph there except on a surface null set.
\item Each slice boundary point in the neighborhood admits the uniform slice charts of Section~\ref{subsec:energy340}.
\end{enumerate}
Then $\mathcal I_F-\mathcal O_F$ is a signed measure carried by the lateral boundary and
\begin{equation}\label{eq:local343}
 \mathcal I_F(\phi)-\mathcal O_F(\phi)
 =\tfrac12\int_0^T\!\int_{\partial G(t)}\phi
 (\mathsf V\cdot n)(n^\top (\sigma\sigma^{\mathsf T}) n)\,\mathcal N_tR_F\,\mathcal N_tH_F\,dS_t\,dt .
\end{equation}
Use the inward derivative of \eqref{eq:trace339} for the first alternative and the local weak normal derivative of \eqref{eq:weak340} for the second. The displayed densities agree almost everywhere on overlaps. In particular,
\begin{equation}\label{eq:mixed343}
 \mathbb{E}_{Q_\star}[D_{\mathsf V}F]=\mathbb{E}_{Q_\star}[FS_{\mathsf V}]
 -\frac1{2Z_\star}\int_0^T\!\int_{\partial G(t)}
 (\mathsf V\cdot n)(n^\top (\sigma\sigma^{\mathsf T}) n)\mathcal N_tR_F\,\mathcal N_tH_F\,dS_t\,dt .
\end{equation}
\end{thm}
No common charts across time, convergence of boundary products or existence of contact measures are assumed. The formula of Theorem~\ref{thm:trace339} and Corollary~\ref{cor:move341} follow using only the first and only the second alternative, respectively. Their individual pointwise limits and energy estimates remain separate conclusions.

\begin{cor}[Two sufficient conditions and agreement of normal derivatives]
\label{cor:routes344}
With the diffusion and tests of Theorem~\ref{thm:mixed343}, either of the following implies \eqref{eq:mixed343}.
\begin{enumerate}
\item Condition \eqref{eq:ball337} and the surface nullity assumption of Theorem~\ref{thm:intrinsic337}.
\item Condition \eqref{eq:inner344} and the uniform slice charts of Section~\ref{subsec:energy340}. No exterior balls are required in this case.
\end{enumerate}
Moreover, wherever the two types of neighborhoods in the main theorem overlap, for $dt\,dS_t$ almost every point,
\[
 N_t R_F=\partial_n R_F,\qquad N_t H_F=\partial_n H_F .
\]
Agreement does not require $\mathsf V\cdot n\ne0$.
\end{cor}

\paragraph{Scope of the earlier results.}
The surface formula of Theorem~\ref{thm:trace339} uses the ball alternative. Those of Theorem~\ref{thm:energy340} and Corollary~\ref{cor:move341} use charts. Pointwise limits and volume estimates proved there remain independent inputs. Active-face balls place the finite intersections of Corollary~\ref{thm:inter335} under the first sufficient condition. The multiple-face condition is used only to verify surface nullity. For the boxes of Corollaries~\ref{cor:box334} and~\ref{cor:walls335}, the sum of absolute wall speeds controls temporal motion and both methods apply.
These inclusions concern the shared coefficient and test setting. For coefficient bounds local to a neighborhood of the bounded closed tube, cut off $b$ outside and extend $\sigma$ as $(\cos\vartheta\,\sigma,\sin\vartheta\,I_d)$, with smooth $\vartheta$ zero near the closed tube and $\pi/2$ outside the controlled region. The extra noise is independent. The solution up to exit is unchanged and ellipticity is preserved.

No radial representation, finite corner count or common time axis for the charts is needed. Neither alternative is uniform near the collapsing notch in Lemma~\ref{qlem:notch342}. Its counterexample concerns the trace estimate for general functions.

Theorem~\ref{thm:face334} is a separate criterion based on analytical properties of the factors. The vertex rates in Corollary~\ref{cor:edge338}, independence in Corollary~\ref{cor:join338}, and initial-value derivatives and path measures in Theorem~\ref{thm:edge330} do not follow from the surface identity alone. The higher-order path-functional result of Theorem~\ref{thm:onecontact} also remains separate.

\subsubsection{Bridges to prescribed interior points and decomposition at contact}
\label{subsec:exit345}
Retain the tube, coefficients, interior start $a$, field and product observations of Theorem~\ref{thm:mixed343}. Take $e=\star$ or a prescribed $e=c\in G(T)$. With the interior killed kernel $\kG$ write
\[
 Z_\star=P_{0,a}(\tau^G_0>T),\qquad Z_c=\kG(0,a;T,c),\qquad
 Q_e=Q^{a,e}_{[0,T]},\qquad Z_e>0 .
\]
Bridge normalization uses a density. Keep the past factor $R_F$. In the future factor $H_F^e$ use as the last evolution from $(s,x)$
\[
 H_0^\star(s,x)=\int_{G(T)}\kG(s,x;T,y)\,dy,\qquad
 H_0^c(s,x)=\kG(s,x;T,c).
\]
For a terminal observation multiply inside the integral by $f_j(y)$ or use the factor $f_j(c)$ at the prescribed end. Subscript $0$ denotes the empty product. Put $d\lambda=dt\,dS_t$.
\begin{thm}[Analytic single-contact formula for free and pinned interior ends]
\label{thm:pin345}
For each such end, \eqref{eq:local343} holds with $H_F$ replaced by $H_F^e$, and
\begin{equation}\label{eq:pin345}
 \mathbb{E}_{Q_e}[D_{\mathsf V}F]
 =\mathbb{E}_{Q_e}[F S_{\mathsf V}]
 -\frac1{2Z_e}\int_{\latG}(\mathsf V\cdot n)(n^{\mathsf T}\sigma\sigma^{\mathsf T}n)
       \mathcal N_t R_F\,\mathcal N_t H_F^e\,d\lambda .
\end{equation}
It suffices to evaluate \eqref{eq:score} up to just after the time support of the field.
\end{thm}

The following interpretation adds no hypothesis to the preceding identity. On the left run the diffusion from $a$ to first exit. On the right run the diffusion with $b_-,(\sigma\sigma^{\mathsf T})$ of Lemma~\ref{qlem:dual338} backward from physical time $T$. Start with $\mathbf1_{G(T)}dy$ for $e=\star$ and $\delta_c$ for $e=c$. If $\widehat\tau$ is elapsed time to reverse exit, weight the reverse path measure by
\[
 \exp\!\left(\int_0^{\widehat\tau}
 c_-(T-u,\widehat X_u)\,du\right).
\]
Retain only exits at interior times. Disintegrate both measures by physical exit time and position $(t,z)$ to get conditional path laws $K^-_{t,z}$ and $K^{+,e}_{t,z}$, restoring physical time order on the right.
\begin{thm}[Decomposition by two exit distributions]
\label{thm:join345}
The two exit distributions are respectively
\begin{equation}\label{eq:exit345}
 \tfrac12 (n^{\mathsf T}\sigma\sigma^{\mathsf T}n)\mathcal N_t R_0\,d\lambda,\qquad
 \tfrac12 (n^{\mathsf T}\sigma\sigma^{\mathsf T}n)\mathcal N_t H_0^e\,d\lambda .
\end{equation}
Define the positive measure
\[
 d\Lambda^{\rm base}_e=\frac{(n^{\mathsf T}\sigma\sigma^{\mathsf T}n)}{2Z_e}\mathcal N_t R_0\,\mathcal N_t H_0^e\,d\lambda .
\]
It is locally finite in interior time. For $\Lambda^{\rm base}_e$ almost every $(t,z)$ let $K^e_{t,z}$ concatenate the two independent pieces at $z$. Paths are continuous and interior except at $t$. For each product test, as measures,
\begin{equation}\label{eq:glue345}
 \frac{(n^{\mathsf T}\sigma\sigma^{\mathsf T}n)}{2Z_e}\mathcal N_t R_F\,\mathcal N_t H_F^e\,d\lambda
 =K^e_{t,z}(F)\,d\Lambda^{\rm base}_e .
\end{equation}
Thus the term subtracted in \eqref{eq:pin345} is $\int_{\latG}(\mathsf V\cdot n)K^e_{t,z}(F)\,d\Lambda^{\rm base}_e$.
\end{thm}

\begin{cor}[Identification by inward normal approach]
\label{cor:approach345}
On regular slice points of the exterior-ball patches, for $\Lambda^{\rm base}_e$ almost every point put $x_u=z+un(t,z)$. In the uniform topology of continuous paths,
\[
 Q^{a,x_u}_{[0,t]}\Longrightarrow K^-_{t,z},\qquad
 Q^{x_v,e}_{[t,T]}\Longrightarrow K^{+,e}_{t,z}
 \qquad(u,v\downarrow0).
\]
The limits are independent of each other's rates. The left piece is thus a conditioned diffusion bridge ending on the boundary. The right piece starts on the boundary and is a conditioned diffusion for a free end or a conditioned bridge for a pinned end. We do not infer identification along arbitrary interior sequences on chart-only patches.
\end{cor}

Section~\ref{supp:disappearing-corners} gives the corresponding deformations into an annulus.

\subsubsection{Slice tangent planes and weak limits of contact paths}
\label{subsec:nt346}
Fix the contact time $t$. At $z\in\partial G(t)$ with inward normal $n=n(t,z)$, a non-tangential approach means that $x\in G(t)$ satisfies, for some finite $C$,
\[
 x\longrightarrow z,\qquad |x-z|\le C{\delta_G^{\rm in}}(t,x).
\]
\begin{thm}[Non-tangential limits on chart patches]
\label{thm:nt346}
Under Theorem~\ref{thm:pin345} consider the chart patches. For each fixed product observation, at $\lambda$ almost every point both $U=R_F,H_F^e$ satisfy
\begin{equation}\label{eq:nt346}
 U(t,x)=N_tU(z)\,n\cdot(x-z)+o(|x-z|)
\end{equation}
along non-tangential approaches. Furthermore, for each fixed $e$, at $\Lambda^{\rm base}_e$ almost every such point, independently along non-tangential approaches $x,y\to z$,
\begin{equation}\label{eq:law346}
 Q^{a,x}_{[0,t]}\Longrightarrow K^-_{t,z},
 \qquad Q^{y,e}_{[t,T]}\Longrightarrow K^{+,e}_{t,z}
\end{equation}
in the uniform topology. In particular for $x=y=z+un$ the independent concatenation converges weakly to $K^e_{t,z}$.
\end{thm}
Together with Corollary~\ref{cor:approach345} this identifies the laws by normal approach $\Lambda^{\rm base}_e$ almost everywhere on the entire lateral boundary. Here $\lambda=dt\,dS_t$. We make no assertion for every prescribed boundary point, tangential approaches or varying contact times. Neither Theorem~\ref{thm:pin345} nor Theorem~\ref{thm:join345} uses this convergence.

\paragraph{Interior transition densities and sampling.}
For a free end or a prescribed interior end the transition density at $0<s<v<T$ is
\begin{equation}\label{eq:sim346}
 p_G^e(s,x;v,y)=\kG(s,x;v,y)\frac{H_0^e(v,y)}{H_0^e(s,x)}
 \qquad(H_0^e(s,x)>0).
\end{equation}
Divide the joint density at successive times in \eqref{eq:fdd-free} or \eqref{eq:fdd-bridge} by the earlier marginal on its positive set. Kernel composition gives mass one and specifies the same transition for any start with positive denominator. For a contact point $(t,z)$ put $z_u=z+un$. On the left start at $a$ and use the formula with $H_0^e(s,x)$ replaced by $\kG(s,x;t,z_u)$ throughout. Independently start the right piece at $z_u$ and use \eqref{eq:sim346}. Include $t$ in the grid and set prescribed ends deterministically. The common point $z_u$ avoids a jump. This gives a grid sampling rule when killed kernels can be evaluated. Rates in $u$, numerical kernel errors and sampling the contact point itself are separate questions.
Explicitly, for $0<s<v<t$ on the left and $t<s<v<T$ on the right the densities on positive denominators are respectively
\[
 \kG(s,x;v,y)\frac{\kG(v,y;t,z_u)}{\kG(s,x;t,z_u)},
 \qquad
 \kG(s,x;v,y)\frac{H_0^e(v,y)}{H_0^e(s,x)} .
\]
Use $(s,x)=(0,a),(t,z_u)$ for the respective first transitions. Weak convergence on continuous paths gives joint convergence on each fixed grid. We never substitute a boundary point into a ratio of two vanishing quantities.

\begin{cor}[Grid densities conditional on contact]
\label{cor:grid346}
Write $j^+(s,x;t,z)$ for the first-exit density relative to $\lambda$ going forward in physical time from $(s,x)$ and $j^-(s,x;t,z)$ for the weighted exit density going backward. Use the weight of Theorem~\ref{thm:join345} from time $s$ in the latter. Set $\widehat j_e(t,z)=(n^{\mathsf T}\sigma\sigma^{\mathsf T}n)\mathcal N_t H_0^e/2$. On a fixed finite grid, for $\Lambda^{\rm base}_e$ almost every contact, the transition density on the left for $s<v<t$ and the initial density on the right for $t<v<T$ are
\begin{equation}\label{eq:grid346}
 \kG(s,x;v,y)\frac{j^+(v,y;t,z)}{j^+(s,x;t,z)},
 \qquad
 \frac{j^-(v,y;t,z)H_0^e(v,y)}{\widehat j_e(t,z)} .
\end{equation}
Start the left piece at $(0,a)$ and continue the right piece by \eqref{eq:sim346}. Ratios specify versions on positive denominators almost everywhere for the corresponding grid marginals.
\end{cor}

\subsubsection{Common scores from first exits and a one-contact formula of arbitrary order}
\label{subsec:common350}
Fix $e$ under Theorem~\ref{thm:pin345}. On a closed time band $J\Subset(0,T)$ use the weighted area $\mu$ of Section~\ref{subsec:sample348} and put $p_1=\mathcal N_tR_0,\ p_2=\mathcal N_tH_0^e$. Write
\[
 \Pi_{e,J}(dw)=\int_{t\in J}K^e_{t,z}(dw)\,\Lambda^{\rm base}_e(dt,dz),
 \qquad d\Lambda^{\rm base}_e=Z_e^{-1}p_1p_2\,d\mu .
\]
Work near the closure of the tube, using smooth spatial cutoffs outside it when necessary. For a smooth column vector $\alpha$ and scalar $g$ with compact interior time support put
\[
 I(\alpha,g)=\int_0^T\alpha(s,X_s)\circ dX_s+\int_0^Tg(s,X_s)\,ds .
\]
Let $I_N$ use \eqref{eq:strat} and left time sums on $2^N$ equal intervals.

See Lemma~\ref{qlem:exit351} in Section~\ref{subsec:lem-contact}.

See Lemma~\ref{qlem:score350} in Section~\ref{subsec:lem-contact}.

\begin{thm}[A one-contact formula of every finite order on mixed boundary patches]
\label{thm:repeat350}
For the tube and diffusion of Theorem~\ref{thm:pin345} take smooth fields $\mathsf V_1,\ldots,\mathsf V_m$ each as in that theorem, with compact interior time support and \eqref{eq:CP}. Take $S_i$ from \eqref{eq:score}. Compute the derivative symbol $\mathfrak d_i$ on expressions involving line integrals by the product rule and
\begin{equation}\label{eq:pull350}
\begin{aligned}
 \mathfrak d_i I(\alpha,g)
 &=I\big((D_x\alpha)\mathsf V_i+(D_x\mathsf V_i)^\top\alpha,\
            \nabla g\cdot\mathsf V_i+\alpha\cdot\partial_t\mathsf V_i\big),\\
 \Pw_0&=1,\qquad \Pw_j=S_j\Pw_{j-1}-\mathfrak d_j\Pw_{j-1}.
\end{aligned}
\end{equation}
For $F\in C_b^m(C([0,T];\mathbb R^d);\mathbb R)$ put $F_{>j}=D_{\mathsf V_{j+1}}\cdots D_{\mathsf V_m}F$, with $F_{>m}=F$. Here $\latG=\{(t,z):0<t<T,\ z\in\partial G(t)\}$. For each integrable path functional $H$ use
\[
 K^e_{t,z}(H)=\int_{C([0,T];\mathbb R^d)}H(w)\,K^e_{t,z}(dw)
 \quad\text{for }\Lambda^{\rm base}_e\text{-a.e. }(t,z)\in\latG .
\]
Then
\begin{equation}\label{eq:repeat350}
\begin{aligned}
 \mathbb{E}_{Q_e}[D_{\mathsf V_1}\cdots D_{\mathsf V_m} F]
 &=\mathbb{E}_{Q_e}[\Pw_m F]\\
 &\quad-\sum_{j=1}^m\int_{\latG}
 (\mathsf V_j(t,z)\cdot n(t,z))\,
 K^e_{t,z}(\Pw_{j-1}F_{>j})\,d\Lambda^{\rm base}_e(t,z).
\end{aligned}
\end{equation}
All terms are absolutely integrable. The rule $\mathfrak d_i$ acts on the displayed expressions. It does not differentiate arbitrary modifications on null sets.
\end{thm}

\paragraph{Agreement on the common domain.} On the overlap with Theorem~\ref{thm:onecontact} (I), when classical inward derivatives give the weak traces, taking $F=1$ in \eqref{eq:glue345} and multiplying by the normal component gives \eqref{eq:contact}. Product tests give the same pair of traces. A countable determining class identifies the conditional kernels almost everywhere on the positive-density set. No comparison is needed on the zero-density set. This interior-band argument does not cover all endpoint directions of (II) or all scalar hypotheses of (III).
At order two the interior weight is $S_2S_1-\mathfrak d_2S_1$ and the two contact tests are $D_{\mathsf V_2}F,S_1F$. This argument bypasses the bounded marginal domination of Lemma~\ref{lem:J-line} and makes no assertion of convergence of the contact sums in every finite moment. The derivatives act on the original test. A multiple-contact expansion would require further analysis of the contact kernels.

Section~\ref{supp:contact-results} gives a disk example showing the necessity of the time component.

\clearpage

\subsection{Hariya's formula for Brownian bridges in a fixed domain}\label{subsec:Hariya}

Let $T=1$, $G(t)=D$ for a bounded connected open set $D\subset\mathbb R^d$, and $a,c\in D$.
Use $b(t,x)=0$ and $\sigma(t,x)=I_d$ for $(t,x)\in[0,1]\times\mathbb R^d$.
By Remark~\ref{rem:noise-dimension}, the law is the same for any Borel diffusion coefficient
satisfying $(\sigma\sigma^{\mathsf T})(t,x)=I_d$. We use the constant coefficient to check the smoothness assumptions.
Let $\mathbb W_c$ be the law of the $d$-dimensional standard Brownian bridge from $a$ to $c$,
that is, the law of $t\mapsto a+t(c-a)+B_t-tB_1$ for a standard Brownian motion $B$, and let
$K(G)=\Surv{[0,1]}{G}$. Then the law of the conditioned diffusion bridge and the connection mass
are
\[
 Q^{a,c}_{[0,1]}(F)=\frac{\mathbb{E}_{\mathbb W_c}[\mathbf1_{K(G)}(X)F]}{\mathbb W_c(K(G))},\qquad
 \mathcal Z^{a,c}_{[0,1]}=\kG(0,a;1,c)=\pfree(0,a;1,c)\,\mathbb W_c(K(G)).
\]
The entrance and exit factors are $\rhoF a(r,y)=\kG(0,a;r,y)$ and
$\rhoB c(r,y)=\kG(r,y;1,c)=\kG(0,c;1-r,y)$ (by time homogeneity and the symmetry of the
Brownian kernel). For $0<r<1$ and $z\in\partial D$ where the normal exists,
$\nin(z)^{\mathsf T}(\sigma\sigma^{\mathsf T})(r,z)\nin(z)=1$.
Take $h(t)=\int_0^t\dot h(v)\,dv$ with $\dot h\in L^2((0,1);\mathbb R^d)$ and $h(1)=0$.
Then
$I(h)=\int_0^1\dot h(t)\cdot dX_t$ denotes the Wiener integral under $\mathbb W_c$ (since
$\int_0^1\dot h(t)\,dt=0$, $I(h)=\int_0^1\dot h(t)\cdot dB_t$).
The test functionals are $F(w)=f(\ell_1(w),\ldots,\ell_N(w))$ with
$f\in C^1_b(\mathbb R^N;\mathbb R)$ and bounded linear functionals
$\ell_j:\PathSp{[0,1]}\to\mathbb R$.

\begin{enumerate}[label=(\roman*)]
\item\emph{Relationship with the distribution-type formula}.
The field $\mathsf V(t,x)=h(t)$ is continuous and $D_x\mathsf V(t,x)=0$.
Since $\|DF(w)\|\le\sum_{j=1}^N\|\partial_j f\|_\infty\|\ell_j\|$,
Theorem~\ref{thm:distribution}(i) applies with $m=1$ and $\mu=Q^{a,c}_{[0,1]}$.
Multiplying by $\mathbb W_c(K(G))$ gives
\[
\begin{aligned} \int_{K(G)}DF(w)[h]\,\mathbb W_c(dw)&=-\mathbb W_c(K(G))\langle\mathfrak d_h Q^{a,c}_{[0,1]},F\rangle\\
 &=\lim_{\epsilon\downarrow0}\int_{K(G)}\frac{F(w+\epsilon h)-F(w-\epsilon h)}{2\epsilon}\,\mathbb W_c(dw).\end{aligned}
\]
\item\emph{Relationship with the one-contact-type formula}.
Suppose $\partial D$ is smooth and $h\in C^\infty_c((0,1);\mathbb R^d)$.
The identity map $\Theta_t(x)=x$ and the constant coefficients give
Assumption~\ref{as:smooth}(a),(b). Lemma~\ref{lem:smooth-sufficient}(i),(iv),(vi)
gives (c) and the laws of both contact pieces.
Since $D_x\mathsf V(t,x)=0$, both sides of \eqref{eq:CP} vanish, proving (d).
By \eqref{eq:alpha}, $\dbV_h(t,x)=\alpha_h(t,x)=\dot h(t)$ and $\alpha_h^0(t,x)=0$.
Thus $S_h=I(h)$. Apply Theorem~\ref{thm:onecontact}(I) and multiply \eqref{eq:first}
by $\mathbb W_c(K(G))$. Since $\mathbb W_c(K(G))/\mathcal Z^{a,c}_{[0,1]}=1/\pfree(0,a;1,c)$, we obtain
\begin{multline}\label{eq:Hariya-form}
 \int_{K(G)}DF(w)[h]\,\mathbb W_c(dw)=\int_{K(G)}F(w)\,I(h)(w)\,\mathbb W_c(dw)\\
 -\frac{1}{2\pfree(0,a;1,c)}\int_0^1\!\!\int_{\partial D}\bigl(h(r)\cdot\nin(z)\bigr)\,\mathbb{E}_{\Qtouch{a,c}_{r,z}}[F]\,
 \partial^{(2)}_{\mathbf n_{\mathrm{in}}}\kG(0,a;r,z)\\
 \times\partial^{(2)}_{\mathbf n_{\mathrm{in}}}\kG(0,c;1-r,z)\,\mathcal H^{d-1}(dz)\,dr .
\end{multline}
\item\emph{Identification with the representation of Hariya}.
Under Setting~\ref{set:Hariya} and Assumption~\ref{as:Hariya} (Hariya's conditions (A0)--(A2)), Fact~\ref{fact:Hariya}(i) shows that the
joint density of the first exit time and the exit position of Brownian motion starting from
$x\in\{a,c\}$ is
$P_x(\tau_D\in dv,\ B_{\tau_D}\in dz)=\frac12\partial^{(2)}_{\mathbf n_{\mathrm{in}}}\kG(0,x;v,z)\,dv\,\mathcal H^{d-1}(dz)$.
On smooth bounded domains this also follows from \eqref{eq:exit262}.
For smooth $D$, Fact~\ref{fact:dirichlet} gives (A1) and the kernel estimates
for (A0). Here is the justification even for $f\in C(D)$ with
$P_t^D|f|(x)<\infty$. Put $d_D(y)=\operatorname{dist}(y,\partial D)$.
Positivity in the connected domain and the parabolic Hopf lemma at time
$t>0$ give $k_D(t;x,y)\ge c_{t,x}d_D(y)$ by compactness and continuity of
the inward derivative. For $t'$ near $t$ split the kernel at the fixed
time $t/2$ measured from the terminal end. The factor adjacent to $y$
is bounded by $C_t d_D(y)$ by Lemma~\ref{lem:kernel-gauss}(ii).
The other factor and its first time and first two space derivatives
are uniformly bounded since $t'-t/2\ge t/4$ for $|t'-t|<t/4$.
Thus $C_t d_D(y)|f(y)|$ is an integrable majorant after differentiation.
For (A2), smooth boundary data are uniformly dense in $C(\partial D;\mathbb R)$
and have harmonic extensions in $C^2(D)\cap C^1(\overline D)$.
On these domains, for almost every $(r,z)$ with respect to the contact measure, the left piece of $\Qtouch{a,c}_{r,z}$ is the piece of Brownian motion started at $a$
conditioned to exit first at time $r$ at position $z$, and the right piece is the time
reversal of the piece of Brownian motion started at $c$ conditioned to exit first at time
$1-r$ at position $z$. Integrating the boundary term of \eqref{eq:Hariya-form} first in $r$
for $\mathcal H^{d-1}$-almost every $z$, we obtain the pointwise boundary representation of Theorem~1.1 of Hariya
(Fact~\ref{fact:Hariya}). Indeed, for $0<t_1<\cdots<t_j<r$, the Markov property and (i) of
Fact~\ref{fact:Hariya} give the conditional density of the left observations
at $y_1,\ldots,y_j\in D$ as
\[
 \left(\prod_{i=1}^j k_D(t_i-t_{i-1};y_{i-1},y_i)\right)
 \frac{q_{y_j}(r-t_j,z)}{q_a(r,z)},\qquad (t_0,y_0)=(0,a).
\]
The factors $1/2$ cancel. The same calculation from $c$ applies on the right.
The denominators are positive almost everywhere for the product contact measure.
Using rational observation times gives equality of the two path laws
on one set of full contact measure.
Convergence along an approach sequence also requires (A) and (B) of Proposition~\ref{prop:law-NS}.
Hariya allows any bounded domain satisfying the divergence theorem and (A0)--(A2). The
directions range over the full Cameron--Martin space of the bridge.
For smooth $D$ and $h\in C^2([0,1];\mathbb R^d)$ with $h(0)=h(1)=0$,
$\mathcal U_b(t,x)=0$ and the preceding checks give Assumption~\ref{as:gradient}(a)--(c),(f).
Theorem~\ref{thm:onecontact}(II) therefore gives \eqref{eq:Hariya-form}.
For smooth $D$ we can also pass directly from (ii) to the full Cameron--Martin space.
Choose $h_k\in C^\infty_c((0,1);\mathbb R^d)$ with $\dot h_k\to\dot h$ in $L^2$. Then
\[
 \|h_k-h\|_\infty\le\|\dot h_k-\dot h\|_{L^2},\qquad
 \mathbb{E}_{\mathbb W_c}|I(h_k)-I(h)|^2=\|\dot h_k-\dot h\|_{L^2}^2 .
\]
These bounds give convergence of the two integrals over $K(G)$.
For the boundary term, put $d_a=\operatorname{dist}(a,\partial D)>0$ and $d_c=\operatorname{dist}(c,\partial D)>0$.
With $q_a,q_c$ as in Setting~\ref{set:Hariya}, Lemma~\ref{lem:kernel-gauss}(v) gives, for $0<r<1$ and $z\in\partial D$,
\[
 q_a(r,z)q_c(1-r,z)\le C[r(1-r)]^{-(d+1)/2}\exp\{-c_0d_a^2/r-c_0d_c^2/(1-r)\}.
\]
The right-hand side is integrable against $dr\,\mathcal H^{d-1}(dz)$ since the boundary has finite surface measure. Uniform convergence of $h_k$ therefore suffices for passage to the boundary integral.
\end{enumerate}

\subsection{The formula of Funaki and Ishitani between two moving curves}\label{subsec:FI}

In this subsection, let $d=1$, $T=1$, $b(t,x)=0$ and $(\sigma\sigma^{\mathsf T})(t,x)=1$ (for example,
$d_{\mathrm W}=1$ and $\sigma(t,x)=1$), and let $g^\pm\in W^{1,p_0}(0,1)$ for some $p_0>2$,
$g^-(t)<g^+(t)$ and $G(t)=(g^-(t),g^+(t))$ for $0\le t\le1$. Let $a\in G(0)$ and $e=\star$ or $e=c\in G(1)$,
let $\mathbb W_\star$ be the law of Brownian motion starting from $a$, $\mathbb W_c$ the law
of the Brownian bridge from $a$ to $c$, and $K(G)=\Surv{[0,1]}{G}$.
Then $Q^{a,e}_{[0,1]}=\mathbf1_{K(G)}(X)\mathbb W_e/\mathbb W_e(K(G))$.

\begin{enumerate}[label=(\roman*)]
\item\emph{Equality of the open and closed band probabilities}.
We have $\mathbb W_e\{g^-(t)\le X_t\le g^+(t)\ (0\le t\le1)\}=\mathbb W_e(K(G))$.
Indeed, since $\dot g^\pm\in L^{p_0}(0,1)\subset L^2(0,1)$, the Cameron--Martin theorem shows
that the law of Brownian motion minus each wall is equivalent to the law of Brownian motion
starting from the same initial value $a-g^\pm(0)$, and the event $\{\min_{0\le t\le1}(X_t-g^-(t))=0\}$ of
touching the lower wall without crossing it has probability zero by the continuity of the
distribution of the minimum of Brownian motion (and similarly for the upper wall).
For $e=c$ any contact must occur before time $1$, since $c\in G(1)$. On each
$[0,1-1/n]$, $n\ge2$, the bridge law is absolutely continuous with respect to Brownian motion.
The countable union of the corresponding null events is null.
\item\emph{First order}. Let $F\in C_b^1(C([0,1];\mathbb R);\mathbb R)$.
Take $h(t)=\int_0^t\dot h(v)\,dv$ with $\dot h\in L^2(0,1)$, imposing $h(1)=0$ if $e=c$.
In Assumption~\ref{as:scalar}, $\bar\sigma(t,x)=1$ and $\mathsf s(t,x)=x$ give
$\beta(t,x)=0$ and $\ell^\beta(w)=0$. With $\mathsf V_1(t,x)=h(t)$,
Definition~\ref{def:scalar-contact} and (i) give
\[
 \begin{aligned}
 c_\star&=1,\quad c_c=\pfree(0,a;1,c),&
 \mathcal M_e(1)&=c_e\mathbb W_e(K(G)),\\
 \nu_e^\eta(r)&=c_e\lambda_e^\eta(r)\quad(0<r<1),&
 S_1&=I(h)=\int_0^1\dot h(t)\,dX_t .
 \end{aligned}
\]
Apply Theorem~\ref{thm:onecontact}(III) with $m=1$.
Substituting \eqref{eq:scalar-contact} in \eqref{eq:first} and multiplying by $\mathbb W_e(K(G))$ gives
\begin{equation}\label{eq:FI-form}
 \begin{split}
 \int_{K(G)}DF(w)[h]\,\mathbb W_e(dw)={}&\int_{K(G)}F(w)\,I(h)(w)\,\mathbb W_e(dw)\\
 &+\sum_{\eta\in\{+,-\}}\varepsilon_\eta\int_0^1h(r)\,\lambda^\eta_e(r)\,\mathbb{E}_{\Qtouch{a,e}_{r,g^\eta(r)}}[F]\,dr.
 \end{split}
\end{equation}
For $\varphi\in C_b^1(L^2(0,1);\mathbb R)$, let $F(w)=\varphi(w)$ on continuous paths.
Since $\|w\|_{L^2(0,1)}\le\|w\|_\infty$, this restriction belongs to the test class above and
$DF(w)[h]=\langle\nabla\varphi(w),h\rangle_{L^2(0,1)}$.
Thus \eqref{eq:FI-form} recovers both formulae of Funaki and Ishitani in Fact~\ref{fact:FI}
for the pinned end ($e=c$) and the free end ($e=\star$).
Here the contact paths are constructed directly from the laws of the pieces in
Fact~\ref{fact:FI} according to Definition~\ref{def:scalar-contact}.
For walls of Sobolev regularity in time, there is no need to use normal traces of smooth outer
domains. The signs on the upper wall ($\eta=+$) and the lower wall ($\eta=-$) are opposite
because the inward normals are $\nin(r,g^\pm(r))=\mp1$.
\item\emph{Extension to the second order and the necessity of centering}.
Take $F\in C_b^2(C([0,1];\mathbb R);\mathbb R)$ and let $h_1,h_2$ satisfy the conditions on $h$ in (ii).
Apply Theorem~\ref{thm:onecontact}(III) with $m=2$ and $\mathsf V_i(t,x)=h_i(t)$.
Let $C_{12}=\int_0^1\dot h_1(t)\dot h_2(t)\,dt$.
Since $D_{\mathsf V_2}I(h_1)=C_{12}$, we have $\Pw_1=I(h_1)$ and $\Pw_2=I(h_1)I(h_2)-C_{12}$, and
\eqref{eq:higher} becomes
\begin{align}
 \mathbb{E}_{Q^{a,e}_{[0,1]}}[D_{\mathsf V_1}D_{\mathsf V_2}F]={}&\mathbb{E}_{Q^{a,e}_{[0,1]}}\bigl[F(I(h_1)I(h_2)-C_{12})\bigr]\notag\\ & 
 +\sum_{\eta\in\{+,-\}}\varepsilon_\eta\int_0^1\frac{h_1(r)\lambda^\eta_e(r)}{\mathbb W_e(K(G))}\mathbb{E}_{\Qtouch{a,e}_{r,g^\eta(r)}}[D_{\mathsf V_2}F]\,dr\notag\\
 &+\sum_{\eta\in\{+,-\}}\varepsilon_\eta\int_0^1\frac{h_2(r)\lambda^\eta_e(r)}{\mathbb W_e(K(G))}\mathbb{E}_{\Qtouch{a,e}_{r,g^\eta(r)}}[I(h_1)F]\,dr.\label{eq:FI-second}
\end{align}
In the last term, the interior weight $I(h_1)=\int_0^1\dot h_1(t)\,dX_t$ is
integrated over paths touching a wall at time $r$. Measure distance from that wall,
reversing the left piece so that both pieces start at contact. The flat reference
process $\varrho$ is a three-dimensional Bessel bridge or a Brownian meander.
Its mean $\bar\varrho(v)$ at elapsed time $v$ satisfies
$|\bar\varrho'(v)|\le C(1+v^{-1/2})$ (the constant depends on the lengths of the pieces and on
the distances from the endpoints to the walls; see Appendix~\ref{app:scalar}).
The singularity can prevent integration at a fixed contact time. For a meander of length $q$,
differentiate the mean in Appendix~\ref{app:scalar} and choose $f_q$ as follows.
\[
 \bar\varrho'(v)=\sqrt{\frac{2}{\pi v}}\sqrt{1-v/q},\qquad
 f_q(v)=\frac{1}{\sqrt v\log(q/v)}\quad(0<v<q/2).
\]
Extend $f_q$ by zero to $[0,q]$. Then $\int_0^q f_q(v)^2\,dv=1/\log 2$,
whereas $\int_0^q f_q(v)\bar\varrho'(v)\,dv=\infty$.
We first integrate against $\varrho-\bar\varrho$ as in \eqref{hi136:center}.
The convex comparison of Funaki, Hariya and Yor for this centered integral is recalled in Fact~\ref{fact:FI-BL}.
After restoring the mean, the two orientations and the wall motion, we average over $r$.
Young's inequality in \eqref{hi136:average} controls the singular part.
In particular, \eqref{hi136:moment} with $k=1$ gives
\[
 \sum_{\eta\in\{+,-\}}\int_0^1\lambda_e^\eta(r)
 \mathbb E_{\Qtouch{a,e}_{r,g^\eta(r)}}[|I(h_1)|]\,dr
 \le C\|\dot h_1\|_{L^2(0,1)} .
\]
In this way, each term of \eqref{eq:FI-second} is absolutely
integrable. Formula \eqref{eq:FI-second} is obtained by the iteration in
Appendix~\ref{app:scalar}. A representation exhibiting the two contact times explicitly is
given in (iv) below.
\item\emph{Second-order formula exhibiting two contact times}.
First suppose $g^\pm\in C^2[0,1]$. Let $0<r<s<1$, and let $\eta,\zeta\in\{+1,-1\}$ be the signs of the walls at the respective
times ($g^{+1}=g^+$, $g^{-1}=g^-$). Fix $z=g^\eta(r)$ and $y=g^\zeta(s)$.
Write the law obtained by connecting three
independent restricted path pieces in time order as
\begin{equation}\label{eq:FI-three}
 Q_{r,s}^{a,e;\eta,\zeta}(F)
 =\mathbb{E}\!\left[F\!\left(X_{[0,r]}^{a,z}\oplus_r
                      X_{[r,s]}^{z,y}\oplus_s X_{[s,1]}^{y,e}\right)\right].
\end{equation}
Here $X$ denotes a piece passing between the two walls on the open interval, and endpoints on
the walls are given as limits from the interior of the band.
When $e=\star$, the terminal point of the last piece is free.
In particular, for $\eta=-1$, $\zeta=+1$,
\[
 X_{[r,s]}^{g^-(r),g^+(s)}\ \overset{\rm law}=\ H_{[r,s]}^{g^-\to g^+},
 \qquad g^-(u)<H_{[r,s]}^{g^-\to g^+}(u)<g^+(u)\quad(r<u<s)\quad\text{a.s.}
\]
This \emph{middle piece} is the Brownian house-moving of Ishitani, Hatakenaka and
Suzuki~\cite{audit:IHS}. The piece from the upper wall to the lower wall is obtained by
spatial reflection. A middle piece from a wall to the same wall is also determined as the weak
limit of restricted bridges whose two ends approach the wall from the interior of the band
(this is verified in the proof of \eqref{eq:FI-two}).

Use the connection mass
$\mathcal Z^{a,e}_{[0,1]}$ (Definition~\ref{def:conditioned}).
Set $z_u=g^\eta(r)-\eta u$ and $y_v=g^\zeta(s)-\zeta v$.
By Definition~\ref{def:factors} ($T=1$), the exit factors are $\rhoB c(s,x)=\kG(s,x;1,c)$ and
$\rhoB\star(s,x)=\int_{G(1)}\kG(s,x;1,y)\,dy$. As quotients by the inward distances, we define
the \emph{entrance quotient} $\kappa^{\rm ent}_\eta$, the \emph{connecting quotient}
$\kappa^{\rm con}_{\eta\zeta}$ and the \emph{exit quotient} $\kappa^{\rm ext}_{\zeta,e}$ by
\begin{align*}
 \kappa^{\rm ent}_\eta(r)&=\lim_{u\downarrow0} \kG(0,a;r,z_u)/u,&
 \kappa^{\rm ext}_{\zeta,e}(s)&=\lim_{v\downarrow0}\rhoB e(s,y_v)/v,\\
 \kappa^{\rm con}_{\eta\zeta}(r,s)&=\lim_{u,v\downarrow0} \kG(r,z_u;s,y_v)/(uv).
\end{align*}
Let
$\omega_e^\eta(r)=\lambda_e^\eta(r)/\mathbb W_e(K(G))=\kappa^{\rm ent}_\eta(r)\kappa^{\rm ext}_{\eta,e}(r)/(2\mathcal Z^{a,e}_{[0,1]})$,
and define the two-contact density by
\begin{equation}\label{eq:FI-pairmass}
 \omega_e^{\eta\zeta}(r,s)
 =\frac{\kappa^{\rm ent}_\eta(r)\,\kappa^{\rm con}_{\eta\zeta}(r,s)\, \kappa^{\rm ext}_{\zeta,e}(s)}{4\mathcal Z^{a,e}_{[0,1]}},
 \qquad 0<r<s<1.
\end{equation}
The two factors $1/2$ come from the first-order boundary terms at the respective times.
The signs of the walls are placed outside the densities.

Let $F\in C_b^2(C([0,1];\mathbb R);\mathbb R)$ and $h_1,h_2\in C^2[0,1]$ with $h_i(0)=0$ and, when
$e=c$, $h_i(1)=0$. Let $\ell_r$ be the piecewise linear interpolant of $h_2$ at
$0,r,1$ and put $v_r=h_2-\ell_r$. Define
\[
 I_{v_r}^{r}=\int_0^r\dot v_r(t)\,dX_t+\int_r^1\dot v_r(t)\,dX_t
\]
by integration by parts on each piece, using one-sided derivatives at $r$.
Then
\begin{align}
 Q^{a,e}_{[0,1]}(D_{h_1}D_{h_2}F)
 ={}&Q^{a,e}_{[0,1]}\bigl[(I(h_1)I(h_2)-C_{12})F\bigr]\notag\\
 &+\sum_{\eta\in\{-1,1\}}\eta\int_0^1\omega_e^\eta(r)
 \bigl\{h_2(r)\Qtouch{a,e}_{r,g^\eta(r)}(I(h_1)F)\notag\\ &\qquad\qquad 
 +h_1(r)\Qtouch{a,e}_{r,g^\eta(r)}\!\left(D_{\ell_r}F+I_{v_r}^{r}F\right)\bigr\}dr\notag\\
 &+\sum_{\eta,\zeta\in\{-1,1\}}\eta\zeta\int_{0<r<s<1}
 \omega_e^{\eta\zeta}(r,s)\,
 \bigl[h_1(r)v_r(s)+h_1(s)v_s(r)\bigr]\,
 Q_{r,s}^{a,e;\eta,\zeta}(F)\,dr\,ds ,\label{eq:FI-two}
\end{align}
where $C_{12}=\int_0^1\dot h_1(t)\dot h_2(t)\,dt$. Since $v_r(r)=0$, the first-order formula can be
used on each piece with the contact point fixed. The term $D_{\ell_r}F$ is the derivative that
changes the contact value. The proof of \eqref{eq:FI-two} is given in
Section~\ref{sec:ibpf-proofs}.

In particular, assume that the supports of the two directions are contained in compact subsets
of two mutually disjoint open intervals in $(0,1)$. If $h_1(r)\ne0$, then $\ell_r=0$, and
hence \eqref{eq:FI-two} becomes
\begin{align}
 Q^{a,e}_{[0,1]}(D_{h_1}D_{h_2}F)={}&Q^{a,e}_{[0,1]}(I(h_1)I(h_2)F)\notag\\ & 
 +\sum_{\eta\in\{-1,1\}}\eta\int_0^1\omega_e^\eta(r)
 \Qtouch{a,e}_{r,g^\eta(r)}\!\left(\{h_1(r)I(h_2)+h_2(r)I(h_1)\}F\right)dr\notag\\
 &+\sum_{\eta,\zeta\in\{-1,1\}}\eta\zeta\int_{0<r<s<1}\omega_e^{\eta\zeta}(r,s)
 \bigl[h_1(r)h_2(s)+h_2(r)h_1(s)\bigr]Q_{r,s}^{a,e;\eta,\zeta}(F)\,dr\,ds .
 \label{eq:FI-two-separated}
\end{align}
If the time order is $\operatorname{supp}h_1<\operatorname{supp}h_2$, then the second term in
the square brackets vanishes. For a lower contact followed by an upper contact, the wall factor
is $\eta\zeta=-1$. The full coefficient is $-h_1(r)h_2(s)\omega_e^{-,+}(r,s)$, whose sign also depends on the directions.
Under this condition on the time supports, by cutting the interval and using the first-order
formula of Funaki and Ishitani on the left and on the right, \eqref{eq:FI-two-separated} holds
also for $g^\pm\in W^{1,p}(0,1)$ ($p>2$) and $h_i\in H^1_0(0,1)$.
In this case, the densities and the laws of the three pieces are defined simultaneously by
\eqref{eq:FI-cut} in Section~\ref{sec:ibpf-proofs}. For the above identification with the
Brownian house-moving, we used the $C^2$ walls of the original paper.

Also when the supports of the two directions overlap, the walls are in $W^{1,p}$ and the
directions are in $H^1$ with the prescribed endpoint conditions, the two-contact
representation can be read as the limit of approximations of the whole right-hand side.
Indeed, choose smooth approximations with $g_n^\pm\to g^\pm$ in $W^{1,p}$ and $h_{i,n}\to h_i$
in $H^1$ preserving the endpoint conditions of the directions.
If $R_n(F)$ denotes the sum of the right-hand side of \eqref{eq:FI-two} for these data, then
\[
 Q^{a,e}_{[0,1]}(D_{h_1}D_{h_2}F)=\lim_{n\to\infty}R_n(F).
\]
The above convergence concerns the sum including the two-contact terms.
To identify the term of each wall as an individual limit in this setting, further estimates
are needed.
\end{enumerate}

\section{Compensated integration by parts on path space}\label{sec:comp}

We now move the whole path, including the argument of the survival indicator.
The first formula transfers the derivatives to a weight on the observed positions.
The time interval on which survival is required stays fixed.

\begin{setting}[Flows and observations]\label{dir397:set}
Let $S=[0,T]\times\mathbb R^d$, $x_0\in G(0)$ and $I_G=\mathbf1_{K(G)}$
as in Definitions~\ref{def:domain} and~\ref{def:path}.
We allow $\mathcal D_G=S$. Under $P$, let $X$ solve \eqref{eq:physSDE}
from $X_0=x_0$ with Borel coefficients. We specify the hypotheses on the law below.
For $m,k\in\mathbb N$ and $0<t_1<\cdots<t_m\le T$, put
\[
 \pi w=(w(t_1),\ldots,w(t_m))\in\mathcal X_m=(\mathbb R^d)^m
 \quad(w\in\PathSp{[0,T]}),\qquad \mathcal N=\{1,\ldots,k\}.
\]
For $i\in\mathcal N$ let $h_i:S\to\mathbb R^d$ be a vector field.
Unless otherwise specified, for each multi-index $\alpha\in\mathbb N_0^d$
the function $D_x^\alpha h_i$ is bounded, continuous and absolutely continuous in time, with
\[
 \int_0^T\sup_{x\in\mathbb R^d}|\partial_tD_x^\alpha h_i(t,x)|^2\,dt<\infty .
\]
Here $\mathbb N_0=\{0,1,\ldots\}$. Outside one time null set,
$\partial_t h_i(t,\cdot)$ is smooth and the mixed derivatives agree.
Define the active times and their closures by
\[
 E_i=\{t\in[0,T]:h_i(t,\cdot)\not\equiv0\},\quad F_i=\overline{E_i}^{\,[0,T]},
 \qquad J(t)=\{i\in\mathcal N:t\in E_i\},\qquad p(t)=\#J(t).
\]
Count equal fields separately. In the notation of Definition~\ref{def:direction}, write
$\phi_i^v(t,x)=\phi^v_{h_i,t}(x)$. For $\mathbf v=(v_1,\ldots,v_k)\in\mathbb R^k$ put
\[
 \Phi_t^{\mathbf v}=\phi_k^{v_k}(t,\cdot)\circ\cdots\circ\phi_1^{v_1}(t,\cdot)
 \qquad(0\le t\le T).
\]
We also use compositions $\Phi$ of these flows. For each fixed upper bound
on the number of factors, take the parameters in a common neighborhood of
zero so small that $\Phi_0(x_0)$ stays in a fixed closed ball contained
in $G(0)$. Write $(\Phi w)(t)=\Phi_t(w(t))$. Define
\begin{align*}
 \nu^\Phi(B)&=\E_P[I_G(\Phi X)\mathbf1_B(\pi(\Phi X))],
 \qquad B\in\mathcal B(\mathcal X_m),\qquad \nu=\nu^{\mathrm{id}},\\
 R_i M(\Phi)&=\left.\frac{d}{dv} M(\Phi\circ\phi_i^v)\right|_{v=0},
 \qquad H_i=h_i\cdot\nabla_x,\qquad \mathfrak L=\partial_t+L_t .
\end{align*}
Let $\mathcal I$ consist of all subsequences of $(1,\ldots,k)$ and
$(1,\ldots,j,j)$ for $j\in\mathcal N$, including the empty word.
For $I=(i_1,\ldots,i_l)$ set
\[
 R_I=R_{i_l}\cdots R_{i_1},\qquad H_I=H_{i_l}\cdots H_{i_1},\qquad
 C_\varnothing=\mathfrak L,\qquad C_{Ii}=[C_I,H_i]=C_IH_i-H_iC_I .
\]
Empty products are identities. Subsets of a word always select positions in their
original order. For a measure we take derivatives in the norm of
Definition~\ref{def:measures}. Use \eqref{eq:generator} and set, when defined,
\[
 \begin{aligned}
 c(t,x)&=b(t,x)-\tfrac12\operatorname{div}_x(\sigma\sigma^{\mathsf T})(t,x),\\
 (\operatorname{div}_x(\sigma\sigma^{\mathsf T}))_j(t,x)
 &=\sum_{\ell=1}^d\partial_{x_\ell}(\sigma\sigma^{\mathsf T})_{\ell j}(t,x)
 \qquad(1\le j\le d).
 \end{aligned}
\]
\end{setting}

\begin{defn}[Approximation of survival]\label{dir397:approx}
Let $d_G(t,x)$ be the Euclidean distance from $(t,x)$ to $S\setminus\mathcal D_G$,
with value $\infty$ for the empty set. Fix a continuous $\eta:[0,\infty]\to[0,1]$
equal to one on $[0,5/4]$ and zero on $[7/4,\infty]$. Let $\zeta$ be a nonnegative
smooth function of integral one supported in the unit ball of $\mathbb R^d$.
For $\epsilon>0$, $0\le a<t_1/2$, $w\in\PathSp{[0,T]}$ and
$B\in\mathcal B(\mathcal X_m)$ define
\begin{equation}\label{dir397:kill}
 \begin{aligned}
 V_\epsilon(t,x)&=\epsilon^{-4}\int_{\mathbb R^d}
 \eta\big(d_G(t,x-\epsilon z/4)/\epsilon\big)\zeta(z)\,dz,\\
 W_{\epsilon,a}(w)&=\exp\left(-\int_a^T V_\epsilon(t,w(t))\,dt\right),\\
 \nu^\Phi_{\epsilon,a}(B)&=\E_P[W_{\epsilon,a}(\Phi X)\mathbf1_B(\pi(\Phi X))].
 \end{aligned}
\end{equation}
Thus $V_\epsilon=\epsilon^{-4}$ on $\{d_G\le\epsilon\}$ and $V_\epsilon=0$
on $\{d_G\ge2\epsilon\}$. In particular, if $\mathcal D_G=S$, then
$V_\epsilon=0$ and $W_{\epsilon,a}=1$.
\end{defn}

\begin{assumption}[Directional bounds in divergence form]\label{dir397:ass}
In Setting~\ref{dir397:set}, for some $0<\kappa\le M<\infty$ and all
$t\in[0,T]$, $x,y\in\mathbb R^d$, require
\[
 \kappa I_d\le (\sigma\sigma^{\mathsf T})(t,x)\le M I_d,\qquad
 \|(\sigma\sigma^{\mathsf T})(t,x)-(\sigma\sigma^{\mathsf T})(t,y)\|_{\mathrm{HS}}\le M|x-y|.
\]
The lower bound is uniform ellipticity in Definition~\ref{def:ellipticity}.
Use bounded Borel versions of the first weak spatial derivatives of
$(t,x)\mapsto(\sigma\sigma^{\mathsf T})(t,x)$.
For a nonnegative $B\in L^2(0,T)$, almost every $t$ and every nonempty $I\in\mathcal I$,
\begin{equation}\label{dir397:bounds}
 \begin{aligned}
 \sup_{x\in\mathbb R^d}|b(t,x)|&\le B(t),\qquad
 \mathop{\rm ess\,sup}_{x\in\mathbb R^d}|(H_I c)(t,x)|\le B(t),\\
 \mathop{\rm ess\,sup}_{x\in\mathbb R^d}\|(H_I(\sigma\sigma^{\mathsf T}))(t,x)\|_{\mathrm{HS}}&\le M.
 \end{aligned}
\end{equation}
The essential suprema refer to Lebesgue measure. For each component $f$
and $\psi\in C_c^\infty(\mathbb R^d;\mathbb R)$ we use
\[
 \int_{\mathbb R^d}(H_i f)(t,x)\psi(x)\,dx
 =-\int_{\mathbb R^d}f(t,x)\operatorname{div}_x(\psi(x)h_i(t,x))\,dx.
\]
\end{assumption}

\begin{thm}[Ordered directional derivatives of the surviving law]\label{dir397:main}
Under Setting~\ref{dir397:set} and Assumption~\ref{dir397:ass}, a nonexplosive
weak solution exists and is unique in law. For every subsequence $I$ of $(1,\ldots,k)$,
$M_I(\Phi)=R_I\nu^\Phi$ exists in total variation for small compositions.
The measure $\mu_I=M_I(\mathrm{id})$ is absolutely continuous with respect to $\nu$.
Put $K_I=d\mu_I/d\nu\in L^1(\nu)$, with $K_\varnothing=1$ and $K_I=0$ for
$I\ne\varnothing$ if $\nu=0$. For $f\in B_b(\mathcal X_m;\mathbb R)$ and $z\in\mathbb R$,
\begin{equation}\label{dir397:center}
 \left.R_I \E_P[I_G(\Phi X)f(\pi(\Phi X))]\right|_{\Phi=\mathrm{id}}
 =\E_P[I_G(X)(f(\pi X)-z)K_I(\pi X)]+z\mu_I(\mathcal X_m).
\end{equation}
The last factor is the same derivative of the survival probability.
The measure is linear in each indicated field on any common admissible linear class.
Moreover, as $\epsilon,a\downarrow0$ independently, allowing $a=0$,
\begin{equation}\label{dir397:limit}
 \left\|\left.R_I\nu^\Phi_{\epsilon,a}\right|_{\Phi=\mathrm{id}}-\mu_I\right\|_{\mathrm{TV}}
 \longrightarrow0 .
\end{equation}
For $Ii$ a subsequence of $(1,\ldots,k)$ and $0<\beta<1$, uniformly for small
compositions and small $v\ne0$,
\begin{equation}\label{dir397:rate}
 \left\| \frac{M_I(\Phi\circ\phi_i^v)-M_I(\Phi)}{v}-M_{Ii}(\Phi)
 \right\|_{\mathrm{TV}}\le C_\beta |v|^\beta .
\end{equation}
In particular, let $K_{\epsilon,I}$ be the density of the part of
$\left.R_I\nu^\Phi_{\epsilon,0}\right|_{\Phi=\mathrm{id}}$ absolutely
continuous with respect to $\nu$. Then
$\|K_{\epsilon,I}-K_I\|_{L^1(\nu)}\to0$.
\end{thm}

\begin{cor}[Counting simultaneous directions]\label{dir397:count}
Retain Setting~\ref{dir397:set}, the matrix bounds and the spatial Lipschitz
condition of Assumption~\ref{dir397:ass}, and $\sup_{x\in\mathbb R^d}|b(t,x)|\le B(t)$.
For almost every $t$ with $p(t)>0$, set $j=p(t)+1$.
In the next display use weak spatial derivatives and the essential supremum
over $\mathbb R^d$. If for $1\le l\le j$
\[
 \|D_x^l (\sigma\sigma^{\mathsf T})(t,\cdot)\|_\infty\le M,\qquad
 \|D_x^{j+1} (\sigma\sigma^{\mathsf T})(t,\cdot)\|_\infty+\|D_x^l b(t,\cdot)\|_\infty\le B(t),
\]
then Theorem~\ref{dir397:main} holds. These two bounds are unnecessary at $p(t)=0$.
\end{cor}

\subsection{Possibly degenerate diffusions}\label{part397:h4}
\begin{assumption}[Brackets and a form bound near the boundary]\label{hyp397:ass}
In Setting~\ref{dir397:set}, fix a partition $0=s_0<\cdots<s_n=T$.
On each $B_\ell=[s_{\ell-1},s_\ell]$, $1\le\ell\le n$, impose the
following conditions with an integer $r=r_\ell\ge1$. Use versions on the
closed interval. At a junction the two versions need not agree.

\textit{Regularity.}
For $t\in B_\ell$, assume
\begin{equation}\label{hyp397:orders}
 \begin{split}
 \sigma(t,\cdot)&\in C_b^{(p(t)+1)\vee(r-1),1}
   (\mathbb R^d;\mathbb R^{d\times d_{\mathrm W}}),\\
 b(t,\cdot)&\in C_b^{(p(t)+1)\vee(r-2),1}
   (\mathbb R^d;\mathbb R^d).
 \end{split}
\end{equation}
The superscript $j,1$ means bounded continuous derivatives through
order $j$ with Lipschitz derivatives of order $j$. All bounds are uniform in $t$.
For $r=1$, Borel measurability in time suffices.
For $r\ge2$, set $m_\sigma=r$ and $m_b=r-1$.
For $f\in\{\sigma,b\}$, $a\in\mathbb N_0$ and $\alpha\in\mathbb N_0^d$,
require $g=\partial_t^a D_x^\alpha f$ to be bounded and continuous on
$B_\ell\times\mathbb R^d$ if $2a+|\alpha|\le m_f-1$ or if
$2a+|\alpha|=m_f$ and $a\ge1$. In the former case require also
\[
 \sup_{\substack{t,u\in B_\ell,\ t\ne u\\ x\in\mathbb R^d}}
 |g(t,x)-g(u,x)|\,|t-u|^{-1/4}<\infty .
\]

\textit{Brackets.}
Writing $\sigma_i$ for column $i$ of $\sigma$, put
\[
 V_0=\partial_t+\left(b-\tfrac12
 \sum_{i=1}^{d_{\mathrm W}}(D_x\sigma_i)\sigma_i\right)\cdot\nabla_x,
 \qquad V_i=\sigma_i\cdot\nabla_x\quad(1\le i\le d_{\mathrm W}).
\]
For words $w$ on $\{0,\ldots,d_{\mathrm W}\}$ ending in a positive letter,
put $V_{iw}=[V_i,V_w]$ and write $V_w=v_w\cdot\nabla_x$.
Let $|w|_*$ count each zero twice and each other letter once.
For some $\kappa_\ell>0$, assume
\begin{equation}\label{hyp397:brackets}
 \sum_{|w|_*\le r}v_w(t,x)v_w(t,x)^\top\ge\kappa_\ell I_d
 \qquad ((t,x)\in B_\ell\times\mathbb R^d).
\end{equation}

\textit{Boundary band.}
For some $\rho>0$ let
$U_t=\{x\in\mathbb R^d:\operatorname{dist}((t,x),\partial_S\mathcal D_G)<\rho\}$,
with distance to the empty set equal to infinity.
Write $|\cdot|_2$ for the spatial Lebesgue $L^2$ norm and set
$\|f\|_{\sigma,t}^2=|f|_2^2+|\sigma(t,\cdot)^\top\nabla_x f|_2^2$.
For each nonempty $I\in\mathcal I$ assume that there are $\mathfrak c_I<\infty$
and $0\le b_I\in L^2(B_\ell,dt)$ such that for almost every
$t\in B_\ell$ and all $f,g\in C_c^\infty(U_t;\mathbb R)$ extended by zero,
\begin{equation}\label{hyp397:form}
 \left|\int_{\mathbb R^d}g(x)(C_I f)(t,x)\,dx\right|
 \le (\mathfrak c_I\|g\|_{\sigma,t}+b_I(t)|g|_2)\|f\|_{\sigma,t}.
\end{equation}
Use zero for $C_I$ if $I$ contains a letter outside $J(t)$, up to a null
set of times as in Semi-general Lemma~\ref{dir397:zeros}.
All other words have length at most $p(t)+1$.
\end{assumption}

\begin{thm}[Directional integration by parts for possibly degenerate diffusions]\label{hyp397:main}
Under Setting~\ref{dir397:set} and Assumption~\ref{hyp397:ass},
the conclusions of Theorem~\ref{dir397:main} hold.
In particular, for every subsequence $I$ of $(1,\ldots,k)$,
the derivative $\mu_I$ exists in total variation, $\mu_I\ll\nu$,
and \eqref{dir397:center} and \eqref{dir397:limit} hold.
There is no restriction on the number of changes of $J(t)$ in $B_\ell$.
In \eqref{hyp397:orders} one may also use either
$\max_{u\in B_\ell}p(u)$ or $\#\bigcup_{u\in B_\ell}J(u)$ in place of $p(t)$.
\end{thm}

\subsection{Localization in time and space}\label{part397:u4}
\begin{cor}[Directions vanishing on an initial interval]\label{uni397:late}
In Setting~\ref{dir397:set} under Assumption~\ref{dir397:ass} or
\ref{hyp397:ass}, suppose that all $h_i$ vanish on
$[0,\tau]\times\mathbb R^d$ for some $0<\tau<t_1$.
For each subsequence $I$ of $(1,\ldots,k)$, $\|M_I(\Phi)\|_{\mathrm{TV}}$
is bounded uniformly in the initial point, including small compositions
$\Phi$. If $Ii$ is also a subsequence, the bound in \eqref{dir397:rate}
can be replaced by $C|v|$ with the same uniformity.
Under Assumption~\ref{dir397:ass} these constants are independent of
the relatively open domain. Under Assumption~\ref{hyp397:ass} keep the
domain fixed. We allow initial points outside $G(0)$, with zero surviving law.
\end{cor}

\begin{setting}[Intervals without displacement]\label{uni397:set}
Use the fields, domain and observations of Setting~\ref{dir397:set}.
Allow $X$ to be a continuous Markov process starting at $x_0$.
On each $B_\ell=[s_{\ell-1},s_\ell]$ of a partition
$0=s_0<\cdots<s_n=T$ assume that the path law from $z$ is a Borel
probability kernel in $z\in\mathbb R^d$. Suppose $h_i(s_\ell,\cdot)=0$
for every $i$ and $1\le\ell<n$. Write
$J_\ell^{\rm act}=\bigcup_{t\in B_\ell}J(t)$.
On intervals with $J_\ell^{\rm act}\ne\varnothing$ require the law
from every point to solve the diffusion equation there, with either
Assumption~\ref{dir397:ass} or Assumption~\ref{hyp397:ass} for just the
active indices in their original order. Restrict the domain to
$B_\ell\times\mathbb R^d$, taking the relative boundary there.
For $\ell>1$ require also that all fields vanish on an initial
subinterval of positive length. On intervals with $J_\ell^{\rm act}=\varnothing$
no density or coefficient assumption is imposed.
\end{setting}

\begin{prop}[Concatenation with arbitrary inactive intervals]\label{uni397:join}
In Setting~\ref{uni397:set}, for each subsequence $I$ of $(1,\ldots,k)$
the derivative $\mu_I$ exists in total variation, $\mu_I\ll\nu$ and
\eqref{dir397:center} holds. On the grid enlarged by the partition
points, the derivative is the sum of products of interval kernels
obtained by assigning each letter $i$ of $I$ to one interval with
$i\in J_\ell^{\rm act}$ and differentiating there in the given order.
\end{prop}

\begin{cor}[Localization on a bounded domain]\label{uni397:local}
Suppose $\overline{\mathcal D_G}$ is compact in $S$.
For the existence of $\mu_I$ in total variation, $\mu_I\ll\nu$ and
\eqref{dir397:center}, it suffices to impose the conditions of
Setting~\ref{dir397:set} and either Assumption~\ref{dir397:ass} or
Assumption~\ref{hyp397:ass} on a common relatively open neighborhood
of $\overline{\mathcal D_G}$. Take the band in \eqref{hyp397:form}
inside this neighborhood. Assume the original solution and the flows
exist throughout the interval and the displacements tend uniformly
to zero with the parameters.
\end{cor}

\subsection{Observation laws and the one-contact formula}\label{part397:s4}

\begin{setting}[Gaussian convolution]\label{smooth397:set}
Use $G$, $I_G$ and $\pi$ from Setting~\ref{dir397:set}. Put $n=dm$.
For this result any Borel map $(v,w)\mapsto\Phi^v(w)$ into
$\PathSp{[0,T]}$ with $\Phi^0=\mathrm{id}$ is allowed, for $v$ in an
open neighborhood $\mathcal V\subset\mathbb R^r$ of zero. Write
$\nu_v=\nu^{\Phi^v}$ and $J_f(v)=\nu_v(f)$. For $\beta>0$ take
$f\in C_b^{l_0}(\mathbb R^n;\mathbb R)$, $l_0=\lfloor\beta\rfloor$,
with $D^{l_0}f$ uniformly H\"older of exponent $\beta-l_0$ if $\beta$
is nonintegral. For $j\ge0$ let $s_j=2^{-j/2}$ and let $T_j$ denote
convolution with the Gaussian density of covariance $s_j^2 I_n$.
Write $p_j(v,\cdot)=T_j\nu_v$.
\end{setting}

\begin{prop}[A formula in values of the test function]\label{smooth397:main}
In Setting~\ref{smooth397:set} let $l\ge\lceil\beta\rceil$ be an integer.
Assume $p_j\in C^k(\mathcal V;L^1(\mathbb R^n,dy))$ for each $j$ and,
for every compact $K\subset\mathcal V$ and $0\le|\alpha|\le k$,
\[
 \sum_{j\ge0}s_j^\beta\sup_{v\in K}
       \|\partial_v^\alpha p_j(v,\cdot)\|_{L^1(dy)}<\infty .
\]
Put $p^{[l]}_0(v,\cdot)=\sum_{a=1}^l(-1)^{a-1}\binom la T_0^a\nu_v$ and
$p^{[l]}_j(v,\cdot)=\sum_{a=1}^l\binom la T_j^a\nu_v$ for $j\ge1$.
Then $J_f\in C^k(\mathcal V;\mathbb R)$ and
\begin{equation}\label{smooth397:sum}
 \partial_v^\alpha J_f(v)=
 \int_{\mathbb R^n} f(y)\partial_v^\alpha p^{[l]}_0(v,y)\,dy+
 \sum_{j\ge1}\int_{\mathbb R^n}((1-T_j)^l f)(y)\partial_v^\alpha p^{[l]}_j(v,y)\,dy .
\end{equation}
The series converges absolutely and locally uniformly.
For $f=1$ only the first integral remains. If the same derivative at $v$
is represented on bounded Borel tests by a finite signed measure $\xi$,
\eqref{smooth397:sum} equals $\xi(f)$, with $\xi$ replacing $\nu_v$ in the
expressions for the differentiated $p^{[l]}_j$.
\end{prop}

\subsection{Formulae for path functionals}\label{part397:path4}
\paragraph{Differentiation on the whole path.}
If a flow preserves the covariance, the change of law can be described
by the drift alone. The following hypotheses are independent of
Assumptions~\ref{dir397:ass} and~\ref{hyp397:ass}.

\begin{assumption}[Preservation of covariance]\label{path397:cov}
Use the notation of Setting~\ref{dir397:set} with the following regularity
in place of the smoothness conditions there. The free equation has a
nonexplosive weak solution unique in law, with finite Borel coefficients.
Each $h_i$ vanishes at $(0,x_0)$ and is bounded and continuous together with
its first two spatial derivatives. Write
\[
 h_i(t,x)=h_i(0,x)+\int_0^t\dot h_i(s,x)\,ds,\qquad
 \int_0^T\sup_{|x|\le R}|\dot h_i(t,x)|\,dt<\infty\quad(R>0),
\]
where $\dot h_i$ is Borel and spatially continuous for almost every $t$.
For almost every $t$, all $x\in\mathbb R^d$ and all $v\in\mathbb R$ require
\begin{equation}\label{path397:iso}
 (\sigma\sigma^{\mathsf T})(t,\phi_i^v(t,x))=D_x\phi_i^v(t,x)(\sigma\sigma^{\mathsf T})(t,x)D_x\phi_i^v(t,x)^\top .
\end{equation}
\end{assumption}

\begin{assumption}[Drift along active fields]\label{path397:drift}
Under Assumption~\ref{path397:cov}, put $E_B=\bigcap_{i\in B}E_i$ for
$\varnothing\ne B\subseteq\mathcal N$. Set $c_B=0$ off $E_B$.
The subscript distinguishes these drift variations from the vector $c$
in Setting~\ref{dir397:set}. For almost
every $t\in E_B$ and all $x$, assume the following derivatives exist, with
$\partial_{h_i}f(t,x)=\left.\partial_v f(t,\phi_i^v(t,x))\right|_{v=0}$,
\begin{equation}\label{path397:c}
 \begin{aligned}
 c_{\{i\}}(t,x)&=\dot h_i(t,x)+(L_t h_i)(t,x)-\partial_{h_i}b(t,x),\\
 c_B(t,x)&=D_x h_j(t,x)c_{B\setminus\{j\}}(t,x)-\partial_{h_j}c_{B\setminus\{j\}}(t,x)
 \quad (|B|\ge2,\ j=\max B).
 \end{aligned}
\end{equation}
Let $\sigma(t,x)^\dagger$ be the Moore--Penrose inverse of $\sigma(t,x)$.
For nonempty $E_B$ assume that some nonnegative $g_B\in L^2(E_B,dt)$ satisfies,
for almost every $t\in E_B$ and all $x\in\mathbb R^d$,
\[
 \vartheta_B(t,x)=\sigma(t,x)^\dagger c_B(t,x),\qquad
 \sigma(t,x)\vartheta_B(t,x)=c_B(t,x),\qquad |\vartheta_B(t,x)|\le g_B(t).
\]
Use Borel versions extended by zero outside the indicated times.
\end{assumption}

\begin{thm}[A weight for every bounded Borel path functional]\label{path397:main}
Under Assumptions~\ref{path397:cov} and~\ref{path397:drift}, let
$\theta_B(t)=\vartheta_B(t,X_t)$. Define $Z_\varnothing(\tau)=1$ and
\begin{equation}\label{path397:rec}
 Z_B(\tau)=\sum_{\substack{\varnothing\ne U\subseteq B\\E_U\ne\varnothing}}
       \int_0^\tau Z_{B\setminus U}(t)\theta_U(t)\cdot dW_t
       \quad(\varnothing\ne B\subseteq\mathcal N,\ 0\le\tau\le T).
\end{equation}
For $F\in B_b(\PathSp{[0,T]};\mathbb R)$,
\begin{equation}\label{path397:ibp}
 \left.\partial_{v_k}\right|_0\cdots\left.\partial_{v_1}\right|_0
       \E_P[F(\Phi^{\mathbf v}X)]=\E_P[F(X)Z_{\mathcal N}(T)] .
\end{equation}
This includes $F=I_G F_0$ with any bounded Borel $F_0$. Join $i,j\in B$
if $i\ne j$ and $E_i\cap E_j\ne\varnothing$, and denote the connected
components by $\mathcal C(B)$. Before conditioning on any observations,
\begin{equation}\label{path397:prod}
 Z_B(\tau)=\prod_{C\in\mathcal C(B)} Z_C(\tau).
\end{equation}
In particular, if $p(t)\le1$ for every $t$, the weight is the product of
the $k$ first-order stochastic integrals. Intersection of the closed supports
at a common zero alone does not give an edge.
\end{thm}

\begin{cor}[Matching a drift at finite displacement]\label{path397:match}
Under Assumptions~\ref{path397:cov} and~\ref{path397:drift}, suppose that for
each small $\mathbf v$ a nonexplosive diffusion $X^{\mathbf v}$ starts at
$x_0$, has covariance $(\sigma\sigma^{\mathsf T})$ and satisfies
$b^{\mathbf v}(t,\Phi_t^{\mathbf v}(x))=(\mathfrak L\Phi^{\mathbf v})(t,x)$
for almost every $t$ and all $x$. Then \eqref{path397:ibp} holds with
$X^{\mathbf v}$ in place of $\Phi^{\mathbf v}X$.
\end{cor}

\paragraph{Directions acting on different components.}
\begin{setting}[Conditional independence and sections of the domain]\label{cond397:set}
Let $L,e,k,d_1,\ldots,d_L$ be positive integers. Under $P$, let
$X=(X^1,\ldots,X^L,Y)$ be a continuous process on $[0,T]$ starting at
$(x_1,\ldots,x_L,y_0)$, where $X^\ell$ takes values in
$\mathbb R^{d_\ell}$ and $Y$ in $\mathbb R^e$. Write
$Q=\mathcal L(Y)$ on $C([0,T];\mathbb R^e)$ as in Definition~\ref{def:measures}.
Conditionally on the entire path $Y=y$, assume that the paths
$X^1,\ldots,X^L$ are independent. All conditions on $y$ below hold
outside a common $Q$-null set.

For each $\ell$ let $\mathcal D_\ell$ be relatively open in
$[0,T]\times\mathbb R^{d_\ell}\times\mathbb R^e$ and contain
$(0,x_\ell,y_0)$. Put
\[
 G_{\ell,y}(t)=\{z:(t,z,y(t))\in\mathcal D_\ell\},\qquad
 I_G(X)=\prod_{\ell=1}^L
 \mathbf1_{\Surv{[0,T]}{G_{\ell,Y}}}(X^\ell) .
\]
In particular, for $L=1$ no product structure between $X^1$ and $Y$
is required of the domain. Use the same observation times $0<t_1<\cdots<t_m\le T$
for all components. Write $\pi w=(w(t_j))_{j=1}^m$ and order the
observations as $(\pi X^1,\ldots,\pi X^L,\pi Y)$ in
$\mathcal Y=(\prod_{\ell=1}^L(\mathbb R^{d_\ell})^m)\times(\mathbb R^e)^m$.
For $1\le i\le k$ take
\[
 h_i(t,z_1,\ldots,z_L,\zeta)=
 (h_{i,1}(t,z_1),\ldots,h_{i,L}(t,z_L),0).
\]
Each field is bounded, continuous and uniformly Lipschitz in space.
Form $\phi_i^v$ and $\Phi^{\mathbf v}$ as in Setting~\ref{dir397:set}.
Let $\nu_{\mathbf v}$ be the law of $\pi(\Phi^{\mathbf v}X)$ weighted
by $I_G(\Phi^{\mathbf v}X)$ and put $\nu=\nu_{\mathbf0}$.

In component $\ell$ we may omit index $i$ if
$h_{i,\ell}(t_j,\cdot)=0$ for all $j$ and there is a $\delta>0$
independent of $y$ such that for all $t,z$,
\begin{equation}\label{cond397:omit}
 h_{i,\ell}(t,z)\ne0\quad\Longrightarrow\quad
 \operatorname{dist}(z,\partial G_{\ell,y}(t))\ge\delta .
\end{equation}
The distance to the empty set is infinite. Denote the retained indices
in their original order by $J_\ell$ and set $k_\ell=\#J_\ell$.
\end{setting}

\begin{assumption}[Choice of hypotheses in each component]\label{cond397:ass}
In Setting~\ref{cond397:set} impose no further condition for $k_\ell=0$.
For $k_\ell>0$ assume that given $Y=y$ the law of $X^\ell$ is that
of a solution from $x_\ell$ of
\[
 dX^\ell_t=b_{\ell,y}(t,X^\ell_t)\,dt+
               \sigma_{\ell,y}(t,X^\ell_t)\,dB^\ell_t ,
\]
where $B^\ell$ is a Brownian motion of the required dimension.
For each such $\ell$ use one of the following alternatives at order
$k_\ell$, with the retained list and domain $G_{\ell,y}$. The constants
in the bounds, including lower bounds and bounds on time integrals,
are uniform in $y$.
\begin{enumerate}[label=\textup{(\roman*)}]
\item Use Setting~\ref{dir397:set} and Assumption~\ref{dir397:ass}.
For some $0<\tau<t_1$ independent of $y$, require either
\[
 \{z:|z-x_\ell|<a\}\subseteq G_{\ell,y}(t)
       \quad(0\le t\le\tau)
\]
for a common $a>0$, or $h_{i,\ell}(t,\cdot)=0$ for all $i\in J_\ell$
and $0\le t\le\tau$.
\item Use Assumptions~\ref{path397:cov} and~\ref{path397:drift}.
In particular the retained fields vanish at $(0,x_\ell)$, and the
$L^2$ norms in the drift bounds for their nonempty subsets are
uniform in $y$. Neither initial interval condition in \textup{(i)}
is required.
\end{enumerate}
\end{assumption}

\begin{prop}[Ordered derivatives under conditional independence]\label{cond397:main}
Under Setting~\ref{cond397:set} and Assumption~\ref{cond397:ass},
for each subsequence $I=(i_1,\ldots,i_j)$ of $(1,\ldots,k)$ the measure
\[
 \mu_I=\left.\partial_{v_{i_j}}\right|_0\cdots
          \left.\partial_{v_{i_1}}\right|_0\nu_{\mathbf v}
\]
exists in total variation and $\mu_I\ll\nu$. Set unused parameters to
zero and put $\mu_\varnothing=\nu$.
Let $\mu_{\ell,y,D}$ be the corresponding derivative for the conditional
law of $\pi X^\ell$ with survival in $G_{\ell,y}$, using the sublist
$D$ of $J_\ell$. For $D=\varnothing$ use that law itself.
Let $\mathcal A_I$ consist of maps $\alpha:I\to\{1,\ldots,L\}$ with
$i\in J_{\alpha(i)}$ for every $i\in I$, and let $I_\ell(\alpha)$
retain the indices assigned to $\ell$ in order. Then
\begin{equation}\label{cond397:sum}
 \mu_I=\int_{C([0,T];\mathbb R^e)}
 \sum_{\alpha\in\mathcal A_I}
 \left(\bigotimes_{\ell=1}^L\mu_{\ell,y,I_\ell(\alpha)}\right)
 \otimes\delta_{\pi y}\,Q(dy).
\end{equation}
An empty sum is zero. For $K_I=d\mu_I/d\nu$, every
$f\in B_b(\mathcal Y;\mathbb R)$ and $c\in\mathbb R$,
\[
 \int_{\mathcal Y}f\,d\mu_I=
 \E_P[I_G(X)(f(\pi X)-c)K_I(\pi X)]+c\mu_I(\mathcal Y).
\]
No derivatives with respect to $y$ occur.
\end{prop}

\paragraph{Scalar translations.}
\begin{assumption}[Scalar translations]\label{path397:scalar}
In Setting~\ref{dir397:set} take $d=d_{\mathrm W}=1$, $\sigma(t,x)=s(t)>0$
and $h_i(t,x)=q_i(t)$ with $q_i$ absolutely continuous and $q_i(0)=0$.
Use the following conditions in place of the field regularity there and
of Assumptions~\ref{path397:cov} and~\ref{path397:drift}.
Let $s,b(\cdot,0)/s,\dot q_i/s\in L^2(0,T)$.
For almost every $t$, $b(t,\cdot)$ is Lipschitz and, when $p(t)\ge2$,
of class $C^{p(t)-1}$. Write
\[
 L_j^*(t)=\sup_{x\ne y}
 \frac{|\partial_x^{j-1}b(t,x)-\partial_x^{j-1}b(t,y)|}{|x-y|}
 \quad(j=1\ \text{or}\ 1\le j\le p(t)).
\]
Require these quantities to be finite and set the others equal to zero.
With $E_B=\bigcap_{i\in B}E_i$, assume
\[
 L_1^*/s\in L^2(0,T),\qquad
 \int_{E_B}\frac{L_{|B|}^*(t)^2}{s(t)^2}\prod_{i\in B}|q_i(t)|^2\,dt<\infty
 \qquad(2\le |B|\le k).
\]
\end{assumption}

\begin{prop}[An almost everywhere derivative at the highest order]\label{path397:ae}
Under Assumption~\ref{path397:scalar}, the free law exists and is unique.
Set $Q_{\mathbf v}(t)=\sum_{i=1}^k v_i q_i(t)$ for $0\le t\le T$. The formulae
\eqref{path397:ibp} and \eqref{path397:prod} hold for $X+Q_{\mathbf v}$,
whose drift at $(t,x)$ is $b(t,x-Q_{\mathbf v}(t))+\dot Q_{\mathbf v}(t)$.
In \eqref{path397:rec} take $\theta_B=0$ off $E_B$ and, on $E_B$,
\[
 \theta_{\{i\}}(t)=\frac{\dot q_i(t)-q_i(t)\partial_x b(t,X_t)}{s(t)},\qquad
 \theta_B(t)=\frac{(-1)^{|B|}\partial_x^{|B|}b(t,X_t)}{s(t)}
                  \prod_{i\in B}q_i(t)\quad(|B|\ge2).
\]
Use zero where the highest derivative fails to exist.
\end{prop}

\paragraph{Passage from observations to paths.}
\begin{setting}[Nested grids]\label{path397:grid}
Let $k,r\in\mathbb N$ and let $\mathcal V\subset\mathbb R^r$ be open with
$0\in\mathcal V$. For a jointly measurable family of continuous paths
$Y_v:\Omega\to\PathSp{[0,T]}$, $v\in\mathcal V$, with $Y_0=X$, and
$F\in B_b(\PathSp{[0,T]};\mathbb R)$, put
\[
 \mu_v(B)=\E_P[I_G(Y_v)\mathbf1_B(Y_v)],\qquad
 J_F(v)=\int_{\PathSp{[0,T]}} F\,d\mu_v,\qquad B\in\mathcal B(\PathSp{[0,T]}).
\]
Here the subscript $v$ denotes a parameter. Let $\pi_n$ record the values
at $iT2^{-n}$, $1\le i\le2^n$, $n\ge0$, and let $L_n$ interpolate linearly
with constant extension to the left of the first time. Put
$P_n=L_n\pi_n$, $\mu_{n,v}=(\pi_n)_\#\mu_v$.
Assume $J_{f\circ\pi_n}\in C^k(\mathcal V;\mathbb R)$ for each
$f\in C_b^k((\mathbb R^d)^{2^n};\mathbb R)$. For $1\le|\alpha|\le k$ write
$\mathcal D^\alpha_{n,v}(f)=\partial_v^\alpha J_{f\circ\pi_n}(v)$ and
$m_\alpha(v)=\partial_v^\alpha J_1(v)$.
\end{setting}

\begin{cor}[A common weight on nested grids]\label{path397:ui}
In Setting~\ref{path397:grid}, fix $\alpha,v$ and suppose
$\mathcal D^\alpha_{n,v}(f)=\int_{(\mathbb R^d)^{2^n}} f H^\alpha_{n,v}\,d\mu_{n,v}$ with integrable
weights at all levels. There exists $H_v^\alpha\in L^1(\mu_v)$ representing
every such derivative by $\int_{\PathSp{[0,T]}}(f\circ\pi_n) H_v^\alpha\,d\mu_v$ if and only if
\begin{equation}\label{path397:uitest}
 \lim_{R\to\infty}\sup_{n\ge0}
 \int_{\{|H^\alpha_{n,v}|>R\}}|H^\alpha_{n,v}|\,d\mu_{n,v}=0 .
\end{equation}
Then $H^\alpha_{n,v}\circ\pi_n\to H^\alpha_v$ in $L^1(\mu_v)$.
If this holds for all $\alpha,v$ with \eqref{path397:uitest} uniform on each
compact $K\subset\mathcal V$ and $\{\mu_v:v\in K\}$ tight, then
$J_F\in C^k(\mathcal V;\mathbb R)$ for each $F\in C_b(\PathSp{[0,T]};\mathbb R)$ and
\[
 \partial_v^\alpha J_F(v)=z m_\alpha(v)+\int_{\PathSp{[0,T]}}(F-z)H_v^\alpha\,d\mu_v
 \qquad(z\in\mathbb R).
\]
\end{cor}

\begin{prop}[Centered differences of interpolated payoffs]\label{path397:series}
In Setting~\ref{path397:grid}, assume for each $\alpha$ and compact
$K\subset\mathcal V$ either of the following conditions.
\begin{enumerate}[label=\textup{(\roman*)}]
\item Finite signed measures $\zeta_{n,v}^\alpha$ represent $\mathcal D_{n,v}^\alpha$
and satisfy
\[
 \sum_{n\ge1}\sup_{v\in K}
 \int_{(\mathbb R^d)^{2^n}}(1\wedge\supnorm{L_n y-P_{n-1}L_n y}{[0,T]})\,|\zeta_{n,v}^\alpha|(dy)<\infty .
\]
\item There are integers $0\le j_i\le k$, real random variables
$\mathsf w_{i,v}$ and continuous random paths $U_{i,v},V_{i,a,v}$,
$i\ge1$, independent of the grid level and the test, with versions
almost surely continuous in $v$. For all $n$, $v\in K$ and grid tests
$f$ in Setting~\ref{path397:grid}, they satisfy
\begin{align*}
 \mathcal D^\alpha_{n,v}(f)
 &=\sum_{i\ge1}\E_P\big[\mathsf w_{i,v}D^{j_i}f(\pi_n U_{i,v})
  [\pi_n V_{i,1,v},\ldots,\pi_n V_{i,j_i,v}]\big],\\
 \sum_{i\ge1}\E_P\left[\sup_{v\in K}\left\{|\mathsf w_{i,v}|
                 \prod_{a=1}^{j_i}\supnorm{V_{i,a,v}}{[0,T]}\right\}\right]&<\infty .
\end{align*}
\end{enumerate}
For every $F\in C_b^k(\PathSp{[0,T]};\mathbb R)$ one has
$J_F\in C^k(\mathcal V;\mathbb R)$ and for $z\in\mathbb R$,
\begin{equation}\label{path397:sum}
 \begin{aligned}
 \partial_v^\alpha J_F(v)&=z m_\alpha(v)+\mathcal D^\alpha_{0,v}(F\circ L_0-z)\\
 &\quad+\sum_{n\ge1}\mathcal D^\alpha_{n,v}
             (F\circ L_n-F\circ P_{n-1}\circ L_n).
 \end{aligned}
\end{equation}
The sum converges locally uniformly and, under (i), absolutely.
Only the payoff is interpolated. Survival is always imposed on the original
displaced path.
\end{prop}

\paragraph{A first variation of the coefficients.}
\begin{setting}[Straight displacements]\label{ito397:set}
Let $X$ be the diffusion in Setting~\ref{dir397:set}. Suppose that
$b,\sigma$ are bounded and differentiable in $x$ with uniformly bounded
first derivatives. Let $\eta=(\dot b,\dot\sigma)$ be a pair of bounded
Borel functions of $(t,x)$ of the same dimensions as $(b,\sigma)$.
Dots denote variations of the coefficients.
For fixed $x_0$ define $Y=Y[\eta]$ by
\begin{equation}\label{ito397:lin}
 dY_t=(D_xb(t,X_t)Y_t+\dot b(t,X_t))\,dt+
 \sum_{j=1}^{d_{\mathrm W}}(D_x\sigma_j(t,X_t)Y_t+\dot\sigma_j(t,X_t))\,dW_t^j,
 \qquad Y_0=0 .
\end{equation}
The direction may depend on the driving noise. Write $X[u]=X+uY$,
$\nu_n[u]$ for its law on the grid of Setting~\ref{path397:grid} restricted
to $X[u]\in K(G)$, and
$\|w\|_{1/4}=\supnorm w{[0,T]}+\sup_{0\le s<t\le T}|w(t)-w(s)|/(t-s)^{1/4}$
for $w\in\PathSp{[0,T]}$, allowing the value $+\infty$.
\end{setting}

\begin{assumption}[Grid derivatives and changes of survival]\label{ito397:ass}
In Setting~\ref{ito397:set}, for each $n$ suppose the two-sided limit
$\xi_n=\lim_{u\to0}(\nu_n[u]-\nu_n[0])/u$ exists in variation.
Assume for small $u$ that
\[
 \E_P[(1+\|X\|_{1/4}+\|Y\|_{1/4})|I_G(X[u])-I_G(X)|]\le C|u|.
\]
\end{assumption}

\begin{prop}[A criterion for passing a first variation to path payoffs]\label{ito397:main}
Under Setting~\ref{ito397:set} and Assumption~\ref{ito397:ass},
$\xi_n=H_n\nu_n[0]$ with $H_n\in L^1(\nu_n[0])$ and the mass $m=\xi_n(1)$
is independent of $n$. For $F\in C_b^1(\PathSp{[0,T]};\mathbb R)$ and $z\in\mathbb R$,
\begin{equation}\label{ito397:path}
 \left.\frac{d}{du}\right|_0\E_P[(I_G F)(X[u])]
 =zm+\lim_{n\to\infty}\E_P[I_G(X)(F(P_n X)-z)H_n(\pi_n X)] .
\end{equation}
If $\|DF(w)-DF(w')\|_{\mathrm{op}}\le C\supnorm{w-w'}{[0,T]}^\theta$
for all $w,w'\in\PathSp{[0,T]}$ and some $0<\theta\le1$, the error
at level $n$ is $O(2^{-n\theta/4})$.

For the transfer to a model $X^\lambda$, keep the initial point fixed and
take bounded Borel coefficients $(b^\lambda,\sigma^\lambda)$ equal to
$(b,\sigma)$ at $\lambda=0$. Suppose their first derivatives in
$(\lambda,x)$ are bounded and H\"older continuous of order $\rho\in(0,1]$
on $(-\lambda_0,\lambda_0)\times\mathbb R^d$ for some $\lambda_0>0$,
uniformly in time. Choose $\eta=\left.\partial_\lambda(b^\lambda,\sigma^\lambda)
\right|_0$. The right side of \eqref{ito397:path} then equals
$\left.\frac{d}{d\lambda}\E_P[(I_GF)(X^\lambda)]\right|_{\lambda=0}$
provided that, for some $\gamma>1/(1+\rho)$ and all sufficiently small
$|u|$ and $a>0$,
\begin{equation}\label{ito397:small}
 P\{\operatorname{dist}(X[u],\partial K(G))\le a\}\le C a^\gamma ,
\end{equation}
where distance is in the uniform norm and distance to the empty set is infinite.
In particular, bounded second derivatives in $(\lambda,x)$ allow $\rho=1$
and hence any $\gamma>1/2$.
\end{prop}

\subsection{Model derivatives obtained from flows}\label{part397:p4}

The flow determines the change of the initial point and the covariance.
The part of the drift change left after applying the flow is called the residual drift.
We give two ways of treating it. The first allows the drift changes for
different parameters to act at the same times and in the same directions.

\begin{setting}[Matching the coefficients]\label{par397:set}
In Setting~\ref{dir397:set}, let $D\subset\mathbb R^k$ be an open rectangle
containing $0$. Given a Borel residual drift $R^{\mathbf v}:S\to\mathbb R^d$
for $\mathbf v\in D$, with $R^{\mathbf0}=0$, put
$J_t^{\mathbf v}(x)=D_x\Phi_t^{\mathbf v}(x)$. The initial value, covariance
and drift of the model $X^{\mathbf v}$ are specified by
\begin{equation}\label{par397:match}
 \begin{aligned}
 x^{\mathbf v}&=\Phi^{\mathbf v}_0(x_0),\\
 (\sigma^{\mathbf v}(\sigma^{\mathbf v})^{\mathsf T})(t,\Phi_t^{\mathbf v}(x))
    &=J_t^{\mathbf v}(x)(\sigma\sigma^{\mathsf T})(t,x)J_t^{\mathbf v}(x)^\top,\\
 b^{\mathbf v}(t,\Phi_t^{\mathbf v}(x))
    &=(\mathfrak L\Phi^{\mathbf v})(t,x)+J_t^{\mathbf v}(x)R^{\mathbf v}(t,x).
 \end{aligned}
\end{equation}
The last two identities are for almost every $t\in[0,T]$ and all $x\in\mathbb R^d$,
for each sufficiently small $\mathbf v$. The coefficients are Borel functions
on $S$ and $\mathfrak L=\partial_t+L_t$ acts componentwise.
Only the covariance of the model is specified in the second identity.

For the first construction take an open rectangle $U\subset\mathbb R^l$
containing $0$, $l\ge1$, a map $\lambda\in C^k(D;U)$ with $\lambda(0)=0$
and a Borel function $\theta:U\times S\to\mathbb R^{d_{\mathrm W}}$. Set
\begin{equation}\label{par397:res}
 \begin{gathered}
 R^{\mathbf v}(t,x)=\sigma(t,x)\theta(\lambda(\mathbf v),t,x),\qquad
 b_u(t,x)=b(t,x)+\sigma(t,x)\theta(u,t,x),\\
 Z(u)=\exp\bigg\{\int_0^T\theta(u,t,X_t)\cdot dW_t
             -\tfrac12\int_0^T|\theta(u,t,X_t)|^2dt\bigg\},\qquad u\in U .
 \end{gathered}
\end{equation}
For a composition $\Phi$ of small flows and a Borel set $E\subseteq\mathcal X_m$,
use the measures below whenever they exist.
\begin{equation}\label{par397:M}
 \begin{aligned}
 M^G_\varnothing(\Phi,u)(E)&=\E_P[Z(u)I_G(\Phi X)\mathbf1_E(\pi(\Phi X))],\\
 M^G_{Ii}(\Phi,u)&=\left.\frac{d}{dz}\right|_{z=0}
                       M^G_I(\Phi\circ\phi_i^z,u).
 \end{aligned}
\end{equation}
Here $Ii$ appends $i$ to an increasing list $I$ of smaller indices in
$\mathcal N$. The remaining flows in $\Phi$ have larger indices and
are applied in increasing order. All measure derivatives are in total
variation. A subset of $\mathcal N$ used as a list is read in increasing
order. Write $\partial_B$ for one differentiation in each $v_i$, $i\in B$,
in this order, and $\partial_\varnothing$ for the identity. For disjoint
$I,B\subseteq\mathcal N$ put
\[
 \rho^G_{I,B}=\left.\partial_B M^G_I(\mathrm{id},\lambda(\mathbf v))
                       \right|_{\mathbf v=0},\qquad
 \nu^G=M^G_\varnothing(\mathrm{id},0).
\]
\end{setting}

\begin{assumption}[Uniform directional estimates for the changed drift]\label{par397:ass}
In Setting~\ref{par397:set} with \eqref{par397:res}, impose the following conditions.
\begin{enumerate}[label=\textup{(\roman*)}]
\item Let $n_0=2^k-1$ and $\theta(0,t,x)=0$. For almost every $t$ and every $x$,
$\theta(\cdot,t,x)\in C^{n_0}(U;\mathbb R^{d_{\mathrm W}})$.
For every compact rectangle $K\subset U$ there is a nonnegative
$B_K\in L^2(0,T)$ such that, for almost every $t$,
\begin{equation}\label{par397:env}
 \sup_{u\in K,\ x\in\mathbb R^d}\|D_u^a\theta(u,t,x)\|
      \le B_K(t)\qquad (0\le a\le n_0).
\end{equation}
Order zero denotes the function itself.
\item For each such $K$, either Assumption~\ref{dir397:ass} or
Assumption~\ref{hyp397:ass} holds with $b_u$ in place of $b$ throughout,
including the commutators. Use common bounds, partition and boundary band
where applicable, for all $u\in K$.
\end{enumerate}
\end{assumption}

The order $n_0$ concerns only $u$. The next alternative uses $k$ derivatives
in $u$ and requires a uniform estimate for a larger family of drifts.

\begin{assumption}[Linear combinations of the derivatives of the residual]\label{par397:jetass}
In Setting~\ref{par397:set} with \eqref{par397:res}, let $k\ge2$.
Impose condition \textup{(i)} of Assumption~\ref{par397:ass} with $n_0=k$.
For $\mathcal A=\{\alpha\in\mathbb N_0^l:1\le|\alpha|\le k-1\}$ and
$w\in\mathbb R^{\mathcal A}$ set
\[
 \widehat b_{u,w}(t,x)=b_u(t,x)+
          \sigma(t,x)\sum_{\alpha\in\mathcal A}w_\alpha\partial_u^\alpha\theta(u,t,x).
\]
For each compact rectangle $K\subset U$, assume that there exists $\delta_K>0$
such that either Assumption~\ref{dir397:ass} or Assumption~\ref{hyp397:ass}
holds with $\widehat b_{u,w}$ in place of $b$ throughout.
Use common bounds, partition and boundary band where applicable, for
$u\in K$ and $\max_{\alpha\in\mathcal A}|w_\alpha|<\delta_K$.
\end{assumption}

\begin{thm}[Mixed model derivatives with overlapping drift changes]\label{par397:main}
In Setting~\ref{par397:set} with \eqref{par397:res}, suppose that
Assumption~\ref{par397:ass} or Assumption~\ref{par397:jetass} holds.
For every sufficiently small $\mathbf v$, a nonexplosive diffusion
$X^{\mathbf v}$ with characteristics \eqref{par397:match} exists and is
unique in law. The measures $\rho^G_{I,B}$ exist and satisfy
$\rho^G_{I,B}\ll\nu^G$. For each $f\in B_b(\mathcal X_m;\mathbb R)$,
\begin{equation}\label{par397:mainform}
 \begin{aligned}
 \left.\partial_{v_k}\right|_0\cdots\left.\partial_{v_1}\right|_0
 \E[I_G(X^{\mathbf v})f(\pi X^{\mathbf v})]
   &=\E_P[I_G(X)f(\pi X)K^G(\pi X)],\\
 K^G(y)&=\sum_{B\subseteq\mathcal N}
   \frac{d\rho^G_{\mathcal N\setminus B,B}}{d\nu^G}(y)
                     \quad(\nu^G\text{-a.e. }y).
 \end{aligned}
\end{equation}
The left side uses the law for the indicated parameter. The derivative
holds in total variation for the observation law restricted to survival.
The formula holds for each increasing sublist, with the unused parameters
set to zero and $\mathcal N$ replaced in the sum by that sublist.

For $\varnothing\ne B\subseteq\mathcal N$, let $\mathfrak P(B)$ denote
the unordered partitions of $B$ into nonempty sets. Put
\begin{equation}\label{par397:PB}
 \begin{aligned}
 \vartheta_B(t)&=\left.\partial_B\theta(\lambda(\mathbf v),t,X_t)
                          \right|_{\mathbf v=0},\\
 L_B&=\int_0^T\vartheta_B(t)\cdot dW_t-
  \tfrac12\sum_{\varnothing\ne C\subsetneq B}
       \int_0^T\vartheta_C(t)\cdot\vartheta_{B\setminus C}(t)\,dt,\\
 P_B&=\sum_{\mathcal P\in\mathfrak P(B)}\prod_{C\in\mathcal P}L_C,
       \qquad P_\varnothing=1 .
 \end{aligned}
\end{equation}
Then $\rho^G_{I,B}$ is also the directional derivative along $I$ at
$\Phi=\mathrm{id}$, in the order of \eqref{par397:M}, of the measure
\[
 E\longmapsto \E_P[P_B I_G(\Phi X)\mathbf1_E(\pi(\Phi X))].
\]
Thus the random factor $P_B$ enters the expectation before the directional
derivatives are taken.
\end{thm}

\begin{cor}[Re-entry after a boundary hit]\label{par397:ret}
Under Setting~\ref{par397:set} with \eqref{par397:res} and either
Assumption~\ref{par397:ass} or Assumption~\ref{par397:jetass}, include $T$
once in the observations and continue to write $\pi$ for the enlarged map.
Write $y_T$ for the coordinate at $T$. Put $\mathcal T=\{y:y_T\in G(T)\}$ and
$\mathcal R=\{w:w(T)\in G(T),\ w\notin K(G)\}$. In the definition of
$\rho^G_{I,B}$ replace $I_G$ by $\mathbf1_{\mathcal R}$ or by $1$ to
obtain $\rho^{\mathcal R}_{I,B}$ or $\rho^S_{I,B}$, respectively.
Both derivatives exist and
\begin{equation}\label{par397:retid}
 \rho^G_{I,B}=\mathbf1_{\mathcal T}\rho^S_{I,B}-\rho^{\mathcal R}_{I,B},
 \qquad
 \|\rho^{\mathcal R}_{I,B}\|_{\mathrm{TV}}
   \le C\Delta^{1/(2\cdot 5^{|I|})},\qquad
 \Delta=\sup_{\Phi}P(\Phi X\in\mathcal R).
\end{equation}
Take the supremum over increasing sublists of flows, including the empty
one, with each displacement bounded in modulus by a fixed sufficiently
small number. The constant depends on this number, the directional
estimates for both domains and the bounds for the density derivatives.
\end{cor}

\begin{prop}[A sufficient condition for preserving the bracket bound]\label{par397:brchange}
In Setting~\ref{dir397:set} under Assumption~\ref{hyp397:ass}, fix
$B_\ell$ and $r=r_\ell$. On this interval replace $b$ by $b+\sigma\zeta$
where $\zeta:B_\ell\times\mathbb R^d\to\mathbb R^{d_{\mathrm W}}$
has bounded continuous derivatives $\partial_t^a D_x^\alpha\zeta$
for $2a+|\alpha|\le r$, including order zero. Then
\eqref{hyp397:brackets} holds for the new drift with a possibly smaller
positive constant, uniform for common derivative bounds. This checks
only the bracket bound in the drift tests of
Assumptions~\ref{par397:ass} and~\ref{par397:jetass}. In particular,
\eqref{hyp397:form} must be checked separately.
\end{prop}

\paragraph{Changes of drift represented by ratios at two times.}
The next construction requires directional estimates only for the
original diffusion.

\begin{assumption}[Harmonic functions on time intervals]\label{par397:ratioass}
In Setting~\ref{par397:set}, impose Assumption~\ref{dir397:ass} or
Assumption~\ref{hyp397:ass} for $b$. Choose $D_0\subseteq\mathcal N$,
possibly empty. For each $i\in D_0$, choose $0\le a_i<d_i\le T$ and
a bounded function $u_i\in C^{1,2}([a_i,d_i]\times\mathbb R^d)$
with continuous one-sided derivatives at the endpoints.
Require $\mathfrak L u_i=0$ for almost every $t\in(a_i,d_i)$ and all $x$.
For distinct $i,j\in D_0$, require
\[
 \nabla_xu_i(t,x)^\top (\sigma\sigma^{\mathsf T})(t,x)\nabla_xu_j(t,x)=0
 \quad\text{for a.e. }t\in(a_i,d_i)\cap(a_j,d_j),\quad x\in\mathbb R^d .
\]
This condition is void for disjoint open intervals.
At each $t\in\{a_i,d_i\}\setminus\{0\}$ require
\[
 u_i(t,\cdot)\in C_b^{n_i(t)}(\mathbb R^d;\mathbb R),\qquad
 n_i(t)=\#(J(t)\setminus\{i\}).
\]
Order zero means bounded and continuous. In \eqref{par397:match} use
\begin{equation}\label{par397:ratiodrift}
 R^{\mathbf v}(t,x)=\sum_{\substack{i\in D_0\\a_i<t<d_i}}
       \frac{v_i (\sigma\sigma^{\mathsf T})(t,x)\nabla_xu_i(t,x)}{1+v_i u_i(t,x)}
\end{equation}
in a rectangle small enough that each denominator is at least $1/2$.
\end{assumption}

\begin{thm}[Mixed model derivatives from endpoint ratios]\label{par397:ratio}
Under Setting~\ref{par397:set} and Assumption~\ref{par397:ratioass},
a nonexplosive diffusion with characteristics \eqref{par397:match}
exists and is unique in law for all sufficiently small $\mathbf v$.
Let $\pi'$ add all positive endpoints $a_i,d_i$ to $\pi$ in increasing
order without repetitions and let $m'$ be the resulting number of times.
Write $K'_I$ for the directional weights for $\pi'$, with
$K'_\varnothing=1$. Write $y_t$ for the coordinate at time $t$. For $y\in\mathcal X_{m'}$ put
\[
 x^{\mathbf v}_0(y)=x_0,\qquad
 x^{\mathbf v}_t(y)=(\Phi_t^{\mathbf v})^{-1}(y_t)\quad(t>0),\qquad
 z(\mathbf v,y)=\prod_{i\in D_0}
 \frac{1+v_i u_i(d_i,x^{\mathbf v}_{d_i}(y))}
      {1+v_i u_i(a_i,x^{\mathbf v}_{a_i}(y))}.
\]
In increasing order of $i\in\mathcal N$, apply $\left.\partial_{v_i}\right|_0$
if $i\in B$ and substitute $v_i=0$ otherwise. Call the result $z_B(y)$.
For every $f\in B_b(\mathcal X_m;\mathbb R)$ the first identity in
\eqref{par397:mainform} holds in total variation with $K^G(\pi X)$ replaced by
\begin{equation}\label{par397:ratweight}
 \mathcal K(X)=\sum_{B\subseteq\mathcal N}
       z_B(\pi'X)K'_{\mathcal N\setminus B}(\pi'X),
 \qquad \E_P[I_G(X)|\mathcal K(X)|]<\infty .
\end{equation}
If all fields vanish at all endpoints, this becomes
\[
 \mathcal K(X)=\sum_{B\subseteq D_0}
 \left(\prod_{i\in B}\big[u_i(d_i,X_{d_i})-u_i(a_i,X_{a_i})\big]\right)
           K'_{\mathcal N\setminus B}(\pi'X).
\]
For $D_0=\varnothing$ and $h_i=h$ for all $i$, the derivative in \eqref{par397:mainform} is the
$k$th derivative in the single parameter $\sum_{i=1}^k v_i$ at zero. In this
case $p(t)=k$ whenever $h(t,\cdot)\not\equiv0$.
\end{thm}

For either weight $K=K^G(\pi X)$ or $K=\mathcal K(X)$, centering at
$a\in\mathbb R$ gives the right side of the mixed derivative formula as
\[
 \E_P[I_G(X)(f(\pi X)-a)K]+a\,\E_P[I_G(X)K].
\]
The second expectation is the corresponding derivative of the
survival probability.

\subsection{Joint variation of a coordinate and a drift}\label{part397:c4}

We allow the initial distance and the spatial coordinate to vary together.
A second direction changes the drift in the new coordinate. We take both
derivatives before substituting a model parameter.

\begin{setting}[The coordinate and the drift]\label{coord397:set}
Let $d=d_{\mathrm W}=1$, $G(t)=(g(t),\infty)$ and
$g\in C^\infty([0,T];\mathbb R)$. Write $v,u$ for real variables in
open intervals about zero. In this construction $\Phi_v(t,\cdot)$ is
a change of coordinate. Given $d_v>0$, a standard Brownian motion $W$
under $P$, and a drift $\beta_u(t,z)$, put
\[
 Z_v(t)=d_v+W_t,\qquad X[v](t)=\Phi_v(t,Z_v(t)).
\]
For $t\in[0,T]$, $y\in\mathbb R$ and $z\in\PathSp{[0,T]}$ set
\begin{equation}\label{coord397:tilt}
 \begin{aligned}
 B_u(t,y)&=\int_0^y\beta_u(t,l)\,dl,\qquad
 V_u(t,y)=\partial_t B_u(t,y)+\tfrac12(\partial_y\beta_u(t,y)+\beta_u(t,y)^2),\\
 \mathcal L^{\rm drift}_u(z)&=B_u(T,z(T))-B_u(0,z(0))-\int_0^T V_u(t,z(t))\,dt,\\
 \mathcal I_F(v,u)&=\E_P[\mathbf1_{(0,\infty)}(\min_{0\le t\le T} Z_v(t))
             e^{\mathcal L^{\rm drift}_u(Z_v)}F(X[v])].
 \end{aligned}
\end{equation}
Use the maps $\pi_n,L_n,P_n$ of Setting~\ref{path397:grid} with
$m=2^n$, $\Delta=T/m$ and $t_i=i\Delta$.
\end{setting}

\begin{assumption}[Bounds in the coordinate measured from the wall]\label{coord397:ass}
In Setting~\ref{coord397:set} let $d_v$, $\Phi_v(t,y)$ and $\beta_u(t,y)$
be smooth in all variables, with one-sided derivatives at the time endpoints.
Assume $\Phi_v(t,0)=g(t)$ and $0<c\le\partial_y\Phi_v(t,y)\le C$.
The function $\Phi_v$ and each of its partial derivatives have at most
polynomial growth in $|y|$. The drift $\beta_u$ and all its partial
derivatives are bounded. All bounds are uniform in time and local on compact
parameter rectangles. Write $\Psi_v(t,\cdot)=\Phi_v(t,\cdot)^{-1}$.
\end{assumption}

\begin{thm}[A limit of integrals with continuous monitoring]\label{coord397:main}
Under Setting~\ref{coord397:set} and Assumption~\ref{coord397:ass},
let $k\ge1$ and $F\in C_b^k(\PathSp{[0,T]};\mathbb R)$.
On $D_n=\prod_{i=1}^m G(t_i)$ put $z_0=d_v$ and $z_i=\Psi_v(t_i,x_i)$
for $x=(x_1,\ldots,x_m)$. Define
\begin{equation}\label{coord397:density}
 \begin{aligned}
 q(\Delta,y,z)&=\frac{e^{-(y-z)^2/(2\Delta)}-e^{-(y+z)^2/(2\Delta)}}
                        {\sqrt{2\pi\Delta}}\qquad (y,z>0),\\
 \mathcal L^{\rm drift}_{n,u}(z)&=B_u(T,z_m)-B_u(0,z_0)-\Delta\sum_{i=1}^m V_u(t_i,z_i),\\
 p_n(v,u,x)&=e^{\mathcal L^{\rm drift}_{n,u}(z)}
          \prod_{i=1}^m\big[q(\Delta,z_{i-1},z_i)\partial_x\Psi_v(t_i,x_i)\big].
 \end{aligned}
\end{equation}
Then $\mathcal I_F$ is $C^k$ in $(v,u)$. For a multi-index $\alpha$
in these variables with $1\le|\alpha|\le k$ and any $b\in\mathbb R$,
\begin{equation}\label{coord397:form}
 \partial^\alpha\mathcal I_F(v,u)=\lim_{n\to\infty}\left\{
 \int_{D_n}(F(L_nx)-b)\partial^\alpha p_n(v,u,x)\,dx
       +b\int_{D_n}\partial^\alpha p_n(v,u,x)\,dx\right\}
\end{equation}
locally uniformly in the parameters. The right endpoint sum approximates
only the integral of $V_u$. Each factor $q$ includes survival between
successive observations.
\end{thm}

\begin{cor}[Choosing both directions from the coefficients]\label{coord397:lamperti}
Let $\lambda$ be a real parameter near zero. For a scalar diffusion with
smooth initial value $x_\lambda>g(0)$ and smooth coefficients $b_\lambda$,
$\sigma_\lambda>0$, write
$dX_t^\lambda=b_\lambda(t,X_t^\lambda)\,dt+\sigma_\lambda(t,X_t^\lambda)\,dW_t$,
$X_0^\lambda=x_\lambda$. Suppose the functions
\begin{equation}\label{coord397:map}
 \begin{aligned}
 \Psi_\lambda(t,x)&=\int_{g(t)}^x\frac{dy}{\sigma_\lambda(t,y)},\qquad
 d_\lambda=\Psi_\lambda(0,x_\lambda),\qquad
 \Phi_\lambda(t,\cdot)=\Psi_\lambda(t,\cdot)^{-1},\\
 \beta_\lambda(t,z)&=\left(\partial_t\Psi_\lambda+
       \frac{b_\lambda}{\sigma_\lambda}-\tfrac12\partial_x\sigma_\lambda\right)
                          (t,\Phi_\lambda(t,z))
 \end{aligned}
\end{equation}
satisfy Assumption~\ref{coord397:ass} in Setting~\ref{coord397:set},
using $v$ for the argument of $d,\Phi$ and $u$ for that of $\beta$.
For $F$ as in Theorem~\ref{coord397:main},
\begin{equation}\label{coord397:diag}
 \left.\frac{d^k}{d\lambda^k}\right|_{\lambda=0}
 \E[I_G(X^\lambda)F(X^\lambda)]
 =\left.\sum_{j=0}^k\binom{k}{j}\partial_v^j\partial_u^{k-j}
           \mathcal I_F(v,u)\right|_{v=u=0}.
\end{equation}
\end{cor}

\paragraph{A drift measurable in time.}
The next formula uses Gaussian increments and time averages of the drift.
It requires no time derivative of its primitive.

\begin{setting}[The stochastic exponential in the new coordinate]\label{rough397:set}
Retain $G(t)=(g(t),\infty)$, $v,u,W,Z_v,X[v]$ and the grid notation
of Setting~\ref{coord397:set}, now with $g\in C([0,T];\mathbb R)$.
Let $k\ge1$ be an integer. For a Borel drift $\beta_u(t,z)$ define,
whenever the integrals exist,
\begin{equation}\label{rough397:tilt}
 \begin{aligned}
 \mathcal E_{v,u}&=\exp\left\{\int_0^T\beta_u(t,Z_v(t))\,dW_t
                       -\tfrac12\int_0^T\beta_u(t,Z_v(t))^2\,dt\right\},\\
 \mathcal I_F(v,u)&=\E_P[I_G(X[v])F(X[v])\mathcal E_{v,u}].
 \end{aligned}
\end{equation}
Here $Z_v=d_v+W$ and $X[v](t)=\Phi_v(t,Z_v(t))$. When
$\E_P[\mathcal E_{0,0}]=1$, we may use the probability measure
$dP_0=\mathcal E_{0,0}\,dP$. The two changes then consist of translating
$Z_0$ by $d_v-d_0$ and applying $\Phi_v$, with density ratio
$\mathcal E_{v,u}/\mathcal E_{0,0}$.
\end{setting}

\begin{assumption}[A square-integrable time bound]\label{rough397:ass}
In Setting~\ref{rough397:set}, $d_v>0$ is $C^k$ and
$\Phi_v(t,\cdot)$ is an increasing bijection of $\mathbb R$ with
$\Phi_v(t,0)=g(t)$. Write $\Psi_v(t,\cdot)$ for its inverse.
The derivative $\partial_z\Phi_v$ is continuous in all variables and
bounded above and away from zero. Require the following on each compact
parameter rectangle $K_v\times K_u$, with all bounds uniform there.
\begin{enumerate}[label=\textup{(\roman*)}]
\item The derivatives $\partial_v^j\partial_z^a\Phi_v(t,z)$,
$j+a\le k$, are continuous in all variables and of at most polynomial
growth in $|z|$, uniformly in $t$.
\item For almost every $t$ the drift is $C^k$ in $(u,z)$ and
\begin{equation}\label{rough397:bound}
 \sup_{u\in K_u,\ z\in\mathbb R}\sum_{j+a\le k}
       |\partial_u^j\partial_z^a\beta_u(t,z)|\le B(t),
       \qquad B\in L^2(0,T),
\end{equation}
Here $B$ may depend on the rectangle.
\end{enumerate}
If $d_v$ is constant, only $a=0$ is required in \textup{(i)} and
\textup{(ii)}, in addition to the stated condition on $\partial_z\Phi_v$.
In this case $\beta_u(t,z)$ need only be $C^k$ in $u$ for every $z$
at almost every $t$.
\end{assumption}

\begin{thm}[Time averages and spatial convolution]\label{rough397:main}
In Setting~\ref{rough397:set} under Assumption~\ref{rough397:ass}
let $F\in C_b^k(\PathSp{[0,T]};\mathbb R)$. For $M\ge1$ put
$\kappa_M(z)=M\kappa(Mz)$, where $\kappa\in C_c^\infty(\mathbb R;\mathbb R)$
is nonnegative with integral one. Convolve in space alone and put
\[
 \begin{aligned}
 \beta_u^{(M)}&=\kappa_M*\beta_u,\qquad
 \Psi_v^{(M)}(t,\cdot)=\Phi_v^{(M)}(t,\cdot)^{-1},\\
 \Phi_v^{(M)}(t,z)&=(\kappa_M*\Phi_v)(t,z)-(\kappa_M*\Phi_v)(t,0)+g(t).
 \end{aligned}
\]
Use $D_n$ and $q$ of Theorem~\ref{coord397:main}, $z_0=d_v$ and now
$z_i=\Psi_v^{(M)}(t_i,x_i)$ for $1\le i\le m$. Set
\begin{equation}\label{rough397:density}
 \begin{aligned}
 \bar\beta_{u,i}(y)&=\Delta^{-1}\int_{t_{i-1}}^{t_i}\beta_u^{(M)}(s,y)\,ds,\\
 \mathcal L^{\rm drift}_{n,M}(v,u,z)&=\sum_{i=1}^m\left\{\bar\beta_{u,i}(z_{i-1})(z_i-z_{i-1})
                        -\tfrac{\Delta}{2}\bar\beta_{u,i}(z_{i-1})^2\right\},\\
 p_{n,M}(v,u,x)&=e^{\mathcal L^{\rm drift}_{n,M}(v,u,z)}
       \prod_{i=1}^m\big[q(\Delta,z_{i-1},z_i)\partial_x\Psi_v^{(M)}(t_i,x_i)\big].
 \end{aligned}
\end{equation}
Then $\mathcal I_F$ is $C^k$. For $1\le|\alpha|\le k$ and $c\in\mathbb R$,
\begin{equation}\label{rough397:form}
 \partial^\alpha\mathcal I_F(v,u)
 =c\,\partial^\alpha\mathcal I_1(v,u)
 +\lim_{M\to\infty}\lim_{n\to\infty}
  \int_{D_n}(F(L_nx)-c)\partial^\alpha p_{n,M}(v,u,x)\,dx .
\end{equation}
Both limits are locally uniform in $(v,u)$, with $\partial^\alpha$
taken at fixed $x$ inside the integral. The same iterated limit with
integrand $\partial^\alpha p_{n,M}$ gives $\partial^\alpha\mathcal I_1$.
One may omit convolution of $\Phi_v$ if $\partial_v^j\Psi_v$ and
$\partial_v^j\partial_x\Psi_v$, $0\le j\le k$, are continuous and
of at most polynomial growth in space, uniformly in time and locally
in $v$. One may omit convolution of $\beta_u$ if the full spatial
conditions in Assumption~\ref{rough397:ass}\textup{(ii)} hold.
\end{thm}

\begin{cor}[A parameter changing the diffusion coefficient]\label{rough397:actual}
In Setting~\ref{rough397:set} under Assumption~\ref{rough397:ass}
let $\lambda$ vary in the intersection of the two parameter intervals.
For each such $\lambda$, assume that $\Phi_\lambda$ is twice continuously differentiable in
space with jointly continuous spatial derivatives, and absolutely
continuous in time. Its time derivative is continuous in space at almost
every time with an integrable time bound on each compact spatial set.
Set $x_\lambda=\Phi_\lambda(0,d_\lambda)$ and
\begin{equation}\label{rough397:coef}
 \begin{aligned}
 \sigma^\lambda(t,\Phi_\lambda(t,z))&=\partial_z\Phi_\lambda(t,z),\\
 b^\lambda(t,\Phi_\lambda(t,z))&=\partial_t\Phi_\lambda(t,z)
        +\tfrac12\partial_{zz}\Phi_\lambda(t,z)
        +\beta_\lambda(t,z)\partial_z\Phi_\lambda(t,z).
 \end{aligned}
\end{equation}
The nonexplosive diffusion $X^\lambda$ with these coefficients and
initial point $x_\lambda$ exists and is unique in law. For $F$ as in
Theorem~\ref{rough397:main} and $\mathcal I_F$ in \eqref{rough397:tilt},
\[
 \frac{d^k}{d\lambda^k}\E[I_G(X^\lambda)F(X^\lambda)]
 =\sum_{j=0}^k\binom{k}{j}
   (\partial_v^j\partial_u^{k-j}\mathcal I_F)(\lambda,\lambda).
\]
\end{cor}

\subsection{Second derivatives and re-entry}\label{part397:m4}

A direction can change the time at which a path comes closest to the wall.
We isolate the resulting term in the re-entry contribution. The following
results use their own hypotheses and do not require the estimates for
the commutators.

\begin{setting}[Integration over one height]\label{max397:set}
For a continuous path $X[u]$ displaced in one direction, put
\[
 \mathcal J_F(u)=\E[I_G(X[u])F(X[u])],\qquad
 D_F(u)=\E[\mathbf1_{G(T)}(X_T[u])F(X[u])]-\mathcal J_F(u).
\]
Here $F$ is bounded and Borel. Suppose that integrating out a real
coordinate gives
\begin{equation}\label{max397:height}
 D_F(u)=\E\int_{U_T+uV_T}^{M(u)}q_F(u,y)\,dy,\qquad
 M(u)=\max_{0\le t\le T}(U_t+uV_t),
\end{equation}
where $U,V$ are continuous real random paths and
$\supnorm V{[0,T]}\le K$ for a constant $K$. For instance, given
$U,V$, terminal inclusion and survival may require a height to exceed
$U_T+uV_T$ and $M(u)$, respectively. Then $q_F$ is the conditional
density of the height times the conditional mean of the payoff at
that height. Assume $M=M(0)$ is attained at an almost surely unique
time $\tau$. Define $\bar D_F$ by replacing the upper limit in
\eqref{max397:height} by $M+uV_\tau$, using the oriented integral.
For $\delta\in\{-1,1\}$ and $a>0$ put
\begin{align*}
 \Delta U_t&=M-U_t,\qquad B_t=\delta(V_t-V_\tau),\qquad w_F=q_F(0,M),\\
 \Gamma_\delta(a)&=\max_{t\in[0,T]}(aB_t-\Delta U_t),\qquad
 L_\delta(a)=\max\{B_t:0\le t\le T,\ \Delta U_t\le a B_t,\ B_t\ge0\}.
\end{align*}
The last set contains zero. Its maximum is measurable by relaxing
the inequalities by $1/n$, taking suprema on a countable dense set
and passing to the limit.
\end{setting}

\begin{thm}[The second derivative of the re-entry term]\label{max397:general}
In Setting~\ref{max397:set}, suppose the jointly measurable $q_F$
is almost surely $C^2$ in $(u,y)$ for $|u|<u_0$, $y\in\mathbb R$.
Assume the function and its partial derivatives through order two
are bounded by a deterministic constant and their $L^1(dy)$ norms
by one integrable random variable, uniformly in $u$.
Then $\bar D_F$ is $C^2$ and, as $a\downarrow0$,
\begin{equation}\label{max397:exp}
 \begin{aligned}
 D_F(\delta a)-D_F(0)
 &=\delta a\bar D'_F(0)+\tfrac12 a^2\bar D''_F(0)
      +R_\delta(a)+o(a^2),\qquad R_\delta(a)=\E[w_F\Gamma_\delta(a)],\\
 D'_F(0)&=\bar D'_F(0)=
 \E\left[\int_{U_T}^M\partial_u q_F(0,y)\,dy+w_FV_\tau-q_F(0,U_T)V_T\right].
 \end{aligned}
\end{equation}
When $w_F\ge0$,
\[
 \tfrac a2\E[w_F L_\delta(a/2)]\le R_\delta(a)
                                 \le a\E[w_F L_\delta(a)] .
\]
Suppose now that the maximizer is almost surely unique at each fixed
$u\in(-u_0,u_0)$. Then $D_F$ is $C^1$ even if $w_F$ changes sign.
For every $C\in\mathbb R$,
\[
 D_F''(0)=\bar D_F''(0)+2C
 \quad\Longleftrightarrow\quad
 \lim_{a\downarrow0}\frac{R_\delta'(a)}{a}=2C
 \quad(\delta=-1,1),
\]
where the left side includes existence of the classical second derivative.
Either condition implies $R_\delta(a)/a^2\to C$ for both signs.
If $w_F\ge0$ almost surely, the converse also holds.
In this case the criterion for $C=0$ is $\E[w_F L_\delta(a)]=o(a)$
for both signs.
\end{thm}

\section{Contact and compensated formulae for the same diffusion}\label{sec:link}
The contact formula differentiates the test functional on surviving paths.
The compensated formula moves the path in both the test and the survival indicator.
We identify their difference when the free law admits integration by parts.

\begin{assumption}[Transfer under the free law]\label{link397:ass}
Let $P_X$ be the law of the unconditioned diffusion in Definition~\ref{def:coeff}
with $X_0=x_0\in G(0)$ and a free end. For $k\in\mathbb N$, take fields
$h_i$ of order one, $1\le i\le k$, as in Definition~\ref{def:direction}.
Let $P_0=1$ and $S_i^{\mathrm{free}},P_i\in L^1(P_X;\mathbb R)$.
The scores $S_i^{\mathrm{free}}$ refer to $P_X$. We do not identify
them a priori with the scores in Theorem~\ref{thm:onecontact}. Assume
\begin{equation}\label{link398:free}
 \E_{P_X}[D_{h_i}\psi]=\E_{P_X}[S_i^{\mathrm{free}}\psi],\qquad
 \E_{P_X}[P_{i-1}D_{h_i}\psi]=\E_{P_X}[P_i\psi]
 \quad(1\le i\le k)
\end{equation}
for every $\psi(w)=f(w(s_1),\ldots,w(s_n))$ with $n\ge1$,
$0\le s_1<\cdots<s_n\le T$ and $f\in C_b^1((\mathbb R^d)^n;\mathbb R)$.
\end{assumption}

\begin{prop}[Projection and the contribution of the boundary]\label{link397:main}
Under Assumption~\ref{link397:ass}, use the survival set of Definition~\ref{def:path}
and the path flows of Definition~\ref{def:direction}. Put
\[
 I_G(w)=\mathbf1_{K(G)}(w),\quad
 \Phi^{\mathbf v}=\Phi_{h_k}^{v_k}\circ\cdots\circ\Phi_{h_1}^{v_1},\quad
 J_F(\mathbf v)=\E_{P_X}[(I_GF)(\Phi^{\mathbf v}X)]
 \quad(\mathbf v\in\mathbb R^k).
\]
For every $F\in B_b(C([0,T];\mathbb R^d);\mathbb R)$ the following iterated
derivative exists. Take $v_1$ first, fixing the remaining variables at each step.
\begin{equation}\label{link398:ordered}
 \left.\partial_{v_k}\right|_{v_k=0}\cdots
 \left.\partial_{v_1}\right|_{v_1=0}J_F(\mathbf v)
 =\E_{P_X}[I_G(X) F(X) P_k(X)] .
\end{equation}
Suppose $p_G=P_X(K(G))>0$ and put $Q=I_GP_X/p_G$.
Let $\pi w=(w(t_1),\ldots,w(t_n))$ for $0<t_1<\cdots<t_n\le T$.
For $F=f\circ\pi$ the weight relative to the surviving observation law
$\pi_\#(I_GP_X)$ is
\[
 K_{(1,\ldots,k)}(\pi X)=\E_Q[P_k(X)\mid\pi X]\qquad Q\text{-a.s.}
\]
Thus it agrees with the weight in \eqref{dir397:center} whenever that formula applies.

Suppose also that one of cases \textup{(I)}--\textup{(IV)} of Theorem~\ref{thm:onecontact}
holds for $a=x_0$, $e=\star$, $m=k$ and $\mathsf V_i=h_i$, with
$Q^{x_0,\star}_{[0,T]}=Q$. If $P_k=\Pw_k$ $Q$-almost surely, then for
$F\in C_b^k(C([0,T];\mathbb R^d);\mathbb R)$ the derivative
in \eqref{link398:ordered} divided by the fixed mass $p_G$ is
\begin{equation}\label{link397:value}
 \begin{aligned}
 \E_Q[\Pw_k F]
 &=\E_Q[D_{h_1}\cdots D_{h_k}F]\\
 &\quad+\sum_{j=1}^k\int_{\latG}
     \E_{\Qtouch{x_0,\star}_{r,z}}[\Pw_{j-1}F_{>j}]\,\Lam_j(dr,dz).
 \end{aligned}
\end{equation}
Here $F_{>j}=D_{h_{j+1}}\cdots D_{h_k}F$ and $F_{>k}=F$.
Use the contact laws, signed measures and versions of the weights in
\eqref{eq:higher}. Equality under $Q$ alone does not specify contact values.
\end{prop}

\begin{cor}[Identification on the open set of surviving paths]\label{link398:local}
To identify the weights in Proposition~\ref{link397:main}, take $P_X$, $k$,
$P_0=1$ and $P_i\in L^1(P_X;\mathbb R)$ as in Assumption~\ref{link397:ass}.
Let each $h_i$ be a field of order $k$. Require only the second identity
in \eqref{link398:free} for every $1\le i\le k$ and every cylindrical
test specified there. Put $p_G=P_X(K(G))>0$ and
$Q=\mathbf1_{K(G)}P_X/p_G$.

Suppose Theorem~\ref{thm:onecontact} applies to each initial sequence
$(h_1,\ldots,h_j)$, $1\le j\le k$, with law $Q$. For indices common
to two sequences use the same contact measures, contact laws and
versions of the weights, including their values on contact paths. Assume
\[
 \int_{\latG}\E_{\Qtouch{x_0,\star}_{r,z}}[|\Pw_{j-1}|]\,|\Lam_j|(dr,dz)
 <\infty \qquad(1\le j\le k).
\]
Then $P_j=\Pw_j$ $Q$-almost surely for every $1\le j\le k$.
\end{cor}

\section{Unified computation of the Greeks of barrier options}\label{sec:greeks}
\begin{defn}[Contract, survival event, observation and payoff]\label{def:contract}
Fix a maturity $T>0$ and two continuous functions $\ell,u:[0,T]\to\mathbb R$ belonging to
$W^{1,\infty}(0,T)$ (Definition~\ref{def:spaces}) with $\min_{0\le t\le T}(u(t)-\ell(t))>0$,
and let the outer domain of the log price be $G_X(t)=(\ell(t),u(t))$.
Since $C^2([0,T])\subset W^{1,\infty}(0,T)$, walls of class $C^2$ are included.
For one-dimensional continuous paths $w\in C([0,T];\mathbb R)$, let
$K(G_X)=\{w:\ell(t)<w(t)<u(t)\ (0\le t\le T)\}$ be the survival set, and, for the
log price process $X$, call $\mathcal A(X;G_X)=\{X\in K(G_X)\}$ the \emph{survival event}.
Here $G_X$ stays fixed and we write $X=X^\lambda$ when the parameter is implicit.
An \emph{observation map} $\mathcal O$ is a Borel map from the log-price
path space $C([0,T];\mathbb R)$ into a Euclidean space. For the following
scalar examples, $J_{\mathcal O}$ is an open interval containing the
range of $\mathcal O$ on surviving paths:
\[
 \begin{array}{lll}
 \text{terminal log price:}&\mathcal O(w)=w(T),& J_{\mathcal O}=(\ell(T),u(T)),\\[2pt]
 \text{average log price:}&\mathcal O(w)=\dfrac1T\displaystyle\int_0^Tw(t)\,dt,& J_{\mathcal O}=\Bigl(\dfrac1T\displaystyle\int_0^T\ell(t)\,dt,\ \dfrac1T\displaystyle\int_0^Tu(t)\,dt\Bigr),\\[8pt]
 \text{average price:}&\mathcal O(w)=\dfrac1T\displaystyle\int_0^Te^{w(t)}\,dt,& J_{\mathcal O}=\Bigl(\dfrac1T\displaystyle\int_0^Te^{\ell(t)}\,dt,\ \dfrac1T\displaystyle\int_0^Te^{u(t)}\,dt\Bigr).
 \end{array}
\]
In these examples the \emph{payoff} on surviving paths is
$F(w)=f(\mathcal O(w))$ with $f\in B_b(J_{\mathcal O};\mathbb R)$,
for instance $f(y)=\mathbf1_{(c,\infty)}(y)$ for $c\in\mathbb R$.
More generally, $F$ may be a bounded Borel function of the path,
subject to the hypotheses of each result. We set
$\mathbf1_{K(G_X)}(w)F(w)=0$ off $K(G_X)$, even if $F$ is defined
only on surviving paths. The walls and the payoff are held fixed
when the model parameters vary.
\end{defn}

\begin{defn}[Three market models]\label{def:models}
Let $W^1,W^2$ be independent one-dimensional standard Brownian motions, and, for $|\rho|<1$,
let $s_\rho=\sqrt{1-\rho^2}$. The physical parameter $\lambda$ of each model ranges over an
open set $\Lambda\subset\mathbb R^k$ satisfying the following admissibility conditions.
\begin{enumerate}[label=(\roman*)]
\item \emph{Black--Scholes (BS)}. $\lambda=(S_0,\sigma_0,r,q_0)$, $S_0,\sigma_0>0$,
$r,q_0\in\mathbb R$;
$dX_t=(r-q_0-\sigma_0^2/2)\,dt+\sigma_0\,dW^1_t$, $X_0=\log S_0$.
\item \emph{Positive Heston}. $\lambda=(S_0,v_0,\nu,\rho,\alpha,\kappa,r,q_0)$,
$S_0,v_0,\nu,\alpha,\kappa>0$, $|\rho|<1$, $r,q_0\in\mathbb R$, $2\alpha>\nu^2$ (strict Feller
condition);
\[
 \begin{aligned}
 dX_t&=(r-q_0-V_t/2)\,dt+\sqrt{V_t}\,dW^1_t,\\
 dV_t&=(\alpha-\kappa V_t)\,dt+\nu\sqrt{V_t}\,(\rho\,dW^1_t+s_\rho\,dW^2_t),\qquad (X_0,V_0)=(\log S_0,v_0).
 \end{aligned}
\]
\item \emph{Shifted SABR (logarithmic form)}.
$\lambda=(f_0,v_0,\beta,\nu,\rho,\zeta,c_{\mathrm{S}},r)$, $f_0,v_0,c_{\mathrm{S}}>0$,
$|\rho|<1$, $\nu,\beta,\zeta,r\in\mathbb R$, and $e^x+\zeta>0$ on the closed interval
$[\min_{t\in[0,T]}\ell(t),\max_{t\in[0,T]}u(t)]$; with $g_\lambda(x)=c_{\mathrm{S}}(e^x+\zeta)^\beta e^{-x}$,
\[
 \begin{aligned}
 dX_t&=-\tfrac12e^{2Y_t}g_\lambda(X_t)^2\,dt+e^{Y_t}g_\lambda(X_t)\,dW^1_t,\\
 dY_t&=-\tfrac{\nu^2}2\,dt+\nu(\rho\,dW^1_t+s_\rho\,dW^2_t),\qquad (X_0,Y_0)=(\log f_0,\log v_0).
 \end{aligned}
\]
\end{enumerate}
For shifted SABR we solve the log-price equation up to first contact with either wall and keep the log price constant thereafter.
In all cases, $\ell(0)<X_0<u(0)$. The dimension of the state is $d=d_{\mathrm W}=1$ for BS and
$d=d_{\mathrm W}=2$ for the other two models. Let $P_\lambda$ be the joint law of the state and the original noise.
\end{defn}

\begin{defn}[Price and differentiation labels]\label{def:price}
Let $V_F(\lambda)=e^{-rT}\mathbb E_{P_\lambda}[\mathbf1_{K(G_X)}(X)F(X)]$
(also denoted by $V_f(\lambda)$ when $F=f\circ\mathcal O$) be the discounted price
and $p_\lambda=P_\lambda(\mathcal A(X;G_X))$ the survival probability. A finite sequence $I=(i_1,\ldots,i_m)$
of indices of coordinates of the physical parameter is called a \emph{label sequence}; when
the same index appears more than once, the occurrences are distinguished by their positions.
Let $I\oplus i=(i_1,\ldots,i_m,i)$, $\partial_\varnothing v=v$ and
$\partial_{I\oplus i}v=\partial_{\lambda_i}(\partial_Iv)$.
For example, in BS with $I=(S_0,S_0,\sigma_0)$,
$\partial_IV_f=\partial_{\sigma_0}\partial_{S_0}^2V_f$ (the $\sigma_0$-derivative of Gamma).
\end{defn}

For BS, $\sigma_\lambda\sigma_\lambda^{\mathsf T}=\sigma_0^2$.
In the Heston coordinates $(x,v)$,
\[
 (\sigma_\lambda\sigma_\lambda^{\mathsf T})(x,v)
 =v\begin{pmatrix}1&\rho\nu\\ \rho\nu&\nu^2\end{pmatrix},
 \qquad \det(\sigma_\lambda\sigma_\lambda^{\mathsf T})(x,v)
 =v^2\nu^2s_\rho^2 .
\]
In the shifted SABR coordinates $(x,y)$,
\[
 (\sigma_\lambda\sigma_\lambda^{\mathsf T})(x,y)
 =\begin{pmatrix}
 e^{2y}g_\lambda(x)^2 & \rho\nu e^y g_\lambda(x)\\
 \rho\nu e^y g_\lambda(x) & \nu^2
 \end{pmatrix}.
\]
Its determinant is $e^{2y}g_\lambda(x)^2\nu^2s_\rho^2$.
Thus on compact subsets of the respective state spaces the two
matrices are uniformly positive definite for fixed $\nu\ne0$.
The Heston price variance tends to zero as $v\downarrow0$.
For shifted SABR with $\nu=0$, the factor is deterministic and
the two-dimensional matrix has rank one.

\subsection{Contact computation of arbitrary finite-order derivatives}
\label{subsec:contact395}
We use the contact surface identity in an analytic form that retains the
second-order commutator when the covariance changes. Here the walls are
$C^\infty$. Use the models of Definition~\ref{def:models} with
$\nu\ne0$ for shifted SABR. Fix $0<t_1<\cdots<t_n\le T$.
In Definition~\ref{def:price} take
$\mathcal O(w)=(w(t_1),\ldots,w(t_n))$ and a parameter-independent
payoff $f$ smooth on a neighborhood of
$\prod_{j=1}^n[\ell(t_j),u(t_j)]$. In the factor models we first work
on bounded smooth tubes. We pass to the limit only in the total
derivatives of the price.

First take $n=1$, $t_1=T$ and terminal payoff $f$. Write $z$ for the
physical state, $z_0(\lambda)$ for its initial point, and $L_\lambda$ for its generator. Thus
\[
 L_\lambda \varphi(t,z)=b_\lambda(t,z)\cdot\nabla_z\varphi(t,z)
 +\tfrac12(\sigma_\lambda\sigma_\lambda^{\mathsf T})(t,z):D_z^2\varphi(t,z).
\] Write $G_R(t)$ for
a parameter-independent smooth bounded tube increasing to the contract
tube, with each closed tube compactly contained in the natural state space. For a terminal payoff write
$f_R(z)=\chi_R(z)f(x)$, where $x$ is the price coordinate and
$\chi_R\in C_c^\infty(G_R(T);[0,1])$ is independent of the parameter
and converges pointwise to one in the terminal interior.
Let $K_R(s,t)$ and $k_R(s,z;t,\zeta)$ denote the killed
operator and its Lebesgue density at the differentiating parameter.
Set $U_R(s,z)=(K_R(s,T)f_R)(z)$. In multi-index operations we identify
a label sequence $I=(i_1,\ldots,i_m)$ with the vector whose $j$th entry is
$\#\{a\in\{1,\ldots,m\}:i_a=j\}$, $1\le j\le k$.
Inequalities between multi-indices are componentwise.
For a state multi-index $\gamma$, put
$U^R_{I,\gamma}=\partial_\lambda^I\partial_z^\gamma U_R$,
where $z$ stays fixed under parameter differentiation, and set
\[
 \mathcal C_R[h](s,z)=\frac12\int_s^T\!\int_{\partial G_R(t)}
 (n^\top \sigma_\lambda\sigma_\lambda^{\mathsf T} n)(t,\zeta)\partial_n k_R(s,z;t,\zeta)
 h(t,\zeta)\,dS_t(\zeta)\,dt .
\]
Here $0\le s<T$, $z\in G_R(s)$, $n=n(t,\zeta)$ is the inward unit normal
and $dS_t$ is surface measure on $\partial G_R(t)$. The derivative of
$k_R$ acts on its terminal spatial variable $\zeta$.
For $0\le J\le I$, $0\le\beta\le\gamma$ write
\[
 L_{J,\beta}=
 (\partial_\lambda^J\partial_z^\beta b_\lambda)\cdot\nabla+
 \tfrac12(\partial_\lambda^J\partial_z^\beta (\sigma_\lambda\sigma_\lambda^{\mathsf T})):D^2 .
\]
\begin{prop}[Analytic contact recursion for the three models]
\label{prop:contact395}
At every finite derivative order the following recursion holds:
\begin{equation}\label{eq:contact395}
\begin{aligned}
 U^R_{I,\gamma}(s,z)
 &=\big[K_R(s,T)\partial_\lambda^I\partial_z^\gamma f_R\big](z)
   +\mathcal C_R[U^R_{I,\gamma}|_{\partial G_R}](s,z)\\
 &\quad+\sum_{\substack{J\le I,\ \beta\le\gamma\\|J|+|\beta|>0}}
 \binom{I}{J}\binom{\gamma}{\beta}
 \int_s^T\big[K_R(s,t)L_{J,\beta}U^R_{I-J,\gamma-\beta}(t,\cdot)\big](z)\,dt .
\end{aligned}
\end{equation}
For the first spatial derivatives the lateral trace is
$U^R_{I,e_j}=n_j\partial_n U^R_{I,0}$, and the trace is zero for
$\gamma=0$. Higher spatial traces are taken from the differentiated
Dirichlet problem. In particular, the integrand for the $j$th spatial derivative
with respect to $dS_t(\zeta)\,dt$ is
\[
 \tfrac12 n_j(n^\top\sigma_\lambda\sigma_\lambda^{\mathsf T}n)(t,\zeta)
 \partial_n k_R(s,z;t,\zeta)\,\partial_n U^R_{I,0}(t,\zeta).
\] The volume terms in
\eqref{eq:contact395} retain the covariance commutator; in general
they do not vanish. With all derivatives evaluated at the same parameter,
\begin{equation}\label{eq:contact395greek}
 \partial_I V_f=\lim_{R\to\infty}
 \partial_\lambda^I\big[e^{-rT}U_R(0,z_0(\lambda))\big],
\end{equation}
where the chain rule on the right uses the values in \eqref{eq:contact395}.
For finite products of one-time payoffs apply the recursion on each
successive observation interval with the product rule at the joining
times. For a general smooth finite-observation payoff use smooth
finite sums of such products and pass to the limit.
\end{prop}
For BS one can also use the path partition of
Section~\ref{subsec:restore273} and apply \eqref{eq:first} once to the
outermost translation operator of each differentiated term. In the
factor models the above contact recursion does not require a
covariance-changing path direction to have a quasi-invariance score.
For covariances depending on the parameter this gives an analytic
contact computation with volume sources, not a direct universal
path-space contact weight. In particular pure generator-parameter
derivatives have zero Dirichlet trace in their own backward equations,
but their sources contain spatial derivatives to which the contact
recursion applies.

\subsection{Four first derivatives using only the one-contact formula}\label{subsec:contact288}
In the Black--Scholes model of Definitions~\ref{def:contract} and~\ref{def:models}, fix $\ell,u\in C^2([0,T];\mathbb R)$ with $\min_{t\in[0,T]}(u(t)-\ell(t))>0$, $G_X(t)=(\ell(t),u(t))$ and a parameter-independent $F\in C_b^2(C([0,T];\mathbb R);\mathbb R)$.
\[
\begin{aligned}
 \lambda&=(S_0,\sigma_0,r,q_0),\quad S_0,\sigma_0>0,\quad x=\log S_0\in G_X(0),\\
 \mu&=r-q_0-\sigma_0^2/2,\qquad X_t^\lambda=x+\mu t+\sigma_0 W_t^1,\\
 V_F(\lambda)&=e^{-rT}\mathbb{E}[\mathbf1_{K(G_X)}(X^\lambda)F(X^\lambda)].
\end{aligned}
\]
In the order of the coordinates of $\lambda$, set $H_i[w](t)=H_i(t,w(t))$ with
\[
\begin{pmatrix}H_{S_0}(t,y)\\H_{\sigma_0}(t,y)\\H_r(t,y)\\H_{q_0}(t,y)\end{pmatrix}
=\begin{pmatrix}1/S_0\\ (y-x-\mu t)/\sigma_0-\sigma_0t\\ t\\-t\end{pmatrix}.
\]
For $z_-(t)=\ell(t)$ and $z_+(t)=u(t)$ take $n_-=1$ and $n_+=-1$. The positive contact measure
$d\nu_b(t)=\nu^b_\star(t)\,dt/\sigma_0$ for $0<t<T$ and $b\in\{-,+\}$
uses the density in \eqref{eq:scalar-contact} in unit diffusion coordinates.
It already includes the mass from the starting point.
In the indicators below, $i$ and $r$ denote coordinate labels. The probability law $\Qtouch{x,\star}_{t,z_b(t)}$ joins the two path pieces meeting that wall at time $t$. In unnormalized form the first identity of Proposition~\ref{prop:greek273} reads
\begin{equation}\label{eq:contact288}
\begin{aligned}
 e^{rT}\partial_i V_F(\lambda)
 &=\mathbb{E}\big[\mathbf1_{K(G_X)}(X^\lambda)
 \big(DF(X^\lambda)[H_i[X^\lambda]]\\
 &\hspace{33mm} -T\mathbf1_{\{r\}}(i)F(X^\lambda)\big)\big]\\
 &\quad+\sum_{b=\pm}n_b\int_0^T H_i(t,z_b(t))
 \mathbb{E}_{\Qtouch{x,\star}_{t,z_b(t)}}[F]\,d\nu_b(t).
\end{aligned}
\end{equation}
All four components reuse the same conditional expectation at each wall and time. The spot displacement is nonzero at time zero. For vega the wall displacements differ by $(u(t)-\ell(t))/\sigma_0$. The proof of that proposition chooses deterministic directions by wall and time interval and applies \eqref{eq:first} including the derivative of the partition. For example, take
\[
 F(w)=f\left(T^{-1}\int_0^T w(t)\,dt\right),\qquad f\in C_b^2(\mathbb R;\mathbb R).
\]
Then $DF(w)[H_i[w]]$ is $f'(T^{-1}\int_0^T w(t)\,dt)$ times component $i$ of
\[
 \left(\frac1{S_0},\
 \frac{T^{-1}\int_0^T w(t)\,dt-x-\mu T/2}{\sigma_0}-\frac{\sigma_0 T}{2},\
 \frac T2,\ -\frac T2\right).
\]
On the contact side the average uses the entire joined path.

\subsection{Second-order contact derivatives in the Black--Scholes model}\label{subsec:contact-hessian}
Retain the Black--Scholes setting of Section~\ref{subsec:contact288}. Let
\[
 \lambda_0=(S_0,\sigma_0,r,q_0),\qquad x=\log S_0,\qquad
 \mu=r-q_0-\sigma_0^2/2,\qquad X_t^{\lambda_0}=x+\mu t+\sigma_0 W_t^1.
\]
Write $p_{\lambda_0}=P(X^{\lambda_0}\in K(G_X))$ and
$\mathbb E^{\rm surv}_{\lambda_0}$ for expectation conditional on this event,
which has positive probability. For $F$ as below, let
$V(\lambda)=e^{-rT}\mathbb E[\mathbf 1_{K(G_X)}(X^\lambda)F(X^\lambda)]$;
all derivatives in the following formulae are evaluated at $\lambda_0$.
Each index $i$ denotes a coordinate of $\lambda_0$. The rate and dividend
rate directions vanish at time zero; spot and volatility require separate
wall displacements.
Take a parameter-independent $F\in C_b^2(C([0,T];\mathbb R);\mathbb R)$. At fixed Brownian motion the log-price tangents are
\[
\begin{array}{c|cccc}
 i&S_0&\sigma_0&r&q_0\\\hline
 H_i(t,y)&1/S_0&(y-x-\mu t)/\sigma_0-\sigma_0 t&t&-t
\end{array}
\]
Here $H_i$ denotes a physical tangent. Put $H_i[w](t)=H_i(t,w(t))$ and $H_{ij}[w](t)=H_{ij}(t)$, independent of $w$ in the latter case. The only nonzero second tangents are $H_{S_0 S_0}=-1/S_0^2$ and $H_{\sigma_0\sigma_0}(t)=-t$. The spot tangent does not vanish at zero, and $H_{\sigma_0}(t,u(t))-H_{\sigma_0}(t,\ell(t))=(u(t)-\ell(t))/\sigma_0$. A single deterministic translation fixing the initial point cannot cancel both wall displacements.

Put $z_-(t)=\ell(t)$, $z_+(t)=u(t)$, $n_-=1$, $n_+=-1$ for the inward normals. With the positive measures $d\nu_b(t)=\nu^\eta_\star(t)dt/\sigma_0$ ($b=\eta$) of \eqref{eq:scalar-contact}, extend the notation by
\[
 \mathcal B(H,L)=\sum_{b=\pm}\int_0^T n_b H(t,z_b(t))\mathbb{E}_{\Qtouch{x,\star}_{t,z_b(t)}}[L]\,d\nu_b(t).
\]
For a direction $h$ take $H(t,y)=h(t)$. \paragraph{Operators in the result.}
For $h\in C^2[0,T]$ with $h(0)=0$ put $\mathcal D_h=D_h-I_h$, with $I_h$ acting by multiplication. A version valid also on contact paths is
\[
 I_h(w)=\sigma_0^{-2}\left[h'(T)(w(T)-x-\mu T)
 -\int_0^T h''(t)(w(t)-x-\mu t)dt\right].
\]
For $L\in C_b^1(C([0,T];\mathbb R);\mathbb R)$, apply
Theorem~\ref{thm:onecontact}(III) at order one with free end.
Assumption~\ref{as:scalar} holds since the separated $C^2$ walls are in
$W^{1,4}(0,T)$, the start is interior and the Lamperti map $y\mapsto y/\sigma_0$
gives constant drift $\mu/\sigma_0$. The direction $h/\sigma_0$ in these
coordinates starts at zero and has square-integrable derivative.
Thus the physical direction is $h$ and \eqref{eq:first} gives $p_{\lambda_0}\mathbb{E}^{\rm surv}_{\lambda_0}[\mathcal D_hL]=-\mathcal B(h,L)$. For each wall set $g_{i,b}(t)=-H_i(t,z_b(t))$. With the path partition $\chi_{n\alpha}$ and deterministic directions $g_{i,n\alpha}$ constructed in Section~\ref{subsec:restore273}, put
\[
 \mathcal R_i F=\sum_{n\ge n_0}\sum_{\alpha\in\{-,+\}^{2^n}} \mathcal D_{g_{i,n\alpha}}(\chi_{n\alpha}F).
\]
The operator differentiates the cutoff too. Freezing a path-dependent direction inside a deterministic identity would miss this term.

\begin{prop}[Four first and ten second sensitivities between moving walls]\label{prop:greek273}
Set $e_i=-T\mathbf1_{\{r\}}(i)$, $a_i=\mathbf1_{\{\sigma_0\}}(i)/\sigma_0$ and
\[
\begin{aligned}
 F_i(w)&=DF(w)[H_i[w]]+e_i F(w),\\
 F_{ij}(w)&=D^2F(w)[H_i[w],H_j[w]]+DF(w)[H_{ij}[w]]\\
 &\quad+e_iDF(w)[H_j[w]]+e_jDF(w)[H_i[w]]+e_ie_j F(w),\\
 L_{ij}(t,y)&=H_{ij}(t)-a_iH_j(t,y)-a_jH_i(t,y).
\end{aligned}
\]
With the partition of Section~\ref{subsec:restore273} $V$ is of class $C^2$ and
\begin{equation}\label{eq:hess273}
\begin{aligned}
 e^{rT}\partial_i V&=p_{\lambda_0}\mathbb{E}^{\rm surv}_{\lambda_0}[F_i]+\mathcal B(H_i,F),\\
 e^{rT}\partial_{ij} V
 &=p_{\lambda_0}\mathbb{E}^{\rm surv}_{\lambda_0}[F_{ij}]+\mathcal B(H_i,F_j)+\mathcal B(H_j,F_i)+\mathcal B(L_{ij},F)\\
 &\quad+\tfrac12\{\mathcal B(H_i,\mathcal R_jF)+\mathcal B(H_j,\mathcal R_iF)\}.
\end{aligned}
\end{equation}
In particular $L_{S_0 S_0}=-S_0^{-2}$, $L_{S_0\sigma_0}=-(S_0\sigma_0)^{-1}$, $L_{\sigma_0\sigma_0}=-t-2H_{\sigma_0}/\sigma_0$, $L_{\sigma_0 r}=-t/\sigma_0$, $L_{\sigma_0 q_0}=t/\sigma_0$. The other entries vanish up to symmetry.
\end{prop}

\paragraph{An arbitrary-order path contact formula for BS.}
Retain the notation of Section~\ref{subsec:contact-hessian}, with
$F\in C_b^m(C([0,T];\mathbb R);\mathbb R)$ and $m\ge1$. For a nearby
parameter $\lambda'$ and reference parameter $\lambda$, put
$\kappa=\sigma_0'/\sigma_0$,
$d_*(t)=\log S'_0+\mu' t-\kappa(\log S_0+\mu t)$,
$\Psi_*w=\kappa w+d_*$,
and $\Phi_{\lambda'}(w)=e^{-(r'-r)T}F(\Psi_*w)$.
Use the fixed path partition $\chi_{n\alpha}$ of
Section~\ref{subsec:restore273} and its directions
$g_{\lambda',n\alpha}$ formed by interpolating
$((1-\kappa)z_b-d_*)/\kappa$ as there.
Let $I=(i_1,\ldots,i_m)$ be a label sequence. For a subset $E$ of
$\{1,\ldots,m\}$ let $I_E$ retain the labels in their original order;
differentiate with respect to $\lambda'$ and evaluate at $\lambda'=\lambda$:
\[
 \Phi_E=\left.\partial_{I_E}\Phi_{\lambda'}\right|_{\lambda},\qquad
 g_{E,n\alpha}=\left.\partial_{I_E}g_{\lambda',n\alpha}\right|_{\lambda}
 \quad(E\ne\varnothing).
\]
Put $\Phi_\varnothing=F$. For a nonempty subset $B$ let $\Pi(B)$ be its set of partitions into
nonempty blocks. For each partition order its blocks
$B_1,\ldots,B_q$ by increasing least element.
\begin{prop}[Arbitrary-order contact Greeks in BS]\label{prop:bscontact395}
Under these assumptions,
\begin{equation}\label{eq:bscontact395}
\begin{aligned}
 e^{rT}\partial_I V_F
 &=p_\lambda\mathbb E^{\mathrm{surv}}_\lambda[\Phi_{\{1,\ldots,m\}}]\\
 &\quad-\sum_{n\ge n_0}\sum_{\alpha\in\{-,+\}^{2^n}}
 \sum_{\varnothing\ne B\subseteq\{1,\ldots,m\}}
 \sum_{\{B_1,\ldots,B_q\}\in\Pi(B)}
 \mathcal B\left(g_{B_1,n\alpha},
 \mathcal D_{g_{B_2,n\alpha}}\cdots \mathcal D_{g_{B_q,n\alpha}}
 (\chi_{n\alpha}\Phi_{\{1,\ldots,m\}\setminus B})\right).
\end{aligned}
\end{equation}
Empty products of the operators $\mathcal D_h=D_h-I_h$ are the identity.
The sum is absolutely convergent. The formula uses only one-contact
laws. At $m=1,2$ it gives the formulae in
Proposition~\ref{prop:greek273} on their common class of payoffs.
At $m=1$ the first derivative only requires $F\in C_b^1$.
\end{prop}

\subsection{Numerical contact calculations on nonparallel moving walls}\label{subsec:numeric308}
The named Greeks below are derivatives per unit change in the physical
parameter, with the two wall functions fixed and continuous monitoring.
See Section~\ref{subsec:numeric-proof392} for evaluation.

\paragraph{Black--Scholes.}
Take $T=1$, $S_0=100$, $\sigma_0=0.22$, $r=0.03$, $q_0=0.01$;
in the coordinate $x=X-\log100$, set
\[
 z_\pm(t)=-0.04+\mu_*t\pm0.28(1+0.35t),\qquad
 \mu_*=0.03-0.01-0.22^2/2 .
\]
Put $\vartheta(y)=\pi(y-z_-(T))/(z_+(T)-z_-(T))$ and
$f(y)=10\sin^6(\vartheta(y))(1+0.35\cos(\vartheta(y)))$.

\paragraph{Shifted SABR and Heston.}
Take $T=0.5$, initial price $1$, $r=0.03$, $q_0=0.01$ (Heston).
The log-price walls and terminal payoff are
\[
\begin{aligned}
 \ell(t)&=-0.22+0.025\sin(2\pi t/T),&
 u(t)&=0.25-0.02\sin(\pi t/T),\\
 f(y)&=
 \begin{cases}
 3\exp\{1-(1-(y/0.17)^2)^{-1}+y\},& |y|<0.17,\\
 0,& |y|\ge0.17 .
 \end{cases}
\end{aligned}
\]
For shifted SABR take $v_0=0.2$, $\nu=0.25$, $\beta=0.7$,
$\rho=0$, $\zeta=0.2$, $c_{\rm S}=1/1.2^{0.7}$.
For Heston take $v_0=0.04$, $\alpha=0.08$, $\kappa=2$,
$\nu=0.16$, $\rho=0$.
The numerical factor coordinates are $Y-\log(0.2)$ in SABR and $\sqrt V$ in
Heston, with absorbing factor boundaries $(-1.5,1.5)$ and $(0.035,0.5)$,
respectively.
\begin{center}\small
\begin{tabular}{llr}\hline
Model & Greek & contact\\\hline
BS & Delta & $-0.04320701$\\
 & Gamma & $-0.008785277$\\
 & Vega & $-17.647284$\\
 & Rho & $-6.9297894$\\
Shifted SABR & Delta & $1.36256$\\
 & Gamma & $-83.0630$\\
Heston & Delta & $0.52249$\\
 & Gamma & $-83.8912$\\\hline
\end{tabular}
\end{center}
In BS quadrature with $64$ and $128$ nodes gave agreement to the accuracy shown.
For the two factor models the values use $N=160$ price intervals,
$N/2$ factor intervals and $3N$ PDE time steps.
At $N=96$ the values of Delta and Gamma were $(1.36234,-83.1026)$
for SABR and $(0.52241,-83.9350)$ for Heston.
Enlarging the factor intervals to $(-2,2)$ and $(0.02,0.65)$ at
$N=96$ changed the values by less than $4\cdot10^{-5}$ in absolute value.
The two factor experiments concern finite exhaustion approximations.
The checks are empirical, not rigorous cap-removal or discretization error bounds.

\paragraph{Breakdown of the contact calculations.}
Before rounding, the discounted contributions below sum to the contact column above.
For Gamma this is the analytic boundary-trace evaluation, not a term-by-term
evaluation of the path partition in \eqref{eq:hess273}.
\begin{center}\small
\begin{tabular}{lrrrr}\hline
BS & Delta & Gamma & Vega & Rho\\\hline
Interior & $-0.02795940$ & $-0.007332751$ & $-12.1826843$ & $-6.3836372$\\
Lower wall & $0.01219305$ & $-0.000615699$ & $-2.2025808$ & $0.6447418$\\
Upper wall & $-0.02744066$ & $-0.000836827$ & $-3.2620187$ & $-1.1908939$\\\hline
\end{tabular}

\medskip
\begin{tabular}{lrr}\hline
Shifted SABR & Delta & Gamma\\\hline
Terminal & $0.553273$ & $-73.85829$\\
Lower wall & $1.351153$ & $-8.44894$\\
Upper wall & $-0.541869$ & $-0.73869$\\
Interior source & $0$ & $-0.01709$\\\hline
\end{tabular}
\end{center}
The separate components can be appreciably larger than their sum.
The calculation uses no Monte Carlo or closed-form barrier-option price.

\subsection{Two moving-domain diffusion examples}\label{subsec:multi395}
We use the same reference construction in dimensions two and three.
Put $T=0.7$, $D=\prod_{j=1}^d(0,L_j)$ and let
$Z_t^j=x_j+\mu_jt+W_t^j$, $j=1,\ldots,d$, where the $W^j$ are
independent standard Brownian motions. Let $a_j(t)=1+(j+1)t/5$ and set
\[
\begin{aligned}
 \Phi_t^{(2)}(z)&=(a_1(t)z_1+0.18z_2,\ a_2(t)z_2+0.1t),\\
 \Phi_t^{(3)}(z)&=(a_1(t)z_1,\ a_2(t)z_2+0.2\sin z_1,\ 
                         a_3(t)z_3+0.15\sin z_2).
\end{aligned}
\]
Both maps are smooth invertible maps of $\mathbb R^d$. Take $X_t=\Phi_t^{(d)}(Z_t)$ and
$G(t)=\Phi_t^{(d)}(D)$. In physical coordinates, at
$z=(\Phi_t^{(d)})^{-1}(x)$, the diffusion has coefficients
\[
\begin{aligned}
 b(t,x)&=\partial_t\Phi_t^{(d)}(z)+D_z\Phi_t^{(d)}(z)\mu+
            \tfrac12\Delta_z\Phi_t^{(d)}(z),\\
 \sigma(t,x)&=D_z\Phi_t^{(d)}(z).
\end{aligned}
\]
The two domains change size in time; the second has curved faces and
state-dependent covariance. In both cases time-dependence can equivalently
be handled by adjoining a deterministic time coordinate.
The differentiated parameter is $\mu_1$, with all other data fixed.
Use the terminal payoff
$F(x)=\prod_{j=1}^d f(((\Phi_T^{(d)})^{-1}(x))_j)$, where
$f(y)=1+y+y^2/3$ on the coordinate intervals and is smoothly
extended as a bounded function outside a neighborhood of these intervals.
Let
$M(\mu)=\mathbb E[\mathbf1_{K(G)}(X)F(X_T)]$.
The input triples $(x_j,L_j,\mu_j)$ are
\[
\begin{array}{ll}
 d=2:&(0.43,1.2,0.16),\ (0.6,1.5,-0.12),\\
 d=3:&(0.72,1.6,-0.21),\ (0.41,1.1,0.08),\ (0.9,1.8,0.14).
\end{array}
\]
\begin{center}\small
\begin{tabular}{lrr}\hline
 & $\partial_{\mu_1}M$ & $\partial_{\mu_1}^2M$\\\hline
 $d=2$ & $0.01146120$ & $-0.05760996$\\
 $d=3$ & $0.02082501$ & $-0.03564289$\\\hline
\end{tabular}
\end{center}
Each calculation is performed in the same reference coordinates and transported
to the physical moving domain. The contact calculation uses inward derivatives
of the killed kernel on each contributing face.
Using $64$ and $128$ spatial quadrature nodes gave agreement at the displayed
precision; the details are in Section~\ref{subsec:multi-proof395}.
These examples concern diffeomorphic images of products, not arbitrary curved domains.

\subsection{Compensated weights for two moving barriers}\label{fin397:sec}

\begin{notation}[Payoffs and weights]\label{fin397:notation}
Retain Definitions~\ref{def:contract}--\ref{def:price}.
Allow a bounded Borel payoff $F(X)$ of the log price on the part of the
path specified in each result. On a finite grid, $F(X)=f(\pi X)$ with
$\pi w=(w(t_1),\ldots,w(t_m))$ for $0<t_1<\cdots<t_m=T$ as in
Setting~\ref{dir397:set}. An unused final
value can always be appended. The two barriers are monitored throughout
$[0,T]$. Write $I_{G_X}(X)$ for the indicator that
$\ell(t)<X_t<u(t)$ for all $t\in[0,T]$.
The payoff and the barriers stay fixed under differentiation.
A weight $D$ for a Greek represents that derivative of the price as
\begin{equation}\label{fin397:weight}
 e^{-rT}\E_{P_\lambda}[I_{G_X}(X)F(X)D].
\end{equation}
Write $K[h_1,\ldots,h_j]$ for $K_I$ of Theorem~\ref{dir397:main}
on this grid with the indicated fields in order, evaluated at $\pi X$.
Repeated fields have distinct indices. In one dimension a field specified
near the closed price band may be cut off smoothly outside a larger interval.
\end{notation}

\begin{prop}[Translations and changes of scale in BS]\label{fin397:bs}
In Notation~\ref{fin397:notation}, take a finite grid in BS. Put
$x_0=\log S_0$, $s=\sigma_0$, $\mu=r-q_0-s^2/2$ and use the four fields
\[
 \mathbf 1(t,z)=1,\qquad h_r(t,z)=t,\qquad
 h_s(t,z)=\frac{z-x_0-\mu t}{s}-st,\qquad h_c(t,z)=z-x_0.
\]
The following weights apply to bounded Borel payoffs.
\begin{equation}\label{fin397:basic}
 \begin{aligned}
 D_{\mathrm{Delta}}&=K[\mathbf 1]/S_0,&
 D_{\mathrm{Gamma}}&=(K[\mathbf 1,\mathbf 1]-K[\mathbf 1])/S_0^2,\\
 D_{\mathrm{Rho}}&=K[h_r]-T,&
 D_{q_0}&=-K[h_r],\qquad D_{\mathrm{Vega}}=K[h_s].
 \end{aligned}
\end{equation}
For simultaneous computation of Vega and Volga take
$B_1=K[h_c]$, $B_2=K[h_c,h_c]$ and put
\[
 w=\frac{X_T-x_0-\mu T}{s},\qquad c=-\frac{r-q_0}{s}-\frac s2,\qquad
 c_*=\frac{r-q_0}{s}-\frac s2.
\]
The weights for the first and second derivatives with respect to
$\log s$ are
\begin{equation}\label{fin397:logvol}
 J_1=B_1+cw,\qquad
 J_2=B_2+2c\left(wB_1-\frac{X_T-x_0}{s}\right)
          +c^2(w^2-T)+c_*w .
\end{equation}
Thus $D_{\mathrm{Vega}}=J_1/s$ and
$D_{\mathrm{Volga}}=(J_2-J_1)/s^2$ represent $\partial_s$ and
$\partial_s^2$, respectively. All mixed derivatives of finite order
in $(S_0,s,r,q_0)$ also have weights. They use translations by a
constant and by a multiple of $t$, followed by a change of scale.
\end{prop}

\begin{prop}[Weights on successive affine intervals]\label{fin397:affine}
In Proposition~\ref{fin397:bs} let both walls be piecewise affine and include
all their breakpoints in the grid. On an interval of length $\Delta$ let
$x,y$ be the two log prices, $\ell_-,\ell_+$ the two lower wall values and
$w_-,w_+$ the two widths, in chronological order. Set
\[
 a=\frac{x-\ell_-}{w_-},\qquad b=\frac{y-\ell_+}{w_+},\qquad
 D_\Delta=s^2\Delta,\qquad \tau=\frac{D_\Delta}{w_-w_+},\qquad d=y-x-\mu\Delta .
\]
For $a,b\in(0,1)$ and $\tau>0$ write
\[
 H=H(\tau,a,b)=2\sum_{n=1}^\infty e^{-n^2\pi^2\tau/2}
            \sin(n\pi a)\sin(n\pi b),\qquad H_j=\partial_a^j H .
\]
Here $\pi$ in the sine series denotes the circular constant.
The transition density with survival, with respect to $dy$, is
\begin{equation}\label{fin397:kernel}
 k(x,y)=\sqrt{\frac{\tau}{D_\Delta}}\exp\left(-\frac{d^2}{2D_\Delta}
                   +\frac{(b-a)^2}{2\tau}\right)H .
\end{equation}
The product of these factors, one per interval, gives the density on
the enlarged grid, where $m$ now counts the intervals after refinement. Each mixed Greek has weight
$\partial_I(e^{-rT}\prod_{j=1}^m k_j)/(e^{-rT}\prod_{j=1}^m k_j)$, with the
observed log prices held fixed and $x_0=\log S_0$ varied with $S_0$.
The first-order contributions of one interval to Vega and to the
undiscounted rate derivative are, respectively,
\begin{equation}\label{fin397:vega}
 \frac1s\left(\frac{d^2}{D_\Delta}-\frac{(b-a)^2}{\tau}
                         -d+\frac{\tau H_2}{H}\right),\qquad
 \frac{d}{s^2}.
\end{equation}
The same product rule holds for BS parameters constant on each interval
if their change points are included, with the discount replaced by
$\exp(-\sum_{j=1}^m r_j\Delta_j)$. Sum contributions over every interval
carrying a common parameter.
\end{prop}

\begin{prop}[Spot derivatives for observations starting at positive time]\label{fin397:spot}
In Notation~\ref{fin397:notation}, take any of the three models.
Fix $0<t_*\le T$. Allow any bounded Borel payoff of $X|_{[t_*,T]}$.
Let $p$ denote the initial price $S_0$ or $f_0$. In BS and Heston put
$\Psi(x)=x$. For shifted SABR choose a fixed $x_{\rm ref}$ in the
price band and put
\[
 \Psi(x)=\int_{x_{\rm ref}}^x\frac{dz}{g_\lambda(z)} .
\]
Write $U=\Psi(X)$, $\chi(p)=\Psi(\log p)$ and let $Z$ consist of $U$
and the factor $V$ or $Y$, when present. Omit a constant factor.
Let $\eta^v$ be the law of $Z_{t_*}$ restricted to survival up to $t_*$
when $U_0$ is increased by $v$ and the other initial coordinates stay fixed.
Then $\eta^v$ is smooth in total variation near zero, and the weights
\[
 K^{\mathrm{spot}}_j=\frac{d(\partial_v^j\eta^v|_{v=0})}{d\eta^0}(Z_{t_*}),
 \qquad j\ge1 ,
\]
exist. They are obtained by translation in the first coordinate and
the drift correction in Theorem~\ref{par397:main} on increasing bounded
factor intervals, as detailed in Section~\ref{fin397:proofs}. The weights
in \eqref{fin397:weight} for the first two spot derivatives are
\begin{equation}\label{fin397:spotweights}
 D_{\mathrm{Delta}}=\chi'(p) K^{\mathrm{spot}}_1,\qquad
 D_{\mathrm{Gamma}}=\chi'(p)^2 K^{\mathrm{spot}}_2+\chi''(p)K^{\mathrm{spot}}_1 .
\end{equation}
Higher orders follow by the chain rule with $v=\chi(p+\delta)-\chi(p)$.
\end{prop}

\begin{prop}[Rates and dividends on the entire path]\label{fin397:rate}
In Notation~\ref{fin397:notation}, allow any bounded Borel payoff of
$X|_{[0,T]}$. For BS put $M=W^1_T/s$ and $Q=T/s^2$, where $s=\sigma_0$.
For positive Heston put
\[
 M=\int_0^T\frac{dW^1_t-(\rho/s_\rho)dW^2_t}{\sqrt{V_t}},
 \qquad Q=\frac1{s_\rho^2}\int_0^T\frac{dt}{V_t}.
\]
Let $a,b$ be the increments in $r,q_0$, respectively, and
let $j,l$ be nonnegative integers. The log-price displacement
$(a-b)t$ yields the weight
\begin{equation}\label{fin397:rates}
 \left.\partial_a^j\partial_b^l
  \exp\left\{-aT+(a-b)M-\tfrac12(a-b)^2Q\right\}\right|_{a=b=0}
\end{equation}
for $\partial_r^j\partial_{q_0}^l$ of every finite order.
In shifted SABR the weight for $\partial_r^j$ is $(-T)^j$.
\end{prop}

For example, Proposition~\ref{fin397:rate} covers the lookback digital
$F(w)=\mathbf1_{(c,\infty)}(\max_{t_*\le t\le T}e^{w(t)})$
for $0\le t_*\le T$ and the Asian digitals in Definition~\ref{def:contract}.
For the spot derivatives in Proposition~\ref{fin397:spot}, the
averaging or monitoring of the payoff must start at $t_*>0$,
while barrier monitoring still starts at zero. This also allows
terminal digitals. For other grid approximations,
Section~\ref{fin397:proofs} explains the role of uniform integrability
when the mesh tends to zero.

\paragraph{Numerical values for two nonparallel BS walls.}
Take the BS data and the shifted coordinate $y=X_T-\log100$ of
Section~\ref{subsec:numeric308}. Use first the smooth payoff there
and then $\mathbf1_{(0.03,\infty)}(y)$. In both calculations the wall
slope parameter $\mu_*$ is held fixed. The survival probability is
$0.768146319550$ in both cases. The following values use the compensated
weights in Propositions~\ref{fin397:bs} and~\ref{fin397:affine}.
\begin{center}\small
\begin{tabular}{lrr}\hline
 & Smooth payoff & Digital payoff\\\hline
Price & $3.587697337984$ & $0.277235691468$\\
Delta & $-0.043207006503$ & $0.003945221865$\\
Gamma & $-0.008785276507$ & $-0.000895995671$\\
Vega & $-17.64728378274$ & $-1.697657629437$\\
Volga & $10.39082951836$ & $4.253952194787$\\
Rho & $-6.929789365600$ & $0.508907244028$\\\hline
\end{tabular}
\end{center}
For the smooth payoff, the four entries also evaluated by the contact
formula in Section~\ref{subsec:numeric308} agree to the precision shown there.

\subsection{A limit of compensated Greeks for smooth path payoffs in BS}\label{fin397:path}

\begin{prop}[A change of volatility on the entire interval]\label{fin397:extension}
Retain the two walls of Definition~\ref{def:contract}. In
Setting~\ref{path397:grid} take $d=1$ and
\[
 Y_v(t)=x+\mu t+sW_t^1,\qquad v=(x-x_0,\mu-\mu_{\rm ref},\log(s/s_0)),
\]
where the base point is $(x_0,\mu_{\rm ref},s_0)$ with
$\ell(0)<x_0<u(0)$ and $s_0>0$. Let $\mathcal V$ be the set where
$\ell(0)<x<u(0)$. In this setting
\[
 \mu_v(B)=\mathbb E[I_{G_X}(Y_v)\mathbf1_B(Y_v)],\qquad
 J_F(v)=\int_{\PathSp{[0,T]}}F(w)\,\mu_v(dw),\qquad
 m_\alpha(v)=\partial_v^\alpha J_1(v)
\]
for Borel $B$ in path space. The grid map $\pi_n$ records $Y_v$ at
$iT2^{-n}$, $1\le i\le2^n$. The map $L_n$ interpolates these values
linearly and is constant before the first observation. We write
$\mathcal D^\alpha_{n,v}(f)=\partial_v^\alpha J_{f\circ\pi_n}(v)$.
For $k\ge1$ and $F\in C_b^k(\PathSp{[0,T]};\mathbb R)$
we have $J_F\in C^k(\mathcal V;\mathbb R)$. For $1\le|\alpha|\le k$ and every
constant $b$,
\begin{equation}\label{fin397:centerpath}
 \partial_v^\alpha J_F(v)=b\,m_\alpha(v)+
    \lim_{n\to\infty}\mathcal D_{n,v}^\alpha(F\circ L_n-b)
\end{equation}
locally uniformly in $v$. Here $v_3$ varies the log volatility at
fixed $x,\mu$. At the evaluation point put
$h_*(t,z)=z-x-\mu t$. The weight for $\mathcal D_{n,v}^\alpha$,
with fields listed in the order of application, is
\[
 K[\underbrace{h_*,\ldots,h_*}_{\alpha_3},
   \underbrace{\mathbf1,\ldots,\mathbf1}_{\alpha_1},
   \underbrace{h_r,\ldots,h_r}_{\alpha_2}]
\]
on the $n$th grid. On affine intervals one can also use
\eqref{fin397:kernel}. Substitute
$x=\log S_0$, $\mu=r-q_0-s^2/2$, $s=\sigma_0$ and include the discount
to obtain the BS Greeks through order $k$.
Even for the first derivative in $v_3$ at $v=0$ there is no single
$H\in L^1(\mu_0)$ representing this limit by
$\int_{\PathSp{[0,T]}} F H\,d\mu_0$ for every smooth bounded cylindrical $F$,
where $\mu_0$ denotes the surviving path measure at $v=0$.
The same obstruction holds for Vega with $r,q_0$ fixed.
\end{prop}

For instance, a smooth bounded function of a time average of the log
price is admissible if its derivatives through order $k$ are bounded.
For an average of the price, first replace $z\mapsto e^z$ by a smooth
bounded function with bounded derivatives agreeing with it on the
closed log-price band. Both choices leave the payoff unchanged on
survival. A digital function of an average requires a separate argument.
\section{Semi-general lemmas for the proofs of the infinite-dimensional integration-by-parts formulae}\label{sec:ibpf-lemmas}
We collect the lemmas used in Sections~\ref{sec:ibpf-proofs}, \ref{sec:comp-proof} and~\ref{sec:link-proof}.
For a closed interval $J\subset[0,T]$, paths $w,v\in C(J;\mathbb R^d)$ and real functionals $F,H$ on this space, put
\[
 \begin{aligned}\supnorm{w}J&=\sup_{t\in J}|w(t)|\quad(w\in C(J;\mathbb R^d)),\\ \Kpair[F,H](w,v)&=\tfrac12(F(w)-F(v))(H(w)-H(v)).\end{aligned}
\]

\subsection{Semi-general lemmas for the distribution-type formula}\label{subsec:lem-dist}

\begin{glem}[Integral representation of central differences and first-order Taylor compensations]\label{lem:central-diff}
Let $m,k\ge0$ be integers, $\epsilon_i>0$ ($1\le i\le m$), $\boldsymbol u=(u_1,\ldots,u_m)$
and $\boldsymbol v=(v_1,\ldots,v_k)$. Let $f(\boldsymbol u,\boldsymbol v)$ be real-valued and
of class $C^{m+2k}$ on a neighborhood of
$\prod_{i=1}^m[-\epsilon_i,\epsilon_i]\times[0,1]^k$. For $k=0$ it suffices that $f$ and the successive derivatives taken once each in order $u_m,\ldots,u_1$ be continuous, since one can integrate in that order. Consider the operations acting on one
variable with the other variables fixed,
\[
 \mathrm d_if=\frac{f|_{u_i=\epsilon_i}-f|_{u_i=-\epsilon_i}}{2\epsilon_i},\qquad
 \mathrm b_jf=f|_{v_j=1}-f|_{v_j=0}-(\partial_{v_j}f)|_{v_j=0},
\]
and $\mathrm Df=\partial_{u_1}\cdots\partial_{u_m}\partial_{v_1}^2\cdots\partial_{v_k}^2f$.
Taking the measure
$\lambda_{\mathsf J}(d\boldsymbol\xi,d\boldsymbol v)=2^{-m}\prod_{j=1}^k(1-v_j)\,d\boldsymbol\xi\,d\boldsymbol v$
on $\mathsf J=[-1,1]^m\times[0,1]^k$ (if $m=k=0$, then $\mathsf J$ is a single point of mass
$1$ and the operation is the identity), we have
\begin{equation}\label{eq:central-diff}
 \mathrm d_1\cdots\mathrm d_m\mathrm b_1\cdots\mathrm b_kf(\boldsymbol 0,\boldsymbol 0)
 =\int_{\mathsf J}(\mathrm Df)\bigl((\epsilon_1\xi_1,\ldots,\epsilon_m\xi_m),\boldsymbol v\bigr)\,\lambda_{\mathsf J}(d\boldsymbol\xi,d\boldsymbol v),\qquad \lambda_{\mathsf J}(\mathsf J)=2^{-k}.
\end{equation}
In particular, the error of the left-hand side when $f$ is replaced by $\tilde f$ is at most
$\int_{\mathsf J}|\mathrm D(f-\tilde f)((\epsilon_i\xi_i)_{i=1}^m,\boldsymbol v)|\,d\lambda_{\mathsf J}$, and no reciprocal of the
difference widths appears. On the other hand, when $k=0$ and it is known only that the
absolute value of the error at each vertex is at most $\varepsilon$, the upper bound is
$\varepsilon/\prod_i\epsilon_i$, and this coefficient cannot be improved.
\end{glem}
\begin{proof}
In one variable, $\mathrm d_if=\frac12\int_{-1}^1\partial_{u_i}f|_{u_i=\epsilon_i\xi}\,d\xi$
(the fundamental theorem of calculus) and
$\mathrm b_jf=\int_0^1(1-v)\partial_{v_j}^2f|_{v_j=v}\,dv$ (Taylor's formula with remainder
$g(1)-g(0)-g'(0)=\int_0^1(1-v)g''(v)\,dv$). Substituting these successively and interchanging
the order of integration of the continuous derivatives, we obtain \eqref{eq:central-diff}.
If the estimate uses only the values at the vertices, the sum of the absolute values of the
$2^m$ coefficients is $1/\prod_i\epsilon_i$, and
$f-\tilde f=\varepsilon\prod_i\sin(\pi u_i/(2\epsilon_i))$ gives an error agreeing with that
sign at each vertex, so that equality is attained.
\end{proof}

\begin{lem}[Simultaneous limit of weak convergence and central differences]\label{lem:cube}
Let $\mathsf E$ be a Polish space (a complete separable metric space), and let
$\mu_n\Rightarrow\mu$ be probability measures on $\mathsf E$.
For a Borel function $\mathsf F(\boldsymbol u,w)$ of $\boldsymbol u$ in a neighborhood of the
origin of $\mathbb R^m$ and $w\in\mathsf E$, and widths $\epsilon_{i,n}>0$
($\max_{1\le i\le m}\epsilon_{i,n}\to0$), let
\[
 \mathsf H_n(w)=\frac{1}{\prod_{i=1}^m(2\epsilon_{i,n})}\sum_{\boldsymbol s\in\mathcal S_m}\pi(\boldsymbol s)\,\mathsf F\bigl((\epsilon_{1,n}s_1,\ldots,\epsilon_{m,n}s_m),w\bigr).
\]
Assume that there is a Borel function $\mathsf g$ such that, for $\mu$-almost every $w$,
$\mathsf H_n(w_n)\to\mathsf g(w)$ for every sequence $w_n\to w$.
If, moreover,
$\lim_{M\to\infty}\sup_{n\ge1}\int_{\{|\mathsf H_n|>M\}}|\mathsf H_n(w)|\,\mu_n(dw)=0$, then
$\int_{\mathsf E}\mathsf H_n(w)\,\mu_n(dw)\to\int_{\mathsf E}\mathsf g(w)\,\mu(dw)$.
\end{lem}
\begin{proof}
For a closed set $\mathsf C\subset\mathbb R$, let
$\overline{\mathsf C}_j=\overline{\bigcup_{n\ge j}\{w:\mathsf H_n(w)\in\mathsf C\}}$ be the
closure of the set of points at which $\mathsf H_n$ takes values in $\mathsf C$.
By the Portmanteau theorem,
$\limsup_n\mu_n(\mathsf H_n\in\mathsf C)\le\mu(\overline{\mathsf C}_j)$.
For $w\in\bigcap_j\overline{\mathsf C}_j$, we can take $n_l\uparrow\infty$ and $w_l\to w$ with
$\mathsf H_{n_l}(w_l)\in\mathsf C$, and hence, by assumption, $\mathsf g(w)\in\mathsf C$
$\mu$-a.e. Letting $j\to\infty$, we obtain
$\limsup_n\mu_n(\mathsf H_n\in\mathsf C)\le\mu(\mathsf g\in\mathsf C)$, that is,
$(\mathsf H_n)_\#\mu_n\Rightarrow\mathsf g_\#\mu$ for the image measures.
Truncating the values at $[-M,M]$ and using the assumption of uniform integrability, we see
that the expectations also converge.
\end{proof}

\subsection{Semi-general lemmas for the one-contact-type formula}\label{subsec:lem-contact}

\begin{lem}[Centering by independent copies]\label{lem:center}
Let $Y=(Y_t)_{0\le t\le T}$ be a stochastic process, and let $\widetilde Y$ be an independent
copy of it. Let $(S,\mathcal S)$ be their common path space, with measurable coordinates.
\begin{enumerate}[label=(\roman*)]
\item For each $t$ with $\E|Y_t|<\infty$, $Y_t-\E[Y_t]=\E[Y_t-\widetilde Y_t\mid Y]$.
\item Let $\mathcal L(Y)=\mu$. If real-valued functionals $\Psi_1,\Psi_2$ satisfy
$\Psi_1,\Psi_2,\Psi_1\Psi_2\in L^1(\mu)$, then
\[
 \E[\Kpair[\Psi_1,\Psi_2](Y,\widetilde Y)]
 =\mathbb{E}_\mu[\Psi_1\Psi_2]-\mathbb{E}_\mu[\Psi_1]\mathbb{E}_\mu[\Psi_2]
 =\mathbb{E}_\mu\bigl[(\Psi_1-\mathbb{E}_\mu[\Psi_1])\Psi_2\bigr].
\]
\item Under the assumptions of (ii), for the finite signed measure $M(dw)=\Psi_1(w)\mu(dw)$,
$\Cent_\mu M(dw)=(\Psi_1(w)-\mathbb{E}_\mu[\Psi_1])\mu(dw)$ and
$\int_{S} \Psi_2\,d\,\Cent_\mu M=\E[\Kpair[\Psi_1,\Psi_2](Y,\widetilde Y)]$.
\end{enumerate}
The same equalities hold if $(r,z)\in\latG$ is fixed and $\mu$ is replaced by $\Qtouch{a,e}_{r,z}$.
If each $X_t$ is integrable under this law, the mean path $t\mapsto \mathbb{E}_{\Qtouch{a,e}_{r,z}}[X_t]$ subtracted from
$Y\sim\Qtouch{a,e}_{r,z}$ is the mean of the left piece $Q^{a,z}_{[0,r]}$ for $t\le r$ and the mean
of the right piece $Q^{z,e}_{[r,T]}$ for $t>r$, and both take the value $z$ at the connecting
point.
\end{lem}
\begin{proof}
Assertion (i) follows from $\E[\widetilde Y_t\mid Y]=\E[Y_t]$, which holds by independence.
Assertion (ii) follows by expanding
$\frac12\E[(\Psi_1(Y)-\Psi_1(\widetilde Y))(\Psi_2(Y)-\Psi_2(\widetilde Y))]$: the two terms
on the same path are each $\mathbb{E}_\mu[\Psi_1\Psi_2]$, and the two terms on different paths are each
$\mathbb{E}_\mu[\Psi_1]\mathbb{E}_\mu[\Psi_2]$. For (iii), it suffices to substitute
$\int_{S} 1\,dM=\mathbb{E}_\mu[\Psi_1]$ into the definition of centering and use (ii).
\end{proof}

\noindent When nonlinear test functionals are compared on two paths, we use
$F(w)-F(w')=\int_0^1DF(w'+\theta(w-w'))[w-w']\,d\theta$ for $F\in C^1_b$.
This allows us to track which difference of two paths contributes.
The centered observation process is $F_t(Y)-\E[F_t(Y)]$ ($F_t(w)=F(w^t)$); we do not
substitute the state with the mean subtracted into $F$.

\begin{qlem}[Cutting at two interior times]\label{lem:cut}
Let the pair $(a,e)$ of endpoints satisfy Assumption~\ref{as:kernelproduct}, and let $0<s<u<T$.
\begin{enumerate}[label=(\roman*)]
\item The joint density of $(X_s,X_u)$ under $Q^{a,e}_{[0,T]}$ is
$\eta_{s,u}(x,y)=\rhoF a(s,x)\,\kG(s,x;u,y)\,\rhoB e(u,y)/\Zae$ ($(x,y)\in G(s)\times G(u)$).
\item For $\eta_{s,u}(x,y)\,dx\,dy$-almost every $(x,y)$, the three path pieces $X|_{[0,s]}$,
$X|_{[s,u]}$ and $X|_{[u,T]}$ are conditionally independent given $(X_s,X_u)=(x,y)$, and the
conditional law of the middle piece is the conditioned diffusion bridge $Q^{x,y}_{[s,u]}$
between interior points (Definition~\ref{def:conditioned}(i)).
That is, if $F_-,F_0,F_+$ are bounded Borel functions on
$\PathSp{[0,s]},\PathSp{[s,u]},\PathSp{[u,T]}$, respectively, and $B\subset G(s)\times G(u)$
is a Borel set, then
\[
 \mathbb{E}_{Q^{a,e}_{[0,T]}}\bigl[\mathbf 1_B(X_s,X_u)F_-F_0F_+\bigr]=\int_B \mathbb{E}_{Q^{-}_{x}}[F_-]\,\mathbb{E}_{Q^{x,y}_{[s,u]}}[F_0]\,\mathbb{E}_{Q^{+}_{y}}[F_+]\,\eta_{s,u}(x,y)\,dx\,dy,
\]
where $Q^-_x$ and $Q^+_y$ are the conditional laws of the outer pieces.
Here a bridge at random endpoints means its disintegration version. For each fixed observation grid the density formula holds almost everywhere in the endpoints. If bridges are given at specified points by Definition~\ref{def:conditioned}(i), their laws agree with this version almost everywhere.
\end{enumerate}
\end{qlem}
\begin{proof}
For (i), it suffices to take $n=2$ in \eqref{eq:kernelproduct}.
For (ii), first let $F_-,F_0,F_+$ be products of observations at finitely many times on each
piece (cylinder functions). Write $\rho_{F_-}(s,x)$, $k_{F_0}(s,x;u,y)$ and $\rho_{F_+}(u,y)$
for the unnormalized products of kernels with the observations on each piece inserted; with
all observations equal to $1$, they are $\rhoF a(s,x)$, $\kG(s,x;u,y)$ and $\rhoB e(u,y)$.
At points where the product of these is positive,
\[
 \eta_{s,u}(x,y)\,\frac{\rho_{F_-}(s,x)}{\rhoF a(s,x)}\,\frac{k_{F_0}(s,x;u,y)}{\kG(s,x;u,y)}\,\frac{\rho_{F_+}(u,y)}{\rhoB e(u,y)}=\frac{\rho_{F_-}(s,x)\,k_{F_0}(s,x;u,y)\,\rho_{F_+}(u,y)}{\Zae},
\]
and integrating the right-hand side in $(x,y)$ gives back, by \eqref{eq:kernelproduct}, the
expectation of the product of the three observations. The set where a denominator vanishes has
$\eta_{s,u}\,dx\,dy$-measure zero. Take regular conditional laws of the three continuous pieces on their Polish spaces. First take cylinders at a countable dense set of times strictly inside each interval with rational boxes as tests. The calculation, with arbitrary $B$, identifies their joint conditional probabilities with the products of the three ratios off one common null set. Taking two tests equal to one shows that the outside factors depend only on $x$ and $y$, respectively. The middle ratio is the one in \eqref{eq:fdd-bridge}. For any further fixed grid, repeat the calculation for that grid. We only use simultaneous identification on the countable class.
Since the Borel $\sigma$-field of the space of continuous paths is generated by the coordinate
maps at a countable dense set of times, the equality extends to bounded Borel functions by the
monotone class theorem (a linear space of bounded functions containing an algebra that
contains the constants and is closed under products, and closed under bounded monotone
convergence, contains all bounded functions measurable with respect to the $\sigma$-field
generated by that algebra).
\end{proof}

In the rest of this subsection, we state semi-general lemmas for verifying the boundary
regularity of the killed kernel for smooth moving outer domains, the conditions of
Proposition~\ref{prop:law-NS} and Assumption~\ref{as:smooth}(c) (they are collected in
Lemma~\ref{lem:smooth-sufficient}). In what follows, we write
$\delta_G^{\rm bdry}(t,x)=\operatorname{dist}(x,\partial G(t))=|\delta_G^{\rm sgn}(t,x)|$ ($x\in\mathbb R^d$, $0\le t\le T$).

\begin{qlem}[Gaussian estimates of the killed kernel and first-order decay at the boundary]\label{lem:kernel-gauss}
Assume (a) and (b) of Assumption~\ref{as:smooth}. Then there exist constants
$M_{\mathrm G}\ge1$, $\eta_{\mathrm G}>0$ and $L_{\mathrm G}\ge1$, depending only on $T$,
$\Theta$, $D$ and on $b(t,x)$, $\sigma(t,x)$ on the neighborhood $\mathcal N$, and, for each
$p\ge0$, $M_{\mathrm G,p}<\infty$, such that the following hold for $0\le s<t\le T$,
$\ell=t-s$, $x\in G(s)$ and $y\in G(t)$.
\begin{enumerate}[label=(\roman*)]
\item $\kG(s,x;t,y)\le M_{\mathrm G}\,\ell^{-d/2}\,e^{-\eta_{\mathrm G}|x-y|^2/\ell}$.
\item The boundary estimates at times $s$ and $t$ are
\[
 \begin{aligned}
 \kG(s,x;t,y)&\le M_{\mathrm G}\,\ell^{-d/2}\min\bigl\{1,\delta_G^{\rm bdry}(s,x)/\sqrt\ell\bigr\}\,e^{-\eta_{\mathrm G}|x-y|^2/\ell},\\
 \kG(s,x;t,y)&\le M_{\mathrm G}\,\ell^{-d/2}\min\bigl\{1,\delta_G^{\rm bdry}(t,y)/\sqrt\ell\bigr\}\,e^{-\eta_{\mathrm G}|x-y|^2/\ell}.
 \end{aligned}
\]
\item For each $p\ge0$,
\[
 \begin{aligned}
 \int_{G(t)}\kG(s,x;t,y)\,|y-x|^p\,dy
 &\le M_{\mathrm G,p}\,\ell^{p/2}\min\Bigl\{1,\frac{\delta_G^{\rm bdry}(s,x)}{\sqrt\ell}\Bigr\},\\
 \int_{G(s)}\kG(s,x;t,y)\,|y-x|^p\,dx
 &\le M_{\mathrm G,p}\,\ell^{p/2}\min\Bigl\{1,\frac{\delta_G^{\rm bdry}(t,y)}{\sqrt\ell}\Bigr\}.
 \end{aligned}
\]
\item $|\delta_G^{\rm bdry}(t,y)-\delta_G^{\rm bdry}(s,x)|\le L_{\mathrm G}\,(\ell+|x-y|)$ (this holds for
$x,y\in\mathbb R^d$).
\item
$|\nabla_x\kG(s,x;t,y)|+|\nabla_y\kG(s,x;t,y)|\le M_{\mathrm G}\,\ell^{-(d+1)/2}\,e^{-\eta_{\mathrm G}|x-y|^2/\ell}$.
\end{enumerate}
Here we take the version of $\kG$ for which $y\mapsto\kG(s,x;t,y)$ is continuous on
$\overline{G(t)}$ and vanishes on $\partial G(t)$.
\end{qlem}
\begin{proof}
\emph{Step 1: transformation to a fixed domain}. Let $\Xi_t=\Theta_t^{-1}$ and
$\widehat X_t=\Xi_t(X_t)$. By It\^o's formula, up to the exit time,
\[
 d\widehat X^i_t=\widehat b_i(t,\widehat X_t)\,dt+\sum_{l=1}^{d_{\mathrm W}}\widehat\sigma_{il}(t,\widehat X_t)\,dW^l_t,
\]
where
\[
 \begin{aligned}
 \widehat b_i(t,\hat x)&=\Bigl(\partial_t\Xi^i_t+\sum_{j=1}^db_j\,\partial_{x_j}\Xi^i_t+\frac12\sum_{j,k=1}^d(\sigma\sigma^{\mathsf T})_{jk}\,\partial_{x_j}\partial_{x_k}\Xi^i_t\Bigr)(t,\Theta_t(\hat x)),\\
 \widehat\sigma(t,\hat x)&=\bigl(D_x\Xi_t\,\sigma\bigr)(t,\Theta_t(\hat x)).
 \end{aligned}
\]
Since $D_x\Xi_t$ has a bounded inverse on a neighborhood of the closed tube,
$\widehat\sigma\widehat\sigma^{\mathsf T}=D_x\Xi_t\,(\sigma\sigma^{\mathsf T})\,(D_x\Xi_t)^{\mathsf T}$ is
uniformly elliptic on a neighborhood of $[0,T]\times\overline D$, and $\widehat b,(\widehat\sigma\widehat\sigma^{\mathsf T})$
are $C^\infty$ functions with all derivatives bounded. Since
$\{X_v\in G(v)\}=\{\widehat X_v\in D\}$, the change of variables $\hat y=\Xi_t(y)$ gives, for
the killed kernel $\widehat k$ of the fixed domain $D$,
\begin{equation}\label{eq:flatten-kernel}
 \kG(s,x;t,y)=\widehat k\bigl(s,\Xi_s(x);t,\Xi_t(y)\bigr)\,\bigl|\det D_y\Xi_t(y)\bigr|.
\end{equation}

\emph{Step 2: identification with Green functions}. Let $\widehat L_t$ be the generator
\eqref{eq:generator} of $(\widehat b,(\widehat\sigma\widehat\sigma^{\mathsf T}))$, and let
$\widehat L_t^*v=\frac12\sum_{j,k=1}^d\partial_{\hat x_j}\partial_{\hat x_k}((\widehat\sigma\widehat\sigma^{\mathsf T})_{jk}v)-\sum_{j=1}^d\partial_{\hat x_j}(\widehat b_jv)$
be its formal adjoint. Expanding $\widehat L_t^*v$, we see that it is an operator whose
second-order coefficient is $\frac12(\widehat\sigma\widehat\sigma^{\mathsf T})$ and whose first- and zeroth-order coefficients
are smooth bounded functions consisting of derivatives of $(\widehat\sigma\widehat\sigma^{\mathsf T}),\widehat b$.
We apply Fact~\ref{fact:dirichlet} with $\Omega=D$ and $T_0=T$ to the forward equation
$\partial_rw=\widehat L_{T-r}w$ obtained from the backward equation
$\partial_s u+\widehat L_su=0$ by the time reversal $r=T-s$, and to the forward equation
$\partial_tv=\widehat L_t^*v$. Let $\Gamma^\flat$ be the Green function of the former, write
$\Gamma^{\mathrm b}(s,\hat x;t,\hat y)=\Gamma^\flat(T-s,\hat x;T-t,\hat y)$ (a function of
$(s,\hat x)$), and write $\Gamma^{\mathrm f}(t,\hat y;s,\hat x)$ (a function of $(t,\hat y)$)
for the Green function of the latter.
For $f\in C_c^\infty(D;\mathbb R)$, by the definition of the Green function
(Setting~\ref{set:dirichlet}),
$u(r,\hat z)=\int_D\Gamma^{\mathrm b}(r,\hat z;t,\hat y)f(\hat y)\,d\hat y$ is of class
$C^{1,2}$ on $[0,t)\times D$, continuous on $[0,t]\times\overline D$, vanishes on $\partial D$
and satisfies $u(t,\cdot)=f$. Moreover, by Fact~\ref{fact:dirichlet}(i), (ii) and the
dominated convergence theorem, for $r\le t-\epsilon$ ($\epsilon>0$), $\nabla_{\hat z}u$ is
continuous and bounded up to $\overline D$, and $\partial_ru$ is bounded on $D$.
Let $\hat\tau=\inf\{v\ge s:\widehat X_v\notin D\}$ be the exit time.
By It\^o's formula, $u(v\wedge\hat\tau,\widehat X_{v\wedge\hat\tau})$ ($s\le v<t$) is a
bounded martingale. Letting $v\uparrow t$, we have $u(\hat\tau,\widehat X_{\hat\tau})=0$ on
$\hat\tau\le t$ and $u(v,\widehat X_v)\to f(\widehat X_t)$ on $\hat\tau>t$, and hence, by the
bounded convergence theorem,
\[
 \int_D\Gamma^{\mathrm b}(s,\hat x;t,\hat y)f(\hat y)\,d\hat y=\mathbb{E}\bigl[f(\widehat X_t);\ \hat\tau>t\bigr]=\int_D\widehat k(s,\hat x;t,\hat y)f(\hat y)\,d\hat y.
\]
Hence $\widehat k(s,\hat x;t,\cdot)=\Gamma^{\mathrm b}(s,\hat x;t,\cdot)$ ($d\hat y$-a.e.),
and in what follows we take this continuous version as $\widehat k$.
Next, for $g,f\in C_c^\infty(D;\mathbb R)$, let
$v(r,\hat z)=\int_Dg(\hat x)\Gamma^{\mathrm f}(r,\hat z;s,\hat x)\,d\hat x$, let $u$ be as
above, and set $\phi(r)=\int_Dv(r,\hat z)u(r,\hat z)\,d\hat z$ ($s<r<t$).
The function $v$ has the same properties as $u$ (with $\partial_rv=\widehat L_r^*v$).
Using the divergence theorem (Green's formula) on
$D_\epsilon=\{\hat z\in D:\operatorname{dist}(\hat z,\partial D)>\epsilon\}$ (which has a smooth boundary if
$\epsilon>0$ is small), we have, for $s<r<t$,
\[
 \int_{D_\epsilon}\partial_r(uv)(r,\hat z)\,d\hat z=\int_{D_\epsilon}\bigl\{(\widehat L_r^*v)\,u-v\,(\widehat L_ru)\bigr\}(r,\hat z)\,d\hat z
 =\int_{\partial D_\epsilon}\mathcal J(r,\hat z)\,\mathcal H^{d-1}(d\hat z),
\]
and each term of the integrand $\mathcal J$ of the boundary integral is $u\,\nabla v$,
$v\,\nabla u$ or $uv$ multiplied by a bounded coefficient.
Since $u,v$ are continuous functions on $\overline D$ vanishing on $\partial D$ and
$\nabla u,\nabla v$ are bounded, the right-hand side converges to zero as
$\epsilon\downarrow0$, and the boundedness of $\partial_r(uv)$ gives
$\phi'(r)=\int_D\partial_r(uv)(r,\hat z)\,d\hat z=0$. From the limits $r\downarrow s$ and
$r\uparrow t$, we obtain
$\int_{D}\!\!\int_{D} g(\hat x)\Gamma^{\mathrm b}(s,\hat x;t,\hat y)f(\hat y)\,d\hat x\,d\hat y=\int_{D}\!\!\int_{D} g(\hat x)\Gamma^{\mathrm f}(t,\hat y;s,\hat x)f(\hat y)\,d\hat x\,d\hat y$.
Since, for a fixed positive time difference, we have taken versions that are separately
continuous in both interior space variables, choosing first $f$ and then $g$ as approximate
identities shows that they coincide at each interior point.
The extensions of both kernels by zero boundary values also coincide, and
$\widehat k(s,\hat x;t,\hat y)=\Gamma^{\mathrm b}(s,\hat x;t,\hat y)=\Gamma^{\mathrm f}(t,\hat y;s,\hat x)$
holds for all $\hat x,\hat y\in\overline D$.

\emph{Step 3: (i), (v) and gradient estimates}. Applying Fact~\ref{fact:dirichlet}(ii) to
$\Gamma^{\mathrm b}$ and $\Gamma^{\mathrm f}$, we obtain, for constants $M_0,\eta_0$,
\[
 \widehat k\le M_0\ell^{-d/2}e^{-\eta_0|\hat x-\hat y|^2/\ell},\qquad |\nabla_{\hat x}\widehat k|+|\nabla_{\hat y}\widehat k|\le M_0\ell^{-(d+1)/2}e^{-\eta_0|\hat x-\hat y|^2/\ell}.
\]
Let $\hat x=\Xi_s(x)$ and $\hat y=\Xi_t(y)$. By the spatial Lipschitz property of $\Theta_s$
and $\sup_{(t,\hat z)\in[0,T]\times\overline D}|\partial_t\Theta_t(\hat z)|<\infty$, we have
$|x-y|\le L_\Theta(|\hat x-\hat y|+\ell)$. Increasing $L_\Theta\ge1$, we have
$|\Xi_s(x)-\Xi_t(y)|\ge L_\Theta^{-1}|x-y|-L_\Theta\ell$, and
$(\alpha-\beta)_+^2\ge\alpha^2/2-\beta^2$ gives
$e^{-\eta_0(L_\Theta^{-1}|x-y|-L_\Theta\ell)_+^2/\ell}\le e^{\eta_0L_\Theta^2T}e^{-\eta_0|x-y|^2/(2L_\Theta^2\ell)}$.
Combining this with \eqref{eq:flatten-kernel}, the boundedness of $|\det D\Xi_t|$ and its
derivatives, and the chain rule, we obtain (i) and (v).

\emph{Step 4: (ii)}. Let $\delta_D^{\rm bdry}(\hat x)=\operatorname{dist}(\hat x,\partial D)$.
Since $\partial D$ is smooth and compact, there is $r_D>0$ such that, if
$\delta_D^{\rm bdry}(\hat x)<r_D$, then a nearest point $\hat x^*\in\partial D$ exists and the segment
$[\hat x^*,\hat x]$ is contained in $\overline D$. By $\widehat k(s,\hat x^*;t,\hat y)=0$ and
the gradient estimate of Step 3, if $\delta_D^{\rm bdry}(\hat x)\le\min\{r_D,\sqrt\ell\}$, then
\[
 \begin{aligned}\widehat k(s,\hat x;t,\hat y)&\le\delta_D^{\rm bdry}(\hat x)\sup_{0\le\theta\le1}\bigl|\nabla_{\hat x}\widehat k(s,\hat x^*+\theta(\hat x-\hat x^*);t,\hat y)\bigr|
 \\ &\le\delta_D^{\rm bdry}(\hat x)\,M_0\ell^{-(d+1)/2}e^{\eta_0}e^{-\eta_0|\hat x-\hat y|^2/(2\ell)}\end{aligned}
\]
(points $\hat z$ on the segment satisfy $|\hat z-\hat y|\ge|\hat x-\hat y|-\sqrt\ell$).
If $\delta_D^{\rm bdry}(\hat x)>\min\{r_D,\sqrt\ell\}$, then
$\min\{1,\delta_D^{\rm bdry}(\hat x)/\sqrt\ell\}\ge\min\{1,r_D/\sqrt T\}$, so that the estimate of Step 3
suffices. By $L_\Theta^{-1}\delta_G^{\rm bdry}(s,x)\le\delta_D^{\rm bdry}(\Xi_s(x))\le L_\Theta\delta_G^{\rm bdry}(s,x)$ and the
conversion of Step 3, we obtain the first inequality of (ii).
For the second, it suffices to carry out the same argument for $\nabla_{\hat y}\widehat k$.

\emph{Step 5: (iii), (iv)}. Integrating (ii) in $y$ (or $x$) over all of $\mathbb R^d$ and
using
$\int_{\mathbb R^d}\ell^{-d/2}|z|^pe^{-\eta_{\mathrm G}|z|^2/\ell}\,dz=\ell^{p/2}\int_{\mathbb R^d}|w|^pe^{-\eta_{\mathrm G}|w|^2}dw$,
we obtain (iii). Assertion (iv) follows since the distance function is $1$-Lipschitz, so that
$|\delta_G^{\rm bdry}(t,y)-\delta_G^{\rm bdry}(t,x)|\le|x-y|$, and since, for $z=\Theta_s(p)\in\partial G(s)$
($p\in\partial D$), we have $\Theta_t(p)\in\partial G(t)$ and
$|\Theta_t(p)-\Theta_s(p)|\le L_\Theta|t-s|$, so that
$|\delta_G^{\rm bdry}(t,x)-\delta_G^{\rm bdry}(s,x)|\le L_\Theta|t-s|$.
\end{proof}

\begin{qlem}[First-order boundary trace of the killed kernel at positive time differences]\label{lem:trace}
Assume (a) and (b) of Assumption~\ref{as:smooth}, and, for $\delta>0$, let
\[
 \mathcal K_\delta=\{(s,x;t,y):\ 0\le s<t\le T,\ t-s\ge\delta,\ x\in\overline{G(s)},\ y\in\overline{G(t)}\}.
\]
Then $\kG(s,x;t,y)$, $\nabla_x\kG(s,x;t,y)$ and $\nabla_y\kG(s,x;t,y)$ extend to bounded
continuous functions on $\mathcal K_\delta$, and $\kG(s,x;t,y)=0$ if $x\in\partial G(s)$ or
$y\in\partial G(t)$. We express this property by saying that the killed kernel has a
\emph{first-order boundary trace at positive time differences}.
\end{qlem}
\begin{proof}
\emph{Step 1: regularity with a pole fixed}. By Steps 1 and 2 of the proof of
Lemma~\ref{lem:kernel-gauss},
$\kG(s,x;t,y)=\Gamma^\flat(T-s,\Xi_s(x);T-t,\Xi_t(y))\,|\det D_y\Xi_t(y)|=\Gamma^{\mathrm f}(t,\Xi_t(y);s,\Xi_s(x))\,|\det D_y\Xi_t(y)|$.
Applying Fact~\ref{fact:dirichlet}(i) to $\Gamma^\flat$ and $\Gamma^{\mathrm f}$, we see that,
for fixed $0<m<T$ and $z\in\overline{G(m)}$, the function $(s,x)\mapsto\kG(s,x;m,z)$ and its
$x$-gradient are continuous on $\{(s,x):0\le s<m,\ x\in\overline{G(s)}\}$ with $\kG=0$ for
$x\in\partial G(s)$, and the function $(t,y)\mapsto\kG(m,z;t,y)$ and its $y$-gradient are
continuous on $\{(t,y):m<t\le T,\ y\in\overline{G(t)}\}$ with $\kG=0$ for $y\in\partial G(t)$
(by the chain rule, since $\Xi$ is smooth).

\emph{Step 2: representation through an intermediate time}.
Fix $(s_0,x_0;t_0,y_0)\in\mathcal K_\delta$, and let $m=(s_0+t_0)/2$.
If $|s-s_0|<\delta/4$ and $|t-t_0|<\delta/4$, then $m-s\ge\delta/4$ and $t-m\ge\delta/4$, and
the composition rule \eqref{eq:CK} gives
\[
 \kG(s,x;t,y)=\int_{G(m)}\kG(s,x;m,z)\,\kG(m,z;t,y)\,dz .
\]
By Lemma~\ref{lem:kernel-gauss}(i), (v), the integrand and its $x$- and $y$-gradients are
uniformly bounded by $M_{\mathrm G}^2(\delta/4)^{-d}(1+2/\sqrt\delta)$,
and the range $\overline{G(m)}$ of $z$ is bounded. Hence differentiation and integration can
be interchanged, and
\[
 \begin{aligned}
 \nabla_x\kG(s,x;t,y)&=\int_{G(m)}\nabla_x\kG(s,x;m,z)\,\kG(m,z;t,y)\,dz,\\
 \nabla_y\kG(s,x;t,y)&=\int_{G(m)}\kG(s,x;m,z)\,\nabla_y\kG(m,z;t,y)\,dz.
 \end{aligned}
\]
By the continuity in Step 1 and the dominated convergence theorem, $\kG$, $\nabla_x\kG$ and
$\nabla_y\kG$ are continuous on $\mathcal K_\delta$ near $(s_0,x_0;t_0,y_0)$, and the
vanishing at the boundary in Step 1 gives $\kG=0$ if $x\in\partial G(s)$ or
$y\in\partial G(t)$. Boundedness follows from Lemma~\ref{lem:kernel-gauss}(i), (v) with
$\ell\ge\delta$.
\end{proof}

\begin{qlem}[Fourth moments of normalized two-time densities]\label{lem:moment}
Assume (a) and (b) of Assumption~\ref{as:smooth}, and consider a pair $(a,e)$ of endpoints
($a\in\overline{G(0)}$, $e\in\{\star\}\cup\overline{G(T)}$) together with approach sequences
along the inward normals for the endpoints on the boundary, $a_n=a+u_n\nin(0,a)$ and
$c_n=c+v_n\nin(T,c)$ ($u_n,v_n\downarrow0$; for interior endpoints, $a_n=a$ and $c_n=c$;
$e_n=\star$ if $e=\star$, and $e_n=c_n$ if $e=c$). Let the normalizing constants be
\[
 \begin{aligned}\mu_n&=\begin{cases}\delta_G^{\rm bdry}(0,a_n),&a\in\partial G(0),\\ 1,&a\in G(0),\end{cases}\\
 \nu_n&=\begin{cases}\delta_G^{\rm bdry}(T,c_n),&e=c\in\partial G(T),\\ 1,&\text{otherwise},\end{cases}
\end{aligned}\]
and, normalizing the factors of Definition~\ref{def:factors} for the interior endpoints
$(a_n,e_n)$, write $\widehat\rho^{\rm fwd}_n(t,x)=\rhoF{a_n}(t,x)/\mu_n$,
$\widehat\rho^{\rm bwd}_n(t,y)=\rhoB{e_n}(t,y)/\nu_n$ and
$\widehat{\mathcal Z}_n=\mathcal Z^{a_n,e_n}_{[0,T]}/(\mu_n\nu_n)$.
Assume that $\widehat{\mathcal Z}_n\ge \widehat{\mathcal Z}_*$ for all $n$ for some
$\widehat{\mathcal Z}_*>0$. For $0\le s<t\le T$, consider the fourth moment given by the
two-time formulae of \eqref{eq:fdd-free} and \eqref{eq:fdd-bridge},
\[
 \mathfrak M_n(s,t)=\frac{1}{\widehat{\mathcal Z}_n}\int_{G(s)}\int_{G(t)}\widehat\rho^{\rm fwd}_n(s,x)\,\kG(s,x;t,y)\,|y-x|^4\,\widehat\rho^{\rm bwd}_n(t,y)\,dy\,dx .
\]
Here, for $s=0$, we read $\widehat\rho^{\rm fwd}_n(0,x)\,dx$ as $\mu_n^{-1}\delta_{a_n}(dx)$;
for $t=T$ and $e=c$, we read $\kG(s,x;T,y)\widehat\rho^{\rm bwd}_n(T,y)\,dy$ as
$\nu_n^{-1}\kG(s,x;T,c_n)\,\delta_{c_n}(dy)$; and, for $t=T$ and $e=\star$, we read
$\widehat\rho^{\rm bwd}_n(T,y)=1$. Then there exists a constant $C_{\mathrm M}$, depending
only on $T$, $\Theta$, $D$, $b(t,x)$, $\sigma(t,x)$ and $\widehat{\mathcal Z}_*$, such that,
for all $n$ and $0\le s<t\le T$,
\[
 \mathfrak M_n(s,t)\le C_{\mathrm M}\,(t-s)^2,\qquad
 \mathfrak M_n(s,t)\le8\bigl(\mathfrak M_n(s,T/2)+\mathfrak M_n(T/2,t)\bigr)\ \ (s<T/2<t).
\]
The same estimates hold on a subinterval $[t_1,t_2]$ with constants also depending on its length. They are uniform when an interior endpoint varies with $n$ and its normalizing factor remains $1$, provided the same lower bound on $\widehat{\mathcal Z}_n$ holds. Indeed, the proof uses only the diameter and the uniform kernel bounds at such endpoints.
\end{qlem}
\begin{proof}
We use the constants $M_{\mathrm G}$, $M_{\mathrm G,p}$ and $L_{\mathrm G}$ of
Lemma~\ref{lem:kernel-gauss} as they are, let $\ell=t-s$, and let
$R_{\mathrm{diam}}=\operatorname{diam}\bigl(\bigcup_t\overline{G(t)}\bigr)$ be the diameter of
the outer domains. In what follows, $C$ denotes a constant depending only on the above
quantities, which may change from line to line.

\emph{Step 1: estimates of the factors}. We show the following four estimates.
\begin{enumerate}[label=(F\arabic*)]
\item $\widehat\rho^{\rm bwd}_n(t,y)\le C\,\delta_G^{\rm bdry}(t,y)$ for $0<t\le T/2$.
\item $\widehat\rho^{\rm fwd}_n(s,x)\le C\,\delta_G^{\rm bdry}(s,x)$ for $T/2\le s<T$.
\item $\int_{G(s)}\widehat\rho^{\rm fwd}_n(s,x)\,\delta_G^{\rm bdry}(s,x)\,dx\le C$ for $0<s\le T$.
\item $\int_{G(t)}\widehat\rho^{\rm bwd}_n(t,y)\,\delta_G^{\rm bdry}(t,y)\,dy\le C$ for $0\le t<T$.
\end{enumerate}
(F1): If $e=\star$, then Lemma~\ref{lem:kernel-gauss}(iii) ($p=0$) gives
$\widehat\rho^{\rm bwd}_n(t,y)=\int_{G(T)}\kG(t,y;T,y')\,dy'\le M_{\mathrm G,0}\delta_G^{\rm bdry}(t,y)/\sqrt{T/2}$.
If $e=c\in G(T)$, then (ii) gives $\kG(t,y;T,c)\le M_{\mathrm G}(T/2)^{-(d+1)/2}\delta_G^{\rm bdry}(t,y)$.
If $e=c\in\partial G(T)$, then the composition rule at $m=(t+T)/2$ together with (ii) and
(iii) gives
\[
 \begin{aligned}
 \kG(t,y;T,c_n)&=\int_{G(m)}\kG(t,y;m,z)\,\kG(m,z;T,c_n)\,dz
\\
 &\le\sup_{z\in G(m)}\kG(m,z;T,c_n)\int_{G(m)}\kG(t,y;m,z)\,dz\\
 &\le M_{\mathrm G}\Bigl(\frac T4\Bigr)^{-\frac{d+1}2}\delta_G^{\rm bdry}(T,c_n)\,M_{\mathrm G,0}\frac{\delta_G^{\rm bdry}(t,y)}{\sqrt{T/4}},
 \end{aligned}
\]
and it suffices to divide by $\nu_n=\delta_G^{\rm bdry}(T,c_n)$. (F2) follows by the same argument with
time reversed (if $a\in\partial G(0)$, the composition rule at $m=s/2$).
(F3): If $a\in G(0)$, then
$\int_{G(s)}\widehat\rho^{\rm fwd}_n(s,x)\delta_G^{\rm bdry}(s,x)\,dx\le R_{\mathrm{diam}}\int_{G(s)}\kG(0,a;s,x)\,dx\le R_{\mathrm{diam}}M_{\mathrm G,0}$.
If $a\in\partial G(0)$, then $\delta_G^{\rm bdry}(s,x)\le\delta_G^{\rm bdry}(0,a_n)+L_{\mathrm G}(s+|x-a_n|)$ from
Lemma~\ref{lem:kernel-gauss}(iv) and (iii) give
\[
 \begin{aligned}
 \int_{G(s)}\widehat\rho^{\rm fwd}_n(s,x)\delta_G^{\rm bdry}(s,x)\,dx&\le\frac{1}{\mu_n}\int_{G(s)}\kG(0,a_n;s,x)\bigl\{\mu_n+L_{\mathrm G}s+L_{\mathrm G}|x-a_n|\bigr\}dx\\
 &\le M_{\mathrm G,0}+\frac{L_{\mathrm G}}{\mu_n}\bigl(M_{\mathrm G,0}s+M_{\mathrm G,1}\sqrt s\bigr)\min\Bigl\{1,\frac{\mu_n}{\sqrt s}\Bigr\}\\
 &\le M_{\mathrm G,0}+L_{\mathrm G}(M_{\mathrm G,0}\sqrt T+M_{\mathrm G,1}).
 \end{aligned}
\]
(F4) is shown similarly ($\widehat\rho^{\rm bwd}_n\le1$ for $e=\star$, and the second
inequality of (iii) is used for $e=c\in G(T)$).

\emph{Step 2: $t\le T/2$}. By (F1) and Lemma~\ref{lem:kernel-gauss}(iv),
$\widehat\rho^{\rm bwd}_n(t,y)\le C\{\delta_G^{\rm bdry}(s,x)+L_{\mathrm G}\ell+L_{\mathrm G}|y-x|\}$, and
(iii) together with $\ell^{5/2}\min\{1,\delta_G^{\rm bdry}(s,x)/\sqrt\ell\}\le\ell^2\delta_G^{\rm bdry}(s,x)$ and
$\ell^3\min\{1,\delta_G^{\rm bdry}(s,x)/\sqrt\ell\}\le\sqrt T\ell^2\delta_G^{\rm bdry}(s,x)$ gives
\[
 \begin{aligned}
 \int_{G(t)}\kG(s,x;t,y)|y-x|^4\widehat\rho^{\rm bwd}_n(t,y)\,dy&\le C\bigl\{M_{\mathrm G,4}\ell^2\delta_G^{\rm bdry}(s,x)\\
 &\qquad+L_{\mathrm G}(M_{\mathrm G,4}\ell^3+M_{\mathrm G,5}\ell^{5/2})\min\{1,\delta_G^{\rm bdry}(s,x)/\sqrt\ell\}\bigr\}\\
 &\le C\ell^2\delta_G^{\rm bdry}(s,x).
 \end{aligned}
\]
If $s>0$, then (F3) and $\widehat{\mathcal Z}_n\ge \widehat{\mathcal Z}_*$ give
$\mathfrak M_n(s,t)\le C\ell^2/\widehat{\mathcal Z}_*$. If $s=0$, then, with $x=a_n$,
$\mathfrak M_n(0,t)\le C\ell^2\delta_G^{\rm bdry}(0,a_n)/(\mu_n\widehat{\mathcal Z}_*)\le C(1+R_{\mathrm{diam}})\ell^2/\widehat{\mathcal Z}_*$.

\emph{Step 3: $s\ge T/2$}. By (F2) and (iv),
$\widehat\rho^{\rm fwd}_n(s,x)\le C\{\delta_G^{\rm bdry}(t,y)+L_{\mathrm G}\ell+L_{\mathrm G}|y-x|\}$, and
using the second inequality of (iii) in $x$ we obtain, as in Step 2,
$\int_{G(s)} \widehat\rho^{\rm fwd}_n(s,x)\kG(s,x;t,y)|y-x|^4dx\le C\ell^2\delta_G^{\rm bdry}(t,y)$.
If $t<T$, then (F4) gives $\mathfrak M_n(s,t)\le C\ell^2/\widehat{\mathcal Z}_*$.
If $t=T$ and $e=c$, then, with $y=c_n$, it is bounded by
$C\ell^2\delta_G^{\rm bdry}(T,c_n)/(\nu_n\widehat{\mathcal Z}_*)$; if $e=\star$, it is bounded by means of
$\int_{G(T)}\delta_G^{\rm bdry}(T,y)\,dy\le R_{\mathrm{diam}}^{d+1}$.

\emph{Step 4: $s<T/2<t$}. Marginalizing the three-time formulae of \eqref{eq:fdd-free} and
\eqref{eq:fdd-bridge} to two times by the composition rule, we obtain the second inequality
from $|y-x|^4\le8(|y-z|^4+|z-x|^4)$. The first inequality also follows from Steps 2 and 3 and
$(T/2-s)^2+(t-T/2)^2\le(t-s)^2$.
\end{proof}

\begin{qlem}[Entrance and exit factors for boundary endpoints]\label{lem:boundary-factors}
Assume (a) and (b) of Assumption~\ref{as:smooth}, and use the approach sequence
$a_n=a+u_n\nin(0,a)$ ($u_n\downarrow0$) for $a\in\partial G(0)$ (and similarly
$c_n=c+v_n\nin(T,c)$ for $c\in\partial G(T)$). Then the limits $\rhoF a(t,x)$ and
$\rhoB e(t,x)$ of Definition~\ref{def:factors} exist and are positive, they satisfy the
composition rules of Assumption~\ref{as:kernelproduct}, and $0<\Zae<\infty$.
Also for interior endpoints, $\kG(s,x;t,y)>0$ ($x\in G(s)$, $y\in G(t)$, $s<t$), the factors
are positive and the connection mass is positive. Moreover, for the normalizations
$\mu_n,\nu_n$ of Lemma~\ref{lem:moment}, $\mathcal Z^{a_n,e_n}_{[0,T]}/(\mu_n\nu_n)\to\Zae$,
and, for $0<s_1<\cdots<s_k<T$ and bounded continuous $f_j:\mathbb R^d\to\mathbb R$, the
expectation of $\prod_jf_j(X_{s_j})$ computed by the formula \eqref{eq:fdd-free} or
\eqref{eq:fdd-bridge} for the interior endpoints $(a_n,e_n)$ converges, as $n\to\infty$, to
the right-hand side of \eqref{eq:kernelproduct}. By the same argument, $\dnin\rhoF a(r,z)>0$
and $\dnin\rhoB e(r,z)>0$ at $(r,z)\in\latG$, and the formulae for the finite-dimensional
distributions of the left and right pieces in Definition~\ref{def:touch} form consistent
families of probability distributions.

In particular, for $a\in\partial G(0)$ and $y\in G(t)$, $0<t<T$,
\[
 \lim_{n\to\infty}\frac{\kG(0,a_n;t,y)}{u_n}
 =\rhoF a(t,y)>0,\qquad
 \int_{G(t)}\rhoF a(t,y)\rhoB e(t,y)\,dy=\Zae .
\]
\end{qlem}
\begin{proof}
Since $\kG(0,\cdot\,;t,x)$ vanishes at the
boundary point $a$, for fixed $t>0$ the fundamental theorem of calculus and the continuity of
the first-order trace in Lemma~\ref{lem:trace} give
$\kG(0,a_n;t,x)/u_n\to\partial^{(1)}_{\mathbf n_{\mathrm{in}}}\kG(0,a;t,x)$ locally uniformly
in $x$. The same holds for $c$. If both ends are on the boundary, we split the kernel into two
at an interior time and divide each factor by the distance at its end.
In Case~1 of Proposition~\ref{prop:law-NS} ($a\in\partial G(0)$, $e=\star$), the exit factor
$\rhoB\star(t,x)=\int_{G(T)}\kG(t,x;T,y)\,dy$ requires no limit along an approach sequence and
satisfies $0\le\rhoB\star(t,x)\le1$, so that only the limit on the entrance side needs to be
taken. By the boundedness of the first-order trace at positive time differences, the limits
can be taken inside the integrals of the composition rule and of \eqref{eq:kernelproduct}.
The product of kernels with observations inserted, divided by the mass without observations,
is the cylinder expectation given by the formula for the finite-dimensional distributions for
the interior endpoints $(a_n,e_n)$, and we see that, for bounded continuous observations, its
limit is the right-hand side of \eqref{eq:kernelproduct}.
The positive constants multiplying the factors at both ends cancel with $\Zae$.
For interior poles the solution is nontrivial at arbitrarily small positive time differences. Indeed the killed mass starting at an interior point tends to one by continuity of paths. In fixed coordinates the strong maximum principle for the forward kernel on the connected domain then gives strict interior positivity. For a pair of boundary points, split at an intermediate time before taking the normal limits. The normalized mass is the integral of the product of two positive one-sided traces, by the argument below.
For positivity, we use Hopf's boundary point lemma for parabolic equations: a solution of a
uniformly parabolic equation (forward, or backward after time reversal) that is positive in
the interior and vanishes on the smooth lateral boundary has a positive inward normal
derivative on the lateral boundary. Locally flattening the lateral boundary by reference
coordinates, the interior ball condition is satisfied, and the sign of a bounded zeroth-order
term can be adjusted by an exponential factor in time. 
\end{proof}

\begin{qlem}[Verification of sufficient conditions for smooth moving outer domains]\label{lem:smooth-sufficient}
Impose Assumption~\ref{as:weak} on the physical law, and assume (a) and (b) of
Assumption~\ref{as:smooth}. When the coefficients are given only on a neighborhood of the
closed tube, multiply them by a smooth cutoff supported in that neighborhood and equal to one near the tube. Local uniqueness identifies the stopped laws.
Then the following hold.
\begin{enumerate}[label=(\roman*)]
\item For all $0\le t_1<t_2\le T$ and all pairs $(a,e)$ of interior endpoints ($a\in G(t_1)$,
$e\in\{\star\}\cup G(t_2)$), Assumption~\ref{as:law}(i) holds, and, if $e=c$, then
$Q^{a,c}_{[t_1,t_2]}(X_{t_2}=c)=1$.
\item Assumption~\ref{as:bridge-cont} holds.
\item For pairs $(a,e)$ of boundary endpoints and approach sequences along the inward normals,
(A) and (B) of Proposition~\ref{prop:law-NS} hold. Hence Assumption~\ref{as:law}(ii) holds,
and the limit $Q^{a,e}_{[0,T]}$ satisfies $Q^{a,e}_{[0,T]}(X_t\in G(t))=1$ ($0<t<T$).
\item Every pair $(a,e)$ of endpoints satisfies Assumption~\ref{as:kernelproduct} with the
factors of Definition~\ref{def:factors} and $\Zae\in(0,\infty)$.
\item There exist a constant $C_{a,e}<\infty$ and $n_0\in\mathbb N$ such that, for $n\ge n_0$
and $0\le s<t\le T$,
\begin{equation}\label{eq:endpoint-moment}
 \mathbb{E}_{Q^{a_n,e_n}_{[0,T]}}\bigl[|X_t-X_s|^4\bigr]\le C_{a,e}\,(t-s)^2,\qquad
 \mathbb{E}_{Q^{a,e}_{[0,T]}}\bigl[|X_t-X_s|^4\bigr]\le C_{a,e}\,(t-s)^2 .
\end{equation}
\item For $(r,z)\in\latG$, the left and right pieces $Q^{a,z}_{[0,r]}$ and $Q^{z,e}_{[r,T]}$
of Definition~\ref{def:touch} exist as probability measures and are the weak limits of
$Q^{a,z_n}_{[0,r]}$ and $Q^{z_n,e}_{[r,T]}$ ($z_n=z+w_n\nin(r,z)$, $w_n\downarrow0$),
respectively.
\end{enumerate}
In particular, for this physical law, (c) of Assumption~\ref{as:smooth} follows from (a) and (b).
\end{qlem}
\begin{proof}
Since the following argument is the same on any subinterval $[t_1,t_2]$, we state it on the
interval $[0,T]$. The constant of Lemma~\ref{lem:moment} depends on the length of the interval
but is uniform for a fixed interval.

\emph{(i)}. Let $a\in G(0)$. Since $\kG(0,a;t,\cdot)>0$ by Lemma~\ref{lem:boundary-factors},
we have $\mathcal Z^{a,\star}_{[0,T]}=P_{0,a}(K(G))>0$ for $e=\star$, and
$Q^{a,\star}_{[0,T]}=P_{0,a}(\,\cdot\mid K(G))$ has \eqref{eq:fdd-free} as its
finite-dimensional distributions (Markov property). For $e=c\in G(T)$,
$\mathcal Z^{a,c}_{[0,T]}=\kG(0,a;T,c)\in(0,\infty)$ (Lemmas~\ref{lem:kernel-gauss}(i)
and~\ref{lem:boundary-factors}). For $0<\epsilon<T/2$, multiply $P_{0,a}$ by the density
\[
 \frac{d\widetilde R_\epsilon}{dP_{0,a}}=\mathbf1_{\Surv{[0,T-\epsilon]}{G}}(X|_{[0,T-\epsilon]})\,\frac{\kG(T-\epsilon,X_{T-\epsilon};T,c)}{\kG(0,a;T,c)}
\]
to obtain a probability measure $\widetilde R_\epsilon$, and let $R_\epsilon$ be the image
under it of the path stopped at time $T-\epsilon$ (the law of $X_{t\wedge(T-\epsilon)}$).
By the composition rule \eqref{eq:CK}, $R_\epsilon$ is a probability measure, and, by the
Markov property, its finite-dimensional distributions at $0<s_1<\cdots<s_n\le T-\epsilon$
coincide with \eqref{eq:fdd-bridge}. By Lemma~\ref{lem:moment} ($\mu_n=\nu_n=1$,
$\widehat{\mathcal Z}_*=\mathcal Z^{a,c}_{[0,T]}$),
$\mathbb{E}_{R_\epsilon}|X_t-X_s|^4\le C_{\mathrm M}(t-s)^2$ ($0\le s<t\le T$; the increments vanish
after stopping), and, since $X_0=a$, $\{R_\epsilon\}$ is tight by Fact~\ref{fact:tight}(i).
By Fact~\ref{fact:tight}(ii), every subsequence as $\epsilon\downarrow0$ has a further weakly
convergent subsequence, and the finite-dimensional distributions of its limit coincide with
\eqref{eq:fdd-bridge} at all finite sets of times in $[0,T)$. Since the Borel $\sigma$-field of
$\PathSp{[0,T]}$ is generated by the coordinate maps at a countable dense set of times, the
limit is unique, and we denote it by $Q^{a,c}_{[0,T]}$. Since
$\mathbb{E}_{Q^{a,c}_{[0,T]}}|X_t-c|^4=\mathfrak M(t,T)\le C_{\mathrm M}(T-t)^2$ for $t<T$, the continuity of
paths and Fatou's lemma give $Q^{a,c}_{[0,T]}(X_T=c)=1$. Since a probability measure is determined by
its finite-dimensional distributions, it is unique.

\emph{(ii)}. Fix $0<s<u<T$, and let $(x_m,y_m)\to(x,y)$ in $G(s)\times G(u)$.
By Lemma~\ref{lem:trace}, $\kG$ is continuous on
$\{(s,x;u,y):s<u,\ x\in\overline{G(s)},\ y\in\overline{G(u)}\}$, and it is positive in the
interior (Lemma~\ref{lem:boundary-factors}). Hence the densities of the finite-dimensional
distributions of $Q^{x_m,y_m}_{[s,u]}$ (the products in \eqref{eq:fdd-bridge} divided by
$\kG(s,x_m;u,y_m)$) converge pointwise and are dominated by the Gaussian upper bound of
Lemma~\ref{lem:kernel-gauss}(i), so that the finite-dimensional distributions converge to
those of $Q^{x,y}_{[s,u]}$. Applying Lemma~\ref{lem:moment} on the interval $[s,u]$ with
$\widehat{\mathcal Z}_*=\inf_m\kG(s,x_m;u,y_m)>0$, the fourth-order increments are estimated
uniformly, and Fact~\ref{fact:tight}(i), (ii) and the uniqueness argument of (i) give
$Q^{x_m,y_m}_{[s,u]}\Rightarrow Q^{x,y}_{[s,u]}$.

\emph{(iii)}. By (i), each $Q_n=Q^{a_n,e_n}_{[0,T]}$ exists.
By Lemma~\ref{lem:boundary-factors}, for bounded continuous $f,g:\mathbb R^d\to\mathbb R$,
$\int_{\mathbb R^{2d}} f(x)g(y)\,\pi^{s,u}_n(dx\,dy)$ converges to
\[
 \int_{G(s)\times G(u)}f(x)g(y)\,\frac{\rhoF a(s,x)\kG(s,x;u,y)\rhoB e(u,y)}{\Zae}\,dx\,dy .
\]
Taking $f(x)=e^{\sqrt{-1}\,\xi\cdot x}$ and $g(y)=e^{\sqrt{-1}\,\zeta\cdot y}$ (split into
real and imaginary parts), this is the convergence of characteristic functions, and, since the
integral of the limiting density is $1$ by the composition rule, L\'evy's continuity theorem
shows that $\pi^{s,u}_n$ converges weakly to a probability measure $\pi^{s,u}$ on
$G(s)\times G(u)$ having a density. This is (A). Next, since
$\widehat{\mathcal Z}_n=\mathcal Z^{a_n,e_n}_{[0,T]}/(\mu_n\nu_n)\to\Zae>0$ by
Lemma~\ref{lem:boundary-factors}, we have $\widehat{\mathcal Z}_n\ge\Zae/2$ from some $n_0$
on, and Lemma~\ref{lem:moment} gives $\mathbb{E}_{Q_n}|X_t-X_s|^4\le C_{\mathrm M}(t-s)^2$ for
$n\ge n_0$. Since $X_0=a_n$ is bounded, $\{Q_n\}_{n\ge n_0}$ is tight by
Fact~\ref{fact:tight}(i), and (B) follows from the condition on the modulus of continuity in
Fact~\ref{fact:tight}(iv)
($\sup_{t\le\delta}|X_t-X_0|+\sup_{t\ge T-\delta}|X_t-X_T|\le2\omega(X,\delta)$).
Combining this with (ii) and using Proposition~\ref{prop:law-NS}, we obtain (iii).
The above is common to the three cases of Proposition~\ref{prop:law-NS}; in Case~1
($e=\star$), we use Lemma~\ref{lem:moment} with $\nu_n=1$ and
$\widehat\rho^{\rm bwd}_n(t,y)=\rhoB\star(t,y)\le1$ ((F1), (F4) and Step 3 of its proof
include the case $e=\star$).

\emph{(iv)}. For interior endpoints, \eqref{eq:kernelproduct} is precisely \eqref{eq:fdd-free}
or \eqref{eq:fdd-bridge}. For boundary endpoints, substituting the density of $\pi^{s,u}$ from
(iii) into \eqref{eq:law-NS-fdd} and using the finite-dimensional distributions
\eqref{eq:fdd-bridge} of $Q^{x,y}_{[s,u]}$ and the composition rule, we obtain
\eqref{eq:kernelproduct} for bounded continuous $f_j$. It extends to bounded Borel $f_j$ by
the monotone class theorem. The composition rules of the factors and $0<\Zae<\infty$ follow
from Lemma~\ref{lem:boundary-factors}.

\emph{(v), (vi)}. The estimates for $Q_n$ were shown in (i) and (iii).
For the limit, since $\phi_K(z)=\min\{|z|^4,K\}$ is bounded and continuous,
$\mathbb{E}_{Q^{a,e}_{[0,T]}}[\phi_K(X_t-X_s)]=\lim_n\mathbb{E}_{Q_n}[\phi_K(X_t-X_s)]\le C_{a,e}(t-s)^2$, and it
suffices to let $K\to\infty$. For (vi), we apply (iii) and (iv) to the pair $(a,z)$ of
endpoints on the interval $[0,r]$ and to the pair $(z,e)$ on the interval $[r,T]$.
Then the exit factor is $\partial^{(2)}_{\mathbf n_{\mathrm{in}}}\kG(t,x;r,z)$, the entrance
factor is $\partial^{(1)}_{\mathbf n_{\mathrm{in}}}\kG(r,z;t,x)$, and \eqref{eq:kernelproduct}
coincides with the formulae for the finite-dimensional distributions in
Definition~\ref{def:touch}. If the opposite endpoint is also on the boundary, keep $z_n$ fixed and approximate that endpoint along its inward normal. By (iii) choose its distance less than $1/n$, decreasing to zero, so that the resulting interior bridge is within $1/n$ in Prokhorov distance of the law with $z_n$ fixed and the opposite endpoint on the boundary. Applying (iii) to this simultaneous approximation and using the triangle inequality proves the asserted one-end limit.
\end{proof}

\begin{glem}[Algebra for iterating first-order integration-by-parts formulae]\label{lem:iteration}
Let $(\mathcal X,\mathcal A)$ be a measurable space and $\mu$ a finite measure on it, and
write $\mu(\Psi)=\int_{\mathcal X}\Psi(w)\,\mu(dw)$. For $i=1,\ldots,m$, let $D_i$ be a linear
derivation satisfying the product rule $D_i(\Psi\Xi)=(D_i\Psi)\Xi+\Psi D_i\Xi$, let
$S_i:\mathcal X\to\mathbb R$ be a measurable function, and let $\mathcal B_i$ be a linear
functional. Assume that, for all $\Psi$ appearing below,
\begin{equation}\label{eq:iteration-input}
 \mu(D_i\Psi)=\mu(\Psi S_i)+\mathcal B_i(\Psi)\qquad(1\le i\le m),
\end{equation}
where each $\mu$-integral converges absolutely and $\mathcal B_i(\Psi)$ is finite.
Let $\Pw_0=1$, $\Pw_j=S_j\Pw_{j-1}-D_j\Pw_{j-1}$ and $F_{>j}=D_{j+1}\cdots D_mF$.
If $\Psi=\Pw_{j-1}F_{>j}$ ($1\le j\le m$) satisfies the above conditions, then
\begin{equation}\label{eq:iteration}
 \mu(D_1\cdots D_mF)=\mu(F\Pw_m)+\sum_{j=1}^m\mathcal B_j\bigl(\Pw_{j-1}F_{>j}\bigr).
\end{equation}
\end{glem}
\begin{proof}
Substituting $\Psi=\Pw_{j-1}F_{>j}$ into \eqref{eq:iteration-input} and rearranging by means
of $D_j(\Pw_{j-1}F_{>j})=(D_j\Pw_{j-1})F_{>j}+\Pw_{j-1}F_{>j-1}$, we obtain
$\mu(\Pw_{j-1}F_{>j-1})-\mu(\Pw_jF_{>j})=\mathcal B_j(\Pw_{j-1}F_{>j})$.
The splitting is legitimate by induction. At $j=1$, $D_1\Pw_0=0$. At each later step $\Pw_{j-1}F_{>j-1}$ is integrable by the preceding step. Subtracting it from $D_j(\Pw_{j-1}F_{>j})$ proves integrability of $(D_j\Pw_{j-1})F_{>j}$ and hence of $\Pw_jF_{>j}$.
Summing over $j=1,\ldots,m$, the intermediate terms cancel, and only
$\mu(\Pw_0F_{>0})=\mu(D_1\cdots D_mF)$ and $\mu(\Pw_mF_{>m})=\mu(\Pw_mF)$ remain.
Since each step uses the first-order formula in the single direction $D_j$, no interchange of
the order of differentiation is used. For example, for $m=2$, $\Pw_2=S_1S_2-D_2S_1$.
\end{proof}

\noindent In Theorem~\ref{thm:onecontact},
$\mathcal B_i(\Psi)=-\int_{\latG}\mathbb{E}_{\Qtouch{a,e}_{r,z}}[\Psi]\,\Lam_i(dr,dz)$.
To apply \eqref{eq:iteration-input} to the product $\Pw_{j-1}F_{>j}$, the weight $\Pw_{j-1}$
must be approximated by admissible test functionals, and the error must be measured both with
respect to the interior measure and with respect to the contact measures.
The next two lemmas give conditions for this. When the boundary measure is singular with
respect to the interior measure, the values on the boundary are not determined by convergence
in the interior alone: for example, if $\mu$ is the Lebesgue measure on $[0,1]$, $D=d/dx$,
$S=0$ and $\mathcal B(\Psi)=\Psi(1)-\Psi(0)$, then $\mathcal B(\cdot)$ changes when the values
at the endpoints are changed, even for functions that are identically zero in the interior.

\begin{lem}[Extension of first-order formulae to products]\label{lem:product}
Consider a finite positive measure $\mu$ and a finite signed measure $\beta$ on a common
measurable space $(E,\mathcal E)$, a linear derivation $D$ (satisfying the product rule) and $S\in L^1(\mu)$.
Assume that, for each element $\Psi$ of a linear space $\mathcal T_{\mathrm{adm}}$ of bounded
measurable functions, $D\Psi$ is defined and bounded and $\mu(D\Psi)=\mu(S\Psi)+\beta(\Psi)$
holds. The elements of $\mathcal T_{\mathrm{adm}}$ are called \emph{admissible test functions}.

Consider a bounded factor $\mathsf f$ with $D\mathsf f$ also bounded, and an approximating
sequence $\mathsf w_n$ in $L^1((1+|S|)\mu+|\beta|)$ with $D\mathsf w_n\in L^1(\mu)$ such that $\mathsf w_n\mathsf f$ are admissible test
functions, and assume that measurable functions $\mathsf w$ (the limit of the weights) and
$\mathsf v$ (the limit of their derivatives) satisfy
\[
 \int_E|\mathsf w_n-\mathsf w|\,(1+|S|)\,d\mu+\int_E|\mathsf w_n-\mathsf w|\,d|\beta|+\int_E|D\mathsf w_n-\mathsf v|\,d\mu\longrightarrow0 .
\]
Then
$\mu(\mathsf w\,D\mathsf f)=\mu\bigl((S\mathsf w-\mathsf v)\mathsf f\bigr)+\beta(\mathsf w\mathsf f)$.
\end{lem}
\begin{proof}
Applying the first-order formula to $\Psi=\mathsf w_n\mathsf f$ and expanding the derivative
of the product, we obtain
$\mu((D\mathsf w_n)\mathsf f)+\mu(\mathsf w_nD\mathsf f)=\mu(S\mathsf w_n\mathsf f)+\beta(\mathsf w_n\mathsf f)$.
To take the limit, we estimate three differences:
$|\mu((\mathsf w_n-\mathsf w)D\mathsf f)|\le\|D\mathsf f\|_\infty\int_E|\mathsf w_n-\mathsf w|\,d\mu$,
$|\mu((S(\mathsf w_n-\mathsf w)-(D\mathsf w_n-\mathsf v))\mathsf f)|\le\|\mathsf f\|_\infty(\int_E|S||\mathsf w_n-\mathsf w|\,d\mu+\int_E|D\mathsf w_n-\mathsf v|\,d\mu)$
and
$|\beta((\mathsf w_n-\mathsf w)\mathsf f)|\le\|\mathsf f\|_\infty\int_E|\mathsf w_n-\mathsf w|\,d|\beta|$.
By assumption, all three converge to zero.
\end{proof}

\begin{qlem}[Removal of cutoffs and closure of ordered integration by parts]\label{lem:closure}
Let $m\ge1$, and consider a finite positive measure $\mu$ on a measurable space $\mathsf E$.
For each $j=1,\ldots,m$, take a measurable space $\mathsf Z_j$ recording the contact time and
position and the left and right path pieces, a measurable gluing map
$\Phi_j:\mathsf Z_j\to\mathsf E$, a finite positive measure $\lambda_j$, a measurable function
$\varsigma_j:\mathsf Z_j\to[-1,1]$ and $S_j\in L^1(\mu)$, and let
\[
 \beta_j=\mathcal T_{\Phi_j,\mathsf E,\varsigma_j}\lambda_j,
 \qquad \nu_j=(1+|S_j|)\mu .
\]
Here $\beta_j$ is the signed measure of Lemma~\ref{v494:q:push}, so that
$\beta_j(G)=\int_{\mathsf Z_j}\varsigma_j(\zeta)G(\Phi_j(\zeta))\lambda_j(d\zeta)$
for integrable $G$.
Assume that the first-order formula $\mu(D_jG)=\mu(S_jG)+\beta_j(G)$ holds for admissible test
functions, that $D_j$ satisfies the product rule, and that $F_{>j}$ and $D_jF_{>j}$ are
bounded. Starting from $\Pw_0=1$, choose successively approximations $\Pw_{j-1,n}F_{>j}$ that
are admissible test functions and common measurable versions $\Pw_{j-1}$, $V_j$ such that, on
each set of an increasing family covering almost all of the spaces with respect to $\nu_j$,
$\mu$ and $\lambda_j$,
\[
 \Pw_{j-1,n}\to\Pw_{j-1}\ \text{in }L^1(\nu_j),\qquad
 \Pw_{j-1,n}\circ\Phi_j\to\Pw_{j-1}\circ\Phi_j\ \text{in }L^1(\lambda_j),\qquad
 D_j\Pw_{j-1,n}\to V_j\ \text{in }L^1(\mu),
\]
and such that the three sequences are uniformly integrable with respect to the respective
whole measures. Setting $\Pw_j=S_j\Pw_{j-1}-V_j$, each integral converges absolutely and
\begin{equation}\label{eq:closure}
 \mu(D_1\cdots D_mF)=\mu(\Pw_mF)+\sum_{j=1}^m\beta_j\bigl(\Pw_{j-1}F_{>j}\bigr).
\end{equation}

Uniform integrability here means that
\[
 \lim_{R\to\infty}\sup_{n\ge1}\int_{\{|U_n|>R\}}|U_n|\,d\gamma=0,\qquad
 (U_n,\gamma)\in\{(\Pw_{j-1,n},\nu_j),(\Pw_{j-1,n}\circ\Phi_j,\lambda_j),
 (D_j\Pw_{j-1,n},\mu)\}.
\]
\end{qlem}
\begin{proof}
Apply General Lemma~\ref{lem:J-cutoff} with $p=1$ on the disjoint union
of the three finite measure spaces with measures $\nu_j,\lambda_j,\mu$.
Uniform integrability gives integrability of the approximants by splitting at a
sufficiently large level. Hence the three convergences hold globally.
By Lemma~\ref{v494:q:push},
\[
 \int_{\mathsf E}|\Pw_{j-1,n}-\Pw_{j-1}|\,d|\beta_j|
 \le\int_{\mathsf Z_j}|(\Pw_{j-1,n}-\Pw_{j-1})\circ\Phi_j|\,d\lambda_j.
\]
The three global $L^1$ errors suffice for Lemma~\ref{lem:product}. Hence
$\mu(\Pw_{j-1}D_jF_{>j})=\mu(\Pw_jF_{>j})+\beta_j(\Pw_{j-1}F_{>j})$, and summing this over
$j=1,\ldots,m$, the intermediate terms cancel (Lemma~\ref{lem:iteration}).
At each step, the version on the boundary is chosen from approximating sequences common to the
interior and the contact, and a $\mu$-a.e.\ version in the interior is not reused for the
contact measures.
\end{proof}

\begin{qlem}[From unnormalized local formulae to termwise integrals over whole paths]\label{lem:mix}
Let $0<s<u<T$. Let $o=(w_-,w_+)\in\mathsf E_o=\PathSp{[0,s]}\times\PathSp{[u,T]}$ be a pair of
outer paths and $v\in\PathSp{[s,u]}$ a middle path, and let $x(o)=w_-(s)$ and $y(o)=w_+(u)$.
Let $Q_o$ be a measurable probability kernel on paths satisfying $v(s)=x(o)$ and $v(u)=y(o)$,
let the weight $\varpi(o)\ge0$ of the outer paths be a finite-valued measurable function, and
let $\nu$ be a $\sigma$-finite positive measure on $\mathsf E_o$ with
$\mathcal Z_\varpi=\int_{\mathsf E_o} \varpi(o)\,\nu(do)\in(0,\infty)$.
Let $\mathrm{Cat}(o,v)=w_-\cat sv\cat uw_+$ be the map gluing the three pieces in time order,
and assume that the law of whole paths is represented as
\[
 \mu(F)=\frac1{\mathcal Z_\varpi}\int_{\mathsf E_o}\varpi(o)\int_{\PathSp{[s,u]}} F(\mathrm{Cat}(o,v))\,Q_o(dv)\,\nu(do).
\]
Let $D$ be a finite-order directional derivative on whole paths in directions that do not move
the outer parts, and let $D_c$ be the corresponding directional derivative of the middle part;
assume that $(DF)(\mathrm{Cat}(o,v))=(D_cF_o)(v)$ for $F_o(v)=F(\mathrm{Cat}(o,v))$ and that
$\mu(|DF|)<\infty$. Assume that, for $\nu$-a.e.\ $o$ with $\varpi(o)>0$, the local formula
\begin{equation}\label{eq:mix-local}
 \mathbb{E}_{Q_o}[D_cF_o]=\frac{1}{\varpi(o)}\sum_{j=1}^J\int_{\mathsf M_j}\Psi_j(o,\zeta)\,\kappa_j(o,d\zeta)
\end{equation}
holds, where $\kappa_j(o,d\zeta)$ are measurable finite signed kernels with measurable total variation kernels, $\Psi_j$ are
measurable real-valued functions and $\mathsf M_j$ are measurable spaces.
If, for each $j$,
\begin{equation}\label{eq:mix-abs}
 \int_{\{\varpi>0\}}\int_{\mathsf M_j}|\Psi_j(o,\zeta)|\,|\kappa_j|(o,d\zeta)\,\nu(do)<\infty,
\end{equation}
then the formula on whole paths, absolutely integrable term by term,
\begin{equation}\label{eq:mix-global}
 \mu(DF)=\frac1{\mathcal Z_\varpi}\sum_{j=1}^J\int_{\{\varpi>0\}}\int_{\mathsf M_j}\Psi_j(o,\zeta)\,\kappa_j(o,d\zeta)\,\nu(do)
\end{equation}
holds. No uniform positive lower bound on $\varpi$ is needed.
\end{qlem}
\begin{proof}
When the left-hand side of the local formula is integrated with respect to the law of whole
paths, the factor $\varpi(o)$ multiplying the outer mass cancels with the denominator
$\varpi(o)$ of the middle bridge (General Lemma~\ref{lem:J-replace} in the appendix with
$p=\varpi$). For the signed terms, we first verify by \eqref{eq:mix-abs} that the integral of
the absolute value is finite, and then interchange the order of integration by Fubini's
theorem. The local formula is not used on $\{\varpi=0\}$, but this set does not contribute to
$\mu$.
\end{proof}

\begin{qlem}[Symmetric sums on a fixed measure and ordered directional derivatives]\label{lem:grid}
Let $\nu$ be a finite positive measure on $\PathSp{[0,T]}$, $1\le q<\infty$, and
$\|Y\|_{L^q(\nu)}=(\int_{\PathSp{[0,T]}}|Y(w)|^q\nu(dw))^{1/q}$. Consider deterministic partitions $\pi$ with
$|\pi|=\max_{[u,v]\in\pi}(v-u)$, and define the symmetric edge sum of a space-time one-form
$\omega(t,x)=(\alpha^0(t,x),\alpha(t,x))\in\mathbb R\times\mathbb R^d$ by
\[
 J^\pi_\omega(w)=\sum_{[u,v]\in\pi}\frac{\omega(u,w(u))+\omega(v,w(v))}{2}\cdot\bigl(v-u,\ w(v)-w(u)\bigr).
\]
Assume that smooth direction fields $\mathsf V_1,\ldots,\mathsf V_k$ and $\omega$ satisfy the
bounds on derivatives in General Lemma~\ref{lem:J-edge} in the appendix, and consider the
iterated pullback $\omega_\gamma=\mathcal L_{\mathsf V_1}\cdots\mathcal L_{\mathsf V_k}\omega$
(Definition~\ref{def:J-pullback}) corresponding to $D_{\mathsf V_1}\cdots D_{\mathsf V_k}$.
Take a closed interval $[s_0,t_0]\subset(0,T)$ containing the time supports of the directions
in its interior, and assume that the partitions contain $s_0,t_0$.
If the two conditions
\begin{enumerate}[label=(\roman*)]
\item $\|w(v)-w(u)\|_{L^{3q}(\nu)}\le C_q\sqrt{v-u}$ ($s_0\le u<v\le t_0$, $v-u\le1$),
\item for each required $\omega_\gamma$, $J^\pi_{\omega_\gamma}$ has an $L^q(\nu)$-limit
$J_{\omega_\gamma}$ as $|\pi|\to0$,
\end{enumerate}
hold, then
$\|D_{\mathsf V_1}\cdots D_{\mathsf V_k}J^\pi_\omega-J^\pi_{\omega_\gamma}\|_{L^q(\nu)}\le C_{q,T}|\pi|^{1/2}$,
and $D_{\mathsf V_1}\cdots D_{\mathsf V_k}J^\pi_\omega\to J_{\omega_\gamma}$ in $L^q(\nu)$.
Here $C_{q,T}$ may also depend on the mass of $\nu$, the increment bound and the derivative bounds.
This is an assertion about the limit of approximate directional derivatives. It does
assert that the limiting line integral is differentiable on fixed paths.
\end{qlem}
\begin{proof}
On edges outside $[s_0,t_0]$ the difference is zero by the support condition. For an increment of length greater than one inside this interval, subdivide it into $\lceil v-u\rceil$ equal parts and use Minkowski to extend (i) with an extra factor at most $\sqrt{\lceil T\rceil}$. Since the symmetric sum over a finite partition is a function of finitely many path values, it
can be differentiated by the usual chain rule. By General Lemma~\ref{lem:J-edge}, the error on
each edge is at most $C(|w(v)-w(u)|+v-u)^3$, and, by Minkowski's inequality and (i), the
$L^q(\nu)$-norm of the sum over the edges is at most
$C\sum_{[u,v]\in\pi}(v-u)^{3/2}\le C_{q,T}|\pi|^{1/2}$. The remaining difference vanishes by
(ii). For finite products, we use the H\"older estimate of General Lemma~\ref{lem:J-line} in
the appendix, and a common Borel version is chosen along a subsequence with respect to the sum
of finitely many measures.
\end{proof}

\begin{defn}[Forward densities and backward functions with observations inserted]\label{def:RF-HF}
For a cylinder functional $F(w)=\prod_{l=1}^nf_l(w(s_l))$ ($0<s_1<\cdots<s_n<T$,
$f_l\in B_b(G(s_l);\mathbb R)$) and $s_j<t<s_{j+1}$ ($s_0=0$, $s_{n+1}=T$), let
\begin{align*}
 \rhoF F(t,x)&=\int_{\prod_{l=1}^jG(s_l)}\rhoF a(s_1,x_1)f_1(x_1)\prod_{l=1}^{j-1}\bigl\{\kG(s_l,x_l;s_{l+1},x_{l+1})f_{l+1}(x_{l+1})\bigr\}\\
 &\hspace{12em}\times\kG(s_j,x_j;t,x)\,dx_1\cdots dx_j,\\
 \rhoB F(t,x)&=\int_{\prod_{l=j+1}^nG(s_l)}\kG(t,x;s_{j+1},x_{j+1})f_{j+1}(x_{j+1})\prod_{l=j+1}^{n-1}\bigl\{\kG(s_l,x_l;s_{l+1},x_{l+1})f_{l+1}(x_{l+1})\bigr\}\\
 &\hspace{12em}\times\rhoB e(s_n,x_n)\,dx_{j+1}\cdots dx_n
\end{align*}
($\rhoF F=\rhoF a$ if $j=0$, and $\rhoB F=\rhoB e$ if $j=n$).
Here $\rhoF F(t,x)\,dx$ is the forward density transported with the observations up to time
$t$ multiplied, and $\rhoB F(t,x)$ is the backward function transported backwards with the
observations after time $t$ multiplied. Under Assumption~\ref{as:kernelproduct},
$\mathbb{E}_{Q^{a,e}_{[0,T]}}[F]=\Zae^{-1}\int_{G(t)}\rhoF F(t,x)\rhoB F(t,x)\,dx$ for all $t$ other
than the observation times.
\end{defn}

\begin{qlem}[Exit measure and boundary traces]\label{lem:flux262}
Assume (a) and (b) of Assumption~\ref{as:smooth}. Let $a\in G(0)$,
$\tau=\inf\{t>0:X_t\notin G(t)\}$, with $\inf\varnothing=\infty$,
and $dS_r(z)=\mathcal H^{d-1}|_{\partial G(r)}(dz)$.
For $0<r<T$, the joint law of the first exit time and position is
\begin{equation}\label{eq:exit262}
 P_{0,a}(\tau\in dr,X_\tau\in dz)
 =\tfrac12(\nin^{\mathsf T}\sigma\sigma^{\mathsf T}\nin)(r,z)\,\dnin\rhoF a(r,z)\,dS_r(z)\,dr .
\end{equation}
For a product of bounded Borel observations strictly before $r$, the same identity
holds with the product inserted on the left and the corresponding forward density
of Definition~\ref{def:RF-HF} on the right. For the time variable we use Lebesgue measure, and for position we use the area of each spatial section. The formula also holds for a finite
initial measure in the interior and a potential $c(t,x)$ smooth with bounded derivatives on a neighborhood of the closed tube,
provided the exit measure is weighted by
$\exp(\int_0^\tau c(v,X_v)\,dv)$ and the forward density includes the same
weight up to its observation time.
\end{qlem}
\begin{proof}
Write $p(t,y)$ for the surviving density, including the weight and any earlier
observations. On a strip separated from the initial and observation times it satisfies
$\partial_t p=L_t^*p+cp$ with zero lateral values. In the unweighted case this follows
from kernel composition and Lemma~\ref{lem:trace}. With the potential, the same
Dirichlet equation follows by duality from the backward equation with the term
$c(t,y)f(t,y)$: applying It\^o's formula to the backward solution multiplied by
the exponential up to exit gives its integral representation. The regularity used
here follows from Fact~\ref{fact:dirichlet} in the fixed coordinates of
Lemma~\ref{lem:kernel-gauss}; the potential adds only a smooth bounded
zeroth-order coefficient. To insert an observation, multiply the incoming
measure by its bounded observation function and evolve again. Signed functions
are treated by linearity.

Let $\phi(t,y)$ be smooth with compact time support in such a strip, following all
observations in the product $F$. By the stopped It\^o formula the exit integral
of $\phi$, with the stated weights, equals
\[
 \int_0^T\int_{G(t)}p(t,y)(\partial_t+L_t+c(t,y))\phi(t,y)\,dy\,dt .
\]
Here the integrand is taken to be zero outside the strip. In integrating the
time derivative by parts, the moving boundary contributes zero because
$p(t,z)\phi(t,z)=0$ there. The volume terms cancel by the forward equation.
To justify the cancellations, first integrate on $\{y\in G(t):\delta_G^{\rm bdry}(t,y)>\epsilon\}$. In the smooth collar the speeds and areas of these level surfaces are uniformly bounded. Since $p=O(\epsilon)$ there and its spatial gradient has a continuous trace, the transport term tends to zero and the remaining flux converges by normal coordinates.
The drift and all spatial boundary terms containing $p$ vanish. With the
outward normal $-\nin$, the remaining term is
\[
 \frac12\int_0^T\int_{\partial G(t)}
 \phi(t,z)\nin(t,z)^{\mathsf T}(\sigma\sigma^{\mathsf T})(t,z)\nabla_y p(t,z)\,dS_t(z)\,dt .
\]
The tangential derivatives of the zero trace vanish, so the integrand contains
$(\nin^{\mathsf T}\sigma\sigma^{\mathsf T}\nin)(t,z)\dnin p(t,z)$. Testing locally identifies the measure on the
whole open strip. Without observations the strips cover $(0,T)$, which also
shows that a fixed observation time carries no exit mass.
\end{proof}

\begin{rem}[The law before contact]\label{rem:flux262}
For $0<s<r<T$, the Markov property and \eqref{eq:exit262} give the following
density on paths up to $s$, relative to the original law, given exit at $(r,z)$:
\[
 \mathbf1_{[0,\tau)}(s)\,
 \frac{\partial^{(2)}_{\mathbf n_{\mathrm{in}}}\kG(s,X_s;r,z)}
      {\dnin\rhoF a(r,z)} .
\]
It is understood to be zero after exit. The common factor $(\nin^{\mathsf T}\sigma\sigma^{\mathsf T}\nin)(r,z)/2$
cancels. This ratio gives the left law in Definition~\ref{def:touch}.
Indeed the observation identity gives its finite-dimensional distributions,
and continuity of stopped paths permits a monotone class argument on rational
observation times. The conditional identity is an almost-everywhere statement.
At each point with positive denominator the same ratio is obtained by shrinking
positive-mass exit neighborhoods: on a strip separated from $s$ the traces
are continuous and bounded by Lemma~\ref{lem:trace}. This last assertion concerns
observations up to $s$, not convergence in total variation on the entire stopped path.
\end{rem}

\begin{qlem}[First-order one-contact formula: interior endpoints]\label{lem:green}
Assume (a), (b) and (d) of Assumption~\ref{as:smooth}, and let the endpoints be $a\in G(0)$
and $e=\star$ or $e=c\in G(T)$. Let $\mathsf V$ be one of the fields satisfying (d).
\begin{enumerate}[label=(\roman*)]
\item For all $F\in C^1_b(\PathSp{[0,T]};\mathbb R)$, $S_{\mathsf V}\in L^2(Q^{a,e}_{[0,T]})$,
$|\Lam_{\mathsf V}|(\latG)<\infty$ and
\begin{equation}\label{eq:green}
 \mathbb{E}_{Q^{a,e}_{[0,T]}}[D_{\mathsf V}F]=\mathbb{E}_{Q^{a,e}_{[0,T]}}[S_{\mathsf V}F]-\int_{\latG}\mathbb{E}_{\Qtouch{a,e}_{r,z}}[F]\,\Lam_{\mathsf V}(dr,dz).
\end{equation}
In particular, taking $F\equiv1$, $\mathbb{E}_{Q^{a,e}_{[0,T]}}[S_{\mathsf V}]=\int_{\latG}\Lam_{\mathsf V}(dr,dz)$.
\item The marginal on the left pieces of the positive measure
$\Pi_{\mathsf V}(dr,dz,dw)=|\Lam_{\mathsf V}|(dr,dz)\,\Qtouch{a,e}_{r,z}(dw)$ is dominated by the
law of the physical diffusion started from $a$ at time $0$ and stopped at the
first exit from the outer domain, multiplied by a bounded function.
The marginal on the right pieces is also dominated by the stopped law of the time-reversed
adjoint diffusion multiplied by a bounded exponential weight.
\item The symmetric edge sums $J^\pi_\omega$ of smooth space-time one-forms with time supports
contained in $J\Subset(0,T)$ converge, for every finite $q\ge1$, both in $L^q(Q^{a,e}_{[0,T]})$ and in
$L^q(\Pi_{\mathsf V})$, and a path functional common to the two limits can be chosen.
Hence the scores and the weights $\Pw_j$ have Borel versions common to both $Q^{a,e}_{[0,T]}$ and
$\Pi_{\mathsf V}$.
\end{enumerate}
\end{qlem}
\begin{proof}
If necessary, extend the coefficients by a smooth cutoff equal to one near the closed tube. Local uniqueness up to first exit leaves the killed laws unchanged. Apply Lemma~\ref{lem:smooth-sufficient} to obtain the interior law and the two pieces at contact.
\emph{Step 1: Green's formula for cylinder functionals}.
First let $F(w)=\prod_{l=1}^n f_l(w(s_l))$, with distinct $s_l\in(0,T)$, where each $f_l$ is a $C^\infty$ function with compact
support in the interior of $G(s_l)$. On the open intervals between observation times,
$\rhoF F$ satisfies the forward equation $\partial_t\rhoF F=L_t^*\rhoF F$ and $\rhoB F$
satisfies the backward equation $\partial_t\rhoB F+L_t\rhoB F=0$, and both vanish on the
lateral boundary. Here the formal adjoint is
$L_t^*\rho=-\sum_{j=1}^d\partial_{x_j}(b_j\rho)+\frac12\sum_{j,k=1}^d\partial_{x_j}\partial_{x_k}((\sigma\sigma^{\mathsf T})_{jk}\rho)$,
which satisfies $\int_{\mathbb R^d}(L_tf)\rho\,dx=\int_{\mathbb R^d} f(L_t^*\rho)\,dx$ for smooth $f,\rho$ with supports
in the interior. Let
\[
 \mathcal J(t)=\int_{G(t)}\rhoF F(t,x)\,\mathsf V(t,x)\cdot\nabla_x\rhoB F(t,x)\,dx .
\]
For $\psi=\mathsf V\cdot\nabla_x\rhoB F$, differentiating the backward equation of $\rhoB F$
in the direction $\mathsf V$ and rearranging, we obtain
\[
 (\partial_t+L_t)\psi=\dbV_{\mathsf V}\cdot\nabla_x\rhoB F+\frac12\sum_{j,k=1}^d\bigl\{(D_x\mathsf V)(\sigma\sigma^{\mathsf T})+(\sigma\sigma^{\mathsf T})(D_x\mathsf V)^{\mathsf T}-(\mathsf V\cdot\nabla_x)(\sigma\sigma^{\mathsf T})\bigr\}_{jk}\partial_{x_j}\partial_{x_k}\rhoB F,
\]
and the last term vanishes by the preservation of the local covariance \eqref{eq:CP}.
We justify integration by parts using only first derivatives up to the boundary. Put $\chi=\eta(\delta_G^{\rm bdry}(t,x)/\epsilon)$, where $\eta$ is smooth, zero up to one and one from two onwards. On compact time intervals between observations, test the interior equation for $\psi$ against $\rhoF F\chi$ times a smooth time test. Transferring the spatial operator to $\rhoF F\chi$ and using $\partial_t\rhoF F=L_t^*\rhoF F$, we obtain the distributional derivative of $\int_{G(t)}\rhoF F\chi\psi\,dx$ as
\[
 \begin{aligned}&\int_{G(t)}\!\Bigl(\rhoF F\chi\,\dbV_{\mathsf V}\cdot\nabla_x\rhoB F+
 \\&\qquad\psi\Bigl[\rhoF F\partial_t\chi+(b\rhoF F-\mathop{\rm div}((\sigma\sigma^{\mathsf T})\rhoF F))\cdot\nabla\chi
 -\tfrac12 \rhoF F (\sigma\sigma^{\mathsf T}):D_x^2\chi\Bigr]\Bigr)\,dx .\end{aligned}
\]
Here $(\mathop{\rm div}((\sigma\sigma^{\mathsf T})\rhoF F))_i=\sum_{j=1}^d\partial_j((\sigma\sigma^{\mathsf T})_{ij}\rhoF F)$. In inward coordinates $x=z+\epsilon u\nin$, $1<u<2$, the volume element is $\epsilon(1+O(\epsilon))\,du\,dS_t(z)$. By Lemma~\ref{lem:trace}, $\rhoF F/(\epsilon u)\to\dnin\rhoF F$ uniformly and both gradients tend to their inward normal components times $\nin$. Terms containing $\partial_t\delta_G^{\rm bdry}(t,x)$ or $D_x^2\delta_G^{\rm bdry}(t,x)$ are $O(\epsilon)$ after integration, since these derivatives are bounded in the smooth collar. The surviving coefficient of $(\mathsf V\cdot\nin)(\nin^{\mathsf T}\sigma\sigma^{\mathsf T}\nin)\,\dnin\rhoF F\,\dnin\rhoB F$ is $-\int_1^2(\eta'(u)+u\eta''(u)/2)\,du=-1/2$. Thus

\begin{equation}\label{eq:green-J}
 \mathcal J'(t)=\int_{G(t)}\rhoF F\,\dbV_{\mathsf V}\cdot\nabla_x\rhoB F\,dx
 -\frac12\int_{\partial G(t)}\bigl(\mathsf V\cdot\nin\bigr)(\nin^{\mathsf T}\sigma\sigma^{\mathsf T}\nin)\,\dnin\rhoF F\,\dnin\rhoB F\,\mathcal H^{d-1}(dz).
\end{equation}
For the left limit at an observation use $\mathcal J=-\int_{G(t)}\rhoB F\mathop{\rm div}(\rhoF F\mathsf V)\,dx$, and for the right limit use the original expression. In each case the differentiated factor is separated from its own observation times. The undifferentiated factor tends to the continuous data obtained by multiplication at the observation, by the fixed-domain Dirichlet representation. Thus bounded convergence applies. At the observation times $s_l$, $\rhoB F(s_l-,x)=f_l(x)\rhoB F(s_l+,x)$ and
$\rhoF F(s_l+,x)=\rhoF F(s_l-,x)f_l(x)$, and hence
\[
 \mathcal J(s_l-)-\mathcal J(s_l+)=\int_{G(s_l)}\rhoF F(s_l-,x)\,\rhoB F(s_l+,x)\,\mathsf V(s_l,x)\cdot\nabla f_l(x)\,dx .
\]
The terms in \eqref{eq:green-J} are absolutely integrable up to the observation times. For $t\in J$, the forward density is bounded. On the interval immediately before $s_l$, differentiating the last backward propagation and integrating the gradient bound of Lemma~\ref{lem:kernel-gauss}(v) gives $|\nabla_x\rhoB F|\le C(s_l-t)^{-1/2}$. The propagated data are bounded since the remaining time gaps are fixed. After the last observation use the gap from $J$ to $T$. For the surface term, taking inward quotients in $|\rhoF F|\le(\prod_l\|f_l\|_\infty)\rhoF a$ and the backward analogue bounds the two traces uniformly on $J$ away from the observation instants.
Since $\mathsf V$ vanishes outside the time support $J$, $\mathcal J$ vanishes near $0$ and
$T$, and the sum of the integrals of $\mathcal J'$ over the open intervals equals the sum of
the jumps $\sum_{l=1}^n\{\mathcal J(s_l-)-\mathcal J(s_l+)\}$.
The latter is $\Zae\,\mathbb{E}_{Q^{a,e}_{[0,T]}}[D_{\mathsf V}F]$ ($D_{\mathsf V}F$ is the sum obtained by
differentiating each factor once).

\emph{Step 2: identification of the two terms}. Suppose that $r$ differs from the observation
times, which form a $dr$-null set.
By Definition~\ref{def:touch}, the two ratios
\[
 \frac{\dnin\rhoF F(r,z)}{\dnin\rhoF a(r,z)}
 \qquad\text{and}\qquad
 \frac{\dnin\rhoB F(r,z)}{\dnin\rhoB e(r,z)}
\]
are the expectations of the product of the past observations under $Q^{a,z}_{[0,r]}$
and of the product of the future observations under $Q^{z,e}_{[r,T]}$, respectively.
Hence the boundary term of \eqref{eq:green-J}, divided by $\Zae$ and integrated in time, is
$-\int_{\latG} \mathbb{E}_{\Qtouch{a,e}_{r,z}}[F]\,\Lam_{\mathsf V}(dr,dz)$.
For the interior term, by the relationship between It\^o and Stratonovich integrals and the
definition of $\alpha^0_{\mathsf V}$,
the score stopped at exit equals $\int_0^{T\wedge\tau}\alpha_{\mathsf V}(t,X_t)\cdot\sigma(t,X_t)\,dW_t$ under the physical
law (written in terms of the noise of \eqref{eq:physSDE}).
On the other hand, the conditional expectation of the future observations during survival is a
martingale given by the product of the factors already observed multiplied by
$\rhoB F(t,X_t)$; it vanishes at the exit, and its noise coefficient is the product of the
factors already observed and $(\nabla_x\rhoB F)^{\mathsf T}\sigma$.
Before exit the covariation density is the product of the factors already observed and
$(\nabla_x\rhoB F)^{\mathsf T}(\sigma\sigma^{\mathsf T})\alpha_{\mathsf V}=\nabla_x\rhoB F\cdot\dbV_{\mathsf V}$. Thus the
interior term, divided by $\Zae$ and integrated in time, equals $\mathbb{E}_{Q^{a,e}_{[0,T]}}[S_{\mathsf V}F]$.
When the terminal point is specified, we cut at a time $t'$ between the right end of the time
support and $T$, and use as the future weight the bounded function $\rhoB F(t',\cdot)$
obtained by integrating all observations after $t'$ and the specified terminal point with the
kernels. In this way, the same computation is carried out without using the terminal event of
probability zero.

\emph{Step 3: extension of test functionals}. To pass from observation functions supported in
the interior to general bounded smooth functions, we use cutoffs $\chi_\delta$ with
$|\nabla\chi_\delta|\le C/\delta$ in a boundary layer of width $\delta$.
Since the position density $\rhoF a\rhoB e/\Zae$ at a fixed interior time is at most a
constant times the square of the distance to the boundary, the contribution of the derivative
of the cutoff is $O(\delta^2)$. Next, $C^1$ functions of finitely many observation times are
approximated uniformly on compact sets of observation positions, together with their
first-order derivatives, by finite sums of product functions (by smoothing and multivariate
Bernstein polynomials). Finally, a general $F\in C^1_b$ is approximated by $F\circ P_\pi$,
evaluated at the piecewise linear interpolation $P_\pi w$ on an equally spaced grid. Use only the interior grid values and extend constantly to both ends.
We have $\|P_\pi w\|_\infty\le\|w\|_\infty$ and $P_\pi w\to w$ (uniformly), and
$D_{\mathsf V}(F\circ P_\pi)(w)=DF(P_\pi w)[P_\pi\mathsf V(\cdot,w(\cdot))]\to D_{\mathsf V}F(w)$
converges boundedly. On the right-hand side, $F\circ P_\pi$ converges to $F$ both on paths on
the whole interval and on glued paths, and the limit can be taken by $\|F\|_\infty$,
$S_{\mathsf V}\in L^1(Q^{a,e}_{[0,T]})$ and $|\Lam_{\mathsf V}|(\latG)<\infty$.
The finiteness $|\Lam_{\mathsf V}|(\latG)<\infty$ holds because, for $r\in J$, both $r$ and
$T-r$ are bounded below by a positive constant, so that the traces are bounded by
Lemma~\ref{lem:trace}, and because the smooth lateral boundary over $J$ has finite integrated surface area.
The property $S_{\mathsf V}\in L^2(Q^{a,e}_{[0,T]})$ follows from the boundedness of $\alpha_{\mathsf V}$ on
the closed tube and the bounded future weight cut after the time support.
This proves (i).

\emph{Step 4: marginals of the contact measures}. By \eqref{eq:split262} and Remark~\ref{rem:flux262}, the left marginal of
$\Pi_{\mathsf V}$, with each path held constant after contact, is the first
exit law on stopped paths restricted to $\tau\in J$, multiplied at $(r,z)$ by
$|\mathsf V(r,z)\cdot\nin(r,z)|\,\dnin\rhoB e(r,z)/\Zae$.
This multiplier is bounded by Lemma~\ref{lem:trace}.
The right pieces are treated by reversing time. Expanding the forward equation for the
transposed killed kernel, the diffusion in reversed time $u$ has covariance $(\sigma\sigma^{\mathsf T})(T-u,x)$, $l$th
drift component $\sum_{k=1}^d\partial_{x_k}(\sigma\sigma^{\mathsf T})_{kl}(T-u,x)-b_l(T-u,x)$ and zeroth-order term
$V^*(t,x)=\frac12\sum_{k,l=1}^d\partial_{x_k}\partial_{x_l}(\sigma\sigma^{\mathsf T})_{kl}(t,x)-\sum_{l=1}^d\partial_{x_l}b_l(t,x)$,
and the transposed kernel is the kernel that kills this diffusion in the reversed tube and
multiplies surviving paths by $\exp(\int_0^u V^*(T-v,Y_v)\,dv)$.
The reversed initial measure is $\delta_c$ for $e=c\in G(T)$ and
$\mathbf1_{G(T)}(y)\,dy$ for $e=\star$. Both measures are finite.
With this choice the reversed surviving weighted density at $(u,y)$ is
$\rhoB e(T-u,y)$ by transposition. Apply Lemma~\ref{lem:flux262} with
potential $(u,y)\mapsto V^*(T-u,y)$ and reversed exit time $\widehat\tau$.
Writing $r=T-\widehat\tau$ and $z=Y_{\widehat\tau}$, the right marginal in
reverse order is the stopped law restricted to $r\in J$, multiplied by
\[
 \exp\!\left(\int_0^{\widehat\tau}V^*(T-v,Y_v)\,dv\right)
 \frac{|\mathsf V(r,z)\cdot\nin(r,z)|\,\dnin\rhoF a(r,z)}{\Zae}.
\]
Indeed, inserting observations in the reversed order yields precisely the
second product in Definition~\ref{def:touch} after normalization. The exponential
is at most $\exp(T\|V^*\|_\infty)$ and the other factor is bounded on $J$.
This proves (ii).
This argument does not assume a uniform upper bound on the conditional expectations at each
contact time.

\emph{Step 5: common line integrals}. For stopped diffusions with smooth bounded coefficients,
the increment estimate $\E[\sup_{v\in[t,t+\delta]}|X_v-X_t|^{3q}]\le C_q\delta^{3q/2}$
($\delta\le1$) follows from the BDG inequality. The principal part of the difference between
the symmetric sum and the left-endpoint sum is
$\frac12\sum_{[u,v]\in\pi}\sum_{k,l=1}^d\partial_{x_k}\alpha_l(u,X_u)(X_v^k-X_u^k)(X_v^l-X_u^l)$, which converges to half the sum of the corresponding covariations.
The $L^q$-norm of the sum of the Taylor remainders on the edges is at most
$C\sum_{[u,v]\in\pi}((v-u)^{3/2}+(v-u)^2)$. The same estimates are used on the reversed-time
pieces; the spatial line integrals change sign with the orientation, and the time integrals
are transformed by a change of variables. The error caused by adding the contact time $r$ as
one point of the grid vanishes by the increment estimates of both pieces, since it only splits
the edge straddling $r$ into two edges. Indeed, the oscillation on each fixed grid interval is bounded by the sum of the oscillations of the two constantly extended stopped pieces there. The $3q$-moment of the maximum over intervals is thus bounded by $C_q\sum_{[u,v]\in\pi}(v-u)^{3q/2}\to0$, without conditioning on $r$. For a piece ending at the stopping time, the spatial sum on its constant extension differs from the sum cut at exit only on the last edge, with error bounded by a constant times the maximum oscillation. The time sum up to exit is an ordinary Riemann sum. Under $Q^{a,e}_{[0,T]}$ one cuts after $J$ and uses the bounded future weight as in Step 3. By the domination of the marginals in (ii) and General
Lemma~\ref{lem:J-line} in the appendix, the same $J^\pi$ converges in $L^q$ both under $Q^{a,e}_{[0,T]}$ and
under $\Pi_{\mathsf V}$, and a common Borel version can be taken from a subsequence with
respect to the sum of finitely many measures. Products of finitely many weights have the same
convergence by H\"older's inequality, and Lemma~\ref{lem:grid} is applied to the grid sums
differentiated in the directions. This proves (iii).
\end{proof}

\begin{qlem}[Tails of one contact for directions reaching the end times]\label{lem:tails}
Fix the physical law as in Remark~\ref{rem:endpoint-law}, assume (a) and (b) of Assumption~\ref{as:smooth} and fix $(a,e)$.
The endpoint laws and factors are those of Lemma~\ref{lem:smooth-sufficient}. The constant below may also depend on the domain and coefficients.
Let $h\in C^1([0,T];\mathbb R^d)$ with $h(0)=h(T)=0$, and let $\Lam_h$ be given by
\eqref{eq:contact} with $\mathsf V(t,x)=h(t)$. Then, for $0<\epsilon\le T/2$,
\[
 |\Lam_h|\bigl(\{(r,z)\in\latG:\ r<\epsilon\ \text{or}\ T-r<\epsilon\}\bigr)\le C_{a,e,T}\,\|h'\|_\infty\sqrt\epsilon,\qquad \|h'\|_\infty=\sup_{0\le t\le T}|h'(t)|.
\]
In particular, $|\Lam_h|(\latG)<\infty$.
\end{qlem}
\begin{proof}
First, let $m=(s+t)/2$ and $\ell=t-s$. By the trace at positive time differences
(Lemma~\ref{lem:trace}) and the composition rule, for $i,j\in\{1,\ldots,d\}$,
\[
 \partial_{x_i}\partial_{y_j}\kG(s,x;t,y)=
 \int_{G(m)}\partial_{x_i}\kG(s,x;m,\xi)\,
              \partial_{y_j}\kG(m,\xi;t,y)\,d\xi .
\]
Each derivative acts on the factor of a separate half-interval.
For fixed positive $\ell$, differentiation under the integral sign and the limit to the
boundary are justified by Lemma~\ref{lem:kernel-gauss}(v).
Applying the same estimate to both factors, using
\[
 |x-\xi|^2+|\xi-y|^2=2|\xi-(x+y)/2|^2+|x-y|^2/2
\]
and integrating $\xi$ over the whole space, we see that the absolute value of the right-hand
side is at most $C\ell^{-(d+2)/2}e^{-c|x-y|^2/\ell}$. When only $x$ is differentiated, we use
the estimate on the $y$-side of (ii) of the same lemma for the second factor, and when only
$y$ is differentiated, we use the estimate on the $x$-side of (ii) for the first factor.
Thus all three estimates listed in Assumption~\ref{as:gradient}(d) follow.

Directions vanishing at the end times satisfy $|h(r)|=|\int_0^rh'(v)\,dv|\le r\|h'\|_\infty$
and $|h(r)|\le(T-r)\|h'\|_\infty$. By the covering of the compact closure of the smooth lateral boundary by
finitely many graph coordinates and the uniform surface elements, for $0<\ell\le T$ and
$x\in\mathbb R^d$,
\begin{equation}\label{eq:surface-gauss}
 \int_{\partial G(t)}e^{-c|z-x|^2/\ell}\,\mathcal H^{d-1}(dz)\le C\ell^{(d-1)/2}
\end{equation}
(for $d=1$, a sum over finitely many boundary points). For $r\le T/2$, we have $T-r\ge T/2$,
so that $\dnin\rhoB e(r,z)$ is bounded by Lemma~\ref{lem:trace} and, for a boundary terminal point, the mixed derivative estimate above.
For the entrance factor, if $a\in\partial G(0)$, then
$\dnin\rhoF a(r,z)=\partial^{(1)}_{\mathbf n_{\mathrm{in}}}\partial^{(2)}_{\mathbf n_{\mathrm{in}}}\kG(0,a;r,z)$,
and the mixed derivative estimate derived above and \eqref{eq:surface-gauss} give
\[
 \int_{\partial G(r)}|\dnin\rhoF a(r,z)|\,\mathcal H^{d-1}(dz)
 \le Cr^{-(d+2)/2}r^{(d-1)/2}=Cr^{-3/2}.
\]
If $a\in G(0)$, then $\dnin\rhoF a(r,z)=\partial^{(2)}_{\mathbf n_{\mathrm{in}}}\kG(0,a;r,z)$,
and, since $\delta_G^{\rm bdry}(0,a)=\operatorname{dist}(a,\partial G(0))>0$ and
$|\Theta_r(p)-\Theta_0(p)|\le r\sup_{0\le u\le T}|\partial_u\Theta_u(p)|$ ($p\in\partial D$) give $|a-z|\ge\delta_G^{\rm bdry}(0,a)/2$
($z\in\partial G(r)$) for small $r$, Lemma~\ref{lem:kernel-gauss}(v), without using
Assumption~\ref{as:gradient}(d), shows that the same integral is at most
$Ce^{-\eta_{\mathrm G}\delta_G^{\rm bdry}(0,a)^2/(8r)}r^{-(d+1)/2}r^{(d-1)/2}\le C'e^{-c'/r}$.
Hence
\[
 |\Lam_h|(\{r<\epsilon\})\le C\|h'\|_\infty\int_0^\epsilon r\cdot r^{-3/2}\,dr=2C\|h'\|_\infty\sqrt\epsilon,
\]
where $r^{-3/2}$ is the contribution of the kernel estimate and $r$ is the contribution of the
endpoint condition on the direction. The side $T-r<\epsilon$ can be estimated similarly, using
the mixed derivative estimate derived above if $c\in\partial G(T)$.
For $c\in G(T)$, the same argument with $\Theta_T$ and $\Theta_r$ gives
$|z-c|\ge\delta_G^{\rm bdry}(T,c)/2$ for $z\in\partial G(r)$ when $T-r$ is sufficiently small.
Using Lemma~\ref{lem:kernel-gauss}(v) there and Lemma~\ref{lem:trace} on the remaining part of $[T/2,T)$, we obtain
$|\dnin\rhoB c(r,z)|\le C'e^{-c'/(T-r)}$, and, if $e=\star$, integrating Lemma~\ref{lem:kernel-gauss}(v)
in $y$ gives
$|\dnin\rhoB\star(r,z)|\le\int_{G(T)}|\nabla_x\kG(r,z;T,y)|\,dy\le C(T-r)^{-1/2}$, so that
$|\Lam_h|(\{T-r<\epsilon\})\le C\|h'\|_\infty\int_0^\epsilon v\cdot v^{-1/2}\,dv\le C\|h'\|_\infty\epsilon^{3/2}$
(the entrance factor is bounded for $r\ge T/2$). If both endpoints are interior points,
Assumption~\ref{as:gradient}(d) is not used.
\end{proof}

\subsubsection{Interior passage and removal of singular boundary sets}
\label{subsec:an333}
The first estimate concerns positive mass and the second a local Green identity. Neither alone constructs conditional path laws at the boundary.

\begin{qlem}[Passage along moving interior balls]
\label{qlem:tube333}
Start $dX=b\,dt+\sigma\,dW$ from $x$ at time $s$, with $|b|\le b_*$ and $cI_d\le \sigma\sigma^{\mathsf T}\le CI_d$, $c>0$, inside the tube below. Take $0<\rho\le\rho_0$, $\ell=\theta\rho^2$, $0<\theta\le(128dC)^{-1}$ and $s+\ell\le T$. For an absolutely continuous center $g$ assume
\[
 B(g(v),\rho)\subset G(v)\quad(s\le v\le s+\ell),\qquad
 \int_s^{s+\ell}|\dot g|^2\,dv\le L,\qquad |x-g(s)|\le\rho/4 .
\]
Then the probability of remaining in the tube and ending within distance strictly less than $\rho/4$ of its center is at least $e^{-K}/4$, where
\[
 K=3c^{-1}\{L+(16\theta)^{-1}+b_*^2\theta\rho_0^2\}.
\]
\end{qlem}
\begin{proof}
Put $m(v)=g(v)+(s+\ell-v)(x-g(s))/\ell$. Use $u=\sigma^{\mathsf T}(\sigma\sigma^{\mathsf T})^{-1}(\dot m-b)$ until $|X-m|$ reaches $\rho/4$ and zero afterwards. Before stopping, $|X-g|\le\rho/2$ and $\sigma u=\dot m-b$. Also $\int_s^{s+\ell}|u(v)|^2\,dv\le K$. For the terminal stochastic exponential $Z$ of $\int_s^{s+\ell} u(v)^{\mathsf T}\,dW_v$, using the exponential martingale also for $2u$ gives $\mathbb E[Z]=1,\ \mathbb E[Z^2]\le e^K$. Under the tilted measure the stopped difference $X-m$ is a martingale from zero with bracket trace at most $dC\ell$. Doob's inequality bounds the hitting probability by $64dC\theta\le1/2$. Avoiding the stopping level implies the required event, so Cauchy--Schwarz proves the bound.
\end{proof}
For both diffusions and both domains of \eqref{eq:models332} take $g=c(\cdot)$ (the domain center), $\rho=1/2$, $\ell=1/N$ for a sufficiently large integer $N$. Multiply the $N$ lower bounds by the Markov property. An interior ball at a single time does not suffice.

\begin{qlem}[Codimension and local flux]
\label{qlem:flux333}
On a time strip $I$ avoiding endpoints and observations set $\delta_{G,S}^{\rm sing}(t,x)=\operatorname{dist}(x,S(t))$ for closed singular sections $S(t)\subset\partial G(t)$. Work locally in a bounded neighborhood with relatively closed space-time singular set. Assume uniformly for small $\rho>0$ and some $2\le k\le d$
\[
 \begin{gathered}|G(t)\cap\{\delta_{G,S}^{\rm sing}(t,x)<2\rho\}|\le C\rho^k,\\
 \mathcal H^{d-1}(\partial G(t)\cap\{\rho<\delta_{G,S}^{\rm sing}(t,x)<2\rho\})\le C\rho^{k-1}.\end{gathered}
\]
Assume smooth cutoffs $0\le\chi_\rho\le1$ vanishing for $\delta_{G,S}^{\rm sing}(t,x)<c_1\rho$, equal to one for $\delta_{G,S}^{\rm sing}(t,x)>C_1\rho$, with $|\nabla_x\chi_\rho|\le C/\rho$ and $|\partial_t\chi_\rho|\le C/\rho^2$. For forward and backward factors $R,H$ vanishing on regular faces set
\[
 P=\mathsf V\cdot\nabla H,\qquad
 J=\tfrac12(P\operatorname{div}((\sigma\sigma^{\mathsf T})R)-R(\sigma\sigma^{\mathsf T})\nabla P)-bRP,\quad
 (\operatorname{div}((\sigma\sigma^{\mathsf T})R))_i=\sum_{j=1}^d\partial_j((\sigma\sigma^{\mathsf T})_{ij}R).
\]
Assume bounded $(\sigma\sigma^{\mathsf T}),\nabla (\sigma\sigma^{\mathsf T}),b,\mathsf V,\nabla\mathsf V$ and one-sided bounds up to regular faces
\[
 \begin{gathered}|D_x^jR|\le C\delta_{G,S}^{\rm sing}(t,x)^{\alpha-j}\ (j=0,1),\\
 |D_x^jH|\le C\delta_{G,S}^{\rm sing}(t,x)^{\beta-j}\ (j=0,1,2),\qquad \alpha,\beta>0 .\end{gathered}
\]
If $\gamma=\alpha+\beta+k-3>0$, the cutoff error and omitted regular face contribution satisfy
\begin{equation}\label{eq:flux333}
\begin{aligned}
 &\int_{I}\!\!\int_{G(t)} (|J||\nabla_x\chi_\rho|+|RP||\partial_t\chi_\rho|)\,dx\,dt\\
 &\quad+\int_{I}\!\!\int_{\partial G(t)\cap\{0<\delta_{G,S}^{\rm sing}(t,x)<C_1\rho\}}
 |\partial_n R\,\partial_n H|\,d\mathcal H^{d-1}\,dt
 \le C'\rho^\gamma .
\end{aligned}
\end{equation}
Integrals are local as above. Thus a regular-face Green identity with spatial and temporal fluxes $J,RP$ up to sign, face density a bounded multiple of the product of normal derivatives, and other locally absolutely integrable volume terms extends to tests across the singular set without an additional term.
\end{qlem}
\begin{proof}
On a layer with $\delta_{G,S}^{\rm sing}(t,x)$ comparable to $\rho$, $|J|\le C\rho^{\alpha+\beta-2}$ and $|RP|\le C\rho^{\alpha+\beta-1}$. Each cutoff term is $O(\rho^\gamma)$ by volume and derivative bounds. The surface integral on the layer is $O(\rho^{\alpha+\beta-2+k-1})$. Use overlapping open annuli with radii decreasing by factors of $2/3$ to include level sets, then sum the geometric series. Multiply the test by $\chi_\rho$ and pass to the limit by domination for the terms not differentiating the cutoff.
\end{proof}
For fixed $S$ or nonempty compact $S(t)$ that are $1/2$-H\"older in Hausdorff distance, increments of $\delta_{G,S}^{\rm sing}(t,x)$ are bounded by $|\Delta x|+C|\Delta t|^{1/2}$. Convolve a cutoff zero below $\rho$ and one above $2\rho$ at spatial scale $c\rho$ and time scale $c^2\rho^2$. Small $c$ gives the required cutoff by differentiating the convolution kernel. For the moving rectangle the four vertex disks and finitely many segments give the geometric bounds with $k=2$. The sufficient test becomes $\alpha+\beta>1$. This calculation does not give the kernel estimates themselves.
Zero surface measure alone does not suffice. The planar field $x/(2\pi|x|^2)$ has zero divergence off zero but flux one across every centered circle. This illustrates the logic of excision, not a counterexample for killed kernels. Even on fixed domains one must distinguish area-almost everywhere normals, gradient traces of kernels and validity of the divergence theorem. Matching limits at observations and identifying the two path laws are separate steps.

\subsubsection{Further auxiliary results for the contact formula}
\paragraph{Auxiliary result for Section~\ref{subsec:slice332}.}
Retain the setting and notation of Section~\ref{subsec:slice332}.
\begin{glem}[Directional integration by parts and convex sections]
\label{glem:slice332}
Let $\mu$ be a probability on a separable real Banach space $E$, and $h\ne0$. Suppose for smooth bounded cylindrical tests with bounded derivatives that
\[
 \mu(D_h F)=\mu(FS_h),\qquad S_h\in L^1(\mu).
\]
For an open convex set $K$, \eqref{eq:sign331} defines a signed measure on $\partial K$ with
\[
 \|B_h\|_{\rm TV}\le \mu(|S_h|).
\]
Right ends contribute nonnegatively and left ends nonpositively.
\end{glem}
\begin{proof}
Choose $\ell\in E^*$ with $\ell(h)=1$ and set $z=\ell(w),\,y=w-zh$. Write $\nu$ for the law of $y$ and $m_y$ for the conditional law of $z$. Product tests and Fubini give for $\nu$-almost every $y$
\[
 m_y'=-S_h(y+zh)m_y(dz)
\]
in distributions. Cylinders in $y$ determine finite measures, and countably many tests dense in the $C^1$ norm on each compact interval suffice in $z$. The cumulative function of the finite measure on the right has the same distributional derivative, so up to a constant it is a density of $m_y$. Hence the right side too is absolutely continuous and the density $p_y$ belongs to $W^{1,1}(\mathbb R)$. Its continuous version vanishes at both infinities and thus equals the cumulative function itself, giving joint measurability.
The ends of each nonempty slice $(a_y,b_y)=\{z:y+zh\in K\}$ are measurable by rational tests. Empty slices and infinite endpoints contribute zero. The one-dimensional product rule gives
\[
 B_h=\int_{\ker\ell}\big[p_y(b_y)\delta_{y+b_yh}-p_y(a_y)\delta_{y+a_yh}\big]\,\nu(dy)
\]
with empty slices and infinite ends omitted. The sum of the coefficients is bounded by $2\sup_{z\in\mathbb R}p_y(z)\le\int_{\mathbb R}|p_y'(z)|\,dz$. This calculation also works for $F\in C_b^1(E)$.
\end{proof}

\paragraph{Auxiliary result for Section~\ref{subsec:local334}.}
Retain the setting and notation of Section~\ref{subsec:local334}.
\begin{glem}[Essential jumps and cancellation on sections]
\label{glem:jumps334}
Assume the reference identity of Lemma~\ref{glem:slice332} for $h\ne0$ and let $K\subset E$ be any Borel set.
As in the proof of that lemma choose $\ell\in E^*$ with $\ell(h)=1$.
Under $\mu$ let $\nu$ be the law of $y=w-\ell(w)h$ and let $p_y$ be the continuous conditional density of $\ell(w)$ given $y$. Set $U_y=\{p_y>0\}$ and $u_y(z)=\mathbf1_K(y+zh)$. Finiteness of $B_h^K$ is equivalent to $u_y$ being locally BV on $U_y$ for $\nu$-almost every $y$ and
\[
 \int_{\ker\ell} \sum_{z\in J_y}p_y(z)\,\nu(dy)<\infty .
\]
Here $J_y$ consists of points in $U_y$ with different essential one-sided limits. This integral equals the total variation norm and
\begin{equation}\label{eq:jumps334}
 B_h^K=\int_{\ker\ell}\sum_{z\in J_y}
 [u_y(z-)-u_y(z+)]p_y(z)\delta_{y+zh}\,\nu(dy).
\end{equation}
In particular for any finite Boolean combination $K$ of sets $K_1,\ldots,K_N$ with finite measures we have $|B_h^K|\le\sum_{i=1}^N |B_h^{K_i}|$ as measures.
\end{glem}

\paragraph{Auxiliary result for Section~\ref{subsec:energy340}.}
Retain the setting and notation of Section~\ref{subsec:energy340}.
\begin{qlem}[Time dependence of charts]
\label{qlem:geom340}
Under the common chart condition, on a smaller box and time interval,
\[
 |g_t(y)-g_u(y)|\le (1+L^2)^{1/2} I_G^{(m)}(u,t)\qquad(u<t).
\]
Even bounded speed in the slice condition need not give common charts. Interior and exterior cones of uniform height and aperture at individual points need not give the slice condition.
\end{qlem}

\begin{qlem}[Fixed-slice normal estimates with spatial cutoffs]\label{qlem:rellich393}
Fix $t$ and a bounded Lipschitz domain $D$ as in Section~\ref{subsec:energy340}, and use \eqref{eq:weak340}. Assume $(\sigma\sigma^{\mathsf T})(t,\cdot)$ is symmetric Lipschitz on $D$ with $\lambda I\le (\sigma\sigma^{\mathsf T})(t,x)\le\Lambda I$ ($0<\lambda\le\Lambda<\infty$). Let $u\in H_0^1(D)$ with $B_tu\in L^2(D)$ and $\xi\in C_c^\infty(\mathbb R^d;\mathbb R)$. Suppose the slice charts with constants $r,L$ are available at every point of $\partial D\cap\operatorname{supp}\xi$. Then $N_tu\in L^2(\partial D,dS)$ exists and
\begin{equation}\label{eq:rel393-weight}
 \|\xi N_tu\|_{L^2(\partial D,dS)}^2\le C\|\xi\nabla u\|_2
 (\|\xi B_tu\|_2+\|\xi\nabla u\|_2+\||\nabla\xi|\nabla u\|_2),
\end{equation}
where $\|f\|_2=\|f\|_{L^2(D)}$ and $C$ depends only on $d,r,L,\lambda,\Lambda$ and the Lipschitz bound of $(\sigma\sigma^{\mathsf T})(t,\cdot)$. If the charts cover the whole boundary, choosing $\xi=1$ on a neighborhood of $\overline D$ gives
\begin{equation}\label{eq:rel393-global}
 \|N_tu\|_{L^2(\partial D,dS)}^2\le C(\|\nabla u\|_2^2+\|\nabla u\|_2\|B_tu\|_2).
\end{equation}
\end{qlem}
\begin{proof}
Extend the entries of $(\sigma\sigma^{\mathsf T})(t,\cdot)$ if necessary by a Lipschitz extension and project the symmetric matrices onto the closed convex set $\{a=a^{\mathsf T}:\lambda I\le a\le\Lambda I\}$ in the Frobenius norm. The projection is nonexpansive and leaves the original coefficient unchanged. Fact~\ref{fact:rellich393} applies. Choose a maximal $r/8$-separated set in $\partial D\cap\operatorname{supp}\xi$ (if empty the estimate is trivial). Around these points take nonnegative smooth cutoffs supported in balls of radius $r/2$, equal to one on balls of radius $r/4$. Normalize the sum of the cutoff-weighted outward chart axes by the sum of the cutoffs where that sum is at least one, using a smooth bounded extension of the reciprocal down to zero. The resulting smooth compactly supported field $X$ satisfies $X\cdot\nu\ge(1+L^2)^{-1/2}$ on $\partial D\cap\operatorname{supp}\xi$ surface almost everywhere, and packing bounds $\|X\|_\infty+r\|DX\|_\infty$ by a dimension-dependent constant. In \eqref{eq:rel340} use $v=u$ and the field $\xi^2X$. The left side is bounded below by $\lambda(1+L^2)^{-1/2}\|\xi N_tu\|_{L^2(\partial D,dS)}^2$. By the product rule $|M_{\xi^2X}(x)|\le C(\xi(x)^2+|\xi(x)||\nabla\xi(x)|)$ for almost every $x\in D$. Cauchy--Schwarz bounds the volume terms by the right side of \eqref{eq:rel393-weight} up to the constant. This proves both estimates. Nothing requires differentiating the charts in time.
\end{proof}

\paragraph{Auxiliary result for Section~\ref{subsec:move341}.}
Retain the setting and notation of Section~\ref{subsec:move341}.
\begin{qlem}[Inner approximation with control of normal speed]
\label{qlem:inner341}
For small $\epsilon>0$ there are smooth tubes $D_t^\epsilon$ such that
\[
 \{{\delta_G^{\rm sgn}}(t,\cdot)>4\epsilon\}\subset D_t^\epsilon,\qquad
 \overline{D_t^\epsilon}\subset\{{\delta_G^{\rm sgn}}(t,\cdot)\ge\epsilon\}.
\]
Their slices have uniform chart constants. The outward normal speed $v^\epsilon$ satisfies
\[
 \left\|t\mapsto\sup_{x\in\partial D_t^\epsilon}|v^\epsilon(t,x)|\right\|_{L^2(0,T)}
 \le C(d,L)\|m_G\|_{L^2(0,T)} .
\]
\end{qlem}

\paragraph{Auxiliary result for Section~\ref{subsec:geom342}.}
Retain the setting and notation of Section~\ref{subsec:geom342}.
\begin{qlem}[Loss of the trace estimate under merely slice-wise Lipschitz regularity]
\label{qlem:notch342}
Cut a notch of depth $h=|t-1/2|$ and half-width $h^4$ in the rectangle above. Thus
\[
 g(t,x)=-h(1-|x|/h^4)_+\quad(h>0),\qquad g(1/2,x)=0 .
\]
Every slice is Lipschitz and signed distance is Lipschitz in time. Yet even for $(\sigma\sigma^{\mathsf T})=I_2$ there is a function $u(t)\in H_0^1(G(t))$ satisfying
\[
 \sup_{t\in[0,1]}\|\widetilde u(t)\|_{H^1(\mathbb R^2)}<\infty,\qquad
 \int_0^1\big(\|\partial_t\widetilde u\|_{L^2(\mathbb R^2)}^2+
 \|\Delta u\|_{L^2(G(t))}^2\big)\,dt<\infty ,
\]
\[
 \int_{1/2-\eta}^{1/2+\eta}\!\int_{\partial G(t)}|N_tu|^2\,dS_t\,dt=\infty
 \qquad(0<\eta<1/2).
\]
Here $\widetilde u$ denotes spatial zero extension.
\end{qlem}

\paragraph{Auxiliary result for Section~\ref{subsec:common350}.}
Retain the setting and notation of Section~\ref{subsec:common350}.
\begin{qlem}[Local square integrability of weighted first-exit densities]
\label{qlem:exit351}
Use the tube and diffusion matrix of Theorem~\ref{thm:mixed343}. In either elapsed-time direction start $Y$ with smooth bounded drift $\beta$ at elapsed time zero from a finite positive measure $\nu$ on $G(0)$ forward or $G(T)$ in reverse. Let $\tau$ denote elapsed first-exit time and $b_\tau$ the physical exit time and location, with a cemetery value if there is no internal exit. Take a smooth line integral plus a time integral up to exit. With $dM^Y=dY-\beta\,dl$ write
\[
 I=\int_0^\tau a^\top\circ dY+\int_0^\tau g\,dl
 =\int_0^\tau a^\top dM^Y+\int_0^\tau r\,dl,\quad
 r=g+a^\top\beta+\tfrac12\sum_{i,j=1}^d (\sigma\sigma^{\mathsf T})_{ij}\partial_i a_j .
\]
Read coefficients in elapsed time. Assume $a,g,\beta$ smooth with bounded derivatives near the tube and let $q$ be a bounded measurable rate. For any $R>0$ there are densities $h_\gamma$ such that for every Borel set $A\subset\latG$ with time coordinate in $J$,
\begin{equation}\label{eq:tilt351}
 \begin{aligned}
 \int_A h_\gamma\,d\mu&=\mathbb{E}_\nu\!\left[
 e^{\gamma I+\int_0^\tau q\,dl}\mathbf1_A(b_\tau)\right],\\
 \sup_{|\gamma|\le R}\|h_\gamma\|_{L^2(J,\mu)}
 &\le C_{J,R}\nu(\mathbb R^d).
 \end{aligned}
\end{equation}
Count only exits at internal times. For a fixed tube and band the bound is uniform under common ellipticity and common bounds on the coefficients, their derivatives and $\|q\|_\infty$. Use the corresponding $\mu$ when $(\sigma\sigma^{\mathsf T})$ varies. The map $\gamma\mapsto h_\gamma$ is real analytic into $L^2$ and its $k$th derivative inserts $I^k$ in the weight.
\end{qlem}
\begin{proof}
Write $p[b']$ for the unweighted exit density at drift $b'$. Use the one-sided argument of \eqref{eq:dyn345} in Theorem~\ref{thm:join345}. Time reversal preserves \eqref{eq:inner344} and both local geometries. Evolve for half the time margin before the band. Domination by the free kernel bounds the surviving density by $C_J\nu(\mathbb R^d)$, and boundedness of the tube gives the same bound in $L^2$. On charts use Lemma~\ref{qlem:energy343} with this initial norm. On exterior-ball patches use the local estimates of \eqref{eq:linear339} and \eqref{eq:trace339}. These give respectively
\[
 \int_{\rm patch}|p[b']|^2d\mu\le C_J\nu(\mathbb R^d)^2,\qquad
 |p[b'](t,z)|\le C_J\nu(\mathbb R^d)\overline{M}_G(t).
\]
Use local area bounds and $\overline{M}_G\in L^2$ in the second estimate. Fix a finite cover of the relative space-time boundary on the closed band first. Cutoffs, radii and chart constants then stay fixed. The free kernel bounds, absorption and Gronwall constants in the energy estimates and drift bounds in the ball comparison can all be chosen in common. Area is measured only on slice boundaries. Ellipticity gives uniform comparison of $\mu$ and $dt\,dS_t$.

Put $M=\int_{0}^{\tau} a^\top dM^Y$. The exponential martingale stopped by $\tau\wedge T$ has mean one at each start by bounded quadratic variation. Girsanov's theorem and a bound on the remaining finite variation exponent give
\[
 0\le h_\gamma\le
 \exp\!\left[T\left(\|q\|_\infty+R\|r\|_\infty+
 \tfrac12R^2\|a^\top (\sigma\sigma^{\mathsf T}) a\|_\infty\right)\right]p[\beta+\gamma (\sigma\sigma^{\mathsf T}) a].
\]
The changed drift still satisfies the common estimates. For every $s>0$ the absolute density with insertion $I^k$ is bounded by $k!s^{-k}(h_{\gamma+s}+h_{\gamma-s})$. Thus the Taylor series converges absolutely in $L^2$ inside radius $s$. Integrating over measurable sets identifies the sum by the exponential series.

To specify uniformity, tilt by $\sum_{j=1}^N\gamma_j I_j$ for $N$ integrals. The absolute density with insertion of multi-index $\nu'$ is dominated by
\[
 (\nu'!)s^{-|\nu'|}\sum_{\varepsilon_j=\pm1} h_{\gamma+s\varepsilon}.
\]
Indeed use $|x|^k\le k!s^{-k}e^{s|x|}$ in each coordinate. Multiplication from $L^2\times L^2$ to $L^1$ therefore gives joint real analyticity for the product of the two densities. Uniform mass bounds for both starts suffice before normalization. After division also take a uniform positive lower bound for $Z_e$. The reference measure stays fixed during tilt differentiation. This gives no derivative in the diffusion matrix or uniformity up to the time endpoints.

\end{proof}

\paragraph{Auxiliary result for Section~\ref{subsec:common350}.}
Retain the setting and notation of Section~\ref{subsec:common350}.
\begin{qlem}[Exponential weights at exit and a common version]
\label{qlem:score350}
The sums $I_N$ converge almost surely under $Q_e+\Pi_{e,J}$ to one Borel function $I$, and for every $c>0$
\[
 \int_{\PathSp{[0,T]}} \exp(c|I(\alpha,g)|)\,d(Q_e+\Pi_{e,J})<\infty .
\]
On contact paths integrate to exit in forward and reverse elapsed time, respectively, changing the sign only of the line integral on the reverse piece.
\end{qlem}
\begin{proof}
On each side write $Y$ for the reference process, $l$ for elapsed time, $s(l)=l$ or $T-l$ for physical time, $\beta=b$ or $b_-=\operatorname{div}(\sigma\sigma^{\mathsf T})-b$ for drift and $q=0$ or $c_-$ for potential. Evaluate coefficients at physical time and use the starting measures of Theorem~\ref{thm:join345}. The exit measures are $p_i\,d\mu$. Hence the $i$th marginal before joining is its weighted stopped path measure multiplied by
\[
 Z_e^{-1}\mathbf1_J(t)p_{3-i}(t,z).
\]
The multiplier need not be bounded. For almost sure convergence of stopped symmetric sums stop the clock as well as the process. Apply the product rule on each stopped interval to $\alpha_k(s(l),Y_l)$ and $Y_l^k$. Subtracting the left Itô sum and half the covariation leaves half the sum of the two integrals of one increment from the left endpoint against the other process. Stopped increments over mesh $\Delta$ have $L^p$ norm at most $C_p\sqrt\Delta$ for $p\ge2$ by bounded coefficients. The Burkholder--Davis--Gundy inequality and the triangle inequality for time integrals give this same bound for the total remainder and the Itô sum error. The time sums obey the same bound. Dyadic summability gives almost sure convergence.
Transfer this assertion to both pieces by absolute continuity. Splitting one edge at contact costs a vanishing error by continuity. Switching time-sum endpoints on the reverse piece also costs a vanishing error, while reversing symmetric sums changes their sign. Up to a time just beyond the support, $Q_e$ has bounded density relative to the unrestricted diffusion by the proof of Theorem~\ref{thm:pin345}. Take the limit of the full sums, setting it to zero where it fails to exist.

Write $S_J$ for the space of pairs of stopped pieces with common exit point and exit time in $J$. For piece $I_i$ apply Lemma~\ref{qlem:exit351} with $(\beta,a,q)=(b,\alpha,0)$ forward and $(b_-,-\alpha,c_-)$ in reverse, evaluated at physical time. Keep the sign of $g$ on both sides. The original reverse potential $c_-$ stays fixed during the drift change. Before joining we have
\[
 \int_{S_J} e^{\gamma I_i}\,d\Pi^{\rm pair}_{e,J}
 =Z_e^{-1}\int_{t\in J}h_{\gamma,i}p_{3-i}\,d\mu
 \le Z_e^{-1}\|h_{\gamma,i}\|_2\|p_{3-i}\|_2 .
\]
Use both signs of $2c$ and Cauchy--Schwarz. In the interior use the bounded density just beyond the support and the usual exponential martingale bound. For uniform use of this normalized estimate over a coefficient family also secure a common positive lower bound on $Z_e$.
\end{proof}

\subsection{Semi-general lemmas for the compensated formula}\label{subsec:compL}

\begin{qlem}[At a single time]\label{dir397:zeros}
In Setting~\ref{dir397:set}, take the commutators where defined.
Outside one time null set, $C_I(t)=0$ whenever
$I\in\mathcal I$ contains an index outside $J(t)$. This applies also to
commutators defined by spatial testing. Only lengths up to $p(t)+1$ need to be
considered when $p(t)>0$. No positive length occurs when $p(t)=0$.
\end{qlem}
\begin{proof}
An absolutely continuous scalar function has derivative zero almost everywhere
on its zero set. At an accumulation point where the derivative exists, take a
sequence of zeros. Isolated points are countable. Apply this argument at each
$x\in\mathbb Q^d$ and use spatial continuity to see that $\partial_t h_i(t,\cdot)=0$
almost everywhere off $E_i$. The time derivative occurs only in
$[\partial_t,H_i]=\partial_t h_i\cdot\nabla_x$ at the first step.
All subsequent operations are spatial. An inactive letter thus gives zero,
and only one letter can occur twice. This argument does not remove products
of commutators evaluated at different times.
\end{proof}

\begin{notation}[Weighted spaces and killed transitions]\label{dir397:weighted}
For $\gamma\in\mathbb R$ let $w_\gamma(x)=(1+|x|^2)^\gamma$ and
$E_\gamma=L^2(\mathbb R^d,w_\gamma(x)\,dx)$ with norm $\|\cdot\|_\gamma$
and inner product $\langle\cdot,\cdot\rangle_\gamma$.
In Setting~\ref{dir397:set} and Definition~\ref{dir397:approx}, let
$\E_{s,x}$ refer to the free diffusion started from $x$ at $s$.
For $0\le s<t\le T$ and $g\in C_c^\infty(\mathbb R^d;\mathbb R)$ set
\begin{equation}\label{dir397:kernel}
 \begin{aligned}
 T_{\Phi,s}g&=g\circ\Phi_s,\qquad
 B_\Phi(l,x)=\mathbf1_{[a,T]}(l)V_\epsilon(l,\Phi_l(x)),\\
 u(s,x)&=\E_{s,x}\left[\exp\left(-\int_s^t B_\Phi(l,X_l)\,dl\right)
                  g(\Phi_t(X_t))\right],\qquad
 K^\Phi(s,t)g=T_{\Phi,s}^{-1}u(s,\cdot).
 \end{aligned}
\end{equation}
The flow and its inverse have bounded displacements and bounded derivatives of
every positive spatial order, uniformly for the compositions in use.
Indeed, differentiate the integral equation for $\phi_i^v$ and use induction
and Gronwall's inequality. Hence $T_{\Phi,s}^{\pm1}$ are bounded on $E_\gamma$.
\end{notation}

\begin{qlem}[Spatial approximation and a free density bound]\label{dir397:density}
In Setting~\ref{dir397:set} under Assumption~\ref{dir397:ass}, the free
equation from every $(s,x)$ has a unique nonexplosive law. Its transition
density satisfies, for $\gamma\in\mathbb R$,
\begin{equation}\label{dir397:free}
 \|\pfree(s,x;t,\cdot)\|_\gamma\le C_\gamma(t-s)^{-d/4}\sqrt{w_\gamma(x)}
 \qquad(s<t).
\end{equation}
There are approximations smooth in space with bounded spatial derivatives
at each fixed approximation, for which \eqref{dir397:bounds} holds with
$CM$ and $C(1+B)$ and \eqref{dir397:free} holds uniformly. Their path laws
converge weakly to the original law.
\end{qlem}
\begin{proof}
For almost every $t$, let $P$ and $Q$ be the positive square roots of
$(\sigma\sigma^{\mathsf T})(t,x)$ and $(\sigma\sigma^{\mathsf T})(t,y)$.
Taking the Hilbert--Schmidt inner product of $P(P-Q)+(P-Q)Q=P^2-Q^2$
with $P-Q$ gives
\[
 2\sqrt{\kappa}\,\|P-Q\|_{\mathrm{HS}}\le\|P^2-Q^2\|_{\mathrm{HS}}\le M|x-y|.
\]
Thus the equation with zero drift and coefficient
$[(\sigma\sigma^{\mathsf T})(t,x)]^{1/2}$ has a unique strong solution.
The drift change uses $[(\sigma\sigma^{\mathsf T})(t,x)]^{-1/2}b(t,x)$.
Its energy and that of the inverse change are bounded by
$\kappa^{-1}\int_0^T B(l)^2\,dl$. Girsanov's theorem gives existence
and uniqueness in law, since integration of
$[(\sigma\sigma^{\mathsf T})(t,X_t)]^{-1/2}$ against the martingale
part recovers the driving Brownian motion $Z$. For the original noise put
\[
 U_t=\sigma(t,X_t)^{\mathsf T}[(\sigma\sigma^{\mathsf T})(t,X_t)]^{-1/2},
 \qquad
 dW_t=U_t\,dZ_t+(I_{d_{\mathrm W}}-U_tU_t^{\mathsf T})\,dZ'_t ,
\]
where $Z'$ is an independent $d_{\mathrm W}$-dimensional Brownian motion.
Since $U_t^{\mathsf T}U_t=I_d$, the bracket rate of $W$ is $I_{d_{\mathrm W}}$.
Thus $W$ is Brownian and
$\sigma(t,X_t)\,dW_t=[(\sigma\sigma^{\mathsf T})(t,X_t)]^{1/2}\,dZ_t$.

Let $S_\delta$ be convolution with $\delta^{-d}\zeta(\cdot/\delta)$.
Put $\sigma_\delta=[S_\delta (\sigma\sigma^{\mathsf T})]^{1/2}$ and $c_{n,\delta}=S_\delta((\mathbf1_{(-\infty,n]}\circ B)c)$.
Set $b_{n,\delta}=c_{n,\delta}+\tfrac12\operatorname{div}_x(\sigma_\delta\sigma_\delta^{\mathsf T})$.
Use $\sigma_\delta$ padded with zero columns to dimension $d_{\mathrm W}$,
which is possible by Definition~\ref{def:ellipticity}.
Commuting $H_i$ past an integral operator of kernel $Q(x,y)$ gives kernel
\[
 \big(h_i(t,x)\cdot\nabla_x+h_i(t,y)\cdot\nabla_y+
              \operatorname{div}_y h_i(t,y)\big)Q(x,y).
\]
In coordinates $(x,z)$ with $y=x-\delta z$, the coefficient of $\nabla_z$
is $\int_0^1 D_xh_i(t,x-u\delta z)z\,du$. On $|z|\le1$ it and all
needed derivatives are bounded uniformly for $0<\delta\le1$.
Every iterated commutator kernel is therefore bounded by
$C\delta^{-d}\mathbf1_{[0,\delta]}(|x-y|)$. Expanding the product leaves
only derivatives along subsequences on the input. This proves the claimed
bounds, including the bound for $c_{n,\delta}$ itself.

For these smooth coefficients suppress the indices. Start with a smooth
probability density in the unit ball about $x$. The forward density $q$ solves
\[
 \partial_l q=\operatorname{div}_x(\tfrac12 (\sigma\sigma^{\mathsf T})\nabla_x q-cq).
\]
For clarity, one can first smooth in time at fixed $n,\delta$. Expanding the
right side gives drift $\operatorname{div}_x (\sigma\sigma^{\mathsf T})-b$ and potential
$-\operatorname{div}_x c$. The backward expectation with time reversed from
$l$ to $s$ and this potential gives the solution with the prescribed initial
data. Pairing it with the free backward equation identifies the law.
Spatial differentiation of these expectations is justified by the linear
equations for the flow derivatives, whose coefficients are bounded at fixed
approximation. Increments have moments of every order. Thus spatial cutoffs
can be removed by the compact supports of the data and Cauchy--Schwarz.
Time convolution can then be removed in the integrated equations. On each
compact spatial set the coefficients and each fixed spatial derivative converge
in time $L^2$ by a finite net and the next derivative bound. The integral
equations for the flows and their derivatives give convergence by the
martingale maximal inequality and Gronwall's inequality. No directional
estimate for a time convolution is needed.

Put $Y=\int_{\mathbb R^d} w_\gamma q^2\,dx$ and $g=\sqrt{w_\gamma}q$.
Since $|\nabla w_\gamma|\le Cw_\gamma$, integration by parts gives
\[
 Y'\le -c_0\|\nabla g\|_0^2+C(1+B^2)Y,\qquad
 \|g\|_{L^1(dx)}\le C\sqrt{w_\gamma(x)}
\]
for a constant $c_0>0$. The second estimate follows from the moments of the
displacement and $w_\gamma(y)/w_\gamma(x)\le C(1+|y-x|^2)^{|\gamma|}$.
Subtract the average of the translates of $g$ over a ball of radius $R$.
The fundamental theorem of calculus for the difference and the $L^2$ norm
of the normalized ball indicator give
\[
 \|g\|_0\le R\|\nabla g\|_0+C R^{-d/2}\|g\|_{L^1(dx)} .
\]
Balancing the two terms yields
$Y'\le C(1+B^2)Y-c_1 w_\gamma(x)^{-2/d}Y^{1+2/d}$ with $c_1>0$.
Remove the linear term by an integrating factor and integrate the inequality
for the power $-2/d$. This gives \eqref{dir397:free} independently of the
initial density. Concentrate the initial law at $x$ and use weak compactness
in $E_\gamma$.

Finally couple the zero-drift solutions for $(\sigma_\delta\sigma_\delta^{\mathsf T})$ and $(\sigma\sigma^{\mathsf T})$ by the same
Brownian motion. The uniform Lipschitz bound and uniform convergence of
the square roots give convergence in mean square in the uniform norm.
The preceding density proof with zero drift applies also to the limiting
process by weak compactness. For fixed $n$ the drift $(\mathbf1_{(-\infty,n]}\circ B)c+\tfrac12\operatorname{div}_x (\sigma\sigma^{\mathsf T})$
is bounded.
On a compact time-space box away from $s$, approximate it in $L^4(dt\,dx)$
by continuous functions. Cauchy--Schwarz and \eqref{dir397:free} for the
zero-drift laws bound the expected integrated squared error by a constant
times the squared $L^4$ error. The same bound applies to the spatial
convolution error. The tails and the short initial interval are removed by
the increment bounds and boundedness for fixed $n$. Thus the integrands of
the changes of drift converge in $L^2(dt\,dP)$. Removing the truncation costs
at most $C\int_{\{B>n\}}(1+B^2)\,dt$ in squared norm. The densities of
the changes of measure are bounded in $L^2(P)$ by the deterministic energy
bound, so convergence in probability gives convergence in $L^1(P)$.
This proves weak convergence along a diagonal and \eqref{dir397:free}
by another weak compactness argument.
\end{proof}

\begin{qlem}[Cancellation in the backward equation]\label{dir397:cancel}
In Notation~\ref{dir397:weighted}, for spatially smooth bounded coefficients
with bounded spatial derivatives, put $u_\varnothing=u$, $u_{Ii}=(R_i-H_i)u_I$.
For nonempty $I\in\mathcal I$,
\begin{equation}\label{dir397:pde}
 \begin{aligned}
 (\mathfrak L-B_\Phi)u_I&=-\sum_{\varnothing\ne D\subseteq I}
             C_Du_{I\setminus D},\qquad u_I(t,\cdot)=0,\\
 R_I K^\Phi(s,t)g&=T_{\Phi,s}^{-1}u_I(s,\cdot).
 \end{aligned}
\end{equation}
For the approximations in Semi-general Lemma~\ref{dir397:density} under
Assumption~\ref{dir397:ass}, the operator norm on $E_\gamma$ is bounded by
$C(1+D_0)^{|I|}$, also for the empty word, if all fields are replaced by
$\chi h_i$ with $\chi$ absolutely continuous, $0\le\chi\le1$, $|\chi'|\le D_0$.
The constant is independent of $\epsilon,a,s,t$ and the approximation.
\end{qlem}
\begin{proof}
First $(\mathfrak L-B_\Phi)u=0$. The chain rule gives $R_i B_\Phi=H_i B_\Phi$
and the same identity for the terminal function. Moreover,
\[
 (R_i-H_i) C_D v=C_D(R_i-H_i)v+[C_D,H_i]v,\qquad
 T_{\Phi\circ\phi_i^z,s}^{-1}=T_{\Phi,s}^{-1}T_{\phi_i^z,s}^{-1}.
\]
Induction gives \eqref{dir397:pde}. For measurable times use the integrated
equation as in the proof of Semi-general Lemma~\ref{dir397:density}. Keep the
killing rate fixed when passing to the limit. Its spatial derivatives at that
stage are bounded. This argument also applies to a degenerate smooth
coefficient by using its given volatility in the flow equation.

For the norm bound write $D(v)^2=\int_{\mathbb R^d} w_\gamma|\sigma^\top\nabla v|^2\,dx$
at the current time, using the approximating covariance.
In divergence form $L=\operatorname{div}_x(\tfrac12 (\sigma\sigma^{\mathsf T})\nabla_x)+c\cdot\nabla_x$.
Integration by parts and ellipticity give
$-\langle v,Lv\rangle_\gamma\ge D(v)^2/4-C(1+B^2)\|v\|_\gamma^2$.
For a symmetric matrix field $P$ and a vector field $q$, direct differentiation gives
\begin{align*}
 [\operatorname{div}_x(P\nabla_x)+q\cdot\nabla_x,H_i]
 &=\operatorname{div}_x\big((Dh_i P+P(Dh_i)^\top-H_iP)\nabla_x\big)\\
 &\quad+(Dh_i q-H_i q-P\nabla_x\operatorname{div}_x h_i)\cdot\nabla_x .
\end{align*}
Thus the matrices in all positive orders are bounded. The first-order
coefficients are bounded by $C(1+B+\ell+D_0)$, where $\ell\in L^2(0,T)$
is a finite sum of suprema of spatial derivatives of $\partial_t h_i$.
Only the first commutator differentiates in time. For each proper subword
$J$ of $I$, one integration by parts bounds the pairing by
\[
 C\big(D(u_I)+(1+B+\ell+D_0)\|u_I\|_\gamma\big)
       \big(D(u_J)+\|u_J\|_\gamma\big).
\]
Apply Young's inequality to $(1+B+\ell)\|u_I\|_\gamma$ and separately
to $\|u_I\|_\gamma$ times $D_0(D(u_J)+\|u_J\|_\gamma)$.
The coefficient of $\|u_I\|_\gamma^2$ is then integrable independently of $D_0$.
The killing term has favorable sign. Backward integration and Gronwall's
inequality give by induction
\[
 \sup_{s\le l\le t}\|u_I(l,\cdot)\|_\gamma^2+
 \int_s^t D(u_I(l,\cdot))^2\,dl\le C(1+D_0)^{2|I|}\|g\|_\gamma^2 .
\]
Use the last identity in \eqref{dir397:pde} and density to conclude.
\end{proof}

\begin{qlem}[From operator bounds to derivatives of measures]\label{dir397:assemble}
Use Setting~\ref{dir397:set}, Definition~\ref{dir397:approx} and
Notation~\ref{dir397:weighted}. Suppose the free Markov law has transition
densities, bounded volatility and drift bounded by a deterministic function
in $L^2(0,T)$. Insert $T$ and finitely many fixed partition points into the
observation grid. For sufficiently small $a>0$, start the product of transitions
at $b_a\in[a/2,a]$ with the law of $\Phi_{b_a}(X_{b_a})$. It suffices to
verify the following estimates for all $\gamma\in\mathbb R$, $I\in\mathcal I$
and small compositions.
\begin{enumerate}[label=\textup{(\roman*)}]
\item The initial row and its $R_I$ derivatives have densities of norm
at most $C(1+a^{-N})$ in $E_\gamma$.
\item On the remaining intervals, $R_I K^\Phi(s,t)$ is bounded on $E_\gamma$.
Weak differentiation on smooth compactly supported tests suffices.
For $I=\varnothing$ the kernel $p^\Phi$ also satisfies, for $\beta-\alpha>d/2$,
\[
 \|p^\Phi\|_{\alpha,\beta}^2=
 \int_{\mathbb R^{2d}} |p^\Phi(s,x;t,y)|^2 w_\alpha(x)w_{-\beta}(y)\,dx\,dy<\infty .
\]
Use bounds uniform in $\epsilon,a,\Phi$, allowing a factor $C(1+a^{-N})$
on the first interval. Require the same estimates on subdivision at fixed
interior points.
\end{enumerate}
One may modify the flows before $a$ if all factors use the modified flows.
It also suffices that these estimates hold uniformly along spatial
approximations with weakly convergent path laws. Then for every subsequence
$I$ of $(1,\ldots,k)$, $M_I(\Phi)=R_I\nu^\Phi$ exists in total variation
and $\mu_I=M_I(\mathrm{id})\ll\nu$. These derivatives are linear in each
field on common admissible linear classes. Put $K_I=d\mu_I/d\nu$. Then
for bounded Borel $f$ on the observation space and $z\in\mathbb R$,
\[
 \mu_I(f)=\nu((f-z)K_I)+z\mu_I(\mathcal X_m),\qquad
 \lim_{\epsilon,a\downarrow0}
 \big\|R_I\nu^{\Phi}_{\epsilon,a}|_{\Phi=\mathrm{id}}-\mu_I\big\|_{\mathrm{TV}}=0 .
\]
The limit allows $a=0$. The densities of the absolutely continuous parts
relative to $\nu$ converge to $K_I$ in $L^1(\nu)$.
If $Ii$ is also a subsequence, then for $0<\beta<1$,
\[
 \|M_I(\Phi\circ\phi_i^v)-M_I(\Phi)-vM_{Ii}(\Phi)\|_{\mathrm{TV}}
 \le C_\beta |v|^{1+\beta}
\]
uniformly for small compositions and small $v$.
\end{qlem}
\begin{proof}
We first show that, for smooth compactly supported $f$ and $I\in\mathcal I$,
\begin{equation}\label{dir397:delayed}
 |R_I\nu_{\epsilon,a}^\Phi(f)|\le C(1+a^{-N})\|f\|_\infty .
\end{equation}
The exponent $N>0$ may increase finitely many times. The displayed kernel
norm is the Hilbert--Schmidt norm from $E_\beta$ to $E_\alpha$, by transferring
the two square roots of the weights and using Parseval's identity.
Subdivide a gap at $|I|$ fixed interior times. In each term of the product
rule an undifferentiated factor remains. Use its Hilbert--Schmidt norm,
the operator norms on $E_\alpha$ on its left and those on $E_\beta$ on
its right. This bounds the kernel norm of the derivative.
For the weak product rule, each factor to be differentiated has a
bounded next derivative on smooth tests. Indeed the new word on the
factor is a subword of the new word on the product. Apply the mean
value theorem to each scalar pairing and then use density to obtain
an operator norm Lipschitz bound along that flow. Difference quotients
then converge weakly against arbitrary fixed inputs and outputs by density.
Telescope the product, using norm continuity for the other factors.
This also proves the product rule with the initial row.

Absorb the first transition into the row. Call its resulting density $p_1$
and the other kernels $p_j$, including the assigned derivatives in each term.
Renumber the enlarged grid to have length $m$ and set
$\gamma_j=-(m+1-j)\ell$ with $\ell>d/2$. By successive Cauchy--Schwarz inequalities,
\[
 \int_{\mathcal X_m}|p_1(y_1)|\prod_{j=2}^m|p_j(y_{j-1},y_j)|\,dy
 \le \|p_1\|_{-\gamma_1}\prod_{j=2}^m
 \|p_j\|_{\gamma_{j-1},\gamma_j}\|1\|_{\gamma_m}.
\]
First test with products of smooth functions of the individual observations.
The same integrable kernels represent the derivative for finite sums of
these products. Convolution with a product kernel followed by Riemann sums
approximates a general smooth test together with its derivatives through
order $k+1$. At extra times use smooth cutoffs tending to one with uniformly bounded
derivatives tending to zero in positive orders. Dominated convergence at
fixed width then projects out those times. At fixed $\epsilon$ the
flow derivatives of the integrand in \eqref{dir397:kill} against a smooth
test are bounded continuous path functionals. Thus \eqref{dir397:delayed}
passes to the original law under weak convergence.

Each functional in \eqref{dir397:delayed} defines a finite signed measure.
Define $M_{\epsilon,a,I}(\Phi)(f)=R_I[\nu_{\epsilon,a}^\Phi(f)]$
first on smooth tests.
If $Ii$ is increasing, then $Iii\in\mathcal I$. Taylor's formula on smooth
tests, the flow group property and regularity of finite measures give
\begin{equation}\label{dir397:taylor}
 \left\|\frac{M_{\epsilon,a,I}(\Phi\circ\phi_i^v)-M_{\epsilon,a,I}(\Phi)}{v}
        -M_{\epsilon,a,Ii}(\Phi)\right\|_{\mathrm{TV}}
 \le C(1+a^{-N})|v|.
\end{equation}
This proves differentiation in norm for each increasing word.

The $1/3$-H\"older seminorm of $X$ has moments of all finite orders.
Indeed the $L^p$ norm of an increment is at most $C_p|t-s|^{1/2}$ by
Cauchy--Schwarz for the drift and the martingale moment inequality.
Sum the largest dyadic increments at level $n$ multiplied by $2^{n/3}$,
using $p>6$. The same property holds for $\Phi X$ by the time bounds
on the fields. At fixed $a>0$ the order zero measures converge in variation
as $\epsilon\downarrow0$ to those obtained by requiring survival on $[a,T]$.
A surviving path has a positive distance from the complement. At a contact,
even at an endpoint, the path spends at least a path-dependent positive
multiple of $\epsilon^3$ in $\{d_G\le\epsilon\}$ for small $\epsilon$.
Dominated convergence applies. Fix $v$ in \eqref{dir397:taylor} and then
let $v\to0$. Induction gives a Cauchy family in variation at each order.
Write $\epsilon=0$ for these limits.

For $a/2\le a'\le a$ the order zero difference is bounded by $Ce^{-c/a}$
uniformly in small $\epsilon\ge0$ and small compositions, with $c>0$.
Indeed a closed cylinder about $(0,x_0)$ lies in $\mathcal D_G$.
The drift displacement is at most $\sqrt a\|B\|_{L^2}$ for a drift
envelope $B$, and the exponential martingale inequality bounds the
probability of leaving the smaller cylinder. If the same difference at
order $I$ is at most $Ce^{-c_I/a}$, use $|v|=e^{-c_I/(2a)}$ in
\eqref{dir397:taylor} at both onsets. This gives the bound at order $Ii$
with a smaller positive exponent. Summing over successive halvings and
comparing an intermediate onset with the preceding dyadic one gives
limits at $a=0$, with errors at most $Ce^{-c'/a}$ uniformly in $\epsilon\ge0$
sufficiently small. For fixed $\Phi$, compare the measures at
$(\epsilon,a)$ and $(0,0)$ via $(\epsilon,0)$, $(\epsilon,b)$ and $(0,b)$,
where $0<b<t_1/2$ is fixed and small. The first difference tends to
zero with $a$, the third with $\epsilon$, and the second and fourth
are each at most $Ce^{-c'/b}$. Letting $b\downarrow0$ proves
joint convergence in variation, including the case $a=0$.
Replacing the measures in \eqref{dir397:taylor} by their limits
at onset zero adds at most $Ce^{-c'/a}(1+|v|^{-1})$.
Take $a=|v|^{(1-\beta)/(1+N)}$. Then
$(1+a^{-N})|v|=O(|v|^\beta)$ and the exponential error is $o(|v|^\beta)$.
This identifies the successive derivatives and proves the stated remainder bound.

It remains to prove absolute continuity with respect to the surviving law.
Relabel the selected indices $1,\ldots,k$ and take $a=\epsilon^2$.
Fix $D>2N+1$, $\delta_j=\epsilon^{D2^{k-j}}$, and for $e\in\{0,1\}^k$
write $\Phi^e=\phi_k^{e_k\delta_k}\circ\cdots\circ\phi_1^{e_1\delta_1}$.
Replace the derivatives by differences from the last to the first. By
\eqref{dir397:taylor},
\begin{align*}
 Q_\epsilon&=\left(\prod_{j=1}^k\delta_j^{-1}\right)
      \sum_{e\in\{0,1\}^k}(-1)^{k-\sum_{j=1}^k e_j}\nu_{\epsilon,a}^{\Phi^e},\\
 \|M_{\epsilon,a,I}(\mathrm{id})-Q_\epsilon\|_{\mathrm{TV}}
 &\le Ca^{-N}\sum_{j=1}^k\delta_j\prod_{l>j}(2/\delta_l)
 \le C'\epsilon^{D-2N}.
\end{align*}
Thus $Q_\epsilon\to\mu_I$ in variation. Each term has a Lebesgue density
since the free observation law has one and $\Phi^e_\pi(y)=(\Phi^e_{t_j}(y_j))_j$
is a diffeomorphism. Hence $\mu_I$ has a Lebesgue density.
For a bounded Borel set $E$ with $\nu(E)=0$, let
$E_\epsilon=\bigcap_e\Phi^e_\pi(E)\subset E$. Its complement in $E$ has
Lebesgue measure tending to zero. To see this, approximate $\mathbf1_E$
in $L^1$ by continuous compactly supported functions and use the uniform
Jacobian bounds and convergence of the inverse maps to the identity.

If $\Phi^e_\pi(\pi X)\in E_\epsilon$, then $\pi X\in E$ and almost surely
the original path has a first exit $\tau$. Except on an event of probability
$O(\epsilon^q)$ for every $q>0$, its H\"older seminorm is at most
$\epsilon^{-1/6}$. Then $\tau>2a$ for small $\epsilon$ and during the
preceding $\epsilon^{7/2}/8$ units of time $|X_t-X_\tau|\le\epsilon/2$.
Since the displacement is $O(\epsilon^D)$, \eqref{dir397:kill} gives
$W_{\epsilon,a}(\Phi^e X)\le\exp(-\epsilon^{-1/2}/8)$.
Since $\prod_{j=1}^k\delta_j=\epsilon^{D(2^k-1)}$, taking $q>D(2^k-1)$
gives $|Q_\epsilon|(E_\epsilon)\to0$. Hence
\[
 |\mu_I|(E)\le
 \|\mu_I-Q_\epsilon\|_{\mathrm{TV}}+|Q_\epsilon|(E_\epsilon)
       +|\mu_I|(E\setminus E_\epsilon)\longrightarrow0 ,
\]
where the last term tends to zero by absolute continuity with respect to
Lebesgue measure.
Exhaustion gives $\mu_I\ll\nu$. Integrate $f-z$ against $K_I\,d\nu$ and add
$z\mu_I(\mathcal X_m)$. Taking the absolutely continuous part relative to $\nu$
is a contraction in variation by uniqueness of the Lebesgue decomposition.
Thus the joint convergence already proved gives convergence of the densities
in $L^1(\nu)$. On smooth tests each selected field enters once and linearly
at fixed killing width. Passage to the limit and uniqueness of finite measures
give multilinearity.
\end{proof}

\subsubsection{Free transitions and the boundary band}\label{part397:h6}
Throughout the next lemmas we work on one $B_\ell$ in
Assumption~\ref{hyp397:ass} and write $r=r_\ell$.
The estimates for the free diffusion use only \eqref{hyp397:orders},
the time conditions and \eqref{hyp397:brackets}.

\begin{qlem}[The reduced covariance on a short interval]\label{hyp397:cov}
Smooth the coefficients in space by convolution with a nonnegative
smooth kernel of integral one supported in a ball of radius $\eta$.
Start the resulting diffusion at $(u,x)$, where
$[u,u+h]\subseteq B_\ell$ and $0<h\le1$. Denote it by $X$ in this lemma.
Let $\mathsf J_l$ be the derivative of $X_l$ with respect to $x$. Put
\[
 L_l^\circ=\mathsf J_l^{-1}\sigma(l,X_l),\qquad
 C=\int_u^{u+h}L_l^\circ(L_l^\circ)^\top\,dl ,
\]
where here and in the proof the coefficients denote the smoothed ones.
For $1\le q<\infty$ and all sufficiently small $\eta>0$,
\begin{equation}\label{hyp397:inv}
 (\E\|C^{-1}\|_{\mathrm{op}}^q)^{1/q}\le C_q h^{-r}
\end{equation}
uniformly in $u,x,h,\eta$. The norm is the Euclidean operator norm.
\end{qlem}

\begin{proof}
The equation for $\mathsf J$ is the linear equation with coefficients
$D_x b,D_x\sigma_i$ along $X$ and initial value $I_d$.
Its inverse solves the equation with drift acting on the right by
$\sum_{i=1}^{d_{\mathrm W}}(D_x\sigma_i)^2-D_x b$ and diffusion matrices $-D_x\sigma_i$
on the right. This follows by the product rule. Both suprema have
bounded moments of every finite order by the martingale maximal
inequality and Gronwall's inequality. For $r=1$, uniform convergence of
$\sigma$ gives $(\sigma\sigma^{\mathsf T})\ge(\kappa_\ell/2)I_d$. Hence
$C\ge(\kappa_\ell/2)h(\sup_{l\in[u,u+h]}\|\mathsf J_l\|_{\mathrm{op}})^{-2}I_d$.

Suppose $r\ge2$. In $v_w$, derivatives of $\sigma$ and $b$ have weights
at most $|w|_*-1$ and $|w|_*-2$, respectively, when a time derivative has
weight two. Indeed adjoining a noise differentiates once in space.
Adjoining zero differentiates once in time or in space and introduces
at most two spatial derivatives of $\sigma$ and one of $b$ in the new
coefficients. Through weight $m_f-1$ each derivative of $f$ is uniformly
Lipschitz in space by the bounds at the next order, using weak derivatives
at the top pure spatial order. Convolution therefore preserves
\eqref{hyp397:brackets} with $\kappa_\ell/2$ for all small $\eta$.
The $v_w$ through weight $r$ are uniformly Lipschitz in space and
$1/4$-H\"older in time. Those of weight $r+1$ are uniformly bounded.

Define the positive matrix $Q$ and the vector processes $Z_w$ by
\[
 Q=\left(\sum_{|w|_*\le r}h^{|w|_*}v_w(u,x)v_w(u,x)^\top\right)^{-1/2},
 \qquad Z_w(s)=h^{|w|_*/2}Q\mathsf J_{u+hs}^{-1}
 v_w(u+hs,X_{u+hs}),\quad 0\le s\le1.
\]
Then $\|Q\|_{\mathrm{op}}\le(2/\kappa_\ell)^{1/2}h^{-r/2}$ and
$\sum_{|w|_*\le r}Z_w(0)Z_w(0)^\top=I_d$.
For $|w|_*\le r-1$, with $\widetilde W_s=h^{-1/2}(W_{u+hs}-W_u)$,
\begin{equation}\label{hyp397:z}
 dZ_w=\sum_{j=1}^{d_{\mathrm W}} Z_{jw}\,d\widetilde W^j+
 \left(Z_{0w}+\tfrac12\sum_{j=1}^{d_{\mathrm W}}Z_{jjw}\right)ds .
\end{equation}
Indeed the diffusion part in the product rule before rescaling is
$\mathsf J^{-1}((D_xv_w)\sigma_j-(D_x\sigma_j)v_w)$.
The drift is $\mathsf J^{-1}$ times
$\mathfrak L v_w-(D_x b)v_w+\sum_{j=1}^{d_{\mathrm W}}(D_x\sigma_j)
((D_x\sigma_j)v_w-(D_xv_w)\sigma_j)$, which expands into the displayed
brackets. Only derivatives through weight $r+1$ in the words occur.

At weight $r+1$ the supremum of $|Z_w|$ has bounded moments of all
orders. At weight $r$ the same holds for the $1/4$-H\"older norm.
Indeed increments of $X$ and $\mathsf J^{-1}$ have $L^q$ norm bounded
by a constant times the square root of the time increment. On the
dyadic mesh of width $2^{-n}$ the $L^q$ norm of the largest adjacent
increment is thus at most $C_q2^{-n(1/2-1/q)}$. Summing after multiplication
by $2^{n/4}$ gives the assertion for $q>4$ by dyadic approximation,
using separately the time regularity of $v_w$. Descending in
\eqref{hyp397:z} gives the same H\"older bounds at all lower weights.

We give the small probability estimate explicitly. Fix a unit vector $\xi$
and write $Y=\xi^\top Z_w$, $dY=H\,d\widetilde W+F\,ds$ whenever
\eqref{hyp397:z} applies. For $0<e<1$ discard an event of probability
at most $C_m e^m$ for any prescribed $m>0$ so that all the preceding
norms are bounded by $e^{-1/256}$. Constants depending on the number of
words are immaterial. On any interval of length $e^{1/16}$ containing
the point in question, the difference between a value and its average
is bounded by $C e^{1/64-1/256}$ for a field with this H\"older bound.
Thus $\int_0^1|Y|^2 ds\le e$ implies $\sup_{0\le s\le1}|Y(s)|\le C e^{1/128}$.
If $\sup_{0\le s\le1}|Y(s)|\le e$, It\^o's formula for $Y^2$ gives
$\int_0^1 |H|^2 ds\le C e^{1/2}$ outside a further event of the same
probability order. In fact the martingale $2\int_{0}^{\cdot} YH\,d\widetilde W$,
stopped when $|Y|>2e$ or $|H|>C' e^{-1/256}$, has maximal $L^q$ norm
at most $C_q e^{1-1/256}$, and $2\int_0^1 |YF|\,ds\le C e^{1-1/256}$.
Stop $\int_{0}^{\cdot} H\,d\widetilde W$ when its quadratic variation reaches
$2C e^{1/2}$. Its maximal $L^q$ norm is then at most $C_q e^{1/4}$.
Consequently $\sup_{s\le1}|\int_0^s F\,dl|\le 3e^{1/8}$ except on a
further event of the indicated order. Averaging on the same intervals
now bounds $\sup_{0\le s\le1}|H(s)|$ by $C e^{1/128}$ and, for $|w|_*\le r-2$, also
$\sup_{0\le s\le1}|F(s)|$ by $C e^{1/128}$. Here the average of $F$ is bounded by
$6e^{1/8-1/16}$.

If $\xi^\top QCQ\xi\le e$, each noise word of length one has
$\int_0^1|\xi^\top Z_j|^2 ds\le e$. Apply these implications successively
with smaller positive powers of $e$ in place of $e$. They first control
all noise extensions. When two more units of weight are available,
applying the noise estimate twice controls $\xi^\top Z_{jjw}$, so the
drift estimate also controls $\xi^\top Z_{0w}$. There are finitely many
steps. At each step the exceptional probability is $O(e^m)$ for arbitrary
$m$ by increasing the moment order. All projections at zero would tend
to zero, contrary to the identity for their squares. This proves the
small probability bound for fixed $\xi$ uniformly in $\xi$. The norm of
$QCQ$ has moments of every order by the bounds for the single letters.
On $\{\|QCQ\|_{\mathrm{op}}\le e^{-1}\}$ a net of mesh $e^2$ on the unit
sphere costs at most $C e^{-2d}$ points and changes each quadratic form
by at most $2e$. Hence the least eigenvalue has the same lower tail
bound of arbitrary order. Integrating the tail and using
$C^{-1}=Q(QCQ)^{-1}Q$ proves \eqref{hyp397:inv}.
\end{proof}

\begin{qlem}[Derivatives at the two ends of a free transition]\label{hyp397:ends}
Take $s<t$ in $B_\ell$, set $\Delta=1\wedge(t-s)$ and choose
$0<\delta_s,\delta_t\le\Delta/3$. Suppose $p(l)\ge a$ on
$[s,s+\delta_s]$ and $p(l)\ge b_*$ on $[t-\delta_t,t]$, where
$a,b_*$ are nonnegative integers. The free transition has a density
$\pfree(s,x;t,y)$. For $|\alpha|\le a+1$, $|\beta|\le b_*+1$ and each
cube $Q$ of fixed side $0<L\le1$,
\begin{equation}\label{hyp397:box}
 \|D_x^\alpha D_y^\beta\pfree(s,x;t,\cdot)\|_{L^2(Q,dy)}
 \le C(\delta_s\delta_t)^{-M}
 \exp\{-c\,\operatorname{dist}(x,Q)^2/\Delta\}.
\end{equation}
Derivatives are weak. The estimate holds for almost every $x$, and
for every $x$ when $\alpha=0$. The constants $C,M,c>0$ are independent
of the times, widths and location of the cube.
\end{qlem}

\begin{proof}
First work with the spatial smoothing in Semi-general
Lemma~\ref{hyp397:cov}. On a subinterval $[u,u+h]$ as there, suppose
that the spatial derivatives of both coefficients through order $N+1$
are bounded uniformly in the smoothing, $N\ge1$. Put $Z=X_{u+h}$ and
$\mathcal H=L^2([u,u+h],dl;\mathbb R^{d_{\mathrm W}})$.
Work on the Wiener space of the increments on this interval.
Use $D$ for the Wiener derivative. On a smooth function of finitely many
deterministic Wiener integrals this is the sum of the partial derivatives
times the corresponding integrands. Gaussian integration by parts
against cylindrical tests times deterministic elements of $\mathcal H$
gives closability in $L^q$ for $1<q<\infty$, since those tests are dense
in the dual space. We use its closure and the analogous iterated
derivatives. Denote the sum of the $L^q$ norms through order $j$, in
the respective Hilbert tensor powers, by $\|\cdot\|_{j,q}$.

For clarity, the differentiation bounds used below follow from the
integral equation. Differentiation of an adapted Wiener integral adds
the integrand at the differentiation time to the integral of its
derivative after that time. This holds first for adapted step processes
by the product rule, then by the martingale inequality and closure.
In particular $D_l Z=\mathsf J_{u+h}L_l^\circ$. All mixed starting point
and Wiener derivatives of $X$ of total order $1$ through $N+1$ have
uniform moments of every finite order. To see this, index the derivatives
by labeled slots. For a coefficient $f$ its derivative in the slots
of a set $D'$ is the sum over partitions $\pi'$ of $D'$ of
\[
  D_x^{|\pi'|}f(l,X_l)
       [\,X_l^{(B)}:B\in\pi'\,],
\]
where $X_l^{(B)}$ denotes the variation in the slots of $B$.
The one-block term is linear in the new variation. Each Wiener slot
also gives a value of the differentiated noise coefficient at its
time with that slot deleted. All these latter terms have smaller order.
For fixed differentiation times the maximal $q$-th moment after their
maximum is bounded by a constant plus a constant times its time integral,
by H\"older's inequality for the lower variations and the martingale
maximal inequality for $q\ge2$. Before the last differentiation time the
variation is zero. Gronwall's inequality and integration over the time
slots give the claimed bounds. This argument applies first to Picard
iterates, with the preceding iterate inside the integral. Iterating the
integral bound gives the exponential series uniformly in the iterate.
Weak compactness for $1<q<\infty$ and closure identify the derivatives
of the limit. The differentiated equations follow by induction, since
the lower variations converge in every finite moment by the same
integral inequality applied to differences, with dominated convergence
for the coefficients. Ordinary initial variations follow also by spatial
difference quotients.

Write $B=C^{-1}\mathsf J_{u+h}^{-1}$, $L^j_l=(L_l^\circ)^\top e_j$ and
$M_j=\int_u^{u+h}(L^j_l)^\top dW_l$, where $e_j$ is coordinate vector $j$
of $\mathbb R^d$. For $f\in C_c^\infty(\mathbb R^d;\mathbb R)$ and smooth cylindrical $F$ we have
\begin{align}
 \E[F(\partial_i f)(Z)]&=\E[f(Z)\mathcal T_i F],\notag\\
 \mathcal T_i F&=\sum_{j=1}^d
  \{F B_{ji} M_j-\langle D(F B_{ji}),L^j\rangle_{\mathcal H}\}.
 \label{hyp397:transpose}
\end{align}
Indeed $\int_u^{u+h}(D_l Z)(L_l^\circ)^\top B\,dl=I_d$.
Pair $D(f(Z))$ with the columns and use
$\E\langle DG,L^j\rangle_{\mathcal H}=\E[G M_j]$ on $G=f(Z)F B_{ji}$.
This last identity follows by Gaussian integration by parts on adapted
steps and then by approximation. Through order $N$, the Wiener
derivatives of $\mathsf J^{\pm1},L^\circ,M_j$ have bounded moments by
the preceding estimates and differentiation of the inverse.
Those of $C^{-1}$ cost at most a fixed power of $h^{-1}$ by
\eqref{hyp397:inv} and $D(C^{-1})=-C^{-1}(DC)C^{-1}$, justified first
with $C+\lambda I_d$ and then by dominated convergence as $\lambda\downarrow0$.
Thus for $1\le j\le N$ and $q\ge2$ the product rule yields
\[
 \|\mathcal T_i F\|_{j-1,q}\le C_q h^{-M_q}\|F\|_{j,2q}.
\]

By cylindrical approximation this bound and \eqref{hyp397:transpose}
extend to $F$ with finite right-hand norm.

Already $N=1$ gives a bounded density. For the density $p_\lambda$ of
$Z$ convolved with a centered Gaussian of covariance $\lambda I_d$,
\eqref{hyp397:transpose} and Jensen's inequality with the normalized
Gaussian weights give, for $q>d$ and $q\ge2$,
\[
 \int_{\mathbb R^d}|\nabla p_\lambda^{1/q}|^q\,dy
 \le C_q\sum_{i=1}^d\E|\mathcal T_i 1|^q.
\]
On a unit cube the difference of a smooth function $f$ from its average at
any point is bounded by $\sqrt d\,\|\nabla f\|_{L^q}
\int_0^1 z^{-d/q}\,dz$, by integrating along segments from that point
and changing variables. Apply this to $p_\lambda^{1/q}$, whose $L^q$
norm is one. Passing to the limit gives a density bounded by $C h^{-M}$.
Conditioning at $t-\Delta$ gives the bound $C\Delta^{-M}$ for the whole
transition.

Use $N=a+1$ on the first short interval. In the chain rule for
$m_0=|\alpha|>0$ initial derivatives, a term with $j$ derivatives on
the continuation has variation factors of orders at most $m_0-j+1$.
The $j$ transfers by \eqref{hyp397:transpose} therefore require total
order at most $m_0+1$. On the last interval use $N=b_*+1$ and transfer
$|\beta|$ derivatives starting from the weight one with the starting
point fixed. An order zero transfer means weight one.
The intervening transition is left unchanged. By conditioning at the
start of the last interval, each product of the two weights has fourth
moment norm bounded by $C(\delta_s\delta_t)^{-M}$. For a test $f$
supported in $Q$, under the law $P_{s,x}$ from $(s,x)$, its pairing with each resulting term is bounded by
this norm times
\[
  P_{s,x}(X_t\in Q)^{1/4}\,(\E|f(X_t)|^2)^{1/2}.
\]
The density bound controls the second factor by
$C\Delta^{-M}\|f\|_{L^2(Q)}$. Bounded drift and the exponential
martingale inequality applied to each coordinate give the Gaussian
bound in \eqref{hyp397:box} for the first, enlarging constants for
$t-s>1$. All constants are uniform in the smoothing. Finally put
the derivatives back on tests at both ends. Uniform Lipschitz bounds
and convergence of the coefficients give convergence of the solutions
in mean square by Gronwall's inequality. Duality on $Q$, using a
countable dense family of tests and localization in $x$, gives
\eqref{hyp397:box}. With no initial derivative the argument applies
at every fixed starting point.
\end{proof}

\begin{notation}[Local energy]\label{hyp397:norm}
On a partition interval $B_\ell$ of Assumption~\ref{hyp397:ass}, take
$B=[u,v]\subseteq B_\ell$, $u<v$, and $\gamma\in\mathbb R$.
Use $E_\gamma$ and $w_\gamma$ of Notation~\ref{dir397:weighted}. Write $\langle\cdot,\cdot\rangle_\gamma$
for its pairing and $D_l=\sigma(l,\cdot)^\top\nabla_x$.
Take spatial derivatives weakly. Put
\[
 \|Y\|_{2,B}^2=\int_u^v\|Y(l)\|_\gamma^2\,dl,\qquad
 \|Y\|_{\mathcal E(B)}
 =\sup_{l\in B}\|Y(l)\|_\gamma+
  \left(\int_u^v\|D_lY(l)\|_\gamma^2\,dl\right)^{1/2}.
\]
For a source $F$ choose measurable nonnegative bounds $a_F,b_F$
such that for almost all $l$ and all $z\in C_c^\infty(\mathbb R^d;\mathbb R)$,
\begin{equation}\label{hyp397:source}
 \begin{split}
 |\langle z,F(l)\rangle_\gamma|&\le
 a_F(l)\|D_l z\|_\gamma+b_F(l)\|z\|_\gamma,\\
 N_B(F)&=\left(\int_u^v a_F(l)^2\,dl\right)^{1/2}
              +\int_u^v b_F(l)\,dl .
 \end{split}
\end{equation}
No minimization is intended. A local bound in an open part of
$B\times\mathbb R^d$ means the bound after multiplication by a smooth
cutoff with bounded derivatives supported a positive distance from the
relative complement. Such cutoffs need not have bounded support.
\end{notation}

\begin{qlem}[An energy inequality]\label{hyp397:energy}
Under Assumption~\ref{hyp397:ass}, use Notation~\ref{hyp397:norm}.
Let $B_0:B\times\mathbb R^d\to[0,\infty)$ be bounded and measurable. If
$(\mathfrak L-B_0)Y=F$ in distributions with $N_B(F)<\infty$ in
\eqref{hyp397:source}, $Y$ has finite energy and its pairings with smooth compactly supported tests are continuous
in time, then $Y$ has a continuous $E_\gamma$ version and
\begin{equation}\label{hyp397:en}
 \|Y\|_{\mathcal E(B)}\le C\{\|Y(v)\|_\gamma+N_B(F)\}.
\end{equation}
The constant is independent of the bound on $B_0$.
On the band of \eqref{hyp397:form}, for nonempty $I\in\mathcal I$,
one can choose the source bounds in \eqref{hyp397:source} so that
$N_B(C_I Y)\le C\|Y\|_{\mathcal E(B)}$ locally.
\end{qlem}
\begin{proof}
Multiplication by $w_\gamma^{1/2}$ reduces the spatial operator to
$\frac12\sum_{i=1}^{d_{\mathrm W}} V_i^2$ plus a first order term with bounded Lipschitz
coefficients and a bounded zeroth order term. Indeed $D_x b$ and
$D_x^2 (\sigma\sigma^{\mathsf T})$ are bounded, as are the first two derivatives of $\log w_\gamma$.
The change of weight in \eqref{hyp397:source} adds at most a multiple
of $a_F$ to $b_F$. In unweighted space, pairing the equation with the
solution and integrating backwards bounds the squared norm at $l$
plus a fixed positive multiple of the integrated squared $D_l$ norm by
\[
 C\left(\|Y(v)\|_\gamma^2+
 \int_l^v\|Y(z)\|_\gamma^2\,dz+\int_l^v a_F(z)^2\,dz+
 \sup_{l\le z\le v}\|Y(z)\|_\gamma\int_l^v b_F(z)\,dz\right).
\]
Here the term from $B_0$ has favorable sign. The divergences of the
fields are bounded, and the products with $D_lY$ are absorbed by
Young's inequality. Taking the supremum on $[l,v]$, absorbing a small
multiple of its square and applying Gronwall's inequality gives
\eqref{hyp397:en}.

To justify the pairing, integrate \eqref{hyp397:source} in time.
The functional on $(b_F z,a_F D_l z)$ is bounded by the sum of the two
$L^1$ norms in time with values in the spatial $L^2$ spaces. Extend by
Hahn--Banach. Duality writes the source as the sum of a term integrable
in time and $D_l^*$ applied to a term square integrable in time.
For a spatial mollifier $J_\delta$ and a bounded Lipschitz vector field
$V$, $[J_\delta,V]$ is uniformly bounded on $L^2$ and tends strongly
to zero. Indeed its kernel consists of a derivative of the mollifier
times a coefficient difference and the mollifier times the divergence.
The first bound follows by integration, and convergence follows on
smooth tests and then by density. For the squares use
\[
 [J_\delta,V_i^2]=[J_\delta,V_i]V_i+V_i[J_\delta,V_i].
\]
The errors tend to zero in space-time $L^2$, either directly or inside
the adjoint, since $V_i^*=-V_i-\operatorname{div}_x\sigma_i$.
The commutator with a fixed bounded multiplier tends to zero by strong
convergence. Thus the spatially smoothed equation admits the integrated
pairing above. Applying it to differences of two smoothings gives
convergence in the continuous $L^2$ norm as well, with terminal value
identified by the assumed weak continuity.

For the local assertion insert an input cutoff equal to one on a
neighborhood of the test cutoff. Use a smooth partition of unity on unit cubes
with uniformly bounded derivatives and finite overlap on doubled cubes.
On each cube apply \eqref{hyp397:form} with the entire weight on the test. It and its first
derivatives are bounded by a constant times its central value.
Cauchy--Schwarz in the cube index now gives a bound by
\[
 C\{\|D_lz\|_\gamma+(1+b_I(l))\|z\|_\gamma\}
   (\|Y(l)\|_\gamma+\|D_lY(l)\|_\gamma).
\]
Cauchy--Schwarz in time gives the assertion. The first order mollifier
commutator just proved, together with truncation at spatial infinity,
extends the form from smooth inputs to the indicated energy space.
\end{proof}

\begin{qlem}[Directional derivatives in the band]\label{hyp397:local}
Under Assumption~\ref{hyp397:ass}, use Notation~\ref{hyp397:norm}.
Let $O$ be relatively open in $B\times\mathbb R^d$ and contained in
$\{(l,x):l\in B,\ x\in U_l\}$. Let $c_0:B\to[0,\infty)$ be bounded and measurable.
Suppose that $Y$ has locally finite energy, is locally continuous in
$E_\gamma$, and satisfies
\[
  (\mathfrak L-c_0)Y=0\ \text{in }O,\qquad Y(v,\cdot)=0\
       \text{on the terminal section of }O .
\]
For $D\in\mathcal I$, the local energy of $H_DY$ is bounded by a
constant times the space-time norm $\|\cdot\|_{2,B}$ of $Y$ on a
slightly larger part of $O$, with a positive margin between the two.
The constant is independent of $c_0$.

For the expectation $u$ defining \eqref{dir397:kernel} on $B$ with
smooth compactly supported terminal input, each $H_D R_Iu$,
$D,I\in\mathcal I$, has locally finite energy in the boundary band
at fixed $\epsilon>0$. The bound here may depend on $\epsilon$ and the
input but is uniform over small displacements.
\end{qlem}

\begin{proof}
\textit{Flows.}
Write $T_i^z f(l,x)=f(l,\phi_i^z(l,x))$ and
$\Delta_i^z=(T_i^z-1)/z$ for $z\ne0$.
On smaller parts of the band both $T_i^z$ and its weighted spatial
adjoint are bounded in $\|f\|_\gamma+\|D_l f\|_\gamma$ uniformly
for small $|z|$. To prove this, twice the second order matrix of $C_i$ is
\[
 P_i=(D_x h_i)(\sigma\sigma^{\mathsf T})+(\sigma\sigma^{\mathsf T})(D_x h_i)^\top-H_i (\sigma\sigma^{\mathsf T}) .
\]
Use $\psi(x)\cos(n\xi\cdot x)$ and $\psi(x)\sin(n\xi\cdot x)$
successively as both arguments of \eqref{hyp397:form} with
$\psi\in C_c^\infty(U_l;\mathbb R)$. Add, divide by $n^2$ and let
$n\to\infty$. Localization gives $|\xi^\top P_i\xi|\le C\xi^\top (\sigma\sigma^{\mathsf T})\xi$.
The coefficients are continuous in space, so this holds throughout
$U_l$ for almost every $l$. With $J_z=D_x\phi_i^z(l,x)$,
\[
 \frac{d}{dz}\{J_z^{-1}(\sigma\sigma^{\mathsf T})(l,\phi_i^z(l,x))J_z^{-\top}\}
 =-J_z^{-1}P_i(l,\phi_i^z(l,x))J_z^{-\top}.
\]
Integration on quadratic forms gives two-sided comparison with $(\sigma\sigma^{\mathsf T})(l,x)$.
Change variables. The Jacobian and weight ratio for the adjoint have
bounded first derivatives. This proves both bounds. Approximation by
smooth functions gives strong convergence to the identity in the
integrated spatial norm for both maps.

For $P=\mathfrak L$ or $P=C_D$ with $Di\in\mathcal I$,
\begin{equation}\label{hyp397:flow}
 [P,\Delta_i^z]Y
 =\int_0^1 T_i^{(1-\theta)z}[P,H_i]T_i^{\theta z}Y\,d\theta .
\end{equation}
Differentiate $T_i^{(1-\theta)z}P T_i^{\theta z}$ with respect to
$\theta$. In the time term only a spatial first derivative remains.
For $C_D$ the required order is $|D|+1\le p(l)+1$ when all the
letters are active. Otherwise the new commutator vanishes almost
everywhere by Semi-general Lemma~\ref{dir397:zeros}.
Thus the identity holds on smooth inputs. The form estimate, the
preceding flow bounds and approximation give it on local energy
inputs with a uniform bound in \eqref{hyp397:source}. The time derivative
is interpreted in the integrated equation, by moving the flow onto
the test function. In particular no derivative of $Y$ in time is needed
on the right.

\textit{One additional direction.}
At order zero apply \eqref{hyp397:en} to a cutoff times $Y$, transferring
the derivative of $Y$ in the cross term once onto the test as below.
Suppose that the assertion is known through length $|D|$ and that
$Di\in\mathcal I$. Put $Z=H_DY$, $U=\Delta_i^z Z$. For fixed $z\ne0$
this has locally finite energy. The commutator identity at the preceding
order is
\[
 [\mathfrak L,H_D]Y=
 \sum_{\varnothing\ne L\subseteq D}(-1)^{|L|-1}C_L H_{D\setminus L}Y ,
\]
where subsets are selected by position. Indeed use
$H_i C_L=C_L H_i-C_{Li}$ at each new step. To justify induction
weakly, apply $\Delta_i^z$ to the equation for $Z$.
Use \eqref{hyp397:flow} and
\[
 \Delta_i^z H_{D\setminus L}Y=
 \int_0^1 T_i^{\theta z}H_{(D\setminus L)i}Y\,d\theta
 \qquad (L\ne\varnothing).
\]
All inputs in the source $F$ of $(\mathfrak L-c_0)U=F$ now have
order at most $|D|$. Hence the local source bound is uniform in $z$.
The limit below proves the identity at the new order.

Take two nested regions $O_1,O_2$ between the fixed inner and outer
regions, separated by $0<\lambda\le1$. Choose a cutoff $\psi$ equal
to one on $O_1$ and supported in $O_2$ with first derivatives bounded by
$C\lambda^{-1}$ and second derivatives by $C\lambda^{-2}$.
For instance extend by the endpoint sections in time and convolve
the indicator of a $\lambda/2$ neighborhood of $O_1$ at radius
$\lambda/4$. Write $V=\psi U$. Then
\[
 (\mathfrak L-c_0)V=F_*=
 \psi F+(\mathfrak L\psi)U+(D_l\psi)\cdot D_l U,\qquad
 N_B(F_*)\le C\lambda^{-2}(K+\|\mathbf1_{O_2}U\|_{2,B}),
\]
where $K$ is the sum of the preceding energies on a fixed wider region.
In the last term integration by parts puts $D_l$ on the test or the
coefficients. The divergence and logarithmic weight derivatives are bounded.

\textit{Short intervals.}
For $0<h<1$, $u\le l<v$, put $l'=(l+h)\wedge v$.
Let $P_0$ denote the free transition operator. Subtract the free
solution with the same terminal value on $[l,l']$ and apply
\eqref{hyp397:en} to obtain
\[
 \left\|V(l)-\exp\left(-\int_l^{l'}c_0(z')\,dz'\right)
        P_0(l,l')V(l')\right\|_\gamma\le C N_{[l,l']}(F_*).
\]
For smooth terminal data the free equation follows by the Markov
property and It\^o's formula for spatially smoothed coefficients,
then by convergence of the diffusion and its first variation in the
weak equation. To see the time derivative for measurable coefficients,
freeze the terminal test of each small transition at the right end
of a partition and apply It\^o's formula on that interval. For smooth
spatial coefficients the resulting backward solution and its first two
spatial derivatives are continuous in the initial time by the variation
equations. Summation and dominated convergence give the integrated
backward equation. Passage to general $E_\gamma$ terminal data follows
by \eqref{hyp397:en} and density.

If $l'=v$, the terminal term vanishes. Otherwise use
$U(l')=\int_0^1 T_i^{\theta z}H_i Z(l')\,d\theta$.
Change variables in the terminal integral and transfer one spatial
derivative onto the density, field, cutoff and Jacobian.
Use Semi-general Lemma~\ref{hyp397:ends}, \eqref{hyp397:box},
with $a=b_*=0$ and both widths $h/3$. This gives
\[
 \|P_0(l,l+h)V(l+h)\|_\gamma\le C\lambda^{-1}h^{-M_1}K
\]
for some $M_1>0$. One may first smooth $Z$ and pass in $L^2$ using
the same terminal derivative estimate. Here and below the summation
of \eqref{hyp397:box} is as follows. On equal cubes indexed by
$j,j'\in\mathbb Z^d$, the ratio of the square roots of the weights is
bounded by $C(1+|j-j'|)^{|\gamma|}$. Bounded displacements merely
increase the fixed number of neighboring cubes. Apply Cauchy--Schwarz
on the terminal cube and integrate over the initial cube. The resulting
matrix, after removal of the width factor, is bounded by convolution
with a summable sequence $C(1+|j-j'|)^{|\gamma|}e^{-c'|j-j'|^2}$.
The triangle inequality in $\ell^2$ gives the bound.

The $L^2(dl)$ norm of $N_{[l,l']}(F_*)$ is at most $\sqrt h\,N_B(F_*)$
by Fubini for the first term and convolution with the indicator of an
interval of length $h$ for the second. Thus
\[
 \|\mathbf1_{O_1}U\|_{2,B}
 \le C\lambda^{-2}h^{-M_1}K+
       C\lambda^{-2}\sqrt h\,\|\mathbf1_{O_2}U\|_{2,B}.
\]
Use gaps $\lambda_j=\lambda_0 2^{-j}$ for $j\ge0$, with total width
small enough to leave a fixed margin for all flows. Choose
$h=\eta\lambda_j^4$ and $C\sqrt\eta<2^{-(3+4M_1)}$.
The series converges since the first coefficient grows only as
$2^{(2+4M_1)j}$. For each fixed $z\ne0$ the remainder tends to zero by
the finite local norm of $U$. A further use of \eqref{hyp397:en} on a
smaller region gives the uniform energy bound. As $z\to0$, the
distributional limit is $H_i Z$, with the same bound by weak compactness.
At every time the pairing converges by spatial transposition on $Z$.
The limit equation follows from \eqref{hyp397:flow} by strong convergence
of the flows on inputs and tests. Applying the smoothing argument of
Semi-general Lemma~\ref{hyp397:energy} after localization gives the
continuous version. This completes the induction.

\textit{Fixed killing rate.}
In the expectation defining $u$, the derivatives $R_I$ fall only on
the killing rate and terminal function. For fixed width their spatial
derivatives are bounded. Differentiating in the initial point once gives
finite energy for each $R_Iu$ by the first variation bound. For arbitrary
$\gamma$, integrability at infinity follows from compact terminal support,
bounded displacement and the Gaussian tail estimate in the proof of
\eqref{hyp397:box}. The weak equation follows by spatial approximation
as for the free solution, adding the bounded multiplication term by
the integral formula for the exponential. The first variations converge
because the first derivatives of the coefficients converge uniformly.
Differentiate this equation in the displacements. Order the induction
first by $|I|$, then by $|D|$. Take $c_0=0$ and include the killing terms
in the source. Lower displacement orders are already controlled, as are
the terms where spatial derivatives fall on the killing rate. The only
term of the current order adds at most
$C_\epsilon\|\mathbf1_{O_2}U\|_{2,B}$ to the preceding source bound.
The terminal difference quotients are bounded by the corresponding
derivatives of the smooth terminal input. If $l'=v$ use
\eqref{hyp397:en} on the free term with that bound.
The same iteration, now with constants allowed to depend on the width
and input, proves the last assertion.
\end{proof}

\begin{qlem}[The conjugated transition in a partition interval]\label{hyp397:operator}
Take $s<t$ in $B_\ell$. Choose $0<\tau_s,\tau_t\le 1\wedge(t-s)$
such that $p(l)\ge p(s)$ for $s\le l\le s+\tau_s$ and
$p(l)\ge p(t)$ for $t-\tau_t\le l\le t$.
For $I\in\mathcal I$, $\gamma\in\mathbb R$, the weak derivative satisfies
\begin{equation}\label{hyp397:op}
 \|(R_I K^\Phi(s,t))g\|_\gamma
 \le C\{1+(\tau_s\tau_t(1\wedge(t-s)))^{-M}\}\|g\|_\gamma .
\end{equation}
Here $C,M>0$ are independent of the endpoints, the small displacement,
the sufficiently small killing width and the onset $a$ in \eqref{dir397:kill}.
\end{qlem}

\begin{proof}
Such widths exist. For each active field fix a point where it is
nonzero at the endpoint and use continuity. At an endpoint with no
active field the corresponding inequality is automatic.

For $g\in C_c^\infty(\mathbb R^d;\mathbb R)$ and $s\le l\le t$, put
\begin{align*}
 B_\Phi(l,x)&=\mathbf1_{[a,T]}(l)V_\epsilon(l,\Phi_l(x)),\\
 u(l,x)&=\E_{l,x}\left[
 \exp\left(-\int_l^t B_\Phi(z,X_z)\,dz\right)g(\Phi_t(X_t))\right],\\
 W_\varnothing&=u,\qquad W_{Ii}=(R_i-H_i)W_I .
\end{align*}
The $W_I$ here are functions of $(l,x)$ and $\Phi$.
By Semi-general Lemma~\ref{hyp397:local} they have locally finite
energy in the boundary band at fixed width. Since $R_iB_\Phi=H_iB_\Phi$,
\begin{equation}\label{hyp397:W}
 (\mathfrak L-B_\Phi)W_I
 =-\sum_{\varnothing\ne D\subseteq I}C_D W_{I\setminus D},
 \qquad W_I(t,\cdot)=0\quad(I\ne\varnothing)
\end{equation}
there. In fact $[\mathfrak L-B_\Phi,R_i-H_i]=-C_i$ and
$(R_i-H_i)C_D=C_D(R_i-H_i)+C_{Di}$. The terminal identity follows
from $R_iT_{\Phi,t}g=H_iT_{\Phi,t}g$.
The spatial commutations follow by the limit in \eqref{hyp397:flow}.
The displacement difference quotients of $H_D R_Lu$ are distributionally
averages of $H_D R_{Li}u$ along the flow. Their uniform local energy
bounds at fixed width permit passage through $C_D$ by weak convergence
and \eqref{hyp397:form} whenever the words used are admissible.
Also $R_i$ commutes with every $H_j$, so
\begin{equation}\label{hyp397:expand}
 W_I-R_Iu=\sum_{\varnothing\ne D\subseteq I}
             (-1)^{|D|}H_D R_{I\setminus D}u .
\end{equation}
All displacement orders on the right are strictly smaller than $|I|$.

\textit{Comparison away from the boundary.}
Write $r_0(l,x)=\operatorname{dist}((l,x),\partial_S\mathcal D_G)$.
If the boundary is empty, \eqref{hyp397:box} with the indicated
endpoint widths truncated at $(1\wedge(t-s))/3$ gives
\eqref{hyp397:op} directly by transferring the terminal derivatives
and differentiating the initial argument. Otherwise choose $16R<\rho$,
$R>0$, $\epsilon<R/10$ and $\sup_{(l,x)\in[0,T]\times\mathbb R^d}|\Phi_l(x)-x|<R/4$.
Use the signs $+$ and $-$ for the interior and the exterior, respectively.
On the two parts of $\{r_0>R\}$ the rates are
$c_+(l)=0$ and $c_-(l)=\epsilon^{-4}\mathbf1_{[a,T]}(l)$.
Split the terminal input by a smooth cutoff, using $g$ for each summand.
\begin{enumerate}
\item If $\operatorname{supp}g\subseteq\{r_0(t,\cdot)\le6R\}$, take
$8R<r_0<12R$ as the intermediate band and set $f_\pm=0$.
\item If $\operatorname{supp}g\subseteq\{r_0(t,\cdot)\ge5R\}$, take
$2R<r_0<4R$ as the intermediate band. Write $g_\pm$ for the restriction
to each side extended by zero and set
\[
 f_\pm(l,\cdot)=
 \exp\left(-\int_l^t c_\pm(z)\,dz\right)P_0(l,t)T_{\Phi,t}g_\pm .
\]
\end{enumerate}
The cutoffs can be made by smoothing distance sublevel indicators
within the stated gaps. On each side, in and beyond the intermediate
band away from the boundary,
$U_I=R_I(u-f_\pm)$ solves $(\mathfrak L-c_\pm)U_I=0$ with terminal
value zero. In the intermediate band $R_Iu$ itself solves this equation
with terminal value zero.

For $R_I f_\pm$, all terminal derivatives vanish if a letter is inactive
at $t$. Otherwise their order is at most $p(t)+1$.
Apply \eqref{hyp397:box} on $[l,t]$ with initial order parameter zero,
terminal order parameter $p(t)$, and widths $\Delta/3$ and
$\tau_t\wedge(\Delta/3)$, $\Delta=1\wedge(t-l)$. Indeed
for $I=(i_1,\ldots,i_q)$, $q\ge1$, and a smooth function $g$,
\begin{equation}\label{hyp399:order}
 R_I T_{\Phi,t}g=H_{i_1}\cdots H_{i_q}T_{\Phi,t}g .
\end{equation}
To see the order, use $R_i T_{\Phi,t}g=H_i T_{\Phi,t}g$.
Each subsequent $R_j$ commutes with the preceding spatial operators.
Thus $R_jR_i T_{\Phi,t}g=H_iH_j T_{\Phi,t}g$ even when the fields do
not commute. In contrast, the spatial terms in \eqref{hyp397:expand}
come from successive left multiplication by $-H_i$.
In \eqref{hyp399:order} the first operator transferred to the density
is $H_{i_1}$, with adjoint $f\mapsto-\operatorname{div}_x(f h_{i_1})$
at time $t$. Each transfer costs at most one spatial derivative.
All coefficients from the fields and their derivatives are bounded. The terminal support after composition and the intermediate
band are separated in space-time by at least $3R/4$ in the second case.
Thus for small time gaps the spatial distance is bounded below.
Choose cubes of diameter less than $R/8$ in the summation used in
Semi-general Lemma~\ref{hyp397:local}. Half the Gaussian exponent
absorbs every negative power of the time gap, leaving a summable bound
from the other half. This gives the space-time bound for $R_I f_\pm$
in the intermediate band and then the local energy bound there by
\eqref{hyp397:en} with cutoffs. In what follows these bounds are
$C\|g\|_\gamma$ times a fixed polynomial in $\tau_t^{-1}$.

\textit{Combining the two derivatives.}
Choose a smooth cutoff $\eta_0$ which is one towards the boundary
and zero beyond the intermediate band. Its transition lies strictly
inside that band, leaving positive margins on both sides. Set
\[
 Y_I=\eta_0 W_I+(1-\eta_0)U_I .
\]
Only define the two terms where needed. We bound the energy of $Y_I$
globally and that of $R_Iu$ locally in the intermediate band by induction
on $|I|$. At order zero \eqref{hyp397:en} applies to $u$ on the whole
space. The equation for $Y_\varnothing$ has only cutoff terms involving
$f_\pm,D_l f_\pm$ as source, and its terminal norm is at most
$C\|g\|_\gamma$. This gives both bounds at order zero.

In the intermediate band \eqref{hyp397:expand} gives
\[
 W_I-U_I=R_I f_\pm+
 \sum_{\varnothing\ne D\subseteq I}(-1)^{|D|}H_D R_{I\setminus D}u .
\]
For positive order the induction hypothesis and Semi-general
Lemma~\ref{hyp397:local} bound its local energy on a slightly smaller
band. Reserve successively smaller positive margins for the finitely
many steps. By \eqref{hyp397:W} the source for
$(\mathfrak L-B_\Phi)Y_I$ is
\[
 -\eta_0\sum_{\varnothing\ne D\subseteq I} C_D W_{I\setminus D}
 +(\mathfrak L\eta_0)(W_I-U_I)
 +(D_l\eta_0)\cdot D_l(W_I-U_I).
\]
The first term satisfies \eqref{hyp397:source} by the local form bound.
Indeed on a neighborhood of the support of $\eta_0$ each lower
$W_L$ is controlled by $Y_L$ and the already bounded difference
$W_L-U_L$ in the intermediate band. The last two terms have the
desired bound by the current difference estimate. Since $Y_I$ has
terminal value zero, \eqref{hyp397:en} gives the claimed global bound.
The identity $R_Iu=Y_I-\eta_0(W_I-U_I)+R_I f_\pm$ in the intermediate
band closes the induction. The resulting estimates control $W_I$ on
the boundary side and $U_I$ on the far side, with an overlap inside
the intermediate band. No lower time width for a field at an intermediate
time was used.

\textit{Initial derivatives.}
On each far side multiply $U_D$ by a cutoff $\xi$ which changes from
zero to one strictly within the intermediate band, finishing before
$\eta_0$ begins to decrease. Extend by zero to the other side.
The product has terminal value zero and source
$F_\xi=(\mathfrak L\xi)U_D+(D_l\xi)\cdot D_l U_D$ under
$\mathfrak L-c_\pm$. Thus
\[
 (\xi U_D)(s)=-\int_s^t
  \exp\left(-\int_s^l c_\pm(z)\,dz\right)P_0(s,l)F_\xi(l)\,dl .
\]
This follows first for smooth sources by the Markov property and then
by space-time $L^2$ approximation and \eqref{hyp397:en}, which also
gives uniqueness. On the far side beyond the transition of $\xi$ by
a fixed positive margin the source is separated in space-time from
the evaluation points. Use \eqref{hyp397:box} with initial width
$\tau_s\wedge((1\wedge(l-s))/3)$ and terminal width $(1\wedge(l-s))/3$.
The same Gaussian summation, followed by Cauchy--Schwarz in $l$,
bounds all initial derivatives through order $p(s)+1$ in $E_\gamma$
there. For $R_D f_\pm(s)$ use the positive gap $t-s$ and both endpoint
widths in \eqref{hyp397:box}. These estimates cover every nonzero
$H$ term in \eqref{hyp397:expand} at $s$. On the remaining region
$W_I(s)$ was controlled in the preceding step.

Finally $R_i(T_{\Phi,s}^{-1}F)=T_{\Phi,s}^{-1}(R_i-H_i)F$ by change
of variables against smooth tests, so
$(R_I K^\Phi(s,t))g=T_{\Phi,s}^{-1}W_I(s)$ weakly. The flow, inverse,
Jacobian and weight ratio give a uniform bound for the change of
variables. All losses in the argument were fixed powers of the inverse
widths and inverse time gap. This proves \eqref{hyp397:op} on smooth
inputs. At each order the resulting bounded bilinear form extends
by density. For a next admissible derivative, integrate the difference
identity along the flow on smooth tests. The scalar pairings on its
right are continuous there by the expectation formula and change of
variables. Uniform approximation of the pairings by density gives the
same integrated identity and continuity for arbitrary tests in $E_\gamma$.
Thus the extensions are the stated weak derivatives.
\end{proof}

\paragraph{Changes of drift on path space.}
\begin{qlem}[Ordered derivatives of a stochastic exponential]\label{path397:exponential}
Let $u_{\mathbf v}$ be a predictable $\mathbb R^{d_{\mathrm W}}$-valued
process with $u_{\mathbf0}=0$. Process the variables $v_1,\ldots,v_k$
in order, either setting each to zero or differentiating it at zero while
leaving later variables free. Assume each resulting process and the
corresponding difference quotients are bounded in norm by deterministic
functions in $L^2(0,T)$ uniformly for small remaining parameters, and
the quotients converge $dt\,dP$-almost everywhere. Write $\theta_B$ for
the resulting derivative at zero using the indices in $B$. The same
ordered derivatives of
\[
 Z_{\mathbf v}(\tau)=\exp\left(\int_0^\tau u_{\mathbf v}(t)\cdot dW_t
                      -\tfrac12\int_0^\tau|u_{\mathbf v}(t)|^2\,dt\right)
\]
exist in every finite $L^p(P)$ of the time supremum, $1\le p<\infty$.
Writing $Z_B$ for the result of these operations, we have
\[
 Z_\varnothing(\tau)=1,\qquad
 Z_B(\tau)=\sum_{\varnothing\ne U\subseteq B}
 \int_0^\tau Z_{B\setminus U}(t)\theta_U(t)\cdot dW_t
 \quad (B\ne\varnothing,\ 0\le\tau\le T).
\]
\end{qlem}
\begin{proof}
For each fixed multiple of $u_{\mathbf v}$ the exponential has mean one
by the deterministic energy bound. Factoring out this exponential for
powers of $Z_{\mathbf v}$ and applying the martingale maximal inequality
gives uniform moments of the supremum of every finite order.
The log of the exponential has the indicated derivatives by dominated
convergence, Cauchy--Schwarz and the maximal inequality for stochastic
integrals. Indeed each difference of products is expanded one factor
at a time. The derivative of the exponential follows from
$e^b-e^a=(b-a)\int_0^1 e^{(1-s)a+sb}\,ds$, bounding the exponential
inside by $e^a+e^b$. Repeated use of this identity and H\"older's
inequality gives convergence in each stated norm. Now differentiate
$Z_{\mathbf v}=1+\int_0^\cdot Z_{\mathbf v} u_{\mathbf v}\cdot dW$ by the
same estimates. At zero the summand with no derivative on $u$ vanishes.
\end{proof}

\begin{qlem}[Transport of a drift difference]\label{path397:transport}
Under Assumptions~\ref{path397:cov} and~\ref{path397:drift}, for a composition
$\phi$ of the flows, $y=\phi_t(x)$ and a vector field $f$, write
\[
 (\phi_* f)(t,y)=D_x\phi_t(x) f(t,x),\qquad
 d_\phi(t,y)=(\mathfrak L\phi)(t,x)-b(t,y).
\]
Then $d_{\phi\circ\psi}=d_\phi+\phi_* d_\psi$ and, almost everywhere in time,
\begin{align}
 \partial_v d_{\phi_i^v}&=(\phi_i^v)_*c_{\{i\}},&
 \partial_v((\phi_j^v)_*c_B)&=(\phi_j^v)_*c_{B\cup\{j\}}
                    \quad(j>\max B).\label{path397:move}
\end{align}
For $\phi=\Phi^{\mathbf v}$ the process
$u_{\mathbf v}(t)=\sigma(t,X_t)^\dagger d_\phi(t,X_t)$ satisfies the hypotheses
of Semi-general Lemma~\ref{path397:exponential} with
$\theta_B(t)=\vartheta_B(t,X_t)$, and $\sigma(t,X_t)u_{\mathbf v}(t)=d_\phi(t,X_t)$.
\end{qlem}
\begin{proof}
The flows are twice continuously differentiable in space and absolutely
continuous in time locally uniformly in space. For the latter assertion
subtract the flow equations at two times and apply Gronwall's inequality
with the local bound on $\dot h_i$. At almost every $t$,
\[
 \partial_v\partial_t\phi_i^v=\dot h_i(t,\phi_i^v)
            +D_x h_i(t,\phi_i^v)\partial_t\phi_i^v,\qquad
 \partial_t\phi_i^0=0 .
\]
Indeed time averages of $\dot h_i$ converge locally uniformly in space at
almost every time. Use Lebesgue points at rational positions and also for
the modulus of continuity on each integer ball at radii $1/n$, $n\ge1$.
A finite net followed by $n\to\infty$ proves the assertion. The equation
follows by applying the same integral inequality to time differences.
These facts justify It\^o's formula for each flow, composition and inverse.
Smooth in time, stop on bounded sets with bounded accumulated drift variation
and quadratic variation, and pass to the limit. Spatial derivatives through
order two converge locally uniformly and time derivatives in the time
$L^1$ norm of the local supremum.

The chain rule and \eqref{path397:iso} give the composition identity.
For $f(t,x)$ in the range of $\sigma(t,x)$ the transported vector lies in
the range at $y$ and
\[
 |\sigma(t,y)^\dagger(\phi_* f)(t,y)|=|\sigma(t,x)^\dagger f(t,x)|.
\]
Indeed $D_x\phi_t(x)\sigma(t,x)$ and $\sigma(t,y)$ have the same row Gram
matrix. Thus the minimum norms of solutions of the corresponding linear
systems agree. For fixed $y$, use $x=\phi_i^{-v}(t,y)$ and differentiate
$d_{\phi_i^v}$ at zero. The only derivative of $b$ needed is
$-\partial_{h_i}b$. The covariance is continuous along the flow by
\eqref{path397:iso} and $D_x^2\phi_i^0=0$. This gives $c_{\{i\}}$.
Differentiating the transported vector at zero gives the second line of
\eqref{path397:c}. The group property proves \eqref{path397:move}.
The zero-set argument of Semi-general Lemma~\ref{dir397:zeros} uses only
the time regularity available here. Outside $E_B$ an inactive letter or
a preceding identically zero vector makes the result zero.

The projection of $d_{\phi_i^v}$ onto the orthogonal complement of the
range at $y$ has derivative zero and initial value zero. The norm identity
and the mean value inequality give
$|u_{\mathbf v}(t)|\le\sum_{i=1}^k|v_i|g_{\{i\}}(t)$ by composition.
After processing the first $j$ variables with differentiated set
$B\ne\varnothing$, the resulting drift difference is
$(\phi_k^{v_k}\circ\cdots\circ\phi_{j+1}^{v_{j+1}})_*c_B$.
In fact the first differentiation selects the corresponding term of the
composition identity, and each later one uses \eqref{path397:move}.
The inverse $\sigma(t,y)^\dagger$ stays at the fixed point $y$.
The same norm identity bounds each last difference quotient by $g_B(t)$.
\end{proof}

\subsubsection{Changes of the model coefficients}\label{part397:p6}
\paragraph{The law after applying the flow.}
\begin{qlem}[Identification of the perturbed law]\label{par397:law}
In Setting~\ref{par397:set}, use either \eqref{par397:res} under
Assumption~\ref{par397:ass} or \ref{par397:jetass}, or
\eqref{par397:ratiodrift} under Assumption~\ref{par397:ratioass}.
In the first case put $Z_*=Z(\lambda(\mathbf v))$. In the second put
\[
 U_i(t,x)=1+v_i u_i(t,x),\qquad
 Z_*=\prod_{i\in D_0}\frac{U_i(d_i,X_{d_i})}{U_i(a_i,X_{a_i})}.
\]
For each sufficiently small $\mathbf v$, $Z_*$ is positive with mean one.
The law of $\Phi^{\mathbf v}X$ under $Z_*\,dP$ is the unique nonexplosive
diffusion law with characteristics \eqref{par397:match}.
\end{qlem}
\begin{proof}
Write $J=J_t^{\mathbf v}(x)$ at the point in question. First consider a
process with initial value $x_0$, drift $b+R^{\mathbf v}$ and covariance $(\sigma\sigma^{\mathsf T})$.
It\^o's formula gives drift $\mathfrak L\Phi^{\mathbf v}+JR^{\mathbf v}$
and covariance $J(\sigma\sigma^{\mathsf T})J^\top$ for its image. The inverse flow recovers
the original characteristics. Indeed, differentiating
$(\Phi_t^{\mathbf v})^{-1}(\Phi_t^{\mathbf v}(x))=x$ once in time and
twice in space gives the inverse drift identity, and the inverse Jacobian
is $J^{-1}$. To use uniqueness for a specified noise matrix after
pullback, let $M$ be the resulting continuous local martingale part.
With $\sigma$ evaluated on the pulled back path, take an independent
$d_{\mathrm W}$-dimensional Brownian motion $B$ on an extension and put
\[
 d\widetilde W=\sigma^\dagger dM+
               (I_{d_{\mathrm W}}-\sigma^\dagger\sigma)\,dB .
\]
The two brackets have densities equal to the complementary orthogonal
projections $\sigma^\dagger\sigma$ and $I_{d_{\mathrm W}}-\sigma^\dagger\sigma$.
The cross bracket vanishes. Thus $\widetilde W$ is Brownian and
$dM=\sigma\,d\widetilde W$, since the difference has zero bracket.

For this calculation, stop on leaving a ball. On each compact spatial set
the flow and its inverse are absolutely continuous in time with values
in $C^2$. Their time derivatives have integrable supremum norms there.
These facts follow by differentiating the integral equation for each
flow in its displacement variable, using the bounds for $h_i$ in
Setting~\ref{dir397:set} and composing the maps. For the inverse use
the opposite displacements in reverse order. Time convolution after
constant extension at the endpoints gives uniform convergence through
the second spatial derivatives and convergence of the time derivatives
in the time $L^1$ norm of the spatial supremum. On a ball the drift has
a time integrable bound and the covariance is bounded. The finite
variation terms therefore converge in the stopped formula and the
martingale terms converge by the isometry. Removing the stops is valid
in both directions since the displacements of the maps are bounded.

For \eqref{par397:res}, \eqref{par397:env} gives a deterministic bound
on the quadratic variation of the stochastic integral. Its stochastic
exponential is a martingale. Under $Z_*\,dP$ the drift of $X$ is
$b_{\lambda(\mathbf v)}$ by Girsanov's theorem. Existence and uniqueness
in law for this drift follow from the directional hypotheses for $b_u$,
using $w=0$ under Assumption~\ref{par397:jetass}. This proves the first case.

For \eqref{par397:ratiodrift}, put
$Z_i(t)=U_i(t,X_t)/U_i(a_i,X_{a_i})$ on $[a_i,d_i]$, extend it by one
before $a_i$ and keep it constant after $d_i$. On the open interval
It\^o's formula gives
\[
 dZ_i(t)=Z_i(t)\frac{\nabla_x U_i(t,X_t)^\top\sigma(t,X_t)}
                              {U_i(t,X_t)}\,dW_t .
\]
Stopping as above suffices for the gradients. Each ratio is bounded
above and away from zero. The covariations between distinct ratios
vanish by Assumption~\ref{par397:ratioass}. Hence the product is a
bounded martingale starting at one. Its covariation with $X$ divided
by the product has density $R^{\mathbf v}(t,X_t)$, which gives the
required drift change.

Conversely, pull any solution of \eqref{par397:match} back by the inverse
flow. For each $i\in D_0$, on its open interval,
\[
 (\mathfrak L+R^{\mathbf v}\cdot\nabla_x)U_i^{-1}
 =\frac{(\nabla_x U_i)^\top (\sigma\sigma^{\mathsf T})\nabla_x U_i}{U_i^3}
       -\frac{R^{\mathbf v}\cdot\nabla_x U_i}{U_i^2}=0 .
\]
The cross terms vanish by the same orthogonality. Thus for the pulled
back process the product of the reciprocal ratios is a bounded positive
martingale. Changing measure by its terminal value removes $R^{\mathbf v}$.
The original law is unique and the density relating the two laws is a
function of the path. This determines the pulled back law uniquely.
\end{proof}

\paragraph{Directional differences under a change of drift.}
\begin{qlem}[Differentiation in the auxiliary parameter]\label{par397:diff}
In Setting~\ref{par397:set} under Assumption~\ref{par397:ass}, put
$n_j=2^{k-j}-1$ for $0\le j\le k$. For each increasing list $I$ of
length $j$, the map $u\mapsto M_I^G(\Phi,u)$ is $C^{n_j}$ in total
variation. Its derivatives through this order are bounded uniformly on
each compact rectangle $K\subset U$ and over small compositions $\Phi$
of the remaining later flows. If $I=I'i$, $1\le j\le k$ and $0\le a\le k-j$,
then for all sufficiently small $0<|z|$,
\begin{equation}\label{par397:error}
 \sup_{u\in K}\left\|D_u^a\left\{
 \frac{M^G_{I'}(\Phi\circ\phi_i^z,u)-M^G_{I'}(\Phi,u)}{z}
                   -M^G_I(\Phi,u)\right\}\right\|_{\mathrm{TV}}
 \le C_K|z|^{1/4}.
\end{equation}
Take the operator norm for positive $a$. The same estimates hold with
$\mathcal D_G=S$.
\end{qlem}
\begin{proof}
First, $Z$ is $C^{n_0}$ with values in $L^p(P)$ for each $1\le p<\infty$,
with all these norms locally bounded. To see this, set
$N(u)=\int_0^T\theta(u,t,X_t)\cdot dW_t$ and
$Q(u)=\int_0^T|\theta(u,t,X_t)|^2dt$. The moment inequality for
stochastic integrals bounds the $L^p$ norm of a difference of integrals
by a constant times the $L^p$ norm of the time $L^2$ norm of the difference
of the integrands. Apply this to each derivative in \eqref{par397:env}
and use dominated convergence. Integration along line segments then
identifies the derivatives of $N$. For $Q$ use the product rule and
the integrable bound $C B_K^2$. For every real $c$,
\[
 \sup_{u\in K}\E_P e^{cN(u)}
          \le \exp\left(\tfrac12 c^2\int_0^T B_K(t)^2\,dt\right)
\]
by the exponential martingale with integrand $c\theta$.
The identity $e^y-e^x=(y-x)\int_0^1e^{x+s(y-x)}ds$ and H\"older's
inequality now give the ordinary chain rule in every finite $L^p$
for $\exp(N-Q/2)$, successively through order $n_0$.
The linear map taking $Z(u)$ to \eqref{par397:M} for the empty list
has norm at most one from $L^1(P)$ to the space of measures in total
variation. This proves the assertion for $j=0$.

Under $Z(u)\,dP$ the process $X$ has drift $b_u$. Apply the directional
estimate \eqref{dir397:rate} of Theorem~\ref{dir397:main}
or \ref{hyp397:main} to this drift. By condition \textup{(ii)} of
Assumption~\ref{par397:ass}, for each fixed $0<\beta<1$ the fraction
$F_z(u)$ in \eqref{par397:error} converges to $M_I^G(\Phi,u)$ with
error at most $C_{K,\beta}|z|^\beta$, uniformly in $u\in K$ and $\Phi$.
Indeed the common bounds give the same exponent $N$ in the
delayed estimate \eqref{dir397:taylor}. The fixed initial interior
cylinder gives a common bound $Ce^{-c/a}$ on early exit, since the
drift displacement on $[0,a]$ is at most $\sqrt a$ times the common
$L^2$ bound. The successive comparisons of onset times thus have
uniform constants. This estimate concerns the undifferentiated fraction.

Suppose the result holds at length $j-1$. Choose a compact rectangle
$K'\subset U$ with $K\subset\operatorname{int}K'$. On $K'$ we have
$\|D_u^{n_{j-1}}F_z\|\le C_{K'}/|z|$. Apply General Lemma~\ref{par397:interp}
on $\operatorname{int}K'$ with $n=n_{j-1}=2n_j+1$ and $\beta=1-2^{-k-1}$,
rescaling $z$ to the available interval. Since $n_j+1=2^{k-j}$,
\[
 \beta-(1+\beta)\frac{n_j}{n}
   =\frac{1-2^{-j-1}}{2n_j+1}>0 .
\]
Thus the limit has continuous derivatives through order $n_j$.
Comparing them on $K$ with the derivatives of $F_z$ at one fixed small
displacement gives their uniform
bounds. For $a\le k-j$ we have $a/n\le1/3$, and $a>0$ implies
$k\ge2$ and $\beta\ge7/8$. Thus the exponent is at least $1/4$
through order $k-j$, proving \eqref{par397:error}. For the full space
there is no boundary restriction, so the same proof applies.
\end{proof}

\begin{qlem}[Using only finitely many derivatives of the changed drift]\label{par397:jet}
In Setting~\ref{par397:set} under Assumption~\ref{par397:jetass},
the conclusions of Semi-general Lemma~\ref{par397:diff} hold with
$n_j$ replaced by $k-j$, including \eqref{par397:error}.
\end{qlem}
\begin{proof}
Fix $u$ in a compact rectangle $K\subset U$. Under $dP_u=Z(u)dP$ let
\[
 W_t^u=W_t-\int_0^t\theta(u,s,X_s)\,ds,\qquad
 \widehat\theta_u(w,t,x)=\sum_{\alpha\in\mathcal A}
                   w_\alpha\partial_u^\alpha\theta(u,t,x).
\]
With $P_u,W^u,b_u,\widehat\theta_u$ in place of $P,W,b,\theta$, denote
the measures \eqref{par397:M} by $\widehat M^G_{I;u}(\Phi,w)$.
This change is linear in $w$ and the changed drift is precisely
$\widehat b_{u,w}$. Both conditions of Assumption~\ref{par397:ass}
hold in $w$ with bounds uniform over $u\in K$. Indeed, use the
open rectangle $\max_\alpha|w_\alpha|<\delta_K$ as the auxiliary
domain and the zero map in place of $\lambda$ in Setting~\ref{par397:set}.
The measure $\widehat M^G_{I;u}(\Phi,w)$ depends directly on $w$.
Apply Semi-general Lemma~\ref{par397:diff} on a smaller closed
rectangle about $w=0$.

Set $w_\alpha(r)=r^\alpha/\alpha!$ for $r\in\mathbb R^l$.
Along with continuous differentiability through order $k-j$ for
$|I|=j$ we prove
\begin{equation}\label{par397:jetid}
 \partial_u^\beta M_I^G(\Phi,u)=
 \left.\partial_r^\beta\widehat M^G_{I;u}(\Phi,w(r))\right|_{r=0},
 \qquad |\beta|\le\min(k-1,k-j).
\end{equation}
For $I=\varnothing$ the original density is $C^k$ in every finite
$L^p$ by the argument for the empty list above. Relative to $P$, the
density on the right is the stochastic exponential with integrand
$\theta(u,t,X_t)+\widehat\theta_u(w(r),t,X_t)$. Indeed, the term
$-\int_0^T\widehat\theta_u\cdot\theta\,dt$ from $dW^u$ completes the square.
The integrand has the same derivatives at $r=0$ through order $k-1$
as $\theta(u+r,t,X_t)$. The chain rule for the exponential and the
moment estimates above give \eqref{par397:jetid}.

For $I=I'i$ use $F_z$ from \eqref{par397:error}. By induction each
$\partial_u^\beta F_z(u)$, $|\beta|\le k-j$, equals the derivative
$\partial_r^\beta$ at zero of the corresponding fraction for
$\widehat M^G_{I';u}(\Phi,w(r))$. The estimate \eqref{par397:error}
in $w$ and the chain rule for the fixed polynomial $w(r)$ give
uniform convergence to the right side of \eqref{par397:jetid} with
error at most $C_K|z|^{1/4}$. All these derivatives of $F_z$ are
continuous by induction. Integration along segments in $u$ identifies
their limits as the derivatives of the limit at order zero. This gives
\eqref{par397:jetid}, the uniform bounds and \eqref{par397:error}.
Throughout the comparison in $r$ the base point $u$ was fixed.
\end{proof}

\subsection{A lemma for comparing contact and compensated formulae}\label{part397:s6}
\begin{qlem}[Transport and restriction to an open set]\label{link397:transport}
Let $h$ be a field of order one and $\Phi_h^s$ its path flow
as in Definition~\ref{def:direction}. Suppose finite signed measures $\xi,\lambda$
on $C([0,T];\mathbb R^d)$ satisfy $\xi(D_h\psi)=\lambda(\psi)$ for all
cylindrical tests of Assumption~\ref{link397:ass}. For any Borel set $B$,
\begin{equation}\label{link398:push}
 ((\Phi_h^t)_\#\xi)(B)-\xi(B)
 =\int_0^t((\Phi_h^s)_\#\lambda)(B)\,ds\qquad(t\in\mathbb R).
\end{equation}
If $\xi|_O=0$ on an open set $O$, then $\lambda|_O=0$.
For the following assertion take $P_X$ and $h=h_i$ as in
Assumption~\ref{link397:ass}. It suffices to have the first identity
in \eqref{link398:free} for this $i$ with $S_i^{\mathrm{free}}\in L^1(P_X;\mathbb R)$.
Then for every $g\in L^1(P_X;\mathbb R)$,
\[
 \lim_{s\to0}\|(\Phi_h^s)_\#(gP_X)-gP_X\|_{\mathrm{TV}}=0 .
\]
\end{qlem}
\begin{proof}
For fixed $s$, the test $\psi\circ\Phi_h^s$ is again cylindrical of class
$C_b^1$ by the bound on the spatial derivative of the flow.
The group property gives $D_h(\psi\circ\Phi_h^s)=\partial_s(\psi\circ\Phi_h^s)$.
Integrate in $s$ and use Fubini's theorem. Both sides of \eqref{link398:push}
define finite signed measures. Smooth cylindrical tests determine them since
point evaluations generate the Borel sets by Definition~\ref{def:path}.

If $\xi|_O=0$, test \eqref{link398:push} against a bounded continuous
function supported at positive distance from $O^c$. The left side vanishes
for small $|t|$ since
\[
 \supnorm{\Phi_h^t w-w}{[0,T]}\le |t|\sup_{(r,x)\in[0,T]\times\mathbb R^d}|h(r,x)|.
\]
Divide by $t$ and use dominated convergence. Such tests determine
$\lambda|_O$ by continuous cutoffs in the distance to $O^c$.

For $\xi=P_X$ and $\lambda=S_i^{\mathrm{free}}P_X$, \eqref{link398:push} bounds the
variation of the difference by $|t|\E_{P_X}|S_i^{\mathrm{free}}|$. For bounded continuous
$g$, adding and subtracting $g\,[(\Phi_h^s)_\#P_X]$ gives
\[
 \|(\Phi_h^s)_\#(gP_X)-gP_X\|_{\mathrm{TV}}
 \le \E_{P_X}|g-g\circ\Phi_h^s|+|s|\,\|g\|_\infty\E_{P_X}|S_i^{\mathrm{free}}|.
\]
Use dominated convergence and then density in $L^1(P_X)$,
since taking an image does not increase the total variation norm.
\end{proof}

\section{Proofs of the distribution and contact formulae}\label{sec:ibpf-proofs}
In the contact terms, $\Lam_j$ is the signed measure for the $j$th direction, as in \eqref{eq:contact} in the smooth case. The interior weights and the derivatives remaining after contact in \eqref{eq:weights} and the contact formula are
\[
 \begin{aligned}\Pw_0&=1,\quad \Pw_j=S_j\Pw_{j-1}-D_{\mathsf V_j}\Pw_{j-1},\\ F_{>j}&=D_{\mathsf V_{j+1}}\cdots D_{\mathsf V_m}F,\quad F_{>m}=F.\end{aligned}
\]

We prove the results of Section~\ref{sec:ibpf} using the lemmas in Section~\ref{sec:ibpf-lemmas}.

\subsection{Proof of the distribution-type infinite-dimensional integration-by-parts formula}\label{subsec:proof-dist}

\begin{proof}[Proof of Proposition~\ref{prop:law-NS}]
We use General Lemma~\ref{lem:J-mixture} with $T_0=T$, $P_n=Q_n$, $x_n=a_n$,
$O_{s,u}=G(s)\times G(u)$ ($G(s)$ and $G(u)$ are open sets) and
$R^{s,u}_{x,y}=Q^{x,y}_{[s,u]}$. Condition (M1) is Assumption~\ref{as:bridge-cont}.
For the interior pairs $(a_n,e_n)$, insert observations between $s$ and $u$ in \eqref{eq:fdd-free} or \eqref{eq:fdd-bridge}. Dividing by the two-time density cancels the exterior factors and leaves \eqref{eq:fdd-bridge} on $[s,u]$. As in the proof of Lemma~\ref{lem:cut}(ii), a countable class of cylinders gives (M2) for the continuous path laws. This only uses the density identities almost everywhere in the two cutting positions.
Since $Q((X_s,X_u)\in G(s)\times G(u))=1$ for all $0<s<u<T$ is equivalent to
$Q(X_t\in G(t))=1$ for all $0<t<T$, (1) of the general lemma is (1) of the proposition, and
(A$'$), (B$'$) are (A), (B). Formula \eqref{eq:law-NS-fdd} is the last assertion of the
general lemma. The above argument is common to the three cases of the proposition.
Indeed, the conditional law of the middle piece given
$(X_s,X_u)=(x,y)$ is the interior bridge $Q^{x,y}_{[s,u]}$ regardless of the type of the
terminal specification, which appears only in $\pi^{s,u}_n$.
In Case~1 ($e=\star$), by \eqref{eq:fdd-free}, the density of $\pi^{s,u}_n$ is
\[
 \frac{\kG(0,a_n;s,x)\,\kG(s,x;u,y)\displaystyle\int_{G(T)}\kG(u,y;T,\tilde y)\,d\tilde y}{\displaystyle\int_{G(T)}\kG(0,a_n;T,\tilde y)\,d\tilde y}\qquad\bigl((x,y)\in G(s)\times G(u)\bigr),
\]
and, in Cases~2 and~3, by \eqref{eq:fdd-bridge}, the third factor of the numerator is
$\kG(u,y;T,c_n)$ and the denominator is $\kG(0,a_n;T,c_n)$.
Further, let $0<s<v<u<T$, and fix $x\in G(s)$ and $y\in G(u)$.
The restriction of $Q^{x,y}_{[s,u]}$ to $[s,v]$ is the restriction of $P_{s,x}$ to the same
interval multiplied by
\[
 \mathbf1_{[0,\tau_s^G)}(v)\frac{\kG(v,X_v;u,y)}{\kG(s,x;u,y)} .
\]
Indeed, the finite-dimensional distributions coincide by \eqref{eq:fdd-bridge} and the
composition rule, and both measures live on continuous paths.
Hence this bridge survives on the whole of $[s,v]$. The mixture representation on the middle
interval in General Lemma~\ref{lem:J-mixture} is an equality for bounded continuous functions,
hence also an equality of measures, and, after mixing,
$Q(X_t\in G(t)\ \text{for all }s\le t\le v)=1$. Taking countably many intervals with
$s\downarrow0$ and $v\uparrow T$, simultaneous survival follows.

The term $\sup_{T-\delta\le t\le T}|X_t-X_T|$ on the terminal side of condition (B) appears in
the same form as part of the necessary and sufficient condition for tightness by the general
lemma, although in Case~1 the terminal value $X_T$ is not fixed.
\end{proof}

\begin{proof}[Proof of Theorem~\ref{thm:distribution}]
\emph{(i)}. Fix a path $w$, and let $g_w(\boldsymbol u)=F(\Phi_{\boldsymbol u}w)$.
What is needed here is the mixed derivative differentiating each $u_i$ exactly once.
First, differentiating in $u_m$ gives
\[
 \partial_{u_m}\Phi_{\mathsf V_m}^{u_m}w
 =\mathsf V_m(\cdot,(\Phi_{\mathsf V_m}^{u_m}w)(\cdot)).
\]
The remaining $m-1$ differentiations use spatial derivatives of the flows and fields of order
at most $m-1$. The spatial derivatives up to that order are continuous in $(t,x)$.
Indeed, by the uniform bounds on the spatial derivatives of one order higher, each spatial
derivative is approximated locally uniformly by difference quotients of the derivative of one
order lower, and it suffices to argue by induction on the order.
By the variational equations of the flows and Gronwall's inequality, the required spatial
derivatives are uniformly bounded for $|u_i|\le1$. Since the range of each path is compact,
the chain rule shows that $\partial_{u_1}\cdots\partial_{u_m}g_w$ is continuous in
$(\boldsymbol u,w)$ with an upper bound independent of $w$.
By General Lemma~\ref{lem:central-diff} ($k=0$, $\epsilon_i=\epsilon$),
\[
 \begin{aligned}
 \frac{1}{(2\epsilon)^m}\sum_{\boldsymbol s\in\mathcal S_m}\pi(\boldsymbol s)\,g_w(\epsilon\boldsymbol s)
 &=\frac{1}{2^m}\int_{[-1,1]^m}\partial_{u_1}\cdots\partial_{u_m}g_w(\epsilon\boldsymbol\xi)\,d\boldsymbol\xi\\
 &\xrightarrow[\epsilon\downarrow0]{}\ \partial_{u_1}\cdots\partial_{u_m}g_w(\boldsymbol0)=(D_{\mathsf V_1}\cdots D_{\mathsf V_m}F)(w)
 \end{aligned}
\]
(the last equality is Definition~\ref{def:direction}). Since the integrand is uniformly
bounded, integrating with respect to $\mu$ and using the dominated convergence theorem, we
obtain the second equality of \eqref{eq:distribution}. The first follows from Definition~\ref{def:distribution}.
Since $\sum_{\boldsymbol s\in\mathcal S_m}\pi(\boldsymbol s)=0$, subtracting
$\E[F(\widetilde Y)]$ does not change the value, and the last representation also holds.
For example, for $m=2$, it is the sum over the four corners $(\pm\epsilon,\pm\epsilon)$ with
the signs $+,-,-,+$, and what is integrated in the limit is
$(D_{\mathsf V_1}D_{\mathsf V_2}F)(w)=D^2F(w)[\mathsf V_1(\cdot,w),\mathsf V_2(\cdot,w)]+DF(w)\bigl[(D_x\mathsf V_2)\mathsf V_1(\cdot,w)\bigr]$.
The second term arises because the first deformation moves the point at which the second field
is evaluated, and it vanishes for deterministic directions.

\emph{(ii)}. Under Assumption~\ref{as:law}, $Q^{a,e}_{[0,T]}$ is a probability measure on
$\PathSp{[0,T]}$, so (i) applies. For $Q^{a,e}_{[0,T]}$-almost every $w$, we have
$w(0)=a$ and, if $e=c$, $w(T)=c$.
For endpoint-preserving directions Definition~\ref{def:endpoint-preserving} therefore gives
$(\Phi_{\epsilon\boldsymbol s}w)(0)=a$ and, if $e=c$, $(\Phi_{\epsilon\boldsymbol s}w)(T)=c$.

\emph{(iii)}. We use Lemma~\ref{lem:cube} with
$\mathsf F(\boldsymbol u,w)=F(\Phi_{\boldsymbol u}w)$ and $\epsilon_{i,n}=\epsilon_n$.
By the integral representation in (i),
$\mathsf H_n(w)=2^{-m}\int_{[-1,1]^m}\partial^m_{\boldsymbol u}g_w(\epsilon_n\boldsymbol\xi)\,d\boldsymbol\xi$,
and the continuity of the mixed derivative in $(\boldsymbol u,w)$ gives
$\mathsf H_n(w_n)\to(D_{\mathsf V_1}\cdots D_{\mathsf V_m}F)(w)$ if $w_n\to w$.
Since $\mathsf H_n$ is uniformly bounded, the condition of uniform integrability is also
satisfied.
\end{proof}

\begin{proof}[Proof of Proposition~\ref{prop:flow}]
\emph{Step 1: transport of the covariance by flows}. We integrate \eqref{eq:CP} along the
flow. The covariance pushed forward by the flow,
$D_x\phi^v_t(x)(\sigma\sigma^{\mathsf T})(t,x)D_x\phi^v_t(x)^{\mathsf T}$, and the covariance evaluated
at the end of the flow, $(\sigma\sigma^{\mathsf T})(t,\phi^v_t(x))$, both satisfy the matrix-valued
linear equation
$\frac{d}{dv}\Sigma(v)=D_x\mathsf V(t,\phi^v_t(x))\Sigma(v)+\Sigma(v)\,D_x\mathsf V(t,\phi^v_t(x))^{\mathsf T}$
with the initial value $\Sigma(0)=(\sigma\sigma^{\mathsf T})(t,x)$ (for the latter, this is \eqref{eq:CP} evaluated at
$\phi^v_t(x)$), and hence the two matrices agree by uniqueness of solutions.
This can also be applied successively to compositions of several flows.

\emph{Step 2: the Girsanov formula}. Applying It\^o's formula to
$Y_t=\phi^{\boldsymbol v}_t(X_t)$ under $Q_0=P_{0,a}$, Step 1 shows that the local covariance
of $Y$ is $(\sigma\sigma^{\mathsf T})(t,Y_t)$ and its drift is $b(t,Y_t)+d_{\boldsymbol v}(t,Y_t)$.
For the change of measure on the original diffusion put
\[
 u_{\boldsymbol v}(t,x)=\sigma(t,x)^{\mathsf T}[(\sigma\sigma^{\mathsf T})(t,x)]^{-1}d_{\boldsymbol v}(t,x)
 \in\mathbb R^{d_{\mathrm W}},\qquad
 \sigma(t,x)u_{\boldsymbol v}(t,x)=d_{\boldsymbol v}(t,x).
\]
Then $|u_{\boldsymbol v}(t,x)|^2=(d_{\boldsymbol v}^{\mathsf T}(\sigma\sigma^{\mathsf T})^{-1}d_{\boldsymbol v})(t,x)$. Stop on leaving the ball of radius $R$. The stopped integrand is bounded, so Novikov's condition holds. Under the stopped exponential density the Brownian motion acquires drift $u_{\boldsymbol v}$ until stopping. The resulting stopped state and the stopped image process solve the same martingale problem. Local uniqueness follows from smoothness of the drift and the positive square root of the covariance on compact sets. Thus the laws agree on the event that the path stays in the ball, where the density is exactly \eqref{eq:flowdensity}. Increasing $R$ gives $(\Phi_{\boldsymbol v})_\#Q_0=\rho_{\boldsymbol v}Q_0$ for the physical law by monotone convergence. This argument never inverts the noise coefficient.
For free bridges to interior points,
choose $s<T$ after the time supports. For every $s\le r<T$ the canonical bridge on $[0,r]$ has density $\pfree(r,X_r;T,c)/\pfree(0,a;T,c)$ relative to the physical law, using the continuous heat kernel. This follows by multiplying the transition densities. The tilt is unchanged by $\Phi_{\boldsymbol v}$ since $X_r$ is fixed, and $\rho_{\boldsymbol v}$ is measurable up to $s$. Thus the identity holds for all tests up to $r$. Letting $r\uparrow T$ through a sequence identifies the measures on continuous paths, including the prescribed endpoint $c$. Hence
\[
 Q_0(K(G))\,\mathbb{E}_Q[F\circ\Phi_{\boldsymbol v}]=\mathbb{E}_{Q_0}\bigl[\mathbf1_{K(G)}(X)\,F\circ\Phi_{\boldsymbol v}\bigr]=\mathbb{E}_{Q_0}\bigl[F\,\rho_{\boldsymbol v}\,\mathbf1_{\Phi_{\boldsymbol v}K(G)}(X)\bigr].
\]
\emph{Step 3: central differences}. Divide by $Q_0(K(G))$. Add and subtract
$\mathbb{E}_{Q_0}[F\rho_{\boldsymbol v}\mathbf1_{K(G)}(X)]/Q_0(K(G))$ with the fixed event $K(G)$, and take central
differences in $\boldsymbol v=\epsilon\boldsymbol s$. We justify differentiation in $L^1$. Write $P=P_{0,a}$. On the event $\sup_t|X_t|<R$, multiply $\rho_{\boldsymbol v}$ by the indicator of this event and use the stopped exponential. Bounded integrands and their parameter derivatives, the BDG inequality and exponential martingale bounds give continuous mixed derivatives in $L^1(P)$. Each is the restricted density times a polynomial in derivatives of its logarithm. On compact parameter sets, the integrands of these log derivatives have polynomial growth uniformly in $\boldsymbol v$. Indeed the fields are bounded by their time derivatives and compact time supports, the flow and inverse flow have bounded displacements and bounded derivatives of positive order, and the drift and covariance grow at most linearly. Under $(\Phi_{\boldsymbol v})_\#P$ the state has all finite moments of its supremum uniformly, by the same displacement bound and the usual linear growth estimate for $P$. Its drift has at most linear growth and its covariance is unchanged as a function of the state. Thus BDG gives a uniform second moment of every such polynomial under the image law. Cauchy--Schwarz and Step~2 show that the $L^1(P)$ error from discarding $\{\sup_t|X_t|\ge R\}$ tends to zero uniformly, including for the derivatives. Passing to the limit in the fundamental theorem of calculus proves the claimed differentiability.

For the bridge the derivatives and density only involve the path up to $s$. The ratio in Step~2 at $r=s$ is bounded. To see the numerator bound locally near $c$, take a smooth cutoff $\chi$ supported in a ball about $c$ in space, zero near time $s$ and one near $(T,c)$. For smooth $f$ supported in a smaller ball around $c$ with $\chi(T,\cdot)=1$ there, let $u$ be its backward Dirichlet propagation in the larger ball. It\^o's formula for $\chi u$, extended by zero, expresses $\mathbb E_{P_{s,x}}[f(X_T)]$ as the expected integral of
\[
 u(\partial_t+L_t)\chi+\nabla\chi^{\mathsf T}(\sigma\sigma^{\mathsf T})\nabla u .
\]
Take the smaller ball so that the derivatives of $\chi$ are separated from its closure at time $T$. By Fact~\ref{fact:dirichlet} the kernel and its first spatial derivatives in this integral are then bounded uniformly in the terminal variable there. One may first stop at $T-\delta$ and pass to the limit by continuity. Integrating the kernel against $f$ gives a continuous terminal density bounded independently of $x$, using the forward representation of Lemma~\ref{lem:kernel-gauss} for continuity (split at a midpoint for the gradient as in Lemma~\ref{lem:trace}). Thus $L^1$ convergence transfers to the bridge.
By General Lemma~\ref{lem:central-diff}, the central difference of the term with
$K(G)$ converges to $\mathbb{E}_{Q_0}[\mathbf1_{K(G)}(X)F\mathcal W_m]/Q_0(K(G))=\mathbb{E}_Q[F\mathcal W_m]$, and, by
Theorem~\ref{thm:distribution}(i), the central difference of the left-hand side converges to
$\mathbb{E}_Q[D_{\mathsf V_1}\cdots D_{\mathsf V_m}F]$. Hence the remaining difference also converges,
and we obtain \eqref{eq:flowdiff}. If all the flows preserve $K(G)$, then
$\mathbf1_{\Phi_{\boldsymbol v}K(G)}(X)=\mathbf1_{K(G)}(X)$.
\end{proof}

\subsection{Proof of the one-contact-type infinite-dimensional integration-by-parts formula}\label{subsec:proof-contact}

\begin{proof}[Proof of Theorem~\ref{thm:onecontact}]
For (IV) use Theorem~\ref{thm:repeat350}, proved independently by first exits and bounded truncation. One letter gives (a) and the full word gives (b). On a single compact interior band containing all time supports, $\Lambda^{\rm base}_e$ is finite and Lemma~\ref{qlem:score350} gives absolute integrability of all required products also at contact. For $F=1$ only the last contact term survives, so
\[
 \mathbb{E}_{Q^{a,e}_{[0,T]}}[\Pw_m]=\int_{\latG} \mathbb{E}_{\Qtouch{a,e}_{r,z}}[\Pw_{m-1}]\,\Lam_m(dr,dz).
\]
Centering with this identity and expanding products of independent copies gives (c). 
Indeed, for independent copies $Y,Y'$ of a law $\nu$, the expectation of $(P(Y)-P(Y'))(H(Y)-H(Y'))/2$ is $\nu(PH)-\nu(P)\nu(H)$. At contact the additional product in (c) restores $\nu(P)\nu(H)$ and subtracts $\nu(P)\mathbb{E}_{Q^{a,e}_{[0,T]}}[F]$ only for $j=m$.

The remaining proof concerns (I)--(III).

\emph{Step 0: reduction from the first order to arbitrary order}.
For (I) we verify the following two assertions. Cases (II) and (III) are treated in Steps 3 and 4.
\begin{enumerate}[label=(A\arabic*)]
\item The first-order formula \eqref{eq:first} holds for all
$G\in C^1_b(\PathSp{[0,T]};\mathbb R)$.
\item For each $j$, the weight $\Pw_{j-1}$ can be approximated by a sequence $\Pw_{j-1,n}$ of
admissible test functions (constructed from symmetric sums over finite grids), and the three
convergence conditions and the uniform integrability in Lemma~\ref{lem:closure} hold for
$\mathsf E=\PathSp{[0,T]}$, $\mu=Q^{a,e}_{[0,T]}$,
$\mathsf Z_j=\latG\times\mathsf E$, $\zeta=(r,z,w)$, $\Phi_j(r,z,w)=w$,
$\lambda_j(d\zeta)=|\Lam_j|(dr,dz)\,\Qtouch{a,e}_{r,z}(dw)$ and
$\varsigma_j(r,z,w)=-\frac{d\Lam_j}{d|\Lam_j|}(r,z)$, taking a measurable version in $[-1,1]$.
\end{enumerate}
Lemma~\ref{lem:closure} gives the identities of Lemma~\ref{lem:iteration} with
\[ \mathcal B_j(\Psi)=-\int_{\latG} \mathbb{E}_{\Qtouch{a,e}_{r,z}}[\Psi]\,\Lam_j(dr,dz). \]
Here we take limits of the derivatives of the approximants. No pathwise differentiation of the limiting weights is required. Thus
\eqref{eq:higher} holds with absolutely convergent terms.
For (c), it suffices to apply (b) to $F-\mathbb{E}_{Q^{a,e}_{[0,T]}}[F]$ and use $D_{\mathsf V}(F-c)=D_{\mathsf V}F$
and $\mathbb{E}_{Q^{a,e}_{[0,T]}}[\Pw_m(F-\mathbb{E}_{Q^{a,e}_{[0,T]}}F)]=\mathbb{E}_{Q^{a,e}_{[0,T]}}[(\Pw_m-\mathbb{E}_{Q^{a,e}_{[0,T]}}\Pw_m)F]$. The representation by independent copies is
obtained by applying Lemma~\ref{lem:center}(ii) to the interior term and the same lemma with
$(r,z)$ fixed to the contact terms, and rewriting
$\mathbb{E}_{\Qtouch{a,e}_{r,z}}[\Pw_{j-1}F_{>j}]-\mathbf1_{\{m\}}(j)\mathbb{E}_{\Qtouch{a,e}_{r,z}}[\Pw_{m-1}]\mathbb{E}_{Q^{a,e}_{[0,T]}}[F]
=\E[\Kpair[\Pw_{j-1},F_{>j}](Y^{r,z},\widetilde Y^{r,z})]+\E[\Pw_{j-1}(\widetilde Y^{r,z})\{F_{>j}(Y^{r,z})-\mathbf1_{\{m\}}(j)F(\widetilde Y)\}]$.
The identity $\mathbb{E}_{Q^{a,e}_{[0,T]}}[S_i]=\int_{\latG}\Lam_i(dr,dz)$ in (a) is obtained from (b) with $m=1$ and $F\equiv1$.

\emph{Step 1: case (I) with interior endpoints}. (A1) is Lemma~\ref{lem:green}(i).
(A2) is shown as follows. The weight $\mathcal P^{\rm int,\pi}_{j-1}$ on a fixed grid is a smooth function of
the path values at finitely many times, and composing it with a smooth cutoff equal to the
identity on a neighborhood of the closed tube, we obtain bounded admissible test functions
without changing the weights and their directional derivatives on the tube. Cutting off the direction fields outside the tube as well gives $F_{>j}\in C_b^1$ by the chain rule, so that the products in Lemma~\ref{lem:closure} are admissible.
For Lemma~\ref{lem:grid}, take grids containing $s_0,t_0$ with $0<s_0<\inf J\le\sup J<t_0<T$. Extend the forms and fields smoothly by a cutoff equal to one near the closed tube, so that the edge bounds hold even for line segments leaving the tube. The increment bound on $[s_0,t_0]$ follows by cutting the interior law after $t_0$ and, at contact, adding the increments of the two constantly extended pieces in Lemma~\ref{lem:green}(ii).
By Lemmas~\ref{lem:green}(iii) and~\ref{lem:grid}, $\mathcal P^{\rm int,\pi}_{j-1}$ and its directional
derivatives converge both in $L^q(Q^{a,e}_{[0,T]})$ and in $L^q(\Pi_{\mathsf V_j})$ for every finite $q$,
and uniform integrability follows from uniform $L^q$ bounds with $q>1$. In particular, for $U=\mathcal P^{\rm int,\pi}_{j-1}-\Pw_{j-1}$ we have $\|U\|_{L^1(\nu_j)}\le (1+\|S_j\|_{L^2(Q^{a,e}_{[0,T]})})\|U\|_{L^2(Q^{a,e}_{[0,T]})}\to0$, which gives uniform integrability also for the measure with the score.
Here the smoothness of the coefficients in Assumption~\ref{as:smooth}(b) is used for the
Taylor estimates of the symmetric grid sums (General Lemma~\ref{lem:J-edge} in the appendix),
the traces of Lemma~\ref{lem:trace} for the bounded factors of the marginals of the contact
measures, and the time supports in (d) for keeping the contact times away from $0$ and $T$.

\emph{Step 2: case (I) with at least one endpoint on the boundary}.
That the pair of endpoints satisfies Assumption~\ref{as:kernelproduct} is
Assumption~\ref{as:smooth}(c), and its factors are given by Lemma~\ref{lem:boundary-factors}.
Fix $0<s<\inf J\le\sup J<u<T$. By Lemma~\ref{lem:cut}, the three pieces are conditionally
independent given $(X_s,X_u)=(x,y)$, and the middle piece follows the conditioned diffusion
bridge $Q^{x,y}_{[s,u]}$ from the interior point $x$ to the interior point $y$.
Using Step 1 on the middle interval $[s,u]$ (Lemma~\ref{lem:green} applied to the interval
$[s,u]$ and the interior endpoints $x,y$), the contact density of the local formula is
\[
 \frac{(\mathsf V\cdot\nin)(r,z)\,(\nin^{\mathsf T}\sigma\sigma^{\mathsf T}\nin)(r,z)}{2\kG(s,x;u,y)}\,\partial^{(2)}_{\mathbf n_{\mathrm{in}}}\kG(s,x;r,z)\,\partial^{(1)}_{\mathbf n_{\mathrm{in}}}\kG(r,z;u,y)\,\mathcal H^{d-1}(dz)\,dr .
\]
Here the exit interpretation in Lemma~\ref{lem:flux262} is applied only
from the interior point $x$ at time $s$. Multiplying this by $\eta_{s,u}(x,y)=\rhoF a(s,x)\kG(s,x;u,y)\rhoB e(u,y)/\Zae$, the factor
$\kG(s,x;u,y)$ cancels, and, since $r-s$ and $u-r$ are bounded below by a positive constant
and the traces in Lemma~\ref{lem:trace} are bounded, the normal derivatives can be taken
inside the integrals of the composition rule, so that
\begin{gather*}
 \int_{G(s)}\rhoF a(s,x)\,\partial^{(2)}_{\mathbf n_{\mathrm{in}}}\kG(s,x;r,z)\,dx=\dnin\rhoF a(r,z),\\
 \int_{G(u)}\partial^{(1)}_{\mathbf n_{\mathrm{in}}}\kG(r,z;u,y)\,\rhoB e(u,y)\,dy=\dnin\rhoB e(r,z),
\end{gather*}
and the contact density integrated in $(x,y)$ becomes $\Lam_{\mathsf V}$ of
\eqref{eq:contact}. Dividing the same computation with observations inserted by the
computation without observations, we see that the left piece has the finite-dimensional
distributions of $Q^{a,z}_{[0,r]}$ and the right piece those of $Q^{z,e}_{[r,T]}$
(Definition~\ref{def:touch}), and, by the monotone class theorem for cylinder sets and the
continuity of paths, the law of the glued path is $\Qtouch{a,e}_{r,z}$.
Lemma~\ref{lem:mix} justifies this interchange of integrals, with
$\varpi(o)=\kG(s,x(o);u,y(o))$ and $\nu(do)$ the measure obtained by multiplying the
conditional laws of the two outer pieces by $\rhoF a(s,x)\rhoB e(u,y)\,dx\,dy$. The interior kernel is $\varpi(o)Q_o$, with the score included in the integrand. In the contact kernel retain $(r,z)$ and multiply the signed local contact term by $\varpi(o)$. Its variation is obtained by taking the absolute value of the normal component of the field. These are measurable kernels by the trace formulae and a monotone class argument on rational cylinder sets, extending variable-length path pieces constantly. The composition rule gives $\mathcal Z_\varpi=\Zae$.
To extend test functionals from middle paths to whole paths, we project the middle path by
$w(t)\mapsto w(t)+(1-\theta)(x-w(s))+\theta(y-w(u))$ with $\theta=(t-s)/(u-s)$ and then glue
it with the outer pieces. This is the identity map on paths with the specified middle
endpoints, and, since the direction fields vanish near $s$ and $u$, the directional
derivatives do not change either. Condition \eqref{eq:mix-abs} is verified as follows.
The interior law of the middle piece is the physical diffusion started from the initial
measure $\rhoF a(s,x)\,dx$ on $G(s)$, weighted by
$\mathbf1_{[0,\tau_s)}(u)\rhoB e(u,X_u)/\Zae$, where
$\tau_s=\inf\{v>s:X_v\notin G(v)\}$ and the weight is set to zero on exit by $u$.
For the contact terms apply Lemma~\ref{lem:flux262} on $[s,u]$ to this initial
measure and, in reverse order, to $\rhoB e(u,y)\,dy$ on $G(u)$.
Both have finite mass by the positive gaps from the endpoints.
The marginal of the positive measure on the contact side on
the left pieces is the law stopped at the first exit from the same initial measure, multiplied
by $|\mathsf V\cdot\nin|\,\dnin\rhoB e/\Zae$, and, as in Lemma~\ref{lem:green}(ii), the right
pieces are dominated by the stopped law of the time-reversed adjoint diffusion multiplied by a
bounded exponential weight and $|\mathsf V\cdot\nin|\,\dnin\rhoF a/\Zae$. For the grid sums, first take a common almost surely convergent subsequence under the integrated positive measures, using the bounds on $J$ as in Step 1. By Fubini the Borel limit agrees for almost every outer pair with the corresponding local limit by uniqueness in probability. This also supplies the measurable score used above.
For $r\in J$, these factors are bounded. Hence (A1) holds without imposing a uniform positive
lower bound on the denominator $\kG(s,x;u,y)$ of the middle bridge.
Moreover, under the same domination of the marginals, (A2) also holds by the same grid
argument as in Step 1. Here again, no limit moving the endpoints $a,e$ is used.

\emph{Step 3: case (II)}. Let $h_i\in C^2$ with $h_i(0)=h_i(T)=0$.
We first treat the case where $h_i$ is smooth. For $0<\epsilon<T/4$ let $\chi_\epsilon\in C^\infty([0,T];[0,1])$ be
$0$ within $\epsilon$ of the end times and $1$ at distance at least $2\epsilon$ from them,
with $|\chi^{(j)}_\epsilon|\le C_j\epsilon^{-j}$, and let $h_{i,\epsilon}=\chi_\epsilon h_i$.
Since $(\sigma\sigma^{\mathsf T})(t,x)=(\sigma\sigma^{\mathsf T})(t)$, the deterministic directions $h_{i,\epsilon}$ satisfy \eqref{eq:CP}, and
their time supports are contained in $[\epsilon,T-\epsilon]$.
Hence \eqref{eq:higher} holds for $h_{i,\epsilon}$ by Step 1 if $a\in G(0)$ and $e\in\{\star\}\cup G(T)$
(Lemma~\ref{lem:green} requires (a), (b) and (d) of Assumption~\ref{as:smooth}. Conditions (a) and
(b) follow from Assumption~\ref{as:gradient}(a), (b), and (d) has been verified above for the
deterministic directions $h_{i,\epsilon}$), and by Step 2 if at least one endpoint is on the
boundary. We take the limit $\epsilon\downarrow0$.
\begin{itemize}
\item \emph{Path representation of the scores}. Take $P=P_h$ from Remark~\ref{rem:score-gradient} with its smooth spatial extension.
Work under $Q^{a,e}_{[0,T]}$ or a fixed $\Qtouch{a,e}_{r,z}$.
On each piece apply \eqref{eq:endpoint-moment} on its own time interval.
For an increment crossing $r$, split at $r$ and use $|x+y|^4\le8(|x|^4+|y|^4)$.
Thus $\mathbb E|\Delta X|^4\le C(\Delta t)^2$ for $\Delta X=X_v-X_u$ and $\Delta t=v-u>0$.
The constant may depend on $(r,z)$.
Taylor expansion in time and the trapezoidal rule on the spatial segment give
\[
 \begin{aligned}
 R_{u,v}={}&P(v,X_v)-P(u,X_u)-\partial_tP(u,X_u)\Delta t\\
 &-\tfrac12\bigl(\nabla_xP(u,X_u)+\nabla_xP(v,X_v)\bigr)\cdot\Delta X,\\
 |R_{u,v}|\le{}& C\bigl((\Delta t)^2+\Delta t\,|\Delta X|+|\Delta X|^3\bigr).
 \end{aligned}
\]
Indeed, use the spatial segment at time $u$, then change the time to $v$ at $X_v$.
The mixed derivatives bound both changes of the first derivatives by the corresponding Lipschitz estimates.
For $|\pi|\le1$, H\"older's inequality gives
$\sum_{[u,v]\in\pi}\mathbb E|R_{u,v}|\le C T|\pi|^{1/2}$.
Thus the symmetric sums on $[t_1,t_2]$ converge in $L^1$, with
\[
 \int_{t_1}^{t_2}\nabla_xP(t,X_t)\circ dX_t
 =P(t_2,X_{t_2})-P(t_1,X_{t_1})-\int_{t_1}^{t_2}\partial_tP(t,X_t)\,dt.
\]
For $f_h\in C^1$ discrete integration by parts gives the endpoint terms minus
$\int_{t_1}^{t_2}f_h'(t)\cdot X_t\,dt$ in the limit.
Together with the ordinary time integral this proves \eqref{eq:score-gradient}.
The terms at a common end cancel on gluing.
If (e) also holds, It\^o's formula on each piece identifies this limit with the classical Stratonovich integral of Definition~\ref{def:strat397}.

For the derivatives, replace $X$ on each edge by $X+\sum_{l=1}^m u_l k_l$ with deterministic $C^2$ directions $k_l$.
The same remainder bound, with $\Delta X$ still the original increment, holds for every required parameter derivative at zero.
Indeed the spatial remainder is an integral of third derivatives times three spatial increments.
Differentiating an increment replaces it by $k_l(v)-k_l(u)=O(\Delta t)$.
The time remainders contain either two time increments or one time and one spatial increment, with bounded differentiated coefficients.
Hence the differentiated sums converge to the derivatives of \eqref{eq:score-gradient}.
Along dyadic grids the Taylor remainders are summable in $L^1$, so convergence holds almost surely for each fixed law.
Fubini's theorem gives the same Borel version for each contact mixture, without a uniform fourth moment in $(r,z)$.
For the smooth directions of compact interior support one may insert the two fixed cuts of Lemma~\ref{lem:grid} into these grids.
Uniqueness in probability identifies these derivatives with the limits in Steps~1 and~2.
Those steps supply the $L^q$ estimates for products on the cut grids.
We use the fourth moment here only to identify the limits.
\item \emph{Interior terms}. The function $f_{h_\epsilon}-f_h$ is supported only in the bands
near the end times, and
$\sup_{0<\epsilon<T/4}\|h_\epsilon'\|_\infty+\sup_{0<\epsilon<T/4}\int_0^T|h_\epsilon''(t)|\,dt<\infty$
follows from the vanishing end values of $h$. For paths in the closed tube put
$\omega_w(r)=\sup_{s,t\in[0,T],\,|t-s|\le r}|w(t)-w(s)|$. In the $f$ part of \eqref{eq:score-gradient},
subtract $w(0)$ and $w(T)$ on the respective end bands. The total variation of
$f_{h_\epsilon}-f_h$ is uniformly bounded. The endpoint terms in $P$ vanish.
The remaining integrands differ only on bands of total length at most $4\epsilon$
and are uniformly bounded there since $h_\epsilon,h_\epsilon'$ are uniformly bounded.
Thus $|S_{h_\epsilon}(w)-S_h(w)|\le C(\omega_w(2\epsilon)+\epsilon)$,
a uniformly bounded quantity tending to zero for each such path.
Write $I_f$ for the first three terms on the right of \eqref{eq:score-gradient} with $f_h=f$.
Then $D_kI_f=\int_0^Tf(t)\cdot k'(t)\,dt$, with all higher derivatives zero.
On replacing $h,k$ by $h_\epsilon,k_\epsilon$, the integrand changes only on the end bands and remains bounded.
For the remaining derivatives, differentiate $\alpha_h^0-\partial_tP_h$ in space and multiply by the direction values.
The same bounds apply. By the product rule each $\Pw_j$ and each required derivative converges pointwise and is uniformly bounded on paths in the closed tube.
The same holds for the derivatives of $F$ by boundedness of its Fr\"echet derivatives and uniform convergence of the cutoff directions.
\item \emph{Contact terms}. By linearity, $\Lam_{h_\epsilon}=\chi_\epsilon(r)\Lam_h$.
For any bounded Borel functional $\Psi$ on $\PathSp{[0,T]}$, Lemma~\ref{lem:tails} gives
\[
 \Bigl|\int_{\latG}\mathbb{E}_{\Qtouch{a,e}_{r,z}}[\Psi]\,(\Lam_h-\Lam_{h_\epsilon})(dr,dz)\Bigr|
 \le\|\Psi\|_\infty\,|\Lam_h|\bigl(\{\min(r,T-r)<2\epsilon\}\bigr)\le C\|\Psi\|_\infty\sqrt{2\epsilon}.
\]
\end{itemize}
For each $j$, apply the last bound to the cutoff product $\Pw_{j-1}F_{>j}$ restricted to the closed tube and extended by zero.
Its convergence under the fixed finite mixture with $|\Lam_j|$ follows by dominated convergence, as does that of the interior terms.
This proves \eqref{eq:higher} for smooth $h_i$.
General $C^2$ directions are approximated in the $C^2$ norm by extending them as $C^2$
functions outside the interval, smoothing, and subtracting the linear interpolation of the
values at both ends. Formula \eqref{eq:score-gradient} and its directional derivatives
converge uniformly under convergence in this norm, and the direction factors of the contact
measures are dominated by $C\min(t,T-t)$, so that the same conclusion holds. Indeed the same tail bound for differences follows from Lemma~\ref{lem:tails} with the difference of the directions, while on a compact interior interval the normal derivatives are bounded.
In this step, the laws at the endpoints are not moved at all.

\emph{Step 4: case (III)}. Theorem~\ref{thm:B-higher} in Appendix~\ref{app:scalar} gives (b)
in the notation of Definition~\ref{def:scalar-contact}. Indeed, by \eqref{eq:scalar-contact},
the boundary functionals of that theorem are
$\mathcal B_j(\Psi)=-\int_{\latG} \mathbb{E}_{\Qtouch{a,e}_{r,z}}[\Psi]\,\Lam_j(dr,dz)$, and the weights
$\mathcal P^{\rm Bell}_{\mathsf A_j}$ of that theorem satisfy the recursion
\eqref{eq:weights}, as shown in its proof, and are therefore equal to $\Pw_j$.
Assertions (a) and (c) follow from (b) as in Step 0.
\end{proof}

\paragraph{Proofs of the two-contact formulae \eqref{eq:FI-two} and \eqref{eq:FI-two-separated}.}
For two $C^2$ walls, we first check the quotients at the boundary and the domination of the
integrals. Let $\mathrm w(t)=g^+(t)-g^-(t)>0$ be the width of the band,
$Y_t=(X_t-g^-(t))/\mathrm w(t)$, and $\mathcal T(t)=\int_0^t\mathrm w(u)^{-2}\,du$ the clock.
Up to the exit, $Y$, seen in the clock $\tau=\mathcal T(t)$, has unit diffusion coefficient on
$(0,1)$ and drift $b_{\rm flat}(\tau,y)=-\mathrm w(t)(\dot g^-(t)+\dot{\mathrm w}(t)y)$.
With $\mathcal U_{\rm flat}(\tau,y)=\int_0^y b_{\rm flat}(\tau,z)\,dz$ and
$\mathcal V_{\rm flat}=\partial_\tau\mathcal U_{\rm flat}+(\partial_y^2\mathcal U_{\rm flat}+(\partial_y\mathcal U_{\rm flat})^2)/2$,
the density with respect to Brownian motion in the fixed band on an interval $[p,q]$ is
\[
 \exp\!\left(\mathcal U_{\rm flat}(q,Y_q)-\mathcal U_{\rm flat}(p,Y_p)-\int_p^q \mathcal V_{\rm flat}(v,Y_v)\,dv\right).
\]
On the closed band, this is a continuous path functional bounded above and below by positive
constants. Hence the killed kernel is the kernel of the fixed band multiplied by the
restricted bridge average of this weight and the Jacobian $1/\mathrm w(t)$ at the terminal
point. In the fixed band, the limit of bridges with one end approaching from the inside is the
piece of Fact~\ref{fact:FI}. Bridges with both ends approaching from the inside also converge
weakly to a single limit, whether the two walls are the same or different, and even if the two
ends approach at different speeds. Here is a direct argument allowing also a varying clock length $L_n\to L>0$. Rescale the fixed-band paths to $[0,1]$. For $L/2\le L_n\le 2L$ the rescaled diffusion coefficient is $\sqrt{L_n}$. Positive-gap kernels and first derivatives converge uniformly by the fixed-band image series. Split at time $1/2$ and divide each kernel by the distance of its outer endpoint from its wall. The factors converge uniformly to the respective inward derivatives. By Lemma~\ref{lem:boundary-factors} their product integrates to a strictly positive number. This proves convergence of the normalized masses. Inserting any fixed interior observations gives convergence of the finite-dimensional distributions by the same argument. The fourth-moment bound of Lemma~\ref{lem:moment} is uniform here: the kernel estimates follow by replacing each gap $v$ by $L_nv$ in the unit-volatility estimates, and the normalized masses are bounded below for all large $n$. Hence Fact~\ref{fact:tight}(i),(ii) gives weak convergence. For the widened walls $g^- -\epsilon,g^+ +\epsilon$, the widths converge in $C^2$ and stay bounded away from zero. The normalized clocks and their inverses converge uniformly. Thus the inverse path transformations and the bounded exponential weights converge along every uniformly convergent sequence of fixed-band paths, by change of variable to unit time. Applying the closed-set argument in the proof of Lemma~\ref{lem:cube} to the weight times a bounded continuous test and to the weight alone gives the same normalized limit as for inward approach at fixed walls. For opposite walls this identifies the normalized law with that of
Fact~\ref{fact:FI-house} (the Brownian house-moving). This determines each piece of
\eqref{eq:FI-three} and the quotients of \eqref{eq:FI-pairmass}.

The image series of the fixed band is the sum of $p_\Delta(x-y+2j)-p_\Delta(x+y+2j)$
($j\in\mathbb Z$), where $p_\Delta$ is the normal density with variance $\Delta$.
We bound each term after differentiation by $C_m\Delta^{-(1+m)/2}\exp(-|\cdot|^2/(4\Delta))$,
and apply the mean value theorem to the kernel vanishing on the walls.
From the above bounded density, the positive upper and lower bounds of $\mathrm w$, and the
fact that the initial point $a$ is an interior point, we obtain, for some $C,c_0>0$,
\[
 \kappa^{\rm ent}_\eta(r)\le C r^{-1}e^{-c_0/r},\qquad
 \kappa^{\rm con}_{\eta\zeta}(r,s)\le C(s-r)^{-3/2},\qquad
 \kappa^{\rm ext}_{\zeta,e}(s)\le C(1-s)^{-1/2}.
\]
For the last estimate, the terminal variable is integrated for a free end, and short-time
exponential decay is used for a specified interior point.
The same estimates hold if the quotients already taken are replaced by sufficiently small
inward difference quotients before the limit (keeping at least half of the distance to the
specified interior point). Moreover, $|v_r(s)|\le2\|\dot h_2\|_\infty|s-r|$.
Hence a function dominating the absolute value of the two-contact integral is a constant
multiple of $(s-r)^{-1/2}(1-s)^{-1/2}$, which is integrable on the time simplex.
The term $I_{v_r}^{r}$ of one contact is expressed by the end values of each piece and
$\int_0^1 h_2''X\,dt$, and is bounded uniformly in $r$ on the closed band.
\par We justify the quotient representation of $\omega^\eta_e$ also for a free end. For a fixed interior end $c$ it follows directly from Fact~\ref{fact:FI} on multiplying by the free terminal density before normalizing. Integrate that unnormalized first-order formula over $c\in G(1)$ for a direction $h\in C_c^\infty(0,1)$. The interior terms disintegrate by the terminal value, since the score is $-\int_0^1 h''w\,dt$. The right quotient integrates to $\kappa^{\rm ext}_{\eta,\star}$ by the fixed-band bounds on the support of $h$, uniformly in $c$. Thus the resulting positive mass density at wall $\eta$ is $\kappa^{\rm ent}_\eta\kappa^{\rm ext}_{\eta,\star}/2$. To identify each wall separately, compare with the free-end formula for $F=1$ and for evaluations $F(w)=w(v)$ at rational $v$, smoothly truncated outside the band (or approximated by time averages). Varying $h$ gives equality of the signed sums for almost every $r$ simultaneously for this countable family. Letting $v\to r$ gives equality also with each wall term multiplied by $g^\eta(r)$, by bounded convergence on contact paths. Since the walls are distinct, the two mass densities agree separately almost everywhere. We use these versions on each interval.\par
We substitute $D_{h_2}=D_{\ell_r}+D_{v_r}$ into $\Qtouch{a,e}_{r,g^\eta(r)}(D_{h_2}F)$ in the one-contact representation
\eqref{eq:FI-second}. On each piece with the contact value placed at $z_u$, since $v_r$
vanishes at both ends, the interior first-order formula can be used once on each of the left
and right pieces. We compute with the remaining piece fixed and integrate with respect to the
independent product law. As $u\downarrow0$, the interior scores pass to the limit by pathwise
integration by parts on each piece, and the contact terms by the above estimates of difference
quotients and dominated convergence. For example, when a new contact occurs on the right piece
at $s>r$, its positive density is
$\kappa^{\rm con}_{\eta\zeta}(r,s) \kappa^{\rm ext}_{\zeta,e}(s)/(2\kappa^{\rm ext}_{\eta,e}(r))$.
Multiplying this by
$\kappa^{\rm ent}_\eta(r)\kappa^{\rm ext}_{\eta,e}(r)/(2\mathcal Z^{a,e}_{[0,1]})$ of the
first contact gives \eqref{eq:FI-pairmass}. Interchanging the times in the term obtained by
integrating the left piece with $s<r$ gives $h_1(s)v_s(r)$.
The product of the two boundary signs is $\eta\zeta$, and, for the original interior weight,
$D_{h_2}I(h_1)=C_{12}$. Adding these up, we obtain \eqref{eq:FI-two}.

Finally, for two Sobolev-regular walls and separated time supports, take $u$ between the two
supports and cut at $X_u=x$. Let $\mu^x_{\rm L}$ be the unnormalized path measure on the left
interval $[0,u]$ (the bridge with mass given by the killed kernel $\kG(0,a;u,x)$), and let
$\mu^x_{\rm R}$ be that on the right interval (with mass $\rhoB e(u,x)$).
We use the first-order formula on each interval for each measure, and let
$\mu^{x,\eta}_{{\rm L},\partial}(r,dw_L)dr$ and $\mu^{x,\zeta}_{{\rm R},\partial}(s,dw_R)ds$
be the positive contact path measures with the signs of the walls and the values of the
directions removed. Multiply the density $\lambda$ in Fact~\ref{fact:FI} and the product law of the
two pieces by the following factors, with $p_1$ as in Setting~\ref{set:FI}:
\[
 \text{left: }p_1(u;a,x),\qquad
 \text{right: }\begin{cases}
 p_1(1-u;x,c),& e=c,\\
 1,&e=\star .
 \end{cases}
\]
These are the free transition densities at the prescribed endpoints. For $r<u<s$,
\begin{equation}\label{eq:FI-cut}
 \omega_e^{\eta\zeta}(r,s)Q_{r,s}^{a,e;\eta,\zeta}(F)=
 \frac1{\mathcal Z^{a,e}_{[0,1]}}\int_{G(u)}\!\iint F(w_L\oplus_u w_R)\,
 \mu^{x,\eta}_{{\rm L},\partial}(r,dw_L)\,\mu^{x,\zeta}_{{\rm R},\partial}(s,dw_R)\,dx .
\end{equation}
Taking $F=1$ on the right-hand side gives the density, and dividing by its positive value
gives the law. The mixture over $x$ of the two intermediate pieces is the piece on $[r,s]$,
which, by the composition rule of the kernels, does not depend on the choice of $u$.
Expanding the product of the left and right first-order formulae with $x$ fixed, the interior,
one-contact and two-contact parts become the three terms of \eqref{eq:FI-two-separated},
respectively. The interchange of integrals can also be verified as follows.
Placing one more cut between each support and $u$, the killed kernel on the middle interval
containing neither support is bounded by the upper bound of the free kernel at positive time
differences. It splits into the product of the left and right absolute masses; on the
one-contact side it is finite by the averages over contact times of Funaki and Ishitani, and
on the side of the interior scores by the mean square of Wiener integrals (the side with the
specified right end is reversed in time). When the outer cutting position is also integrated
on the side of the free end, the initial position after time reversal is integrated over the
bounded terminal cross-section. Formula \eqref{eq:FI-cut} is determined except at times of
measure zero, and it gives the integrated values of the formula uniquely.
We first prove it for smooth finite-dimensional cylinder functions whose left and right tests
are products, and obtain smooth tests of finitely many coordinates by polynomial approximation
on compact coordinate ranges (up to the required second derivatives).
General $F$ are approximated by composition with piecewise linear interpolations of paths,
using the uniform convergence of the directions under the same interpolation and common bounds
on the derivatives. Pointwise evaluations are first approximated by time averages so that
Fact~\ref{fact:FI} applies. The passage to $H^1$ directions uses smooth approximations
preserving the separation of the time supports and the above product estimates.

For general $W^{1,p}$ walls, let $G_n$ denote the bands between the
smooth approximations. By the uniform convergence of the walls and the coincidence of the open
and closed bands (Subsection~\ref{subsec:FI}(i)), $\mathbf1_{K(G_n)}(X)\to\mathbf1_{K(G)}(X)$ holds
$\mathbb W_e$-a.s. Since $\mathbb W_e(K(G))>0$ and $h_{i,n}$ converge uniformly, dominated
convergence with bounded $D^2F$ gives
\[
 R_n(F)=\frac{\mathbb{E}_{\mathbb W_e}[\mathbf1_{K(G_n)}(X)D^2F(X)[h_{1,n},h_{2,n}]]}{\mathbb W_e(K(G_n))}
 \longrightarrow Q^{a,e}_{[0,1]}(D_{h_1}D_{h_2}F).
\]
This also shows that the limit of the sums does not depend on the approximating sequence.

\subsection{Localization on sections and integration on regular faces}
\label{subsec:proof334}
\begin{proof}[Proof of Lemma~\ref{glem:jumps334}]
Suppose first that a finite measure $B=B_h^K$ exists. In coordinates $(y,z)$ disintegrate $|B|$ over its $y$ marginal $\lambda$ and restore the sign to obtain $B_y$. Since the sign has modulus one, $\|B_y\|_{\rm TV}=1$ for $\lambda$-almost every $y$. Testing with products of a cylinder in $y$ and $\phi\in C_c^\infty(\mathbb R)$ in $z$ gives as measures in $y$
\[
 B_y(\phi)\lambda(dy)=\Big[\int_{\mathbb R} u_y(z)(\phi p_y)'(z)\,dz\Big]\nu(dy).
\]
A countable family dense in the $C^1$ norm on compact intervals forces $B_y=0$ on the singular part of $\lambda$ relative to $\nu$, so $\lambda\ll\nu$. With $\beta_y=(d\lambda/d\nu)B_y$ we have in distributions
\[
 (u_yp_y)'=u_yp_y'\,dz-\beta_y .
\]
On compact subintervals of $U_y$, $1/p_y$ is bounded and absolutely continuous, so $u_y$ is locally BV. A binary BV function agrees almost everywhere there with a finite step function since each alternation at Lebesgue points costs at least one unit of variation. Thus $\beta_y=-p_y\,du_y$ on $U_y$.
Exhaust each component of $U_y$ from inside. Its end terms vanish by continuity at zeros or decay at infinity. On $\{p_y=0\}$ we have $p_y'=0$ Lebesgue almost everywhere. Summing over components gives \eqref{eq:jumps334} on the whole line. Absolute convergence follows from $\|\beta_y\|_{\rm TV}$ for necessity and the assumed sum for sufficiency, so the same computation works in reverse.
For measurability, smooth test values of the slice measures are given by the preceding integral. Variation on open intervals is a supremum over countably many dense smooth tests supported there of supremum norm at most one. A monotone class argument gives kernels for both signs. Limits of left and right averages determine the sign jointly measurably. Distinct lines are disjoint, giving equality of variations. Each Boolean jump requires an input jump. Likewise events agreeing on an open set have identical slice jumps there.
Local BV is measurable as well. On each rational interval $I$ for which $\min_{z\in\bar I}p_y(z)>0$, test the supremum of $|\int_I u_y\phi'|$ on a countable $C^1$-dense family of smooth tests supported in $I$ with supremum norm at most one. Countability and finite covers of compact subsets give the local criterion. The absence of a residual measure on the zero set of $p_y$ follows by comparing the componentwise integral with the distributional identity on the entire line for every test.

\end{proof}

\begin{proof}[Proof of Theorem~\ref{thm:atlas334}]
Shrink to finitely many space-time neighborhoods. Extend each graph continuously from a small closed product by projecting its spatial argument onto a closed ball and clipping time to the interval. Agreement is used only in the smaller neighborhood. Invariant open conditions can be taken as open subsets of their coordinate domains.
Write $K_{I,j}$ for the event imposing one extended graph throughout a closed interval $I$, indexing graphs across the entire cover. For $q\ge1$ and $0<\alpha<1/2$ (decrease the given exponent if needed), uniformly in $I$,
\begin{equation}\label{eq:tail334}
 \int_{\PathSp{[0,T]}}(1+[w]_\alpha^q)\,d|B_h^{K_{I,j}}|
 \le C_q\|h\|_{H_V}.
\end{equation}
Indeed $k(t)=e(1+L)\int_0^t|\dot h(s)|\,ds$ gives monotone directions $h+k,k$ with sum of norms at most $(3+2L)\|h\|_{H_V}$. On lines in a unit monotone direction $u$, $z\mapsto[y+zu]_\alpha$ is Lipschitz with constant $[u]_\alpha\le T^{1/2-\alpha}$ and finite on almost every line. Thus $(1+[y+zu]_\alpha^q)p_y(z)$ is absolutely continuous with mean integrated absolute value and mean integrated absolute derivative bounded by
\[
 C_q \mathbb{E}[(1+[X]_\alpha^q)(1+|S_u|)]\le C'_q .
\]
In a monotone direction each slice is an open ray, the empty set or the whole line. Thus vanishing at infinity and the endpoint bound give \eqref{eq:tail334} for these directions. For general $h$, uniqueness of scores on cylinder tests gives $S_h=S_{h+k}-S_k$ almost surely. Hence $B_h^{K_{I,j}}=B_{h+k}^{K_{I,j}}-B_k^{K_{I,j}}$ on tests, and the right side is a finite measure with the required weighted bound. A zero direction contributes zero. Invariant conditions are constant on lines.
Divide time into $2^n$ equal closed intervals at level $n\ge0$. Let $O_n$ be the open set of paths whose graph on each interval fits in some one chart, possibly different for different intervals. The $O_n$ increase and cover $\partial K(G)$ since its graphs lie in the space-time closure. On the open set of each assignment, $K(G)$ agrees with the corresponding finite intersection. This proves local BV on $U_y$ for almost every line, since assignments over all levels are countable and the indicator is locally constant off $\partial K(G)$.
Put $O_{-1}=\varnothing$. Every jump in $O_n\setminus O_{n-1}$ is a jump for some pair $(I,j)$ at that level. Sum over all such pairs without multiplying by the number of assignments. For large $n$, boundary paths in this layer satisfy $[w]_\alpha\ge c2^{n\alpha}$ by the Lebesgue number of the cover. Indeed, a preceding interval has graph diameter at least that number while its time length is less than half that number. By \eqref{eq:tail334} the mean weighted jump sum on this layer is bounded by
\[
 C_q\,2^{n(1-\alpha q)}\|h\|_{H_V}.
\]
Sum with $q>1/\alpha$ and apply Lemma~\ref{glem:jumps334}. Even if several assignments work at a jump, its absolute size is one and at least one input jumps there. All use the same line weight $p_y$, so the sum is over at most $2^n$ times the total number of conditions regardless of the number of assignments.
\end{proof}

\begin{proof}[Proof of Theorem~\ref{thm:face334}]
Between observations use $P,J$ of Lemma~\ref{qlem:flux333}. Since \eqref{eq:CP} cancels the second derivatives of $H_F$ in the commutator, in the interior
\[
 \partial_t(R_F P)=R_F\,\dbV_{\mathsf V}\cdot\nabla H_F+\operatorname{div}J .
\]
For a space-time test $\chi$ supported in the interior integrate the $R_F (\sigma\sigma^{\mathsf T})\nabla P$ term once more to get
\begin{equation}\label{eq:cut334}
 -\int_{G(t)} J\cdot\nabla\chi\,dx
 =\int_{G(t)} P\big[(bR_F-\operatorname{div}((\sigma\sigma^{\mathsf T})R_F))\cdot\nabla\chi
             -\tfrac12 R_F (\sigma\sigma^{\mathsf T}):D_x^2\chi\big]\,dx .
\end{equation}
Integrals are spatial and the colon denotes entrywise contraction. No trace of $\nabla P$ is required.

First work near a regular face away from $S$. Multiply a smooth local test by $\psi(s/\varepsilon)$ for inward signed spatial distance $s$, with smooth $\psi$ zero up to one and one from two on. The time cutoff error vanishes since $|\partial_ts|$ is locally bounded and $R_F=O(s)$. At $x=z+sn(t,z)$ the volume element is $(1+O(s))\,ds\,d\mathcal H^{d-1}(z)$. Apart from the local test value the limiting face term in \eqref{eq:cut334}, with $u=s/\varepsilon$, is
\[
 -(\mathsf V\cdot n)\partial_nH_F\,(n^\top (\sigma\sigma^{\mathsf T}) n)\partial_n R_F
 \int_1^2\big(\psi'(u)+\tfrac12u\psi''(u)\big)\,du .
\]
Bounded gradients and $R_F/s\to\partial_nR_F$ justify domination. Terms with second derivatives of distance or mixed derivatives of the local test and cutoff are $O(\varepsilon)$. The integral is $1-1/2=1/2$.

Now sum a local partition for a time test times $\chi_\rho$. With $\delta_{G,S}^{\rm sing}(t,x)=\operatorname{dist}(x,S(t))$ we have $|R_F|\le C\delta_G^{\rm in}(t,x)\le C\delta_{G,S}^{\rm sing}(t,x)$ by the segment to a nearest point. The volume bound gives $O(\rho^{k-1})$ for cutoff errors in \eqref{eq:cut334} and $R_F P\partial_t\chi_\rho$. On the faces apply domination off the area-null exception. Thus $\mathcal J(t)=\int_{G(t)}R_F P\,dx$ has distributional derivative \eqref{eq:green-J}. This is an alternative to the second derivative hypothesis in Lemma~\ref{qlem:flux333}.

Between observations $\mathcal J$ is continuous. The face integral is absolutely integrable even across observations by applying $|R_F|\le\prod_{s_j<t}\|f_j\|_\infty R_0$ and its future analogue to normal difference quotients. For the volume term use the conditional expectation martingale of $F$ times survival. Before exit between observations it is the past product times $H_F(t,X_t)$. Interior stopping and It\^o's formula give noise coefficient $\nabla H_F^\top\sigma$ times the past product. After exit it vanishes and fixed observation times and the graph of exit have zero $dt\,dP$ measure. Square integrability of the bounded martingale and Cauchy--Schwarz give absolute integrability of covariation with the score (bound $|R_F|$ by the density weighted by the absolute past product). Thus the integrated volume term is $Z_\star\mathbb{E}_{Q_\star}[FS_{\mathsf V}]$.

At $s_j<T$, membership is locally stable in time for fixed spatial points off the section boundary, which has zero spatial volume. Only on the left of an observation write $\mathcal J=-\int_{G(s_j)} H_F\operatorname{div}(R_F\mathsf V)\,dx$. At each fixed time zero boundary values and bounded gradients give Lipschitz zero extensions. Use the original form on the right. Domination and $R_{F,+}=R_{F,-}f_j,H_{F,-}=f_jH_{F,+}$ leave $\int_{G(s_j)} R_{F,-} H_{F,+}\mathsf V\cdot\nabla f_j\,dx$ as the left limit minus the right. A terminal observation has zero directional derivative because $\mathsf V(T,\cdot)=0$ and remains in $H_F$ before $T$. Sum and divide by $Z_\star$, using vanishing at the ends of the time support. The ratio assertion follows from the same normal difference quotients and the Markov property.
\end{proof}

\begin{glem}[Exterior balls and inner layers]
\label{glem:layer337}
For a bounded relatively open tube satisfying \eqref{eq:ball337}, ${\delta_G^{\rm in}}$ is $L$-Lipschitz in time and slice boundaries have uniformly bounded area. For $D_a(t)=\{x:0<{\delta_G^{\rm in}}(t,x)\le a\}$ one has $|D_a(t)|\le Ca$. For a space-time compact set $C_0$ with $\mathcal H^{d-1}$-null slices almost everywhere and fixed $b>0$,
\begin{equation}\label{eq:layer337}
 \int_0^T |\{x\in D_{ba}(t):\operatorname{dist}((t,x),C_0)\le ba\}|\,dt=o(a).
\end{equation}
\end{glem}
\begin{proof}
Take $L|s-t|<\rho/2$. For $x\in G(t)$ use the exterior ball at a nearest boundary point $z$ to get ${\delta_G^{\rm in}}(s,x)\le |x-z|+L|s-t|$. For $x\notin G(t),x\in G(s)$ apply the bound at a boundary point on the vertical time segment. Interchange times and subdivide.

Group spatial boundary points by cells of diameter at most $\rho/4$ and finitely many caps $|\nu-e|\le1/4$. Applying the two exterior balls to points $z,y$ of one group gives
\[
 |(y-z)\cdot e|\le |y-z|/4+|y-z|^2/(2\rho)\le 3|y-z|/8 .
\]
Each piece lies on a uniformly Lipschitz graph over $e^\perp$ by Lipschitz extension. The number is uniformly bounded, giving the area bound. Vertical sections of each graph neighborhood of radius $a$ have length $O(a)$. After localization their projections lie in the projection at time $t$ of the $ba$ neighborhood of $C_0$. Its projected volume tends to zero almost everywhere by compactness and nullity of the projected slice. Apply dominated convergence to the finitely many fixed projections.
No time-measurable choice of graphs is needed. The left side is measurable by continuity of ${\delta_G^{\rm in}}$ and the majorant uses only slice volumes of compact sets under fixed projections. For $d=1$ a projection has measure zero if empty and one otherwise.
\end{proof}

\begin{qlem}[Linear decay of both killed factors]
\label{qlem:decay337}
For the diffusion starting at $a\in G(0)$ with free end and coefficients as in Section~\ref{subsec:face334}, condition \eqref{eq:ball337} alone on the tube gives $R_0+H_0\le C{\delta_G^{\rm in}}$ on compact interior time strips, initially spatially almost everywhere at each time for the forward density.
\end{qlem}
\begin{proof}
A large fixed enclosing ball bounds the forward density on the enlarged strip by its killed kernel, and the future factor is at most one. Fix a time $t$ in the strip and a boundary point $z$, and put $c=z+\rho\nu$. Work up to time $h$ to either side, uniformly smaller than half the clearance to the endpoints with $Lh<\rho/2$. Remove $\overline B(c,\rho-L|s-t|)$ from the large ball, chosen to contain all these balls strictly. The comparison domain is smooth on each side separately (use components in dimension one) and contains the original open slices.

Evolve a constant upper bound for the past density at $t-h$ forward and one at $t+h$ backward in the comparison domains. The Markov property gives upper bounds for $R_0,H_0$, respectively. In elapsed time $u\in[0,h]$ toward $t$ the generators are $L_s^*,L_s$, respectively. Multiply by $e^{-Ku}$ for a common upper bound $K\ge0$ on the zeroth order terms and denote the resulting operator by $\mathcal L_u$.
\[
 d(u,y)=|y-c|-\rho+L(h-u),\qquad
 W(u,y)=1-e^{-k d(u,y)}+1-u/h .
\]
On $0<d<1/k$, $|\nabla d|=1$ and second derivatives are uniformly bounded. With ellipticity constant $\lambda_{\rm ell}$,
\[
 (\partial_u-\mathcal L_u)W
 \ge e^{-kd}(\lambda_{\rm ell} k^2/2-Ck)-1/h\ge0
\]
for a common sufficiently large $k$. The maximum principle bounds the solutions uniformly, so a constant multiple of $W$ dominates initially and at $d=1/k$, while the data vanish at $d=0$. Approximate constant initial data from below by smooth interior cutoffs. At $u=h$ this gives the bound $C|y-z|$, using boundedness outside the collar. Take the infimum over a countable dense subset of the boundary at each time.
In both directions $d_u=-L$ and $|D_y^2d|\le C/\rho$. The adjoint drift is $\operatorname{div}(\sigma\sigma^{\mathsf T})-b$ and the potential is $\tfrac12\sum_{i,j=1}^d\partial_{ij}(\sigma\sigma^{\mathsf T})_{ij}-\operatorname{div}b$, uniformly bounded over centers. Leave fixed clearance to the outer sphere. Spatial exceptions in density comparisons are combined countably at each time, without assuming a single exceptional set for all times.
\end{proof}

\begin{proof}[Proof of Theorem~\ref{thm:intrinsic337}]
Lemma~\ref{qlem:decay337} and bounded observations give $|R_F|+|H_F|\le C_F{\delta_G^{\rm in}}$. Use a large fixed ball for interior comparison. At regular points use a smooth comparison domain agreeing locally. Indeed in graph coordinates modify the boundary of a tangent ball by adding a smooth cutoff times the difference of the prescribed and ball heights. Shrink the patch and time interval to make the displacement small and cut it off also in height, keeping the vertical derivative of the map positive. This diffeomorphism constructs only the comparison kernel.

\emph{Interior equations.} Stopped It\^o testing gives the forward equation for the past. For the future write $H_F(t)=P^G_{t,t+h}H_F(t+h)$ between observations. From compact interior test support the probability of reaching the boundary in time $h$ is $O(h^2)$ by bounded coefficients and the fourth moment maximal inequality. In the tested integral the error of using the comparison kernel instead of $P^G$ therefore vanishes even after division by $h$. For a smooth interior test $\phi$,
\[
 P_{t,t+h}^*\phi(t)-\phi(t+h)
 =\int_t^{t+h} P_{v,t+h}^*(L_v^*\phi(v)-\partial_v\phi(v))\,dv .
\]
Differentiate at the lower endpoint and integrate by parts. Here $P$ acts by the comparison kernel and the adjoint is spatial for Lebesgue measure. Applying the same identity to the smooth test on the right and using $L^1$ contraction gives an $O(h^2)$ remainder in the first-order expansion. Integrating in space-time yields the backward equation in distributions. On the open tube between observations apply Fact~\ref{fact:interior399} to $L_t^*-\partial_t$ and $L_t+\partial_t$. Set $A(t,x)=[(\sigma\sigma^{\mathsf T})(t,x)]^{1/2}$, the positive definite square root.
It is smooth by the implicit function theorem since $H\mapsto A(t,x)H+HA(t,x)$
is invertible on symmetric matrices (in an eigenbasis its multipliers are sums of two positive eigenvalues).
In each case subtracting the sum of the squares of $2^{-1/2}A_{\cdot j}(t,x)\cdot\nabla_x$ for $1\le j\le d$ leaves a smooth first-order operator with time coefficient $-1$ or $1$, respectively, and a smooth potential. Uniform ellipticity supplies all spatial directions. This interior argument requires no boundary regularity. Versions agree at each time by continuity against interior tests for the past, and by the Markov property for the future at a sequence of later times decreasing to the given time where the smooth version agrees almost everywhere in space, using transition densities and path continuity.

Extend $H_F$ by zero in the remaining part of the comparison domain for this test. The two transitions can differ only on paths exiting the original domain by $t+h$. Initial data for a density across an observation are determined weakly by testing the continuous paths against interior functions with that observation included.

\emph{Gradient bounds.} Compose the two endpoint gradient estimates of Lemma~\ref{lem:kernel-gauss} at the midpoint. One derivative at each end of $p$ is bounded by a Gaussian kernel bound times the reciprocal time difference. Here $p$ denotes the chosen comparison kernel. Use the time bound of Lemma~\ref{glem:layer337}. Thus for small $\delta_G^{\rm in}(t,x)$ the distance on the following cylinder is between $\delta_G^{\rm in}(t,x)/2$ and $2\delta_G^{\rm in}(t,x)$. Use a smooth cutoff $\eta$ in an interior cylinder of spatial radius $\delta_G^{\rm in}(t,x)/4$ and time width $c_0\delta_G^{\rm in}(t,x)^2$, one on the half cylinder. Fix $c_0$ and avoid strip ends and observations. In the respective equations for $U=R_F,H_F$ the source for $\eta U$ takes the form
\[
 \begin{gathered}fU+\operatorname{div}(G_\eta U),\\ |f|\le C \delta_G^{\rm in}(t,x)^{-2},\quad |G_\eta|\le C \delta_G^{\rm in}(t,x)^{-1}.\end{gathered}
\]
Explicitly the pairs $(f,G_\eta)$ for $(\partial_t-L_t^*)(\eta R_F)$ and $(\partial_t+L_t)(\eta H_F)$ are respectively
\[
 \begin{aligned}
 &(\partial_t\eta+b\cdot\nabla\eta+\tfrac12 (\sigma\sigma^{\mathsf T}):D^2\eta,-(\sigma\sigma^{\mathsf T})\nabla\eta),\\
 &(\partial_t\eta+b\cdot\nabla\eta-\tfrac12 (\sigma\sigma^{\mathsf T}):D^2\eta
 -(\operatorname{div}(\sigma\sigma^{\mathsf T}))\cdot\nabla\eta,(\sigma\sigma^{\mathsf T})\nabla\eta).
 \end{aligned}
\]
Divergence acts on columns. When the cutoff persists at a time endpoint, retain the comparison evolution of the initial or final data. At an interior observation the forward right initial value follows by bounded convergence against interior tests. Paths surviving through that time survive for a further positive interval, and paths exiting exactly then do not contribute to interior tests.
Indeed rewrite the cross term $\nabla\eta\cdot (\sigma\sigma^{\mathsf T})\nabla U$ in divergence form. In the time integral representation with the comparison kernel transfer the divergence to the kernel and differentiate once at the evaluation point. Cutoff derivatives are separated by at least $c \delta_G^{\rm in}(t,x)$ in space or $c \delta_G^{\rm in}(t,x)^2$ in time. The absolute integral of the order $j=1,2$ kernel is at most $C \delta_G^{\rm in}(t,x)^{2-j}$ by integrating $v^{-j/2}e^{-c \delta_G^{\rm in}(t,x)^2/v}$ for small time differences $v$ and $v^{-j/2}$ for the remainder. Since $|U|\le C \delta_G^{\rm in}(t,x)$, gradients are uniformly bounded. Use a fixed radius in the interior.

\emph{Faces and observations.} Near a relative interior point of a face the tube agrees locally with the corresponding comparison domain. Use a fixed cutoff there equal to one near the point. The same representation holds for cutoffs reaching the face. Indeed first remove a strip of inward distance $\varepsilon$ and then let its width vanish. At a fixed interior evaluation point the kernel on that layer is $O(\varepsilon)$ and the source gradient of the kernel is $O(1)$ by spatial separation for short times. Since $U=O(\varepsilon)$ and layer volume is $O(\varepsilon)$, extra terms vanish as $O(\varepsilon)$. The remaining cutoff derivatives are separated from the evaluation neighborhood. Continuity of the endpoint gradients and midpoint composition extend the gradient continuously to the face. Tangential components vanish by the zero boundary value.
Omitting the relevant observation continues $R_F$ on the left and $H_F$ on the right. Path continuity gives the value of $H_{F,-}$ over short times. For $R_{F,+}$ evolve the interior initial density $f_jR_{F,-}$. Apply the adjoint identity above to the initial value localized by an interior cutoff. Terms differentiating the cutoff vanish by spatial separation. Indeed for smooth compact interior data the uniform error is $O(h)$ by the spatial integral bound for the kernel. This verifies the conditions on observed factors.

\emph{Flux at the singular set.} On a compact interior strip away from observations use the interior identity in the proof of Theorem~\ref{thm:face334} with a time test and
\[
 \chi_a=\psi(({\delta_G^{\rm in}}*\varphi_{\kappa a})/a),
\]
Here $\varphi$ is a nonnegative smooth space-time mollifier supported in the unit ball and $\psi$ is as in that proof. By Lemma~\ref{glem:layer337} choose $\kappa$ small and fixed to bound the convolution error by $a/4$. The cutoff is supported inside and its derivatives are confined to $D_{3a}(t)$, with first derivatives $O(a^{-1})$ and second spatial derivatives $O(a^{-2})$. Near each regular point ${\delta_G^{\rm in}}$ is smooth on the inner collar. The convolution ball stays inside on the derivative support, so first derivatives of the mollified distance converge uniformly there and second derivatives are bounded. With a symmetric mollifier the local distance error is $O(a^2)$, yielding the same coefficient $-1/2$ in normal coordinates in \eqref{eq:cut334}.

The integral of $R_F P\partial_t\chi_a$ is $O(a)$. By \eqref{eq:cut334} and linear decay the remaining boundary integrands are bounded by $C a^{-1}\mathbf1_{D_{3a}(t)}$. Restrict to the $\eta$ neighborhood of the compact singular part $C_0$ in the strip. Let $\mathcal E$ be the finite set of cap centers used in the proof of Lemma~\ref{glem:layer337}. The projection estimate of Lemma~\ref{glem:layer337} bounds the absolute integral by a constant times
\[
 \sum_{e\in\mathcal E}\int_0^T\mathcal H^{d-1}
 \big(P_{e^\perp}\{x:\operatorname{dist}((t,x),C_0)\le\eta\}\big)\,dt .
\]
This vanishes uniformly in $a$ as $\eta\downarrow0$. Localize the integrands after differentiation and first take $a\downarrow0$ on compact parts away from the singular set. Use the area bound and dominated convergence for the limiting surface integral as well. At observations, even at exterior points of unstable membership, continuity of ${\delta_G^{\rm in}}$ and linear decay force the extended products to tend to zero (use $H_F$ on the left and $R_F$ on the right). The covariation and jump calculations at the end of the proof of Theorem~\ref{thm:face334} apply.
\end{proof}

\begin{proof}[Proof of Corollary~\ref{thm:inter335}]
Every space-time boundary point belongs to all closed slices with at least one active face. Compactness gives a common exterior radius for the smooth moving domains. With $L$ bounding the time derivatives of their maps, every point at $s$ lies within $L|s-t|$ of the image at $t$ of the same reference point. One active face gives \eqref{eq:ball337}. A single active face implies regularity, so the exceptional overlaps cover the singular set. Apply Theorem~\ref{thm:intrinsic337}.
\end{proof}

\begin{proof}[Proof of Corollaries~\ref{cor:box334} and~\ref{cor:walls335}]
Keep the initial relative positions $\lambda_i=(a_i-l_i(0))/(r_i(0)-l_i(0))$ and put $g_i(t)=(1-\lambda_i)l_i(t)+\lambda_i r_i(t)$. This center stays uniformly clear of all walls. With a fixed small radius apply Lemma~\ref{qlem:tube333} on sufficiently short equal intervals and multiply the lower bounds by the Markov property to obtain $Z_\star>0$.
For each wall let $s$ be the inward height from that wall and $y$ the fixed tangential coordinates. Use the domain
\[
 (s-M)^2+\zeta(|y|^2)<M^2 .
\]
Choose $2M$ larger than the maximum width over all times and $\zeta$ smooth and zero on a range covering a neighborhood of all tangential projections of the box, then increasing to infinity with positive derivative. The defining gradient never vanishes on the boundary. This domain translates with its wall, contains the box and lies in the corresponding supporting half-space. Thus the intersection is exactly the original box, and likewise for closures. Multiple faces have codimension at least two, so Corollary~\ref{thm:inter335} applies.
\end{proof}

\begin{proof}[Proof of Theorem~\ref{thm:common336}]
For an orthonormal basis $v_j$ of $V$ set $k_j(t)=tv_j$. Enumerate as $(h_i)_{i\ge1}$ the rational span of these paths and the piecewise linear paths starting at zero with rational knots in units of $T$ and rational basis coordinates. Put
\[
 \lambda=\sum_{i\ge1}\frac{2^{-i}|B_{h_i}^{K(G)}|}{1+\|h_i\|_{H_V}},
 \qquad b_w(h_i)=\frac{dB_{h_i}^{K(G)}}{d\lambda}(w).
\]
By Corollary~\ref{cor:semi335}, $\lambda$ is finite. Off one null set $b_w$ is rational linear and nonzero. Whenever $b_w(h)\ne0$, $w$ is an essential jump along $h$, with sign given by the left minus right trace in \eqref{eq:jumps334}. Indeed the two averages
\[
 m\int_0^{1/m}\mathbf1_{K(G)}(w\pm sh)\,ds
\]
separate the two signs by Borel sets in the limit. Thus the assertion holds for each variation measure and simultaneously on the countable span.

For the paths under consideration $w\in\partial K(G)$ and $w(0)=x$ by preservation along lines. Contact times form a nonempty compact set. If an invariant condition fails at any such $t$, sufficiently small shifts of either sign fail in every direction, a contradiction. Approximation by surviving paths and continuity therefore give equality in some graph. With its Lipschitz constant $L$ put
\[
 C_e=\{u\in V:u\cdot e+L|u-(u\cdot e)e|<0\}.
\]
If $h(t)\in C_e$, positive shifts fail, hence $b_w(h)\ge0$. Choose an enumerated $k$ with an open ball of radius $a>0$ about $k(t)$ in this cone. Applying the sign rule to $ck\pm h$ for rational $c>|h(t)|/a$ gives
\[
 |b_w(h)|\le a^{-1} b_w(k)|h(t)|.
\]
Continuous extension from the dense rational space of values gives $b_w(h)=a_t\cdot h(t)$ with $0\ne a_t\in V$. Two distinct times contradict density in $H_V$ since their values can be prescribed independently. At a graph differentiable as stated, the same sign test holds on the entire strict outward half-space, making $a_t$ a positive multiple of its outward normal.

First contact $r$ is measurable by projecting the closed contact relation over compact time intervals. With $v_{\rm nor}(w)=\sum_{j=1}^{\dim V} b_w(k_j)v_j$ put
\[
 N_V=v_{\rm nor}(w)/|v_{\rm nor}(w)|,\qquad d\Gamma_V=r^{-1}|v_{\rm nor}(w)|\,d\lambda .
\]
It suffices to bound $\int_{\PathSp{[0,T]}} r^{-1}d|B_{k_j}^{K(G)}|$ for each $j$. On the layer $O_n\setminus O_{n-1}$ from the proof of Theorem~\ref{thm:atlas334} put $\delta=T2^{-n}$ and $I_l=[l\delta,(l+1)\delta]$. Only graph jumps on intervals containing $r$ need be counted. Indeed on other closed intervals all local constraints persist by openness, and invariant conditions do not change. Take the trace difference of the remaining finite product. This comparison holds as measures on each assignment, so disjointize the assignments and count each graph once per interval.
For each direction use the same disintegration for every comparison. An endpoint shared by two closed intervals may be counted twice. On the open set $p_y>0$ a locally BV indicator is almost everywhere constant on short intervals on either side of each jump, independently of its point value.

Choose $1/\alpha<q<p/2$. On this layer $1+[w]_\alpha\ge c2^{n\alpha}$. For $l\ge1$ use $r^{-1}\le(l\delta)^{-1}$. For $l=0$ an interior space-time neighborhood of the starting point gives $r^{-1}\le C(1+[w]_\alpha)^{1/\alpha}$. Thus by \eqref{eq:tail334} the layer contributes at most
\[
 C\left(2^{-n\alpha(q-1/\alpha)}
 +\delta^{-1}2^{-n\alpha q}\sum_{l=1}^{2^n-1}l^{-1}\right)
 \le C'(1+n)2^{n(1-\alpha q)}.
\]
This is summable. Uniform convergence and Corollary~\ref{cor:semi335} now extend the identity to all directions. The density of $M_{K(G)}$ is $s\mapsto(s\wedge r)N_V$. Its norm gives \eqref{eq:common336} and uniqueness.
\end{proof}

\begin{proof}[Proof of Corollary~\ref{cor:identify336}]
Apply the coefficient criterion following Theorem~\ref{thm:project332}. Each wall is a coordinate graph or invariant. By Theorem~\ref{thm:common336} only visible open faces carry contacts and $N_V=-n$. For $\mathsf V(t,x)=\phi(t)v$ with $\phi\in C_c^\infty(0,T)$ and $v\in V$, covariance invariance gives \eqref{eq:CP} and \eqref{eq:score} gives the same score. Multiplying \eqref{eq:face334} by $Z_\star$ and comparing yields on interior time
\[
 r_\#(FN_V\Gamma_V)(dt)=
 \left(\int_{\partial G(t)}-P_V n(t,z)L_F(t,z)\,d\mathcal H^{d-1}(z)\right)dt .
\]
This is an equality of locally finite measures, irrespective of the values of the density at observation times. To locate contact, partition a compact interior time strip and replace $F$ by $F f(X_s)$ on each $(s,u]$, with $f\in C_b^\infty$. For $s<t\le u$, $\Delta=t-s$, $x=z+\varepsilon n$, the Markov property and bounded observations give, with the comparison kernel of the face,
\[
 |R_{F f(X_s)}(t,x)-f(z)R_F(t,x)|
 \le C\int_{G(s)} R_0(s,y)|y-z|p_i(s,y;t,x)\,dy .
\]
Here $R_0,H_0$ denote the empty-product factors. Bounded wall speeds give $R_0(s,y)\le C(|y-z|+\Delta)$. The final distance factor in Lemma~\ref{lem:kernel-gauss} is at most $C\varepsilon/\sqrt\Delta$. Divide by $\varepsilon$ and let it decrease to zero at fixed $\Delta$. Gaussian integration bounds the upper limit by
\[
 C\Delta^{-1/2}(\Delta+\Delta^{3/2})\le C'\sqrt\Delta .
\]
The future factor is unchanged and $|\partial_nH_F|\le C\partial_nH_0\le C'$. Thus after integration the error relative to multiplying the density by $f(z)$ is bounded by a constant times the square root of the mesh. Apply bounded convergence on continuous paths on the left. Taking the same limit against any continuous time test identifies the space-time vector measures by product tests. Taking the scalar product with $-n$ separately on each visible open face yields \eqref{eq:identify336}. Compare with $F=1$ and disintegrate the finite measure on continuous paths.
To check cancellation at partition points, restrict each signed path component to a fixed interior contact time. The time identity gives zero against every product test. Smooth products at rational times determine finite measures on continuous paths, so every component vanishes and unit length excludes an atom of the contact time under $\Gamma_V$.
\end{proof}

\begin{proof}[Proof of Theorem~\ref{thm:avoid337}]
Fix a compact subset $C_0$ of $D$ on a compact interior time strip. Let $E_a$ denote survival together with $|X_t-z|\le a$ for some $(t,z)\in C_0\cap\Sigma_G$. We claim
\begin{equation}\label{eq:small337}
 \mu(E_a)=o(a).
\end{equation}
Indeed a visit at $t$ is seen in every window $[u,u+a^2]$ for $t-a^2\le u\le t$. Integrate the probability of such a visit and full survival over $u$ and divide by $a^2$ for an upper bound. Split $\sup_{u\le v\le u+a^2}|X_v-X_u|$ into ranges $[ja,(j+1)a)$, $j\ge0$. For small $a<1$, Lemma~\ref{glem:layer337} bounds ${\delta_G^{\rm in}}$ at both ends and the distance of $(u,X_u)$ from $C_0$ by $b_ja$, where $b_j=(3+L)(j+1)$.

Bounded drift and quadratic variation at most $Ca^2$ per martingale coordinate give conditional probability at most $C e^{-cj^2}$ for the oscillation range alone by the exponential maximal inequality with both signs. Use the Markov property at both endpoints and Lemma~\ref{qlem:decay337} for the past density and future survival probability to get
\[
 \mu(E_a)\le C\sum_{j\ge0} b_j^2 e^{-cj^2}
 \int_0^T|\{x\in D_{b_ja}(u):
 \operatorname{dist}((u,x),C_0)\le b_ja\}|\,du .
\]
The two linear factors cancel the inverse window length. The integral is $o(a)$ for fixed $j$ by \eqref{eq:layer337} and uniformly $O(b_ja)$, proving \eqref{eq:small337}. For contact at $T$ alone, the forward proof of Lemma~\ref{qlem:decay337} applies through $T$, giving mass $O(a^2)$ on $D_a(T)$.

On a line in a nonzero direction $h$ consider jumps with $\pi(w)\in C_0$. Almost every point on the surviving side within parameter distance $\varepsilon$ belongs to $E_{\varepsilon\|h\|_\infty}$. Indeed the jump path is a limit of surviving paths, so the contact lies in $\Sigma_G$ and the shift at that time is at most $\varepsilon\|h\|_\infty$. On each line the one-sided intervals for any finite selection are disjoint for small widths. Continuity of $p_y$ bounds the lower limit of the conditional probability divided by $\varepsilon$ from below by the sum of the selected density values. Take all jumps and apply Fatou's lemma and \eqref{eq:jumps334} to obtain
\[
 |B_h^{K(G)}|(\pi^{-1}C_0)
 \le\liminf_{\varepsilon\downarrow0}
 \varepsilon^{-1}\mu(E_{\varepsilon\|h\|_\infty})=0 .
\]
The terminal case is identical. Using $k_j$ of Theorem~\ref{thm:common336} gives $r\Gamma_V\le\sum_{j=1}^{\dim V}|B_{k_j}^{K(G)}|$. Now use $r>0$ and inner regularity of the image measure. Finally the spatial nondifferentiability set on each graph has zero area per time by Rademacher's theorem and the Lipschitz graph map (trivial for a zero-dimensional base). Differentiability is Borel by rational differences and countable remainder tests. Take the first applicable active graph in the finite cover. Its normal within $V$ gives $N_V$ by Theorem~\ref{thm:common336}.
Only starts $u\in[0,T-a^2]$ whose windows meet the chosen strip are used. Both endpoints stay on a fixed enlarged interior strip for small $a$. Bound the terminal survival factor uniformly on the visit and oscillation event before applying the conditional oscillation estimate. No independence is used. Visits are measurable by minimization over compact sets.
\end{proof}

\begin{qlem}[Short-time bounds in both directions in the same tube]
\label{qlem:dual338}
Let $\mathcal D_G$ be a bounded relatively open tube in $[0,T]\times\mathbb R^d$. Assume that $b(t,x)$ and $\sigma(t,x)$ are smooth and bounded with bounded derivatives and that $\sigma(t,x)\sigma(t,x)^{\mathsf T}$ is uniformly elliptic. Starting at time $t$, in the direction $s=t\pm u$ use local covariance $(\sigma\sigma^{\mathsf T})(s,y)$ and drift
\[
 b_+=b,\qquad b_-=\operatorname{div}(\sigma\sigma^{\mathsf T})-b,\qquad
 c_-=\tfrac12\sum_{i,j=1}^d\partial_{ij}(\sigma\sigma^{\mathsf T})_{ij}-\operatorname{div}b .
\]
Write $p_\pm(t,x;h)$ for their probabilities of survival for time $h$. For $h>0$ the first bound below requires only $t+h\le T$ and the second only $t-h\ge\eta>0$ (so it includes $t=T$). We have
\[
 H_0(t,x)\le p_+(t,x;h),\qquad
 R_0(t,x)\le C_\eta e^{h\|c_-\|_\infty}p_-(t,x;h)
\]
with the latter inequality spatially almost everywhere for each $t$.
\end{qlem}
\begin{proof}
The first bound shortens survival. For the second kill on a fixed large ball enclosing the tube. The past density at $t-h$ is at most $C_\eta$ by the ball kernel. The Lebesgue adjoint of the ball evolution runs from the final time backwards with drift $b_-$, killing at the sphere and weight $\exp(\int_{t-h}^{t} c_-\,du)$. Indeed
\[
 L_s^* f=\tfrac12 (\sigma\sigma^{\mathsf T}):D^2 f+b_-\cdot\nabla f+c_- f .
\]
Apply It\^o's formula with this weight to the forward solution for smooth interior initial data evaluated along the backward process. Use zero boundary values and boundedness on removing interior stops. Uniqueness of measures extends the identity to bounded Borel tests. Repeated duality between finitely many inspections reverses the order of product tests. Cylinders generate the Borel field of continuous paths, so the identity holds for survival throughout the interval, without equating it to inspection at dense times. Bound the initial density and the weight from above.
For the killed ball evolution $P^B$ and weighted backward evolution $\widehat P^B$, the time order for $l<u<t$ is
\[
 \int_{B} f P^B_{l,u}(g P^B_{u,t}h)\,dx
 =\int_{B} h\,\widehat P^B_{t,u}(g\,\widehat P^B_{u,l}f)\,dx .
\]
The weight is the product over both intervals with no density ratio.

\end{proof}

\begin{proof}[Proof of Theorem~\ref{thm:vertex338}]
For $p=y-v(s)$ use its length $q$ in the fixed metric $[(\sigma\sigma^{\mathsf T})(t_0,v(t_0))]^{-1}$ and signed angle $\theta$ from the sector bisector. Choose $\alpha<\beta<\pi/\omega_0$ and put
\[
 U(p)=q^\alpha\cos(\beta\theta).
\]
On a slightly enlarged sector $U\asymp q^\alpha$ and $|D^jU|\le Cq^{\alpha-j}$ for $j=1,2$. An orthonormal basis $e_i$ for this metric satisfies $\sum_{i=1}^2 e_i e_i^\top=(\sigma\sigma^{\mathsf T})(t_0,v(t_0))$, so polar differentiation gives
\[
 \tfrac12 (\sigma\sigma^{\mathsf T})(t_0,v(t_0)):D^2 U
 =-\tfrac12(\beta^2-\alpha^2)q^{\alpha-2}\cos(\beta\theta).
\]
Only the test function is evaluated this way. The inverse defining the metric exists by ellipticity even for $d_{\mathrm W}>2$. Restrict $s$ near $t_0$ and $q<R$. By continuity the time width and $R$ can be chosen so the $(\sigma\sigma^{\mathsf T})(s,y)-(\sigma\sigma^{\mathsf T})(t_0,v(t_0))$ error costs at most half the strict negative term. In either direction of Lemma~\ref{qlem:dual338}, the drift of $U(Y_u-v(s))$ in elapsed time $u$ is bounded by
\[
 -c q^{\alpha-2}+C(1+|\dot v(s)|)q^{\alpha-1}
 \le -c' q^{\alpha-2}+B(s)U,\qquad
 B(s)=C'(1+|\dot v(s)|^2).
\]
The last step is Young's inequality. Restrict $t$ further so that a common $h>0$ stays in the neighborhood in both directions. Stop at $\tau$, the first of time $h$, exit from the tube and $q=R$, initially stopping also at $q=\varepsilon$ to avoid zero. By It\^o's formula with an absolutely continuous finite variation term,
\[
 e^{-\int_0^u B(t\pm l)\,dl}U(Y_u-v(t\pm u))
 +c'\int_0^u e^{-\int_0^w B(t\pm l)\,dl}q_w^{\alpha-2}\,dw
\]
the stopped expectation is at most the initial value, where $q_w$ denotes the length at elapsed time $w$. The vertex is outside the open tube, so continuity permits removal of the extra stop by Fatou's lemma with $U(0)=0$. For fixed $\varepsilon>0$ the stopped stochastic integrand is bounded. On an enlarged compact strip $J^\prime$ containing these intervals the exponential is bounded below by $\exp(-C^\prime(|J^\prime|+\|\dot v\|_{L^2(J^\prime)}^2))$ in both directions. On $q_\tau=R$ the first term is at least $c_R>0$, and on $\tau=h$ the second is at least $c_h>0$. Survival implies one of these events. Both probabilities are thus bounded by $C q_0^\alpha$.

Apply Lemma~\ref{qlem:dual338} and boundedness farther out. The interior equation argument in Theorem~\ref{thm:intrinsic337} supplies the continuous interior version, removing the spatial exception. Cover the compact strip by finitely many smaller time neighborhoods, each with its own frozen metric. Take the smallest exponent after obtaining the stopped estimates on all of them.
\end{proof}

\begin{proof}[Proof of Corollary~\ref{cor:vertex338}]
Use the same exponent on a slightly larger strip by the open finite cover. In a window of length $a^2$ from the proof of Theorem~\ref{thm:avoid337}, the vertex moves by at most $a\|\dot v\|_2$. On a visit with oscillation in $[ja,(j+1)a)$ both endpoints are within $C(j+1)a$ of their respective vertices. The starting area is at most $C(j+1)^2a^2$. Using \eqref{eq:vertex338} at both ends gives the bound
\[
 C a^{-2}\sum_{j\ge0}e^{-cj^2}((j+1)a)^{2+2\alpha}
 =O(a^{2\alpha})=o(a).
\]
Apply the same one-sided interval argument on slices to the vertex graph and exhaust $I$ by compact strips.
\end{proof}

\begin{proof}[Proof of Corollary~\ref{cor:edge338}]
Continuity of the two rays gives \eqref{eq:sector338} in a slightly enlarged sector. Use a cylinder of radius $l=\kappa r$ and time length $l^2$ at $z$. Separation of angles and nonincident edges on the strip permits a common small $\kappa$ with only this edge present. Indeed the other incident edge is at distance at least $cr$ and endpoints move by $O(l^2)$. Write $n$ for the inward normal. In either direction, bounded velocities of the edge and its orientation give a common $M$ such that at surviving points in the cylinder
\[
 d(u,y)=n\cdot(y-z)+Mu\ge0 .
\]
Use the following function of elapsed time and position,
\[
 W(u,y)=C_0(1-e^{-d(u,y)/l})+
 (|y-z|^2+u)/l^2 .
\]
Since $0\le d/l\le2$, the first drift is at most $C_0(C/l-c/l^2)$ and the remaining drift is at most $C'/l^2$. For small $l$ and large $C_0$ this gives a stopped supermartingale. It is at least one on the spatial or time end of the cylinder. Starting at $x=z+\varepsilon n$, $0<\varepsilon<l$, the probability of reaching either end before killing is at most $C\varepsilon/l$.

Survival for fixed $h>l^2$ in Lemma~\ref{qlem:dual338} requires survival after reaching the cylinder end. The distance to the vertex there is $O(r)$ and at least $h/2$ time remains. The strong Markov property and the probability bound in the proof of Theorem~\ref{thm:vertex338} supply a further factor $Cr^\alpha$. Thus $R_0+H_0\le C\varepsilon r^{\alpha-1}$. For the past use the bound with $W(0,x)$ throughout a neighborhood and then continuity to remove spatial exceptions.

Near a fixed open-edge point this estimate from nearest edge points gives linear decay in distance. The local regular-face cutoff proof of Theorem~\ref{thm:intrinsic337} yields traces between observations. Dominate by the product of observation norms before taking difference quotients and integrate $r^{2\alpha-2}$ along both edges.
Choose cylinders on a slightly smaller finite cover of vertex neighborhoods so $l^2<h/2$ and the stopping times stay in the valid strips. The uniform estimate as $r\downarrow0$ is for the normal derivative multiplied by $r^{1-\alpha}$.
\end{proof}

\begin{proof}[Proof of Corollary~\ref{cor:join338}]
Disintegration on continuous paths is supported on the fibers of $\pi$ almost everywhere. On $L_1>0$ both inward derivatives for the empty product are positive. The past ratio conditions by the surviving density at $x_\varepsilon$, and the future ratio conditions on survival from $x_\eta$. Both numerators and denominators vanish at the boundary. Dividing by the respective distances gives ratios of normal derivatives. Cancel the covariance factor in $L_{F_-F_+}/L_1$ of Corollary~\ref{cor:identify336} to obtain \eqref{eq:join338}. Taking one test equal to one gives the marginals.

Take all finite products of sines and cosines at rational frequencies at rational times and $T$, and discard one countable union of exceptions over all splits. Coincidences with observation times may be discarded. On each remaining fiber continuity and uniqueness of characteristic functions determine both laws, and a monotone class argument gives independence. The value at $t$ is fixed. This argument neither needs a separate weak convergence theorem nor infers tightness from finite-dimensional convergence.
For each split restrict the identity to times between the last past and first future observation. Exceptions refer to $L_1\,dt\,d\mathcal H^{d-1}$ and the argument does not prescribe laws on exceptional fibers.
\end{proof}

\begin{proof}[Proof of Theorem~\ref{thm:time339}]
Enlarge the strip slightly on both sides. Treat both survival probabilities of Lemma~\ref{qlem:dual338}. Start at $(t,x)$, take a nearest boundary point $z$ and an exterior center $c$ there. Write $s=t\pm u$. Since ${\delta_G^{\rm sgn}}(t,c)\le-\rho$, the ball of radius $\rho-\Delta_{G,t}^{\rm ball}(u)$ with this center stays outside at $s$, where one may take
\[
 \begin{gathered}\Delta_{G,t}^{\rm ball}(u)=I_G^{(m)}(t,t\pm u)=\int_0^u m_G(t\pm l)\,dl
 \\\text{or}\qquad \Delta_{G,t}^{\rm ball}(u)=\overline{M}_G(t)u\quad(\overline{M}_G(t)<\infty).\end{gathered}
\]
For either sign, the first choice has derivative $m_G(t\pm u)$ for almost every $u$. In the backward direction the lower integration limit is $t-u$, so its derivative contributes a positive sign. The second choice follows from $I_G^{(m)}(t,t\pm u)\le(\overline{M}_G(t)-1)u$ whenever $\overline{M}_G(t)<\infty$. Put $d(u,y)=|y-c|-\rho+\Delta_{G,t}^{\rm ball}(u)$. During survival $d>0$, and $d(0,x)\le{\delta_G^{\rm in}}(t,x)$. While $\Delta_{G,t}^{\rm ball}(u)\le\rho/2$, the distance process has quadratic variation rate at least the ellipticity constant $\lambda_{\rm ell}$ and drift bounded above by $C+\partial_u\Delta_{G,t}^{\rm ball}(u)$.

For the linear estimate take the second choice and $\ell=c_0/\overline{M}_G(t)$. Stop at $\ell^2$, at $d=\ell$ or on exit. Take $c_0$ small relative to the strip clearance and $\rho$, so $\overline{M}_G(t)\ell^2\le\rho/2$. The case $d(0,x)\ge\ell$ is immediate. Otherwise
\[
 W(u,y)=C_1(1-e^{-d(u,y)/\ell})+u/\ell^2
\]
has drift bounded above by
\[
 \ell^{-2}\{1+C_1 e^{-d/\ell}[(C+\overline{M}_G(t))\ell-\lambda_{\rm ell}/2]\}\le0
\]
by first decreasing $c_0$ and then increasing $C_1$. At stopping the value is at least one on survival to $\ell^2$ and nonnegative on exit. Survival probability is at most $C_1d(0,x)/\ell$.

For all times use the first $\Delta_{G,t}^{\rm ball}$ and choose a common short $h>0$ by $\Delta_{G,t}^{\rm ball}(u)\le\sqrt u\|m_G\|_2$. If $d(0,x)\ge1$ the desired probability bound is immediate. Otherwise, until the first of $d=1$, exit and $h$, the drift of $d^\gamma$ is at most
\[
 -\tfrac12\lambda_{\rm ell}\gamma(1-\gamma)d^{\gamma-2}
 +\gamma(C+m_G(s))d^{\gamma-1}
 \le -c_\gamma d^{\gamma-2}+C_\gamma(1+m_G(s)^2)d^\gamma .
\]
The exponential factor and lower stop of Theorem~\ref{thm:vertex338} give probability at most $C d(0,x)^\gamma$. Reaching distance one bounds the terminal term below, and reaching time $h$ bounds the integral term below. Apply Lemma~\ref{qlem:dual338} in both estimates and extend the almost everywhere past bound by interior continuity.

For the square bound on $\mathcal M$, at each point with $\mathcal M f>b$ an interval still has average above $b/2$ after retaining only $|f|>b/2$. Cover any compact subset by finitely many such intervals and greedily keep disjoint ones in decreasing order of length. Their triples cover the subset. Thus
\[
 |\{\mathcal M f>b\}|\le 6b^{-1}\int_{\{s\in\mathbb R:\,|f(s)|>b/2\}}|f(s)|\,ds .
\]
Integrate against $2b\,db$ and apply Fubini's theorem.
\end{proof}

\begin{proof}[Proof of Theorem~\ref{thm:trace339}]
\emph{Interior ball approximation.} Fix $1/2<\gamma<1$. The two tangent centers are in opposite directions from $z$. Write $B(c,a)$ for the interior ball, $c=z+an$. Fix $t$ with $\overline{M}_G(t)<\infty$. In each direction for small $u$,
\[
 B_u=B(c,a-\overline{M}_G(t)u)\subset G(t\pm u),\qquad
 y\in\partial B_u\ \Longrightarrow\
 {\delta_G^{\rm in}}(t\pm u,y)\le C_{t,z}(u+|y-z|^2).
\]
Inclusion follows from signed distance at the center. The estimate uses $2a\,n\cdot(y-z)=|y-z|^2+2a\overline{M}_G(t)u-\overline{M}_G(t)^2u^2$ and the upper bound $|y-z+\rho n|-\rho+\overline{M}_G(t)u$ from the exterior ball centered at $z-\rho n$, taking its positive part if needed.

Use the positive direction for $H_F$ and the negative direction for $R_F$. Denote the process in Lemma~\ref{qlem:dual338} by $Y$ and set $Z_u=\exp(\int_0^u c_\pm(t\pm l,Y_l)\,dl)$ with $c_+=0$. Choose $h_0$ avoiding observations and endpoints and retaining half of each radius. For exit time $\tau$ from $B_u$ put
\[
 U_h(x)=\mathbb{E}_x[Z_h U(t\pm h,Y_h)\mathbf1_{[0,\tau)}(h)],\quad 0<h\le h_0 .
\]
The interior equations and It\^o's formula express $U(t,x)-U_h(x)$ as the expected weighted exit value on $\tau\le h$. Estimate \eqref{eq:holder339} gives continuity of the zero extension when removing interior stops. Thus $U_h(x)\to U(t,x)$ in the interior. Each $U_h$ uses the kernel of the same smoothly shrinking family of balls, vanishes on the boundary and has continuous gradient up to it. Indeed the maps $y\mapsto c+(1-\overline M_G(t)u/a)(y-c)$ have smooth inverses up to $h_0$ since the scale is at least $1/2$. Thus Assumption~\ref{as:smooth}(a),(b) holds on this comparison tube in either time order. In the negative direction the weighted kernel equals the transpose of the original forward density kernel. To see this, apply the weighted It\^o argument of Lemma~\ref{qlem:dual338} to the forward solution on these moving balls with smooth compactly supported initial data. The boundary value is zero at exit, and equality on these tests determines the kernels as measures. Hence one differentiates the original kernel in its final variable. The same family on $[0,h_0]$ supplies constants independent of $h$.

Explicitly, let $e_h(y)$ be the expected exit value for exits within the second half starting from $y$ at the midpoint, weighted only from that midpoint to exit. Write $p_h(x,y)$ for the weighted killed kernel on the first half. Conditioning and multiplicativity give
\[
 U_{h/2}(x)-U_h(x)=\int_{B_{h/2}}p_h(x,y)e_h(y)\,dy .
\]
Thus only the first kernel is differentiated. The tail bound below controls the moment of order $2\gamma$ by
\[
 C\int_0^\infty 2\gamma b^{2\gamma-1}\exp(-cb^2/h)\,db=C' h^\gamma .
\]

\emph{Gradient convergence.} The difference $U_{h/2}-U_h$ evolves the expected exit value for the remaining half interval by the ball kernel up to $h/2$. By Lemma~\ref{lem:kernel-gauss} the derivative in the starting position is bounded by
\[
 C h^{-1/2} h^{-d/2} e^{-c|x-y|^2/h}.
\]
Constants may depend on fixed $t,z,h_0$. Write $\xi$ for the exit position in the second half. Integrate in the intermediate position $y$ against the Gaussian majorant without $h^{-1/2}$. For $x=z+\varepsilon n$, $0\le\varepsilon\le a/2$, the weighted mass of exits with $|\xi-x|\ge b$ is at most $Ce^{-cb^2/h}$. Split at $|y-x|\ge b/2$ and otherwise use bounded drift and the exponential maximal inequality in each coordinate. Exit also requires $|\xi-x|\ge(\varepsilon-\overline{M}_G(t)h)_+$. Thus \eqref{eq:holder339} and the sphere estimate give
\[
 \begin{aligned}
 |\nabla(U_{h/2}-U_h)(x)|
 &\le Ch^{-1/2}\{h^\gamma+
 \varepsilon^{2\gamma} e^{-c(\varepsilon-\overline{M}_G(t)h)_+^2/h}\}\\
 &\le C' h^{\gamma-1/2}.
 \end{aligned}
\]
Indeed use $|\xi-z|^{2\gamma}\le C(|\xi-x|^{2\gamma}+\varepsilon^{2\gamma})$ and split at $\varepsilon=2\overline{M}_G(t)h$. Dyadic summability gives uniform convergence of gradients along the normal. On a small closed ball around each interior point exit requires a positive displacement, so the derivative estimates there decay exponentially and identify the limit as $\nabla U$. The endpoint limit is normal because every approximant has zero tangential derivative. Integration on the normal and \eqref{eq:linear339} give \eqref{eq:trace339}. The constants of the approximating kernels need not be integrated over the boundary.

\emph{Interior gradients and boundary layers.} Work on a compact strip between observations. For small $\delta_G^{\rm in}(t,x)$, in a cylinder of time length $c \delta_G^{\rm in}(t,x)^2$ and radius $\delta_G^{\rm in}(t,x)/4$ the distance lies between $\delta_G^{\rm in}(t,x)/2$ and $2\delta_G^{\rm in}(t,x)$ by taking $\sqrt c\|m_G\|_2\le1/4$. Write $I_{\delta_G^{\rm in}(t,x)}$ for the time interval on the side used by the evolution of $U$. The interior cutoff representation in Theorem~\ref{thm:intrinsic337} gives
\[
 |\nabla U(t,x)|\le C \delta_G^{\rm in}(t,x)^{-3}\int_{I_{\delta_G^{\rm in}(t,x)}}
 \sup_{|y-x|<\delta_G^{\rm in}(t,x)/4}|U(s,y)|\,ds .
\]
Indeed the first and second spatial and first time cutoff derivatives cost $C/\delta_G^{\rm in}(t,x),C/\delta_G^{\rm in}(t,x)^2,C/\delta_G^{\rm in}(t,x)^2$. At each time the first and mixed second derivatives of the kernel have absolute spatial integrals at most $C/\delta_G^{\rm in}(t,x),C/\delta_G^{\rm in}(t,x)^2$ over the derivative support by spatial separation for short times. Use a fixed radius farther inside. Consequently
\[
 |\nabla U|\le C(\delta_G^{\rm in})^{\gamma-1}\quad\text{at all times in the strip},
 \qquad
 |\nabla U|\le C B_G(t),\quad B_G=1+\overline{M}_G+\mathcal M(\overline{M}_G)\in L^2(0,T)
\]
with the latter bound valid almost everywhere in time. The first estimate is uniform up to an observation for the factors continued by omitting it, namely $R_F$ on the left and $H_F$ on the right.

The spatial part of Lemma~\ref{glem:layer337} alone gives $|D_a(t)|\le Ca$ and uniformly bounded surface area. In the proof of Theorem~\ref{thm:face334} multiply the time test by
\[
 \delta_{G,a}^{\rm in}={\delta_G^{\rm in}}*_x\varphi_{a/8},\qquad \chi_a=\psi(\delta_{G,a}^{\rm in}/a)
\]
Here $\varphi$ is a symmetric nonnegative smooth mollifier supported in the unit ball. Derivatives are confined to $7a/8\le{\delta_G^{\rm in}}\le17a/8$ and satisfy $|\partial_t\chi_a|\le C m_G/a$, $|D_x^j\chi_a|\le Ca^{-j}$ for $j=1,2$. Absolute continuity permits time integration by parts at fixed $a$ (sufficiently narrow time convolutions also preserve interior support). With $P=\mathsf V\cdot\nabla H_F$,
\[
 \begin{aligned}\int_{G(t)} |R_F P\partial_t\chi_a|\,dx&\le C a^{2\gamma-1}m_G(t),\\
 \int_{G(t)} |P|\left(
 |bR_F-\operatorname{div}((\sigma\sigma^{\mathsf T})R_F)|\,|\nabla\chi_a|
 +|R_F|\,|(\sigma\sigma^{\mathsf T}):D_x^2\chi_a|\right)dx&\le C B_G(t)^2 .\end{aligned}
\]
Use the all-time spatial estimates in the first inequality. Using the maximal bounds also for this term would create a product of three time factors.

At almost every fixed time localize to regular slice patches. In inward coordinates $x=z+au n$ on the derivative support, $\delta_{G,a}^{\rm in}={\delta_G^{\rm in}}+O(a^2)$, $\nabla \delta_{G,a}^{\rm in}=n+O(a)$ and $D^2 \delta_{G,a}^{\rm in}=O(1)$ locally. Thus \eqref{eq:trace339} gives the same coefficient $-\int_1^2(\psi'+u\psi''/2)\,du=-1/2$ in \eqref{eq:cut334} as in Theorem~\ref{thm:face334}. The nonregular part of this slice is compact and surface-null. The finite projections in Lemma~\ref{glem:layer337} make its neighborhood contribution vanish uniformly in $a$. Localize after differentiating the cutoff. The pointwise time limit gives the surface integral and proves measurability. The absolute product integral is likewise the limit of the integral of $|\nabla R_F||\nabla H_F|$ over the inner layer of width $a$, divided by $a$. Use the integrable majorant above in time.

The product-of-suprema bound in \eqref{eq:trace339} is independent of gaps to observations, so surface integrability extends across observations. The interior covariation argument is unchanged from Theorem~\ref{thm:face334}. Just before an observation use $\int_{G(t)} R_F P\,dx=-\int_{G(t)} H_F\operatorname{div}(R_F\mathsf V)\,dx$, whose spatial cutoff error is $O(a^{2\gamma})$. Just after it retain the original form. In either case the product near the boundary is $O((\delta_G^{\rm in})^{2\gamma-1})$, permitting dominated convergence by zero extension and the interior transmission identities. Continuity between observations follows similarly. Thus the same sum of jumps applies.
\end{proof}

\begin{proof}[Proof of Corollary~\ref{cor:null339}]
In the window proof of Theorem~\ref{thm:avoid337} the variation over $a^2$ is at most $a\|m_G\|_2$, changing only the constant in $b_j$. Using \eqref{eq:linear339} at both ends now inserts $\overline{M}_G(u)\overline{M}_G(u+a^2)$ in the time integral. For fixed $j$ the localized layer volume divided by $a$ is bounded by $Cb_j$ and tends to zero almost everywhere by fixed-slice projection. By continuity of translations in $L^2$ after zero extension,
\[
 \|\overline{M}_G(\cdot)\overline{M}_G(\cdot+a^2)-\overline{M}_G^2\|_1
 \le\|\overline{M}_G\|_2\|\overline{M}_G(\cdot+a^2)-\overline{M}_G\|_2\longrightarrow0 .
\]
Replace the product by $\overline{M}_G^2$ and use dominated convergence. The Gaussian tail absorbs the polynomial in $j$. At the terminal time the backward direction alone gives the proof of \eqref{eq:holder339} for the past density, so the terminal layer has survival mass $O(a^{1+\gamma})$. Finish by the slice argument of that theorem.
\end{proof}

\subsection{Local coordinates and identification of the product on fixed domains}
\begin{proof}[Proof of Lemma~\ref{qlem:geom340}]
Points above and below the reference point retain their respective sides by \eqref{eq:time339}. Shrink the box so a nearest point on the other boundary stays in the original box. Its distance is bounded by the right side of \eqref{eq:time339}. The vertical gap is bounded by the vertical displacement to that point plus $L$ times the horizontal displacement.

At $t=1/2+u$, $2^{-k-1}<u<2^{-k}$, $k\ge1$, put $a=\min(u-2^{-k-1},2^{-k}-u)/4$. Replace part of the top of $(-5,5)\times(-3,0)$ by the following arc, reflecting it horizontally for odd $k$. Use the rectangle at all remaining times:
\[
 (-a,0),\quad(a/2,0),\quad(-a/2,a),\quad(a,a),\quad(4a,0).
\]
From left to right $x+2y$ (after reflection $x-2y$) increases at a uniformly positive rate per unit length. This chart covers the middle of the top and the ends retain fixed charts. Interpolating corresponding segments bounds boundary displacement by $C|\Delta a|$ within one interval. Across intervals pass through the intervening rectangle. Winding number is constant away from crossings, so signed distance is Lipschitz in time as well. A common projection near $(1/2,0,0)$ would, after orientation, pair positively with all of $(1,0),(-1,1),(-1,-1)$, which is impossible.
Finally $(0,1)^2\cup(-1,0)^2$ occupies opposite quadrants near zero. Uniform small cones fit on each side at individual points, yet there is no graph at zero.
\end{proof}

\begin{proof}[Proof of Theorem~\ref{thm:energy340}]
\emph{Time estimates in both directions.} Put $\beta=b-\operatorname{div}(\sigma\sigma^{\mathsf T})/2$ with row divergence. In elapsed time $l$ the two equations are
\[
 U'=\tfrac12 B_tU+P_tU,\quad
 (t,P_tU)=(t_0+l,-\operatorname{div}(\beta U))
 \quad\text{or}\quad(t_0-l,\beta\cdot\nabla U).
\]
First take smooth compactly supported data $v$ on smooth inner domains $D_*$. On each such domain Fact~\ref{fact:dirichlet} applies in elapsed time to both equations. The principal matrix is $(\sigma\sigma^{\mathsf T})/2$ and the data vanish near the boundary, so compatibility holds to every order. Set $E(l)=\int_{D_*}\nabla U^\top (\sigma\sigma^{\mathsf T})\nabla U\,dx$. Test successively by $U$ and $U'$ using $\|P_tU\|_2\le C\|U\|_{H^1}$ to get
\[
 \sup_{l\le h}\|U(l)\|_2^2+\int_0^h E(l)\,dl\le C\|v\|_2^2,\qquad
 E'+2\|U'\|_2^2\le C(E+\|U\|_2^2).
\]
Indeed $4\|U'\|_2^2=-E'+\int_{D_*}\nabla U^\top(d(\sigma\sigma^{\mathsf T})/dl)\nabla U\,dx+4(P_tU,U')$. Integrate directly for $H_0^1$ data or multiply by $l$ to obtain
\[
 \sup_{l\le h}lE(l)+\int_0^h l\|U'\|_2^2\,dl\le C_T\|v\|_2^2 .
\]
These estimates require no domain constants. Exhaust $D$ by increasing smooth open sets and approximate data in $L^2$ or $H_0^1$. Weak limits of zero extensions agree with the killed evolutions. Indeed, for bounded data paired with bounded tests, survival of a continuous path on a compact time interval is equivalent to survival in some member of the exhaustion. Apply dominated convergence and duality for the forward evolution, then the first estimate and density. Time differentiation commutes with zero extension on fixed domains. Recover $B_tU$ from the equation in the interior.

At a positive time before the strip and first observation, $R_F$ is in $L^2$ by domination by the free density. Terminal data for $H_F$ are also in $L^2$. After positive elapsed time, continuity in $L^2$ and weak compactness in $H_0^1$ give $H_0^1$ values up to the far endpoint. Multiplication by $f_j$ preserves this space, so each successive interval admits the unweighted estimate.

\emph{Spatial boundary estimate.} Apply Lemma~\ref{qlem:rellich393}, especially \eqref{eq:rel393-global}, on the fixed slice at almost every time. A countable dense family of smooth trace tests in \eqref{eq:weak340} gives strong measurability of the conormal by separability. Divide by $(\nu^{\mathsf T}\sigma\sigma^{\mathsf T}\nu)$ and integrate in time. The product of the two traces is integrable.

\emph{Sign of the contact term.} Set $J(t)=\int_D R_F \mathsf V\cdot\nabla H_F\,dx$. Mollify in time between observations. Integrate by parts in space only in the term containing the time derivative of $H_F$. Strong $L^2$ convergence gives in distributions
\[
 \begin{aligned} J'&=\int_D\{(L_t^*R_F)\mathsf V\cdot\nabla H_F+R_F\partial_t \mathsf V\cdot\nabla H_F\\
 &\qquad+\operatorname{div}(R_F\mathsf V)L_tH_F\}\,dx .\end{aligned}
\]
The right side is integrable. Apply \eqref{eq:rel340} to $u=R_F,v=H_F$. By \eqref{eq:CP}, $M_{\mathsf V}=-(\operatorname{div}\mathsf V)(\sigma\sigma^{\mathsf T})$. After extracting half the boundary integral the principal part leaves
\[
 \tfrac12\int_D(\operatorname{div}\mathsf V)(\nabla R_F^\top (\sigma\sigma^{\mathsf T})\nabla H_F+R_F B_tH_F)\,dx
 =-\tfrac12\int_D R_F((\sigma\sigma^{\mathsf T})\nabla\operatorname{div}\mathsf V)\cdot\nabla H_F\,dx .
\]
The first-order terms give $\int_D R_F(D\mathsf V\,\beta-D\beta\,\mathsf V)\cdot\nabla H_F\,dx$. Approximate both functions in $H_0^1$ by smooth compactly supported functions. The two Hessian terms cancel by symmetry and both resulting expressions are continuous in $H^1$. Taking row divergence in \eqref{eq:CP} cancels cross terms by interchanging indices:
\[
 -(\sigma\sigma^{\mathsf T})\nabla\operatorname{div}\mathsf V=(\sigma\sigma^{\mathsf T}):D^2\mathsf V+D\mathsf V\,\operatorname{div}(\sigma\sigma^{\mathsf T})
 -(\mathsf V\cdot\nabla)\operatorname{div}(\sigma\sigma^{\mathsf T}) .
\]
Consequently
\[
 J'=\int_D R_F\,\dbV_{\mathsf V}\cdot\nabla H_F\,dx+
 \tfrac12\int_{\partial D}(\mathsf V\cdot\nu)(\nu^{\mathsf T}\sigma\sigma^{\mathsf T}\nu) N_tR_F\,N_tH_F\,dS .
\]
One-sided continuity is strong in $L^2$ for $R_F$ and weak in $H_0^1$ for $H_F$. Thus $R_{F,+}=R_{F,-}f_j,H_{F,-}=f_jH_{F,+}$ give $J_--J_+=\int_D R_{F,-} H_{F,+} \mathsf V\cdot\nabla f_j\,dx$. Endpoint terms vanish by time support and the sum is $Z_\star\mathbb{E}_{Q_\star}[D_{\mathsf V}F]$. The time integral of the volume term equals $Z_\star\mathbb{E}_{Q_\star}[FS_{\mathsf V}]$ by the covariation argument of Theorem~\ref{thm:face334}. Indeed the conditional expectation of the survival indicator times $F$ before exit is the past product times $H_F$. Interior stopping and It\^o's formula give noise coefficient equal to the past product times $\sigma^\top\nabla H_F$. After exit it is zero and the exit instant does not affect time integration. Covariation of this bounded martingale with the square-integrable score integral is integrable. At $(t,x)$ the two noise vectors belong to $\mathbb R^{d_{\mathrm W}}$ and satisfy
\[
 (\sigma^\top\nabla H_F)\cdot(\sigma^\top\alpha_{\mathsf V})
 =\nabla H_F\cdot (\sigma\sigma^{\mathsf T})\alpha_{\mathsf V}
 =\nabla H_F\cdot\dbV_{\mathsf V}.
\]
Finally use $\nu=-n$.
\end{proof}

\subsection{Inner approximation and proofs on moving domains}
\begin{proof}[Proof of Lemma~\ref{qlem:inner341}]
Extend signed distance constantly beyond the time endpoints and $m_G$ by zero. Fix a time and the inward vertical axis $e$ of a chart. Within $r/4$ of its center all closest boundary points stay inside the chart. Hence almost everywhere in this ball,
\[
 |\nabla {\delta_G^{\rm sgn}}|\le1,\qquad e\cdot\nabla {\delta_G^{\rm sgn}}\ge c_L=(1+L^2)^{-1/2}.
\]
The graph has zero volume. At a differentiability point inside, the gradient is the unit vector from a closest point to the given point. A short displacement from the closest point with vertical component below $-L$ times its horizontal length goes outside. Minimality forces the scalar product with the gradient to be nonpositive. Thus the horizontal gradient has length at most $L$ times the vertical component. Use the opposite cone outside.

Use smooth nonnegative unit-mass kernels supported in unit balls in space and time. Set
\[
 p_\epsilon=\varphi_\epsilon*_x {\delta_G^{\rm sgn}},\qquad
 q_\epsilon=\eta_\tau*_t p_\epsilon,\qquad D_t^\epsilon=\{q_\epsilon(t,\cdot)> 5\epsilon/2\}.
\]
Choose $\tau>0$ so that $\sqrt\tau\|m_G\|_2\le\epsilon\min(1/4,c_L/(2(1+\|\nabla\varphi\|_1)))$. Then
\[
 |q_\epsilon-{\delta_G^{\rm sgn}}|\le5\epsilon/4,\quad
 |\nabla q_\epsilon-\nabla p_\epsilon|
 \le\epsilon^{-1}\|\nabla\varphi\|_1\sqrt\tau\|m_G\|_2,\quad
 |\partial_t q_\epsilon|\le\eta_\tau*m_G .
\]
Time absolute continuity at each spatial point gives the last bound. This proves the inclusions. Each level point is within $4\epsilon$ of the old boundary. Use the axis at its nearest point \emph{at that time alone}. On the ball of radius $r/8$ about the level point, $e\cdot\nabla q_\epsilon\ge c_L/2$ by the spatial convolution bound and the gradient difference above. Since $|\nabla q_\epsilon|\le1$, fit a box with slope bound $2/c_L$ in that ball. Opposite signs on its caps and monotonicity give uniform charts. Interior cones give a uniform interior ball somewhere in each slice, ensuring nonempty approximants. Use $|v^\epsilon|=|\partial_t q_\epsilon|/|\nabla q_\epsilon|$ and the $L^2$ convolution bound.

The convolutions commute by Fubini. What matters is the choice of scales and order of estimates. Here $d_{G,\mathbb R^d}^{\rm sgn}$ uses the same constant extension at the time endpoints. For $|s-t|\le\tau$,
\[
 \|\nabla p_\epsilon(s)-\nabla p_\epsilon(t)\|_\infty
 \le \|\nabla\varphi_\epsilon\|_1\,d_{G,\mathbb R^d}^{\rm sgn}(s,t)
 \le \epsilon^{-1}\|\nabla\varphi\|_1\sqrt\tau\|m_G\|_2 .
\]
Averaging this difference avoids comparing axes at other times. Take $0<\epsilon<r/80$, so $4\epsilon+r/8+\epsilon<r/4$. The box with $L_*=2/c_L$, $r_*=r/(32(1+L_*))$ fits in the ball of radius $r/8$. Horizontal displacement from its center changes the value by at most $r_*$. Vertical travel from there to either cap changes it by at least $2(1+L_*)r_*/L_*>r_*$. After subtraction of the level value each vertical line has exactly one zero, with graph slope bounded by $L_*$.

\end{proof}

\begin{proof}[Proof of Theorem~\ref{thm:move341}]
\emph{Sign of the velocity.} Start on a smooth tube of Lemma~\ref{qlem:inner341} with smooth compactly supported initial data. Classical parabolic Dirichlet theory applies on each approximation. Indeed, the flow of a smooth cutoff of $-(\partial_t q_\epsilon)\nabla q_\epsilon/|\nabla q_\epsilon|^2$ near the level surface reduces the equations to Fact~\ref{fact:dirichlet} on a fixed smooth domain. For each fixed $\epsilon$ the change of coordinates and its inverse have bounded derivatives on the compact tube, so ellipticity is preserved with a possibly $\epsilon$-dependent constant. The data satisfy compatibility. Interior stopping and It\^o's formula identify the backward solution with the killed expectation. Constancy of the integral of the product identifies the forward solution as its adjoint. All estimates below use the original spatial coordinates.

For the superlevel set of $q_\epsilon$, $\nu=-\nabla q_\epsilon/|\nabla q_\epsilon|$, so $v_l^\epsilon=(dt/dl)\partial_t q_\epsilon/|\nabla q_\epsilon|$. Expansion in physical time contributes negatively forward and positively backward. Only contraction in elapsed time can increase the bound, but we use the same majorant in both directions.

Use $P_t,E$ from the proof of Theorem~\ref{thm:energy340}, integrating on the current slice. A prime denotes elapsed-time differentiation at fixed spatial position. Outward speed in elapsed time is $v_l^\epsilon=\pm v^\epsilon(t,\cdot)$. On the boundary $U'=-v_l^\epsilon\partial_\nu U$ and $\nabla U=\nu\partial_\nu U$, so
\[
\begin{aligned}
 E'&=\int_{D_t^\epsilon}\nabla U^\top(d(\sigma\sigma^{\mathsf T})/dl)\nabla U\,dx
 -2(B_tU,U')_{L^2(D_t^\epsilon)}
 -\int_{\partial D_t^\epsilon}v_l^\epsilon (\nu^{\mathsf T}\sigma\sigma^{\mathsf T}\nu)|\partial_\nu U|^2\,dS_t .
\end{aligned}
\]
Domain transport contributes $+1$ and spatial integration by parts $-2$ to the boundary coefficient. There is no boundary term for $\|U\|_2^2$, hence
\[
 \sup_{0\le l\le h}\|U\|_2^2+\int_0^h E\,dl\le C\|v\|_2^2 .
\]
Here $\|\cdot\|_2$ is the volume $L^2$ norm on the corresponding slice. Put $M_\epsilon(l)=\sup_{x\in\partial D_t^\epsilon}|v_l^\epsilon(x)|$, $Y=E+\|U\|_2^2$. The fixed-slice estimate \eqref{eq:rel393-global} of Lemma~\ref{qlem:rellich393} and $B_tU=2(U'-P_tU)$ give
\[
 \left|\int_{\partial D_t^\epsilon}v_l^\epsilon (\nu^{\mathsf T}\sigma\sigma^{\mathsf T}\nu)|\partial_\nu U|^2\,dS_t\right|
 \le CM_\epsilon(l)(Y+\sqrt Y\|U'\|_2)
 \le \|U'\|_2^2+C(1+M_\epsilon(l)^2)Y .
\]
Chart axes enter only the slice inequality and are never differentiated in time. Bounding $4(P_tU,U')$ by $\|U'\|_2^2+CY$ gives
\[
 (wY)'+2w\|U'\|_2^2\le C(1+M_\epsilon(l)^2)wY+w'Y .
\]
For $w=l$, the integral of $Y$ is controlled by the initial squared $L^2$ norm. Use an integrating factor and reapply the bounds for $B_tU$ and the boundary to obtain \eqref{eq:energy341}. The distributional time derivative of the zero extension is the zero extension of $U'$ because the boundary value vanishes.

\emph{Identification of limits.} Fix smooth compactly supported data on the original initial slice. The same data work in all sufficiently small approximations. At each fixed elapsed time survival indicators converge pathwise. A surviving continuous path has strictly positive minimum signed distance, and a path that exits cannot survive in an inner tube. No nesting is needed. Dominated convergence against bounded tests identifies the weak $L^2$ limit of zero extensions in either direction by duality. The first estimate also permits time integration. Use density on the initial slice and the same estimates for differences for general data. Integrating the free Gaussian upper bound separately in each spatial variable and applying the Schur test also gives a uniform $L^2$ operator bound for the killed evolutions.

At each $l>0$ the extensions are weakly precompact in $H^1(\mathbb R^d)$. Their limit vanishes outside $G(t)$, hence belongs on the slice to $H_0^1(G(t))$ by the Lipschitz zero trace theorem. Away from elapsed time zero take a weakly convergent subsequence in time $H^1(L^2(\mathbb R^d))$. Continuity of time evaluation identifies every time value. Compactly supported interior tests eventually lie in every approximant, so the equation holds inside and recovers $B_tU$ there. Lower semicontinuity followed by decreasing the lower time bound to zero gives the volume estimates. Spatial second derivatives of zero extensions are not used to extend $B_tU$.

More explicitly, on each smooth approximation and for tests $\phi$ compactly supported in interior time,
\[
 -\int_0^h\!\!\int_{\mathbb R^d} \widetilde U^\epsilon\partial_l\phi\,dx\,dl
 =\int_0^h\!\int_{D_t^\epsilon}(U^\epsilon)'\phi\,dx\,dl
 +\int_0^h\!\int_{\partial D_t^\epsilon}v_l^\epsilon U^\epsilon\phi\,dS\,dl .
\]
The last term vanishes identically on each approximation. On $l\ge a>0$ the weak limit is therefore the whole-space distributional derivative. It agrees with the equation inside and vanishes on the open set ${\delta_G^{\rm sgn}}<0$. The remaining set ${\delta_G^{\rm sgn}}=0$ has zero space-time volume by Fubini and slice nullity. No singular derivative remains on the limiting boundary. For $H_0^1$ data the same weak compactness holds down to $a=0$, so evaluation preserves the initial value as well.

\emph{Measurability.} Apply \eqref{eq:weak340} and \eqref{eq:rel340} anew on the original slices. Chart covers give uniformly bounded area. Pairings of $\nu\,dS_t$ with smooth fields are measurable by the volume divergence formula, hence so are pairings with continuous fields. To integrate a nonnegative continuous function against the variation $dS_t$, take the supremum over a countable dense subset of the unit ball of continuous fields multiplied by that function. Thus $dS_t$ is a measurable kernel. Likewise the right side of \eqref{eq:weak340} is measurable on smooth tests, and the slice estimate bounds the squared conormal norm by an integrable function away from elapsed time zero.
Indeed, integrate these pairings on finite sums of bounded measurable time functions times smooth spatial tests. Cauchy--Schwarz gives bounded functionals on $L^2(dl\,dS_t)$. Riesz representation and countably many dense spatial tests (rational polynomials on a fixed enclosing closed ball suffice) identify the densities with the slice normals and conormals almost everywhere in time. Divide by $(\nu^{\mathsf T}\sigma\sigma^{\mathsf T}\nu)$ with the sign in \eqref{eq:weak340} and integrate the weighted slice estimate.

To keep a common exceptional set, work on an enclosing closed ball $K$ with $\mu(dl,dx)=dl\,dS_t(dx)$ and let $q$ be the Riesz density for the conormal. For every rational polynomial $p$ and Borel time set $B\subset[a,h]$,
\[
 \int_{B\times K}p(x)q(l,x)\,d\mu
 =\int_B\int_{G(t)}\big(p B_tU+\nabla p^\top (\sigma\sigma^{\mathsf T})\nabla U\big)\,dx\,dl .
\]
Thus the time integrands agree almost everywhere for each $p$. Remove the countable union of exceptional sets and use density in $C(K)$ to identify the two finite measures on each remaining slice. Uniform approximation suffices because the slice functional on the right already has a measure representation by \eqref{eq:weak340}. Apply the argument componentwise to the normal. Along a countable sequence $a\downarrow0$ the densities agree almost everywhere on overlaps.

\end{proof}

\begin{proof}[Proof of Corollary~\ref{cor:move341}]
Apply Theorem~\ref{thm:move341} with the initialization and observation multiplications in the proof of Theorem~\ref{thm:energy340}. Strong one-sided $L^2$ values are the endpoint values of the killed evolutions, and weak $H^1$ values of zero extensions give the same functions. On interior time strips between observations $\widetilde R_F,\widetilde H_F$ belong to $H^1$ in time with values in $L^2$ and to $L^\infty$ in time with values in $H^1$. Cut off $\mathsf V$ outside the tube. On the whole space set
\[
 J(t)=\int_{\mathbb R^d}\widetilde R_F \mathsf V\cdot\nabla\widetilde H_F\,dx .
\]
Integrate by parts in space after time convolution and return to slices only after removing convolution. First derivatives of both extensions vanish almost everywhere off the tube, and each product converges by two strong $L^2$ convergences. Thus
\[
 \begin{aligned} J'&=\int_{G(t)}\{(L_t^*R_F)\mathsf V\cdot\nabla H_F+R_F\partial_t \mathsf V\cdot\nabla H_F+\\
 &\qquad\operatorname{div}(R_F\mathsf V)L_tH_F\}\,dx .\end{aligned}
\]
There is no velocity term. Applying \eqref{eq:rel340} on each slice gives the algebra of Theorem~\ref{thm:energy340}. The boundary product is integrable by \eqref{eq:energy341}, without multiplying weak limits from approximating domains. Observation jumps and the interior stopped covariation calculation are unchanged, using interior parabolic regularity for smooth coefficients.

At an interior observation $s_j$, positive elapsed time gives $R_{F,-},H_{F,+}\in H_0^1(G(s_j))$. The first bound of \eqref{eq:energy341} applies on restarting with their products by $f_j$. Continuity in $L^2$ and uniform $H^1$ bounds force a unique weak $H^1$ cluster point along every one-sided sequence. Hence
\[
 J(s_j-)-J(s_j+)=\int_{G(s_j)} R_{F,-}H_{F,+} \mathsf V(s_j,\cdot)\cdot\nabla f_j\,dx .
\]
Here $R_F$ converges strongly and $\nabla H_F$ weakly. On each piece $I$ of the time support split at observations,
\[
 \int_I\int_{\partial G(t)}|N_tR_F\,N_tH_F|\,dS_t\,dt
 \le\|N_tR_F\|_{L^2(I,d t\,dS_t)}\|N_tH_F\|_{L^2(I,d t\,dS_t)} .
\]
This estimate on the original slices requires no boundary value at an observation instant.

\end{proof}

\subsection{Accumulating corners and the notch estimate}
\begin{proof}[Proof of Corollary~\ref{cor:corners342}]
In the first two cases the absolute slope on each peak is at most two. A point of height zero separates distinct intervals, giving the same bound across intervals. The peaks stay away from the ends, where fixed rectangle charts apply. Since $d_k\le2^{-k-2}$, the bound $|g(t,x)-g(u,x)|\le I_G^{(m)}(u,t)$ holds with $m_G(l)=\tfrac23|l-1/2|^{-1/3}$ in the first example and $m_G(l)=1/4$ in the second. Compare at equal abscissas and split at boundary crossings to obtain the same bound for signed distance. In the second case $a_k=1$ for all sufficiently large $k$ at each $t\ne1/2$.

Before reflection in the third example the least projection speed onto $(1,2)/\sqrt5$ is $1/\sqrt{50}$ on the last segment, unchanged after reflecting the axis and arc together. Slice charts are therefore independent of scale. Lemma~\ref{qlem:geom340} rules out a common projection, which the inner approximation does not require. Checking \eqref{eq:CP} for translations now gives Corollary~\ref{cor:move341} in all three cases.
\end{proof}

\begin{proof}[Proof of Lemma~\ref{qlem:notch342}]
For fixed $x$ inside the notch footprint $\partial_h g=-1-3|x|/h^4$, and outside it the derivative is zero. Continuity at transitions gives speed bound four, also for signed distance as above. The exterior angle at $z_h=(0,-h)$ is $2\arctan(h^3)$ and tends to zero. In any coordinates a graph of slope bound $L$ supplies an exterior cone of opening $2\arctan(1/L)$, so changing axes cannot restore uniformity.

Inside radius $h/2$ about the tip the domain is a sector of opening $\omega_h=2\pi-2\arctan(h^3)$. Measure $\theta$ into the sector from one side and set $p_h=\pi/\omega_h$. Fix a smooth cutoff $\chi$ equal to one on $0\le s\le1/4$ and zero for $s\ge1/2$. Put
\[
 u(t,x)=h\,\chi(r/h)(r/h)^{p_h}\sin(p_h\theta),\qquad
 r=|x-z_h|,\qquad u(1/2,\cdot)=0 .
\]
Set the function to zero off its support. It has zero trace and $p_h>1/2$. Write the zero extension as $hF_h(y)$ with $y=(x-z_h)/h$. Then
\[
 \|F_h\|_{H^1(\mathbb R^2)}+\|\partial_h F_h\|_{L^2(\mathbb R^2)}\le C .
\]
Indeed the spatial gradient is bounded by $C|y|^{-1/2}$ and the side angles and $p_h$ have bounded derivatives. Cut the angle along the upward ray. Vanishing endpoint values eliminate boundary measures from differentiating the moving angular interval. The parameter derivative is bounded by $C|y|^{1/2}(1+|\log|y||)$. Thus
\[
 \partial_h(hF_h(y))=F_h(y)+h(\partial_h F_h)(y)
 -(z_h'+y)\cdot\nabla F_h(y)
\]
has spatial $L^2(dx)$ norm $O(h)$. This weak derivative also follows by substitution in test integrals on compact positive $h$ intervals. There is no jump at the midpoint since $\|\widetilde u\|_2=O(h^2)$. We have $\|\nabla u\|_2=O(h)$. The uncut part is harmonic and $|\Delta u|\le C/h$ on the cutoff annulus, giving $\|\Delta u\|_2\le C$.

On the open sides weak and classical normal derivatives agree. Excising radius $\delta$ gives arc flux $O_h(\delta^{p_h})$ against smooth tests for fixed $h$. The two sides yield
\[
 \int_{\partial G(t)}|N_tu|^2\,dS_t
 \ge 2p_h^2 h\int_0^{1/4}s^{2p_h-2}\,ds
 =\frac{2p_h^2h\,4^{1-2p_h}}{2p_h-1}
 \ge c h^{-2},
\]
since $2p_h-1=2\arctan(h^3)/\omega_h$. This proves the claim.
\end{proof}

\subsection{Localized killed evolutions and contact measures}
\begin{qlem}[Local energy of killed evolutions]
\label{qlem:energy343}
Let the bounded relatively open tube satisfy \eqref{eq:inner344} with $m_G\in L^2(0,T)$ and nonempty slices. Assume smooth bounded coefficients $b(t,x),\sigma(t,x)$ with bounded derivatives and uniform ellipticity of $(\sigma\sigma^{\mathsf T})(t,x)$. In both directions of Theorem~\ref{thm:move341} the zero extension from $L^2$ data satisfies
\[
 \sup_{l\in[0,h]}\|\widetilde U(l)\|_2^2+
 \int_0^h\|\nabla\widetilde U(l)\|_2^2\,dl\le C\|v\|_2^2 .
\]
If the uniform slice chart condition of Section~\ref{subsec:energy340} holds locally in a cylinder, the estimates of \eqref{eq:energy341} localize to smaller cylinders inside it. More precisely, after positive elapsed time $\mathcal E_1$ with integrals and suprema restricted to the smaller cylinder is finite. Locally $H^1$ initial values of zero trace allow inclusion of the starting time there.
\end{qlem}
\begin{proof}

In the convolution of Lemma~\ref{qlem:inner341} replace ${\delta_G^{\rm sgn}}$ by ${\delta_G^{\rm in}}$ and use the same scales for $q_\epsilon$. The bound $|q_\epsilon-{\delta_G^{\rm in}}|\le5\epsilon/4$ and the time derivative estimate persist. Allow perturbations smaller than $\epsilon/8$ in value and $c_L/4$ in spatial gradient. At a perturbed level point $x$,
\[
 9\epsilon/8\le{\delta_G^{\rm in}}(t,x)\le31\epsilon/8 .
\]
Thus the entire spatial convolution ball at the current time is interior. There ${\delta_G^{\rm in}}={\delta_G^{\rm sgn}}$. Use the vertical axis $e$ of the nearby chart and \eqref{eq:inner344} in the time averaging estimate for gradients. The perturbed vertical derivative is at least $c_L/4$ at level points. Only level points need this bound. Indeed the same axis works at every level point within radius $r/8$ about the local center for $\epsilon<r/80$. Along a vertical line every zero after subtraction of the level has positive derivative, so there is at most one. The implicit slope is at most $L'=8/c_L$. Continue along horizontal segments from the center. A chart of radius $r/(32(1+L'))$ covers its base before reaching either cap. An earlier stop would yield an interior limit by the slope bound, allowing further continuation by the implicit function theorem.

Two details concern points of zero interior distance. At a level point spatial smoothing samples only interior points at that time. The ball need not remain interior at other times. Indeed for $p_\epsilon=\varphi_\epsilon*_x{\delta_G^{\rm in}}$,
\[
 \|\nabla q_\epsilon(t)-\nabla p_\epsilon(t)\|_\infty
 \le \epsilon^{-1}\|\nabla\varphi\|_1
 \sup_{|s-t|\le\tau}I_G^{(m)}(s,t)
 \le \epsilon^{-1}\|\nabla\varphi\|_1\sqrt\tau\|m_G\|_2 .
\]
Clamp times to the endpoints outside the interval. Also, on chart patches $(t,z)\in\Sigma_G$ implies $z\in\partial G(t)$. For interior points $(t_j,x_j)$ approaching it the interior distances tend to zero and closest boundary points $z_j$ approach $z$. For any sufficiently small fixed $b>0$, the points $z_j+be_j$ along the inward chart axes have interior distance at least $cb$ by the chart cones. Pass to a convergent subsequence of axes and use \eqref{eq:inner344} to obtain points of $G(t)$ arbitrarily close to $z$.

\emph{An approximation moving continuously only where needed.} Work on a time interval inside the cylinder, using the first bound for initialization from outside. Choose a spatial cutoff $0\le\zeta\le1$ supported inside the cylinder and equal to one on a neighborhood of the smaller ball. On each time cell with representative $t_i$ take
\[
 Q_i(t,x)=\zeta(x)q_\epsilon(t,x)
 +(1-\zeta(x))(q_\epsilon(t_i,x)+c_i),\qquad
 D^i_t=\{Q_i(t,\cdot)>5\epsilon/2\}.
\]
For fixed $\epsilon$ refine the grid and take $|c_i|$ small enough that $|Q_i-q_\epsilon|<\epsilon/8$ and $|\nabla Q_i-\nabla q_\epsilon|<c_L/4$. Choose $c_i$ by Sard's theorem to make the indicated frozen level regular. Level points with $\zeta>0$ are within $4\epsilon$ of the old boundary. The margin around the cutoff support allows use of the local gradient bound of Lemma~\ref{qlem:inner341}. Where $\zeta=0$ also $\nabla\zeta=0$. Each cell is therefore smooth up to its ends and $\{{\delta_G^{\rm sgn}}>4\epsilon\}\subset D^i_t\subset\{{\delta_G^{\rm sgn}}>\epsilon\}$. For the first estimate without geometry simply take $\zeta=0$.

In choosing the grid include the product of $\|\nabla\zeta\|_\infty$ and the freezing error in value in the gradient error. Since $c_i$ is constant on each cell, $\partial_t Q_i=\zeta\partial_t q_\epsilon$. Without geometry use only regularity of the frozen level. An empty slice on a cell gives zero evolution there.

At each grid time extend the last value by zero and restrict to the next slice. This imposes survival in both slices and contracts the squared norm. Sum the zero-boundary energy inequality $(\|U\|_2^2)'+c\|\nabla U\|_2^2\le C\|U\|_2^2$ with an integrating factor over the cells. Restrict the initial data to the approximating slice. Survival indicators converge pathwise as in Theorem~\ref{thm:move341}, including grid times. Weak lower semicontinuity gives the first estimate.

\emph{Local estimate.} On the time interval $J$ under consideration, let $i$ denote the current cell index. At a grid time take the two one-sided values separately. Write $t=t_0\pm l$ for physical time and $U'(t,x)=dU(t_0\pm l,x)/dl$ for the derivative in elapsed time. For almost every $t\in J$ write $\|f\|_2^2=\int_{D_t^i}|f(x)|^2\,dx$. For a smooth spatial cutoff $\xi$ supported in the interior of $\{\zeta=1\}$ put $\mathcal E_\xi(t)=\int_{D_t^i}\xi(x)^2\nabla U(t,x)^\top (\sigma\sigma^{\mathsf T})(t,x)\nabla U(t,x)\,dx$, $\mathcal H_U(t)=\|U(t,\cdot)\|_{L^2(D_t^i)}^2+\|\nabla U(t,\cdot)\|_{L^2(D_t^i)}^2$. On this support charts are uniform and absolute speed is bounded by $C(\eta_\tau*m_G)(t)$. Apply Lemma~\ref{qlem:rellich393}, \eqref{eq:rel393-weight}, on each smooth approximation (only charts near $\operatorname{supp}\xi$ are uniform). Using $B_tU=2(U'-P_tU)$, ellipticity and the lower-order bounds gives
\[
 \int_{\partial D^i_t}\xi^2|N_tU|^2\,dS
 \le C_\xi\sqrt{\mathcal E_\xi}\big(\|\xi U'\|_2+\sqrt{\mathcal H_U}\big).
\]
The extra spatial cutoff term in the time differentiation of Theorem~\ref{thm:move341} is \[-4\int_{D_t^i}\xi(x) U'(t,x)\nabla\xi(x)^\top (\sigma\sigma^{\mathsf T})(t,x)\nabla U(t,x)\,dx\]. Apply Young's inequality also to the speed and lower order terms to get
\[
 \frac{d}{dl}\mathcal E_\xi(t_0\pm l)+\|\xi U'\|_2^2\le C_\xi\{\mathcal H_U+(1+(\eta_\tau*m_G)(t)^2)\mathcal E_\xi\}.
\]

Indeed with $a=\|\xi U'\|_2$ the speed term is at most $C(\eta_\tau*m_G)(t)\sqrt{\mathcal E_\xi}(a+\sqrt{\mathcal H_U})$, hence at most $a^2+C(\eta_\tau*m_G)(t)^2\mathcal E_\xi+C\mathcal H_U$. The first-order and cutoff terms each cost at most $a^2+C\mathcal H_U$, leaving $a^2$ out of the $4a^2$ from the equation. After the integrating factor only separate bounds on $\int_J\mathcal H_U(t)\,dt$ and $\int_J (\eta_\tau*m_G)(t)^2\,dt$ are used.

In particular no integral of $(\eta_\tau*m_G)(t)\mathcal H_U(t)$ is needed. Local energy is unchanged at grid times. For cell data of zero trace in $H^1$ only near the support, split by a larger cutoff. Approximate the near part in $H_0^1$ and the far part in $L^2$ away from the support by smooth interior data. The first bound and lower semicontinuity give the integrated inequality up to the endpoints. For merely $L^2$ data let $l_0$ be the elapsed time at entry into $J$ and multiply by $l-l_0$. The first estimate supplies the $L^2$ bound at $l_0$. This weight is bounded below by a positive constant on any smaller interval separated from entry. We have $\mathcal E_\xi\le C\mathcal H_U$ and the first estimate controls $\int_J\mathcal H_U(t)\,dt$.

More precisely, writing $D^-,D^+$ for the two slices at grid time $l_i$,
\[
 \widetilde U(l_i+)=\mathbf1_{D^+}\widetilde U(l_i-),\qquad
 \xi\widetilde U(l_i+)=\xi\widetilde U(l_i-).
\]
The slices agree on an open neighborhood of the support, giving the second equality and equality of spatial weak gradients there. The grid values of $\mathcal E_\xi$ thus agree. No global $H^1$ regularity of the new data is required. Time integration by parts has cancelling grid terms for tests supported in the same neighborhood.

To include the initial time for locally $H^1$ data use the same split, proving the estimate first for data supported inside the original slice and then passing to the limit. Simple restrictions to inner slices are not presumed to have zero trace. Apply an integrating factor and the zero-extension argument of Theorem~\ref{thm:move341} locally. There are no grid jumps on the support of $\xi$, hence no time atoms. For the original slices use Lemma~\ref{qlem:rellich393} after spatial localization and the measurability argument of that theorem on moving domains. In each chart the cut-off solution can be treated on a small Lipschitz domain between the graph and a flat lid. Additional terms from $B_t$ have at most one derivative. Restrict measurability tests to the smaller cylinder.
\end{proof}

\begin{proof}[Proof of Theorem~\ref{thm:mixed343}]
 \emph{The common distribution.} Enlarge an interior strip slightly, initializing $R_F$ by the free density bound at a positive time and $H_F$ by bounded terminal data. Observation multiplication is bounded on $L^2$, so the first estimate of Lemma~\ref{qlem:energy343} puts both spatial gradients in space-time $L^2$. All products in \eqref{eq:bulk343} are integrable. Inside the tube \eqref{eq:cut334} and time integration by parts give $\mathcal I_F-\mathcal O_F=0$, using $R_{F,+}=R_{F,-} f_j,\ H_{F,-}=f_jH_{F,+}$ at observations. It vanishes also outside the closure, so its support lies in the relative space-time boundary $\Sigma_G$. First work on a small cylinder avoiding observations and set
\[
 J_\phi(t)=\int_{G(t)}\phi R_F P\,dx,\qquad
 I_\phi(t)=\int_{G(t)}\{\phi R_F\,\dbV_{\mathsf V}\cdot\nabla H_F+
 R_F P\partial_t\phi+P\mathcal C_{R_F}(\phi)\}\,dx .
\]
We prove in distributions that
\begin{equation}\label{eq:balance343}
 J_\phi'=I_\phi-\tfrac12\int_{\partial G(t)}\phi(\mathsf V\cdot n)
 (n^\top (\sigma\sigma^{\mathsf T}) n)\mathcal N_tR_F\,\mathcal N_tH_F\,dS_t .
\end{equation}

\emph{Exterior ball patch.} Shrink the neighborhood so that closest points of nearby interior points lie in the original patch. The comparison in Theorem~\ref{thm:time339} uses just the ball at such a point. Use \eqref{eq:persist344} for exterior balls and \eqref{eq:inner344} for inner balls, interior cylinders and layer cutoffs. Indeed at an inner center $c$ we have ${\delta_G^{\rm in}}(s,c)\ge{\delta_G^{\rm in}}(t,c)-I_G^{(m)}(s,t)$. Both decay estimates therefore hold locally. The inner ball of Theorem~\ref{thm:trace339} may be shrunk at will. Interior cylinders and layer projections need only the larger patch. Thus its proof gives the gradient estimates, normal limits and area bounds locally. Test inside with $\phi\chi_a$ from that proof. Terms without derivatives of $\chi_a$ tend to $I_\phi$. The time and space cutoff terms are dominated respectively by $Ca^{2\gamma-1}m_G$ and $CB_G^2$. The new mixed term satisfies
\[
 \left|\int_{G(t)}R_F P\,\nabla\phi^\top (\sigma\sigma^{\mathsf T})\nabla\chi_a\,dx\right|
 \le C a B_G(t)^2 .
\]
The remaining spatial cutoff terms give the same normal-coordinate coefficient $-1/2$, proving \eqref{eq:balance343}.

On ball patches we have not assumed $\Sigma_G(t)=\partial G(t)$. For each fixed time the spatial supports of cutoff derivatives lie within $3a$ of $\partial G(t)$. The slice limit thus charges only the slice boundary. The time majorants above exclude a residual singular measure on $\Sigma_G(t)\setminus\partial G(t)$. At an observation where interior points disappear, approach from within the tube forces interior distance to zero by \eqref{eq:inner344}. This is used in the transmission argument below.

\emph{Chart patch.} Apply Lemma~\ref{qlem:energy343} on a slightly larger patch and use the zero-extension product calculation of Corollary~\ref{cor:move341} for $X=\phi\mathsf V$. We use only that calculation. The local Sobolev bounds replace the global ones and we need no control of the exterior distance. One cannot impose \eqref{eq:CP} on $X$. Use $\beta$ from the proof of Theorem~\ref{thm:energy340} and $M_X$ from Fact~\ref{fact:rellich393}. Extracting half the outward boundary term by \eqref{eq:rel340} leaves the volume expression
\[
\begin{aligned}
 &\int_{G(t)} R_F\big(\partial_t X+DX\,\beta-D\beta\,X
       -\tfrac12 (\sigma\sigma^{\mathsf T})\nabla\operatorname{div}X\big)\cdot\nabla H_F\,dx\\
 &\quad-\tfrac12\int_{G(t)}\nabla R_F^\top
       (M_X+(\operatorname{div}X)(\sigma\sigma^{\mathsf T}))\nabla H_F\,dx .
\end{aligned}
\]

For the local Rellich formula cut both functions off slightly beyond the field support. Where the cutoff is identically one, $B_t$ and the weak conormal are unchanged, as follows by testing \eqref{eq:weak340} there. Split the field across charts if needed. Formula \eqref{eq:rel340} is linear in the field and its first derivatives and requires no covariance preservation. In particular
\[
 M_X+(\operatorname{div}X)(\sigma\sigma^{\mathsf T})
 =\mathsf V\otimes((\sigma\sigma^{\mathsf T})\nabla\phi)+((\sigma\sigma^{\mathsf T})\nabla\phi)\otimes\mathsf V .
\]
Both terms must be retained. Time convolution is taken on zero extensions on a slightly larger patch and restriction to slices follows passage to the limit.

This equals $I_\phi$. At fixed time localize both functions by a larger cutoff and approximate in $H^1$ by smooth interior functions. Both expressions are continuous in this topology. For compact interior supports start with
\[
 \int_{G(t)} \{(L_t^*R_F)\phi P+R_F\partial_t(\phi\mathsf V)\cdot\nabla H_F
          -R_F\phi\mathsf V\cdot\nabla(L_t H_F)\}\,dx .
\]
Integrating the last term by parts and polarizing gives the preceding volume expression. Alternatively transfer $L_t$ to $\phi P$ in the first term and use \eqref{eq:CP} only for $L_tP-\mathsf V\cdot\nabla(L_tH_F)=(\dbV_{\mathsf V}-\partial_t\mathsf V)\cdot\nabla H_F$. The integral of the remaining $R_F P L_t\phi+R_F\nabla\phi^\top (\sigma\sigma^{\mathsf T})\nabla P$ is the integral of $P\mathcal C_{R_F}(\phi)$. This spatial identity requires no evolution equation for the approximating functions. Now $\nu=-n$ gives \eqref{eq:balance343}.

\emph{Joining times.} On chart patches, evolution for positive time up to an observation in each direction gives local zero-trace $H^1$ values on a smaller patch. Multiply by $f_j$ and use the local initial-value part of Lemma~\ref{qlem:energy343}. The one-sided strong and weak convergence of Corollary~\ref{cor:move341} applies. On ball patches use $J_\phi=-\int_{G(t)} H_F\operatorname{div}(R_F\phi\mathsf V)\,dx$ just before the observation and its original form just after. The bound $O((\delta_G^{\rm in})^{2\gamma-1})$ in Theorem~\ref{thm:trace339} still holds, with terms differentiating $\phi$ of order $O((\delta_G^{\rm in})^{2\gamma})$. Interior transmission follows by interior regularity on the side omitting the observation, and multiplication and short-time evolution on the other side. Indeed short-time exit probabilities tend uniformly to zero on interior compact sets, also for the forward factor by the reversed representation in Lemma~\ref{qlem:dual338}. Thus on both patches
\[
 J_\phi(s_j-)-J_\phi(s_j+)
 =\int_{G(s_j)}\phi R_{F,-}H_{F,+}\mathsf V\cdot\nabla f_j\,dx .
\]
The boundary product is integrable across observations by \eqref{eq:trace339} on ball patches and the local squared bounds on chart patches. Integrate \eqref{eq:balance343} on the open intervals and sum to obtain \eqref{eq:local343}. Local measures agree on overlaps because they represent the same distribution. Measurability follows from layer limits in Theorem~\ref{thm:trace339} and measurable kernels in Theorem~\ref{thm:move341}, respectively. Sum by a finite smooth partition of unity on the support. Terms involving $\partial_t\phi,\nabla\phi,D_x^2\phi$ also sum linearly without remainder. Finally choose a test equal to one near the intersection of the time support of the field with the closed tube. Then $\mathcal O_F=Z_\star\mathbb{E}_{Q_\star}[D_{\mathsf V}F]$ and $\mathcal I_F=Z_\star\mathbb{E}_{Q_\star}[FS_{\mathsf V}]$ by the interior covariation calculation of Theorem~\ref{thm:energy340}. This proves \eqref{eq:mixed343}.
\end{proof}

\begin{proof}[Proof of Corollary~\ref{cor:routes344}]
In the first case Lemma~\ref{glem:layer337} gives \eqref{eq:inner344} with $m_G=L$. Condition \eqref{eq:ball337} includes \eqref{eq:persist344}, and space-time regular points are slice regular. The second case uses the chart alternative directly.

To verify the direction of the implication, start with ${\delta_G^{\rm in}}(t,x)>0$. For short times \eqref{eq:ball337} at a nearest boundary point gives ${\delta_G^{\rm in}}(s,x)\le{\delta_G^{\rm in}}(t,x)+L|s-t|$. For a change from outside to inside take the endpoint toward $t$ of the interior time component containing $s$ on the time line through $x$. It is a space-time boundary point even if it is not a slice boundary point, so the same condition applies. Exchange times and subdivide. No exterior distance bound at a ball center is inferred from \eqref{eq:inner344} alone.

Treat $U=R_F,H_F$ separately on overlaps. Fix a non-observation time at which locally $B_tU\in L^2$, $\|\nabla U\|_\infty<\infty$ and \eqref{eq:trace339} hold. These times have full measure by Lemma~\ref{qlem:energy343} and the ball-patch gradient estimates in the proof of Theorem~\ref{thm:mixed343} on a countable collection of smaller cylinders. Choose a smooth test $p$ supported in a small neighborhood of a regular $C^2$ slice patch. Apply Green's formula at inner distance $a$. Since $n$ points inward,
\[
 \int_{\{{\delta_G^{\rm in}}>a\}}\!(p B_tU+\nabla p^\top (\sigma\sigma^{\mathsf T})\nabla U)\,dx
 =-\int_{\partial G(t)} (p (\sigma\sigma^{\mathsf T})\nabla U)(z+an(z))\cdot n(z)\,J_a(z)\,dS_t(z).
\]
The right integral is restricted to the local patch corresponding to the test support. Its parallel surface Jacobian $J_a$ tends uniformly to one there. Use volume integrability on the left and the fixed-time gradient bound and normal limit on the right. Comparison with \eqref{eq:weak340} yields $(\nu^{\mathsf T}\sigma\sigma^{\mathsf T}\nu) N_tU=(\nu^{\mathsf T}\sigma\sigma^{\mathsf T}\nu)\partial_nU$ surface almost everywhere. Ellipticity permits division by $(\nu^{\mathsf T}\sigma\sigma^{\mathsf T}\nu)$. The irregular remainder has zero surface measure.
\end{proof}

\subsection{Prescribed ends, exit distributions and contact paths}
\begin{proof}[Proof of Theorem~\ref{thm:pin345}]
\emph{Kernel at specified points.} By the path duality in the proof of Lemma~\ref{qlem:dual338}, at positive time separation the forward and weighted reverse killed densities coincide almost everywhere after exchanging variables. We explain how to remove exceptional endpoints. For each start, It\^o's formula on interior tests gives the adjoint equation in distributions. Fact~\ref{fact:interior399} supplies a smooth interior version of the terminal density. The columns of the smooth positive square root $[(\sigma\sigma^{\mathsf T})(t,x)/2]^{1/2}$ span the spatial directions by ellipticity, and the first-order field after subtracting the squares has time component $1$ or $-1$. The same holds in reverse. At a time endpoint take a fixed small interior cylinder about the spatial point up to that time and use the free kernel representation with an interior cutoff. Derivatives of the cutoff are separated in space from the evaluation point or separated in time. Dominated convergence gives a continuous terminal version, identified by continuity of expectations against interior tests.
Killed expectations of bounded terminal data are continuous at interior starts. Omit killing for a short initial time to get a continuous free evolution. Locally the error is bounded by a constant times the probability of leaving a fixed small ball in that time. This also works with the bounded reverse potential. Split the kernel at an intermediate time and use the bounded second density as terminal data to get continuity in the starting point. In the terminal point the free density bound and dominated convergence extend the split identity to all interior points. The same applies in reverse. Separate continuity and Fubini now give duality at every interior pair.

For the specified $c$ and any $0<s<T$,
\[
 Z_c=\int_{G(s)}\kG(0,a;s,x)\kG(s,x;T,c)\,dx .
\]
Choose the midpoint with density equal to the integrand divided by $Z_c$. Disintegrate the surviving forward paths and weighted reverse paths from $c$ by their midpoint positions and join independently. The mixing measure is absolutely continuous with respect to both midpoint measures. This gives \eqref{eq:fdd-bridge} on continuous paths independently of versions. The density through $s$ relative to the original diffusion is
\[
 \mathbf1_{[0,\tau_0^G)}(s)\kG(s,X_s;T,c)/Z_c .
\]
Thus the score up to the time support of the field incurs no terminal singularity.

\emph{Surface formula.} For each interior strip choose $s<T$ later than the strip and all observations strictly before $T$. Evolve $H_F^c$ backward from the bounded data $\kG(s,\cdot;T,c)$ at $s$, multiplied by any terminal observation. No $L^2$ datum at $T$ is used. On ball patches bound by short survival times the data bound and the product of observation bounds. On chart patches use Lemma~\ref{qlem:energy343}. The proof of \eqref{eq:balance343} and transmission now apply unchanged. Take covariation with the score of the conditional expectation of the survival indicator through $s$ times the observations and these terminal data. The volume term equals $Z_c\mathbb{E}_{Q_c}[FS_{\mathsf V}]$. The field vanishes at the pinned end, so no derivative there occurs. The free case is Theorem~\ref{thm:mixed343}.

For precision, limits of small-ball averages select jointly measurable terminal densities. Interior continuity makes their values unique. The split integral applies the first surviving measure to a bounded second kernel. First fix one endpoint off a null set and remove the exception in the other by continuity, then remove the remaining exception. Midpoint conditioning uses the normalized product density, assigning zero mass wherever either marginal vanishes. For fixed times the resulting unnormalized bridge measures, taken as zero where the kernel is zero, are measurable in the endpoints. Indeed their values on cylinders at a countable dense set of times are integrals of products of the measurable kernels. These cylinders generate the path Borel sets, so a monotone class argument suffices.

\end{proof}

\begin{proof}[Proof of Theorem~\ref{thm:join345}]
\emph{One-sided flux.} Use elapsed time $l$ in either direction, generator $\mathcal L_l$ and potential $q$ (zero forward and $c_-$ in reverse). Include a product of bounded smooth observations made before first exit. Let $t(l)=l$ forward and $t(l)=T-l$ in reverse. For smooth tests $p(l,x)$ compactly supported in space and in an open subinterval of $(0,T)$ after the last such observation, write $U$ for the weighted surviving density and $\mu$ for the measure of the elapsed exit time and exit position weighted up to exit. Both the density and the measure may be signed for marked observations. Stopped It\^o calculus gives
\begin{equation}\label{eq:dyn345}
 \int_{\latG} p\,d\mu=\int_0^T\!\!\int_{G(t(l))}
 U(l,x)[(\partial_l+\mathcal L_l+q)p](l,x)\,dx\,dl .
\end{equation}
Exits before the observations contribute zero. In reverse put a terminal observation into the initial measure. By duality the respective densities in physical time are $R_F,H_F^e$.

Expanding $\tfrac12\partial_{ij}((\sigma\sigma^{\mathsf T})_{ij}p)-\partial_i(b_i p)$ with summation gives first-order coefficient $\operatorname{div}(\sigma\sigma^{\mathsf T})-b$ and potential $c_-$. The weight derivative in elapsed reverse time has sign $+c_-$, and conversion to physical time uses $|dt|=dl$ for positive measures. By \eqref{eq:weak340} the outward conormal is $-(n^{\mathsf T}\sigma\sigma^{\mathsf T}n) N_tU$. Both exit densities thus have the same sign. Their product must be multiplied by $2/(Z_e (n^{\mathsf T}\sigma\sigma^{\mathsf T}n))$ to give the contact density.

On chart patches write $\mathcal L_l=\tfrac12 B_t+\beta_l\cdot\nabla$. Lemma~\ref{qlem:energy343} permits a bounded smooth zero-order term by including it in $P_t$. Even from a prescribed point the density is bounded after positive time. Time integration by parts on zero extensions and \eqref{eq:weak340} cancel the volume terms by $\partial_l U=\tfrac12 B_tU-\operatorname{div}(\beta_l U)+qU$, leaving $\tfrac12\int_{\latG} p (n^{\mathsf T}\sigma\sigma^{\mathsf T}n) N_tU\,d\lambda$.

On ball patches use $\chi_a$ from Theorem~\ref{thm:trace339}. For $p\chi_a$ the left side vanishes. The integrated time cutoff error is $O(a^\gamma\|m_G\|_1)$ and first-order spatial cutoff terms are $O(a^\gamma)$. The second-order term is bounded at each good time by $C\overline{M}_G(t)$ by layer volume and linear decay. On the regular part put $x=z+au n$. Its limit is
\[
 \tfrac12\int_{\latG} p (n^{\mathsf T}\sigma\sigma^{\mathsf T}n)\partial_n U\,d\lambda
 \int_1^2 u\psi''(u)\,du
 =-\tfrac12\int_{\latG} p (n^{\mathsf T}\sigma\sigma^{\mathsf T}n)\partial_n U\,d\lambda .
\]
Remove the irregular part by the slice projections of Theorem~\ref{thm:mixed343}. Thus the flux in \eqref{eq:dyn345} has positive sign. No exit mass remains on the part of the space-time boundary outside the slice boundaries. Empty products give \eqref{eq:exit345}.

\emph{Disintegration.} Extend stopped paths constantly and take regular conditional probabilities on a common continuous path space. Reverse the second path including its constant extension. Exit time and position are measurable and both exit measures for the empty observation product are finite, with the potential weight retained in reverse time. Since $\Lambda^{\rm base}_e$ is absolutely continuous with respect to each, both kernels are defined simultaneously up to its null sets. The local square bounds in the proof of Theorem~\ref{thm:pin345} give finiteness on interior strips. Split observations into $F_-,F_+$ away from observation times. Expressing the marked exit measures in two ways gives
\[
 \mathcal N_t R_F=K^-_{t,z}(F_-)\mathcal N_t R_0,\qquad
 \mathcal N_t H_F^e=K^{+,e}_{t,z}(F_+)\mathcal N_t H_0^e
 \quad(\lambda\text{-a.e.}).
\]
Domination by the product of bounds gives the identities also on zero-density sets. Each conditional law charges paths whose first exit is at the recorded space-time point, allowing earlier visits to the same spatial position. Concatenation is measurable and multiplication gives \eqref{eq:glue345}. Independence refers to the joined law conditional on the contact point.

For measurability, survival through $s$ means that the minimum interior distance on the interval is positive. Hence exit time and stopped position are Borel. Take the product of the conditional kernels and read the left coordinate for $s\le t$ and the right one otherwise. Agreement of both values at $t$ with $z$ is Borel by joint continuity of evaluation. Return a constant path on its complement. Evaluations on a countable dense time set generate the continuous-path Borel sets, proving measurability of concatenation and its image kernel.

\end{proof}

\begin{proof}[Proof of Corollary~\ref{cor:approach345}]
Use rational times and a countable dense family on an enclosing closed ball (rational polynomials with smooth cutoffs). Take points where both identities in the previous proof and \eqref{eq:trace339} hold simultaneously, both empty-product derivatives are positive and $\overline{M}_G(t)<\infty$. This misses only a $\Lambda^{\rm base}_e$-null set on the ball patches. Interior expectations on the two pieces are respectively
\[
 \frac{R_F(t,x_u)}{R_0(t,x_u)},\qquad
 \frac{H_F^e(t,x_v)}{H_0^e(t,x_v)} .
\]
Their limits are the prescribed conditional expectations. This countable family determines laws on continuous paths.

For tightness read both pieces from the contact side, using the weighted reverse diffusion on the left and the forward diffusion on the right. Let $w>0$ be the initial displacement, $l$ elapsed time and $Y$ the path. Through a small time $2h$ the interior law restricts the diffusion to survival, multiplies by the remaining factor and normalizes. By duality the left factor is $R_0(t-2h,Y_{2h})$, the right one $H_0^e(t+2h,Y_{2h})$. They and the short potential weight are uniformly bounded, and the denominator is at least $c_{t,z}w$.
Use stopping width $\ell=\sqrt h$ in the linear comparison of Theorem~\ref{thm:time339}. At fixed $t$, $(C+\overline{M}_G(t))\sqrt h$ is small enough and the ball radius loses at most $\overline{M}_G(t)h$. Thus the reference survival probability through $h$ is at most $C_{t,z}\min(1,w/\sqrt h)$. Condition at $h$, drop subsequent survival and apply the bounded-coefficient maximal inequality. Under the interior law,
\[
 \mathbb{E}\!\left[\sup_{h\le l\le2h}|Y_l-Y_h|^4\right]
 \le C_{t,z}w^{-1}\min(1,w/\sqrt h)h^2
 \le C_{t,z}h^{3/2}.
\]
Sum fourth-mean norms over dyadic intervals and use continuity to get $\|\sup_{l\le h}|Y_l-Y_0|\|_4\le C_{t,z}h^{3/8}$. Beyond fixed small $h$ the law mixes the remaining killed paths over their starts at $h$. Before multiplication by the remaining factor, the normalized start density is bounded by $C_{t,z,h}$ by survival through $h/2$ and the free density bound for the next $h/2$. Thus these path laws are dominated by a constant times the finite measure obtained by integrating the remaining unnormalized path measures over starting volume. Finiteness follows from the bounded remaining factor and bounded slice (for pinned ends integrate bridges multiplied by their kernels, taking zero at zero mass). This proves tightness there and, with the initial estimate, on the whole interval.
\end{proof}

\subsection{From weak normal derivatives to non-tangential limits}
\begin{qlem}[First-order approximation of a zero extension]
\label{qlem:blow346}
Use the coefficients of Theorem~\ref{thm:move341}. On a uniform slice chart patch satisfying \eqref{eq:inner344} with $m_G\in L^2(0,T)$, use the smooth interior representative of $U$. Suppose $\widetilde U$ is locally in $L^2_t H^1_x$ and $H^1_t L^2_x$, vanishes off the slices, and inside solves either equation of Theorem~\ref{thm:move341} with a smooth additive term locally bounded up to the lateral boundary. Assume $B_tU$ locally square integrable in space-time up to the boundary from inside. Then for $\lambda$-almost every $(t,z)$ in the patch, as $x\to z$ non-tangentially in $G(t)$,
\[
 U(t,x)=N_tU(z)\,n(t,z)\cdot(x-z)+o(|x-z|).
\]
\end{qlem}
\begin{proof}
\emph{Fixed slice.} At a good time put $f=B_tU$, $q=(n^{\mathsf T}\sigma\sigma^{\mathsf T}n) N_tU$. Locally \eqref{eq:weak340} gives in distributions
\[
 \operatorname{div}((\sigma\sigma^{\mathsf T})\nabla\widetilde U)=\mathbf1_{G(t)}f+q\,dS_t .
\]
Here $q$ is locally square integrable and is the negative outward conormal. Take a differentiability point of the graph which is a surface Lebesgue point of $q$. Also, for almost every $z$,
\begin{equation}\label{eq:small346}
 r^{2-d}\int_{B_r(z)\cap G(t)}|f|^2\longrightarrow0 .
\end{equation}
Indeed $dS_t(B_r(x))\le Cr^{d-1}$ bounds the integral of the left side over a smaller patch by $Cr\|f\|_2^2$. Sum over dyadic radii and interpolate by inclusion. Use coordinates centered at $z$ with last axis $n$ for the slice calculation.

First $m(r)/r$ is bounded, where $m(r)=(|B_r|^{-1}\int_{B_r}|\widetilde U|^2)^{1/2}$. Otherwise take successive record values of this ratio on dyadic radii $r_j\downarrow0$. Then $m(2r_j)\le2m(r_j)$ and $m(r_j)/r_j\to\infty$. The functions $V_j(y)=\widetilde U(r_jy)/m(r_j)$ are bounded in $L^2(B_2)$ and also in $H^1(B_{3/2})$. Indeed test inside the slice with the zero-trace function $V_j$ times a squared cutoff to get
\[
 \|\nabla V_j\|_{L^2(B_{3/2})}
 \le C\left(\|V_j\|_{L^2(B_2)}
 +\frac{r_j^2}{m(r_j)}\|\mathbf1_{G(t)}(r_j\cdot) f(r_j\cdot)\|_{L^2(B_2)}\right).
\]
The second term vanishes by \eqref{eq:small346}. In the full distributional equation the surface term also vanishes, since it is $r_j/m(r_j)$ times a locally bounded measure on the dilated surface. Coefficients converge locally uniformly to $(\sigma\sigma^{\mathsf T})(t,z)$. Every subsequential strong $L^2(B_1)$ limit obtained by compactness is harmonic for this constant matrix and vanishes on the lower half-ball by graph differentiability. Unique continuation for harmonic functions contradicts unit mean square.

To distinguish the two normalizations, let $y=(x-z)/r$ and write $dS^{(r)}$ for surface area on the rescaled boundary. The divergence equation for $\widetilde U(t,z+ry)/b_r$ has right hand side
\[
 \frac{r^2}{b_r}(\mathbf1_{G(t)}f)(z+ry)\,dy+
 \frac r{b_r}q(z+ry)\,dS^{(r)}(y).
\]
The volume density has $L^2(B_M,dy)$ norm $(r/b_r)(r^{2-d}\int_{B_{Mr}(z)\cap G(t)}|f|^2)^{1/2}$. At a surface Lebesgue point the surface term has variation $O_M(r/b_r)$. Both vanish along the record sequence for $b_r=m(r)$, whereas the surface term can persist for $b_r=r$. The sign agrees with $\operatorname{div}((\sigma\sigma^{\mathsf T})(t,z)\nabla(n\cdot y)_+)=(n^{\mathsf T}\sigma\sigma^{\mathsf T}n)\,d\mathcal H^{d-1}|_{n^\perp}$.

Now scale by $r$ itself along arbitrary $r\downarrow0$. The same compactness holds on every fixed ball. The dilated surface term tends to $q(z)\,d\mathcal H^{d-1}|_{\{y_d=0\}}$. Indeed also take a Lebesgue point of the original chart gradient. The rescaled graphs converge locally uniformly to their tangent plane and the area factors in local $L^1$. The term $q-q(z)$ vanishes in surface mean. Subtracting $N_tU(z)(y_d)_+$ from any limit leaves a globally harmonic function zero on the lower half-space. Thus without subsequence selection,
\[
 \widetilde U(t,z+r y)/r\longrightarrow N_tU(z)(n\cdot y)_+
 \quad\text{in }L^2_{\rm loc}(dy).
\]

\emph{Time and point evaluation.} For each fixed integer $M\ge1$, at $\lambda$ almost every point,
\[
 r^{-d}\int_{t-Mr^2}^{t+Mr^2}\!\int_{B_{Mr}(z)}
 |\partial_s\widetilde U(s,x)|^2\,dx\,ds\longrightarrow0 .
\]
Integration over a smaller patch against $\lambda$ gives at most $C_Mr\|\partial_s\widetilde U\|_2^2$ by the area bound and time length. Sum dyadically again. Time Cauchy--Schwarz bounds
\[
 \sup_{|\theta|\le M}\int_{B_M}
 \left|\frac{\widetilde U(t+r^2\theta,z+ry)-\widetilde U(t,z+ry)}{r}\right|^2dy
\]
by a constant times the preceding quantity. Thus the spatial limit holds also in rescaled space-time. For a non-tangential sequence take $r=|x-z|$. Since ${\delta_G^{\rm in}}(t,x)\ge r/C$, \eqref{eq:inner344} gives a fixed-size interior cylinder around each rescaled evaluation point. In fact distance varies by at most $\sqrt M r\|m_G\|_{L^2(t-Mr^2,t+Mr^2)}=o(r)$ on time scales $Mr^2$. The points also stay away from the tangent plane.
On this cylinder subtract the limiting linear function. The resulting equation has source $O(r)$. The interior value is bounded by a constant times the space-time $L^2$ norm of the difference plus the source supremum. Indeed cut off at the initial side in the direction of evolution and near the spatial edges. Transfer derivatives on the solution in cutoff terms by spatial integration by parts in the fundamental solution representation. Cutoff derivatives are separated from the evaluation point. Use the kernel on a fixed smooth ball around the patch before rescaling. Fact~\ref{fact:dirichlet} applies there to the equation and its time-reversed adjoint, so it also bounds the derivative in the variable of integration by duality. Under the parabolic change of variables the kernel and this derivative acquire factors $r^d$ and $r^{d+1}$, respectively. The Gaussian bounds are therefore uniform on the separated supports. The source uses only the kernel mass bound. This proves the asserted first-order expansion.
\end{proof}

Use the locally $L^2_x$-continuous representative in time. The time length $Mr^2$ cancels the squared normalization $r^{-2}$, giving $Mr^{-d}$ after the spatial change of variables. The exceptional set for the slice limit is measurable by testing the $L^2(B_M)$ errors at positive rational radii, since translations and positive dilations are continuous in $L^2_{\rm loc}$. Thus integrating over time requires no measurable choice of chart axes. In the interior estimate the source becomes $rg(t+r^2\theta,z+ry)$, which uses boundedness up to the lateral boundary locally. Only $g=0,1$ occur below.

\begin{proof}[Proof of Theorem~\ref{thm:nt346}]
On the chart patches of Theorem~\ref{thm:mixed343} we have the uniform slice charts and \eqref{eq:inner344} with $m_G\in L^2(0,T)$. Work locally away from observation times and both time endpoints. After a positive time gap in the respective direction the data are bounded, also for a pinned end by the argument of Theorem~\ref{thm:pin345}. For $U=R_F,H_F^e$, Lemma~\ref{qlem:energy343} thus supplies the two Sobolev bounds for the zero extension and the interior $L^2$ bound for $B_tU$ up to the boundary on a smaller cylinder. The source is zero and we use the smooth interior versions as in the interior equations in the proof of Theorem~\ref{thm:intrinsic337}. At each fixed nonobservation time the kernel expressions are continuous in the spatial variable by the splitting argument of Theorem~\ref{thm:pin345}. Thus for almost every such time they agree everywhere inside the slice with the smooth versions, by Fubini and spatial continuity. Hence Lemma~\ref{qlem:blow346} gives \eqref{eq:nt346}. We also apply these lemmas to
\[
 W_G^+(t,x)=\int_t^T\!\int_{G(s)}\kG(t,x;s,y)\,dy\,ds,\qquad
 W_G^-(t,x)=\int_0^t\!\int_{G(s)}\kG(s,y;t,x)\,dy\,ds .
\]
The first is expected remaining lifetime forward. The second is the reverse counterpart with the potential weight of Lemma~\ref{qlem:dual338} up to each elapsed time. They satisfy respectively the backward and forward adjoint equations in elapsed time with unit source and zero initial data.

No derivative of a kernel at vanishing time separation is integrated. Add a smooth interior source $g$ on the grid approximations of Lemma~\ref{qlem:energy343}. The first estimate incurs $2(g,U)\le\|g\|_2^2+\|U\|_2^2$ and the local one $4(\xi g,\xi U')\le\frac12\|\xi U'\|_2^2+8\|\xi g\|_2^2$. In the Rellich bound the extra $-2g$ in $B_tU$ costs $CM\sqrt{\mathcal E_\xi}\|\xi g\|_2\le C M^2\mathcal E_\xi+C\|\xi g\|_2^2$. Approximate the unit source in $L^2$ on each cell. The grid transmission is unchanged. Composition of the variation of constants formula on the cells integrates the evolution from each source time. Convergence of survival indicators and bounded weights give the two displayed representations by dominated convergence. Thus both the volume and local time derivative estimates hold. Interior regularity with unit source gives smooth versions. They agree with the expectations at every interior point. Indeed, condition in the corresponding direction after times $h\downarrow0$ chosen so that the versions agree almost everywhere in space on the resulting slices. The killed transition has a density and the source contribution before $h$ is $O(h)$. The short reverse weight lies between $e^{-h\|c_-\|_\infty}$ and $e^{h\|c_-\|_\infty}$. Both versions are bounded by $T\exp(T\|c_-\|_\infty)$, for the smooth version by continuity. Path continuity and dominated convergence now give the assertion.

It suffices to consider integer apertures $C_0\ge1$ and discard the countable union of exceptional sets, since increasing the aperture includes every narrower approach. Take points good simultaneously for the countable tests of Corollary~\ref{cor:approach345} and $W_G^\pm$. We have $\Lambda^{\rm base}_e\ll\lambda$ and both $N_tR_0,N_tH_0^e$ are positive $\Lambda^{\rm base}_e$ almost everywhere. With $w=|x-z|$, graph differentiability gives $n\cdot(x-z)\ge w/(2C_0)$ for small $w$: the orthogonal projection onto the tangent plane lies within $o(w)$ of a graph point and the scaled interior points stay on the inward side. By \eqref{eq:nt346} both denominators are bounded below by $cw$, and $W_G^\pm(t,x)\le C' w$. Here $x,w$ refer to the respective piece. The observation ratios thus converge to the same one-sided conditional expectations as in the proof of \eqref{eq:glue345}.

Let $\tau_\pm$ denote reference lifetimes read from contact. For $h$ within the remaining horizon, the positive lower bound on the potential weight gives
\[
 h P_{t,x}(\tau_\pm>h)\le C W_G^\pm(t,x)\le C_{t,z,C_0} w .
\]
Thus for small $h$ the fourth moment argument of Corollary~\ref{cor:approach345} becomes
\[
 \mathbb{E}\!\left[\sup_{h\le l\le2h}|Y_l-Y_h|^4\right]
 \le C_{t,z,C_0}w^{-1}\min(1,w/h)h^2\le C_{t,z,C_0}h .
\]
Summing fourth-mean norms dyadically gives $O(h^{1/4})$. Beyond fixed $h$ the same finite-measure domination follows using the survival estimate through $h/2$. This proves tightness on continuous paths. The countable tests determine the limit uniquely. For a common joining point use convergence of the product measures and continuity of concatenation on the closed set of matching endpoints.

More explicitly, the mixing density multiplying the unnormalized remaining path kernel at elapsed time $h$ is bounded, by survival to $h/2$, the free kernel bound over the next $h/2$ and the lower bound on the denominator, by
\[
 C_{t,z,C_0}w^{-1}\min(1,w/h)h^{-d/2}
 \le C_{t,z,C_0} h^{-1-d/2}.
\]
The reverse weight is bounded. For fixed small $h$ the remaining kernel integrated over positions is finite, since the time left to a pinned end is positive and its density is bounded. This domination need not be uniform in $h$. The preceding dyadic sum controls oscillations down to elapsed time zero by continuity.

\end{proof}

\begin{proof}[Proof of Corollary~\ref{cor:grid346}]
The one-sided proof of \eqref{eq:dyn345} applies from an interior grid point. Identify flux on intervals separated from the start and exhaust by countably many such intervals. Exit measures are measurable kernels of the start. At each fixed starting time take the density of the kernel times $dx$ relative to $dx\,d\lambda$ for a jointly measurable version. Use \eqref{eq:exit345} separately at $(0,a)$. By the Markov property at $v$, the left joint density of position and exit is $\kG(s,x;v,y)j^+(v,y;t,z)$. Integration in $y$ gives the denominator.
On the right the reverse density from the end to $v$ is $H_0^e(v,y)$ and the remaining exit density is $j^-(v,y;t,z)$. Weights multiply. For $t<v<w<T$ the joint density of two positions and exit is
\[
 j^-(v,y;t,z)\kG(v,y;w,\xi)H_0^e(w,\xi).
\]
This uses weighted duality. Divide by the marginal and iterate on the finite grid. Zero-density sets have zero joint mass.

After choosing the joint densities at each grid time, compose the kernels first as measures. The exceptional sets for the density identities are then $dx\,d\lambda$-null. Absolute continuity of $\Lambda^{\rm base}_e$ with respect to $\lambda$ and the interior position densities permit all finitely many identities simultaneously. The first denominator on the right is $\int_{G(v)}j^-(v,y;t,z)H_0^e(v,y)\,dy=\widehat j_e(t,z)$. The entire weighted exit measure is left unnormalized.

\end{proof}

\subsection{Proofs of the additional contact results}
\paragraph{Proof of \ref{thm:convex331}.}
Retain the notation of Section~\ref{subsec:layers331}.
\begin{proof}
Work in the relative uniform topology with the prescribed ends. The support function $p(t,v)=\max_{y\in\overline{G(t)}}v\cdot y$ is continuous on time times the unit sphere. Thus $K(G)$ is open convex, defined by $\max_{t,|v|=1}(v\cdot w(t)-p(t,v))<0$, with maximum zero on its boundary. Equality defines the contact pairs $(t,v)$ and excludes pinned ends. Since each interior point remains interior locally, a finite cover and partition of unity in time give an interior path taking the prescribed endpoint values.
\emph{Slices and signs.} For a unit direction $u$, write $X=Y+Zu$, where $Z=S_u$ is standard normal independent of $Y$. Use finite ends of the open slice $\{z:Y+zu\in K(G)\}=(a_Y,b_Y)$, with no contribution from empty slices. The ends are measurable by rational tests. One-dimensional integration by parts with standard normal density $\varphi$ gives
\[
 B_u=\mathbb{E}_Y[\varphi(b_Y)\delta_{Y+b_Yu}-\varphi(a_Y)\delta_{Y+a_Yu}].
\]
Thus $B_h$ is carried by the boundary, with $\|B_h\|_{\rm TV}\le2\varphi(0)\|h\|_{\mathcal H}$, and linearity follows from uniqueness on tests. At a right end all contact pairs satisfy $v\cdot u(t)\ge0$ by stepping back inside. At a left end the inequality reverses.

\emph{Simultaneous directions.} Use the piecewise linear $g$ from Theorem~\ref{thm:edge330}. Enumerate a countable dense rational linear space containing the $ge_i$ as $(h_j)_{j\ge1}$. Set
\[
 \lambda=\sum_{j\ge1}\frac{2^{-j}|B_{h_j}|}{1+\|h_j\|_{\mathcal H}},
 \qquad b_w(h_j)=\frac{dB_{h_j}}{d\lambda}(w).
\]
Off one null set $b_w$ is nonzero and rational linear, with $b_w(h)\ge0$ whenever some contact pair satisfies $v\cdot h(t)>0$. Indeed this event is measurable by compact projection with lower bounds $1/n$, and left ends give it no mass. Fix any such nonzero evaluation $L(h)=v\cdot h(t)$ and choose $L(h_*)>0$. Apply the sign test to $h-qh_*$ with rationals approaching $L(h)/L(h_*)$ from both sides. Then $b_w=c(w)L$ with $c(w)>0$. All contact evaluations are therefore positively proportional. Density and piecewise linear directions separating distinct times imply uniqueness of the time and then of the unit normal.
The unique pair is measurable by the same projection argument. Put $\Gamma=c\lambda$, where $c=(\sum_{i=1}^d b_w(ge_i)^2)^{1/2}/g(r)$.

\emph{Finiteness and traces.} Fix $0<\alpha<1/2$. Near each pinned end the sections contain a ball of uniform positive radius about the endpoint. Thus $g(r)^{-1}\le C(1+[w]_\alpha^{1/\alpha})$ and $g(r)\Gamma\le\sum_{i=1}^d |B_{ge_i}|$. On slices along $u=ge_i/\|ge_i\|_{\mathcal H}$, any score given by a finite linear combination of centered evaluations takes the form $R_h(Y)+z(h,u)_{\mathcal H}$ at $Y+zu$. The centered normal $R_h$ has standard deviation at most $\|h\|_{\mathcal H}$. Consequently
\[
 \Gamma(E)<\infty,\qquad
 \|S_h\|_{L^p(\Gamma)}\le C_p\|h\|_{\mathcal H},\qquad 1\le p<\infty .
\]
Indeed $[Y+zu]_\alpha\le[Y]_\alpha+|z|[u]_\alpha$ at either end. The preceding increment bounds give all finite moments of $[Y]_\alpha$, and $\varphi(z)$ absorbs all powers of $|z|$. Apply these bounds at both ends and use H\"older.
Convergence in $\mathcal H$ implies uniform convergence, extending the first identity of \eqref{eq:polar331} to all directions. The vectors $k_{r,n}$ are continuous bounded combinations of covariance columns. Testing the components on cylinders gives the other two identities. Approximation by evaluations gives common score versions in $L^p(\mu+\Gamma)$. Use smooth score cutoffs for finite sums in Lemma~\ref{lem:iteration}, then remove cutoffs and approximations in order by the moment bounds.
\end{proof}

\paragraph{Proof of \ref{thm:project332}.}
Retain the notation of Section~\ref{subsec:slice332}.
\begin{proof}
Apply the lemma on the affine space with fixed start using its translation space. Take a countable dense rational linear space containing $t v_j$ for an orthonormal basis $v_j$ of $V$. Enumerate it as $h_i$ and set $\lambda=\sum_{i\ge1}2^{-i}|B_{h_i}|/(1+\|h_i\|_{H_V})$ as in Theorem~\ref{thm:convex331}. At a right end a small step back enters the interior, so every contact pair $(t,n)$ satisfies the strict inequality $n\cdot h_i(t)>0$. At left ends the sign reverses. Thus for $\lambda$-almost every path at least one direction has nonzero evaluation at every contact pair.
Uniqueness of measures makes $b(h)=dB_h/d\lambda$ rational linear off a common null set. For each contact evaluation $L(h)=n\cdot h(t)$, positivity of $L(h)$ implies $b(h)\ge0$. Choose $L(h_*)>0$ and apply this to $h-qh_*$ with rationals tending to $L(h)/L(h_*)$ from both sides. Thus $b$ is a positive multiple of each $L$ since the densities do not vanish simultaneously. Polygonal paths separate distinct positive times, proving uniqueness of $r$ and of the projected unit direction. Contact pairs are closed conditions on compact time and sphere factors. Restrict to $|P_Vn|\ge1/k$, project closed sets and take countable unions to obtain measurability. Hence set
\[
 d\Gamma_V=r^{-1}\Big(\sum_{j=1}^{\dim V} b(t v_j)^2\Big)^{1/2}d\lambda .
\]
An initial uniform interior ball gives $r^{-1}\le C(1+[w]_\alpha^{1/\alpha})$. For $h(t)=tv_j$ take coordinate $\ell(w)=v_j\cdot(w(T)-x)/T$. Put $q=1/\alpha$ and estimate both endpoint values of $(1+[y]_\alpha^q+|z|^q)p_y(z)$. The mean integral of its absolute derivative is bounded by
\[
 C \mathbb{E}[(1+[X]_\alpha^q)(1+|S_h|)]<\infty
\]
since $|z|+[y]_\alpha\le C[X]_\alpha$. The function itself is integrable too, hence vanishes at infinity. Its weight dominates $1+[w]_\alpha^q$ up to a constant. Thus $\Gamma_V\le r^{-1}\sum_{j=1}^{\dim V}|B_{tv_j}|$ is finite. The lemma's bound and uniform convergence extend the formula to all directions.
\end{proof}

\paragraph{Proof of \ref{cor:semi335}.}
Retain the notation of Section~\ref{subsec:scope335}.
\begin{proof}
Take $1/\alpha<q<p/2$ in the proof of \eqref{eq:tail334}. Uniqueness on tests gives linearity of scores in $L^2$ and of the measures. Apply Riesz representation at each $D$. For disjoint $D_j$ for every $N\ge1$ the signed sum $\sum_{j=1}^N\pm M_{K(G)}(D_j)$ has norm bounded by the displayed semivariation. Averaging its square over independent fair signs bounds $\sum_{j=1}^N\|M_{K(G)}(D_j)\|_{H_V}^2$ by the squared semivariation. Failure of the Cauchy property would give infinitely many disjoint consecutive blocks with norms bounded below, contradicting the same estimate on the block sums. Identify the limit by inner products.
\end{proof}

\paragraph{Proof of \ref{thm:repeat350}.}
Retain the notation of Section~\ref{subsec:common350}.
\begin{proof}
Choose $J$ containing the time supports in its interior. First the first-order identity of Theorem~\ref{thm:pin345} and \eqref{eq:glue345} extends to every $C_b^1$ path test $H$. For linear interpolation $L_N$ on a grid,
\[
 D_{\mathsf V_i}[H(L_Nw)]=DH(L_Nw)[L_N(\mathsf V_i(\cdot,w(\cdot)))]\longrightarrow D_{\mathsf V_i}H(w).
\]
At fixed grid approximate the finite-dimensional $C^1$ function with its first derivatives on a product of closed balls containing the tube by finite sums of smooth products. Cut off, convolve with a product kernel and take Riemann sums. Fix time zero at $a$. The limits follow successively from $\|L_N\|\le1$, bounded fields on the tube, finiteness of $\Pi_{e,J}$ and Lemma~\ref{qlem:score350}.

Next $D_{\mathsf V_i} I_N(\alpha,g)\to\mathfrak d_i I(\alpha,g)$ in every finite $L^p(Q_e)$, $p\ge1$. On each edge let bars denote endpoint averages and $\Delta$ differences. Differentiating the symmetric term gives
\[
 \overline{(D_x\alpha)\mathsf V_i}\cdot\Delta X
 +\overline\alpha\cdot\Delta\mathsf V_i .
\]
Taylor expansion about the space-time midpoint gives for the second term
\[
 \overline{(D_x\mathsf V_i)^\top\alpha}\cdot\Delta X+
 \overline{\alpha\cdot\partial_t\mathsf V_i}\,\Delta t+
 O((\Delta t+|\Delta X|)^3).
\]
Even quadratic terms cancel in the difference and averaging differs from midpoint evaluation by a second-order term. Bounded density just beyond the support and the increment bounds give $O(2^{-N/2})$ in $L^p$ for the sum of remainders. Differentiating the time sum gives ordinary Riemann convergence. This accounts for the time component in \eqref{eq:pull350}. For the undifferentiated sums and the transformed one-forms on the right of \eqref{eq:pull350}, the $L^p$ error bound of order $2^{-N/2}$ in the proof of Lemma~\ref{qlem:score350} transfers to $Q_e$ by the bounded density on this band. Thus both $I_N$ and its first variation converge in every finite $L^p(Q_e)$.

Finally let $P$ be a polynomial in finitely many $I$ and replace each by $I_N$ to obtain $P_N$. Take $\chi\in C_c^\infty(\mathbb R)$ equal to one near zero and $\psi_R(y)=y\chi(y/R)$. Apply the first-order identity to $\psi_R(P_N)H$ at fixed $R$, cutting off grid variables outside a neighborhood of the closed tube if needed. In the interior the derivative convergence above and H\"older give $D_{\mathsf V_i}P_N\to\mathfrak d_iP$ in every finite $L^p$. No derivative occurs in the contact term, so boundedness of $\psi_R$ and almost sure convergence of the common versions suffice as $N\to\infty$. Now use $\sup_{R\ge1}\|\psi'_R\|_\infty<\infty$, $|\psi_R(y)|\le C|y|$ and Lemma~\ref{qlem:score350} as $R\to\infty$ to obtain
\[
 \mathbb{E}_{Q_e}[P D_{\mathsf V_i}H]=\mathbb{E}_{Q_e}[(S_iP-\mathfrak d_iP)H]
 -\int_{\latG}(\mathsf V_i\cdot n)K^e_{t,z}(PH)\,d\Lambda^{\rm base}_e .
\]
For forming tests alone one may cut off fields outside the tube. Substitute $P=\Pw_{j-1},H=F_{>j}$ and telescope as in Lemma~\ref{lem:iteration}. No commutation of fields is used.

For $D_{\mathsf V_1}D_{\mathsf V_2}F$ first move $D_{\mathsf V_1}$, then move $D_{\mathsf V_2}$ with $P=S_1$. Thus the interior factor is $S_2S_1-\mathfrak d_2 S_1$. In $D_{\mathsf V_i}\psi_R(P_N)=\psi'_R(P_N)D_{\mathsf V_i}P_N$, first replace the second factor by its $L^1(Q_e)$ limit. Boundedness and almost sure convergence of the first factor then suffice. Cutting fields off beyond a ball containing the tube makes $H=F_{>j}$ a $C_b^1$ test.

For a direct order check put $B_i(H)=\int_{\latG}(\mathsf V_i\cdot n)K^e_{t,z}(H)\,d\Lambda^{\rm base}_e$. Apply the weighted first-order identity with $P=S_1,H=F$ and subtract the reversed calculation:
\begin{equation}\label{eq:bracket352}
\begin{aligned}
 \mathbb{E}_{Q_e}\big[DF(X)[(D_x\mathsf V_2)\mathsf V_1-(D_x\mathsf V_1)\mathsf V_2]\big]
 &=\mathbb{E}_{Q_e}[(\mathfrak d_1S_2-\mathfrak d_2S_1)F]\\
 &\quad-B_1(D_{\mathsf V_2}F-S_2F)+B_2(D_{\mathsf V_1}F-S_1F).
\end{aligned}
\end{equation}
The fields on the left are evaluated along the path. Symmetry cancels the second derivative. No first-order formula for the bracket is required.

\end{proof}

\section{Proofs of the compensated formula and its consequences}\label{sec:comp-proof}

We prove the results of Section~\ref{sec:comp} using the estimates in
Section~\ref{subsec:compL}. The argument for the observation law separates
the first positive time from the remaining intervals.

\subsection{Finite observations with continuous monitoring}
\begin{proof}[Proof of Theorem~\ref{dir397:main}]
Under Assumption~\ref{dir397:ass}, Semi-general Lemma~\ref{dir397:density}
gives the free law and its approximations. For $0<a<t_1/2$ replace all
fields by $\chi h_i$, where $\chi$ is zero up to $a/2$, linear from zero
to one on $[a/2,a]$, and one thereafter. This changes neither the observations
nor \eqref{dir397:kill}. The row at $a/2$ is independent of the flows.
By \eqref{dir397:free} its $E_\gamma$ norm is at most $C_\gamma a^{-d/4}$.
Use Semi-general Lemma~\ref{dir397:cancel} with $D_0=2/a$ on the first
interval and $D_0=0$ after $a$. For each fixed positive gap the undifferentiated
kernel is bounded by the free density at the inverse images of the endpoints
times the inverse terminal Jacobian. Consequently \eqref{dir397:free} gives
\[
 \|p^\Phi\|_{\alpha,\beta}^2\le C(t-s)^{-d/2}
             \int_{\mathbb R^d}w_{\alpha-\beta}(x)\,dx
       \quad(\beta-\alpha>d/2).
\]
All estimates are uniform along the approximations. Semi-general
Lemma~\ref{dir397:assemble} now applies.
\end{proof}

\begin{proof}[Proof of Corollary~\ref{dir397:count}]
An inactive letter gives zero in a spatial product, as in Semi-general
Lemma~\ref{dir397:zeros}. Otherwise $|I|\le p(t)+1$. Expanding $H_I (\sigma\sigma^{\mathsf T})$
uses at most this many derivatives of $(\sigma\sigma^{\mathsf T})$. Expanding $H_I c$ uses in
addition one more derivative of $(\sigma\sigma^{\mathsf T})$ and at most $|I|$ derivatives of $b$.
The bounds in Assumption~\ref{dir397:ass} follow after increasing $M$
and replacing $B$ by $C(1+B)$.
\end{proof}

\begin{proof}[Proof of Theorem~\ref{hyp397:main}]
Under Assumption~\ref{hyp397:ass} the coefficients are bounded and uniformly Lipschitz in space on the
finitely many intervals. Thus the solution is strong, nonexplosive and
unique. Its $1/3$-H\"older norm has all finite moments by the increment
and dyadic argument of Semi-general Lemma~\ref{hyp397:cov}, now using
$q>6$. The coordinate exponential martingale bound gives probability
at most $C\exp(-c/a)$ of leaving any fixed initial interior cylinder
before sufficiently small $a$, uniformly for sufficiently small
displacements by reducing the radius. For a transition in one interval
the undifferentiated kernel is dominated, after the endpoint changes
of variables, by the free transition, since the killing is nonnegative.
In \eqref{hyp397:box} choose both order parameters zero and both
widths $\Delta/3$, $\Delta=1\wedge(t-s)$. Squaring and summing over unit
terminal cubes gives
\[
 \int_{\mathbb R^d}|p^\Phi(s,x;t,y)|^2 w_{-\beta}(y)\,dy
 \le C\Delta^{-M} w_{-\beta}(x).
\]
Indeed the inverse changes of variables have bounded displacement and
Jacobian. The weight ratio grows at most polynomially with the distance
between cubes, whereas the exponential bound is summable. Therefore
$\|p^\Phi\|_{\alpha,\beta}^2\le C\Delta^{-M}\int_{\mathbb R^d}
 w_{\alpha-\beta}(x)\,dx<\infty$ if $\beta-\alpha>d/2$.
The differentiated operators satisfy \eqref{hyp397:op} by Semi-general
Lemma~\ref{hyp397:operator}.

Insert all partition points among the observations and put
$v_1=t_1\wedge s_1$. For $0<a<v_1/2$ choose
\begin{equation}\label{hyp397:rowtime}
 b_a\in[a/2,a],\qquad
 p(l)\ge p(b_a)\quad\text{if }|l-b_a|\le a/(4k+8).
\end{equation}
Start at $3a/4$. If the indicated neighborhood contains a point with
smaller value, move to that point. There are at most $k$ strict
decreases. The total distance including the last inspection is at most
$(k+1)a/(4k+8)<a/4$, proving \eqref{hyp397:rowtime}.

There is no killing before $b_a$. Take as first row the image under
$\Phi_{b_a}$ of the free law from $(0,x_0)$ to time $b_a$.
For $I=(i_1,\ldots,i_q)$, \eqref{hyp399:order} gives its $R_I$
derivative on a smooth compactly supported test $g$ as
\[
 \int_{\mathbb R^d}\pfree(0,x_0;b_a,y)
       (H_{i_1}\cdots H_{i_q}T_{\Phi,b_a}g)(y)\,dy ,
\]
where the fields are evaluated at time $b_a$.
Only orders at most $p(b_a)+1$ can be nonzero. Transfer these derivatives
onto the density and the coefficients by \eqref{hyp397:box} with
initial parameter zero and terminal parameter $p(b_a)$, using widths
$(1\wedge b_a)/3$ and $a/(4k+8)\wedge((1\wedge b_a)/3)$.
The fixed-start estimate and summation of the Gaussian tail with any
polynomial weight give an $E_\gamma$ density bounded by $C a^{-M}$
for each $\gamma\in\mathbb R$. The same is true after the change
of variables by the flow. On the next transition use
\eqref{hyp397:op} with initial width $a/(4k+8)$ for small $a$.
Any extra subdivision points needed between $b_a$ and $v_1$ may be
fixed in $(v_1/2,v_1)$. All other endpoint widths are positive and
independent of $a$, even at partition points, using the appropriate
one-sided intervals. These are precisely the bounds for the delayed
law in Semi-general Lemma~\ref{dir397:assemble}. Applying that lemma
and projecting away the inserted observations proves the assertions.
Finally $p(t)\le\max_{u\in B_\ell}p(u)\le\#\bigcup_{u\in B_\ell}J(u)$,
which gives both sufficient replacements in \eqref{hyp397:orders}.
\end{proof}

\begin{proof}[Proof of Corollary~\ref{uni397:late}]
Choose $0<\tau'<\tau$, before the first partition point in the bracket
case. In the proof of Semi-general Lemma~\ref{dir397:assemble} use
monitoring from time zero and take as initial row the law at $\tau'$
weighted by the exponential in \eqref{dir397:kill} stopped at $\tau'$.
This row is independent of the displacements and dominated by the free
law. For initial point $z$ replace $w_\gamma(x)$ throughout by
$(1+|x-z|^2)^\gamma$. By \eqref{dir397:free} or the sum of
\eqref{hyp397:box} over unit cubes, the row norm in every such weighted
space is bounded independently of $z$. The remaining intervals have
fixed endpoints. Translation of the weight does not change the bounds
on its logarithmic derivatives or on its ratios between cubes.
The estimates of Semi-general Lemma~\ref{dir397:cancel} with $D_0=0$
or \eqref{hyp397:op} therefore have the same uniformity.
In the elliptic case the domain enters only through a nonnegative
killing term. These estimates apply along the spatial approximations
there as well.

Consequently \eqref{dir397:delayed} and \eqref{dir397:taylor} hold with
$a=0$ and the factor $1+a^{-N}$ replaced by one.
Order zero converges in variation for each $z$ by the contact estimate
in Semi-general Lemma~\ref{dir397:assemble}. The same fixed-difference
argument there gives convergence at successive increasing words and
preserves the common bounds. If $z\notin G(0)$ the initial value is
unchanged by all the flows, so survival is impossible.
\end{proof}

\begin{proof}[Proof of Proposition~\ref{uni397:join}]
In interval $B_\ell$ keep the observations in $(s_{\ell-1},s_\ell]$
and append $s_\ell$ if necessary. Denote the resulting observation
kernel with survival on $B_\ell$ after displacement by $P_\ell^\Phi$.
Since every flow fixes all intermediate endpoints, the final coordinate
of one kernel is exactly the starting point of the next.
The Markov property identifies their product with the enlarged
surviving law. Testing survival twice at a junction leaves its indicator
unchanged.

On an active first interval use Theorem~\ref{dir397:main} or
\ref{hyp397:main} at the fixed initial point. On subsequent active
intervals shorten the initial interval of vanishing fields to end
before the first observation, and apply Corollary~\ref{uni397:late}.
This bounds the derivatives and the next difference quotients
uniformly in the entering point. Inactive kernels are unchanged
and have mass at most one. Each derivative is a signed kernel since
its values on Borel sets are limits along a countable sequence of
difference quotients.

For a finite signed measure $M$ on a measurable space $S$ and signed kernel $P$ starting from $S$,
\[
 \|M(dz)P(z,dw)\|_{\mathrm{TV}}\le
 \int_{S}\|P(z,\cdot)\|_{\mathrm{TV}}\,|M|(dz).
\]
The uniform kernel bounds control errors from differentiating the
preceding measure. For errors in kernel quotients apply dominated
convergence against the fixed preceding measure. The resulting product
rule at each step gives exactly the assignments in the statement.
If a set is null for the undifferentiated product, its last section is
null for the last kernel almost everywhere under the preceding product.
It is therefore null for the differentiated last kernel as well.
Induction on the preceding intervals gives absolute continuity of
each product term. Projection preserves both this property and
convergence in variation. Separating the constant in the payoff
gives \eqref{dir397:center}.
\end{proof}

\begin{proof}[Proof of Corollary~\ref{uni397:local}]
Choose smooth space-time cutoffs equal to one near
$\overline{\mathcal D_G}$ and supported inside the given neighborhood.
Multiply the fields by such a cutoff.
In the elliptic case use another cutoff $0\le\chi\le1$ and put
\[
 (\widehat\sigma\widehat\sigma^{\mathsf T})=\chi (\sigma\sigma^{\mathsf T})+(1-\chi)I_d,\qquad
 \widehat c=\chi c,\qquad
 \widehat b=\widehat c+\tfrac12\operatorname{div}_x(\widehat\sigma\widehat\sigma^{\mathsf T}) .
\]
Use the positive square root for the volatility, padding with zero columns
if necessary. For the drift choose the Borel version
\[
 \widehat b(t,x)=\chi(t,x)b(t,x)
 +\tfrac12\big((\sigma\sigma^{\mathsf T})(t,x)-I_d\big)\nabla_x\chi(t,x)
\]
on the neighborhood and zero outside. The weak product rule gives
the preceding divergence identity. This version agrees pointwise with
the original drift near $\overline{\mathcal D_G}$.
Ellipticity is preserved. Each weak directional derivative expands into smooth
multipliers times derivatives along subsequences on the original
coefficients, giving \eqref{dir397:bounds} with enlarged bounds.

In the bracket case take a smooth $0\le\omega\le1$ vanishing near
$\overline{\mathcal D_G}$ and equal to one outside a slightly larger
neighborhood, still strictly inside the given one. Choose $\chi=1$
on a neighborhood of $\{\omega<1\}$ and set
\[
 \widehat\sigma=(\chi\sigma,\omega I_d),\qquad
 \widehat b=\chi b+\tfrac12\omega\nabla_x\omega .
\]
Where $\chi=1$ the extra drift cancels the correction from the new
noise columns in $V_0$. Hence the old words there still give the
lower bound wherever $\omega<1$. Elsewhere the new columns alone
span uniformly. The cutoffs preserve the mixed derivative bounds,
and multiplication of the fields cannot increase $p(t)$.
On a smaller boundary band the form bound is unchanged.

The stopped law up to exit from a common smaller neighborhood where
all data agree is unique. Indeed, concatenate any stopped solution
with the extended law from its exit time and position. This gives
a solution for the extended characteristics, whose law is unique.
In the elliptic case the noise representation follows as in
Semi-general Lemma~\ref{dir397:density}, and in the bracket case
one adds independent noise for the zero columns before exit.
For sufficiently small displacements survival forces the original
path to stay in the smaller neighborhood by compactness. There the
flows agree, including their intermediate positions after shrinking
the displacement range. Thus the displaced surviving laws are equal
for every such composition, and the assertions follow.
\end{proof}

\subsection{Smoothing and comparison of the two representations}
\begin{proof}[Proof of Proposition~\ref{smooth397:main}]
Under Setting~\ref{smooth397:set}, $T_{j-1}=T_j^2$ by addition of Gaussian
variances. Thus $P_j^*=1-(1-T_j)^l$ satisfies
\[
 P_j^*-P_{j-1}^*=(1-T_j)^l\big((1+T_j)^l-1\big).
\]
For independent standard Gaussian vectors $Z_a$ in $\mathbb R^n$ and
$\tau_z f(y)=f(y+z)$, write $(1-T_j)^l f$ as the expectation of
$\prod_{a=1}^l(1-\tau_{s_j Z_a})f$.
Use line integrals for the first $\lfloor\beta\rfloor$ differences,
the H\"older estimate for one further difference if necessary, and a
factor two for each remaining difference. Finite Gaussian moments give
$\|(1-T_j)^l f\|_\infty\le C_f s_j^\beta$. In particular $P_N^*f\to f$
uniformly. Telescope $\nu_v(P_N^* f)$ and transfer the symmetric kernels
to the measure. This is the finite sum in \eqref{smooth397:sum} at order
zero. The $L^1$ norm of $\partial_v^\alpha p^{[l]}_j$ is at most $2^l-1$
times that of $\partial_v^\alpha p_j$, by contraction of the remaining
convolutions. Hence each differentiated sum converges locally uniformly.
Integration along each coordinate gives the claimed derivatives.
If a measure $\xi$ represents the derivative, test against $T_j^a g$ for
bounded Borel $g$. This identifies each differentiated convolution. Apply
the same telescoping identity to $\xi$.
\end{proof}

\subsection{Path weights and limits of observations}
\begin{proof}[Proof of Theorem~\ref{path397:main} and Corollary~\ref{path397:match}]
Use Semi-general Lemma~\ref{path397:transport}. Under the measure with
density $Z_{\mathbf v}(T)$ from Semi-general Lemma~\ref{path397:exponential},
$X$ has drift $b+d_{\Phi^{\mathbf v}}$ and covariance $(\sigma\sigma^{\mathsf T})$. Applying the
inverse flow recovers the original characteristics and the original
initial point. Uniqueness in law in Assumption~\ref{path397:cov} therefore gives
\[
 \E_P[F(\Phi^{\mathbf v}X)]=\E_P[F(X) Z_{\mathbf v}(T)].
\]
For this use of uniqueness, noise matrices with the same row Gram matrix
can be related by a Borel orthogonal transformation after padding with
zero columns. Apply Gram--Schmidt to the rows in order, skip zero residuals
and complete by the coordinate vectors. The resulting predictable rotation
of Brownian motion is Brownian. Equivalently one may use the pseudoinverse
on the range and independent Brownian noise on the kernel.
Differentiation in $L^1$ proves \eqref{path397:ibp} uniformly over $|F|\le1$.
For the diffusion starting at $x_0$ with drift
$b^{\mathbf v}(t,\Phi_t^{\mathbf v}(x))=(\mathfrak L\Phi^{\mathbf v})(t,x)$,
the same inverse calculation identifies its law with that of $\Phi^{\mathbf v}X$.

If $B=B_1\cup B_2$ is a disjoint union with no edge between the parts,
the integrands for $Z_{B_1}$ and $Z_{B_2}$ have disjoint time sets.
Their quadratic covariation is zero. In the product rule, a term with
$\varnothing\ne U\subseteq B_1$ has coefficient
$Z_{B_2}Z_{B_1\setminus U}=Z_{B\setminus U}$ by induction on $|B|$.
The same holds on interchanging the parts. All crossing sets have
$E_U=\varnothing$. This is exactly \eqref{path397:rec}, proving
\eqref{path397:prod} by separating one component at a time.

At a time with $p(t)>0$ the derivatives in \eqref{path397:c} exist, for
example, if $b,h_i,\dot h_i$ have continuous spatial derivatives through
orders $p(t),p(t)+1,p(t)-1$, respectively, for active $i$.
Indeed \eqref{path397:iso} gives
$\partial_{h_i}(\sigma\sigma^{\mathsf T})=(D_xh_i)(\sigma\sigma^{\mathsf T})+(\sigma\sigma^{\mathsf T})(D_xh_i)^\top$ at any step.
The range and integrability requirements remain separate.
\end{proof}

\begin{proof}[Proof of Proposition~\ref{cond397:main}]
Let $\delta$ be the minimum of the positive constants in \eqref{cond397:omit},
or one if no index is omitted. Restrict to
$\sum_{i=1}^k |v_i|\|h_i\|_\infty<\delta/2$.
At a fixed time, consider the input $z$ to a flow to be omitted
in one component. If the field is zero there, uniqueness of the
flow fixes that point. Otherwise, whether the flow is applied or
omitted, the output after all later flows lies in the ball of radius
$\delta/2$ about $z$. This ball misses the boundary of the section,
so both outputs give the same membership test. At observation times
the omitted flow is the identity. Repeating this deletion leaves
survival and observations unchanged without interchanging any flows.

Fix $\ell,y$ and a sublist $D$ already differentiated at zero.
Keep a small composition $\Psi$ of later flows after these
displacements. We need a bound independent of $y$ for the resulting
signed measure and for the next difference quotient when an index
$i$ after $D$ is inserted immediately before $\Psi$.
For $k_\ell=0$ the law has mass at most one and is unchanged.

Under \textup{(i)} the derivative is $M_D(\Psi)$ of
Theorem~\ref{dir397:main} for the conditional equation.
The bounds in its proof are uniform here. Indeed the density and
operator estimates in Semi-general Lemmas~\ref{dir397:density}
and~\ref{dir397:cancel} use only the common coefficient and field
bounds, including the time norms. In particular the global elliptic
estimate is independent of the shape of the sections. For the first
alternative in \textup{(i)} the common cylinder supplies a single
smaller cylinder in the initial exit estimate of Semi-general
Lemma~\ref{dir397:assemble}. The deterministic drift displacement
before time $u$ is at most $\sqrt u$ times the common bound on the
$L^2$ norm of the drift envelope. Thus the estimate there and its
dyadic sum have constants independent of $y$. For the second
alternative apply Corollary~\ref{uni397:late}. This gives the required
bounds, including those for the next quotients by \eqref{dir397:rate}.
At the identity we have
$\mu_{\ell,y,D}\ll\mu_{\ell,y,\varnothing}$.

Under \textup{(ii)} apply Theorem~\ref{path397:main} to the ordered
sublist $D$ with the later composition included in the test. The
test on a path $w$ is the product of the survival indicator for
$\Psi w$ and $f_\ell(\pi(\Psi w))$ for Borel $f_\ell:(\mathbb R^{d_\ell})^m\to[-1,1]$.
By the $L^1$ differentiation in Semi-general
Lemmas~\ref{path397:transport} and~\ref{path397:exponential},
convergence is uniform over these tests, hence in variation.
The norm is bounded by the conditional expectation of $|Z_D(T)|$
from \eqref{path397:rec}. This is uniformly bounded in $y$. Indeed,
writing $g_U$ for the conditional bounds extended by zero, the
martingale maximal inequality gives
\[
 \left\|\sup_{t\le T}|Z_D(t)|\right\|_{L^2}
 \le 2\sum_{\varnothing\ne U\subseteq D}
 \|g_U\|_{L^2(0,T)}
 \left\|\sup_{t\le T}|Z_{D\setminus U}(t)|\right\|_{L^2}
 \qquad(D\ne\varnothing),
\]
with zero terms for empty active intersections. Start with
$Z_\varnothing=1$. To bound the quotient at index $i$, evaluate
the preceding derivative with later composition $\Psi\circ\phi_i^v$
in this component. At each small $v$ the group identity
$\phi_i^{v+w}=\phi_i^v\circ\phi_i^w$ identifies its derivative in
$v$ with that for the ordered sublist $Di$, with
$\Psi\circ\phi_i^v$ in the test. The scalar mean value theorem and
the same moment bound for $Z_{Di}$ give the uniform variation bound
on the quotient. At $\Psi=\mathrm{id}$, a test supported on a null
set of the surviving observation law vanishes on survival almost
surely. This proves the same absolute continuity as in \textup{(i)}.

Use regular conditional path laws, which exist on the continuous
path spaces. The section indicator is jointly Borel in $y,w$ since
the joint path graph is compact and the domain relatively open.
At order zero, conditional independence therefore gives the integral
of the product of the displaced component kernels and the point mass
at $\pi y$. At each subsequent step the signed kernels are measurable
on every Borel set by taking a countable sequence of difference
quotients. Their variation norms, and those of the errors, are
measurable as well. Indeed finite partitions from the countable
algebra generated by rational boxes suffice for the norm, by
approximation in the variation measure.

The variation norm of a tensor product of finite signed measures
is the product of the norms, by their polar decompositions.
Telescope the difference of the products at each new index.
The resulting terms converge in variation for almost every $y$,
and the preceding bounds dominate the norms by a common integrable
constant. The norm of the integrated error is at most the integral
of its norm. Thus differentiation passes under $Q$ at every stage.
The product rule assigns each index once to a component retaining
it, giving \eqref{cond397:sum}. A $\nu$-null set is null for the
undifferentiated product with $\delta_{\pi y}$ for almost every $y$.
By componentwise absolute continuity it is null for every assigned
product there. This gives $\mu_I\ll\nu$. The last identity follows
by separating the constant from $f$.
\end{proof}

\begin{proof}[Proof of Proposition~\ref{path397:ae}]
By Assumption~\ref{path397:scalar} and Cauchy--Schwarz, $L_1^*$ and
$|b(\cdot,0)|$ are integrable. Subtract $\int_0^\cdot s(t)\,dW_t$ and
apply successive approximation and Gronwall's inequality to the resulting
integral equation. This gives existence and uniqueness, and translation
gives the claimed drift. Up to exit from $(-R,R)$ the absolute drift divided
by $s$ is bounded by $(|b(\cdot,0)|+RL_1^*)/s$. Remove the stopped drift
by an equivalent measure change. At fixed $t>0$ the law on the event of
no exit is then dominated by the Gaussian law of variance $\int_0^t s^2$.
Letting $R\to\infty$ gives a density under the original law.
On each set $\{t:p(t)=j\}$, $1\le j\le k$, take the spatial derivative of
$\partial_x^{j-1}b(t,\cdot)$ wherever it exists and set it to zero elsewhere.
This gives a Borel version by testing convergence of difference quotients
along all nonzero rational increments tending to zero. For almost every
such $t$, the preceding derivative is Lipschitz, so the exceptional spatial
set is Lebesgue null. The density at $t>0$ and Fubini's theorem show
that the derivative exists at $X_t$ for $dt\,dP$-almost every active pair.

Apply Semi-general Lemma~\ref{path397:exponential} with
\[
 u_{\mathbf v}(t)=\frac{b(t,X_t-Q_{\mathbf v}(t))-b(t,X_t)+\dot Q_{\mathbf v}(t)}{s(t)} .
\]
Its absolute value is bounded by $(L_1^*|Q_{\mathbf v}|+|\dot Q_{\mathbf v}|)/s$,
so Girsanov's theorem applies. On $E_B$ a derivative of order $|B|<p(t)$
exists also at the point shifted by the remaining variables. When
$|B|=p(t)$ all active indices have been used and the point is $X_t$.
The final difference quotient is bounded by
$L_{|B|}^*\prod_{i\in B}|q_i|/s$ plus $|\dot q_i|/s$ for a singleton.
Off $E_B$ at least one $q_i(t)$, $i\in B$, vanishes. Since an absolutely
continuous function has derivative zero almost everywhere on its zero
set, the contribution vanishes there even for a singleton.
This proves the stated integrands and the identity. The product argument
in the proof of Theorem~\ref{path397:main} still applies.
\end{proof}

\begin{proof}[Proof of Corollary~\ref{path397:ui}]
In Setting~\ref{path397:grid}, normalize the nonzero measure $\mu_v$ by its
mass, taking the zero weight for the zero measure. A coarser grid test is
also a finer grid test. Smooth tests determine finite measures, so the lifted
weights form a martingale in $\sigma(\pi_n)$. If a common weight exists,
these are its conditional means and Jensen's inequality applied to
$(|\cdot|-R)_+$ gives \eqref{path397:uitest}. Conversely uniform integrability
gives the $L^1$ martingale limit. The positive dyadic times determine every
continuous path and generate its Borel sets, giving uniqueness.

For the last assertion first smooth bounded continuous grid tests by Gaussian
convolution. On a compact parameter set tightness and the uniform tail bound
give uniform convergence of all the integrals, by splitting at weight size
$R$ and then using uniform approximation on compact sets. To control the
limit weights, use $L^1(\mu_v)$ convergence at each $v$ before taking the
supremum. For $R>0$,
\[
 \int_{\{|H_v^\alpha|>2R\}}|H_v^\alpha|\,d\mu_v
 \le 2\int_{\PathSp{[0,T]}} (|H_v^\alpha|-R)_+\,d\mu_v
 \le 2\sup_{n\ge0}\int_{(\mathbb R^d)^{2^n}} (|H_{n,v}^\alpha|-R)_+\,d\mu_{n,v}.
\]
By \eqref{path397:uitest} the last bound tends to zero uniformly on $K$.
Integrate along coordinate segments to pass each derivative to the limit.
Now take the grid test $F\circ L_n$. On compact sets of paths $P_n$ converges
uniformly to the identity by a finite net and $\|P_n\|\le1$. The same
splitting and the conditional mean identity give locally uniform convergence
of each derivative integral to that with $H_v^\alpha$. Integration on
coordinate segments proves the assertion, separating the constant response.
\end{proof}

\begin{proof}[Proof of Proposition~\ref{path397:series}]
In Setting~\ref{path397:grid} one has $\pi_{n-1}P_n=\pi_{n-1}$.
The sum through level $N$, including the initial terms, is exactly
$\partial_v^\alpha J_{F\circ P_N}(v)$. Under (i) the test difference is
bounded by $2\|F\|_\infty+\|DF\|_\infty$ times the truncated distance in (i).
Under (ii) substitute $F\circ L_n$. For each sample the paths indexed by
$v\in K$ form compact sets. Thus the interpolation of each $U_{i,v}$
and $V_{i,a,v}$ converges uniformly there. Continuity of the derivatives
of $F$ and the summable bound give locally uniform convergence by dominated
convergence. At order zero bounded convergence gives the pointwise limit
$J_F$. Integrating the positive-order limits on coordinate segments proves
\eqref{path397:sum} and the asserted differentiability.
\end{proof}

\begin{proof}[Proof of Proposition~\ref{ito397:main}]
For a $\nu_n[0]$-null set its mass under $\nu_n[u]$ has a minimum at zero.
Thus the two-sided derivative vanishes there. The total mass is the same
survival probability on every grid. This proves the density and mass
assertions of the proposition using Assumption~\ref{ito397:ass}.

The spatial derivative bound gives globally Lipschitz coefficients for
$X$. Equation~\eqref{ito397:lin} is linear with bounded progressively
measurable coefficients and forcing terms. Both equations therefore
have unique strong solutions. Put $M=1+\|X\|_{1/4}+\|Y\|_{1/4}$.
For $A=X,Y$ and $p\ge2$,
\eqref{ito397:lin}, the martingale maximal inequality and Gronwall's
inequality give $\E_P\sup_{t\le T}|A_t|^p<\infty$ and then
$\|A_t-A_s\|_{L^p(P)}\le C_p|t-s|^{1/2}$. The largest level-$n$
dyadic increment has $L^p$ norm at most $C_p2^{-n(1/2-1/p)}$.
Multiplying by $2^{n/4}$ and summing for $p>4$ bounds the
$1/4$-H\"older seminorm by dyadic chaining. Thus $M$ has all finite
moments. Apply the difference quotient to
$F-F\circ P_n$. The change of indicator costs at most
$C2^{-n/4}\E_P[M|I_G(X[u])-I_G(X)|]/|u|$ by the interpolation error.
For the remaining term integrate along $w=X+suY$, $0\le s\le1$.
Its absolute value is bounded by
\[
 \E_P\int_0^1|DF(w)[Y]-DF(P_nw)[P_nY]|\,ds .
\]
On $\{M\le R\}$ both arguments range over a relatively compact set of
paths, so this tends uniformly to zero. The tail is bounded by
$2\|DF\|_\infty\E_P[M\mathbf1_{(R,\infty)}(M)]$. For the stated H\"older
condition the integrand is at most
$C(2^{-n\theta/4}M^{1+\theta}+2^{-n/4}M)$.
Thus the finite-grid derivatives form a Cauchy sequence and the original
quotient tends to its limit. Separating the constant gives \eqref{ito397:path}.

Couple $X^\lambda$ by the same noise. For each $p\ge2$, the integral equations
and the same moment inequalities give
$\|\supnorm{X^\lambda-X}{[0,T]}\|_{L^p(P)}\le C_p|\lambda|$.
Subtract $\lambda$ times \eqref{ito397:lin}. Integrating the first
derivatives along the segment from $(0,X_t)$ to $(\lambda,X_t^\lambda)$
leaves the linear terms in $X^\lambda-X[\lambda]$ and errors bounded by
$C(|\lambda|+|X_t^\lambda-X_t|)^{1+\rho}$ in each coefficient.
Using the first bound with $(1+\rho)p$ and Gronwall's inequality gives
$\|\supnorm{X^\lambda-X[\lambda]}{[0,T]}\|_{L^p(P)}\le C_p|\lambda|^{1+\rho}$.
Choose $1/\gamma<r<1+\rho$ and $p\ge2$ with $p(1+\rho-r)>1$.
If the survival tests differ, the segment between the paths meets
$\partial K(G)$. Use \eqref{ito397:small} with $u=\lambda$ and
$a=|\lambda|^r$ and apply Markov's inequality to the error exceeding $a$.
The resulting bound is $C|\lambda|^{r\gamma}+C_p|\lambda|^{p(1+\rho-r)}
=o(|\lambda|)$. The payoff error is $O(|\lambda|^{1+\rho})$ by boundedness of $DF$.
This proves the transfer. The grid derivatives and the band probability
are separate hypotheses in this criterion.
\end{proof}

\subsection{Mixed derivatives after a change of drift}\label{part397:p8}
\begin{proof}[Proof of Theorem~\ref{par397:main}]
Under Assumption~\ref{par397:ass} use Semi-general Lemma~\ref{par397:diff}.
Under Assumption~\ref{par397:jetass} use Semi-general Lemma~\ref{par397:jet}.
In both cases, for $|I|=j$, $M^G_I(\Phi,u)$ has $k-j$ continuous
derivatives in $u$ with the estimate \eqref{par397:error}. By
Semi-general Lemma~\ref{par397:law}, \eqref{par397:match} specifies a
unique law, and its observation measure restricted to survival is
$M^G_\varnothing(\Phi^{\mathbf v},\lambda(\mathbf v))$.

To differentiate this measure, keep the arguments of the flow and of
$\lambda$ separate. For $0\le s\le k$ let $N_s=\{1,\ldots,s\}$,
$\Phi_{>s}=\phi_k^{v_k}\circ\cdots\circ\phi_{s+1}^{v_{s+1}}$, with
$\Phi_{>k}=\mathrm{id}$. After the first $s$ operations, the result is
\begin{equation}\label{par397:rule}
 \sum_{B\subseteq N_s}
 \left.\partial_{\mathbf w,B}
       M^G_{N_s\setminus B}(\Phi_{>s},\lambda(\mathbf w))
 \right|_{\mathbf w=(0,\ldots,0,v_{s+1},\ldots,v_k)} .
\end{equation}
Here $\partial_{\mathbf w,B}$ acts only through $\lambda$ and the first
$s$ coordinates in the evaluation are zero. This is the original
measure when $s=0$. In particular, two consecutive flow derivatives
with $i<j$ act on the composition $\Phi\circ\phi_j^w\circ\phi_i^z$,
first at $z=0$ and then at $w=0$. On a smooth spatial test $g$ at
a fixed time $t$ this gives
\[
 \left.\partial_w\right|_0\left.\partial_z\right|_0
 (g\circ\Phi_t\circ\phi_j^w(t,\cdot)\circ\phi_i^z(t,\cdot))
 =H_i H_j(g\circ\Phi_t).
\]
The same order of insertion is used for measures in \eqref{par397:M}.

Suppose $s<k$ and fix a summand with $|N_s\setminus B|=j-1$.
Set $i=s+1$ and $v_i=z$. For the difference from $v_i=0$, first
change the flow from $\Phi_{>i}$ to $\Phi_{>i}\circ\phi_i^z$ holding
$w_i=z$, and take the remaining difference in $w_i$ with flow
$\Phi_{>i}$ fixed. In the first quotient the chain rule uses derivatives
in $u$ of orders at most $|B|=s-j+1\le k-j$. By \eqref{par397:error}
the error after replacing each such quotient by the next directional
derivative tends to zero uniformly for the relevant $u$. We may then
let $w_i$ tend to zero by continuity. The second quotient uses at most
$|B|+1\le k-j+1$ continuous derivatives in $u$, including all product
terms from differentiating $\lambda$. The two limits give the terms
indexed by $B$ and $B\cup\{i\}$ at the next stage. This proves
\eqref{par397:rule} in total variation. At $s=k$ it gives the sum of
the $\rho^G_{\mathcal N\setminus B,B}$. The same argument uses only
the indicated indices for a sublist.

By Theorem~\ref{dir397:main} or \ref{hyp397:main} for the drift $b_u$,
$M_I^G(\mathrm{id},u)\ll M^G_\varnothing(\mathrm{id},u)$. Positivity of
$Z(u)$ makes the latter measure equivalent to $\nu^G=\nu$. The signed
measures absolutely continuous with respect to $\nu^G$ are closed in
total variation, as follows by testing on each $\nu^G$-null set.
All derivatives in $\rho^G_{I,B}$ therefore preserve this absolute
continuity. Taking the densities proves \eqref{par397:mainform}.

Finally, $\theta(0,t,x)=0$ and the product rule show that $L_B$ in
\eqref{par397:PB} is the derivative of $\log Z(\lambda(\mathbf v))$
at zero. Repeated differentiation of the exponential gives $P_B$ in
every finite $L^p(P)$ by the moment estimates in the proof of
Semi-general Lemma~\ref{par397:diff}. In particular, for $i\ne j$,
\[
 P_{\{i,j\}}=L_{\{i\}}L_{\{j\}}
 +\int_0^T\vartheta_{\{i,j\}}(t)\cdot dW_t
 -\int_0^T\vartheta_{\{i\}}(t)\cdot\vartheta_{\{j\}}(t)\,dt .
\]
The last integral is bounded in absolute value by the product of the
time $L^2$ norms restricted to the times at which both integrands are
nonzero. For the empty directional list differentiation under the
expectation now gives the formula with $P_B$. Each successive flow
difference commutes in the limit with $\partial_B$ by
\eqref{par397:error}, since $|B|\le k-|I|$. This proves the last
assertion.
\end{proof}

\begin{proof}[Proof of Corollary~\ref{par397:ret}]
For the enlarged observation map,
$\mathbf1_{\mathcal R}(w)=\mathbf1_{\mathcal T}(\pi w)-I_G(w)$.
Restriction to a fixed Borel set is a contraction in total variation.
Adding $T$ preserves the hypotheses. For the full space the band
$U_t$ in Assumption~\ref{hyp397:ass} is empty, so its form bound is
automatic. Applying Theorem~\ref{par397:main} for the full space and for
$\mathcal D_G$ gives existence and the identity in \eqref{par397:retid}.
It gives absolute continuity with respect to $\nu^G$ for the difference,
without requiring it separately for the two measures on the right.

Write $I=(i_1,\ldots,i_j)$. Before taking directional derivatives,
the re-entry measure weighted by $P_B$ has norm at most
$\|P_B\|_{L^2(P)}\Delta^{1/2}$ by Cauchy--Schwarz. Let $D_s$ be the
supremum of the norms after the first $s$ directions, with the remaining
composition ranging over sublists of $(i_{s+1},\ldots,i_j)$ in the
specified range. For $s<j$, the preceding supremum allows the insertion
of $\phi_{i_{s+1}}^z$ on the right of any composition for $D_{s+1}$.
Use \eqref{par397:error} for both domains with the chain rule for
$\lambda$ as in the preceding proof. Under either hypothesis this gives
\[
 D_{s+1}\le 2D_s/|z|+C|z|^{1/4}.
\]
If $D_s=0$, let $z\to0$. For small positive $D_s$, take $|z|=D_s^{4/5}$,
and otherwise use the uniform bound for $D_{s+1}$. Thus
$D_{s+1}\le C'D_s^{1/5}$, proving \eqref{par397:retid} by induction.
Projection to the original observations cannot increase total variation.
The bound uses re-entry probabilities for nearby flows as well as the
identity.
\end{proof}

\begin{proof}[Proof of Proposition~\ref{par397:brchange}]
Use the words and the weights of Assumption~\ref{hyp397:ass}.
After changing the drift, $\widehat V_i=V_i$ for $i\ge1$ and
$\widehat V_0=V_0+\sum_{i=1}^{d_{\mathrm W}}\zeta_i V_i$. We claim
\[
 \widehat V_w=V_w+\sum_{|z|_*<|w|_*}a_{w,z}V_z,\qquad |w|_*\le r,
\]
where $z$ also ends in a positive letter. The assertion holds at
weight one. In prepending a letter, use the product rule and
\[
 [\zeta_iV_i,V_z]=\zeta_i[V_i,V_z]-(V_z\zeta_i)V_i.
\]
Replacing a time letter by a noise letter lowers the weight by one.
A derivative falling on a coefficient leaves the weight of the bracket
below the new weight. The coefficients are uniformly bounded. Indeed,
an added noise letter differentiates coefficients by at most one spatial
order and an added time letter by at most two in the weighted count.
The correction in $V_0$ contains one spatial derivative of $\sigma$.
Consequently coefficients at weight $s$ use derivatives of $\zeta$ and
$\sigma$ of weight at most $s-1$ and of $b$ of weight at most $s-2$.
These are covered by the stated hypotheses.

Order the finitely many words by weight. The matrix of this transformation
is unit lower triangular. Its inverse is a finite polynomial in its
strictly lower triangular part and is uniformly bounded. Apply this
inverse to the array $(\widehat v_w(t,x)\cdot\xi)_{|w|_*\le r}$ for
$\xi\in\mathbb R^d$ and use \eqref{hyp397:brackets}.
\end{proof}

\begin{proof}[Proof of Theorem~\ref{par397:ratio}]
Use Semi-general Lemma~\ref{par397:law} under
Assumption~\ref{par397:ratioass}. For the enlarged observation $\pi'$,
let $\nu'^\Phi$ be the measure of Setting~\ref{dir397:set}. Recovery
of the original endpoints from the transformed observation gives the
surviving law
\[
 z(\mathbf v,y)\,\nu'^{\Phi^{\mathbf v}}(dy).
\]
The deterministic initial value is recovered as $x_0$ even when the
initial point moves.

To check the derivatives of the multiplier, write
$U_{i,t}(\mathbf v,y)=u_i(t,x_t^{\mathbf v}(y))$. Its $i$th ratio is
\[
 1+v_i\,\frac{U_{i,d_i}(\mathbf v,y)-U_{i,a_i}(\mathbf v,y)}
                      {1+v_i U_{i,a_i}(\mathbf v,y)} .
\]
Before index $i$ is reached, every nonconstant term still contains
$v_i$. Thus at $v_i=0$ the difference quotient for this factor requires
only continuity in $v_i$ of the fraction and its previous derivatives.
After this step $v_i$ is fixed at zero. At an endpoint $t>0$ only
indices in $J(t)\setminus\{i\}$ can therefore differentiate
$u_i(t,\cdot)$. The inverse flow is a composition in reverse order
with opposite displacements. Its positive order derivatives in the
displacements are uniformly bounded for small parameters. The
endpoint bounds in Assumption~\ref{par397:ratioass} and the lower
bound on the denominator now give bounded intermediate multipliers
and difference quotients, uniformly in $y$, with pointwise limits.

For a single product $g_z\eta_z$ of a multiplier and a measure write
\[
 \frac{g_z\eta_z-g_0\eta_0}{z}
    = g_z\frac{\eta_z-\eta_0}{z}+\frac{g_z-g_0}{z}\eta_0 .
\]
In the first term replace the measure quotient by its total variation
limit using \eqref{dir397:rate}. For the resulting fixed signed measure
and for $\eta_0$, dominated convergence against their variation measures
suffices. Iterating this rule, Theorem~\ref{dir397:main} or
\ref{hyp397:main} gives $K'_{\mathcal N\setminus B}$ when the indices
in $B$ act on the multiplier. These weights are integrable under the
surviving law and the multipliers are bounded. Projection from $\pi'$
to $\pi$ proves \eqref{par397:ratweight}. If the fields vanish at the
endpoints, all recovered endpoint values are independent of the
displacements. The derivative of each ratio at zero is then the
difference of its two endpoint values of $u_i$, which gives the
simplified expression. For $D_0=\varnothing$ and identical fields, the
group property gives $\Phi^{\mathbf v}=\phi_h^{\sum_{i=1}^k v_i}$. Each
successive parameter derivative is then a derivative in the same
scalar argument.
\end{proof}

\subsection{A moving lower wall and a change of coordinate}\label{part397:c8}
\begin{proof}[Proof of Theorem~\ref{coord397:main}]
By It\^o's formula,
\[
 \mathcal L^{\rm drift}_u(Z_v)=\int_0^T\beta_u(t,Z_v(t))\,dW_t
                           -\tfrac12\int_0^T\beta_u(t,Z_v(t))^2\,dt .
\]
The exponential has mean one by Assumption~\ref{coord397:ass}. In
particular, under $dP_0=e^{\mathcal L^{\rm drift}_0(Z_0)}dP$, the reference path
is $X[0]$. Formula \eqref{coord397:tilt} moves this path to $X[v]$,
including the survival test, and multiplies by
$\exp(\mathcal L^{\rm drift}_u(Z_v)-\mathcal L^{\rm drift}_0(Z_0))$. The two operations are
thus evaluated on a single reference space.

First replace the time integral by the sum in \eqref{coord397:density}
and $F$ by $F\circ P_n$. Write $\mathcal L^{\rm drift}_{n,u}(z)$ also for evaluation
on a path at the indicated times. Reflection at zero gives the killed
Brownian density $q$. Changing variables from $z_i$ to $x_i$ gives
$\int_{D_n}F(L_nx)p_n(v,u,x)\,dx$. For fixed $n$, all required derivatives
of $\Psi_v$ grow at most polynomially by implicit differentiation
and the lower bound on $\partial_y\Phi_v$. Also
\[
 |\mathcal L^{\rm drift}_{n,u}(z)|\le C(1+\max_{0\le i\le m}|z_i|),\qquad
 \sum_{i=1}^m|z_i-z_{i-1}|^2\ge m^{-1}\max_{1\le i\le m}|z_i-z_0|^2 .
\]
The reflected Gaussian has at least the same decay since $z_i>0$.
As $z_i$ is comparable to $x_i-g(t_i)$, a Gaussian bound with constants
depending on $n$ dominates the integrand and its derivatives locally
uniformly in the parameters. Thus differentiation at fixed $x$ gives
the expression inside braces in \eqref{coord397:form}.

To prove convergence after differentiation, let $r_l=T2^{-l}$,
$h_l(t)=1\wedge(t/r_l)$ and define decreasing events
\[
 D_l^*=\{\min_{r_l\le t\le T}(d_0+W_t)>0\},\qquad
 C_0=D_0^*,\qquad C_l=D_{l-1}^*\setminus D_l^*\quad(l\ge1).
\]
Put $a_v=d_0-d_v$ and
\[
 Z_{l,v}=d_v+W+a_v h_l,\qquad
 R_{l,v}=\exp\{-a_v W_{r_l}/r_l-a_v^2/(2r_l)\},\qquad
 X_{l,v}(t)=\Phi_v(t,Z_{l,v}(t)).
\]
Under $R_{l,v}dP$, $W+a_v h_l$ is Brownian motion. On $[r_l,T]$,
$Z_{l,v}=d_0+W$. For a path starting at $d_v>0$, survival equals the
terminal positivity indicator minus the sum of the indicators of
survival on $[r_{l-1},T]$ and failure on $[r_l,T]$, $l\ge1$.
Applying the shift separately to each term therefore gives
\[
 \int_{D_n}F(L_nx)p_n(v,u,x)\,dx
 =\sum_{l\ge0}\epsilon_l\,\E_P\left[
  \mathbf1_{C_l}R_{l,v}e^{\mathcal L^{\rm drift}_{n,u}(Z_{l,v})}F(P_nX_{l,v})\right],
 \qquad \epsilon_0=1,\quad\epsilon_l=-1\ (l\ge1).
\]
The same identity holds for $\mathcal I_F$ upon replacing
$\mathcal L^{\rm drift}_{n,u}$ by $\mathcal L^{\rm drift}_u$ and $P_n$ by the identity.

Fix a compact parameter rectangle $K$ and write
$M=1+\supnorm W{[0,T]}$. All derivatives through order $k$ of
$\mathcal L^{\rm drift}_{n,u}(Z_{l,v})$, including order zero, are bounded by $CM$.
Indeed the parameter derivatives of $Z_{l,v}$ of positive order are
bounded uniformly and the primitives in \eqref{coord397:tilt} have
at most linear growth. The derivatives of $F(P_n X_{l,v})$ are bounded
by $CM^p$ for some $p$, since $\|P_n\|\le1$. The same bounds hold for
the limiting functions. For $0\le j\le k+1$,
\[
 |\partial_v^j R_{l,v}|\le C R_{l,v}(1+r_l^{-1})^p M^p
\]
after increasing $p$. Under $R_{l,v}dP$ the exponential moments of $M$
of every fixed order are bounded uniformly in $l,v$. For $l\ge1$,
$C_l$ requires a downward displacement of at least $\inf_K d_v>0$
by time $2r_l$ of the Brownian motion $W+a_v h_l$. Reflection gives
$\E_P[\mathbf1_{C_l}R_{l,v}]\le2e^{-c/r_l}$ for some $c>0$.

To bound the supremum over $v$ of $|\partial_v^jR_{l,v}|$, $j\le k$,
use its value at the left endpoint plus the integral of the absolute
next derivative. Cauchy--Schwarz under $R_{l,v}dP$ at each such $v$
now bounds the expectation of the supremum over $K$ of each differentiated
summand by $C(1+r_l^{-1})^{p'}e^{-c/(2r_l)}$ for $l\ge1$ and by a
finite constant for $l=0$. These bounds are summable and independent
of $n$. For fixed $l$ and almost every sample, the right endpoint sums
and their derivatives converge uniformly on $K$ by continuity in time
and the parameters. Linear interpolation converges uniformly on the
compact families of paths and their variations. Continuity of $D^jF$
for $0\le j\le k$ then gives the same convergence for the compositions.
Dominated convergence in the series and integration along coordinate
segments prove \eqref{coord397:form}.
\end{proof}

\begin{proof}[Proof of Corollary~\ref{coord397:lamperti}]
It\^o's formula and \eqref{coord397:map} give unit diffusion coefficient,
initial point $d_\lambda$ and drift $\beta_\lambda$ for the transformed
process. Its drift is bounded and Lipschitz by Assumption~\ref{coord397:ass}.
Thus its law is unique and is that of $Z_\lambda$ under the stochastic
exponential $e^{\mathcal L^{\rm drift}_\lambda(Z_\lambda)}$. The inverse transformation
gives a nonexplosive solution of the original equation. Since
$\Phi_\lambda(t,0)=g(t)$ and $\Phi_\lambda$ is increasing, the expectation
in \eqref{coord397:diag} is $\mathcal I_F(\lambda,\lambda)$.
Theorem~\ref{coord397:main} and the chain rule along the diagonal give
the stated sum.
\end{proof}

\begin{proof}[Proof of Theorem~\ref{rough397:main}]
Fix a compact parameter rectangle $K=K_v\times K_u$ containing $(0,0)$.
By \eqref{rough397:bound}, the quadratic variation of the stochastic
integral in \eqref{rough397:tilt} is bounded by $\int_0^T B(t)^2\,dt$.
Thus Novikov's condition holds for every constant multiple of the integrand.
In particular $\E_P[\mathcal E_{v,u}]=1$, and for $p\ge1$,
\[
 \sup_{(v,u)\in K}\E_P[\mathcal E_{v,u}^p]
 \le \exp\left(\tfrac12p(p-1)\int_0^T B(t)^2\,dt\right).
\]
We also have $d_*=\min_{v\in K_v} d_v>0$.

\textit{The integral on a fixed grid.}
First fix $M$ and omit the superscript $(M)$. Convolution preserves the
two bounds on $\partial_z\Phi_v$ and the correction at zero keeps
$\Phi_v(t,0)=g(t)$. Spatial derivatives of arbitrary order of
$\partial_v^j\Phi_v$, $j\le k$, are now continuous and polynomially
bounded, with constants allowed to depend on $M$. The same conclusion
for $\partial_v^j\Psi_v$ and $\partial_v^j\partial_x\Psi_v$ follows by
implicit differentiation. The corresponding spatial derivatives of
$\partial_u^j\beta_u$ are bounded by constants times $B(t)$.

On $(t_{i-1},t_i]$ use the integrand $\bar\beta_{u,i}(Z_v(t_{i-1}))$
in the stochastic exponential. Its log is the sum in
\eqref{rough397:density} evaluated along $Z_v$. The integrand on each
interval is known at its left endpoint. Reflection and change of
variables as in Theorem~\ref{coord397:main} show that the expectation
with this density and payoff $F(P_n X[v])$ on survival is
$\int_{D_n}F(L_nx)p_{n,M}(v,u,x)\,dx$. At fixed $n$ the log is bounded
in absolute value by $C_{n,K}(1+\max_{0\le i\le m}|z_i|)$ and differentiation adds
only polynomial factors. Since
$\sum_{i=1}^m|z_i-z_{i-1}|^2\ge m^{-1}\max_{1\le i\le m}|z_i-d_v|^2$,
the Gaussian factors dominate the differentiated integrands through
order $k$. The set $D_n$ is fixed. Differentiating at fixed $x$ is
therefore legitimate.

\textit{Moving the initial distance.}
Use $r_l,h_l,C_l,\epsilon_l,a_v,Z_{l,v},R_{l,v},X_{l,v}$ from the proof
of Theorem~\ref{coord397:main}. In particular $r_l=T2^{-l}$,
$h_l(t)=1\wedge(t/r_l)$ and $a_v=d_0-d_v$. Under
$dP_{l,v}=R_{l,v}\,dP$, $W'_{l,v}=W+a_vh_l$ is Brownian and
$Z_{l,v}=d_v+W'_{l,v}$ equals $d_0+W$ on $[r_l,T]$.
For $t_{i-1}<t\le t_i$ put
\[
 b_{n,l}(t)=\bar\beta_{u,i}(Z_{l,v}(t_{i-1})),\qquad
 b_{\infty,l}(t)=\beta_u(t,Z_{l,v}(t)).
\]
For $n$ finite or infinite define
\[
 \mathcal L_{n,l}^*=\int_0^T b_{n,l}\,dW
        +\frac{a_v}{r_l}\int_0^{r_l} b_{n,l}(t)\,dt
        -\tfrac12\int_0^T b_{n,l}(t)^2\,dt .
\]
The first two terms together integrate against $W'_{l,v}$.
Decomposing survival by the first monitored time as in the preceding
proof of the smooth case gives
\begin{equation}\label{rough397:series}
 \int_{D_n}F(L_nx)p_{n,M}(v,u,x)\,dx
 =\sum_{l\ge0}\epsilon_l\,\E_P[
      \mathbf1_{C_l}R_{l,v} e^{\mathcal L_{n,l}^*}F(P_n X_{l,v})].
\end{equation}
For $n=\infty$ take $P_\infty$ to be the identity. The same change of
measure gives the corresponding expression for \eqref{rough397:tilt}
with the convolved functions.

\textit{Convergence at fixed $l$.}
The maps $b_{n,l}$ converge with their parameter derivatives through
order $k$ to $b_{\infty,l}$ in $L^p(P;L^2(0,T))$ for all $1\le p<\infty$,
uniformly on $K$. Indeed, first replace $Z_{l,v}(t)$ by its left
endpoint value inside the drift, before taking cell averages. The same
replacement is made for
$\partial_v^j Z_{l,v}(t)=d_v^{(j)}(1-h_l(t))$, $1\le j\le k$.
Pathwise uniform continuity and continuity of the drift derivatives
on compact sets in $(u,z)$ for almost every $t$ give convergence
uniformly over $K$ at such times. The time envelope in
\eqref{rough397:bound} gives convergence in the stated norm by
dominated convergence. Cell averaging in time is a contraction in
this norm and tends strongly to the identity by density of step
functions. Convergence on the compact image of $K$ under each
continuous derivative map is therefore uniform.

The stochastic integral moment inequality for the first term of
$\mathcal L_{n,l}^*$ and Cauchy--Schwarz for the other two give convergence
through order $k$ in all finite $L^p(P)$. Each of these derivatives
is justified by the same bounds on difference quotients and integration
along segments. By Jensen's inequality
$\int_0^T b_{n,l}^2\,dt\le\int_0^T B^2\,dt$. For fixed $l$ the second term is
uniformly bounded, so the exponential martingale bound gives all
positive moments of $e^{\mathcal L_{n,l}^*}$ uniformly in $n$ and on $K$.
The identity for exponential differences in the proof of Semi-general
Lemma~\ref{path397:exponential} and H\"older's inequality give the
same convergence after exponentiation. The interpolated paths and
their variations converge uniformly on $K$ for each sample. The
bounded continuous derivatives of $F$ and the polynomial bounds for
the coordinate give convergence of the compositions and their
derivatives in all finite $L^p(P)$. At fixed $l$ the factor $R_{l,v}$
has the same differentiability by its explicit Gaussian formula.

\textit{Summing over $l$.}
After differentiation divide the derivatives of $R_{l,v}$ by $R_{l,v}$
and estimate under $P_{l,v}$. The ratios through order $k$ are
polynomials in $r_l^{-1},W_{r_l},a_v$ and the derivatives of $a_v$
through that order. Under $P_{l,v}$ the positive moments of
$e^{\mathcal L_{n,l}^*}$ are bounded uniformly in $n,l$ by the energy bound.
Each positive order derivative of the log has $L^p(P_{l,v})$ norm
bounded by $C_p(1+r_l^{-1})^b$ for some $b$. Indeed, the terms with
a stochastic integral against $W'_{l,v}$ use the time $L^2$ bounds
on the differentiated integrands. When a derivative acts on the
integrator, the resulting ordinary integral uses
$\|\dot h_l\|_{L^2}=r_l^{-1/2}$. For $l\ge1$, the event $C_l$
requires $W'_{l,v}$ to reach $-d_v$ by $2r_l$. Reflection gives
$P_{l,v}(C_l)\le 2\exp(-d_*^2/(4r_l))$. H\"older's inequality thus
bounds the absolute value of each derivative of the expectation in
\eqref{rough397:series} through order $k$ by
\[
 C(1+r_l^{-1})^{b'}\exp(-d_*^2/(8r_l))\qquad(l\ge1).
\]
This summable estimate is uniform on $K$ and in $n$. Taking the
supremum after expectation uses just $k$ derivatives of $d_v$.

\textit{Removal of convolution.}
The required derivatives of $\Phi_v^{(M)}$ converge uniformly on
compact sets with common polynomial bounds. For varying $d_v$ the
required derivatives of $\beta_u^{(M)}$ converge uniformly on compact
sets of $(u,z)$ at almost every time, with the common envelope $B$.
Thus the fixed-$l$ moment argument applies as $M\to\infty$ to the
continuous-time expression, and the summable estimate is uniform in $M$.

For constant $d_v$ the indicator in \eqref{rough397:tilt} is fixed
and $Z_v=d_0+W$ is independent of both parameters. Only $u$ derivatives
act on the exponential. For each $0\le j\le k$ and almost every $t$,
regard $z\mapsto\partial_u^j\beta_u(t,z)$ as a function with values
in the continuous functions on the compact $u$ interval. Convolution
converges locally in spatial $L^1$ of the supremum norm. Indeed,
piecewise linear interpolation in $u$ on finer partitions converges
pointwise in this norm and in local $L^1$ by the bound $B(t)$. Apply
scalar convolution convergence to the finitely many node values
and use contraction on a slightly larger spatial interval.
For $t>0$ the variable $d_0+W_t$ has a bounded Gaussian density.
Truncating the spatial tails and using the bound $2B(t)$ gives
convergence in mean square of the supremum norm at that variable.
Integration in time using $4B(t)^2$ and the deterministic bound on
the time $L^2$ norm give convergence in every finite $L^p(P;L^2(0,T))$.
This argument needs no uniform spatial derivative of the drift as
$M\to\infty$. In the finite integrals $z_i$ can vary with $v$ even
when $d_v$ is fixed, which explains the order of the two limits.

Integrating the locally uniform derivative limits along coordinate
segments proves \eqref{rough397:form}, first for $c=0$ and then by
linearity for arbitrary $c$. Applying it to $F=1$ gives the mass term.
The stated extra bounds on the inverse coordinate or the drift allow
the corresponding convolution to be omitted already at fixed $n$.
\end{proof}

\begin{proof}[Proof of Corollary~\ref{rough397:actual}]
Under $\mathcal E_{\lambda,\lambda}\,dP$, the process $Z_\lambda$ has
drift $\beta_\lambda$ and unit noise. It\^o's formula for
$\Phi_\lambda$ gives \eqref{rough397:coef}. Conversely the inverse
map has time derivative
\[
 \partial_t\Psi_\lambda(t,x)=
 -\left(\frac{\partial_t\Phi_\lambda}{\partial_z\Phi_\lambda}\right)
                (t,\Psi_\lambda(t,x)).
\]
Indeed, the lower slope bound gives absolute continuity in time on
compact sets by comparison in the defining inverse identity. Taking
time difference quotients there gives the displayed formula at
Lebesgue points in the local spatial supremum norm. As in Semi-general
Lemma~\ref{path397:transport}, time convolution and stopping on balls
justify both applications of It\^o's formula. The inverse process
therefore has drift $\beta_\lambda$ and unit noise. Removing this
drift by Girsanov's theorem is valid by \eqref{rough397:bound}.
Under the resulting Brownian law the reverse density is the stochastic
exponential in \eqref{rough397:tilt}, determined by the coordinate
process. This proves uniqueness in law, including the case of a
spatially Borel drift. The transformed Brownian construction gives
nonexplosion and the required expectation is
$\mathcal I_F(\lambda,\lambda)$. Apply Theorem~\ref{rough397:main}
and the chain rule along the diagonal.
\end{proof}

\subsection{Displacement of a maximizing time}\label{part397:m8}

\begin{proof}[Proof of Theorem~\ref{max397:general}]
We have $M(\delta a)=M+\delta a V_\tau+\Gamma_\delta(a)$.
All times in the definition of $L_\delta(a)$ satisfy $\Delta U_t\le2Ka$.
By compactness and uniqueness at zero they approach $\tau$, so
$L_\delta(a)\to0$. Evaluating the two maxima in turn gives
\[
 \tfrac a2 L_\delta(a/2)\le\Gamma_\delta(a)\le a L_\delta(a).
\]
Thus $\E\Gamma_\delta(a)=o(a)$. The error in replacing the integrand
between the two upper limits by $w_F$ is at most $Ca\Gamma_\delta(a)$.
The stated bounds on $q_F$ permit differentiating the oriented integral
twice by dominated convergence. This proves \eqref{max397:exp} and
the inequalities when $w_F\ge0$.

Under uniqueness at each fixed $u$, along any sequence converging to
$u$ the maximizing times converge almost surely to the maximizer at
$u$. The slope of a secant of $M$ lies between the two corresponding
values of $V$. Dominated convergence gives the $C^1$ assertion and
$0\le\Gamma_\delta'(a)\le L_\delta(a)$ almost surely at each fixed $a>0$.
Measuring the short integral from $M+\delta aV_\tau$, differentiate
its width and its integrand. This gives
\[
 \frac d{da}\{D_F(\delta a)-\bar D_F(\delta a)\}
 =R_\delta'(a)+O(\E\Gamma_\delta(a)+a\E L_\delta(a))
 =R_\delta'(a)+o(a).
\]
Divide by $a$. Since $D_F'(0)=\bar D_F'(0)$ and $\delta^{-1}=\delta$,
the left side divided by $a$ is the difference quotient of
$D_F'-\bar D_F'$ at zero with increment $\delta a$. This proves the
equivalence without a sign condition. The second-order expansion at zero
and \eqref{max397:exp} then give $R_\delta(a)/a^2\to C$.

Conversely, suppose these last limits hold and $w_F\ge0$ almost surely.
Then $R_\delta$ is convex since $\Gamma_\delta$ is a maximum of affine functions. Comparing its derivative
at $a$ with secants to $(1\pm\theta)a$, $0<\theta<1$, bounds the
lower and upper limits of $R_\delta'(a)/a$ by $(2-\theta)C$ from
below and $(2+\theta)C$ from above. Letting $\theta\downarrow0$
proves the assertion. The characterization of $C=0$ follows by
using the bounds at $a$ and $2a$.
\end{proof}

\section{Proof of the relation between the contact and compensated formulae}\label{sec:link-proof}
\begin{proof}[Proof of Proposition~\ref{link397:main}]
Apply Semi-general Lemma~\ref{link397:transport} to the second identity in
\eqref{link398:free}, with $h=h_i$, $\xi=P_{i-1}P_X$ and $\lambda=P_iP_X$.
The first identity in \eqref{link398:free} gives the total variation continuity
in the last assertion of the lemma with $g=P_i$. Thus averaging
\eqref{link398:push} gives
\[
 \lim_{t\to0}
 \left\|\frac{(\Phi_{h_i}^t)_\#(P_{i-1}P_X)-P_{i-1}P_X}{t}-P_iP_X\right\|_{\mathrm{TV}}
 =0 \qquad(1\le i\le k).
\]
The remaining flows act by contractions on signed measures. After $i$
differentiations the measure is therefore the image of $P_iP_X$ by
$\Phi_{h_k}^{v_k}\circ\cdots\circ\Phi_{h_{i+1}}^{v_{i+1}}$,
with the empty composition equal to the identity.
Testing at $i=k$ against $I_GF$ proves \eqref{link398:ordered}.
For $F=f\circ\pi$, conditioning on $\pi X$ under $Q$ gives the projection.
Bounded Borel tests determine this weight uniquely up to null sets.

If $P_k=\Pw_k$ under $Q$, divide by $p_G$ and use \eqref{eq:higher}.
Moving the contact terms to the other side gives \eqref{link397:value}.
For $k=2$ their integrands involve $D_{h_2}F$ and $S_1F$, respectively,
where $S_1$ is the contact version of the first score.
If one differentiates $J_F/J_1$ instead, the denominator varies as well.
For instance, when $k=1$ the quotient rule gives
\[
 \left.\frac{d}{dv}\frac{J_F(v)}{J_1(v)}\right|_{v=0}
 =\E_Q[(F-\E_Q[F])P_1].
\]
\end{proof}

\begin{proof}[Proof of Corollary~\ref{link398:local}]
Write $I_G=\mathbf1_{K(G)}$ and $p_G=P_X(K(G))$. For a Borel set $B$
of paths let
\[
 \beta_j(B)=p_G\int_{\latG}
    \E_{\Qtouch{x_0,\star}_{r,z}}[\Pw_{j-1}\mathbf1_B]\,\Lam_j(dr,dz)
 \qquad (1\le j\le k).
\]
This finite signed measure vanishes on $K(G)$ since a contact path meets the wall.
For a cylinder $\psi$ as in Assumption~\ref{link397:ass} with smooth $f$
and all derivatives bounded, \eqref{eq:DV} gives
\[
 D_{h_j}\psi(w)
 =\sum_{\ell=1}^n\nabla_\ell f(w(s_1),\ldots,w(s_n))
                      \cdot h_j(s_\ell,w(s_\ell)).
\]
Only finitely many fixed times occur. Hence for $j\ge2$ the right side
is $C_b^{j-1}$ on path space by the spatial regularity of $h_j$.
Apply \eqref{eq:higher} to the first $j$ fields with test $\psi$, and to
the first $j-1$ with test $D_{h_j}\psi$. Subtracting cancels the first
$j-1$ contact terms.
For $j=1$ use \eqref{eq:first} directly. Thus
\[
 \E_{P_X}[I_G\Pw_{j-1} D_{h_j}\psi]
 =\E_{P_X}[I_G\Pw_j\psi]-\beta_j(\psi).
\]
Finite-dimensional convolution extends this identity to the $C_b^1$
cylinders in Assumption~\ref{link397:ass} by bounded convergence for
the function and its first derivatives. Subtract the second identity in
\eqref{link398:free} and use the open-set assertion of
Semi-general Lemma~\ref{link397:transport} with
\[
 \xi=(I_G\Pw_{j-1}-P_{j-1})P_X,\qquad
 \lambda=(I_G\Pw_j-P_j)P_X-\beta_j .
\]
Products with $I_G$ are extended by zero. Since $P_0=\Pw_0=1$,
$\xi$ vanishes on the open set $K(G)$ for $j=1$. The lemma then gives
$\lambda|_{K(G)}=0$, hence $P_j=\Pw_j$ under $Q$. Induction completes the proof.
\end{proof}

\section{Semi-general lemmas and proofs for barrier option Greeks}\label{sec:greeks-lemmas}\label{sec:greeks-proofs}
We give the auxiliary estimates and derive the formulae in Section~\ref{sec:greeks}.

\subsection{Matching both walls and differentiating the price twice}\label{subsec:restore273}
Retain the setting and notation of Section~\ref{subsec:contact-hessian}.
For $3/8<\beta<1/2$ use the norm
$\|w\|_{C^\beta[0,T]}=\sup_{0\le t\le T}|w(t)|
+\sup_{0\le s<t\le T}|w(t)-w(s)|/(t-s)^\beta$.
We first verify that
\begin{equation}\label{eq:mix273}
 \sum_{b\in\{-,+\}}\int_0^T \mathbb{E}_{\Qtouch{x,\star}_{t,z_b(t)}}[(1+\|w\|_{C^\beta[0,T]})^a]\,d\nu_b(t)<\infty\quad(a\ge1).
\end{equation}
Write $R_{G_X}(t,y)=k_{G_X}(0,x;t,y)$ and $H_{G_X}(t,y)=\int_{G_X(T)}k_{G_X}(t,y;T,v)\,dv$. Returning from unit diffusion coordinates in \eqref{eq:scalar-contact} gives
\[
 d\nu_b(t)=\tfrac12\sigma_0^2\partial_n R_{G_X}(t,z_b(t))\partial_n H_{G_X}(t,z_b(t))dt .
\]
Indeed, division of space by $\sigma_0$ multiplies the incoming density derivative by $\sigma_0^2$, the survival derivative by $\sigma_0$ and the direction by $1/\sigma_0$. Here we use the free-end quotient identity proved in Section~\ref{subsec:proof-contact}. The constant-drift density on each piece is continuous and bounded on the closed band. In the inward quotients its conditional averages therefore tend to the corresponding factors $m_L,m_R$ by the one-end weak limits. Inserting bounded continuous observations gives the corresponding weighted averages.
Apply the fixed interval transformation and image estimates of Section~\ref{subsec:proof-contact} after subtracting the deterministic drift from both walls and scaling time by $T$ and space by $\sigma_0\sqrt T$. Since the start is interior,
\[
 0\le \partial_n R_{G_X}(t,z_b(t))\le Ct^{-1}e^{-c/t},\qquad
 0\le \partial_n H_{G_X}(t,z_b(t))\le C(T-t)^{-1/2}.
\]
For these $C^2$ walls the flux identity needed here follows directly. With $d=n_b(y-z_b(t))$, apply stopped It\^o's formula to $\phi(t)\psi(d/\delta)$, where $\phi\in C_c^\infty(0,T)$ and $\psi$ is smooth, supported in $(-1,1)$ and equal to one near zero. The exit contribution on wall $b$ is tested against $\phi$. As $R_{G_X}(t,z_b(t)+n_b d)/d$ is bounded on this time support and tends to $\partial_n R_{G_X}$, the zeroth and first derivative terms vanish and the second derivative term tends to $\int_0^T\phi(t)\sigma_0^2\partial_n R_{G_X}(t,z_b(t))\,dt/2$ since $\int_0^1 v\psi''(v)\,dv=1$. The same argument works with bounded continuous observations before the support of $\phi$ by the one-end quotients above, and in reverse time with drift $-\mu$ and terminal Lebesgue measure. Shrinking time intervals away from observation times suffices since the exit law has no atoms there. As in the fourth step of Lemma~\ref{lem:green}, first restrict time to a compact interior interval and insert intermediate observations into the flux decomposition. The left marginal is the law stopped at first exit weighted by $\partial_n H_{G_X}$. The exit density $\sigma_0^2\partial_n R_{G_X}/2$ is bounded, so this weight belongs to $L^{p_1}$ for $1<p_1<2$. Transposition of the killed kernel gives the reversed right marginal as the diffusion with drift $-\mu$ started from Lebesgue measure on the terminal section and stopped at exit, weighted by the bounded $\partial_n R_{G_X}$. The constant drift has zero spatial divergence. Remove the time restriction by monotone convergence. Stopping does not increase the H\"older norm and concatenation bounds it by a constant times the sum on the two pieces. H\"older's inequality gives \eqref{eq:mix273}.

\begin{proof}[Proof of Proposition~\ref{prop:greek273}]
\emph{Partition.}
For $N=2^n$ and $t_{nk}=kT/N$ put
\[
 \mathcal R_{\rm osc}(w)=1+\sum_{l\ge0}2^{2l}\sum_{k=1}^{2^l}|w(t_{lk})-w(t_{l,k-1})|^8 .
\]
Dyadic chaining bounds the oscillation on each cell by $C_0 \mathcal R_{\rm osc}(w)^{1/8}N^{-1/4}$, with $C_0=3/(1-2^{-1/4})$. Let $\delta$ be one thirty-second of the minimum of the wall gap and the two initial distances. Start at a level $n_0$ where both wall oscillations per cell are at most $\delta$. Choose $C_0(2c)^{1/8}\le\delta$ and a smooth nonincreasing $\psi$ equal to one on $[0,1]$ and zero on $[2,\infty)$. Put
\[
 Q_n(w)=\psi(\mathcal R_{\rm osc}(w)/(cN^2)),\qquad Q_{n_0-1}=0,\qquad \eta_n=Q_n-Q_{n-1}.
\]
Let $p_+(t,y)$ rise smoothly from zero to one as the relative position $(y-\ell(t))/(u(t)-\ell(t))$ goes from $1/3$ to $2/3$, with constant extensions. Let $p_-=1-p_+$. Take a nonnegative smooth partition of unity $b_k$ supported on adjacent cells, equal to one near node $k$ and zero near the other nodes. Use the same smooth transition rescaled on each cell, so $\|b_k^{(j)}\|_\infty\le C_jN^j$ for $j=1,2$. For each word $\alpha\in\{-,+\}^N$ put
\[
 \chi_{n\alpha}=\eta_n\prod_{k=1}^N p_{\alpha_k}(t_{nk},w(t_{nk})),\qquad
 g_{i,n\alpha}=\sum_{k=1}^N b_k g_{i,\alpha_k}.
\]
Set $\psi(+\infty)=0$. On $\{\mathcal R_{\rm osc}<\infty\}$ the
$\chi_{n\alpha}$ sum to one by summing over words and telescoping in $n$.
Restrict to paths starting at $x$. Omitting $b_0$ fixes the initial point. On the support of $\chi_{n\alpha}$, within $2\delta$ of a wall both adjacent nodes select that wall. The direction then equals $-H_i(t,z_b(t))$. Such proximity cannot occur on the first cell.

\emph{Nearby prices.}
The argument uses a path partition, not a discrete monitoring approximation.
Mark nearby parameters by a star and let $\kappa=\sigma_*/\sigma_0$, $d_*(t)=x_*+\mu_*t-\kappa(x+\mu t)$,
$\Psi_*w=\kappa w+d_*$. Define $g_{*,n\alpha}$ by the same interpolation, replacing $g_{i,b}$ by
$((1-\kappa)z_b-d_*)/\kappa$. On the support,
\[
 \mathbf1_{K(G_X)}(\Psi_*w)=\mathbf1_{K(G_X)}(w-g_{*,n\alpha}).
\]
The thresholds agree near each wall. Away from it both thresholds stay within $\delta$ of the original wall in a common parameter neighborhood. For each interpolated direction $g$ put
$\|g'\|_2^2=\int_0^T |g'(t)|^2\,dt$ and
\[
 T_g L(w)=\exp\{-I_g(w)-\|g'\|_2^2/(2\sigma_0^2)\}L(w+g),\quad
 \Phi_*(w)=e^{-(r_*-r)T}F(\Psi_*w).
\]
The deterministic Cameron--Martin translation gives
$e^{rT}V_*=p_{\lambda_0}\sum_{n\ge n_0}\sum_{\alpha\in\{-,+\}^{2^n}}\mathbb{E}^{\rm surv}_{\lambda_0}[T_{g_{*,n\alpha}}(\chi_{n\alpha}\Phi_*)]$.
Since $D_h I_k=\sigma_0^{-2}\int_0^T h'(t)k'(t)\,dt$, we have $T_h T_k=T_{h+k}$ with generator $\mathcal D_h$. Denoting the derivatives of $g_{*,n\alpha}$ at the base by $g_{i,n\alpha},g_{ij,n\alpha}$, the second derivative of the integrand is
\[
 \begin{aligned}
 &\chi_{n\alpha} F_{ij}+\mathcal D_{g_{i,n\alpha}}(\chi_{n\alpha} F_j)
 +\mathcal D_{g_{j,n\alpha}}(\chi_{n\alpha} F_i)\\
 &\quad +\mathcal D_{g_{ij,n\alpha}}(\chi_{n\alpha} F)
 +\mathcal D_{g_{i,n\alpha}}\mathcal D_{g_{j,n\alpha}}(\chi_{n\alpha} F).
 \end{aligned}
\]
At contact $g_{ij,n\alpha}=-H_{ij}-a_i g_{j,n\alpha}-a_jg_{i,n\alpha}=-L_{ij}$ on the support. Average the last term over both orders since the operators commute. Apply \eqref{eq:first} to the outer operator and insert the values at contact to get \eqref{eq:hess273}. Where $\chi_{n\alpha}=0$, its first derivative vanishes by nonnegativity.

\emph{Passage to the limit.}
We have $\mathcal R_{\rm osc}\le1+C\|w\|_{C^\beta}^8\sum_{l\ge0}2^{(3-8\beta)l}$. Under the free law Brownian increment estimates and dyadic chaining give every finite moment for $3/8<\beta<1/2$, so the geometric series converges. Under the contact mixture use \eqref{eq:mix273}. First truncate the sum defining $\mathcal R_{\rm osc}$ at fixed partition level. Weighted $\ell^8$ H\"older bounds give
\[
 |D_h\mathcal R_{\rm osc}|\le8 \mathcal R_{\rm osc}^{7/8}(\mathcal R_{\rm osc}(h)-1)^{1/8},\quad
 |D_hD_k\mathcal R_{\rm osc}|\le56 \mathcal R_{\rm osc}^{3/4}[(\mathcal R_{\rm osc}(h)-1)(\mathcal R_{\rm osc}(k)-1)]^{1/8}.
\]
For each finite truncation apply \eqref{eq:first} before substituting any contact values of the directions. In the test functions, smoothly saturate the scalar scores and the path argument of $H_i[w]$ (pointwise in time) outside a neighborhood of their ranges on the closed band. This gives bounded $C^1$ tests with unchanged values and first derivatives there. The preceding bounds allow passage to the full $\mathcal R_{\rm osc}$ on both sides by dominated convergence. Only then do we use wall matching, which need not hold for a truncated $\mathcal R_{\rm osc}$. The time $C^2$ norms of directions and their parameter derivatives are $O(1+N^2)$. In differentiating grid products at most twice, untouched factors sum to one and there are $O((1+N)^2)$ choices of differentiated nodes. After differentiation at nearby parameters retain each exponential density and change back to the free law before bounding the indicator by one and summing the words. The absolute integrals at level $n>n_0$ are thus bounded for some $C,L$ by
\[
 C(1+N)^L\int_{\PathSp{[0,T]}} (1+\mathcal R_{\rm osc}(w)+\|w\|_\infty)^L
 \mathbf1_{[cN^2/4,\infty)}(\mathcal R_{\rm osc}(w))\,d\mu_{\rm path}(w).
\]
Here $\mu_{\rm path}$ is either the free law or the contact mixture in \eqref{eq:mix273}. Moments of arbitrarily high order give locally uniform summability.
\end{proof}

\paragraph{The correction in the computation.}
Linearity in the direction avoids enumerating words and gives
\[
 \mathcal R_i F=\sum_{n\ge n_0}\sum_{k=1}^{2^n}\sum_{b=\pm}
 \mathcal D_{b_k g_{i,b}}\big(\eta_n p_b(t_{nk},w(t_{nk}))F\big)
\]
For Vega the derivative of the grid weight contains
$\partial_y p_+(t_{nk},w(t_{nk}))(g_{\sigma_0,+}-g_{\sigma_0,-})(t_{nk})$,
where the difference is $-(u-\ell)/\sigma_0$. Omitting this term would lose the effect of selecting the direction according to the path.

\paragraph{Directions for specific observations.}
Denote the average log-price, average price and terminal log-price by
$\mathcal O_G(w)=T^{-1}\int_0^T w(t)dt$,
$\mathcal O_{\rm av}(w)=T^{-1}\int_0^T e^{w(t)}dt$, and $\mathcal O_D(w)=w(T)$. For $0<\Delta\le T$ and a nonzero nonnegative smooth bump $h$ supported in $(0,\Delta)$,
\[
 (D_h\mathcal O_G)^{-1}=\frac{T}{\int_0^\Delta h(t)dt},\qquad
 (D_h\mathcal O_{\rm av})^{-1}=\frac{T}{\int_0^\Delta e^{w(t)}h(t)dt}.
\]
For the terminal observation take $h\in C^2[0,T]$ with $h(0)=0,h(T)=1$, giving $D_h\mathcal O_D=1$. A terminal cutoff near a fixed interior strike allows use of a short final interval. Put $q_h=(D_h\mathcal O)^{-1}$. Take $f\in C_b^1(\mathbb R;\mathbb R)$ and $L$ such that $q_hL$
admits a $C_b^1$ extension from a neighborhood of paths in the closed band.
For $\mathcal O_{\rm av}$ one can first replace the exponential by a
smooth bounded function with bounded derivatives agreeing with it on
a neighborhood of the closed price band. On the band $D_h\mathcal O_{\rm av}$
is bounded away from zero, so its reciprocal can also be cut off. Then
\[
 p_{\lambda_0}\mathbb{E}^{\rm surv}_{\lambda_0}[f'(\mathcal O)L]=p_{\lambda_0}\mathbb{E}^{\rm surv}_{\lambda_0}[f(\mathcal O)(I_h-D_h)(q_h L)]
 -\mathcal B(h,f(\mathcal O)q_h L).
\]
This follows by the product rule in \eqref{eq:first}. The last term vanishes if contact during the support of $h$ is excluded on the support of $L$. Localizing cutoffs must also be differentiated.

\paragraph{Factor models and scope.}
The paths before and after contact must meet at the same factor value $v$ as well as the same time and log price. At $(z_b(t),v)$ take the product of the two conditional laws before integrating over $v$. Integrating separately need not give the same result. In a localized representation on a fixed reference space let $L_\lambda>0$ be the discounted density, $X^\lambda$ the price path and $\Psi$ the product of cutoff and payoff. Write $m_i=\partial_i\log L_\lambda$, $m_{ij}=\partial_{ij}\log L_\lambda$, $J_i=\partial_iX^\lambda$ and $J_{ij}=\partial_{ij}X^\lambda$. Then
\[
\begin{aligned}
 L_\lambda^{-1}\partial_{ij}(L_\lambda\Psi(X^\lambda))
 &=D^2\Psi[J_i,J_j]+D\Psi[J_{ij}]\\
 &\quad+m_iD\Psi[J_j]+m_jD\Psi[J_i]+(m_{ij}+m_i m_j)\Psi .
\end{aligned}
\]
For an exponential likelihood whose integrand vanishes at the base and has derivatives $u_i,u_{ij}$, a linear log discount gives
$m_{ij}=\int_0^T u_{ij}(t)\cdot dW_t-\int_0^T u_i(t)\cdot u_j(t)\,dt$. Integration requires separate moment estimates and removal of the localization. The smooth path Hessian above allows, for instance, a payoff reading two distinct times.

\paragraph{Mixed initial value and drift sensitivities.}
Here is another way to reuse the same contact law. Vary the initial log price $x$ and change the drift to $\mu+\theta k'(t)$ for $k\in C^2([0,T];\mathbb R)$, $k(0)=k(T)=0$, with fixed walls and discount. For $F(w)=f(w(T))$, $f\in C_b^2(\mathbb R;\mathbb R)$ put
\[
 C_k=\sigma_0^{-2}\int_0^T k'(t)^2dt,\qquad
 \widehat L_\theta(w)=\exp\{\theta\widehat I_k(w)-\theta^2 C_k/2\},
\]
where
\[
 \widehat I_k(w)=\sigma_0^{-2}
 \left[k'(T)(w(T)-w(0)-\mu T)
 -\int_0^T k''(t)(w(t)-w(0)-\mu t)\,dt\right].
\]
This version equals $I_k$ on $w(0)=x$ and is unchanged by adding any
constant to the whole path. The likelihood is thus a single functional
for all starting points. By deterministic Cameron--Martin translation
the new price is $V_\theta=e^{-rT}p_{\lambda_0}\mathbb{E}^{\rm surv}_{\lambda_0}[\widehat L_\theta F]$. The initial log-price tangent is the constant direction $1$, so
\[
 e^{rT}\partial_x V_\theta
 =p_{\lambda_0}\mathbb{E}^{\rm surv}_{\lambda_0}[\widehat L_\theta f'(X_T)]+\mathcal B(1,\widehat L_\theta F).
\]
Here $\mathcal B(1,\cdot)$ is the boundary term for the spot derivative in \eqref{eq:hess273} multiplied by $S_0$. We do not insert a direction nonzero at the start directly into \eqref{eq:first}. The score is bounded on the closed band and one can cut off smoothly beyond that range to apply Proposition~\ref{prop:greek273}. For any $j\ge0$ replace $\widehat L_\theta$ on the right by
\[
 \left.\partial_\theta^j \widehat L_\theta\right|_{\theta=0}
 =j!\sum_{a=0}^{\lfloor j/2\rfloor}
 \frac{(-C_k/2)^a \widehat I_k^{\,j-2a}}{a!(j-2a)!}
\]
to obtain the mixed derivative at zero by the power series for the density and finiteness of the contact measure.

\subsection{Proof and evaluation of the analytic contact recursion}
\label{subsec:proofcontact395}
For a fixed smooth bounded tube work in the notation of
Proposition~\ref{prop:contact395}. Smooth compact-support terminal payoffs
satisfy all corner compatibility conditions, since the data vanish near
the terminal boundary. Flattening the smooth moving tube by a smooth
time-dependent coordinate map independent of $\lambda$, we apply
the parameter argument following Fact~\ref{fact:dirichlet} (p.~\pageref{par:green399}).
For fixed $R$ the closed tube is compact in the natural state space.
The two determinants computed after Definition~\ref{def:price} and the
strict parameter inequalities give a uniform ellipticity bound there
on a small compact parameter neighborhood. The change of coordinates
preserves this bound up to a positive factor. Each coefficient and its
derivatives have finite bounds on this compact set. At an observation,
multiplication by the interior cutoff restores the support condition on
the next initial datum in reversed time. This proves differentiability
at fixed $R$. We obtain bounds independent of $R$ separately below.
For the factor models a family of smooth tubes may be chosen by putting
$c=(u+\ell)/2$, $d_0=(u-\ell)/2$, and taking, for integer $R\ge1$,
\[
 G_R(t)=\left\{(x,v): \left(\frac{x-c(t)}{d_0(t)}\right)^{2R}
 +\left(\frac{\vartheta(v)}R\right)^{2R}<1\right\},
\]
where $\vartheta(v)=\log v$ in the positive Heston variance coordinate
and $\vartheta(v)=v$ in the shifted SABR log-volatility coordinate.
The level surface is smooth since its spatial gradient cannot vanish
there. These tubes are nested and exhaust the open contract strip.
For BS use its original bounded tube. Choose the terminal cutoffs
between zero and one, compactly supported in $G_R(T)$, converging
pointwise to one on the terminal interior. Analogous cutoffs may be
used at every observation time.

Differentiate $(\partial_s+L_\lambda)U_R=0$. The ordinary product rule
gives
\[
 (\partial_s+L_\lambda)U^R_{I,\gamma}
 =-\sum_{(J,\beta)\ne(0,0)}
 \binom{I}{J}\binom{\gamma}{\beta}
 L_{J,\beta}U^R_{I-J,\gamma-\beta}
\]
with the summation bounds of \eqref{eq:contact395}. Green's identity
with the killed forward density gives the terminal value, the integral
of the source and a contact integral: the moving-boundary contribution
to the derivative of the volume integral vanishes because the forward
density is zero on the lateral boundary. On that boundary the forward
outgoing flux equals $\tfrac12(n^\top \sigma_\lambda\sigma_\lambda^{\mathsf T} n)\partial_n k_R$ with the
inward convention. Indeed, the forward current is
$b_\lambda k_R-\tfrac12\operatorname{div}((\sigma_\lambda\sigma_\lambda^{\mathsf T})k_R)$.
On the boundary $k_R=0$ and $\nabla k_R=n\partial_n k_R$, so its
component along $-n$ is the stated flux. Integrate first from
$s+\delta$ to $T$. The initial term tends to $U^R_{I,\gamma}(s,z)$
by path continuity from the interior. The nonnegative flux has
integral at most one, by the same computation with test function one.
Boundedness for fixed $R$ thus gives \eqref{eq:contact395} as
$\delta\downarrow0$.
For $I=0$, $\gamma=e_j$, the source is the commutator
$[\partial_j,L_\lambda]U_R$. The trace of the differentiated solution
is $n_j\partial_n U_R$. The product of the two normal derivatives
has the form of the unnormalized surface density in \eqref{eq:pin345}.
This comparison concerns only the density. The constant field $e_j$
lacks compact time support and may change the covariance, so that
the path identity cannot be applied to it here. Green's formula
retains the second-order commutator and also applies to a continuation
$U^R_{I,0}$ with a source term.

For evaluation first solve the backward problem for $U^R_{0,0}$ and
successively solve the homogeneous Dirichlet equations for
$U^R_{I,0}$ in increasing $|I|$, using
$\sum_{0<J\le I}\binom{I}{J} L_{J,0}U^R_{I-J,0}$ as the known source.
Spatial derivatives of these smooth functions can be formed by
analytic differentiation. Alternatively, for fixed $I$ and spatial
order $m$, differentiate the equations up to order $m$. Within the
$|\gamma|=m$ subsystem the summands $J=0$, $|\beta|=1$ involve at most
first derivatives of these order-$m$ unknowns. Terms $J>0$ involve
already determined parameter levels, and terms $|\beta|\ge2$ at the
same parameter level involve derivatives of total order at most $m$.
The boundary values can also be found locally by differentiating the
zero Dirichlet trace tangentially, then solving the equation for the
second normal derivative: its coefficient is $n^\top \sigma_\lambda\sigma_\lambda^{\mathsf T} n/2>0$.
Repeated normal differentiation of this equation recovers higher normal
traces from the first normal derivative and the lower parameter sources.
Consequently \eqref{eq:contact395} is not a closed scalar recursion in
the total derivative order, nor does it assert independent
quasi-invariance scores for all parameter directions.

We justify \eqref{eq:contact395greek} directly for the Dirichlet
problems. Work on a compact parameter neighborhood of $\lambda_*$
within the range of Proposition~\ref{prop:contact395}. All bounds may
depend on this neighborhood, the walls, $T$ and the derivative orders,
but are independent of $R$. On the strip with
$x\in B=(\min_{t\in[0,T]}\ell(t),\max_{t\in[0,T]}u(t))$, choose a fixed density $m$ and
matrix $D$ as follows:
\[
\begin{array}{lll}
 \text{BS:}&m=1,&D=1,\\
 \text{Heston }(v>0):& m=v^{a-1}e^{-cv}, &D=vI_2,\\
 \text{shifted SABR }(y\in\mathbb R):&
 m=g_{\lambda_*}(x)^{-2}e^{-x-\sqrt{1+y^2}},&
 D=\operatorname{diag}(e^{2y},1).
\end{array}
\]
Here $1<a<\inf_\lambda 2\alpha/\nu^2$ and
$0<c<\inf_\lambda 2\kappa/\nu^2$. All three measures $m\,dz$
have finite mass. Write $S$ for $B$, $B\times(0,\infty)$ or $B\times\mathbb R$, respectively.
For real functions $w$ with zero trace on a time
slice, extend by zero and put
\[
 \|w\|_m^2=\int_{S} |w|^2m\,dz,\qquad
 E(w)=\int_{S} \nabla w^\top D\nabla w\,m\,dz .
\]
The covariance $\sigma_\lambda\sigma_\lambda^{\mathsf T}$ is uniformly comparable to $D$ and
$D^{-1/2}(\partial_\lambda^J (\sigma_\lambda\sigma_\lambda^{\mathsf T}))D^{-1/2}$ is bounded for each $J$.
This follows from Definition~\ref{def:models} and the positive lower
bound of $g_\lambda$ on the closed price interval.

Set $r_\lambda=b_\lambda-(2m)^{-1}\operatorname{div}(m \sigma_\lambda\sigma_\lambda^{\mathsf T})$,
with divergence taken row by row. For each $\epsilon>0$, shrinking
the parameter neighborhood if necessary, we have
\begin{equation}\label{eq:dirichlet396}
\begin{aligned}
 \int_{S} |D^{-1/2}\partial_\lambda^J r_\lambda|^2 w^2m\,dz
 &\le C_J(\|w\|_m^2+E(w)),\\
 -\int_{S} w^2\operatorname{div}(m r_\lambda)\,dz
 &\le \epsilon E(w)+C_\epsilon\|w\|_m^2 .
\end{aligned}
\end{equation}
The claims are immediate in BS. In Heston,
\[
 r_\lambda=\left(r-q_0-\rho\nu a/2+v(\rho\nu c-1)/2,\,
 \alpha-\nu^2a/2+v(\nu^2c/2-\kappa)\right).
\]
The coefficients of $v^{-1}$ and $v$ in
$m^{-1}\operatorname{div}(m r_\lambda)$ are
$(a-1)(\alpha-\nu^2a/2)$ and $c(\kappa-\nu^2c/2)$, both positive.
The square in the first estimate is at most $C_J(v^{-1}+v)$.
The $v$ term is controlled by Poincar\'e's inequality in $x$.
Integrating $\partial_v(mw^2)$ and using Cauchy--Schwarz gives
\[
 \int_{S} v^{-1}w^2m\,dz\le
 \frac{2c}{a-1}\|w\|_m^2+\frac4{(a-1)^2}\int_{S} v|\partial_v w|^2m\,dz .
\]

In shifted SABR put $l_x=\partial_x\log m$, $l_y=\partial_y\log m$,
$g=g_\lambda$. Directly,
\[
\begin{aligned}
 (r_\lambda)_x&=-\tfrac12 e^{2y}\{(1+l_x)g^2+2gg'\}
                 -\tfrac12\rho\nu e^y g(1+l_y),\\
 (r_\lambda)_y&=-\tfrac12\nu^2(1+l_y)
                 -\tfrac12\rho\nu e^y(g'+l_xg).
\end{aligned}
\]
Thus the square in \eqref{eq:dirichlet396} is at most $C_J(1+e^{2y})$.
Poincar\'e's inequality in $x$ gives $\int_{S} e^{2y}w^2m\,dz\le C E(w)$.
The coefficient of $e^{2y}$ in the first component vanishes identically
in $x$ at $\lambda_*$, so its $C^1(\overline B)$ norm is at most
$C|\lambda-\lambda_*|$. Consequently
\[
 |m^{-1}\operatorname{div}(m r_\lambda)|
 \le C(1+e^y)+C|\lambda-\lambda_*|e^{2y}.
\]
Shrink the neighborhood and use $e^y\le\eta e^{2y}+(4\eta)^{-1}$
with $\eta>0$ small. This proves \eqref{eq:dirichlet396}.

For $w_I=U^R_{I,0}$, multiply the differentiated backward equation
by $w_I m$ and integrate over $G_R(s)$. The moving boundary contributes
zero to the time derivative of $\|w_I\|_m^2$ by the zero trace. We have
\[
 -\int_{G_R(s)} w_I L_\lambda w_I m\,dz=
 \tfrac12\int_{G_R(s)}\nabla w_I^\top \sigma_\lambda\sigma_\lambda^{\mathsf T}\nabla w_I m\,dz+
 \tfrac12\int_{G_R(s)} w_I^2\operatorname{div}(m r_\lambda)\,dz .
\]
Choose $\epsilon$ below half the common lower comparison constant for
$\sigma_\lambda\sigma_\lambda^{\mathsf T}$ and $D$. For $0<J\le I$, integration by parts in the
divergence term and \eqref{eq:dirichlet396} bound
$|\int_{G_R(s)} w_I(\partial_\lambda^J L_\lambda)w_{I-J}m\,dz|$
by $C_I(E(w_I)+\|w_I\|_m^2)^{1/2}E(w_{I-J})^{1/2}$.
Young's inequality and Gronwall's inequality give, on any observation
interval $[s_0,t_0]$,
\[
 \sup_{s_0\le s\le t_0}\|w_I(s)\|_m^2+
 \int_{s_0}^{t_0}E(w_I(s))\,ds
 \le C_I\sum_{J\le I}\|w_J(t_0)\|_m^2
\]
by induction on $|I|$. This applies to bounded multiplication at each
joining time, uniformly for cutoffs between zero and one.

Take nested cylinders $[0,h]\times B_0$ in a common interior cylinder
with $h$ smaller than the first observation time and $B_0$ a ball
about the initial state at $\lambda_*$. Shrink the parameter
neighborhood so the initial states remain in the smallest ball.
Here the weights are comparable to one and the operators are uniformly
elliptic with bounded coefficient derivatives of each prescribed order.
For $q\ge0$ differentiate the divergence form $q$ times in space and
test against the differentiated function times a squared cutoff
supported in the larger cylinder and zero near its upper time face.
Terms with no spatial derivative on a coefficient have the preceding
triangular form in $I$. Every other term, after one integration by parts
for a divergence, pairs a derivative of order at most $q$ of $w_J$,
$J\le I$, with the test or its first derivative. Terms from the cutoff
are bounded by Young's inequality in the same way. Thus the time
supremum of the squared spatial $L^2$ norms through order $q$ and the
time integral through order $q+1$ on the smaller cylinder are bounded
by a constant times the space-time squared norms through order $q$ on
the larger one, summed over $J\le I$. Here we first absorb the
gradients at level $I$ and then use induction in $|I|$ at fixed $q$
with the same cutoff. Iteration in $q$ and spatial Sobolev embedding
at $s=0$ bound all required mixed derivatives at the starting point.

The parameter-dependent initial state and discount enter by the
ordinary chain rule. The compact graph of each surviving path lies
inside all sufficiently large tubes. Bounded convergence therefore
gives the price at order zero. The local bounds one order higher give
equicontinuity of each derivative. On compact parameter balls, uniform
subsequence extraction and the fundamental theorem of calculus on line
segments identify every subsequential limit with the corresponding
derivative of that price. This proves \eqref{eq:contact395greek}
without requiring termwise limits of the boundary integrals.

For the finite-observation assertion, use the finite product of killed
operators with smooth bounded multiplication at the observation times.
If $t_n<T$, append the observation $T$ with multiplier one so that
killing continues up to maturity.
First use cutoffs at each joining time so that the terminal compatibility
conditions hold on every interval. In the removal of these cutoffs use
the same differentiated operator and initial-row estimates and the
bounded multiplication norms. A smooth payoff on a finite
observation box admits a smooth extension and a Fourier series on a
larger periodic box; its summands are products of bounded one-time
functions with absolutely summable coefficients. Taking sufficiently
many derivatives of the extended payoff shows polynomial decay of
arbitrarily high order of the coefficients. The differentiated
operator estimates and the product rule bound each differentiated
product uniformly in the Fourier frequency (the multipliers have norm
at most one), so the derivatives pass through the series. For each
finite cutoff calculation all factors may first be smoothed and
cut off as above; the total derivative limits are justified by
the same estimates. This gives the contact computation for smooth
finite-observation payoffs, not arbitrary Borel path functionals.

\paragraph{Proof of Proposition~\ref{prop:bscontact395}.}
The exact partition identity in Section~\ref{subsec:restore273} is
\[
 e^{rT}V_F(\lambda')=p_\lambda\sum_{n\ge n_0}\sum_{\alpha\in\{-,+\}^{2^n}}
 \mathbb E^{\rm surv}_\lambda[
 T_{g_{\lambda',n\alpha}}(\chi_{n\alpha}\Phi_{\lambda'})].
\]
Here $T_hT_k=T_{h+k}$ and the commuting generators are $\mathcal D_h=D_h-I_h$.
Repeated differentiation of the translation and ordinary product
rules therefore gives, for each $n,\alpha$, the sum over
$B\subset\{1,\ldots,m\}$ and set partitions $\Pi(B)$ of the terms
$\mathcal D_{g_{B_1,n\alpha}}\cdots \mathcal D_{g_{B_q,n\alpha}}
(\chi_{n\alpha}\Phi_{B^c})$, with the empty set interpreted as
$\chi_{n\alpha}\Phi_{\{1,\ldots,m\}}$. Use \eqref{eq:first} in the
form $p_\lambda\mathbb E^{\rm surv}_\lambda[\mathcal D_hL]=-\mathcal B(h,L)$
only on the outermost translation generator of each nonempty term,
and sum the partition in the empty term.

For completeness, the domination argument of
Section~\ref{subsec:restore273} works at every fixed finite order.
For the dyadic functional $\mathcal R_{\rm osc}(w)$ used there, the first eight
directional derivatives are bounded by
$C_j \mathcal R_{\rm osc}(w)^{1-j/8}\prod_{i=1}^j \mathcal R_{\rm osc}(h_i)^{1/8}$ for $1\le j\le8$
(with higher derivatives zero), by the weighted $\ell^8$ H\"older
inequality on the dyadic increments. These inequalities hold also
for the truncated dyadic sums. The interpolation directions and
all their parameter derivatives needed at a fixed order have
$C^2$ norms bounded by $C_m(1+N^2)$ for $N=2^n$ on a compact
parameter neighborhood. The repeated derivatives of the cutoff
are supported on the same cutoff level or the transition region,
and are bounded by a fixed polynomial in $N$ and $\mathcal R_{\rm osc}(w)$.
On summing over words, undifferentiated node factors sum to one;
there are at most $C_m(1+N)^m$ choices of differentiated nodes.
The scores and their directional derivatives have polynomial bounds
in $N$ and $1+\|w\|_\infty$. When differentiating the nearby
translation exponential, retain its density and change back to
the reference free law before taking absolute bounds, as in
Section~\ref{subsec:restore273}. The absolute integrals at level
$n>n_0$ are bounded by
\[
 C_m(1+N)^{L_m}\int_{\PathSp{[0,T]}}
 (1+\mathcal R_{\rm osc}(w)+\|w\|_\infty)^{L_m}
 \mathbf1_{[cN^2/4,\infty)}(\mathcal R_{\rm osc}(w))\,d\mu(w)
\]
for a finite $L_m$, with $\mu$ either the free law or the
contact mixture in \eqref{eq:mix273}. Both have all finite
moments of the dyadic functional. Thus the majorants are summable
uniformly in the parameter on a neighborhood. Truncation of
the dyadic functional gives smooth cutoffs depending on finitely many
evaluations. Before applying \eqref{eq:first}, also saturate the scores
and the path values in the tangent factors $H_i[w]$ smoothly outside
their ranges on a neighborhood of the closed band. The resulting test
is $C_b^1$ since $|B^c|+(q-1)+1\le m$. This leaves its values and
first derivatives on the closed band unchanged. At each fixed level
and word, the preceding moment bounds permit removal of the dyadic
truncation by dominated convergence.
The same estimate allows all required derivatives of the exact
partition identity. This proves the claim without multiple-contact
measures.

\subsection{Evaluation of the numerical contact derivatives}\label{subsec:numeric-proof392}
Retain the contracts of Section~\ref{subsec:numeric308}.
In the numerical coordinates let $\sigma$ be the volatility matrix.
For BS, $(\sigma\sigma^{\mathsf T})_{11}=\sigma_0^2$ and $b=r-q_0-\sigma_0^2/2$.
In the two factor calculations ($\rho=0$), write
$L=\tfrac12(\sigma\sigma^{\mathsf T})_{11}(x,y)\partial_{xx}+b(x,y)\partial_x+L_y$.
Here $b(x,y)$ is the first drift component. In shifted SABR,
\[
 (\sigma\sigma^{\mathsf T})_{11}(x,y)=(0.2)^2 e^{2y}g_\lambda(x)^2,\quad b(x,y)=-\tfrac12(\sigma\sigma^{\mathsf T})_{11}(x,y),\quad
 L_y=\tfrac{\nu^2}2(\partial_{yy}-\partial_y).
\]
In Heston, $(\sigma\sigma^{\mathsf T})_{11}(x,y)=y^2$, $b(x,y)=r-q_0-y^2/2$, and
\[
 L_y=\tfrac{\nu^2}8\partial_{yy}
 +\left(\frac{\alpha-\nu^2/4}{2y}-\frac{\kappa y}2\right)\partial_y.
\]
These are in the numerical factor coordinates. Let $U$ be the undiscounted
killed continuation. Put
\[
 \begin{aligned}
 L_1&=L+\tfrac12(\partial_x (\sigma\sigma^{\mathsf T})_{11})\partial_x+b_x,\\
 L_2&=L+(\partial_x (\sigma\sigma^{\mathsf T})_{11})\partial_x+
                \tfrac12\partial_{xx}(\sigma\sigma^{\mathsf T})_{11}+2b_x .
 \end{aligned}
\]
Let $K_j$ be the killed evolution
for $L_j$ including its potential, with density $k_j$.
For BS take $L_j=L$. Interior differentiation gives
\[
 (\partial_t+L_1)U_x=0,\qquad
 (\partial_t+L_2)U_{xx}=-b_{xx}U_x .
\]
At $z=\ell,u$, with $n_\ell=1,n_u=-1$, the price-wall traces satisfy
$U_x=n_z\partial_n U$ and $U_{xx}=2(z'-b)U_x/(\sigma\sigma^{\mathsf T})_{11}$.
These identities follow by differentiating $U(t,z(t),y)=0$ in $t$
and using $L_yU=0$ there. Both price derivatives vanish on the open
factor faces, where they are tangential. Write $I=(A,B)$ for the
numerical factor interval and $\mathbf x=(x,y)$ for the state
($\mathbf x=x$ in BS). The contact operators for this representation are
\[
 \mathcal B_j[h](s,\mathbf x)=
 \sum_{z=\ell,u}\int_s^T\int_{I}
 \tfrac12(\sigma\sigma^{\mathsf T})_{11}(z(t),y')\partial_n k_j(s,\mathbf x;t,z(t),y')
 h(t,z(t),y')\,dy'\,dt ,
\]
where the integral over the factor interval $I$ is absent for BS.
The differentiated Dirichlet equations give
\[
\begin{aligned}
 U_x(s,\mathbf x)&=[K_1(s,T)f'](\mathbf x)+\mathcal B_1[U_x](s,\mathbf x),\\
 U_{xx}(s,\mathbf x)&=[K_2(s,T)f''](\mathbf x)
 +\mathcal B_2[2(z'-b)U_x/(\sigma\sigma^{\mathsf T})_{11}](s,\mathbf x)\\
 &\quad+\int_s^T[K_2(s,t)(b_{xx}U_x(t,\cdot))](\mathbf x)\,dt .
\end{aligned}
\]
Each contact operator uses the indicated trace at the price wall.

We justify this representation for the two absorbing rectangles.
The smooth-tube argument in Proposition~\ref{prop:contact395} applies locally
on open faces. The corners require a separate estimate. First multiply $f(x)$
by a smooth cutoff in $y$ with values in $[0,1]$ and compact support in
$I$. The price payoff vanishes near the two terminal price endpoints.
For a fixed cutoff, the solution is bounded in absolute value by
\[
 C e^{C(T-t)}P(t,x)Q(y),\qquad
 P(t,x)=1-e^{-M(x-\ell(t))(u(t)-x)},\quad
 Q(y)=1-e^{-M(y-A)(B-y)}.
\]
Indeed, for large $M$ the negative term of order $M^2$ in each
second derivative dominates the terms of order $M$ near the respective
endpoints. The ratios $(\partial_t+L)P/P$ and $LQ/Q$ are thus bounded
above. Since $\rho=0$, the product gives a supersolution after inserting
the time factor, and comparison gives the bound.

Near a corner take $r$ equal to a small fixed multiple of the larger of the
distances to the two adjacent faces. A parabolic cylinder of spatial radius
$2r$ and time length $4r^2$ meets at most one face, and $|U|\le C r^2$
there. Rescaling to unit size gives $|\partial_x^i U|\le C_i r^{2-i}$,
$i=1,2$. To see this local estimate, straighten the price band by its
affine spatial map and use a smooth spatial and temporal cutoff on a ball
or a smooth subdomain with one flat boundary patch. Apply
Fact~\ref{fact:dirichlet} to the cutoff equation. The commutator contains
at most one derivative of $U$ on the support of cutoff derivatives.
After integration by parts that derivative acts on the kernel or smooth
coefficients. The kernel bounds are integrable there by separation from
the evaluation point in space or time. Mixed kernel derivatives follow
by splitting the evolution at the midpoint and using the adjoint for
the terminal variable. The rescaled ellipticity and coefficient bounds
are uniform. If the cylinder reaches maturity near the corner, the
terminal datum there is zero for sufficiently small $r$.
The same localization on smooth inner exhaustions agreeing with any
given open face patch justifies passing to the killed solution there.

Apply the stopped formula for each differentiated equation, including
its bounded potential. No corner mass remains. Indeed, condition on the
factor path up to its first exit. In the price coordinate $\Psi$ of
Proposition~\ref{fin397:spot}, the volatility then depends only on time
and is bounded away from zero, and the drift is bounded up to exit.
After a bounded extension and Brownian change of drift, the price has
no atom at either wall at that fixed positive time. This argument applies
also to $L_1,L_2$ since only the drift and potential change. The bounded
derivatives for a fixed cutoff therefore permit passage to the exit time.
The flux on each open face follows by the local stopped calculation in
Section~\ref{subsec:restore273}, with a test supported inside the face.

Finally the same comparison using $P$ alone has a constant independent
of the factor cutoff. It bounds $|U_x|$ on the open price faces uniformly,
and the first representation then bounds $|U_x|$ throughout the interior.
As the cutoffs tend to one, the local kernel argument gives convergence
of the derivatives in the interior and on open faces before maturity.
The exit measures have finite mass since the potentials are bounded.
Dominated convergence now gives both displayed identities. In BS the
one-dimensional interval has smooth boundaries and the terminal data
vanish to sixth order there.

The first prefix evolution can also be weighted by the initial variation
$dJ=b_xJ\,dt+(\sqrt{(\sigma\sigma^{\mathsf T})_{11}})_xJ\,dW^1$.
The spot Greeks are $e^{-rT}U_x/S_0$ and
$e^{-rT}(U_{xx}-U_x)/S_0^2$, with $f_0$ in place of $S_0$ for SABR.
In BS, the other two Greeks use \eqref{eq:contact288} with
$H_{\sigma_0},H_r$ and the discount derivative.

For BS put $a(t)=1+0.35t$, $c(t)=-0.04+\mu_*t$,
$\theta(t)=t/a(t)$ and $\theta_*=1/0.35$.
At the reference drift the normalized process in time $\theta$,
$y=(x-c(t))/a(t)$, is a Brownian bridge of variance coefficient
$\sigma_0^2$ ending at zero at time $\theta_*$. If $H(\theta,y)$ is the
centered Gaussian density of variance $\sigma_0^2(\theta_*-\theta)$,
its physical killed kernel at constant drift $\mu$ is
\[
 \frac{H(\theta(t),y_t)}{a(t)H(\theta(s),y_s)}
 K_{\sigma_0}(\theta(t)-\theta(s);y_s,y_t)
 \exp\left\{\frac{(\mu-\mu_*)(z-x-\mu_*(t-s))}{\sigma_0^2}
             -\frac{(\mu-\mu_*)^2(t-s)}{2\sigma_0^2}\right\},
\]
where $y_s=(x-c(s))/a(s)$, $y_t=(z-c(t))/a(t)$ and
$K_{\sigma_0}$ is the Brownian killed kernel on $(-0.28,0.28)$.
The contact integrals use the image expansion with indices $-5,\ldots,5$.
We apply Gauss--Legendre quadrature in space and time, starting
the time integral at $0.001$. No certified tail bound is supplied for
the omitted short-time flux.

For both factor models solve the equations on the fixed price coordinate
$\xi=(x-\ell(t))/(u(t)-\ell(t))$. In this coordinate the spatial drift
contains the mesh correction $-\ell'(t)-(u'(t)-\ell'(t))\xi$ before division
by the width. Use centered spatial differences, Crank--Nicolson stepping and
fourth-order one-sided differences for $U_x$ at the price walls. Solve
terminal, boundary and source problems for the contact contributions
separately.
These numerical discretizations approximate PDE representations of the
continuous-time formulae; monitoring itself is not discretized.

\subsection{Reference-coordinate calculations for the moving-domain examples}\label{subsec:multi-proof395}
Use the notation of Section~\ref{subsec:multi395}.
The maps $\Phi_t^{(d)}$ have triangular Jacobians with positive diagonal
entries $a_j(t)$ and smooth inverses. It\^o's formula gives the displayed
physical coefficients. Survival of $X$ is exactly survival of $Z$ in $D$.
By independence,
$M=\prod_{j=1}^d m(x_j,L_j,\mu_j)$,
where $m(x,L,\mu)$ is the killed one-dimensional expectation with terminal
payoff $f$. Only the first factor is differentiated. The direction $h(t)=t$
on the first coordinate pushes forward under $\Phi_t^{(d)}$ to
$tD_z\Phi_t^{(d)}((\Phi_t^{(d)})^{-1}(x))e_1$, where $e_1$ is the first
coordinate vector. The product contact law on the first coordinate,
with the other coordinates surviving, pushes forward by the same
map of paths. It therefore gives a one-contact representation on the
two corresponding physical faces even though the physical domain has corners.
No regularity of contact traces at the edges is required for this calculation.

Write $k(s,x;t,y)$ for the killed kernel on one coordinate and put
$n_0=1$, $n_L=-1$. With superscripts $(1)$ and
$(2)$ denoting differentiation in the initial and terminal spatial
arguments, respectively, define
\[
\begin{aligned}
 K[g]&=\int_0^L k(0,x;T,y)g(y)\,dy,\\
 B[g]&=\sum_{b\in\{0,L\}} n_b\int_0^T
 \tfrac t2\partial_{n_b}^{(2)}k(0,x;t,b)
       \int_0^L\partial_{n_b}^{(1)}k(t,b;T,y)g(y)\,dy\,dt,\\
 S(y)&=y-x-\mu T.
\end{aligned}
\]
The drifted Dirichlet kernel equals the zero-drift kernel times
$\exp(\mu(y-x)-\mu^2(t-s)/2)$. Thus the first two derivatives
with respect to $\mu$, at positive elapsed time $T$, give the scores
$S$ and $S^2-T$. By Theorem~\ref{thm:onecontact}(III), in the
unit-volatility constant-drift setting and with direction $h(t)=t$,
\[
 K[Sg]=T K[g']+B[g].
\]
Here the boundary density of $B$ is the product of the two inward
derivatives of the killed kernel multiplied by $t/2$ and by the sign of the
inward direction. Smooth cutoffs outside the closed interval make all
the tests bounded without changing the identity. Applying this formula
to $f$, $Sf$ and $f'$ gives
\[
\begin{aligned}
 \partial_\mu m(x,L,\mu)&=T K[f']+B[f],\\
 \partial_\mu^2 m(x,L,\mu)&=K[(S^2-T)f]\\
 &=T K[Sf']+B[Sf]
   =T^2 K[f'']+B[Tf']+B[Sf].
\end{aligned}
\]
Both identities have only one contact in each boundary summand.
The incoming flux decays exponentially as $t\downarrow0$ for an interior
start; the outgoing trace of a bounded terminal test has at most the
integrable $(T-t)^{-1/2}$ endpoint singularity. The scalar
contact formula applies to these smooth constant walls and constant
coefficients.

For numerical evaluation the contact calculation uses the drifted
sine expansion of the Dirichlet kernel, with the image expansion
for the sharply concentrated kernels at short elapsed times.
The sine expansion has
$99$ terms; image sums use indices $-12,\ldots,12$ for the incoming
flux and $-8,\ldots,8$ for the short-time outgoing trace.
Spatial integrals use Gauss--Legendre quadrature with $64$ and $128$
nodes, restricting the outgoing quadrature near the contact wall to
a distance at most $12\sqrt{T-t}$ when the remaining time is short.
Adaptive quadrature in time uses $t=T\sin^2 u$, $0<u<\pi/2$.
Both quadrature sizes give the displayed values. No rigorous numerical truncation-error bound is claimed.
The boundary formulae use continuous monitoring, not survival on
a numerical monitoring grid. No Monte Carlo estimate or finite
difference of prices is used here.

\subsection{Evaluation of the compensated Greeks}\label{fin397:proofs}

\begin{qlem}[Removing an auxiliary factor boundary]\label{fin397:local}
Consider smooth bounded diffusion coefficients with all spatial derivatives
bounded and a uniformly positive definite covariance, for each member of a
sequence indexed by $N$. Use a relatively open space-time domain for each
member and a terminal time $t_*>0$. Suppose all domains contain a common
cylinder $[0,h]\times\overline B$ with $0<h<t_*$, where $B$ is an open ball,
and all coefficients agree there. For $z+ve_1$ in a smaller concentric
ball let $\eta_N^v$ be the terminal law from this point with survival,
where $e_1$ is the first coordinate vector. If $\eta_N^v\to\eta^v$ in total
variation locally uniformly in $v$, the same convergence holds for
all derivatives in $v$. If also
$\partial_v^j\eta_N^v|_0\ll\eta_N^0\ll\eta^0$, then
$\partial_v^j\eta^v|_0\ll\eta^0$.
\end{qlem}
\begin{proof}
First use the killing potential in \eqref{dir397:kill} from time zero
and a smooth compactly supported terminal function $g$ with $|g|\le1$.
For each fixed $N,\epsilon$ the corresponding backward expectation $u$
is bounded by one and is smooth in space by differentiation of the
diffusion flow. Indeed the first variation solves a linear stochastic
equation with bounded coefficients. At every higher order the additional
terms are products of lower variations with bounded derivatives of the
coefficients. Induction by the martingale and Gronwall inequalities gives
finite moments of every order and convergence of the spatial difference
quotients. This also applies to the killing factor since all its spatial
derivatives are bounded for fixed $\epsilon$. The Markov property and
It\^o's formula on a short initial interval give the backward equation
with this potential. On a slightly smaller cylinder the potential
vanishes for all sufficiently small $\epsilon$, uniformly in $N$.
There $(\partial_t+L_t)u=0$ with the common coefficients.

For clarity, if $C'\subset C$ are two nested cylinders of this kind
with positive separation at the sides and upper faces, then
\[
 \sup_{t\in[0,h']}\|D_x^i u(t)\|_{L^2(B')}^2
 +\|D_x^{i+1}u\|_{L^2(C')}^2
 \le C_i\sum_{l=0}^i\|D_x^l u\|_{L^2(C)}^2,\qquad C'=[0,h']\times B'.
\]
In divergence form, differentiate $i$ times in space and test against
the same derivative times a squared smooth cutoff equal to one on $C'$
and zero near the sides and upper face of $C$. After one integration by
parts each commutator with the principal matrix contains derivatives of
$u$ of order at most $i$ paired with a differentiated test function.
Young's inequality absorbs its highest derivative by ellipticity.
The first-order and cutoff terms obey the same bound. Integrating back
to $t$ proves the estimate. Iteration and spatial Sobolev embedding at
time zero bound every initial derivative by a constant independent of
$N,\epsilon,g$ on the smaller ball.

For each fixed $N$ these expectations tend pointwise to $\eta_N^v(g)$.
Indeed a surviving path has positive distance from the complement.
At a hit the path is $1/3$-H\"older, so it spends at least a path-dependent
positive multiple of $\epsilon^3$ within distance $\epsilon$ for small
$\epsilon$. Thus the integrated potential tends to infinity.
Local compactness for the scalar functions and their derivatives gives
the same derivative bounds for $\eta_N^v(g)$. The norm of a finite
signed measure on Euclidean space is determined by these smooth test
functions. In particular the $j$th forward difference of $\eta_N^v(g)$ divided by
$\delta^j$ differs from the scalar $j$th derivative by at most
$C_j|\delta|$, uniformly in the tests and in $N$. This follows by
integrating the $j$th derivative over a cube of side $|\delta|$.
Two normalized differences with steps $\delta,\delta'$ therefore
differ by at most $C_j(|\delta|+|\delta'|)$ in total variation.
Their limits $M_{N,j}(v)$ are measures, with $M_{N,0}(v)=\eta_N^v$.
Applying the same scalar estimate at order one to the $j$th derivative
and taking the supremum over the tests gives
\[
 \left\|\frac{M_{N,j}(v+h)-M_{N,j}(v)}{h}
              -M_{N,j+1}(v)\right\|_{\rm TV}\le C'_j|h|.
\]
This identifies the derivatives in norm, locally uniformly in $v$.
For fixed $\delta$ the differences converge as $N\to\infty$ by hypothesis.
Letting $\delta\to0$ proves the assertion for each order. Absolute
continuity is closed under total variation convergence.
\end{proof}

\begin{qlem}[Inverse variance in positive Heston]\label{fin397:inverse}
For the Heston parameters of Definition~\ref{def:models} there is a
$\delta>0$ such that
\[
 \E_{P_\lambda}\exp(\delta Q)<\infty,\qquad
 Q=\frac{1}{s_\rho^2}\int_0^T\frac{dt}{V_t}.
\]
\end{qlem}
\begin{proof}
Take $0<\gamma<1$ so small that
$c_\gamma=\gamma(\alpha-(1+\gamma)\nu^2/2)>0$.
It\^o's formula gives the positive local martingale
\[
 V_t^{-\gamma}
 \exp\left\{ c_\gamma\int_0^t\frac{ds}{V_s}-\kappa\gamma t\right\}.
\]
For instance, stopping at the first exit from $(1/N,N)$ bounds the
probability of exit through $1/N$ by $C N^{-\gamma}$. The stopped
first moment is bounded by $v_0+\alpha T$, giving an upper exit bound
$C/N$. Thus $V$ stays positive and finite, and Fatou's lemma gives
the supermartingale bound at $T$. Cauchy--Schwarz with $V_T^{\gamma/2}$
and $\E V_T^\gamma<\infty$ gives the claim with
$\delta=c_\gamma s_\rho^2/2$.
\end{proof}

\begin{proof}[Proof of Proposition~\ref{fin397:bs}]
The constant coefficients and the four fields with smooth cutoffs
satisfy Setting~\ref{dir397:set} and Assumption~\ref{dir397:ass} to
every order. For small parameters the inverse flows on the closed
band stay where the cutoffs are one. Their inverse images of each
section therefore agree with those for the uncut flows. This proves
equality both of the survival indicators and of the observations on
survival for the two choices, also for small finite compositions.

The increments of the initial log price and the drift act by translation
by $\log(1+\delta/S_0)$ and by $\delta t$, respectively. The chain
rule and differentiation of the discount give the first four weights
in \eqref{fin397:basic}. Increasing $s$ by $\delta$ gives, with the
uncut field,
\[
 X_t^{s+\delta}=\phi_{h_s}^{\,s\log(1+\delta/s)}(t,X_t)
                  -\tfrac12\delta^2t .
\]
The slope of this flow is $1+\delta/s$. Thus after the flow the last
translation is reproduced by the Brownian density
$\exp(d_\delta W_T^1-d_\delta^2T/2)$ with
$d_\delta=-\delta^2/(2(s+\delta))$. Its difference from one is
$O(\delta^2)$ in $L^1$, so Theorem~\ref{dir397:main} gives $K[h_s]$.

For \eqref{fin397:logvol} take two copies of $h_c$, write $v=v_1+v_2$
and use the constant tilt $\theta(u,t,z)=u$ of \eqref{par397:res} with
\[
 u(v)=\frac{e^{-v}(r-q_0-s^2 e^{2v}/2)-\mu}{s}.
\]
The drift $\mu+su$ verifies Assumption~\ref{par397:ass} uniformly on
compact intervals. In \eqref{par397:match} use the coefficients given by
the cut flow. On surviving paths the preceding inverse image argument
allows the global affine flow $z\mapsto x_0+e^v(z-x_0)$. Its initial
point is unchanged, its volatility is $se^v$ and its drift is
$e^v(\mu+su(v))=r-q_0-s^2e^{2v}/2$. This identifies its surviving law
with the desired one. At a fixed observed endpoint $y$ the Brownian
terminal value recovered before applying the flow is
\[
 w(y)+(e^{-v}-1)(y-x_0)/s,\qquad w(y)=(y-x_0-\mu T)/s .
\]
Hence the measure for the pure change of scale is multiplied by
\[
 \exp\{u(v)[w(y)+(e^{-v}-1)(y-x_0)/s]-u(v)^2T/2\}.
\]
The first two derivatives of $u$ at zero are $c,c_*$. All derivatives
of the multiplier are locally bounded on the terminal band, so the
product rule in total variation in Theorem~\ref{par397:main} gives
\eqref{fin397:logvol}. The term $-2c(y-x_0)/s$ comes from the inverse
flow. Finally $\partial_s^2=s^{-2}(\partial_{\log s}^2-\partial_{\log s})$.

For arbitrary mixed orders set
$\Phi(t,z)=x_0+e^v(z-x_0+\alpha+Bt)$.
Right composition by the three flows of
$\mathbf 1,h_r,h_c$ gives the partial derivatives of the resulting
law in $\alpha,B$ and the operator $\partial_v-\alpha\partial_\alpha-B\partial_B$,
respectively. To justify this identification, a change of $v$ by $d$
at fixed $\alpha,B$ is right composition by scaling by $e^d$ after
translations by $(1-e^{-d})(\alpha+Bt)$. Telescope these changes and use
\eqref{dir397:rate} for each ordered derivative. This gives continuity
in all three variables and
$\partial_v=R_{h_c}+\alpha R_{\mathbf 1}+B R_{h_r}$, with subscripts
indicating the corresponding fields. Indeed a small change of any
of the three variables uses a bounded number of small flows, and the
same estimate applies one order higher. Repetition gives all partial
derivatives. For nearby parameters with drift $\widetilde\mu$ and
initial log price $\widetilde x_0$, substitute
\[
 v=\log(\widetilde s/s),\qquad
 \alpha=e^{-v}(\widetilde x_0-x_0),\qquad
 B=e^{-v}\widetilde\mu-\mu .
\]
Theorem~\ref{dir397:main} supplies absolute continuity for each term
at the base point. Include the discount by the ordinary product rule.
\end{proof}

\begin{proof}[Proof of Proposition~\ref{fin397:affine}]
Use time $t$ measured from the left end, $0\le t\le\Delta$, and let
$\ell(t)$ and $w(t)$ denote the affine lower wall and width on this
interval. Given the two prices, transform the log price to
$(X_t-\ell(t))/w(t)$ and time to $\xi(t)=tw_+/(\Delta w(t))$.
The conditional mean is $a+(b-a)\xi(t)$ and for $t\le t'$ the
covariance is $\tau\xi(t)(1-\xi(t'))$. Thus the transformed bridge is
a Brownian bridge of duration $\tau$, observed at times $\tau\xi(t)$.
The absorbing Brownian density in $(0,1)$ is $H$. Indeed It\^o's formula
up to exit gives its sine coefficients
$e^{-n^2\pi^2\tau/2}\sin(n\pi a)$, and the density exists by domination
by the free law. Sine completeness identifies it. It is positive
in the interior since the bridge has positive probability to stay
in a thin neighborhood of its line segment. The conditional survival
probability is the ratio of this density to the free Brownian density
at $b-a$. Multiplication by the free density of the actual log price
gives \eqref{fin397:kernel}.

For the direction $h(t,z)=B+Ct+\gamma (z-x-\mu t)$ the flow gives
\[
 x+\mu t+(B+Ct)\int_0^v e^{\gamma r}\,dr+e^{\gamma v}sW^1_t
\]
on an interval starting at $x$, with $W^1$ restarted at the left end.
At fixed $y$ the variations of $(d,a,D_\Delta,\tau)$ are
$(-(B+C\Delta),B/w_-,2\gamma D_\Delta,2\gamma \tau)$. Since
$2\partial_\tau H=H_2$, the weight on this one interval is
\begin{equation}\label{fin397:one}
 \begin{aligned}
 L_h&=\frac{(B+C\Delta)d}{D_\Delta}-\frac{B(b-a)}{w_-\tau}
        +\gamma \left(\frac{d^2}{D_\Delta}-\frac{(b-a)^2}{\tau}\right),\\
 K[h]&=L_h+\frac{B H_1/w_-+\gamma \tau H_2}{H}.
 \end{aligned}
\end{equation}
For volatility the two directions are the Brownian increment and
$-st$, giving $(B,C,\gamma)=(0,-s,1/s)$ and \eqref{fin397:vega}.
For a rate change take $(0,1,0)$. For Gamma and Volga the repeated
translation and scaling give
\begin{equation}\label{fin397:two}
 \begin{aligned}
 K[\mathbf 1,\mathbf 1]
 &=L_{\mathbf 1}^2-\frac1{D_\Delta}+\frac{1}{w_-^2\tau}
              +\frac{2L_{\mathbf 1}H_1/w_-+H_2/w_-^2}{H},\\
 K[h_c,h_c]&=L_{h_c}^2-2L_{h_c}-\frac{(y-x)\mu\Delta}{D_\Delta}
        +\frac{(2L_{h_c}+2)\tau H_2+\tau^2 H_4}{H},
 \end{aligned}
\end{equation}
where $h_c(t,z)=z-x$. In fact scaling has $(B,C,\gamma)=(0,\mu,1)$,
and along this flow $d'= -\mu\Delta$ at zero and $\tau'=2\tau$.
These computations identify the weights uniquely by
Theorem~\ref{dir397:main}. All density derivatives are bounded on
the interval of integration locally in the parameters. The series
and its differentiated series converge absolutely and uniformly since
$\tau$ stays bounded away from zero. One can integrate products with
$k$ directly, avoiding division at the walls.

For several intervals condition successively at all grid times.
Each factor is a conditional transition density with continuous
monitoring. Its direction calculation starts at the fixed left
endpoint, except for the first interval when differentiating the
initial price. Products and all their parameter derivatives have
locally uniform integrable bounds on this fixed finite grid.
This proves the product rule for arbitrary bounded Borel tests, also
when integrating out unused observations. For a single interval with
Vega weight $D_s$ the second weight is $D_s^2+\partial_sD_s$, including
$\partial_s^2\mu=-1$. The final survival interval is always included.
\end{proof}

\paragraph{Using a coordinate measured from a moving wall.}
For parallel walls $\ell(t)=l+\gamma t$, $u(t)=\ell(t)+w_0$,
another form of the same calculation uses
$z_t=(X_t-\ell(t))/s$ and drift $\beta=(\mu-\gamma)/s$.
The absorbing interval is $(0,w_0/s)$. Relative to drift zero the
factor is $\exp\{\beta(z_T-z_0)-\beta^2T/2\}$. This follows by the
constant Brownian tilt and remains valid on survival.
At fixed physical endpoints the volatility derivative uses
$\partial_s z_t=-z_t/s$, $\partial_s\beta=-(r-q_0-\gamma)/s^2-1/2$
and $\partial_s(w_0/s)=-w_0/s^2$, together with the Jacobian $1/s$
for each observed endpoint. Rescaling this interval to $(0,1)$
gives \eqref{fin397:kernel} and \eqref{fin397:vega}.

\begin{proof}[Proof of Proposition~\ref{fin397:spot}]
Use only $[0,t_*]$ for the directional calculation, with the one
observation $Z_{t_*}$. The walls are now $\Psi(\ell(t)),\Psi(u(t))$.
In Heston also require $1/N<V<N$ and in shifted SABR with $\nu\ne0$
require $-N<Y<N$. Take $N$ large enough to contain the initial factor.
The factor dynamics are autonomous. Extend the coefficients smoothly
outside the indicated factor intervals. In Heston replace $V$ in
the coefficients by a smooth bounded positive function equal to the
identity on $[1/N,N]$, bounded away from zero and constant near either
infinity. In shifted SABR replace $e^Y$ by $E_N(Y)$ with the analogous
properties on $[-N,N]$. When $\nu=0$ take $E_N=v_0$ in the scalar
equation. In this model, writing $g=g_\lambda$, It\^o's formula gives
\[
 dU_t=E_N(Y_t)^2\,a(U_t)\,dt+E_N(Y_t)\,dW_t^1,\qquad
 a(u)=-\tfrac12(g+g')(\Psi^{-1}(u)).
\]
The expression for $a$ holds on the transformed band and extends
smoothly with compact support, since $g$ is smooth and positive on a
neighborhood of the original closed band. Use this fixed extension.
In BS there is no auxiliary factor or change of coefficients.

Let $\eta_N^v$ denote the surviving terminal law with these additional
restrictions and the translated start. Use as many copies of the
constant field $e_1$ as the order requires and for order $j\ge1$ put $v=\sum_{i=1}^j v_i$.
Translation preserves covariance in every case. The residual drift
is zero for BS and Heston. In shifted SABR take $\lambda(\mathbf v)=v$
in \eqref{par397:res}, where this $\lambda$ denotes the tilt map, and
\begin{equation}\label{fin397:shift}
 \theta(v,t,(u,y))=E_N(y)[a(u+v)-a(u)](1,-\rho/s_\rho)^\top .
\end{equation}
For the scalar case retain only the first component. Multiplication
by the volatility matrix gives
$E_N(y)^2[a(u+v)-a(u)]e_1$, so \eqref{par397:match} holds globally
for the extended equations. For fixed $N$ the volatility matrix is
bounded with bounded inverse, by positivity of the extended scale
and, in two dimensions, $\nu s_\rho\ne0$. All spatial derivatives
of the coefficients are bounded, and all derivatives of the tilt
have uniform bounds on compact $v$-intervals. These facts verify
Assumptions~\ref{dir397:ass} and~\ref{par397:ass}, including
\eqref{dir397:bounds} and \eqref{par397:env}, at each finite order. Theorem~\ref{par397:main}
gives the signed measure
\[
 \left.\partial_v^j\eta_N^v\right|_0
    =\sum_{B\subseteq\{1,\ldots,j\}}\rho^G_{\{1,\ldots,j\}\setminus B,B}
\]
on the domain with the additional boundaries. It is absolutely
continuous with respect to $\eta_N^0$.

The norm of $\eta^v-\eta_N^v$ is bounded by the probability that the
factor exits its interval before or at $t_*$. This bound is independent
of $v$ and tends to zero by continuity of $Y$ or by the exit estimates
in Semi-general Lemma~\ref{fin397:inverse}. Indeed the equations agree
up to exit, and the additional restriction only removes paths, so
$\eta_N^0\le\eta^0$. An interior cylinder as in Semi-general
Lemma~\ref{fin397:local} exists by strict initial separation and
continuity of the walls. The lemma gives convergence of the signed
derivatives in total variation. Equivalently their densities with
respect to $\eta^0$ converge in $L^1(\eta^0)$. This identifies the
$K^{\mathrm{spot}}_j$ even without uniform ellipticity on the full factor space.

Given $Z_{t_*}$ on survival, the expected payoff with survival over the
remaining interval is a bounded Borel function of that state independent
of $p$. Integrating it against the derivative measures proves
\eqref{fin397:spotweights} and its higher-order versions. In shifted
SABR the two coefficients are
$\chi'(p)=1/(p g(\log p))$ and
$\chi''(p)=-(g+g')(\log p)/(p^2 g(\log p)^2)$.
\end{proof}

\begin{proof}[Proof of Proposition~\ref{fin397:rate}]
In Heston let $B=\rho W^1+s_\rho W^2$ and
$B^\perp=s_\rho W^1-\rho W^2$. These are independent Brownian motions.
The variance is determined by $B$, by local Lipschitz continuity on
$(0,\infty)$ and the nonexit argument in Semi-general
Lemma~\ref{fin397:inverse}. Conditional on $B$, the integral
$M=s_\rho^{-1}\int_0^T V_t^{-1/2}\,dB_t^\perp$ is centered Gaussian
with variance $Q$. Write $h=a-b$. Tilting by $\exp(hM-h^2Q/2)$
preserves the law of $B$ and adds the conditional drift
$h/(s_\rho\sqrt{V_t})$ to $B^\perp$. Indeed, completing the square
in the conditional joint Gaussian law of $M$ and finitely many
values of $B^\perp$ shifts each value by $h$ times its covariance
with $M$ and leaves the covariance matrix unchanged.
Since $W^1=\rho B+s_\rho B^\perp$, the log price acquires drift
$h$ and the variance is unchanged. This gives the displaced law of
the entire path, including the survival event. In BS the same
calculation shifts $W^1$ by $ht/s$ at time $t$.
In both cases, for sufficiently small $c>0$,
\[
 \E e^{c(|M|+Q)}\le 2\E e^{(c+c^2/2)Q}<\infty .
\]
For $|h|<c/2$ this bound absorbs every fixed polynomial in $M,Q$
multiplying the density. Differentiating under the expectation and
including the discount gives \eqref{fin397:rates}.
In shifted SABR $r$ enters only the discount.
\end{proof}

\paragraph{Refining a grid of payoff observations.}
Averages of $X$ and $e^X$ can be replaced by Riemann sums and extrema
by grid extrema on nested partitions of vanishing mesh. On surviving
paths these converge by continuity. A digital test at a threshold
passes to the limit if the limiting statistic has no atom there under
the surviving law. For Proposition~\ref{fin397:rate} and for
Proposition~\ref{fin397:spot} with the same $t_*>0$, the displayed
integrable weights are independent of the grid. Dominated convergence
therefore applies to the weighted payoffs as well. For a weight depending
on the grid, first check the hypotheses of Corollary~\ref{path397:ui}
for the consistent derivative measures. When interchanging a limit and
a derivative by integration in a parameter, the convergence of the
derivatives must also hold in a form permitting that integration, for
example locally uniformly at each order. A volatility change alters
quadratic variation, so a finite-grid Vega alone gives no such
conclusion for arbitrary Borel functions of the entire path.

\paragraph{Numerical evaluation and centering.}
For the two payoffs in Section~\ref{fin397:sec} use the first 16 terms
of $H$ and 128 Gauss--Legendre nodes on the terminal interval, splitting
at the threshold for the digital and using the same rule on each part.
The derivatives in \eqref{fin397:one} and \eqref{fin397:two} give
the weights in \eqref{fin397:basic} and \eqref{fin397:logvol}.
The slope $\mu_*$ in the data of Section~\ref{subsec:numeric308}
is held fixed throughout. An alternative evaluation replaces $H$ by
\[
 \sum_{l\in\mathbb Z}\{p_\tau(b-a+2l)-p_\tau(b+a+2l)\},
 \qquad p_t(z)=(2\pi t)^{-1/2}e^{-z^2/(2t)} .
\]
The odd, two-periodic extension of the Gaussian kernel has precisely
the sine coefficients used above. Use $|l|\le6$, 160 nodes per integration
interval and Cauchy's differentiation formula for the resulting price,
with 32 equally spaced points on a circle of radius $1$ for $S_0$ and
$0.02$ for $s,r$. The finite expression is analytic on these disks
using the branches positive at the real base point.

To display the survival term in \eqref{dir397:center}, let $Q_0$
be the terminal law conditional on survival. Set $K_1=K[\mathbf1]$,
$K_{11}=K[\mathbf1,\mathbf1]$, $m_i=Q_0(K_i)$ for $i=1,11$ and
$C_1=K_1-m_1$, $C_{11}=K_{11}-m_{11}-2m_1C_1$. Substitution gives
\[
 \mathrm{Gamma}=\frac{e^{-rT}p_\lambda}{S_0^2}
 \{Q_0(fC_{11})+(2m_1-1)Q_0(fC_1)+(m_{11}-m_1)Q_0(f)\}.
\]
For the smooth payoff the three contributions, in order, are
\[
 -0.00065110521949,\qquad 0.00025159327463,\qquad -0.00838576456246 .
\]
The last term, from the varying survival mass, has the largest absolute value.

\subsection{Smooth path payoffs under a change of scale}\label{fin397:scaleproof}

\begin{proof}[Proof of Proposition~\ref{fin397:extension}]
Proposition~\ref{fin397:bs} supplies the finite-dimensional derivatives
in Setting~\ref{path397:grid}. At fixed $x,\mu$ the flow of $h_*$
maps $Y_v(t)$ to $x+\mu t+se^d W_t^1$ for a log-volatility increment
$d$. Translating next by a constant and then by a multiple of $t$
gives the independent increments in $x,\mu$. Thus the ordered
derivatives in Theorem~\ref{dir397:main} give the stated weight,
since the resulting law is smooth in all three coordinates. In
\eqref{fin397:logvol} the drift varies with $s$ at fixed $r,q_0$
and the scaling is about $x_0$, which explains the extra drift terms.

We verify condition \textup{(ii)} of
Proposition~\ref{path397:series} locally. We use a separate partition of
time for this verification. Its size will be independent of the number
of observations in the payoff.

\paragraph{Translations near the two walls.}
Write $W=W^1$. In Brownian coordinates the lower and upper walls are
\[
 d_v^-(t)=\frac{\ell(t)-x-\mu t}{s},\qquad
 d_v^+(t)=\frac{u(t)-x-\mu t}{s}.
\]
Work near a fixed parameter, denoted by $0$ after recentering.
Let $K$ be a small closed parameter rectangle around it. Choose
$\epsilon>0$ such that throughout $[0,T]$ the two reference walls
are at least $20\epsilon$ apart and their distances from zero at
time zero exceed $10\epsilon$. Shrink $K$ so that
$\supnorm{d_v^\pm-d_0^\pm}{[0,T]}\le\epsilon$.
Write $I_v(w)$ for survival of $w$ between $d_v^-$ and $d_v^+$.
Put $t_i=iT/m$, $m=2^l$. For $l\ge l_0$ both reference walls
oscillate by at most $\epsilon$ on each cell.

Let $c(t)=(d_0^-(t)+d_0^+(t))/2$. Choose a smooth nondecreasing
function $\varphi$ between zero and one, zero to the left of
$-\epsilon$ and one to the right of $\epsilon$. Set
$\varphi_+=\varphi$, $\varphi_-=1-\varphi$. For
$\omega\in\{-,+\}^m$ put
\[
 P_\omega(w)=\prod_{i=1}^m\varphi_{\omega_i}(w(t_i)-c(t_i)),\qquad
 h_\omega(v,t)=\sum_{\tau\in\{-,+\}}\lambda_\omega^\tau(t)(d_v^\tau(t)-d_0^\tau(t)),
\]
where $\lambda_\omega^\pm$ are linear on the cells, vanish at zero
and take values $\mathbf1_{\{+\}}(\omega_i)$ and $\mathbf1_{\{-\}}(\omega_i)$, respectively, at $t_i$, $i\ge1$.
Thus $\sum_{\omega\in\{-,+\}^m} P_\omega=1$. Each $h_\omega$ starts at zero.
It and every fixed parameter derivative have supremum norm at most
$C_K$ and Lipschitz constant at most $C_Km$, by the
Lipschitz property of the walls. Also $\supnorm{h_\omega}{[0,T]}\le\epsilon$.

Suppose $w(0)=0$, $w$ oscillates by at most $\epsilon$ on every cell
and $P_\omega(w)>0$. Then
\begin{equation}\label{fin397:align}
 I_v(w)=I_0(w-h_\omega(v)).
\end{equation}
Indeed on the first cell neither test can fail. If the tests at a
later time differ at one wall, $w$ is within $2\epsilon$ of that
reference wall there. Both endpoint values of this cell are then
within $4\epsilon$ of the same wall at their times. Both labels
must select it, so that $h_\omega$ equals its exact displacement
on the cell. This makes the tests at that wall identical.

\paragraph{A smooth partition by oscillation.}
For increments on the dyadic grid of level $j$ write
$\Delta_{ji}w=w(iT2^{-j})-w((i-1)T2^{-j})$ and set
\[
 R(w)=\sum_{j\ge0}2^{2j}\sum_{i=1}^{2^j}|\Delta_{ji}w|^8 .
\]
For every $p\ge1$, $\|R(W)\|_{L^p}\le C_p\sum_{j\ge0}2^{-j}<\infty$
by the Gaussian increment moments. The eighth root is an $\ell^8$
norm of weighted increments, finite also for Lipschitz functions.
By successive dyadic approximation, oscillation on any level-$l$
cell is at most $C2^{-l/4}R(w)^{1/8}$, since every level-$j$
increment is bounded by $2^{-j/4}R(w)^{1/8}$.
Choose a smooth nonincreasing $\psi$ equal to one on $[0,1]$ and
zero on $[2,\infty]$. With $a>0$ sufficiently small define
\[
 B_l(w)=\psi(R(w)/(a2^{2l})),\qquad
 D_l(w)=B_l(w)-B_{l-1}(w)\quad(l\ge l_0),\qquad B_{l_0-1}=0 .
\]
Set $D_l=0$ when $R=\infty$. The increment norm shows that $R(W+h_\omega(v))$ is finite simultaneously for all shifts if $R(W)<\infty$. These nonnegative differences sum to one when $R(w)<\infty$.
On their supports the oscillation condition of \eqref{fin397:align}
holds. For $l>l_0$ they and all their derivatives vanish unless
$R(w)\ge a m^2/4$.

For fixed $l,\omega$ abbreviate $h=h_\omega(v)$ and write
\[
 Z_\omega(v)=
 \exp\left\{-\int_0^T\dot h(t)\,dW_t-\tfrac12\int_0^T|\dot h(t)|^2dt\right\},
 \qquad U_\omega(v,t)=x+\mu t+s(W_t+h(t)).
\]
Under $Z_\omega(v)dP$, $W+h$ is Brownian motion. The deterministic
change of drift and \eqref{fin397:align} give
\begin{equation}\label{fin397:decomp}
 J_F(v)=\sum_{l\ge l_0}\sum_{\omega\in\{-,+\}^{2^l}}
       \E_P[\mathsf w_{l,\omega}(v)F(U_\omega(v))],\qquad
 \mathsf w_{l,\omega}(v)=I_0(W)Z_\omega(v)(D_l P_\omega)(W+h).
\end{equation}
This identity holds for every bounded Borel $F$ by summing the
partition of unity before the shifts.

\paragraph{Summability of the derivatives.}
We give details because the number of labels is exponential in $m$.
For any fixed integer $b\ge0$ and $l>l_0$ we claim
\begin{equation}\label{fin397:sumest}
 \sum_{\omega\in\{-,+\}^{2^l}} \E_P\left[(1+\supnorm W{[0,T]})^k
           |\partial_v^\beta \mathsf w_{l,\omega}(v)|\right]
 \le C_{b,N,K}m^{-N}\qquad (|\beta|\le b,\ N\ge1,\ v\in K).
\end{equation}
For $l=l_0$ the left side is bounded. For a fixed $v$, leave
$Z_\omega(v)$ as a factor after differentiating and return in each
expectation to the same Brownian variable $w=W+h$. The following bounds
then apply.
\begin{enumerate}[label=\textup{(\roman*)}]
\item The derivatives of $D_l(W+h)$ are bounded by a polynomial in
$m$ and $1+R(w)$, times $\mathbf1_{[a m^2/4,\infty)}(R(w))$ for $l>l_0$.
Indeed $R$ is an eighth-degree polynomial on the weighted increment
space. H\"older's inequality bounds each differentiated product by
the product of the eight increment norms. For each derivative of $h$
that norm is at most $C_{b,K}m$ by its Lipschitz bound.
\item In differentiating $P_\omega(W+h)$, fix the set of at most $b$
nodes receiving derivatives. At these nodes each differentiated factor
is bounded by a constant. At the other nodes the factors at $w$ are
unchanged. Summing their products over all labels gives at most $2^b$,
since the two functions at each untouched node sum to one. The choices
of differentiated nodes and derivative allocations cost at most
$C_b(1+m)^b$. These estimates hold although $h$ depends on $\omega$.
\item The ratios $\partial_v^\beta Z_\omega/Z_\omega$ for $|\beta|\le b$
are polynomials in inner products of time derivatives of the shifts
and in Gaussian integrals
$\int_0^T\partial_v^\gamma\dot h_\omega(v,t)\,dw_t$,
$|\gamma|\le b$. The deterministic inner products are $O_{b,K}(m^2)$.
For fixed $v$ the maximum in absolute value over $\omega,\gamma$ of
the Gaussian integrals has $L^p$ norm at most $C_{b,p,K}m^{3/2}$.
Indeed its tail at $z>0$ is bounded by
$\min(1,C_b 2^m\exp(-z^2/(C_{b,K}m^2)))$ by the union bound.
\end{enumerate}
Use the maximum from \textup{(iii)} in the sum in \textup{(ii)}.
Since $\supnorm W{[0,T]}\le\supnorm w{[0,T]}+\epsilon$ after substitution,
all remaining factors have moments bounded by polynomials in $m$.
Cauchy--Schwarz and arbitrarily high moments of $R(w)$ on the event
in \textup{(i)} give \eqref{fin397:sumest}.

All random functions of $v$ in these coefficients admit smooth versions.
In particular the deterministic shifts are linear combinations of
finitely many fixed Lipschitz functions with smooth scalar coefficients,
so their stochastic integrals can be chosen simultaneously.
For a smooth scalar function on $K$ its supremum is bounded by the
sum over faces through the lower corner of the integrals of the
absolute mixed derivatives, once in each free coordinate, including
the value at the corner. This is the iterated fundamental theorem of
calculus. Apply it to $\partial_v^\beta \mathsf w_{l,\omega}$ for $|\beta|\le k$
and use \eqref{fin397:sumest} with $b=k+3$. We obtain
\[
 \sum_{l\ge l_0}\sum_{\omega\in\{-,+\}^{2^l}}\E_P\left[(1+\supnorm W{[0,T]})^k
       \sup_{v\in K}|\partial_v^\beta \mathsf w_{l,\omega}(v)|\right]<\infty .
\]
Every positive parameter derivative through order $k$ of $U_\omega$
has supremum norm bounded by $C_K(1+\supnorm W{[0,T]})$. Thus
differentiating \eqref{fin397:decomp} with $F=f\circ\pi_n$ gives precisely
condition \textup{(ii)} of Proposition~\ref{path397:series}, with
the path arguments given by those derivatives of $U_\omega$.
Its conclusion \eqref{path397:sum} proves \eqref{fin397:centerpath}
on a neighborhood of each base point.

\paragraph{Failure of a common weight.}
Hold $x=x_0$ and $\mu=\mu_{\rm ref}$ fixed and write $z=v_3$.
First,
\[
 P(I_{(0,0,z)}(W)\ne I_0(W))=O(|z|).
\]
Indeed one of the two minimum gaps from the reference walls must be
within $C|z|$ of zero. For the lower wall, on $[a,2a]$ with
$a=T2^{-j}$, $j\ge1$, the minimum is $W_a+M_a$ where
$M_a=\min_{a\le t\le2a}(W_t-W_a-d_0^-(t))$ is independent of $W_a$.
For small $a$ there is a fixed $\delta>0$ with
$P(M_a<2\delta)\le C e^{-c/a}$ by initial separation and reflection.
On $M_a\ge2\delta$ the density of $W_a$ in the relevant interval
is at most $Ca^{-1/2}e^{-c/a}$ for small $|z|$. On the exceptional
event use the bound $Ca^{-1/2}$ and independence. The probabilities
are therefore summable with sum $O(|z|)$, using the ordinary Gaussian
bound for the finitely many larger $a$. The upper wall follows by
reflection.

Let $m=2^n$, $\Delta=T/m$, $w_0=x_0$, $w_i=w(i\Delta)$ for $i\ge1$,
and put
\[
 Z_i(w)=\frac{w_i-w_{i-1}-\mu_{\rm ref}\Delta}{s_0\sqrt\Delta},\quad
 S_m(w)=m^{-1/2}\sum_{i=1}^m(\cos Z_i(w)-e^{-1/2}),\quad
 F_m(w)=\sin(\tau S_m(w)).
\]
These smooth cylindrical functions have supremum norm at most one.
With $X=Y_0$ the $Z_i(X)$ are independent standard normals.
The derivative of $J_{F_m}$ in $z$ at zero differs by a bounded
amount, uniformly in $m$, from the derivative with the indicator fixed,
by the preceding probability estimate. The latter derivative equals
\[
 -\tau\sqrt m\,\E_P\left[I_0(W)\cos(\tau S_m(X))
                  \frac1m\sum_{i=1}^m Z_i(X)\sin Z_i(X)\right].
\]
The average converges in $L^2$ to $e^{-1/2}$ by Gaussian integration
by parts. Since $\E_P S_m(X)^2\le1$, the lower limit of the expectation
is at least $e^{-1/2}(\E_P I_0(W)-\tau^2/2)$. Survival has positive
probability, since a Lipschitz path from zero between the two walls
has a uniform neighborhood of surviving paths of positive Wiener
measure. Such a path is obtained by keeping the initial relative
position between the walls fixed. Choose $\tau>0$ small enough.
The derivatives are unbounded as $m\to\infty$, whereas a common
integrable weight would bound them by its $L^1$ norm.
For the physical volatility one has
$\partial_s=s^{-1}\partial_{v_3}-s\partial_\mu$. The drift derivative
has an integrable weight by Proposition~\ref{fin397:rate} with the
discount held fixed, so the same contradiction applies to Vega.
\end{proof}

\appendix

\section{General lemmas}\label{app:general}
For a finite signed measure $\nu$ on a measurable space $H$ and a random vector $Y$ under $P$, the norm conventions are
\[
 \|\nu\|_{\rm TV}=\sup_{|f|\le1}\left|\int_H f(x)\,\nu(dx)\right|,\qquad \|Y\|_{L^p(P)}=\left(\int_\Omega |Y(\omega)|^p P(d\omega)\right)^{1/p}\quad(1\le p<\infty).
\]
The supremum is over measurable real functions.

In this appendix, we record the general lemmas of measure theory and real analysis used in the
text, in a form independent of the setting of the text.
\begin{glem}[A directional integration by parts bound and densities near a level]\label{glem:strip293}
Let $\mu$ be a finite positive Borel measure on $\mathbb R^d$ and $N:\mathbb R^d\to\mathbb R^d$ a bounded uniformly continuous vector field. Assume that for some $C<\infty$,
\begin{equation}\label{eq:dir293}
 \left|\int_{\mathbb R^d}\nabla f(y)\cdot N(y)\,\mu(dy)\right|
 \le C\sup_{y\in\mathbb R^d}|f(y)|\qquad(f\in C_b^1(\mathbb R^d;\mathbb R)).
\end{equation}
Let $g:\mathbb R^d\to\mathbb R$ be Lipschitz and $J\subset\mathbb R$ an open interval. Suppose for some $c>0$ that
\[
 N(y)\cdot\nabla g(y)\ge c
 \quad\text{for Lebesgue-a.e. }y\in g^{-1}(J).
\]
Then the restriction of the image measure to $J$ has a density and, for every Borel set $B\subset J$,
\[
 \mu\{y:g(y)\in B\}\le \frac{C}{2c}|B|,
 \qquad |B|=\text{Lebesgue measure of }B .
\]
In particular, $\mu\{|g-s|\le r\}\le Cr/c$ whenever $[s-r,s+r]\subset J$.
\end{glem}
\begin{proof}
Extend $0\le h\in C_c^\infty(J)$ by zero and set
\[
 F(y)=\int_{-\infty}^{g(y)}h(v)\,dv-\tfrac12\int_{\mathbb R}h(v)\,dv,
 \qquad \|F\|_\infty\le\tfrac12\int_{\mathbb R}h(v)\,dv .
\]
The Lipschitz function $F$ has weak gradient $h(g)\nabla g$. This is a Lebesgue almost everywhere statement and need not hold $\mu$-almost everywhere. Convolve with a nonnegative smooth approximate identity $\kappa_\epsilon$ of radius $\epsilon$. Write $\omega_N(\epsilon)=\sup_{|y-z|\le\epsilon}|N(y)-N(z)|$ and let $L_g$ be a Lipschitz constant for $g$. For every $y$,
\[
 N(y)\cdot\nabla(\kappa_\epsilon*F)(y)
 \ge c\,(\kappa_\epsilon*(h\circ g))(y)
 -\omega_N(\epsilon)L_g\|h\|_\infty .
\]
Indeed, the error comes from replacing $N(y)$ by $N(z)$ in the convolution integral. Apply \eqref{eq:dir293} to $\kappa_\epsilon*F$ and let $\epsilon\downarrow0$. Uniform convergence gives $c\int_{\mathbb R^d} h(g)\,d\mu\le(C/2)\int_{\mathbb R} h(v)\,dv$. Regularity of the measures gives the assertion.
\end{proof}

\paragraph{A coordinate criterion and two examples.}
If $|\int_{\mathbb R^d}\partial_j f\,d\mu|\le C_j\|f\|_\infty$ for each coordinate and every $f\in C_b^1$, then for a bounded Lipschitz field $N$ one may take in \eqref{eq:dir293}
\[
 C=\sum_{j=1}^d\{C_j\|N_j\|_\infty+\mu(\mathbb R^d)\operatorname{Lip}(N_j)\},
 \qquad \operatorname{Lip}(N_j)=\sup_{y\ne z}\frac{|N_j(y)-N_j(z)|}{|y-z|}.
\]
Apply the coordinate estimate to the product of $f$ and $\kappa_\epsilon*N_j$, use the product rule and bound the derivative of the smoothed component by $\operatorname{Lip}(N_j)$ before passing to the limit.

For $g(y)=\min_{1\le j\le d}y_j$ take $N=(1,\ldots,1)$, $J=\mathbb R$ and $c=1$. For $g(y)=1-\max_{1\le j\le d}|y_j|$ take $N_j(y)=-\max(-1,\min(1,y_j))$. Then $c=1/2$ works on $J=(-1/2,1/2)$ since at a unique nonzero maximizer the scalar product is $\min(1,\max_{1\le j\le d}|y_j|)$. Neither example requires derivatives at ties. These one-time estimates give no control of paths after first entry near a corner.

\begin{glem}[Agreement of localized derivatives and tail probabilities]\label{glem:tail296}
Let differentiable real functions $f_j$ on an open interval converge pointwise to $f$, with $f_j'(\lambda)=\mathbb{E} Y_j(\lambda)$ for real variables on a common probability space. Uniformly on each compact subinterval suppose
\[
 \|Y_j\|_q\le K_j,\qquad P(Y_{j+1}\ne Y_j)\le e_j,\qquad
 \sum_{j\ge1}(K_j+K_{j+1})e_j^{1/p-1/q}<\infty
 \quad(1\le p<q<\infty).
\]
Then $Y_j\to Y$ locally uniformly in $L^p$, and $f'=\mathbb{E} Y$ at every point. The $L^p$ error is bounded by the tail starting at term $j$.
\end{glem}
\begin{proof}
H\"older's inequality on the disagreement event bounds $\|Y_{j+1}-Y_j\|_p$ by term $j$. This estimate also holds for Banach-valued variables by taking norms. In the real case apply the mean value theorem to $f_k-f_j$ and let $k\to\infty$. The absolute difference quotient of $f-f_j$ is bounded by the same tail. Take the difference quotient limit for $f_j$ at fixed $j$, then let $j\to\infty$. No continuity of derivatives is needed.
\end{proof}

On a measure space $(S,\mathcal S,\nu)$, the condition $\sup_{n\ge1}\int_{S} |Y_n|\,d\nu<\infty$ alone does not make the tails of large values
vanish uniformly. For example, $Y_n=n\mathbf1_{(0,1/n)}$ on $(0,1)$ tends to zero pointwise,
but its integral is always $1$. Uniform integrability below excludes this concentration.
\par

\begin{defn}[Uniform integrability and tails of signed measures]\label{pIIn:2h}
For a finite positive measure $\nu$ and measurable functions $Y_n,Y$, we use the following two
conditions:
\[
 \begin{aligned}
 (Y_n)_n\text{ is uniformly integrable}
 &\iff\lim_{b\to\infty}\sup_{n\ge1}\int_{\{|Y_n|>b\}} |Y_n(w)|\,\nu(dw)=0,\\
 Y_n\to Y\text{ in }\nu\text{-measure}
 &\iff\forall\delta>0,\quad \lim_{n\to\infty}\nu(\{|Y_n-Y|>\delta\})=0 .
 \end{aligned}
\]
For signed measures, the total variation is used as $\nu$.
In what follows, $\{|Y_n|>b\}$ denotes a cutoff by the values of the function, and
$E\setminus C_l$ a cutoff by the domain of integration.
\end{defn}
\begin{glem}[Local approximation on finite measures and cutoff tails measured in total variation]\label{lem:J-cutoff}\label{j206:cutoff}
Use Definition~\ref{pIIn:2h} for uniform integrability.
Let $(E,\mathcal E,\nu)$ be a finite positive measure space and $1\le p<\infty$.
Let $C_l$ be increasing measurable sets with $\nu(E\setminus\bigcup_l C_l)=0$.
If $\mathcal E/\mathcal B(\mathbb R)$-measurable $w\mapsto f_n(w),f(w)$ satisfy
$f_n\in L^p(\nu)$ and
$\int_{C_l}|f_n-f|^p\,d\nu\to0$ for each $l$, then the following three conditions are equivalent:
\[
\begin{aligned}
 &f\in L^p(\nu),\qquad \|f_n-f\|_{L^p(\nu)}\longrightarrow0,\\
 &\lim_{l\to\infty}\sup_{n\ge1}\int_{E\setminus C_l}|f_n|^p\,d\nu=0,\\
 &\eta_p(R):=\sup_{n\ge1}\int_{\{|f_n|>R\}}|f_n|^p\,d\nu
          \longrightarrow0\qquad(R\to\infty).
\end{aligned}
\]
In particular, with $\delta_l=\nu(E\setminus C_l)$, under the third condition,
\begin{equation}\label{j206:cutoff-bound}
 \limsup_{n\to\infty}\|f_n-f\|_{L^p(\nu)}^p
 \le 2^p\{\eta_p(R)+R^p\delta_l\}\qquad(l\ge1, R>0).
\end{equation}
If $M_q=\sup_{n\ge1}\|f_n\|_{L^q(\nu)}<\infty$ for some $q>p$, then the integral on the left of the
second condition is at most $M_q^p\delta_l^{1-p/q}$. Finitely many different measure spaces
can be treated simultaneously by taking their disjoint union.
For finite signed measures, their total variation is used as $\nu$ from the beginning.
\end{glem}
\begin{proof}
We split the error integral into the parts on $C_l$ and on its complement, and apply
$|f_n-f|^p\le2^{p-1}(|f_n|^p+|f|^p)$ to the latter. The order of limits is to choose first $l$
making the tail small, and then, with this $l$ fixed, to take $n$ large.
\par

Choosing a diagonal subsequence from the local convergence, $f_n\to f$ holds $\nu$-almost
everywhere along that subsequence. Under the second condition, local $L^p$ boundedness and an
upper bound of one cutoff tail give $\sup_{n\ge1}\|f_n\|_p<\infty$, and Fatou's lemma gives
$f\in L^p$. Using the same lemma outside the cutoff and combining
$|f_n-f|^p\le2^{p-1}(|f_n|^p+|f|^p)$ with local convergence, we obtain the first condition.
The third condition gives
$\int_{E\setminus C_l}|f_n|^p\,d\nu\le\eta_p(R)+R^p\delta_l$.
Letting first $l\to\infty$ and then $R\to\infty$, we obtain the second condition, and the same
Fatou estimate also gives the displayed quantitative estimate.
Conversely, from the first condition, $|f_n|^p\to|f|^p$ in $L^1$ by
$\big||a|^p-|b|^p\big|\le p|a-b|(|a|+|b|)^{p-1}$ and H\"older's inequality for $p>1$, and by
the triangle inequality for $p=1$. By the absolute continuity of the integrals of the
integrable limit and of finitely many initial terms, this sequence is uniformly integrable.
The last estimate by higher moments is H\"older's inequality.
\end{proof}

Two functions that are equal with probability $1$ may give different integrals if another
measure puts mass on the exceptional set. To use the same integral both in the interior and on
the contacts, we remove the exceptional set only once, with respect to the sum of finitely
many measures.
\par

\begin{defn}[Path versions, domination of marginals and orientation of stochastic integrals]\label{pIIn:2b}
Domination of the left and right marginal measures $\Pi_\pm$ means that
$\Pi_\pm(B)\le C_\pm P_\pm(B)$ for all measurable sets $B$, respectively.
Let $\nu_1,\ldots,\nu_s$ be finitely many interior and contact measures on the whole path
space $E$, and let $J_n:E\to\mathbb R$ be approximations of the same line integral.
The limits $J^{(j)}$ under the respective measures have a common Borel version
$J:E\to\mathbb R$ if $J$ is Borel measurable and
\[
 |\nu_j|(\{w:J(w)\ne J^{(j)}(w)\})=0\qquad(1\le j\le s).
\]
The errors are measured, for each $j$, by
$\|J_n-J\|_{L^q(|\nu_j|)}^q=\int_E |J_n(w)-J(w)|^q\,|\nu_j|(dw)$.
Reading the same edge in reversed time gives $x-y=-(y-x)$; the orientations are aligned in
physical time order before summation.
\end{defn}
\begin{glem}[Domination of marginals of contact pieces and common versions of line integrals]\label{lem:J-line}\label{j205:line}
Use Definition~\ref{pIIn:2b} for marginal domination and the orientation of the two pieces.
Let $\Pi$ be a finite positive measure on contact times $r\in[0,T]$ and left and right
continuous path pieces, where the left and right pieces have the same contact point.
Write $S$ for this space of triples and $S_+$ for the space of right pieces with their starting times.
If necessary, $\Pi$ is taken to be the finite measure multiplied by the absolute value of a
direction function. Assume that the left and right marginals $\Pi_\pm$ satisfy
$\Pi_\pm\le C_\pm P_\pm$ for finite positive measures $P_\pm$.
When the right piece is treated in reversed time, the sum with the orientation restored is
taken. Assume that the widths of deterministic partitions $\mathcal P_n$ tend to zero and that
the left and right line integral approximations $J_n^\pm$, with the cut ends added, converge
in $L^q$ under $P_\pm$, respectively ($1\le q<\infty$). If the error $e_n$ caused by splitting the
edge straddling the contact satisfies $\|e_n\|_{L^q(\Pi)}\to0$, then the original
approximations $J_n$ on whole paths converge in $L^q(\Pi)$ to $J^-+J^+$.
If the same Borel approximations converge on finitely many such measures transferred to the
whole path space by the gluing maps (including the interior law), a common Borel version can
be taken. For finite products, if each factor converges in $L^{mq}$, the product of $m$
factors converges in $L^q$.
\par Writing $\Pi$ for the joint measure of $r$ and the left and right paths $u,v$, the
measure of the time alone is $B\mapsto\int_{S}\mathbf1_B(r)\,\Pi(dr,du,dv)$; the same formula is
read even if the total mass is not $1$.
\par The connecting values satisfy $w_-(r)=w_+(r)$. Taking the common error
$e_n=J_n-J_n^--J_n^+$, the assumption is $\int_{S} |e_n(r,w_-,w_+)|^q\,\Pi(d r,dw_-,dw_+)\to0$.

The marginal hypothesis and the resulting convergence, respectively, mean
\[
 \Pi_\pm(B)\le C_\pm P_\pm(B)\quad(B\ \text{measurable}),\qquad
 \int_{S}|J_n-J^--J^+|^q\,d\Pi\longrightarrow0 .
\]
\end{glem}
\begin{proof}
Using the domination of the marginals for $g=|J_n^+-J^+|^q$, we obtain
$\int_{S_+} g\,d\Pi_+\le C_+\int_{S_+} g\,dP_+$. This holds first for indicator functions and passes to
general $g$ by approximation with nonnegative simple functions.
After treating the left pieces similarly, the left and right errors are added.
\par

The domination of the marginals gives
$\|J_n^\pm-J^\pm\|_{L^q(\Pi)}\le C_\pm^{1/q}\|J_n^\pm-J^\pm\|_{L^q(P_\pm)}$, and the errors
are added by the triangle inequality. Choosing a subsequence with respect to the sum of
finitely many measures, the pointwise limit of the same Borel sums (zero where it does not
exist) is a common version. For differences of products, we replace one factor at a time and
use H\"older's inequality. Signed measures are treated by their total variation.
\end{proof}

For example, in one spatial dimension with $y=\phi(t,x)$, $a(t,y)\,dy$ becomes
$a(t,\phi(t,x))(\partial_t\phi\,dt+\partial_x\phi\,dx)$ in the original coordinates.
The operation replacing these two components simultaneously is the pullback of one-forms.
\par

\begin{defn}[Pullbacks of space-time one-forms and multi-indices]\label{def:J-pullback}\label{pIIn:2c}
Let $\gamma=(\gamma_1,\ldots,\gamma_k)\in\mathbb N_0^k$, $|\gamma|=\sum_{i=1}^k\gamma_i$ and
$\partial_\epsilon^\gamma=\prod_{i=1}^k\partial_{\epsilon_i}^{\gamma_i}$, where
$\mathbb N_0=\{0,1,\ldots\}$. A map preserves time if
$\Psi_\epsilon(t,x)=(t,\phi^\epsilon_t(x))$. For space-time tangent vectors $(u,v)$,
$\omega(t,x)[u,v]=r(t,x)u+\alpha(t,x)\cdot v$ and
$(\Psi_\epsilon^*\omega)(t,x)[u,v]=\omega(\Psi_\epsilon(t,x))[D\Psi_\epsilon(t,x)(u,v)]$.
If $B$ is the generating field of the spatial component of a one-parameter flow
$\Psi_\epsilon$, then
$\mathcal L_B\omega=\left.\partial_\epsilon\Psi_\epsilon^*\omega\right|_{\epsilon=0}$.
\end{defn}
\begin{glem}[Symmetric edge sums of space-time one-forms and pullback derivatives of finite order]\label{lem:J-edge}\label{j207:edge}
Let $z=(t,x)\in[0,T]\times\mathbb R^d$, and let
$\omega(z)=(r(t,x),\alpha(t,x))\in\mathbb R^{d+1}$ be the coefficients of a one-form.
On a neighborhood containing the segment joining $z_0,z_1$, let smooth time-preserving maps
$\Psi_\epsilon$ ($\epsilon\in\mathbb R^k$ in a neighborhood of zero) and $\omega$ be given,
with $\Psi_0$ the identity. Let $|\cdot|$ be the Euclidean norm and $D_z=D_{(t,x)}$ the
derivative in the space-time variables, and assume that the required $\epsilon$-derivatives
and space-time derivatives of $\Psi_\epsilon$, $D_z\Psi_\epsilon$ and
$\omega\circ\Psi_\epsilon$ are uniformly bounded in the following range: up to second order in
space-time for $D_z\Psi_\epsilon$, and up to first order in space-time for
$\omega\circ\Psi_\epsilon$, both up to total order $k$ in $\epsilon$.
\par Writing space-time points as $(t,x)$, we have $\Psi_\epsilon(t,x)=(t,\psi_\epsilon(t,x))$
and $\psi_0(t,x)=x$; under this map, the time takes the same value even when the spatial point
moves. Let
\[
 T_\omega(z_0,z_1)=\tfrac12(\omega(z_0)+\omega(z_1))\cdot(z_1-z_0),\qquad
 \Psi_\epsilon^*\omega(z)=D_z\Psi_\epsilon(z)^\top\omega(\Psi_\epsilon(z)).
\]
Then, for any multi-index $\gamma$ ($|\gamma|\le k$),
\[
 \left|\partial_\epsilon^\gamma\{T_\omega(\Psi_\epsilon(z_0),\Psi_\epsilon(z_1))-
 T_{\Psi_\epsilon^*\omega}(z_0,z_1)\}\right|\le C|z_1-z_0|^3 ,
\]
where $C$ depends on the above bounds on derivatives and on $d,k$, and does not depend on the
edge or on $\epsilon$.
\end{glem}
\begin{proof}
For scalar endpoint values, denoting endpoint averages by bars, we have
$\overline{aM}-\bar a\,\bar M=(a_1-a_0)(M_1-M_0)/4$.
In the smooth range, each of the two differences gives one power of the edge length, and the
edge vector of the line integral gives another. This is why the error is cubic.
\par

Let $\Delta=z_1-z_0$, $a(z)=\omega(\Psi_\epsilon(z))$ and $M(z)=D_z\Psi_\epsilon(z)$, and let
an overline denote the endpoint average. The difference is exactly
\[
 \bar a\cdot(\Psi_\epsilon(z_1)-\Psi_\epsilon(z_0)-\bar M\Delta)
 -\tfrac14(a(z_1)-a(z_0))\cdot(M(z_1)-M(z_0))\Delta.
\]
The bracket in the first term is $\int_0^1 M(z_0+s\Delta)\Delta\,ds-\bar M\Delta$, which is at
most $C|\Delta|^3$ by the error of the trapezoidal rule (the difference from linear
interpolation). The second term is of the same order, since two first-order differences are
multiplied by $\Delta$. Even after each $\epsilon$-derivative is applied, the same estimate
can be used by the Leibniz rule.
\end{proof}

\begin{glem}[Mixtures with masses and successive replacement of normalized local kernels]\label{lem:J-replace}\label{j229:replace}
Let $(E,\mathcal E,\nu)$ be a $\sigma$-finite measure space, $p:E\to[0,\infty)$ a
finite-valued measurable function $x\mapsto p(x)$, and
$\mathcal Z_p=\int_E p(x)\nu(dx)\in(0,\infty)$. Let $(M,\mathcal M)$ be a measurable space and
$\kappa(x,dz)$ a finite signed kernel (with measurable total variation).
Here, for each $x$, $\kappa(x,\cdot)$ is a finite signed measure, and
$x\mapsto\kappa(x,B)$ and $x\mapsto|\kappa|(x,B)$ are measurable for each measurable set
$B\subset M$.
Define the normalized kernel by $\bar\kappa(x,dz)=\kappa(x,dz)/p(x)$ where $p(x)>0$, and by
$\bar\kappa(x,dz)=0$ where $p(x)=0$. Then, for any nonnegative measurable function
$f:E\times M\to[0,\infty]$,
\begin{equation}\label{j229:cancel}
 \int_E\frac{p(x)}{\mathcal Z_p}\int_M f(x,z)|\bar\kappa|(x,dz)\nu(dx)
 =\frac1{\mathcal Z_p}\int_{\{p>0\}}\int_M f(x,z)|\kappa|(x,dz)\nu(dx).
\end{equation}
If the right-hand side is finite, the equality with $|\bar\kappa|,|\kappa|$ replaced by
$\bar\kappa,\kappa$ also holds (for real-valued $f$, finiteness is checked with $|f|$).
For the absolute integral identity to hold for every nonnegative test, the restriction to $\{p>0\}$ can be
removed only when $\kappa(x,\cdot)=0$ holds $\nu$-a.e.\ on $\{p=0\}$.

Further, consider a chain of finitely many edges joining fixed endpoints, and let the mass of
each edge $e$ be a finite nonnegative measurable function $p_e$ (whose arguments are the times
and positions of the two ends of the edge, etc.). Assume that the unnormalized density of the
history at some stage is $\prod_e p_e$ multiplied by the product of the signed coefficients
already produced. Assume that the local signed kernel splitting one edge $e$ into two edges
$e_-,e_+$ is, where $p_e>0$, given with respect to a reference measure $\rho_e(dz)$ of the new
node $z$ by
\begin{equation}\label{j229:edge-replace}
 \frac{c_e(z)p_{e_-}(z)p_{e_+}(z)}{p_e}\,\rho_e(dz) .
\end{equation}
All quantities are measurable, $c_e$ is finite and real-valued, and the reference kernels are
nonnegative with well-defined iterated integrals. Let the density of the root be
$\mathcal Z_{\rm root}^{-1}\prod_e p_e$ ($\mathcal Z_{\rm root}>0$ fixed).
If the order of insertion and the edge split at each stage are specified, then, restricted to
histories in which the masses of the parent edges are positive, the signed history density
after any finite number of insertions is
\begin{equation}\label{j229:history}
 \mathcal Z_{\rm root}^{-1}\left(\prod_{\text{insertions }v}c_v\right)
              \left(\prod_{\text{final edges }e}p_e\right).
\end{equation}
The reference measure is the iterated product of the reference measure of the root and
$\rho_e$ at each stage. If $p_e=0$, that branch is defined to be zero, and the indicator of
positive mass of the whole history is also attached to the right-hand side.
For estimates of absolute integrals by total variation, $|c_v|$ is used.
When this absolute integral is finite, the total variation of the image measure forgetting the history is at most this absolute
integral, and equality need not hold when histories with different signs give the same path.
\par Writing $\Phi$ for the measurable map erasing the history and $\nu$ for the signed
measure of histories, the estimate for the image is $|\Phi_\#\nu|(B)\le|\nu|(\Phi^{-1}(B))$
for all $B$.
\end{glem}
\begin{proof}
Writing $p$ for the weight of the old edge and $\kappa$ for the unnormalized weight after
splitting, the contribution of one edge is $p(\kappa/p)=\kappa$.
This cancellation is used only on $\{p>0\}$. Testing the absolute integral with $\mathbf1_{\{0\}}(p)$ shows why the zero set must be excluded in general.
Multiplying first and then integrating, we avoid estimating the reciprocals of small $p$
separately.
\par

The first half follows from Tonelli's theorem, since $|\bar\kappa|(x,dz)=|\kappa|(x,dz)/p(x)$
where $p(x)>0$; in the signed case, the positive and negative parts are separated.
In the second half, one insertion cancels $p_e$ in the old density with the denominator and
replaces it by $c_e p_{e_-}p_{e_+}$; this operation is iterated by induction on the number of
insertions. Since the same computation holds for absolute densities, we first estimate by
nonnegative integrals and then take the signed integrals.
No uniform positive lower bound on the parent masses is used.
\end{proof}

The convolution $(K*f)(u)=\int_\mathbb R K(u-v)f(v)\,dv$ adds up the contributions of $v$
close to the observation time $u$. Extending $f$ by zero outside its interval, we can use
integral inequalities on the real line directly.
\par
The exponents used in Young's convolution inequality are $1+1/r=1/b+1/p$,
$1\le b,p,r\le\infty$. For example, if $b=1$ and $r=p$, then
$\|\int_{\mathbb R} K(s)f(\cdot-s)ds\|_p\le\int_{\mathbb R}|K(s)|\|f(\cdot-s)\|_pds=\|K\|_1\|f\|_p$.
When the singularity of the kernel becomes stronger, this choice of $b$ becomes a constraint.
\par

\begin{defn}[Time convolutions, weighted averages and dense subspaces]\label{pIIn:2g}
Let $1\le p,q<\infty$ and $\|f\|_{L^p(0,T)}^p=\int_0^T |f(v)|^p dv$.
A subspace $\mathcal D$ is dense in this space if, for all $f$, there exist $f_n\in\mathcal D$
with $\|f_n-f\|_{L^p(0,T)}\to0$. The norm of averages over contact times is
$\|I\|_{L^q(\nu)}^q=\int_0^T\int_{E_u} |I(u,w)|^q\nu_u(dw)du$, where $E_u$ is the observation
path space on which $\nu_u$ is defined. Since both the time variable $u$ and the path variable
$w$ conditioned on the same $u$ are integrated, this notation does not contain uniform bounds
for each $u$.
\end{defn}
\begin{glem}[Weighted averages over contact times and moment closure of linear observations]\label{lem:J-average}\label{j229:average}
Use Definition~\ref{pIIn:2g} for weighted averages.
Let $T>0$, $1\le p<\infty$, $1\le q<\infty$ and $1<a\le\infty$, and let $a'=a/(a-1)$ ($a'=1$
if $a=\infty$). Choose a finite $r\ge\max(p,qa')$, and set $1/b=1+1/r-1/p>0$.
Let $\rho\in L^a((0,T),dt)$ be nonnegative and $K\in L^b(\mathbb R,dt)$ nonnegative.
Extend $f\in L^p((0,T),dt)$ by zero outside the interval, and set
\[
 \mathcal A_f(u)=\int_0^T K(u-v)|f(v)|dv,\quad 0<u<T,
 \qquad \|f\|_p=\left(\int_0^T |f(v)|^p dv\right)^{1/p}.
\]
Here $\|K\|_b$ is the Lebesgue $L^b$-norm on $\mathbb R$.
\par The zero extension of a time function $f$ is $\widetilde f(t)=f(t)$ $(0<t<T)$ and
$\widetilde f(t)=0$ $(t\notin(0,T))$; the values at the endpoints do not affect Lebesgue
integrals in time.
\par If $1\le b<\infty$, then $\|K\|_b=(\int_{\mathbb R}|K(u)|^bdu)^{1/b}$; for the exponent
$\infty$, the norm is read as $\inf\{c\ge0:|K|\le c\text{ a.e.}\}$.
\begin{equation}\label{j229:avg}
 \int_0^T\rho(u)\big(\|f\|_p^q+\mathcal A_f(u)^q\big)du
 \le \left(\|\rho\|_{L^1(0,T)}+\|\rho\|_{L^a(0,T)}
 T^{1/a'-q/r}\|K\|_b^q\right)\|f\|_p^q.
\end{equation}
In particular, assume that there is a measurable kernel of finite positive measures
$\nu_u(dw)$ from $(0,T)$ to a measurable space $(E,\mathcal E)$ such that $\nu(du,dw)=du\,\nu_u(dw)$ is a finite measure.
If linear observations $I_f(u,w)$ (jointly measurable, with equalities $\nu$-a.e.) on a dense
linear subspace $\mathcal D$ of $L^p(0,T)$ satisfy
\begin{equation}\label{j229:avginput}
 \int_E |I_f(u,w)|^q\,\nu_u(dw)
 \le C_q\rho(u)(\|f\|_p^q+\mathcal A_f(u)^q)
 \quad\text{a.e. }u\in(0,T),\quad f\in\mathcal D,
\end{equation}
then $f\mapsto I_f$ extends uniquely to a continuous linear map $L^p(0,T)\to L^q(\nu)$.
If the same condition holds for several finite orders $q$, these extensions coincide
$\nu$-a.e., and convergence of finite products of the required orders is obtained by
H\"older's inequality (for a product of $m$ factors, for example, all factors are made to
converge in $L^{mq}$).
\end{glem}
\begin{proof}
Since we integrate against the weight $\rho(u)$, we first compute
the norm of the function $\mathcal A_f(u)$ of $u$. With $1/a+1/a'=1$,
$\int_0^T \rho(u)\mathcal A_f(u)^q\,du\le\|\rho\|_a\|\mathcal A_f\|_{qa'}^q$.
This is where pathwise estimates are turned into estimates averaged over times.
\par

Young's inequality for the convolution of the zero extension gives
$\|\mathcal A_f\|_{L^r(0,T)}\le\|K\|_b\|f\|_p$. H\"older's inequality and the comparison of
norms on a finite interval give
$\int_0^T\rho(u)\mathcal A_f(u)^q\,du\le\|\rho\|_a\|\mathcal A_f\|_{qa'}^q\le\|\rho\|_a T^{1/a'-q/r}\|\mathcal A_f\|_r^q$.
Together with the constant term, we obtain \eqref{j229:avg}.
By Tonelli's theorem and \eqref{j229:avginput}, $\|I_f\|_{L^q(\nu)}\le C\|f\|_p$.
By linearity, this applies also to differences, and the extension follows from the
completeness of $L^q$. The limits for different $q$ coincide by the uniqueness of limits in
measure on finite measures. For differences of products, we replace one factor at a time and
use H\"older's inequality.
\end{proof}

\begin{glem}[Necessary and sufficient conditions for weak convergence of mixtures of bridges]\label{lem:J-mixture}
Let $d\in\mathbb N$ and $0<T_0<\infty$, and equip
$\PathSp{[t_1,t_2]}=C([t_1,t_2];\mathbb R^d)$ with the topology of the uniform norm and the
Borel $\sigma$-field. Let $\{P_n\}$ be a sequence of probability measures on
$\PathSp{[0,T_0]}$ with $P_n(X_0=x_n)=1$ for some $x_n\in\mathbb R^d$ ($x_n\to x_\infty$).
Assume that, for each $0<s<u<T_0$, there exist an open set
$O_{s,u}\subset\mathbb R^d\times\mathbb R^d$ and a family
$\{R^{s,u}_{x,y}\}_{(x,y)\in O_{s,u}}$ of probability measures on $\PathSp{[s,u]}$ satisfying
the following.
\begin{enumerate}[label=(M\arabic*)]
\item The map $(x,y)\mapsto R^{s,u}_{x,y}$ is weakly continuous on $O_{s,u}$.
\item For each $n$, with $\pi^{s,u}_n(B)=P_n((X_s,X_u)\in B)$, we have
$\pi^{s,u}_n(O_{s,u})=1$, and, for all bounded Borel functions $\Phi$ on $\PathSp{[s,u]}$,
\[
 \mathbb{E}_{P_n}\bigl[\Phi(X|_{[s,u]})\bigr]=\int_{O_{s,u}}\mathbb{E}_{R^{s,u}_{x,y}}[\Phi]\,\pi^{s,u}_n(dx\,dy).
\]
\end{enumerate}
Then the following (1) is equivalent to ``(A$'$) and (B$'$)''.
\begin{enumerate}[label=(\arabic*)]
\item $P_n$ converges weakly to some probability measure $P$, and $P((X_s,X_u)\in O_{s,u})=1$
for all $0<s<u<T_0$.
\end{enumerate}
\begin{enumerate}[label=(\Alph*$'$)]
\item For all $0<s<u<T_0$, $\pi^{s,u}_n$ converges weakly to some probability measure
$\pi^{s,u}$, and $\pi^{s,u}(O_{s,u})=1$.
\item For each $\epsilon>0$,
$\displaystyle\lim_{\delta\downarrow0}\limsup_{n\to\infty}P_n\Bigl(\sup_{0\le t\le\delta}|X_t-X_0|+\sup_{T_0-\delta\le t\le T_0}|X_t-X_{T_0}|>\epsilon\Bigr)=0$.
\end{enumerate}
Moreover, if (1) holds, then
$\mathbb{E}_P[\Phi(X|_{[s,u]})]=\int_{O_{s,u}}\mathbb{E}_{R^{s,u}_{x,y}}[\Phi]\,\pi^{s,u}(dx\,dy)$ for all
$\Phi\in C_b(\PathSp{[s,u]};\mathbb R)$.

In (M1), weak continuity means
\[
 [(x,y)\mapsto \mathbb{E}_{R^{s,u}_{x,y}}[\Phi]]\in C_b(O_{s,u};\mathbb R)
 \quad(\Phi\in C_b(\PathSp{[s,u]};\mathbb R)).
\]
\end{glem}
\begin{proof}
We write the modulus of continuity of a path $w$ on an interval $I\subset[0,T_0]$ as
$\omega_I(w,\delta)=\sup\{|w(t)-w(t')|:t,t'\in I,\ |t-t'|\le\delta\}$, and let
$\omega=\omega_{[0,T_0]}$.

\emph{(1) $\Rightarrow$ (A$'$), (B$'$)}. Since $w\mapsto(w(s),w(u))$ is continuous,
$\pi^{s,u}_n$ converges weakly to the law $\pi^{s,u}$ of $(X_s,X_u)$ under $P$, and
$\pi^{s,u}(O_{s,u})=1$ by assumption. A weakly convergent sequence is relatively compact, and
hence, since $\PathSp{[0,T_0]}$ is complete and separable, it is tight
(Fact~\ref{fact:tight}(iii)), and Fact~\ref{fact:tight}(iv) gives
$\lim_{\delta\downarrow0}\limsup_nP_n(\omega(X,\delta)\ge\epsilon)=0$.
Since $\sup_{t\le\delta}|X_t-X_0|+\sup_{t\ge T_0-\delta}|X_t-X_{T_0}|\le2\omega(X,\delta)$, we
obtain (B$'$).

\emph{(A$'$), (B$'$) $\Rightarrow$ (1)}.
\emph{Step 1: uniform modulus of continuity on interior intervals}.
Fix $0<s<u<T_0$ and $\eta\in(0,1)$. Since $\pi^{s,u}(O_{s,u})=1$, the inner regularity of
probability measures on $\mathbb R^{2d}$ gives a compact set $\mathsf K\subset O_{s,u}$ with
$\pi^{s,u}(\mathsf K)\ge1-\eta$, and we can take an open set $\mathsf V$ with
$\mathsf K\subset\mathsf V\subset\overline{\mathsf V}\subset O_{s,u}$ and
$\overline{\mathsf V}$ compact. By a property of weak convergence (lower semicontinuity of the
probabilities of open sets),
$\liminf_n\pi^{s,u}_n(\mathsf V)\ge\pi^{s,u}(\mathsf V)\ge1-\eta$.
By (M1), $\{R^{s,u}_{x,y}:(x,y)\in\overline{\mathsf V}\}$, as a continuous image of a compact
set, is compact in the weak topology and hence tight (Fact~\ref{fact:tight}(iii)), so that
there is a compact set $\mathsf L\subset\PathSp{[s,u]}$ with
$R^{s,u}_{x,y}(\mathsf L)\ge1-\eta$ ($(x,y)\in\overline{\mathsf V}$).
By (M2) and the above estimate of the lower limit,
\[
 \liminf_{n\to\infty}P_n\bigl(X|_{[s,u]}\in\mathsf L\bigr)\ge\liminf_{n\to\infty}\int_{\mathsf V}R^{s,u}_{x,y}(\mathsf L)\,\pi^{s,u}_n(dx\,dy)\ge(1-\eta)^2 .
\]
By the Arzel\`a--Ascoli theorem, $\mathsf L$ is equicontinuous, so that, for any $\epsilon>0$,
there is $\delta_{\mathsf L}>0$ with
$\sup_{w\in\mathsf L}\omega_{[s,u]}(w,\delta_{\mathsf L})<\epsilon$.

\emph{Step 2: modulus of continuity on the whole interval}.
Fix $\epsilon>0$ and $0<\eta<1$. By (B$'$), there is $\delta_1\in(0,T_0/4)$ with
$\limsup_nP_n(\sup_{t\le2\delta_1}|X_t-X_0|+\sup_{t\ge T_0-2\delta_1}|X_t-X_{T_0}|>\epsilon/3)\le\eta$.
Apply Step 1 with $s=\delta_1$ and $u=T_0-\delta_1$ to obtain $\delta_{\mathsf L}$, and let
$\delta\le\min\{\delta_1,\delta_{\mathsf L}\}$. If $|t-t'|\le\delta$, then $t,t'$ are both
contained in one of $[0,2\delta_1]$, $[\delta_1,T_0-\delta_1]$ and $[T_0-2\delta_1,T_0]$, and
on the first and last intervals $|X_t-X_{t'}|\le2\sup_{r\le2\delta_1}|X_r-X_0|$ (or the
analogous quantity at the terminal side). Hence
$\limsup_nP_n(\omega(X,\delta)\ge\epsilon)\le\eta+1-(1-\eta)^2\le3\eta$.
Since $X_0=x_n$ is a convergent sequence, $\{P_n\}$ is tight by Fact~\ref{fact:tight}(iv).

\emph{Step 3: finite-dimensional distributions}. Let $\Phi\in C_b(\PathSp{[s,u]};\mathbb R)$;
by (M1), $\Psi(x,y)=\mathbb{E}_{R^{s,u}_{x,y}}[\Phi]$ is a bounded continuous function on $O_{s,u}$.
For $\mathsf K,\mathsf V$ of Step 1, take a continuous function $\chi:\mathbb R^{2d}\to[0,1]$
equal to $1$ on $\mathsf K$ and $0$ outside $\mathsf V$.
Since $\chi\Psi$ is a bounded continuous function on $\mathbb R^{2d}$,
$\int_{\mathbb R^{2d}}\chi\Psi\,d\pi^{s,u}_n\to\int_{\mathbb R^{2d}}\chi\Psi\,d\pi^{s,u}$, and the upper limit of the right-hand
side of
\[
 \begin{aligned}
 &\Bigl|\int_{\mathbb R^{2d}}\Psi\,d\pi^{s,u}_n-\int_{\mathbb R^{2d}}\Psi\,d\pi^{s,u}\Bigr|\\
 &\quad\le \Bigl|\int_{\mathbb R^{2d}}\chi\Psi\,d\pi^{s,u}_n-\int_{\mathbb R^{2d}}\chi\Psi\,d\pi^{s,u}\Bigr|\\
 &\qquad+\|\Psi\|_\infty\Bigl(\int_{\mathbb R^{2d}}(1-\chi)\,d\pi^{s,u}_n+\int_{\mathbb R^{2d}}(1-\chi)\,d\pi^{s,u}\Bigr)
 \end{aligned}
\]
is at most $2\|\Psi\|_\infty\eta$. Since $\eta$ is arbitrary, (M2) gives
$\mathbb{E}_{P_n}[\Phi(X|_{[s,u]})]\to\int_{\mathbb R^{2d}}\Psi\,d\pi^{s,u}$.

\emph{Step 4: uniqueness of the limit}. By Step 2 and Fact~\ref{fact:tight}(ii), every
subsequence has a further weakly convergent subsequence.
Applying Step 3 to $\Phi(w)=\prod_{j=1}^k f_j(w(t_j))$ ($s<t_1<\cdots<t_k<u$, $f_j$ bounded and
continuous), all subsequential limits have the same finite-dimensional distributions at the
rational times in $(0,T_0)$. Since the Borel $\sigma$-field of $\PathSp{[0,T_0]}$ is generated
by the coordinate maps at a countable dense set of times, the subsequential limit is a single
$P$, and the whole sequence $P_n$ converges weakly to $P$.
Since the law of $(X_s,X_u)$ under $P$ is $\pi^{s,u}$, $P((X_s,X_u)\in O_{s,u})=1$.
The last assertion is Step 3.
\end{proof}

\subsection{Weighted images of finite signed measures}

\begin{glem}[Weighted push-forward and fixed restriction of finite signed measures]\label{v494:q:push}
Let $(\mathcal X,\mathcal S_{\mathcal X})$ and $(\mathcal Y,\mathcal S_{\mathcal Y})$ be
measurable spaces. Fix a measurable map $\Psi:\mathcal X\to\mathcal Y$,
$B_0\in\mathcal S_{\mathcal Y}$ and a measurable function
$\vartheta:\mathcal X\to[-1,1]$. For a finite signed measure $\mu$ on $\mathcal X$ define
\[
 \mathcal T_{\Psi,B_0,\vartheta}\mu(B)
 =\int_{\Psi^{-1}(B_0\cap B)}\vartheta(x)\,\mu(dx),
 \qquad B\in\mathcal S_{\mathcal Y},
\]
and write $\mathcal T_{\Psi,B_0}=\mathcal T_{\Psi,B_0,1}$.
Then, as measures,
\[
 |\mathcal T_{\Psi,B_0,\vartheta}\mu|
 \le\mathcal T_{\Psi,B_0}|\mu|,
 \qquad
 \|\mathcal T_{\Psi,B_0,\vartheta}\mu\|_{\rm TV}\le\|\mu\|_{\rm TV}.
\]
This linear map commutes with classical parameter differentiation in total variation.
For a fixed finite positive measure $\lambda$ on $\mathcal X$, the map
$g\mapsto\mathcal T_{\Psi,B_0,\vartheta}(g\lambda)$ from $L^1(\lambda)$ is a
contraction into the total variation space, and hence commutes with classical $L^1(\lambda)$
parameter differentiation. Moreover, if $0\le\mu_0\le\nu_0$ are finite measures and
$g\in L^q(\mu_0)$, $1\le q<\infty$, then $\mathcal T_{\Psi,B_0,\vartheta}(g\mu_0)$
is absolutely continuous with respect to $\mathcal T_{\Psi,B_0}\nu_0$, and the
$L^q(\mathcal T_{\Psi,B_0}\nu_0)$ norm of its Radon--Nikodym density is at most
$\|g\|_{L^q(\mu_0)}$.
\end{glem}
\begin{proof}
Integration against a bounded measurable $f$ equals integration against
$\vartheta(x)(1_{B_0}f)(\Psi(x))$. The dual formula for total variation,
also applied to tests supported on any measurable subset of $\mathcal Y$,
gives the measure inequality and the norm estimate. Use
$\|g\lambda\|_{\rm TV}=\|g\|_{L^1(\lambda)}$ for the second contraction.
Bounded linear maps commute with limits of difference quotients.
For the density estimate, put $\pi=d\mu_0/d\nu_0$ and define $\pi g=0$
where $\pi=0$. Since $0\le\pi\le1$, $\|\vartheta\pi g\|_{L^q(\nu_0)}
\le\|g\|_{L^q(\mu_0)}$. Absolute continuity follows from the measure inequality.
H\"older's inequality gives, for every bounded measurable $f$ and the conjugate
exponent $q'$ (including $q'=\infty$ for $q=1$),
\[
 \left|\int_{\mathcal X}\vartheta\pi g\,(1_{B_0}f)\circ\Psi\,d\nu_0\right|
 \le\|g\|_{L^q(\mu_0)}\|f\|_{L^{q'}(\mathcal T_{\Psi,B_0}\nu_0)}.
\]
The asserted density norm follows by duality.
\end{proof}

\subsection{Differentiating a limit with respect to an auxiliary parameter}

\begin{glem}[An estimate for derivatives of a difference quotient]\label{par397:interp}
Let $V$ be a real Banach space, $U\subset\mathbb R^l$ an open rectangle and
$n\ge1$ an integer. Suppose that $F_z\in C^n(U;V)$ for $0<|z|<1$,
$F:U\to V$, $\beta>0$ and, on each compact rectangle $K\subset U$,
\[
 \sup_{u\in K}\|F_z(u)-F(u)\|_V\le C_K|z|^\beta,\qquad
 \sup_{u\in K}\|D^n F_z(u)\|_{\mathcal L^n(\mathbb R^l;V)}
       \le C_K|z|^{-1}.
\]
For each integer $0\le a<n$ such that $\xi_a=\beta-(1+\beta)a/n>0$,
we have $F\in C^a(U;V)$ and, for sufficiently small $|z|$,
\begin{equation}\label{par397:interperr}
 \sup_{u\in K}\|D^a F_z(u)-D^a F(u)\|_{\mathcal L^a(\mathbb R^l;V)}
 \le C'_{K,n,\beta}|z|^{\xi_a}.
\end{equation}
Uniform bounds in the hypotheses give a uniform estimate in \eqref{par397:interperr}.
\end{glem}
\begin{proof}
Take a compact rectangle $K'\subset U$ with $K\subset\operatorname{int}K'$.
Set $g=F_z-F_{z'}$, where $|z|/2\le|z'|\le|z|$. For $u\in K$, $|e|=1$
and sufficiently small $h>0$, Taylor's formula gives
\[
 g(u+jhe)=\sum_{a=0}^{n-1}\frac{j^a h^a}{a!}D^a g(u)[e,\ldots,e]
                 +O_{K',n}(h^n |z|^{-1}),\qquad j=0,\ldots,n-1 .
\]
The Vandermonde matrix is invertible and $\sup_{u\in K'}\|g(u)\|_V\le2C_{K'}|z|^\beta$.
Thus
\[
 \|D^a g(u)[e,\ldots,e]\|_V
 \le C_{K',n}\big(h^{-a}|z|^\beta+h^{n-a}|z|^{-1}\big).
\]
Polarization gives the same bound up to a constant for the operator norm
of this symmetric multilinear map. Put $h=|z|^{(1+\beta)/n}$.
For each order through $a$ the estimates sum geometrically on successive
halvings of $|z|$. Comparison with the nearest dyadic value gives a common
limit for both signs of $z$. Integration along line segments identifies
these locally uniform limits successively as the derivatives of $F$.
Summing the tail at order $a$ gives \eqref{par397:interperr}.
\end{proof}

\section{General diffusions and bridge formulae between two curves in one dimension}\label{app:scalar}\label{diff253:scalar}
We prove Theorem~\ref{thm:onecontact}(III) in the coordinates of Assumption~\ref{as:scalar}
and Definition~\ref{def:scalar-contact}.
By the reduction in that assumption, take $d_{\mathrm W}=1$ and
$\sigma(t,x)=\bar\sigma(t,x)>0$ near the closed band.
The Lamperti transformation gives unit volatility.
We compute the first-order contact measures and the weights of arbitrary order under the reference law $\mathbb W_e$.
The change of coordinates and the density then give the formulae under the original law.
\noindent We write the cross-section of the outer domain at time $t$ as
$G(t)=(g^-(t),g^+(t))$. Here $\mathsf s(t,\cdot)$ is the diffusion coordinate (Lamperti
coordinate), $\mathsf g(t,\cdot)$ its inverse map, and $(\mathsf Gw)(t)=\mathsf g(t,w(t))$ the
map returning coordinates to physical paths.

For $1<p<\infty$, write $g(t)=g(0)+\int_0^t v(u)\,du$ with $v\in L^p(0,T)$.
H\"older's inequality gives
\[
 |g(t)-g(s)|\le |t-s|^{1-1/p}\left(\int_0^T|v(u)|^p\,du\right)^{1/p}
 \qquad (s,t\in[0,T]).
\]
The estimate also holds for $p=\infty$ with the essential supremum of $|v|$ on $(0,T)$ in place of the integral norm.
\par

\begin{defn}[Walls of Sobolev regularity in time, band neighborhoods and diffusion coordinates]\label{pIIn:6a}
The continuous representative of an element of $W^{1,p}(0,T)$ satisfies
$f(t)=f(0)+\int_0^t f'(s)ds$ with $f'\in L^p((0,T),ds)$.
The closed band of the two walls is $\{(t,x):0\le t\le T,\ g^-(t)\le x\le g^+(t)\}$, and a
neighborhood of it is a relatively open set containing this set.
The diffusion coordinate $\mathsf s$ and its local inverse $\mathsf g$ are related by
$\mathsf g(t,\mathsf s(t,x))=x$, $\mathsf s(t,\mathsf g(t,y))=y$ and
$\partial_x\mathsf s(t,x)\sigma(t,x)=1$. For $C^{1,2}$, the first-order time derivative and
the first- and second-order spatial derivatives are continuous; that is, writing $\mathcal N$
for the specified neighborhood,
$\mathsf s,\partial_t\mathsf s,\partial_x\mathsf s,\partial_x^2\mathsf s\in C(\mathcal N;\mathbb R)$.
\end{defn}

Use the continuous representatives in Definition~\ref{pIIn:6a}.
There is a time $t_*\in[0,T]$ at which it attains its minimum, and
\[
 \min_{0\le t\le T}(g^+(t)-g^-(t))=g^+(t_*)-g^-(t_*)>0 ,
\]
where the last inequality uses the strict order of the two walls at time $t_*$.
\par

\begin{assumption}[Two curves and interior endpoints]\label{ib135:band}
Let $T>0$ and $g^-,g^+\in W^{1,p}(0,T)$ for some $p>2$, with $g^-(t)<g^+(t)$ ($0\le t\le T$)
for the continuous representatives.
Let $G(t)=(g^-(t),g^+(t))$ and $a\in G(0)$. The terminal point is free ($e=\star$) or a
specified interior point ($e=c\in G(T)$).

We may choose $p<\infty$ since the interval is bounded.
In particular the continuous representatives satisfy
\[
 \min_{0\le t\le T}(g^+(t)-g^-(t))>0,\qquad
 \int_0^T(|\dot g^-(t)|^p+|\dot g^+(t)|^p)\,dt<\infty .
\]
\end{assumption}

In the following formulae for two curves, $d=d_{\rm W}=1$.
Let $dX_t=b(t,X_t)dt+\sigma(t,X_t)dW_t$. Applying It\^o's formula to $Y_t=\mathsf s(t,X_t)$,
we obtain
\[
 dY_t=\left(\mathsf s_t+b\mathsf s_x+\tfrac12\sigma^2\mathsf s_{xx}\right)(t,X_t)\,dt
       +(\mathsf s_x\sigma)(t,X_t)\,dW_t .
\]
If $\sigma>0$ and we choose $\mathsf s_x=1/\sigma$, then $\mathsf s_{xx}=-\sigma_x/\sigma^2$.
Hence the noise coefficient is $1$, and the drift is the value of \eqref{ib135:beta} below.
\par

\begin{assumption}[Diffusion coordinates and drifts near the band]\label{ib135:coeff}
Consider a one-dimensional It\^o diffusion. Let $\mathcal N$ be the neighborhood used of the
closed band $\{(t,x):0\le t\le T,\ g^-(t)\le x\le g^+(t)\}$.
The restrictions of the physical coefficients here are $b:\mathcal N\to\mathbb R$ and
$\sigma:\mathcal N\to(0,\infty)$.
Assume that there is a $C^{1,2}$ function $\mathsf s(t,x)$ with
$\mathsf s_x(t,x)=1/\sigma(t,x)$, and let $\mathsf g(t,y)$ be its local inverse at each time.
If $I_t$ denotes the interval used of $\mathcal N_t=\{x:(t,x)\in\mathcal N\}$, then
$\mathsf s(t,\cdot):I_t\to \mathsf s(t,I_t)$ and $\mathsf g(t,\cdot):\mathsf s(t,I_t)\to I_t$.
On this neighborhood, the transformed drift
\begin{equation}\label{ib135:beta}
 \beta(t,\mathsf s(t,x))=\mathsf s_t(t,x)+b(t,x)/\sigma(t,x)-\tfrac12\sigma_x(t,x)
\end{equation}
is such that $\beta,\beta_t,\beta_y,\beta_{yy}$ are continuous on a neighborhood of the
transformed closed band. For example, for smooth positive $\sigma(t,x)$, we can choose a
smooth curve $c(t)$ in the band and set $\mathsf s(t,x)=\int_{c(t)}^x dz/\sigma(t,z)$ (such
$c$ is obtained by uniformly approximating the center line of the band).
Let $\tau_D=\inf\{t\in[0,T]:X_t\notin G(t)\}$, and we use $P(X_t\in B,t<\tau_D)$
($B\in\mathcal B(G(t))$).
\end{assumption}

If $\mathsf g(t,\cdot)$ is the inverse map of $\mathsf s(t,\cdot)$, then test functions on $Y$
become $w\mapsto F(\mathsf Gw)$. An infinitesimal displacement in the original coordinates is
$\partial_y\mathsf g(t,w(t))h(t)=\sigma(t,\mathsf g(t,w(t)))h(t)$.
Both the density and the argument of the test functional are transformed.
\par

\begin{defn}[Path measures restricted to two curves and their deformations]\label{ib135:notation}
Let $\bar a=\mathsf s(0,a)$, $\bar c=\mathsf s(T,c)$ (fixed end) and
$g^\pm_{\mathsf s}(t)=\mathsf s(t,g^\pm(t))$. Let $\mathbb W_e$ be the law of the standard
Brownian motion started at $\bar a$ or of the standard Brownian bridge from $\bar a$ to
$\bar c$, and let $w$ be its coordinate. Let
$K^Y=\{w\in C([0,T];\mathbb R): g^{-}_{\mathsf s}(t)\le w(t)\le g^{+}_{\mathsf s}(t)\ (0\le t\le T)\}$
and $p^0_T(\bar a,\bar c)=(2\pi T)^{-1/2}\exp(-(\bar c-\bar a)^2/(2T))$.
We extend the transformed drift by keeping it on a neighborhood of the closed band and
multiplying by a smooth cutoff function outside; we write the extension by the same
$\beta(t,y)$, and let
\begin{align}
 \mathcal U_\beta(t,y)&=\int_0^y\beta(t,z)\,dz,\notag\\
 \mathcal V_\beta(t,y)&=\partial_t\mathcal U_\beta(t,y)+\tfrac12\{\partial_y\beta(t,y)+\beta(t,y)^2\},\label{ib135:V}\\
 \mathcal D^\beta_{r,q}(w)&=\exp\!\left(\mathcal U_\beta(q,w_q)-\mathcal U_\beta(r,w_r)-\int_r^q \mathcal V_\beta(t,w_t)\,dt\right),
 \qquad 0\le r\le q\le T.\label{ib135:Z}
\end{align}
Let $(\mathsf Gw)(t)=\mathsf g(t,w(t))$. Let $\mathcal M_\star$ be the restriction of the
original diffusion to survival in the band, and $\mathcal M_c$ the path measure of the same
restricted measure with the Lebesgue density at the terminal point $c$.

\par For each Borel set $B\subset G(T)$ the versions satisfy
$\int_B \mathcal M_c(F)\,dc=\mathbb{E}_a[\mathbf1_{K(G)}(X) F(X)\mathbf1_{B}(X_T)]$.
At each interior terminal point we use the following versions and deformations.
\begin{align}
 \mathcal M_e(F)&=c_e \mathbb{E}_{\mathbb W_e}[\mathbf1_{K^Y}(w) \mathcal D^\beta_{0,T}(w)F(\mathsf Gw)],
 &c_\star&=1,\quad c_c=p^0_T(\bar a,\bar c)/\sigma(T,c),\label{ib135:mass}\\
 \mathsf V_h(t,x)&=\sigma(t,x)h(t),&
 D_{\mathsf V_h}F(X)&=DF(X)[\mathsf V_h(\cdot,X_\cdot)],\label{ib135:dir}
\end{align}
where $h\in H^1(0,T)$, $h(0)=0$, and, for bridges, $h(T)=0$.
That is, the deformation is $X_t\mapsto \mathsf g(t,\mathsf s(t,X_t)+\epsilon h(t))$.
Here $C_b^1$ is the space of bounded real-valued functions with bounded continuous Fr\'echet
derivatives.
\end{defn}

\paragraph{Quantities taken from the Brownian laws for two curves.}
Let $\bar a=\mathsf s(0,a)$ and, for a specified terminal point, $\bar c=\mathsf s(T,c)$, and
set $\bar g^\pm_{\mathsf s}(\tau)=g^\pm_{\mathsf s}(T\tau)/\sqrt T$, $\hat a=\bar a/\sqrt T$
and $\hat c=\bar c/\sqrt T$. Let the contact densities in Fact~\ref{fact:FI} for the two
curves $\bar g^{-}_{\mathsf s},\bar g^{+}_{\mathsf s}$ on time $1$ be
$\nu_{\hat a,\hat c}^{\eta}$ of the original paper for bridges and $\nu_{\hat a}^{\eta}$ for
free terminal points. The quantities $\lambda_e^\eta(r)$ below are
$T^{-3/2}\nu_{\hat a,\hat c}^{\eta}(r/T)$ and $T^{-3/2}\nu_{\hat a}^{\eta}(r/T)$,
respectively. Indeed, the direction of the original paper is $\bar h(\tau)=h(T\tau)/\sqrt T$,
and $d\tau=dr/T$. Both quantities of the original paper are nonnegative densities with respect
to the reference measure before division by survival. Let
$\mathbb W_{\rm L},\mathbb W_{\rm R}$ be the probability laws of the pieces between the two
curves in that theorem, returned to physical time $t$. The left one is the bridge
$\bar a\to g^\eta_{\mathsf s}(r)$, and the right one is the bridge
$g^\eta_{\mathsf s}(r)\to\bar c$ or the process with a free terminal point, where the boundary
values are chosen from the inside of the band. At this point, the quantities used are those of
the Brownian laws.
\par If $\bar w$ denotes a path on unit time, the map to physical time is
$w(t)=\sqrt T\,\bar w(t/T)$, and $\mathbb W_{\rm L},\mathbb W_{\rm R}$ are the image measures
of the corresponding pieces under this map.

\begin{thm}[First-order integration by parts for general diffusions and bridges restricted to two curves]\label{thm:B-first}\label{ib135:fi}
We use Assumptions~\ref{ib135:band} and~\ref{ib135:coeff}, Definition~\ref{ib135:notation} and
\eqref{ib135:mass}--\eqref{ib135:dir}.
For $F\in C_b^1(L^2((0,T),dt;\mathbb R))$ or $F\in C_b^1(C([0,T];\mathbb R))$,
\begin{align}
 \mathcal M_e(D_{\mathsf V_h}F)
 &= \mathcal M_e(F S_h)
 +\sum_{\eta\in\{-,+\}}\varepsilon_\eta
 \int_0^T h(r)\nu_e^\eta(r)\,
 \mathbb{E}\!\left[F\!\left(X^{L,\eta}_{[0,r]}\oplus_r X^{R,\eta}_{[r,T]}\right)\right]dr ,
 \label{ib135:FIformula}\\
 S_h(X)&= I_h(\mathsf s(\cdot,X_\cdot))-\beta(T,\mathsf s(T,X_T))h(T)
       +\int_0^T h(t)\,\partial_y\mathcal V_\beta(t,\mathsf s(t,X_t))\,dt .\label{ib135:score}
\end{align}
Here $\varepsilon_+=1$, $\varepsilon_-=-1$, and $I_h(w)=\int_0^T\dot h(t)\,dw_t$ is the Wiener
integral of the deterministic integrand on $\mathbb W_e$ (for bridges, the
$L^2(\mathbb W_e)$-limit of step function approximations).
In the Brownian two-curve formula for each $0<r<T$, let $\lambda_e^\eta(r)dr$ be the contact
mass of $\mathbb W_e$, and $\mathbb W_{\rm L},\mathbb W_{\rm R}$ the left and right
conditional laws connected at $g^\eta_{\mathsf s}(r)$ (Fact~\ref{fact:FI}).
The boundary terms are determined by the following three quantities:
\begin{align}
 m_L&=\mathbb{E}_{\mathbb W_{\rm L}}\mathcal D^\beta_{0,r},\qquad m_R=\mathbb{E}_{\mathbb W_{\rm R}}\mathcal D^\beta_{r,T},&
 \nu_e^\eta(r)&=c_e\lambda_e^\eta(r)m_Lm_R,\label{ib135:weight}\\
 \mathcal L(X^{L,\eta}_{[0,r]})&=\mathsf G_\#(\mathcal D^\beta_{0,r}\mathbb W_{\rm L}/m_L),&
 \mathcal L(X^{R,\eta}_{[r,T]})&=\mathsf G_\#(\mathcal D^\beta_{r,T}\mathbb W_{\rm R}/m_R).\label{ib135:pieces}
\end{align}
Here $\mathsf G_\#$ is the image measure under the change of coordinates on the relevant time
interval. These two pieces are taken independently with $(r,g^\eta(r))$ specified, and the
terminal point of the left piece and the initial point of the right piece are both
$g^\eta(r)$.
\par For a map $\mathsf G$ and a law $P$ of a piece on its time interval $I$,
$(\mathsf G_\#P)(E)=P(\{w:\mathsf Gw\in E\})$; hence
$\int_{\PathSp I} f(v)(\mathsf G_\#P)(dv)=\int_{\PathSp I} f(\mathsf Gw)P(dw)$ (bounded measurable $f$).
For diffusions and bridges conditioned on survival, both sides of \eqref{ib135:FIformula} are
divided by $\mathcal M_e(1)>0$.
\end{thm}
\begin{proof}
If $e^{\ell^\beta}$ denotes the weight in the transformed coordinate, then
$D_h(e^{\ell^\beta}F)=e^{\ell^\beta}D_hF+Fe^{\ell^\beta}D_h\ell^\beta$.
Applying the formula for the Brownian law once to the product on the left and moving the last
term to the other side, $D_h\ell^\beta$ is subtracted from the interior score.
On the contact side, the same weight is evaluated on contact paths.
\par

By It\^o's formula, $Y_t=\mathsf s(t,X_t)$ has diffusion coefficient $1$ and drift
\eqref{ib135:beta}. The cutoff extension coinciding on a neighborhood of the compact closed
band is bounded, and the Girsanov exponential is a true martingale.
By It\^o's formula for Brownian motion, the exponential is equal to \eqref{ib135:Z}.
The laws up to the exit from the band coincide by local uniqueness after the transformation.
The restrictions by the closed band and by the open band are the same.
Indeed, the transformed walls satisfy
$(g^\eta_{\mathsf s})'(t)=\mathsf s_t(t,g^\eta(t))+\mathsf s_x(t,g^\eta(t))(g^\eta)'(t)$
almost everywhere and belong to $W^{1,p}(0,T)$, and their time increments are at most
$C|t-r|^{1-1/p}$. Hence, using the estimate
$P(\sup_{0\le t\le\delta}W_t\le C\delta^\gamma)\le C'\delta^{\gamma-1/2}$ from the reflection
principle for Brownian motion with $\gamma=1-1/p>1/2$, Brownian motion crosses the wall
immediately after the first contact before $T$. Free bridges to interior terminal points are
absolutely continuous under projections before maturity, and the probability that a free
terminal point coincides with a wall at maturity is zero.
The positivity of the survival mass follows from the positivity of the Wiener measure of
uniform neighborhoods of interior continuous curves joining the interior endpoints and from
$\mathcal D^\beta_{0,T}>0$.

When the terminal point is specified, we first multiply by the free Brownian kernel, decompose
with respect to $\bar c$, and change variables by $d\bar c=dc/\sigma(T,c)$ to obtain
\eqref{ib135:mass}. For any $F\in C_b(C([0,T];\mathbb R);\mathbb R)$, Brownian bridges with
different terminal points can be coupled by adding linear functions to a common centered
bridge. By the above crossing property and bounded convergence, the right-hand side is
continuous in each interior terminal point, so that versions of the densities are determined
at all specified interior points. If an unrestricted diffusion with a continuous positive free
kernel $p^X(0,a;T,c)$ is specified, division by this kernel gives the
survival restriction of its bridge. The local assumptions suffice for
$\mathcal M_c$ and its normalization by $\mathcal M_c(1)$. The difference of the primitives for different cutoff extensions is a
spatial constant $k(t)$ on the transformed band neighborhood at each time, and, evaluating
along a smooth interior curve, $k$ is differentiable in time.
The difference of the exponents of each piece is $k(q)-k(r)-\int_r^q k'(t)dt=0$, so that the
contact pieces also do not depend on the cutoff.

To apply Fact~\ref{fact:FI}, first approximate the test $\mathcal D^\beta_{0,T}(w)F(\mathsf Gw)$ by
functions of finitely many time averages as justified at the end of this proof.
The change to the time interval $[0,T]$ is made by
Brownian scaling (the contact mass is determined as the coefficient of $h(r)dr$ in the formula
after the change of variables). We have $(D_h\mathsf Gw)(t)=\partial_y\mathsf g(t,w_t)h(t)$,
$\partial_y\mathsf g(t,\mathsf s(t,x))=\sigma(t,x)$, and
\[
 D_h\log \mathcal D^\beta_{0,T}(w)=\beta(T,w_T)h(T)-\int_0^T h(t)\,\partial_y\mathcal V_\beta(t,w_t)\,dt .
\]
\par\noindent\emph{Interior signs and the normalization appearing in gluing.}
Write $\widehat F(w)=F(\mathsf Gw)$. Then $D_h\widehat F(w)=
 DF(\mathsf Gw)[\partial_y\mathsf g(\cdot,w_\cdot)h(\cdot)]=(D_{\mathsf V_h}F)(\mathsf Gw)$.
The term of $D_h\log \mathcal D^\beta_{0,T}$ at the initial end is $-\beta(0,w_0)h(0)=0$, and,
for a fixed terminal point, the term at the terminal end also vanishes.
Expanding the left-hand side of the first-order Brownian formula, we obtain
\begin{align*}
 c_e \mathbb{E}_{\mathbb W_e}[\mathbf1_{K^Y}(w)D_h(\mathcal D^\beta_{0,T}\widehat F)]
 &=\mathcal M_e(D_{\mathsf V_h}F)+c_e \mathbb{E}_{\mathbb W_e}[\mathbf1_{K^Y}(w)\mathcal D^\beta_{0,T}\widehat F D_h\log \mathcal D^\beta_{0,T}],\\
 c_e \mathbb{E}_{\mathbb W_e}[\mathbf1_{K^Y}(w)\mathcal D^\beta_{0,T}\widehat F(I_h-D_h\log \mathcal D^\beta_{0,T})]
 &=\mathcal M_e(FS_h).
\end{align*}
Hence $-\beta(T,w_T)h(T)$ remains for a free terminal point.
Fixing the contact $(r,g^\eta_{\mathsf s}(r))$, we have, with respect to
$\mathbb W_{\rm L}\otimes \mathbb W_{\rm R}$,
\[
 \int_{\PathSp{[0,r]}\times\PathSp{[r,T]}} \mathcal D^\beta_{0,r}(w_L)\mathcal D^\beta_{r,T}(w_R)\,
    F(\mathsf Gw_L\oplus_r \mathsf Gw_R)\,d(\mathbb W_{\rm L}\otimes \mathbb W_{\rm R})
 =m_Lm_R\,\mathbb{E}[F(X^{L,\eta}_{[0,r]}\oplus_r X^{R,\eta}_{[r,T]})],
\]
where the domain of integration is $C([0,r];\mathbb R)\times C([r,T];\mathbb R)$.
Since $\mathcal U_\beta(r,w_r)$ appears with opposite signs in the two exponents,
$\mathcal D^\beta_{0,T}=\mathcal D^\beta_{0,r}\mathcal D^\beta_{r,T}$ holds also at the
contact point. Multiplying both sides by $c_e\varepsilon_\eta h(r)\lambda_e^\eta(r)\,dr$ and
summing, we obtain the boundary terms of \eqref{ib135:FIformula}.
Setting $F=1$, we obtain
\[
 \mathcal M_e(S_h)=-\sum_{\eta=\pm}\varepsilon_\eta\int_0^T h(r)\nu_e^\eta(r)\,dr ,
\]
and both the interior and the boundary can be centered with this same sign.
Since $\ell^\beta$ and the two partial log densities are bounded on the band, $m_L$ and $m_R$ are uniformly bounded above and away from zero.
Thus $\int_0^T |h(r)|\lambda_e^\eta(r)\,dr<\infty$ from Fact~\ref{fact:FI} gives absolute integrability.

We describe the extension of test functions in detail. Let the grid width tend to zero.
Let $\Pi_n$ be the operator that takes, at each grid point, the time average over an interval
containing it of length at most the grid width, and interpolates linearly between grid points.
Each $\Pi_n$ is a bounded linear map from $L^2$ to a finite-dimensional space of polygonal
functions, and, for continuous paths $w$, $\Pi_nw\to w$ uniformly and
$\|\Pi_nw\|_\infty\le\|w\|_\infty$.
Using a bounded $C^{1,2}$ extension coinciding with $\mathsf g$ on a neighborhood of the
closed band, we apply the original paper to $\mathcal D^\beta_{0,T}F\circ\mathsf G$ with $w$
replaced by $\Pi_nw$; this is a $C_b^1$ function of finitely many time averages.
The derivatives involve $\Pi_nh$, and, by the above uniform convergence and the continuity of
each $DF$, they converge to the desired derivatives. All derivatives are bounded by constant
multiples of the uniform norm of the direction. By bounded convergence on continuous paths and
$I_h\in L^2(\mathbb W_e)$, limits can be taken in both the interior and contact integrals.
In particular, there is no need to regard evaluation at a free terminal point as a continuous
functional on $L^2$.
\end{proof}

The maximal order $m$ is fixed first. For example, at second order, to compute
$D_j(D_i\ell^\beta)$, the first derivative of the weight must be further differentiable along
the direction $j$. This is why the range used at each order is stated explicitly.
\par

\begin{assumption}[Orders and finite-order derivatives used near the band]\label{hi136:sa}
Fix $m\ge1$. Let $0<T<\infty$, $G(t)=(g^-(t),g^+(t))$ with $g^-<g^+$ on $[0,T]$ and
$g^\pm\in W^{1,p_0}(0,T)$, $p_0>2$. The initial point is $a\in G(0)$, and the terminal point
is $e=\star$ or $e=c\in G(T)$.
Here again $d=d_{\rm W}=1$. If $\mathcal N$ is the neighborhood used of the closed band of
the two curves, the drift of the scalar diffusion is $b:\mathcal N\to\mathbb R$ and the
diffusion coefficient is $\sigma:\mathcal N\to(0,\infty)$.
On a neighborhood of the closed band, a $C^{1,2}$ coordinate $\mathsf s(t,x)$ satisfies
$\mathsf s_x=1/\sigma$, and $\mathsf g(t,\cdot)=\mathsf s(t,\cdot)^{-1}$.
At $y=\mathsf s(t,x)$, let
$\beta(t,y)=\mathsf s_t(t,x)+b(t,x)/\sigma(t,x)-\sigma_x(t,x)/2$, with
$\beta,\beta_t,\beta_y,\beta_{yy}$ continuous. Assume that the required spatial derivatives
$\partial_y^j$ ($0\le j\le m$) of $\mathsf g,\mathcal U_\beta,\mathcal V_\beta$ are continuous
on a neighborhood containing the transformed closed band.
Here $\partial_y\mathcal U_\beta=\beta$ and
$\mathcal V_\beta=\partial_t\mathcal U_\beta+(\partial_y\beta+\beta^2)/2$; for example, the
transformed $\beta$ is cut off outside the band and a spatial primitive is taken.
If necessary, $\mathsf g,\mathcal U_\beta,\mathcal V_\beta$ are extended, preserving them near
the band, so as to have bounded spatial derivatives.

On an open neighborhood $U$ of the transformed closed band the spatial condition reads
\[
 (t,y)\longmapsto \partial_y^j F(t,y)\in\mathbb R
 \ \text{is continuous on }U,\qquad
 F\in\{\mathsf g,\mathcal U_\beta,\mathcal V_\beta\},\quad 0\le j\le m .
\]
\end{assumption}

At the same time $r$, there are two possibilities, the lower wall and the upper wall.
We take the expectation with the wall $\eta$ also fixed, multiply by the density of each wall
and the sign of the direction, and add the two. Even if the direction is the same vertically,
the outward directions at the upper and lower walls are opposite.
\par

\begin{defn}[Signs for two curves and measures averaging contact pieces]\label{pIIn:6g}
The index $\eta\in\{-,+\}$ specifies the lower wall $g^{-}_{\mathsf s}(r)$ or the upper wall
$g^{+}_{\mathsf s}(r)$. If $\mathcal L_{r,\eta}$ denotes the glued probability with the time
and the wall fixed, the time average with the nonnegative contact density $\nu_e^\eta(r)$ is
\[
 \sum_{\eta\in\{-,+\}}\int_0^T\int_E F(w)\,\mathcal L_{r,\eta}(dw)\,\nu_e^\eta(r)\,dr,
\]
where $E$ is the path space of this representation. The signs and coefficients from the
directions are multiplied into this integral as in each formula.
\end{defn}

With the sign convention of Definition~\ref{pIIn:6g}, if $I_i$ is the interior weight under the original Brownian law and $e^{\ell^\beta}$ the
density, then $I_i-D_i\ell^\beta$ appears after the transformation.
The constants used for normalization to probabilities remain constants under fixed pathwise
directional derivatives; they are to be distinguished from derivatives of denominators
depending on physical parameters.
\par

\begin{defn}[Conditioned two-curve laws, coordinate directions and one-contact integrals]\label{hi136:sn}
Let $Y_t=\mathsf s(t,X_t)$, $(\mathsf Gw)(t)=\mathsf g(t,w(t))$ and
$g^\eta_{\mathsf s}(t)=\mathsf s(t,g^\eta(t))$ ($\eta=+,-$).
The Brownian reference law in the transformed coordinate starts at $\mathsf s(0,a)$, and, for
bridges, the terminal point $\mathsf s(T,c)$ is specified.
Let $K^Y=\{w:g^{-}_{\mathsf s}(t)\le w(t)\le g^{+}_{\mathsf s}(t),\ 0\le t\le T\}$, and let
$\ell^\beta$ be the logarithmic density of paths:
\begin{equation}\label{hi136:L}
 \ell^\beta(w)=\mathcal U_\beta(T,w_T)-\mathcal U_\beta(0,w_0)-\int_0^T \mathcal V_\beta(t,w_t)\,dt .
\end{equation}
Let $\mathbb W_e$ be the above Brownian reference law and
$\mathcal M_e(F)=c_e \mathbb{E}_{\mathbb W_e}[\mathbf1_{K^Y}(w) e^{\ell^\beta} F(\mathsf Gw)]$, where
$c_\star=1$ and $c_c$ is the Brownian density with variance $T$ evaluated at
$(\mathsf s(0,a),\mathsf s(T,c))$ divided by $\sigma(T,c)$ (\eqref{ib135:mass}).
Then $Q_e=\mathcal M_e/\mathcal M_e(1)$ is the conditional probability of physical paths.
Let $h_i:[0,T]\to\mathbb R$ be absolutely continuous with $\dot h_i\in L^2(0,T)$, $h_i(0)=0$,
and, for bridges, $h_i(T)=0$. In this subsection, $D_i$ is the derivative of
$w\mapsto w+u h_i$ at $u=0$ transferred to physical paths, that is,
$D_{i_1}\cdots D_{i_k}F(\mathsf Gw)=\partial_{u_1}\cdots\partial_{u_k}F(\mathsf G(w+\sum_{j=1}^ku_jh_{i_j}))|_{u=0}$.
The physical displacement at one point is $\sigma(t,X_t)h_i(t)$.
With $\varepsilon_+=1$ and $\varepsilon_-=-1$, let
\begin{equation}\label{hi136:B}
 \mathcal B_i(\Psi)=\frac1{\mathcal M_e(1)}
 \sum_{\eta=\pm}\varepsilon_\eta\int_0^T h_i(r)\nu_e^\eta(r)
 \mathbb{E}\big[\Psi(X^{a,z}_{[0,r]}\oplus_r X^{z,e}_{[r,T]})\big]dr,
 \quad z=g^\eta(r).
\end{equation}
The laws of the two pieces and the contact masses are given by \eqref{ib135:weight} and
\eqref{ib135:pieces}. Here $\lambda_e^\eta(r)\,dr$ is the contact mass under the Brownian law
in the transformed coordinate, and $\nu_e^\eta(r)\,dr=c_e m_Lm_R\lambda_e^\eta(r)\,dr$ is the
unnormalized contact mass of physical paths. The quantities $m_L,m_R$ are the expectations, on
each piece, of the positive weights multiplying the left and right pieces at the contact time
$r$. When a weight on physical paths takes $w$ as its argument, it is evaluated after
returning the glued whole path to the $\mathsf s$ coordinate.
\par Writing $\mathbb W_{\rm L},\mathbb W_{\rm R}$ for the laws of the pieces and
$w\mapsto\varpi_{\rm L}(w),\varpi_{\rm R}(w)$ for the weights multiplying them,
$m_L=\int_{\PathSp{[0,r]}}\varpi_{\rm L}(w)\mathbb W_{\rm L}(dw)$ and
$m_R=\int_{\PathSp{[r,T]}}\varpi_{\rm R}(w)\mathbb W_{\rm R}(dw)$, and the expectation of the product of the
two independent pieces is $m_Lm_R$.
\end{defn}

\begin{thm}[One-contact formula of arbitrary order for general diffusions between two curves]\label{thm:B-higher}\label{hi136:one}
We use Assumption~\ref{hi136:sa}, Definition~\ref{hi136:sn} and
\eqref{hi136:L}--\eqref{hi136:B}. Let $F\in C_b^m(C([0,T];\mathbb R);\mathbb R)$, that is, its
Fr\'echet derivatives up to order $m$ are bounded and continuous; this includes restrictions
of elements of $C_b^m(L^2((0,T),dt;\mathbb R);\mathbb R)$ by $w\mapsto [w]_{L^2(0,T)}$.
For all $i=1,\ldots,m$, let $h_i$ be absolutely continuous with $\dot h_i\in L^2(0,T)$,
$h_i(0)=0$, and, for bridges, $h_i(T)=0$; it is not required that
$\operatorname{supp}h_i\cap\operatorname{supp}h_j$ be empty.
Let $\mathsf A_k=\{1,\ldots,k\}$, $\mathsf A_0=\varnothing$ and $h^{(u)}=\sum_{i=1}^m u_i h_i$
($u=(u_1,\ldots,u_m)\in\mathbb R^m$). Let $I_i(w)=\int_0^T\dot h_i(t)dw_t$ and
$C_{ij}=\int_0^T\dot h_i(t)\dot h_j(t)dt$. Then
\begin{align}
 \mathcal P^{\rm Bell}_{\mathsf A}(w)&=\left.\partial_{\mathsf A}\exp\!\left\{\sum_{i=1}^m u_i I_i(w)
 -\tfrac12\sum_{i,j=1}^mu_i u_j C_{ij}+\ell^\beta(w-h^{(u)})-\ell^\beta(w)\right\}\right|_{u=0},\label{hi136:bell}\\
 Q_e(D_1\cdots D_m F)&=Q_e(F\mathcal P^{\rm Bell}_{\mathsf A_m})+
 \sum_{j=1}^m \mathcal B_j(\mathcal P^{\rm Bell}_{\mathsf A_{j-1}}D_{j+1}\cdots D_m F).
 \label{hi136:oneeq}
\end{align}
Here $\partial_{\mathsf A}$ is the partial derivative once in each $u_i$ ($i\in\mathsf A$),
and $\mathcal P^{\rm Bell}_\varnothing=1$. In the interior, $I_i$ is the integral under the
reference Brownian law, and, on contact paths, it is the version given by the centering below.
The empty derivative is the identity operator.
In particular, with $S_i=I_i-D_i \ell^\beta$ (the derivatives of $\ell^\beta$ are taken in the
transformed coordinate),
\begin{align}
 Q_e(D_1D_2F)
 &= Q_e\big[F(S_1S_2-C_{12}+D_1D_2\ell^\beta)\big]
     +\mathcal B_1(D_2F)+\mathcal B_2(S_1F).\label{hi136:second}
\end{align}
For centering with respect to the probability $Q_e=\mathcal M_e/\mathcal M_e(1)$, every $F$ on
the right-hand side may be replaced by $F-Q_e(F)$; then the interior term becomes the
covariance of $F$ and $\mathcal P^{\rm Bell}_{\mathsf A_m}$.
\end{thm}
\begin{proof}
For two derivatives,
$\partial_1\partial_2 e^g=e^g((\partial_1g)(\partial_2g)+\partial_{12}g)$.
Also for three or more, if the labels are grouped according to which derivatives act on the
same $g$, each term is counted exactly once. The weights obtained by differentiating the
exponential below collect this product rule into a single function.
We then show separately that these weights can also be integrated on contact paths.
\par
For example, the partitions of three labels are the five $\{123\}$, $\{1\}\{23\}$,
$\{2\}\{13\}$, $\{3\}\{12\}$ and $\{1\}\{2\}\{3\}$ ($\{12\}$ abbreviates $\{1,2\}$).
The Bell polynomial appearing in derivatives of exponentials is the polynomial obtained by
multiplying, for each of these partitions, the derivatives of $g$ over the blocks and summing
all of them.
\par An example at second order of the polynomials appearing when an exponential is
differentiated is
$e^{-g}\partial_1\partial_2e^g=(\partial_1 g)(\partial_2g)+\partial_1\partial_2g$; the two
terms correspond to the partitions $\{\{1\},\{2\}\}$ and $\{\{1,2\}\}$.
\par

We first treat the case where all $h_i$ are smooth. Integration by parts gives $I_i$ in terms of both
endpoint evaluations and an ordinary time integral, $I_i(w)=\dot h_i(T)w_T-\dot h_i(0)w_0-\int_0^T\ddot h_i(t)w_t\,dt$.
On the closed band, the paths, the weights and the required directional derivatives are
bounded. Theorem~\ref{ib135:fi} can be applied to
$\mathcal P^{\rm Bell}_{\mathsf A_{j-1}} D_{j+1}\cdots D_mF$ (the extensions and cutoffs are
made to coincide near the band). In particular, after extending the spatial coefficients, compose each scalar $I_i$ with a smooth bounded function with bounded derivative that agrees with the identity on a neighborhood of its bounded range on the closed band. This gives a bounded test with bounded continuous first derivative, without a cutoff in the path norm. More precisely, in the transformed coordinate the test is the product of the truncated polynomial weight and $D_{h_{j+1}}\cdots D_{h_m}(F\circ\mathsf G)$. One more derivative uses at most $j$ derivatives of $\ell^\beta$ and $m-j+1$ of $F\circ\mathsf G$. Compose with a bounded extension obtained by a smooth cutoff of the coordinate map $x\mapsto\mathsf s(\cdot,x(\cdot))$ to test on physical paths. Only one continuous spatial derivative of this last map is needed.
Let $\mathcal E^{\rm Bell}(u,w)$ be the exponential in \eqref{hi136:bell}.
Since $D_{h_j}I_i=C_{ij}$ and $h^{(u)}=\sum_{i=1}^m u_i h_i$,
\begin{align*}
 \partial_{u_j}\log\mathcal E^{\rm Bell}&=I_j-\sum_{i=1}^m u_i C_{ij}-D_{h_j}\ell^\beta(w-h^{(u)}),\\
 D_{h_j}\log\mathcal E^{\rm Bell}&=\sum_{i=1}^m u_i C_{ij}+D_{h_j}\ell^\beta(w-h^{(u)})-D_{h_j}\ell^\beta(w).
\end{align*}
Since the sum of the two equals $S_j=I_j-D_{h_j}\ell^\beta(w)$, we have
$\partial_{u_j}\mathcal E^{\rm Bell}=S_j\mathcal E^{\rm Bell}-D_{h_j}\mathcal E^{\rm Bell}$.
Hence
$\mathcal P^{\rm Bell}_{\mathsf A_j}=S_j\mathcal P^{\rm Bell}_{\mathsf A_{j-1}}-D_j\mathcal P^{\rm Bell}_{\mathsf A_{j-1}}$,
and moving the derivatives of products to the other side and summing, we obtain
\eqref{hi136:oneeq} (General Lemma~\ref{lem:iteration}).
For example, for $|\mathsf A|\ge2$, the mixed derivative of the logarithm is
$(-1)^{|\mathsf A|}D_{\mathsf A}\ell^\beta$, with $-C_{ij}$ added only when
$\mathsf A=\{i,j\}$. Here $D_{\mathsf A}\ell^\beta$ is the sum of the term obtained by
multiplying the terminal spatial derivative of $\mathcal U_\beta$ by
$\prod_{i\in\mathsf A}h_i(T)$ and
$-\int_0^T\partial_y^{|\mathsf A|}\mathcal V_\beta(t,w_t)\prod_{i\in\mathsf A}h_i(t)dt$.
This determines the signs at second order.
The two formulae actually added at second order are
\begin{align*}
 Q_e(D_1 D_2 F)&=Q_e(S_1 D_2 F)+\mathcal B_1(D_2 F),\\
 Q_e(S_1 D_2 F)&=Q_e((S_2S_1-D_2S_1)F)+\mathcal B_2(S_1F),
\end{align*}
where $D_2S_1=C_{12}-D_2D_1\ell^\beta$. For $F=1$,
$Q_e(S_1S_2-C_{12}+D_2D_1\ell^\beta)=-\mathcal B_2(S_1)$.
Subtracting $Q_e(F)$ times this identity and the term $-C_{12}$ of the interior weight are two
separate computations. The versions on the boundary used at general orders are constructed
below.

The $I_i$ of the one-contact iteration are first defined pathwise for smooth $h_i$.
They are extended to general $\dot h_i\in L^2(0,T)$ by the moment estimates integrated over
contact times shown below. The averages of the pieces below are taken under the laws with the
contact time and endpoints specified, and the dependence on the lengths of the pieces is
tracked. Next, we construct versions of the integrals on contact paths.
Reversing the pieces in time as needed, we take the distance to the contacted wall.
The flat reference piece $\varrho$ is the BES(3) bridge $0\to d$ of length $q>0$, or the
Brownian meander started at $0$. The former can be realized as
$\varrho_u=|B_u-(u/q)B_q+(u/q)d e_1|$ with a three-dimensional standard Brownian motion $B$
and $e_1=(1,0,0)$. The latter is the law obtained by mixing the terminal radius $d>0$ of the
same bridge with density $(d/q)\exp(-d^2/(2q))$ (Fact~\ref{fact:FI-BL}).
Let $\bar\varrho(u)=\mathbb{E}[\varrho_u]$, $0\le u\le q$, and, first for smooth $f$,
\begin{equation}\label{hi136:center}
 \int_0^q f(u)\,d\varrho_u
 =\int_0^q f(u)\,d(\varrho_u-\bar\varrho(u))+\int_0^q f(u)\bar\varrho'(u)\,du .
\end{equation}
The first term extends by continuity from smooth integrands to $L^2(0,q)$, with values in every finite $L^k$ for $k\ge1$.
Indeed, by Fact~\ref{fact:FI-BL}, the exponential moments $\mathbb{E}[\exp(v I^{\rm cen}(f))]$ of
the centered integral $I^{\rm cen}(f)=\int_0^q f(u)\,d(\varrho_u-\bar\varrho(u))$ are at most
$\exp(v^2\|f\|_2^2/2)$ for any $v\in\mathbb R$. For the second term, integration with respect
to the contact time is also used.

The distance from the origin of three-dimensional Brownian motion is called the
three-dimensional Bessel process. For the bridges used here, the three-dimensional terminal
vector is fixed first and then the norm is taken. For $0<u<q$, the variance of each coordinate
is $u-u^2/q$, so that the computation of the mean radius reduces to an ordinary
three-dimensional normal integral.
\par For example, for the three-dimensional Brownian motion $B=(B^1,B^2,B^3)$ started at the
origin, $R_t=((B_t^1)^2+(B_t^2)^2+(B_t^3)^2)^{1/2}$ is its distance process.
\par
The meander is the nonnegative Brownian path piece used here, and in the text it is specified
by the law mixing the terminal radius $d$. Setting $u=d^2/(2q)$, this mixing density satisfies
$\int_0^\infty (d/q)e^{-d^2/(2q)}\,dd=\int_0^\infty e^{-u}du=1$.
From the exponential upper bound obtained by the cited Brascamp--Lieb comparison,
$P(|I^{\rm cen}(f)|>x)\le2e^{-x^2/(2b^2)}$ follows when $b=\|f\|_2>0$.
Indeed, for the upper side, $P(e^{vI^{\rm cen}}>e^{vx})\le\exp(v^2b^2/2-vx)$ with $v=x/b^2$,
and, for the lower side, the same estimate is used for $-I^{\rm cen}$.
Integrating $p\int_0^\infty x^{p-1}P(|I^{\rm cen}|>x)dx$, all finite moments are bounded.
\par

\emph{Identification of the side with the singularity.}
The mean $\bar\varrho(u)$ of the bridge is the expectation of the norm of
$(u/q)d e_1+\sqrt{u(q-u)/q}\,N_3$, where $N_3$ is a standard three-dimensional normal vector
(since the initial point is the origin, the direction of the terminal vector can be fixed).
Writing $\mathsf N_3(\mu,v)=\mathbb{E}|\mu+\sqrt v N_3|$, we have
$|\nabla_\mu\mathsf N_3|\le1$ and $\partial_v\mathsf N_3=\mathbb{E}[|\mu+\sqrt vN_3|^{-1}]$.
The latter follows from the heat equation for the normal density and $\Delta |x|=2/|x|$, the
error from removing a small ball around the origin vanishing.
For a uniform point $rU$ on the sphere of radius $r>0$,
$\mathbb{E}[|\mu+rU|^{-1}]=1/\max(|\mu|,r)$ ($U\cdot\mu/|\mu|$ is uniformly distributed on $[-1,1]$).
Hence $\partial_v\mathsf N_3\le\min(1/|\mu|,C/\sqrt v)$.
For $u\le q/2$ we use $v=u(q-u)/q\ge u/2$, and for $u\ge q/2$ we use $|\mu|\ge d/2$.
As a result,
\[
 |\bar\varrho'(u)|\le d/q+C/\sqrt u+2/d\qquad(0<u<q,\ d>0).
\]
This $d$ is the distance in transformed coordinates from the fixed interior endpoint to the contacted wall at the endpoint
time, independent of the length of the piece.
For the meander mix the preceding bridge bound against the density
$(d/q)e^{-d^2/(2q)}$ on $d>0$. Substitution of $d=\sqrt q\,z$ shows
that the mean of $d/q+2/d$ is $3\sqrt{\pi/(2q)}$.
The resulting integrable bound in $u$ permits integration of the bridge
mean derivatives and gives $|\bar\varrho'(u)|\le C/\sqrt u$. Hence, in both cases, the singularity $u^{-1/2}$ lies, in
the original time, only on the side of the contact time $r$.

\emph{Averaging over contact times.}
Extend any $f\in L^2(0,T)$ in the original time by zero, and let
\begin{equation}\label{hi136:average}
 \mathcal A_f(r)=\int_0^T\frac{|f(t)|}{\sqrt{|r-t|}}dt,\qquad
 \|\mathcal A_f\|_{L^v(0,T)}\le C_{T,v}\|f\|_{L^2(0,T)}
 \quad(2\le v<\infty).
\end{equation}
Indeed, the function equal to $|t|^{-1/2}$ for $0<|t|<T$ and zero otherwise belongs to
$L^b(\mathbb R,dt)$ ($1/b=1/2+1/v$), and Young's inequality for convolutions is used with this
kernel. Hence the absolute value of the mean term of a bridge piece is at most
$(d/\sqrt q+2\sqrt q/d)\|f\|_2+C \mathcal A_f(r)$, and that of a piece with free terminal
point is at most $C \mathcal A_f(r)$. This is finite for almost every $r$, and there is no
need to take suprema over $r$. In the transformed coordinate write $t=r+\theta u$, with $\theta=-1$ on the left and $\theta=1$ on the right. Put $q_{-1}=r$, $q_1=T-r$ and $\varrho_\theta(u)=\varepsilon_\eta(g^\eta_{\mathsf s}(t)-w_t)$.
For smooth $f$, reversing the left piece gives
\[ I(f)=\int_0^T f(t)\dot g^\eta_{\mathsf s}(t)\,dt-\varepsilon_\eta\sum_{\theta=\pm1}\theta\int_0^{q_\theta} f(r+\theta u)\,d\varrho_\theta(u). \]
The curve term is at most $\|f\|_2\|\dot g^\eta_{\mathsf s}\|_2$.
We extend this sum from smooth $f$ by the estimates below and set $I_i=I(\dot h_i)$.

\emph{Integrability of products.}
If the two pieces are integrated after multiplying by the unnormalized contact mass, the
denominators conditioned on the opposite wall cancel. For the exponential weight of one wall,
the velocity $(g^\eta_{\mathsf s})'\in L^{p_0}$ is used.
Let $q=q_\theta$, $v(u)=\varepsilon_\eta\theta\dot g^\eta_{\mathsf s}(r+\theta u)$ and put
$M_v(w)=\exp\{\int_0^q v\,dw-\|v\|_2^2/2\}$ and $a_q=\int_0^q v(u)\,du$.
For a free Brownian bridge $B^{0,d}$ from $0$ to $d$ of length $q$, Gaussian integration gives
$\mathbb{E} M_v(B^{0,d})=\exp\{d a_q/q-a_q^2/(2q)\}$.
Apply the normalization proved after Fact~\ref{fact:FI-BL} in Appendix~\ref{app:facts-FI} to the transformed walls.
They retain positive separation and $W^{1,p_0}$ regularity under restriction, reversal and rescaling.
The prescribed outer endpoints remain interior.
Apart from the free heat kernels and the common factor $1/2$, the piece measures in Fact~\ref{fact:FI} are
\[
 \frac{2d}{q}\frac{M_v(\varrho)}{\mathbb{E} M_v(B^{0,d})}\,\mathbf1_{E_{\rm opp}}\,dP_{\rm BES},\qquad
 \sqrt{\frac{2}{\pi q}}\,M_v(\varrho)\,\mathbf1_{E_{\rm opp}}\,dP_{\rm mea}
\]
for a pinned and a free end, respectively.
Here $P_{\rm BES}$ and $P_{\rm mea}$ are the flat reference laws and $E_{\rm opp}=\{\varrho_u\le(g^+_{\mathsf s}-g^-_{\mathsf s})(r+\theta u),\ 0\le u\le q\}$.
The mass of this event under the tilted law cancels its conditioning denominator.

Since $\|v\|_{p_0}\le\|\dot g^\eta_{\mathsf s}\|_{p_0}$, H\"older's inequality and the bridge estimate
$|\bar\varrho'(u)|\le d/q+C/\sqrt u+2/d$ give
\[
 \begin{aligned}
 |a_q|&\le Cq^{1-1/p_0},\qquad \|v\|_2^2\le Cq^{1-2/p_0},\\
 \left|\int_0^q v(u)\bar\varrho'(u)\,du\right|
 &\le C(dq^{-1/p_0}+q^{1/2-1/p_0}).
 \end{aligned}
\]
The constants may depend on the fixed endpoint distance $d>0$ and on $T$.
By Fact~\ref{fact:FI-BL} applied to $2v$, we obtain
$\|M_v(\varrho)\|_2/\mathbb{E}[M_v(B^{0,d})]\le C\exp(Cd q^{-1/p_0})$.
For the meander use $|\bar\varrho'(u)|\le C/\sqrt u$ instead.
This gives uniformly bounded moments of $M_v$ of every finite positive order.
Moreover, even if finite moments of $I(f)$ are
inserted, the Cauchy--Schwarz inequality and Gaussian exponential estimates can be used for
the centered terms, and the only remaining growth is a finite power of the mean terms obtained
above. For short bridge pieces touching the initial endpoint or the specified terminal point,
the factor $e^{-c/q}$ of the free kernel absorbs all inverse powers of $q$ and
$\exp(Cd q^{-1/p_0})$. The contact density of short pieces with a free terminal point is at
most $C(T-r)^{-1/2}$, and there is no mean term $d/\sqrt q$.
The exponential \eqref{hi136:L} transferring to the diffusion is bounded on the closed band.
In particular, for the transformed two curves, for each $1\le k<\infty$,
\begin{align}
 &\sum_{\eta=\pm}\int_0^T\nu_e^\eta(r) \mathbb{E}_{r,\eta}|I(f)|^k\,dr\notag\\
 &\quad\le C_k\int_0^T(1+(T-r)^{-1/2})
          (\|f\|_2^k+\mathcal A_f(r)^k)\,dr
 \le C_k'\|f\|_2^k ,\label{hi136:moment}
\end{align}
where $\mathbb{E}_{r,\eta}$ is the glued expectation of \eqref{hi136:B}.
The last inequality follows from $(T-r)^{-1/2}\in L^{3/2}(0,T)$ and \eqref{hi136:average}
(with exponent $3k$). This is also the result of applying General Lemma~\ref{lem:J-average}
with $p=2$, $q=k$, $a=3/2$, output exponent $3k$ of the convolution,
$K(v)=\mathbf1_{(-T,T)\setminus\{0\}}(v)|v|^{-1/2}$ and $\rho(r)=1+(T-r)^{-1/2}$.
Let $\nu_u(dw)=\sum_{\eta=\pm}\nu_e^\eta(u)\mathcal L_{u,\eta}(dw)$, where
$\mathcal L_{u,\eta}$ is the glued probability law of the two pieces. This is a Borel kernel on $C([0,T];\mathbb R)$. Indeed, rescale each piece to unit time and displace the contact endpoint inward in transformed coordinates by $\delta_n\downarrow0$ below the minimum band width. The laws before conditioning are realized using a fixed unit Brownian bridge or Brownian motion by scaling and translation. The closed-band event in Fact~\ref{fact:FI} is Borel in the path and $u$ since both signed wall distances, taken positive inside, must be nonnegative at every rational time in the rescaled interval. Its probability is positive by the support of the free laws around continuous paths strictly inside the band. Thus the conditioned laws are kernels, as are their pointwise weak limits by Fact~\ref{fact:FI}, tested against bounded continuous functions. Weighting, transforming and gluing preserve measurability. With Borel versions of the contact densities this gives a measurable $\nu_u$. The same one-wall estimates with test $1$ give $\nu_u(E)\le C(1+(T-u)^{-1/2})$, where $E=C([0,T];\mathbb R)$. For smooth $f$, integration by parts on the transformed path gives a measurable integral linear in $f$.
Since the pointwise upper bounds of the unnormalized moments obtained above verify
\eqref{j229:avginput}, the closure of the linear integrals can also be justified by that
lemma. The constants depend on the order, $T$, the fixed interior endpoints and curves, their
$W^{1,p_0}$-norms and the weights of the diffusion on the band, but not on $f$.

We then approximate all $h_i$ smoothly in $H^1$, preserving the specified endpoint conditions.
The $h_i$ themselves converge uniformly, and the interior $I_i$ converge in all finite moments
under the reference Gaussian law. On contacts, \eqref{hi136:moment} is used for the velocities
of the differences, and H\"older's inequality is used for finite products. To fix simultaneous versions, take a common subsequence of the uncut smooth integrals $I_{i,n}$ converging almost everywhere for the finite measure $\mathbb W_e+\mathcal S_\#(\int_0^T\nu_u\,du)$, where $\mathcal Sx=\mathsf s(\cdot,x(\cdot))$ on the physical band. Indeed, the two $L^2$ estimates make these same smooth integrals Cauchy for the sum. Their limit also represents the interior integral after restriction and weighting, by absolute continuity. On the Borel set of convergence define $I_i$ by these limits and set it to zero elsewhere. By integration by parts, translating $w$ by $\sum_{j=1}^m u_jh_j$ adds $\sum_{j=1}^m u_j\int_0^T\dot h_{i,n}\dot h_j\,dt$ to $I_{i,n}(w)$. Hence the convergence set is invariant under every such translation and $D_j I_i=C_{ij}$ there.
In this limit, \eqref{hi136:oneeq} follows. Since derivatives of positive order of constants
vanish, applying the same formula to $F-Q_e(F)$ gives the last assertion.
\end{proof}

\section{Additional contact results and examples}\label{supp:contact-results}
\subsection{Examples of boundary endpoint laws}
\begin{rem}[Boundary endpoints and the kernel product representation]\label{lit:ends}
Assumption~\ref{as:law}(ii) concerns a limit of probability measures. Assumption~\ref{as:kernelproduct} identifies its finite-dimensional distributions using the entrance and exit factors of Definition~\ref{def:factors}. The following examples illustrate the distinction.

\emph{Free terminal point.} Take $G(t)=D$, $b(t,x)=0$ and $\sigma(t,x)=I_d$. Garbit~\cite{Garbit09} treats survival up to a fixed time for Brownian motion in a co-regular open set satisfying his local geometric condition at $a$. For clarity we restrict to a convex domain with $C^2$ boundary near $a$, retaining co-regularity. Here co-regularity means that Brownian motion started at each $z\in\partial D$ visits $\mathbb R^d\setminus\overline D$ at arbitrarily small positive times. See also Riabov~\cite[Theorem~1.1 and the introduction]{Riabov2021}, who considers this convex subclass. The weak entrance limit, after Brownian scaling, is
\[
 D\ni a_n\to a\in\partial D
 \quad\Longrightarrow\quad Q^{a_n,\star}_{[0,T]}\Rightarrow Q^{a,\star}_{[0,T]} .
\]
This illustrates Case 1 of Proposition~\ref{prop:law-NS}. The limit alone does not give the normal derivative in Definition~\ref{def:factors}.

\emph{One or two prescribed boundary endpoints.} Uribe Bravo~\cite[Theorem 1]{UB14} proves weak continuity in both nonnegative endpoints for bridges of a L\'evy process conditioned to stay positive under his conditions (K) and (R). We restrict to standard Brownian motion on $G(t)=(0,\infty)$. For $a_n,c_n>0$ the factors of the positive Doob transform cancel in the bridge ratios. Thus, with $a,c\ge0$,
\[
 (a_n,c_n)\to(a,c)\quad\Longrightarrow\quad
 Q^{a_n,c_n}_{[0,T]}\Rightarrow Q^{a,c}_{[0,T]} .
\]
In the Brownian case of the stable-process normalization of Caravenna and Chaumont~\cite[Section 6, (6.8)--(6.10)]{CC13}, the density relative to $y^2\,dy$ is $\kG(s,x;t,y)/(xy)$ for $x,y>0$. In the notation of this paper the composition rule becomes
\[
 \frac{\kG(0,a;T,c)}{ac}
 =\int_0^\infty\frac{\kG(0,a;t,x)}{ax}
             \frac{\kG(t,x;T,c)}{xc}\,x^2\,dx\qquad(a,c>0).
\]
To check the endpoint normalization directly, put $p_t(x)=(2\pi t)^{-1/2}\exp(-x^2/(2t))$. By reflection $\kG(0,a;t,x)=p_t(x-a)-p_t(x+a)$. Differentiating and integrating the product of the resulting factors gives
\[
 \rhoF 0(t,x)=\frac{2x}{t}p_t(x),\qquad
 \rhoB 0(t,x)=\frac{2x}{T-t}p_{T-t}(x),\qquad
 \mathcal Z_{0,0}=\lim_{a,c\downarrow0}\frac{\kG(0,a;T,c)}{ac}
 =\frac{2p_T(0)}{T}.
\]
The intermediate factors $x^2$ cancel the two divisors $x$ at each observation in \eqref{eq:kernelproduct}. This calculation uses the Brownian normalization specifically.

\emph{Two moving curves.} Ishitani and Nishino~\cite[Lemmas 3.1--3.2 and Theorems 3.1, 3.2 and 3.4]{IshitaniNishino2025} perturb two $C^2$ curves for a one-dimensional time-homogeneous diffusion. We give the fixed-curve interpretation for a smooth subclass. Take $T=1$, $G(t)=(g^-(t),g^+(t))$, $g^\pm\in C^2([0,1];\mathbb R)$ with positive separation. Strengthen their coefficient conditions by taking $d_{\mathrm W}=1$, $b(t,x)=b(0,x)$, $\sigma(t,x)=\sigma(0,x)$ with $b(0,\cdot),\sigma(0,\cdot)\in C_b^\infty(\mathbb R;\mathbb R)$ and $\inf_x\sigma(0,x)>0$. For $a=g^-(0)$, $a_n\downarrow a$ and $c_n\uparrow g^+(1)$ from the interior, the three limits are
\[
 \begin{aligned}
 Q^{a_n,c_n}_{[0,1]}&\Rightarrow Q^{a,g^+(1)}_{[0,1]},\\
 Q^{a_n,\star}_{[0,1]}&\Rightarrow Q^{a,\star}_{[0,1]},\qquad
 Q^{a_n,c}_{[0,1]}\Rightarrow Q^{a,c}_{[0,1]}\quad(c\in G(1)).
 \end{aligned}
\]
Here is why the two procedures have the same limits. In the Lamperti coordinate $\mathsf s(t,x)=\int_0^x\sigma(0,v)^{-1}\,dv$, let $\ell_n$ be affine with values at $0,1$ equal to the changes in the prescribed transformed endpoints. For a free terminal point take $\ell_n$ constant. Translating a Brownian bridge by $\ell_n$ changes just its endpoints, and the same holds for Brownian motion under constant translation. Thus in that coordinate one may subtract $\ell_n$ from both walls instead. Transforming these walls back gives admissible perturbations converging in $C^2$.
Explicitly, set $\Delta_0=\mathsf s(0,a_n)-\mathsf s(0,a)$. Take $\Delta_1=\mathsf s(1,c_n)-\mathsf s(1,g^+(1))$ for the upper terminal wall, $\Delta_1=0$ for a fixed interior endpoint and $\Delta_1=\Delta_0$ for a free endpoint. The perturbed walls $g_n^\pm$ satisfy
\[
 \ell_n(t)=(1-t)\Delta_0+t\Delta_1,\qquad
 \mathsf s(t,g_n^\pm(t))=\mathsf s(t,g^\pm(t))-\ell_n(t),\quad 0\le t\le1 .
\]
For the diffusion the Brownian laws carry a weight. With $\beta(\mathsf s(t,x))=b(0,x)/\sigma(0,x)-\partial_x\sigma(0,x)/2$ and $\mathcal U_\beta(y)=\int_0^y\beta(v)\,dv$, the Girsanov weight before normalization is, by It\^o's formula,
\[
 L(w)=\exp\left\{\mathcal U_\beta(w(1))-\mathcal U_\beta(w(0))
 -\tfrac12\int_0^1(\beta'+\beta^2)(w(t))\,dt\right\}.
\]
For a bridge the endpoint-dependent normalizing constant cancels upon conditioning. All bands lie in a common compact spatial interval. There $L(w+\ell_n)/L(w)\to1$ uniformly since $\|\ell_n\|_\infty\to0$. The normalized weights therefore give the same weak limit, since translation followed by the inverse coordinate changes paths by a uniformly vanishing amount. This comparison concerns Assumption~\ref{as:law}(ii), not the interior endpoint restriction in Theorem~\ref{thm:onecontact}(III).
\end{rem}

\paragraph{A corner endpoint and the normal derivative.}
For example, let $D=(0,1)^2$, $b=0$, $\sigma\sigma^{\mathsf T}=I_2$,
$a_\epsilon=(\epsilon,\epsilon)$ and $e=\star$. Writing $k$ for the killed kernel of the
interval $(0,1)$, we have, for $t>0$ and $y=(y_1,y_2)\in D$,
\[
 \frac{k_D(0,a_\epsilon;t,y)}{\epsilon^2}
 =\prod_{i=1}^2\frac{k(t;\epsilon,y_i)}{\epsilon}
 \ \longrightarrow\ \partial_x k(t;0,y_1)\,\partial_x k(t;0,y_2)>0 .
\]
By the independence of the coordinates and the weak convergence of the entrance laws on each
interval, the law conditioned on survival converges weakly to the product of the two entrance
laws. On the other hand, $\epsilon^{-1}k_D(0,a_\epsilon;t,y)\to0$, and this entrance factor at
the vertex cannot be expressed by the first-order normal derivative in
Definition~\ref{def:factors}. For interior initial and terminal points, the usual product of
killed kernels gives Assumption~\ref{as:kernelproduct} also on this square.

\subsection{Comparisons with exit distributions and moving-wall derivatives}
\begin{rem}[Exit distributions and the signed contact measure]\label{lit:exit}
Two comparisons explain different factors in \eqref{eq:contact}. First take $d\ge2$, $b(t,x)=0$, $\sigma(t,x)=I_d$ and $a\in G(0)$. Lee~\cite[Theorem~2(2)--(3)]{Lee21} considers a bounded connected domain with $C^3$ boundary transported by a $C^3$ velocity field uniformly Lipschitz in space on finite time intervals. In the common smooth setting of Assumption~\ref{as:smooth}(a),(b), restrict to such flows with smooth data. Replacing Lee's outward normal by $\nin$ gives
\[
 P_{0,a}(\tau^G_0\in dr,X_{\tau^G_0}\in dz)
 =\tfrac12\dnin\rhoF a(r,z)\,\mathcal H^{d-1}(dz)\,dr .
\]
Thus Lemma~\ref{lem:flux262} with $(\nin^{\mathsf T}\sigma\sigma^{\mathsf T}\nin)(r,z)=1$ recovers the Brownian density. The area measure is taken on $\partial G(r)$ at fixed $r$. To identify the position as well as the time, take a smooth test $\phi$ compactly supported in $(0,T)\times\mathbb R^d$. Stopped It\^o calculus gives
\[
 \mathbb E_{0,a}[\phi(\tau^G_0,X_{\tau^G_0});\,\tau^G_0<T]
 =\int_0^T\!\!\int_{G(r)}\rhoF a(r,x)
   (\partial_r+\tfrac12\Delta)\phi(r,x)\,dx\,dr .
\]
The boundary velocity term vanishes since $\rhoF a$ has zero trace. Green's formula and the heat equation leave precisely the integral of $\phi$ against the displayed exit law. Tests of time alone determine only its time marginal.

Next take $d=d_{\mathrm W}=1$, $G(t)=(-\infty,g^+(t))$, $a<g^+(0)$ and $e=\star$. Liang and Borovkov~\cite{LB25} treat time-inhomogeneous diffusions below a $C^2$ upper boundary under their regularity and nondegeneracy conditions. For this comparison take the smaller class $b,\sigma\in C_b^\infty([0,T]\times\mathbb R;\mathbb R)$, $\inf_{t,x}\sigma(t,x)>0$, $g^+\in C^\infty([0,T];\mathbb R)$ and $h\in C_c^\infty((0,T);\mathbb R)$. Write $G_\epsilon(t)=(-\infty,g^+(t)+\epsilon h(t))$. We prove the following boundary formula directly on this subclass:
\[
 \left.\frac{d}{d\epsilon}
 P_{0,a}(K(G_\epsilon))\right|_{\epsilon=0}
 =\int_0^T h(r)\,\dnin\rhoB\star(r,g^+(r))\,P_{0,a}(\tau^G_0\in dr).
\]
A change of drift to $b(t,y)-\epsilon h'(t)$ at fixed spatial arguments preserves the local variance at $y$, so it does not generally give the law of $X-\epsilon h$. In particular, for $\sigma(t,x)=2+\tanh x$, at a translated position $y$ the quadratic variation rate is $(2+\tanh(y+\epsilon h(t)))^2$, which differs from $(2+\tanh y)^2$ whenever $\epsilon h(t)\ne0$. Put $D=\partial_t+b\partial_x+\tfrac12\sigma^2\partial_{xx}$ and choose $s<T$ after the support of $h$. Up to $s$ the required derivatives of $\rhoB\star$ are bounded by interior and boundary parabolic estimates for $D\rhoB\star=0$ with zero boundary values. The estimates are uniform by flattening the smooth wall and using fixed-radius interior cylinders away from it, since $0\le \rhoB\star\le1$. Put $Z=X-\epsilon h$ and let $\tau_\epsilon$ denote its first hit of $g^+$, with value $\infty$ if there is no hit. Its space-time operator $D_\epsilon$ uses $b(t,y+\epsilon h)-\epsilon h'$ and $\sigma^2(t,y+\epsilon h)$ at $y$. Thus
\[
 \begin{aligned}&D_\epsilon(\rhoB\star+\epsilon h \partial_x\rhoB\star)\\
 &\quad =\epsilon\big[(h b_x-h^{\prime})\partial_x\rhoB\star+\tfrac12 h(\sigma^2)_x \partial_{xx}\rhoB\star+D(h\partial_x\rhoB\star)\big]+O(\epsilon^2)
 =O(\epsilon^2)\end{aligned}
\]
uniformly, by differentiating $D\rhoB\star=0$. Stopped It\^o calculus at $s\wedge\tau_\epsilon$ and the Markov property at $s$ give
\[
 P_{0,a}(K(G_\epsilon))=\rhoB\star(0,a)
 -\epsilon \mathbb{E}_{0,a}[h(\tau_\epsilon)\partial_x\rhoB\star(\tau_\epsilon,g^+(\tau_\epsilon));\,\tau_\epsilon\le s]+O(\epsilon^2).
\]
The hit times capped at $s$ converge almost surely. Indeed there is positive clearance before each strictly earlier time, and immediately after a hit before $s$ the martingale part of the gap takes both signs beyond any linear drift bound by the Brownian time change and uniform ellipticity. Since $h$ vanishes near $s$, bounded convergence and $\dnin=-\partial_x$ give the formula. In \eqref{eq:split262} the direction $\mathsf V(r,z)=h(r)$ instead contributes $-h(r)/\mathcal Z_{a,\star}$ in front of the same derivative and exit law. Moving the wall up and translating the path up have opposite signs. This compares the factors only: the one-sided unbounded domain falls outside the bounded smooth setting of (I) and the two-curve setting of (III).

\emph{An interior term for state-dependent coefficients.}
The boundary formula just proved must be distinguished from differentiating the auxiliary function in~\cite{LB25} (preprint arXiv:2401.16787v3, (3.2)). In the notation of that paper, set
\[
 \psi(t)=-\mathbb E_{0,a}
 [\partial_x\rhoB\star(t,X_t);\,\tau^G_0>t].
\]
The spatial derivative does not generally solve the same backward equation. Differentiating that equation gives
\[
 D(\partial_x\rhoB\star)=-\mathcal C_{b,\sigma},\qquad
 \mathcal C_{b,\sigma}(t,x)=
 \left(b_x\partial_x\rhoB\star+
 \tfrac12(\sigma^2)_x\partial_{xx}\rhoB\star\right)(t,x).
\]
Apply It\^o's formula to $h\partial_x\rhoB\star$ up to $s\wedge\tau^G_0$. The stochastic integral has mean zero by the bounds above. Since $h(0)=h(s)=0$, we obtain
\[
 \begin{aligned}
 -\int_0^T h'(t)\psi(t)\,dt
 &=\int_0^T h(t)\partial_x\rhoB\star(t,g^+(t))
                    \,P_{0,a}(\tau^G_0\in dt)\\
 &\quad+\int_0^T h(t)\,\mathbb E_{0,a}
 [\mathcal C_{b,\sigma}(t,X_t);\,\tau^G_0>t]\,dt .
 \end{aligned}
\]
The second term in this distributional identity cannot in general be omitted. It vanishes for coefficients depending only on time. For a strict example take $b(t,x)=\tanh x$, $\sigma(t,x)=1$, $g^+(t)=0$, $a<0$ and nonzero $h\ge0$ as above. Order preservation for solutions driven by the same Brownian motion implies $\partial_x\rhoB\star\le0$. At each $0<t<T$ the derivative is strictly negative on some open interval since survival is positive inside and zero at the wall. The surviving law charges every such interval by equivalence to Brownian motion with the same start (the drift is bounded). As $b_x>0$, the second integral is strictly negative. Consequently the derivative of the survival probability equals the negative of the first integral alone, not in general $\int_0^T h'(t)\psi(t)\,dt$.
\end{rem}

\subsection{Product faces and changes of spatial coordinates}
\begin{cor}[Contact with faces of smoothly moving rectangular boxes and laws with corners as endpoints]\label{cor:product-faces}
Let $G(t)=\prod_{k=1}^d I_k(t)$ with $I_k(t)=(l_k(t),u_k(t))$, where
$l_k,u_k\in C^\infty([0,T])$ and $\min_{t\in[0,T]}(u_k(t)-l_k(t))>0$.
Let $X$ have independent standard Brownian coordinates. The process starts from
$a\in\overline{G(0)}$, and its terminal point is free or specified to be
$c\in\overline{G(T)}$. Let $h_i\in C_c^\infty((0,T);\mathbb R^d)$.
Then the conditioned law $Q$ exists, and the first-order and arbitrary-order formulae
\eqref{eq:first} and \eqref{eq:higher} hold for every $m\ge1$ and
$F\in C_b^m(C([0,T];\mathbb R^d);\mathbb R)$. The scores and the boundary functionals are as
follows.

Let $Q_k$ be the conditioned law of the $k$th coordinate, $\lambda_i^k(dr,dz_k)$ the
one-dimensional contact measure for the direction $h_i^k$, and $Q^k_{r,z_k}$ the law of its
contact paths (apply Theorem~\ref{thm:onecontact}(I) to $I_k$).
Let $Q=\bigotimes_k Q_k$ and $S_i(w)=-\sum_{k=1}^d\int_0^T(h_i^k)''(t)w_k(t)\,dt$, and use
\eqref{eq:weights}. For bounded measurable $H$, the terms in \eqref{eq:first} and
\eqref{eq:higher} integrated with respect to the $i$th contact measure are given by
\[
 \sum_{k=1}^d\int_{(0,T)\times\mathbb R}
 \mathbb{E}_{Q_1\otimes\cdots\otimes Q^k_{r,z_k}\otimes\cdots\otimes Q_d}[H]\,
             \lambda_i^k(dr,dz_k).
\]
The intermediate contact positions belong to the open faces.
Multiplying by the densities of the other coordinates at time $r$, the integral over positions
on the open faces becomes an integral with respect to $\mathcal H^{d-1}$.
When $q$ faces meet at the initial point or at the specified terminal point, the kernels at
that end are normalized by the product of the distances to the walls in the corresponding
coordinates.
\end{cor}
\begin{proof}
The killed kernel for interior points is the product of the coordinate kernels, and the
survival condition is the intersection of the coordinatewise survival events.
Hence the conditioned laws for interior approximations are products of the coordinate laws.
For the smooth moving map of each interval we can take $(t,v)\mapsto l_k(t)+(u_k(t)-l_k(t))v$.
By Lemma~\ref{lem:smooth-sufficient}, the entrance and exit factors exist for each coordinate,
and the path laws converge weakly. Products of finitely many measures also converge weakly
(tightness follows from products of compact sets of the coordinates, and the limit is
identified by product functions). For a kernel joining an approximating endpoint to an interior point over a
positive time interval, divide each coordinate kernel approaching a wall by the
distance of that coordinate to the wall. Its limit is the one-dimensional inward
normal derivative at that wall. The other coordinate kernels converge to their
interior values. Multiplying gives the asserted normalization at either end. The speeds of the coordinates in the approaching
directions need not be equal.

Fixing the paths of the other coordinates, we apply the first-order formula of
Theorem~\ref{thm:onecontact}(I) to the $k$th coordinate.
Using $D_{h_i}F=\sum_{k=1}^d D_{h_i^k e_k}F$ ($e_k$ is the $k$th standard basis vector), averaging
with respect to the product measure and summing, we obtain the desired first-order formula.
Each $Q_l$ stays in its interval simultaneously at all interior times
(Proposition~\ref{prop:law-NS} and the same restriction formula for interior bridges).
Hence, at a contact time of the $k$th coordinate, the mass of paths for which another
coordinate reaches a wall is zero. The marginal density of each $Q_l$ at time $r$ is given by
the one-time case of \eqref{eq:kernelproduct}, and the Lebesgue measure of the remaining
coordinates on an open face coincides with $\mathcal H^{d-1}$ on that face.
Moreover, by the condition on the time supports, the symmetric integral is equal to the above
$S_i$ by the usual integration by parts in time. This continuous linear functional and its
directional derivatives are bounded on paths in the closed tube.
Since the weights are finite polynomials in them, if necessary we can use a smooth cutoff
equal to the identity on a neighborhood of the ranges of finitely many scores, and apply the
product rule at each step. This gives \eqref{eq:higher} and the absolute integrability of each
term.
\end{proof}

\noindent\emph{Time-dependent coordinate changes and local insertion of shapes.}
Let $y=\Theta_t(x)$ be a smooth diffeomorphism with a smooth inverse on a neighborhood of the
closed tube, and let $Y_t=\Theta_t(X_t)$. If the outer domain of $Y$ is $\Theta_t(G(t))$, then
the survival events coincide path by path. Hence the formulae of
Corollary~\ref{cor:product-faces} can be transferred to this image.
Indeed, let $\boldsymbol\Theta w=(\Theta_t(w(t)))_t$ be the path map, and substitute
$F\circ\boldsymbol\Theta$ into the first-order formula. Outside a neighborhood of the closed
tube, it suffices to extend the map by a smooth cutoff. By the chain rule, the direction in
the image is $D_x\Theta_t(x)h_i(t)$ with $x=\Theta_t^{-1}(y)$, and the interior term and the
contact terms on the faces are the images of the respective measures.
Applying the same chain rule successively, we obtain the formulae of arbitrary order.
By It\^o's formula, the physical diffusion used here has the drift
$(\partial_t+\Delta_x/2)\Theta_t$ and the noise coefficient $D_x\Theta_t$ (both evaluated at
$(t,x)$).
On the other hand, such a path map is not obtained from a condition of locally inserting a
reference shape into a general outer domain. In that case, the continuity of interior bridges
and (A), (B) of Proposition~\ref{prop:law-NS} can be used to decide the laws.
For the one-contact formula, one additionally needs the trace of the killed kernel on the
contacted faces, its integrability with respect to time and surface measure, and an argument
identifying the left and right path laws from that trace.

\subsection{Examples with covariance-preserving directions}
Take $T=1,x=0$, a free end and $c(t)=(t/4,0)$. Consider
\begin{equation}\label{eq:models332}
\begin{aligned}
 {\rm (a)}\quad & b=(\sin x_2,\tanh x_1),\quad \sigma=I_2,\quad V=\mathbb R^2,\\
 {\rm (b)}\quad & b=0,\quad \sigma=\operatorname{diag}(1,2+\sin x_1),\quad V=\mathbb R e_2,\\
 &G(t)=B(c(t),1)\quad\text{or}\quad c(t)+(-1,1)^2 .
\end{aligned}
\end{equation}
Both have $I_2\le \sigma\sigma^{\mathsf T}\le9I_2$ and globally bounded coefficients and derivatives of every order. For the disk translation is smooth and Remark~\ref{rem:endpoint-law} supplies the endpoint conditions. Theorem~\ref{thm:onecontact} (I) applies to smooth $V$-valued directions supported in interior time. Corners preclude invoking this smooth flux argument on the rectangle. Yet Theorem~\ref{thm:project332} gives Steps 1--3 on both domains. All four sides are available in (a), only the top and bottom in (b). Corners are excluded by nonuniqueness of normals in (a) and zero projection of a horizontal normal in (b). In (b) the two measures are the restrictions of $|B_{te_2}|/r$ to the respective sides. On the disk in (b) the factor is $\operatorname{sgn}(n_2)h_2(r)$ and finiteness after dividing the measure by $|n_2|$ is not asserted. On the rectangle this proof gives neither independence of the two pieces nor a space-time density.

\paragraph{An intrinsic directional restriction.}
In (b) no integrable Step 1 score exists for a deterministic absolutely continuous direction starting at zero with square integrable derivative and $h_1\not\equiv0$. Indeed at rational times the dyadic quadratic variation of the second coordinate almost surely equals
\[
 [X^2]_t=\int_0^t(2+\sin X_s^1)^2\,ds .
\]
The mean squared error is bounded by a constant times the mesh by It\^o's formula and isometry. Finite variation shifts leave the left side unchanged. By the proof of Lemma~\ref{glem:slice332}, a score would imply on almost every line the identity at all rational times for a set of $z$ of positive Lebesgue measure. Continuity and time differentiation then make $(2+\sin(y_1(s)+zh_1(s)))^2$ constant on that set at a fixed $s$ with $h_1(s)\ne0$, an impossibility. This does not rule out initial derivatives.

\paragraph{Scope of the local graph criterion in Theorem~\ref{thm:atlas334}.}
For both models in \eqref{eq:models332}, in addition to the moving rectangle take
\[
 |z_1-t/4|<1,\qquad -1-|z_1-t/4|<z_2<1 .
\]
The lower wall has a reentrant corner. All directions are covered in (a), and vertical directions in (b) since the two vertical wall constraints are invariant. In (a) a finite graph cover also works for $1/4<|z-(1/2+t/8,0)|<1$. The criterion does not directly cover the lateral extrema of the circles in (b). The origin lies in each initial section. Projections describe membership only, leaving the process and domain unchanged.

\paragraph{Exterior balls and moving faces.}
For Theorem~\ref{thm:intrinsic337}, in the plane let $g(u)=\sum_{j\ge2}2^{-j}(u-1/j)_+$ and take
\[
 |x_1-t/4|<1,\qquad g(x_1-t/4)-1<x_2<1 .
\]
Supporting half-spaces of the convex slices translate at speed at most $1/4$, giving \eqref{eq:ball337}. Corners and their limit points are at most countable per slice. Both coordinate translations in (a) of \eqref{eq:models332} and vertical translations in (b) are available. The origin stays uniformly inside, so Lemma~\ref{qlem:tube333} gives $Z_\star>0$. The lower boundary has infinitely many corners.

For Corollary~\ref{cor:walls335}, take $G(t)=(-1+t/4,1+t/3)\times(-1-t^2,1+t/5)$ for both diffusions of \eqref{eq:models332}. Smooth translations supported in interior time are allowed in both coordinates in (a) and in the second coordinate in (b). 

\paragraph{Examples and interpretation of the exponent.}
Remove $c(t)+[-1,1]^2$ from a large fixed square with uniform clearance. If $c\in W^{1,2}$, Theorem~\ref{thm:vertex338} applies at each inner vertex. In both (a) and (b) of \eqref{eq:models332} the axes remain orthogonal in the indicated metric, giving $\omega_0=3\pi/2$ and for instance $\alpha=3/5$ (the proof reserves extra angular room). In (a) all translations are available for the common measure. In (b) Theorem~\ref{thm:atlas334} is unavailable directly at a hole vertex with vertical directions alone. At the top right corner in centered coordinates the condition is $x_1>0$ or $x_2>0$. Invariant constraints hold at $x_1=0$ since positive heights are admitted there. Excluding the origin requires an active lower wall, whose continuity contradicts admission of all nearby negative heights for $x_1>0$. Decay holds in both examples.

For unit diagonal and off-diagonal $\varrho\in(-1,1)$ in $(\sigma\sigma^{\mathsf T})(t_0,v(t_0))$, if the unit rays into the two edges from a hole vertex are $\epsilon_i e_i$, the hole angle is $\arccos(-\epsilon_1\epsilon_2\varrho)$ and the domain angle is $2\pi$ minus that angle. This tests each vertex with the original correlation.

\subsection{An example with nonconvex sections}
\paragraph{A nonconvex graph test.}
Use each diffusion in \eqref{eq:models332} with $G(t)=\{z:z_2>g(t,z_1)\}$, where $g$ is continuous, uniformly $L$-Lipschitz in space and $g(0,0)<0$. For $h_2\ge L|h_1|$ the quantity $w_2+uh_2-g(t,w_1+uh_1)$ is nondecreasing in $u$ at each time, giving interval sections. For any $h\in H_V$ set
\[
 k(t)=e_2\int_0^t (|\dot h_2(s)|+L|\dot h_1(s)|)\,ds .
\]
Both $h+k$ and $k$ satisfy this condition in $H_V$. Set the measure for the zero direction to zero. Linearity of scores gives $B_h=B_{h+k}-B_k$, whence
\[
 \|B_h\|_{\rm TV}\le C(1+2\sqrt{1+L^2})\|h\|_{H_V}.
\]
For example $g(t,z_1)=t/4-1-|z_1|$ gives a reentrant corner. This proves Step 2 without identifying normals in the nonconvex case.

\subsection{A domain requiring both boundary conditions}
\paragraph{A tube requiring both alternatives.}
\[
 D=\{(x,y):0<x<2,\ |y|<x^2\}
 \setminus([1,3/2]\times[-1/4,1/4]),\qquad
 G(t)=D+(t^{2/3},0),\quad 0\le t\le1 .
\]
The two outer curves admit exterior disks of radius $1/4$. Indeed the quadratic deviation from a tangent is the squared horizontal displacement, so the outward normal projection of a displacement into the domain is at most its squared length. Use a half-plane at the right edge. The tip lacks an interior cone and fails the second alternative. Hole corners lack exterior balls and fail the first. Fixed Lipschitz charts cover the hole. Translation controls signed distance, and a uniform thin tube fits around $(3/4+t^{2/3},0)$. Survival from its initial point is positive by polygonal approximation within the clearance and iteration of Lemma~\ref{qlem:tube333}. Smooth translations supported in interior time are available in every direction in (a) of \eqref{eq:models332} and vertically in (b).

\subsection{Product domains and the limits of a measure representation}
\label{subsec:direct329}

\begin{cor}[Independent blocks and product domains]\label{cor:product329}
Let $G(t)=\prod_{a=1}^N G_a(t)$ for finitely many independent diffusions $X^a$. Use any case of Theorem~\ref{thm:onecontact} in each block, with interior starts and either a free end or all ends pinned in the interior. The block $a$ of each direction depends only on $(t,x_a)$ and satisfies that block's direction conditions. For each common admissible order $m$ take
$F\in C_b^m(C([0,T];\mathbb R^d);\mathbb R)$, where $d$ is the sum of the block dimensions.
The one-contact representation is a sum over faces.
\end{cor}
\begin{proof}
Survival factors, as do the transition densities for bridges, giving $Q=\bigotimes_{a=1}^N Q_a$. In one term of the block expansion let $I_a$ be the ordered list assigned to block $a$, of length $m_a$. Distinct blocks commute. For this list write $\Pw_{a,j}$ for the weights of \eqref{eq:higher}, $\Lam_{a,j}$ for its contact measures and $Q_a^{r,z}$ for the contact law. Empty lists have weight one. Write $D_{a,>j}$ for derivatives after position $j$ and $D_a$ for the full list.
\[
\begin{aligned}
 \mathbb{E}_Q[(\prod_{a=1}^N D_a)F]
 &=\mathbb{E}_Q[F\prod_{a=1}^N \Pw_{a,m_a}]\\
 &\quad-\sum_{a=1}^N\sum_{j=1}^{m_a}\int_{\partial_{\mathrm{lat}}\mathcal D_{G_a}}
 \mathbb{E}_{Q_a^{r,z}\otimes Q_{-a}}\Bigl[\\
 &\qquad\qquad(\prod_{b<a}\Pw_{b,m_b})\Pw_{a,j-1}
 D_{a,>j}(\prod_{b>a} D_b)F\Bigr]\,\Lam_{a,j}(dr,dz).
\end{aligned}
\]
Here $\partial_{\mathrm{lat}}\mathcal D_{G_a}=\{(r,z):0<r<T,\ z\in\partial G_a(r)\}$ and $Q_{-a}=\bigotimes_{b\ne a}Q_b$. Apply the formula in block order only to the remaining interior term. Directions and their required spatial derivatives are bounded on the closed tubes, giving uniformly $C_b^{m_a}$ tests in the current block after the later derivatives. For the absolute integral of the signed contact expectation one can first average the test over the other blocks and apply the same theorem. Absolute moments of earlier interior weights factor by independence and boundedness permits differentiation under the averages. Other blocks stay inside at interior times, so intersections of faces give no extra term.
\end{proof}
In the contact terms, integrate over the other blocks first. A nonzero cross variation between blocks rules out independence.

\paragraph{A direction without a finite measure representation.}
In example 1 take $\mathsf V(t,y)=h(t)y$ with $0\le h\in C_c^\infty(0,1)$ and $h\not\equiv0$. On the uniform grid of size $n$ use increments $\Delta_j$ and set
\[
 B_n=\sum_{j=1}^n|\Delta_j X|^2,\qquad
 F_n=n^{-1/4}\sin(n^{1/4}(B_n-2)).
\]
Multiply by smooth compact cutoffs at all nodes, between zero and one and equal to one near the spatial projection of the closed tube. Thus $F_n\in C_b^\infty$, $\|F_n\|_\infty\le n^{-1/4}$. On survival cutoffs do not affect differentiation and
\[
 D_{\mathsf V} B_n=2\sum_{j=1}^n h(j/n)|\Delta_jX|^2
 +2\sum_{j=1}^n(\Delta_jh)\langle X_{(j-1)/n},\Delta_j X\rangle .
\]
Under the free law $\mathbb{E}(B_n-2)^2=4/n$. By independent increments the first term converges in $L^2$ to $4\int_0^1h$ and by orthogonality the second has second moment $O(n^{-2})$. Conditioning on survival has bounded density. Hence the cosine tends to one in $L^2(Q)$ and $\mathbb{E}_Q[D_{\mathsf V}F_n]\to4\int_0^1h>0$. The right side of \eqref{eq:first} would tend to zero for any integrable score and finite signed contact measure. Thus this direction admits no such representation.

\subsection{Contact measures for correlated Brownian motion in moving boxes}
\label{subsec:edge330}
We dispense with independence in Corollary~\ref{cor:product329} by conditioning the original law on one time value, keeping the spatial coordinates and walls fixed. Work on $[0,1]$ with a positive definite correlation matrix $\sigma\sigma^{\mathsf T}$ in dimension $d\ge2$. In particular,
\[
 \sigma\sigma^{\mathsf T}=\begin{pmatrix}1&\rho\\ \rho&1\end{pmatrix},\quad -1<\rho<1
 \quad(d=2),\qquad
 G(t)=\prod_{i=1}^d(g_i^-(t),g_i^+(t)).
\]
The walls are continuous with $g_i^-<g_i^+$. Write $X=m_a+B$ for Brownian motion from an interior $a$ or its bridge to an interior $c$. Its mean and centered covariance are
\[
 m_a(t)=l(t)a+tc\,\mathbf1_{\rm br},\qquad
 \mathbb{E}[B_s B_t^{\mathsf T}]=K(s,t)\sigma\sigma^{\mathsf T},\qquad
 l(t)=1-t\mathbf1_{\rm br},\quad K(s,t)=s\wedge t-st\mathbf1_{\rm br}.
\]
Only the bridge has $\mathbf1_{\rm br}=1$ and we put $c=0$ in the free case. Set $\mathcal A=\{X_t\in G(t),\ 0\le t\le1\}$, $P_a(F)=\mathbb{E}[\mathbf1_{\mathcal A}F(X)]$, $p_a=P_a(1)$ and $Q=P_a/p_a$. To see that $p_a>0$, keep the starting relative position within each interval, interpolating it linearly to the terminal relative position for bridges. Approximate this strictly interior path by polygons and use Gaussian support.
Write $f=(i,\eta)$ for a face with wall $g_i^\eta$, $\eta=+1,-1$. The space $\mathcal H_{\sigma\sigma^{\mathsf T}}$ consists of absolutely continuous directions vanishing at zero and also at one for bridges, with finite norm given by
\[
 (h,k)_{\sigma\sigma^{\mathsf T}}=\int_0^1\dot h^{\mathsf T} (\sigma\sigma^{\mathsf T})^{-1}\dot k\,dt,\qquad
 S_h=\int_0^1\dot h^{\mathsf T}(\sigma\sigma^{\mathsf T})^{-1}\,dB .
\]
Use the Gaussian integral of deterministic functions. For bridges $\int_0^1\dot h(t)\,dt=0$, so the covariance is the same inner product.

\begin{thm}[One contact on each face with the original correlations]\label{thm:edge330}
There are finite positive measures $\Gamma_f^a$ on time and path, independent of direction. Paths touch only the indicated face at the recorded time $r$ and stay inside at every other time. Allow $r=1$ for a free end. For $F\in C_b^1$ and $h\in\mathcal H_{\sigma\sigma^{\mathsf T}}$,
\begin{equation}\label{eq:edge330}
 P_a(D_hF)=P_a(FS_h)+\sum_{f=(i,\eta)}\eta\,\Gamma_f^a(h_i(r)F).
\end{equation}
For the initial derivative take $F\in C_b^1(C([0,1];\mathbb R^d);\mathbb R)$ fixed as $a$ varies. Then $P_a(F)$ is $C^1$ in the starting point, with derivative along $v\in\mathbb R^d$ given by
\begin{equation}\label{eq:start330}
 \partial_v P_a(F)=P_a(D_{lv}F)-\sum_{f=(i,\eta)}\eta v_i\,\Gamma_f^a(l(r)F).
\end{equation}
For the normalized law also apply \eqref{eq:start330} to the denominator $p_a$. For $F\in C_b^m$ and $h_j\in\mathcal H_{\sigma\sigma^{\mathsf T}}$, put $P_0^*=1$ and
\[
 P_j^*=S_{h_j}P_{j-1}^*-D_{h_j}P_{j-1}^*,\qquad D_k S_h=(h,k)_{\sigma\sigma^{\mathsf T}} .
\]
Then with $F_{>j}=D_{h_{j+1}}\cdots D_{h_m}F$,
\[
 P_a(D_{h_1}\cdots D_{h_m}F)=P_a(P_m^*F)
 +\sum_{j=1}^m\sum_{f=(i,\eta)}\eta\,\Gamma_f^a(h_{j,i}(r)P_{j-1}^*F_{>j}).
\]
\end{thm}
\begin{proof}
\emph{Conditioning at one time.} Take $s=1$ for a free end and $s=1/2$ for a bridge. Set
\[
 Z=B_s,\quad g(t)=K(t,s)/K(s,s),\quad Y=B-gZ,\quad
 V=K(s,s)\sigma\sigma^{\mathsf T},\quad X(y,z)=m_a+y+gz .
\]
Covariances give independence of $Y$ and $Z$, with density $\varphi_V$ for $Z$. All coordinates are conditioned together and the covariance of $Y$ still contains $\sigma\sigma^{\mathsf T}$. For times with $g>0$ set
\[
 d_f(y)=\min_{t:g(t)>0}\frac{\eta(g_i^\eta(t)-m_{a,i}(t)-y_i(t))}{g(t)},
 \qquad L_i=-d_{i,-},\quad U_i=d_{i,+}.
\]
Let $r_f$ be the first minimizer. The ratio tends to positive infinity at zeros of $g$ by strict interior endpoints. Minima exist and measurability follows from countable dense sets and infima on closed subintervals. Survival is exactly $L_i<Z_i<U_i$ and closing the inequalities changes no probability.
Minimizers are almost surely unique and $P(L_i=U_i)=0$. Indeed $k(t)=g(t)(t-s)e_i$ is a Cameron--Martin direction with $k(s)=0$, so shifts by $uk$ preserve equivalence of the law of $Y$. At $y+uk$, $U_i$ is an infimum and $L_i$ a supremum of lines of slope $s-t$. At differentiability points of these finite concave and convex functions all attaining slopes agree. On the zero set of $U_i-L_i$ its derivative is zero almost everywhere, which would give the same attaining time for both walls, contradicting separation. Integrate in $u$ and use equivalence.
For face $f$ set $z_i=\eta d_f(Y)$ and denote the remaining coordinates by $z_{-i}$. For nonnegative measurable $H$ define
\begin{equation}\label{eq:measure330}
 \Gamma_f^a(H)=\mathbb{E}_Y\left[
 \frac{\mathbf1_{(0,\infty)}(U_i-L_i)}{g(r_f)}
 \int_{\prod_{j\ne i}(L_j,U_j)}
 H(r_f,X(Y,z))\,\varphi_V(z)\,dz_{-i}\right].
\end{equation}
Integrals over empty intervals vanish. Endpoints of other coordinates are Lebesgue null, so corners have zero mass. Uniqueness rules out repeated contacts as well.

\emph{Endpoint bounds and differentiation.} Restrict $a$ to a small closed interior ball. Near pinned ends the signed wall gap of the mean exceeds some $b>0$. Since $Y_s=0$, $d_f\le C$. Fix $0<\alpha<1/2$ and write $N=1+[Y]_\alpha$ using the H\"older seminorm. It has all finite moments by bounding the maximum Gaussian increment on dyadic grids in $L^p$ by $C_p2^{-n(1/2-1/p)}$ and summing with factors $2^{n\alpha}$ for large $p$. At distance $d$ from a pinned end with $Nd^\alpha<b/2$ the ratio is at least $b/(2g)$. Since $g$ is proportional to distance from the pinned ends,
\[
 g(r_f)^{-1}\le C'(1+N^{1/\alpha}).
\]
The bound persists under sufficiently small uniform perturbations. Finiteness follows from $\varphi_V(z)\le C e^{-c|z|^2}$.
Differentiate along $m_a+\lambda w$ for a continuous deterministic $w$. At a unique minimum the perturbed minimizers converge to it. Comparison at both minimizers gives $d_f'=-\eta w_i(r_f)/g(r_f)$ with difference quotients bounded by a constant times the preceding bound. Differentiating $\mathbb{E}_Y\int_{\prod_i(L_i,U_i)}F(X(Y,z))\varphi_V(z)dz$ gives the interior term $P_a(D_wF)$ and endpoint terms $-\sum_{i=1}^d\sum_{\eta=\pm1}\eta\Gamma_{(i,\eta)}^a(w_iF)$. Telescope one interval at a time. The integral over the symmetric difference of the old and new intervals is bounded in absolute value by $(|\Delta L_i|+|\Delta U_i|)\|F\|_\infty$ times the supremum of the marginal density, which gives domination after division by $|\lambda|$. Negative widths remain empty locally and zero widths have probability zero. The same bounds and convergence of minimizers give continuity in $a$. Take $w=lv$ for \eqref{eq:start330}. For $w=h$ the full derivative equals $P_a(FS_h)$ by Cameron--Martin, proving \eqref{eq:edge330}.

\emph{Versions of weights.} For smooth $h$, integration by parts makes $S_h$ a continuous linear functional of $B$. In general write $S_h=S_h^\perp+h(s)^{\mathsf T}V^{-1}Z$. The residual is a function of $Y$ with standard deviation at most $\|h\|_{\sigma\sigma^{\mathsf T}}$, since $\mathbb{E}[ZS_h]=h(s)$ and smooth approximation gives the residual as a limit of functions of $Y$. Use the same sum in \eqref{eq:measure330}. The endpoint bound, Gaussian density bound and H\"older give
\[
 \|S_h\|_{L^p(\Gamma_f^a)}\le C_p\|h\|_{\sigma\sigma^{\mathsf T}}\qquad(1\le p<\infty).
\]
Indeed integrating $(1+|z|^p)\varphi_V(z)$ in the other coordinates gives a uniform bound in $z_i$. For smooth directions apply \eqref{eq:edge330} successively with smooth truncations of previous scores. Remove them by the product rule and the moment bounds. Approximate directions in $\mathcal H_{\sigma\sigma^{\mathsf T}}$. Uniform convergence of directions and convergence of weights at every finite order give the stated iteration.
\end{proof}

\paragraph{Contact paths and the two pieces.}
Disintegrate $\Gamma_f^a$ at $(r,X_r)$. Its image times $-\eta h_i(r)/p_a$ gives the signed measure in the analogue of \eqref{eq:first} on the extended boundary, which includes the terminal slice for a free end. If the terminal mass is zero, this is the lateral-boundary measure in \eqref{eq:first}. No time density is assumed for continuous walls. For example, the upper wall $1+(1-t)^{1/4}$ can give terminal mass for a free end.
If $g_i^\pm\in W^{1,p}$, $p>2$, the face image is absolutely continuous with respect to $dr\,dz_{-i}$, and the two pieces are independent given contact time and position. To see this, first omit survival restrictions on other coordinates in \eqref{eq:measure330}. This gives the scalar formula times the conditional kernel of the other coordinates given path $i$ under the original Gaussian law. Indeed independence of $Y,Z$ allows their conditional kernels to be multiplied separately. Given path $w$ in coordinate $i$, Gaussian conditioning gives mean and covariance
\[
 m_{a,-i}+(\sigma\sigma^{\mathsf T})_{-i,i}(w-m_{a,i}),\qquad
 K(t,u)((\sigma\sigma^{\mathsf T})_{-i,-i}-(\sigma\sigma^{\mathsf T})_{-i,i}(\sigma\sigma^{\mathsf T})_{i,-i}).
\]
Use this continuous kernel at every $w$, as verified by finite dimensional conditioning and continuity, without arbitrary choices on null paths.
The $i$th marginal has unit variance rate. Its prescribed endpoints are interior and the two walls in this coordinate satisfy Setting~\ref{set:FI}. The preceding interval calculation identifies the open and closed constraints almost surely. The bridge score has no mean term since $\int_0^1\dot h(t)\,dt=0$ for a pinned direction. The scalar measure equals $\lambda_e^\eta(r)dr$ times the two-piece product of Fact~\ref{fact:FI}. Compare the scalar proof of \eqref{eq:edge330} with \eqref{eq:fact-FI} using smooth time tests and smooth cylindrical tests on $L^2$. These generate the Borel sets of continuous paths and the two sides separate by contact position. Free terminal mass is identified too by allowing $h(1)\ne0$.
At $0<r<1$ positive definiteness gives a conditional density of the other coordinates at $r$ depending on $w$ only through $w(r)$. Given that value, cross covariances vanish by $K(t,u)=K(t,r)K(r,u)/K(r,r)$ for $t<r<u$, and each conditional mean uses only its own side of $w$. The other survival indicators also factor. Thus the face density is the product of $\lambda_e^\eta$, this position density and the two conditional survival probabilities, one per piece. Normalize each piece wherever the product is positive. No spatial change of coordinates is needed.

\begin{cor}[Time-dependent correlation and linear drift]\label{cor:linear330}
On the same continuous walls consider the original equation
\[
 dX_t=(D(t)X_t+b(t))\,dt+dM_t,\qquad
 d\langle M\rangle_t=(\sigma\sigma^{\mathsf T})(t)\,dt.
\]
Let $M$ be a centered continuous Gaussian martingale and let $D,b,\sigma$ be bounded deterministic Borel functions with $\sigma\sigma^{\mathsf T}$ uniformly positive definite. The three identities of Theorem~\ref{thm:edge330} hold for both endpoint choices. Replace $lv$ by the initial variation $L(t)v$ of the mean and use the Gaussian scores of the following inner product. The additional density assertion is not needed or asserted here.
\[
 (h,k)_{\mathcal H}=\int_0^1(\dot h-Dh)^{\mathsf T} [(\sigma\sigma^{\mathsf T})(t)]^{-1}(\dot k-Dk)\,dt .
\]
\end{cor}
\begin{proof}
Keep the endpoint conditions. For the free law take $S_h=\int_0^1(\dot h-Dh)^{\mathsf T}(\sigma\sigma^{\mathsf T})^{-1}dM$. The linear equation gives $\mathbb{E}[B_t S_h]=h(t)$. For the bridge $h(1)=0$ makes the score independent of the endpoint and the identity persists after removing the endpoint projection. With free mean $\bar m_a$ and free covariance $C(t,u)$ the bridge mean is
\[
 m_a(t)=\bar m_a(t)+C(t,1)C(1,1)^{-1}(c-\bar m_a(1)).
\]
The fundamental matrix $\Phi$ gives $C(t,u)=\int_0^{t\wedge u}\Phi(t,s)(\sigma\sigma^{\mathsf T})(s)\Phi(u,s)^{\mathsf T}ds$, so $L=\partial_a m_a$ is Lipschitz. The norm is equivalent to the usual $H^1$ norm with the endpoint restrictions by Gronwall. Scores are determined by the path and can be approximated by finite linear combinations of evaluations. Indeed covariance columns lie in this space and represent evaluation, so a direction orthogonal to all columns vanishes.
Keep the same $g$, set $G_{ij}=(ge_i,ge_j)_{\mathcal H}$ and $Z=G^{-1}(S_{ge_i})_{i=1}^d$. Then $Y=B-gZ$ is independent of $Z$, with $V=G^{-1}$ the covariance of $Z$. Replace $Y_s=0$ by $d_f\le C+|Y_s|$, adding $C|Y_s|$ to the reciprocal bound. Increments of $Y$ have square root bounds at every finite exponent. For uniqueness subtract from $k(t)=g(t)(t-s)e_i$ its projection on the span of the $ge_j$. This adds only a constant to the slopes. Use $S_h=S_h^\perp+\sum_{j=1}^d(h,ge_j)_{\mathcal H}Z_j$ and the evaluation approximations in the preceding proof.
Indeed, for the centered process $B$ of the chosen law,
\[
 \mathbb{E}[B_t Z^{\mathsf T}]=g(t)V,\qquad
 \mathbb{E}[S_h Z^{\mathsf T}]=\big((h,ge_j)_{\mathcal H}\big)_{j=1}^d V .
\]
Thus the residual score is independent of $Z$ and is a function of $Y$ by evaluation approximation. On translating the start by $\lambda v$, each difference quotient of an interval endpoint is bounded in absolute value by
$C|v|(1+N^{1/\alpha}+|Y_s|)$, by comparison at the two minimizers and boundedness of $L$. This integrable bound and the bounded marginal densities of $Z$ justify the symmetric difference estimate. In particular,
\[
 \partial_v P_a(F)=P_a(D_{Lv}F)
 -\sum_{f=(i,\eta)}\eta\,\Gamma_f^a\big((L(r)v)_i F\big).
\]
\end{proof}

\paragraph{Details of the slice calculation.}
In Corollary~\ref{cor:linear330}, $Z$ need not be an evaluation. Under translation by $k$, the scores shift by $(k,ge_i)_{\mathcal H}$, so $Y$ shifts by the orthogonal remainder of $k$. This follows for each fixed shift by evaluation approximation and Cameron--Martin equivalence and gives equivalence for the projected shift of $Y$. On each conditional slice first decompose finite combinations of evaluations and pass to the limit in the residual as a function of $Y$. To justify the path version after endpoint substitution, let $\ell_j$ be linear combinations of evaluations approximating $S_h$ on centered paths with representing directions $h_j\to h$ in $\mathcal H$. Then
\[
 \ell_j(Y+gz)=\ell_j(Y)+\sum_{i=1}^d(h_j,ge_i)_{\mathcal H}z_i.
\]
The residuals $\ell_j(Y)$ converge in every finite $L^p$ by Gaussianity. In \eqref{eq:measure330} the reciprocal bound and Gaussian marginal moments give the same convergence for the full sum by H\"older's inequality. A subsequence therefore defines one Borel score on paths for the free or pinned reference law and all its faces, even if $Z$ is not a point evaluation.
For continuity of the initial derivative, uniqueness at each fixed start suffices. Intersect the probability-one events for a convergent sequence and its limit. The endpoint bound keeps minimizers away from pinned ends, so they converge to the unique limiting minimizer. Also $P_a(D_{Lv}F)$ in the linear version of \eqref{eq:start330} is continuous by dominated convergence since $L$ is independent of the start.

\paragraph{Convex sections and consistency for boxes.}
For Theorem~\ref{thm:convex331}, examples include balls with continuous centers and positive continuous radii, ellipsoids with continuous centers and continuous positive definite shape matrices, and full dimensional convex hulls of finitely many continuously moving vertices. Hausdorff continuity follows respectively from the center and radius bounds, uniform convergence of the matrix square roots on the unit ball, and the maximum displacement of the vertices. 

\paragraph{Consistency for boxes.}
For boxes $\Gamma$ equals the sum of path projections of \eqref{eq:measure330}. Indeed $n=\eta e_i$, so restrict the signed measure for $ge_i$ to each face and divide by $\eta g(r)$. The evaluation norms are $\sqrt r$ for Brownian motion and $\sqrt{r(1-r)}$ for its bridge. Finiteness after removing this factor does not follow immediately from finite perimeter. For a free end with $g_i^+(t)=1+(1-t)^{1/4}$, other walls distant constants and $a=0$, terminal mass is actually positive. If the $1/3$-H\"older seminorm of $Y_i$ is below $1/2$, then $Y_i(t)+t<g_i^+(t)$ for $t<1$ and $U_i=1,r_f=1$. Keeping all components in that small ball leaves a neighborhood of zero for the other coordinates. This event has positive probability. Indeed slightly higher H\"older regularity gives polygonal approximation in the $1/3$-H\"older norm. In the resulting separable closed space two independent samples have positive probability of lying in one common small ball, and their difference has the law of $\sqrt2 Y$. Hence \eqref{eq:measure330} gives positive mass.

\subsection{Examples of disappearing corners}
\label{supp:disappearing-corners}
\paragraph{Disappearing corners.}
Remove the closed star with consecutive vertices at angles $k\pi/5$ and alternating radii $0.8,0.35$ from $((-3,3)\times(-2,1))\cup((-1,1)\times(0,3))$. For each initial radius function $f$ use final radius $R=2$ on the outside and $0.5$ on the inside. For $0\le t\le1$ use
\[
 \lambda(t)=\frac{\int_0^t|s-1/2|^{-1/3}ds}{\int_0^1|s-1/2|^{-1/3}ds},\qquad
 r_f(t,\theta)=(1-\lambda(t))\int_{\mathbb R} f(\theta-w(t)y)\eta(y)\,dy+\lambda(t)R ,
\]
where $\eta$ is a smooth probability density supported in $(-1,1)$ and $w(t)=0$ or $(t-1/2)_+$. Both families admit common charts.
Each ray meets each loop once and no edge line passes through the origin, so both initial radii are positive Lipschitz functions. Radii stay bounded below by $c>0$, with outer radius at least one and inner radius at most $0.8$. For a common angular Lipschitz bound $M$ and small $\alpha=\theta-\theta_0$, the angular derivative of $r_f\sin\alpha$ is at least $c\cos\alpha-M|\sin\alpha|>c/2$ almost everywhere. Other angles stay outside a small box. The other projection is Lipschitz, giving common charts by continuity in time. Displacements at equal angles are bounded by $C\int_u^t(1+|\lambda'|)$, hence so is the Hausdorff distance of boundaries. Split at a boundary crossing when signs change to obtain \eqref{eq:time339}. The start $(0,-0.9)$ remains interior.

\paragraph{The two deformations into an annulus.}
In both deformations of Section~\ref{supp:disappearing-corners} take $a=(0,-0.9)$ and compare $e=\star$ with $e=a$. A fixed small ball is contained in every slice, so comparison with its positive Dirichlet kernel gives $Z_a>0$. For both ends we obtain \eqref{eq:pin345} and \eqref{eq:glue345} for translations supported in interior time in all directions in (a) of \eqref{eq:models332} and vertically in (b). Away from time $1/2$ and the polar angles of the original vertices, second angular derivatives of the radii are locally bounded uniformly in nearby times. With the positive lower radius bound this gives local exterior balls. Indeed, differentiate the convolution where its width is positive and use the original smooth radius within each edge where the width stays zero. The exclusions are $dt\,dS_t$ null, so Corollary~\ref{cor:approach345} applies almost everywhere for the contact measure in both examples.

\subsection{Accumulation and disappearance of corners and uniformity of slices}
\label{subsec:geom342}
Take $T=1$ and start at $(0,-1)$. All examples contain a common small ball around this point, so survival is positive for both diffusions in \eqref{eq:models332}.
\begin{cor}[Examples independent of corner counts and chart orientations]
\label{cor:corners342}
Corollary~\ref{cor:move341} applies to the following three tubes. For the first two let
\[
 G(t)=\{(x,y): |x|<2,\ -2<y<g(t,x)\},\qquad
 I_k=(2^{-k-1},2^{-k}),\quad k=1,2,\ldots ,
\]
\[
 d_k(x)=\operatorname{dist}(x,\mathbb R\setminus I_k),\qquad
 g(t,x)=a_k(t)d_k(x)\quad(x\in I_k),
\]
and set $g=0$ elsewhere.
\begin{enumerate}
\item Take $a_k(t)=1+|t-1/2|^{2/3}$. Corners accumulate at zero at every time.
\item Take $a_k(t)=\min\{1,2^k(|t-1/2|-2^{-k})_+\}$. Peaks disappear and reappear at distinct times ($k=1$ is always inactive). At $t=1/2$ the top is flat. At all other times there are infinitely many peaks.
\item Use the alternating reflected arcs in the proof of Lemma~\ref{qlem:geom340} without changing the tube. Common charts fail near the origin at time $1/2$.
\end{enumerate}
In each case smooth translations supported in interior time are allowed in every direction for (a) and vertically for (b). Constant positive definite covariance permits every translation direction as well.
\end{cor}

See Lemma~\ref{qlem:notch342} in Section~\ref{subsec:lem-contact}.

Thus geometry matters for the passage from volume bounds alone to trace bounds. The function is not constructed as a killed evolution. Validity of \eqref{eq:contact341} for this example remains a separate question.

\subsection{Further applications of the contact criteria}
For Corollary~\ref{cor:box334}, for smooth translation directions supported in interior time on the rectangle in \eqref{eq:models332}, we obtain all four sides in (a) and the top and bottom for the second direction in (b).

For Theorem~\ref{thm:common336}, in both examples of \eqref{eq:models332} distinct visible faces of a moving box cannot be hit together under this measure. Visibility means nonzero normal projection onto $V$. In the reentrant example the upper or lower sign suffices in (b). We make no claim of a position-determined normal at the crease in (a).

For Theorem~\ref{thm:time339}: For $T=1$ and $G(t)=(-1,1)^2+(t^{2/3},0)$ take $m_G(t)=\tfrac23t^{-1/3}$. To place the singular velocity at an interior time replace $t^{2/3}$ by $|t-1/2|^{2/3}-2^{-2/3}$. Smooth translations supported in interior time satisfy \eqref{eq:CP} on both axes in (a) of \eqref{eq:models332} and vertically in (b). A narrow tube about the center gives $Z_\star>0$. Boxes of positive widths with independently moving $W^{1,2}$ walls work as well. The change in distance to the closed box is bounded by the sum of wall displacements, and the interior distance is the positive part of the minimum signed wall clearance.

For Theorem~\ref{thm:energy340}, freezing any of the slices in the preceding examples is permitted. This permits translations in all directions in (a) of \eqref{eq:models332} and vertical translations in (b), with smooth time factors of interior support. A common small ball about the start gives positive survival.

For Corollary~\ref{cor:move341}: For both deformations in Section~\ref{supp:disappearing-corners}, a fixed small ball about the start lies in every slice. Both diffusions in \eqref{eq:models332} thus have positive survival. Fields $\mathsf V(t,x)=h(t)e$, $h\in C_c^\infty(0,1)$ satisfy \eqref{eq:CP} for all $e\in\mathbb R^2$ in (a) and $e=e_2$ in (b). Formula \eqref{eq:contact341} applies throughout the deformation.

Examples of the chart and ball alternatives: The two deformations into an annulus in Section~\ref{supp:disappearing-corners} and the three examples in Corollary~\ref{cor:corners342} use charts. The tip and hole in the examples of Section~\ref{supp:contact-results} use both alternatives. All permit smooth translations supported in interior time in arbitrary directions in (a) of \eqref{eq:models332} and vertically in (b).

\subsection{Total variation on observation grids and two sampling methods}
\label{subsec:num347}
\begin{cor}[Grids excluding the contact time]
\label{cor:tv347}
Under Theorem~\ref{thm:pin345} fix finitely many interior observation times. For $\Lambda^{\rm base}_e$ almost every $(t,z)$ the joint grid law of the independent pieces through $z_u=z+un(t,z)$ converges as $u\downarrow0$ in total variation to the law of Corollary~\ref{cor:grid346}. Including the contact coordinate itself gives distance one whenever $u>0$ and both pieces through $z_u$ are defined. The distance is $d_{\mathrm{TV}}$ of Definition~\ref{def:measures}.
\end{cor}
\begin{proof}
Write $\pi\subset(0,T)$ for the fixed grid. Since $\Lambda^{\rm base}_e\ll dt\,dS_t$, discard $t\in\pi$ and work in each gap. At regular exterior-ball points an interior tangent ball is available. At differentiability points of a chart the rescaled slices approach the tangent half-space, so $z_u$ is eventually interior with ${\delta_G^{\rm in}}(t,z_u)/u\to1$ (a nearest point lies in the closed ball of radius $2u$ about $z$).

Let $s,v$ be the closest grid times before and after $t$, with positions $x,y$. Their respective densities are
\[
 \frac{\kG(0,a;s,x)\kG(s,x;t,z_u)}{R_0(t,z_u)},\qquad
 \frac{\kG(t,z_u;v,y)H_0^e(v,y)}{H_0^e(t,z_u)} .
\]
For clarity about exceptional sets, restrict to $t-s>1/k$ and split the evolution at $s+1/(2k)$. The free kernel bound makes the intermediate density bounded, so the local estimates apply thereafter. In reverse use $v-1/(2k)$ on $v-t>1/k$, including the bounded potential weight. Thus for each interior start the one-sided flux and normal limit agree off a surface-time null set. The jointly measurable exit densities in the proof of Corollary~\ref{cor:grid346} agree with these versions for almost every start in space. Take the countable union over integers $k$ and the grid.

Omit a side with no observation. Evolving from a fixed interior point gives a bounded density after positive time, so the one-sided arguments of \eqref{eq:trace339} or \eqref{eq:nt346} and \eqref{eq:dyn345} apply. The two numerator kernels involving $z_u$, divided by $u$, thus tend to $2j^+(s,x;t,z)/(n^{\mathsf T}\sigma\sigma^{\mathsf T}n)$ and $2j^-(v,y;t,z)/(n^{\mathsf T}\sigma\sigma^{\mathsf T}n)$, respectively. Use jointly measurable versions and Fubini (positive rational $u$ and interior continuity suffice to test limits). This gives density convergence almost everywhere in space for almost every contact. Use the same expansions in the denominators. The limits integrate to one by Corollary~\ref{cor:grid346}, so dominated convergence on the minimum of the densities gives $L^1$ convergence. The remaining grid coordinates have a common conditional kernel given by normalized products of killed kernels, independent of $u$. The full grid distance therefore equals that for the product law of these two positions by contraction and projection. Distinct contact positions give the final assertion.
Indeed, the limits of $R_0(t,z_u)/u,H_0^e(t,z_u)/u$ are $2j^+(0,a;t,z)/(n^{\mathsf T}\sigma\sigma^{\mathsf T}n),2\widehat j_e/(n^{\mathsf T}\sigma\sigma^{\mathsf T}n)$, both finite and positive $\Lambda^{\rm base}_e$-almost everywhere. The remaining kernels condition on ending at $x$ on the left and starting at $y$ on the right. Both laws give zero mass to $R_0(s,x)H_0^e(v,y)=0$, where any common probability kernel suffices. For a single side use just its factor.
\end{proof}

\paragraph{An example with state-dependent drift.}
We check the specified time directly, independently of the multidimensional corollary, in the one-dimensional example $dX_s=\tanh(X_s)\,ds+dW_s$ on $(0,2)$ with $T=1$, $a=0.8$, $e=\star$ or $1.25$ and $(t,z)=(1/2,0)$. Write $h(x)=\cosh x$, $\omega_j=j\pi/2$ and
\[
 K_l(x,y)=\sum_{j\ge1}e^{-l\omega_j^2/2}\sin(\omega_jx)\sin(\omega_jy),
 \qquad k_l(x,y)=e^{-l/2}\frac{h(y)}{h(x)}K_l(x,y).
\]
Substitution in the backward equation using $h''=h$ verifies that $k_l$ is the original killed density. Read each piece outward from contact. The ratios of $h$ telescope, leaving only $h(X_1)$ for a free end. This uses duality including the reverse potential. For $\Delta=1/8$ the unnormalized initial factors up to position-independent multipliers are
\[
 q_u(y)=K_\Delta(u,y)/(2u),\qquad
 q_0(y)=\sum_{m\in\mathbb Z}
 \frac{y+4m}{\sqrt{2\pi\Delta^3}}e^{-(y+4m)^2/(2\Delta)} .
\]
The exit factor $q_0=\partial_1 K_\Delta(0,y)/2$ follows by differentiating the image expansion. Multiply by subsequent $K_\Delta$ factors and normalize each arm, including the last kernel to a prescribed end. At fixed positive lag the sine series admits three uniform differentiations, so $q_u=q_0+O(u^2)$ uniformly. Positive normalization preserves this order. Thus the fixed grid total variation distance excluding contact is $O(u^2)$ in this example, without uniformity as the mesh shrinks.

\paragraph{Relation to previous results.}
Related results include entrance limits for Brownian motion in cones~\cite{Garbit09}, first passage bridges and Bessel bridges~\cite{BCP347}, and discrete sampling of Brownian house-moving~\cite{Sam347}. See \cite{HL347} for boundary regularity for the heat equation on time-varying domains and \cite{DS347} for parabolic boundary Harnack principles. The feature studied here is the derivation of path limits on both sides from weak normal derivatives under slice charts and temporal control of interior distance, for non-tangential approach at fixed time. We claim neither a boundary Harnack principle at every specified point nor convergence along arbitrary approaches.

\subsection{Sampling contact time and location from two first exits}
\label{subsec:sample348}
Two independent exits with diffuse laws almost surely differ. When pairing exits in the same cell we must divide out one factor of cell size. We include observations made before each exit in this calculation.

\begin{glem}[Pairing measures in a common cell]
\label{glem:pair348}
Let $\mu$ be a finite Borel measure on a bounded Borel set $B\subset\mathbb R^k$. For $i=1,2$ let $f_i(b,x_i)\ge0$ be measurable densities relative to $\mu(db)\nu_i(dx_i)$ where $\nu_i$ is a $\sigma$-finite measure on a measurable space $(S_i,\mathcal S_i)$. Suppose $p_i(b)=\int_{S_i} f_i(b,x_i)\,\nu_i(dx_i)$ belongs to $L^2(\mu)$. Let $P$ average in $b$ over finite Borel partitions whose maximum diameter tends to zero, ignoring null cells. Then
\[
 (P f_1)(b,x_1)(P f_2)(b,x_2)\longrightarrow
 f_1(b,x_1)f_2(b,x_2)\quad\text{in }L^1(\mu\otimes\nu_1\otimes\nu_2).
\]
One $P$ may be the identity. If the limit and approximating densities have masses $M,M_P>0$, the distance $d_{\mathrm{TV}}$ after normalization is at most the unnormalized $L^1$ error divided by $\max\{M,M_P\}$.
\end{glem}
\begin{proof}
For either $(S,\nu)=(S_i,\nu_i)$ put $\|f\|_{2,1}=\|\int_S|f(\cdot,x)|\,\nu(dx)\|_{L^2(\mu)}$. The triangle inequality and Jensen give contraction. Convergence for finite sums $\sum_{j=1}^N h_j(b)g_j(x)$ ($N\ge1$)  with bounded uniformly continuous $h_j$ and integrable $g_j$ follows from uniform continuity. For density, truncate values and restrict to increasing sets of finite $\nu$-measure by dominated convergence. There, product $L^2$ approximation controls this norm by Cauchy--Schwarz. Approximate by finite sums of rectangle indicators and use regularity of $\mu$ to approximate the first factors by continuous functions on the ambient space with compact support. Hence the product error is bounded by
\[
 \|P f_1-f_1\|_{2,1}\|p_2\|_2+
 \|p_1\|_2\|P f_2-f_2\|_{2,1}\longrightarrow0 .
\]

Here $Pf(b,x)=\mu(C)^{-1}\int_C f(u,x)\,\mu(du)$ on each positive cell $C$. Nesting is unnecessary. For the product estimate, write the difference as the change in the first factor times the averaged second factor plus the original first factor times the change in the second. Integrate in $x_1,x_2$ first and apply Cauchy--Schwarz in $b$. Retaining $f_1$ eliminates the first error. Identify densities with their measures. For $g_P,g$ of masses $M_P,M>0$,
write $M(g_P/M_P-g/M)=(g_P-g)+(M-M_P)g_P/M_P$.
By Definition~\ref{def:measures} and the same calculation with $g,g_P$ interchanged,
\[
 2\max\{M,M_P\}\,d_{\rm TV}(g_P/M_P,g/M)
 \le |M-M_P|+\|g_P-g\|_1\le 2\|g_P-g\|_1 .
\]

\end{proof}

\begin{thm}[Joint sampling of contact and grid observations by exit cells]
\label{thm:sample348}
Under Theorem~\ref{thm:pin345} take a Borel portion $B$ of the lateral boundary in a compact interior time band with $0<\Lambda^{\rm base}_e(B)<\infty$. Write $b=(t,z)$ and set
\[
 d\mu=\tfrac12 (n^{\mathsf T}\sigma\sigma^{\mathsf T}n)\,d\lambda,\qquad
 d\eta_1=\mathcal N_tR_0\,d\mu,\qquad
 d\eta_2=\mathcal N_tH_0^e\,d\mu,\qquad
 M=Z_e\Lambda^{\rm base}_e(B).
\]
On this band $\mu(B)<\infty$ and both derivatives belong to $L^2(B,\mu)$, as verified below. Split the cells at each time of a fixed finite interior grid $\pi$, discarding those times themselves. For finite partitions $P$ of vanishing maximum diameter put
\begin{equation}\label{eq:cells348}
 w_C=\frac{\eta_1(C)\eta_2(C)}{\mu(C)},\qquad
 M_P=\sum_{\mu(C)>0}w_C .
\end{equation}
Choose a positive cell with probability $w_C/M_P$ and draw the following three objects independently given the cell.
\begin{enumerate}
\item
Contact time and location with law $\mu(\cdot\cap C)/\mu(C)$.
\item
Forward grid values before first exit conditional on exit in $C$.
\item
Reverse grid values before first exit, normalizing the measure weighted up to exit as in Theorem~\ref{thm:join345} within the cell and restoring physical time order.
\end{enumerate}
Then $M_P\to M$ and the resulting joint law converges in total variation to
\[
 \frac{\mathbf1_B(b)\Lambda^{\rm base}_e(db)}{\Lambda^{\rm base}_e(B)}
 \,K^e_{t,z}\circ X_\pi^{-1}(d\mathbf x),
 \qquad X_\pi=(X_s)_{s\in\pi}.
\]
Instead of the first draw one may retain the actual exit of the second draw. The empty grid gives the contact alone.
\end{thm}
\begin{proof}
In each grid gap the exits with their pre-exit observations have densities $f_i$ relative to $\mu$ times Lebesgue measure on the positions, using a unit atom for no observations. Forward, multiply the chain of killed densities through the last observation by $2j^+/(n^{\mathsf T}\sigma\sigma^{\mathsf T}n)$ from that position. In reverse, multiply $H_0^e$ at the first encountered observation by the successive kernels in reverse traversal (arguments in increasing physical time) and finally by $2j^-/(n^{\mathsf T}\sigma\sigma^{\mathsf T}n)$. These are the joint densities in the proof of Corollary~\ref{cor:grid346}, with marginals $p_1=\mathcal N_t R_0,p_2=\mathcal N_t H_0^e$.
Within a cell the conditional observation densities are $P f_i/P p_i$. Including cell selection and the first draw gives density $(P f_1)(P f_2)/M_P$, or $f_1(P f_2)/M_P$ if retaining the forward exit. Apply Lemma~\ref{glem:pair348} on each gap and use conditional independence in Theorem~\ref{thm:join345}.
Here $M_P$ is the mass before normalization. In both versions cell $C$ has mass $\mu(C)(Pp_1)(Pp_2)=w_C$, and the limit has mass $\int_Bp_1p_2\,d\mu=M$. Selection is restricted to partitions with $M_P>0$, automatic for sufficiently fine partitions. If a marginal vanishes on a cell, its nonnegative joint density vanishes there almost everywhere. The choice of conditional law there is immaterial.

For localization, on smaller chart patches use the area bound and Lemma~\ref{qlem:energy343}, and on exterior-ball patches use the local forms of \eqref{eq:linear339}, \eqref{eq:trace339} and the area estimate. For a pinned end start from the bounded density after positive elapsed time. The part of $\Sigma_G$ over the closed band is compact and contains $B$. Finitely many smaller patches suffice, which proves the required bounds on all of $B$.

More generally, if one has only countably many such patches and $0<\Lambda^{\rm base}_e(B)<\infty$, take a countable cover by these patches and intersect $B$ with the union of the first $m$ to form $B_m$, where the stated finiteness holds. Conditioning on $B_m$ costs $\Lambda^{\rm base}_e(B\setminus B_m)/\Lambda^{\rm base}_e(B)\to0$ in total variation. First refine for each $m$, then increase $m$.

Explicitly, start once $\Lambda^{\rm base}_e(B_m)>0$ and take the normalized partition error below $1/m$ on each $B_m$. With nonuniform local bounds this does not justify arbitrary refinements on all of $B$.

\end{proof}

\paragraph{Implementation without exit probabilities for cells.}
For a localized finite partition let $\mu_*=\min_{\mu(C)>0}\mu(C)$. Generate independent forward and reverse paths, starting the latter uniformly in $G(T)$ for a free end or at $c$ for a pinned end. Let $W$ be the reverse weight and $L=\exp(T\|c_-\|_\infty)$ its upper bound. Only when both first exits lie in the same positive cell $C$, accept with probability
\[
 \frac{W}{L}\frac{\mu_*}{\mu(C)} .
\]
Keep the forward exit and both sets of grid values. Indeed, for $d_\star=|G(T)|,d_c=1$, acceptance in cell $C$ has probability $\mu_*w_C/(Ld_e)$, so overall acceptance also determines $M_P$. Efficiency can decrease on refinement. This procedure presumes exact exits, weights and cell measures. Keep the observations without splicing paths at two different exits.
Indeed, let $E_1,E_2$ denote the two observation events within a cell and also write $\eta_i$ for the marked exit measures. Their joint probability with acceptance in $C$ is
\[
 \frac{\mu_*}{L d_e\mu(C)}
 \eta_1(C,E_1)\eta_2(C,E_2).
\]
The forward event may also restrict the exit point. Independence and weighting by $W$ give this identity, with $W$ used exactly once. The factor $d_\star$ converts the uniform reverse start to Lebesgue measure.

For the signed boundary integral on $B$, multiply the normalized sample average of $(\mathsf V\cdot n)F$ by $M/Z_e$ and subtract in \eqref{eq:pin345}. For bounded grid tests the convergence above also permits replacing $M$ by $M_P$. On a fixed partition, replacing only cell weights by nonnegative $\widetilde w_C$ with positive sum and common conditional kernels adds at most $\sum_{C\in P}|\widetilde w_C-w_C|/M_P$ in total variation. Time discretization of exits and errors in conditional kernels require separate estimates.

\paragraph{Cells on a moving rectangle.}
Let $G(t)=(0,2)\times(vt,vt+2)$, $b(x)=(\tanh x_1,v)$ and $\sigma=I_2$. Divide each face by time and arclength from one end. Then $\mu(C)=\Delta t\,\Delta r/2$, with no area factor from the velocity. The two killed coordinate kernels are $k_{t-s}(x_1,y_1)$ of the preceding subsection and
\[
 \sum_{j\ge1} e^{-(t-s)\omega_j^2/2}
 \sin(\omega_j(x_2-vs))\sin(\omega_j(y_2-vt)).
\]
The latter solves the backward equation with zero lateral data and reproduces terminal data by completeness of the sine basis. Multiply by independence and differentiate inward at the final position for forward exit and at the initial position for reverse exit. For a free end integrate the future kernel over its terminal position. Integrate each derivative separately against $d\mu$ before applying \eqref{eq:cells348}. Correlation prevents this factorization, but Theorem~\ref{thm:sample348} still uses the original covariance.

\subsection{Exit error and acceptance on a moving rectangle with correlation}
\label{subsec:delay349}
Choose the monitoring mesh $h$ separately from the lateral resolution $n$. Let $X$ be planar Brownian motion from an interior point, with covariance rate and slices
\[
 \sigma\sigma^{\mathsf T}=\begin{pmatrix}1&\rho\\ \rho&1\end{pmatrix},\quad
 |\rho|<1,\qquad G(t)=(0,2)\times(vt,vt+2),\quad 0\le t\le T.
\]
The reverse drift and potential vanish and the reverse slices are $G(T-s)$. Use elapsed time in either direction. Interpolate the path linearly between grid times. In the first interval ending outside, take the first zero of the linearly interpolated signed distances to the supporting lines, positive inside. Denote the true exit by $\tau$, the interpolated exit by $\tau_h$ and the first outside grid time by $\sigma_h$, all capped at $T$. Include both endpoints in the deterministic grid.
\begin{prop}[Errors in exit time and position for a moving rectangle]
\label{prop:delay349}
For maximum step $h\le1$ and $C$ depending only on $T,|v|$,
\[
 0\le \sigma_h-\tau_h\le h,\qquad
 \mathbb{E}|\tau_h-\tau|\le h+\mathbb{E}(\sigma_h-\tau)\le h+C\sqrt h .
\]
The interpolated position satisfies $\mathbb{E}|X^h_{\tau_h}-X_\tau|^2\le C\sqrt h$.
\end{prop}
\begin{proof}
The four inequalities are affine in space-time, giving the first bound. On $\tau<T$ choose the first hit face measurably, breaking ties by index. Its signed distance $Y$ to the supporting line starts at zero there. By the strong Markov property it has variance rate one and drift $\beta\in\{0,v,-v\}$ thereafter. Insert $\tau$ in the grid and proceed to $\sigma_h$. At each step start $0\le Y\le2$. For $k>2|v|$ use $V(y)=1-e^{-ky}$. The conditional mean increment over a step of length $l$ equals
\[
 -e^{-ky}\{\exp[(k^2/2-k\beta)l]-1\}
 \le -e^{-2k}(k^2/2-k|v|)l .
\]
To bound the negative part at stopping, condition on a step ending at $Y'<0$. Then $-Y'/\sqrt l$ is the excess of a standard normal above $a=(y+\beta l)/\sqrt l\ge-|v|$. Its density on $r>0$ is proportional to $\exp(-r^2/2-ar)$. The ratio to the density at $a=-|v|$ is nonincreasing, giving stochastic domination by that case. Thus $e^x-1\le xe^x$ bounds the conditional expectation of $V(Y')^-$ by $C\sqrt h$. Multiply by the crossing probability at each still active step and sum. These crossings force stopping, so their probabilities sum to at most one. Stopping on another face with $Y'\ge0$ contributes no negative part. Summing the drift bounds now gives the time estimate.
For positions, optional sampling at $\tau$ and $\sigma_h$ gives $\mathbb{E}|X_{\sigma_h}-X_\tau|^2=2\mathbb{E}(\sigma_h-\tau)$. For a grid of $N$ intervals, let $\Delta_jX$ be a grid increment of length $l_j$. Diagonalizing $\sigma\sigma^{\mathsf T}$ gives
\[
 \mathbb{E}|\Delta_jX|^4=l_j^2\{(\operatorname{tr}(\sigma\sigma^{\mathsf T}))^2+2\operatorname{tr}((\sigma\sigma^{\mathsf T})^2)\}
 =(8+4\rho^2)l_j^2\le12l_j^2 .
\]
Thus $\mathbb{E}|X^h_{\tau_h}-X_{\sigma_h}|^2\le \mathbb{E}\max_{j\in\{1,\ldots,N\}}|\Delta_j X|^2\le(12Th)^{1/2}$ since $\sum_{j=1}^N l_j^2\le Th$. The triangle inequality in $L^2$ proves the claim without optional sampling at $\tau_h$.
\end{proof}

\begin{cor}[Order of the two refinements]
\label{cor:rate349}
Take an interior interval $J$ with closure in $(0,T)$, $B=\{(t,z):t\in J,z\in\partial G(t)\}$ and $\Lambda^{\rm base}_e(B)>0$. Use $n$ equal divisions in time and $n$ in arclength on each face. For pair acceptance probabilities with exact and interpolated exits, respectively,
\[
 n^2\alpha_n\longrightarrow |J| Z_e\Lambda^{\rm base}_e(B)/d_e,\qquad
 |\alpha_{n,h}-\alpha_n|\le C\left(\sqrt{n\epsilon}+
 \frac{\sqrt h}{\epsilon^2}\right),\qquad 0<\epsilon<1 .
\]
At fixed $n$ with $\alpha_n>0$, resampling contact from $\mu$ within the selected cell gives convergence in total variation of the accepted law to its exact-exit counterpart on that partition as $h\downarrow0$. Then $n\to\infty$ gives Theorem~\ref{thm:sample348}.
\end{cor}
\begin{proof}
The normal variance is one on each face, so $\mu(C)=|J|/n^2$ and $W=L=1$. Thus $\alpha_n=|J|M_P/(n^2d_e)$. Couple on the same paths, using one symbol for exits outside the band or no exit. Proposition~\ref{prop:delay349} bounds the probability of a time or position discrepancy exceeding $\epsilon$ by $C\sqrt h/\epsilon^2$. Otherwise a label change requires true exit within $C_v\epsilon$ of a time cut or an arclength cut, including corners. Take $\epsilon$ smaller than the margin to $0,T$, enlarging constants for larger values. On a slightly wider interior band these strips have $\mu$-measure $O(n\epsilon)$. Apply Cauchy--Schwarz to the two square integrable exit densities from the chart estimates.
Matching labels give identical decisions and common within-cell draws. If $q$ sums the two mismatch probabilities then $|\alpha_{n,h}-\alpha_n|\le q$. At fixed $n$ let $h\downarrow0$ and then $\epsilon\downarrow0$, so $q\to0$. For $\alpha_n>0$ the approximate acceptance is eventually positive, and normalization bounds the accepted total variation error by $2q/\alpha_n$. To retain observations, monitor also at observation times and split cells there. Apply the area correction following \eqref{eq:cells348} and fixed-partition convergence. The equal-area asymptotic need not apply after unequal splitting.
On the equal-area partition, choosing $\epsilon=(h/n)^{1/5}$ for $0<h<1$ gives $q\le C n^{2/5}h^{1/10}$. Since $n^2\alpha_n$ has a positive limit, $n^{24}h\to0$ suffices for the normalized error to vanish as $n\to\infty$. This is a sufficient bound, with no claim of optimality.
\end{proof}

\paragraph{Estimating acceptance with all pairs.}
For equal areas and $W=L=1$, generate two independent samples of size $N$, one per direction. With counts $N_i(C)$, put
\[
 \widehat\alpha=\frac1{N^2}\sum_{C\in P} N_1(C)N_2(C).
\]
Exclude the outside symbol. This is the conditional expectation given both samples of the one-to-one acceptance fraction after randomly permuting the second sample. It is unbiased with variance no larger than for one-to-one pairing. The $N^2$ pairs are dependent. Independent batches allow estimation of standard errors. Averaging does not improve the acceptance probability of a single trial.

\paragraph{Checking exit labels.}
Conditional on the endpoints over length $l$, the midpoint is their average plus a centered Gaussian of covariance $l\sigma\sigma^{\mathsf T}/4$. In either coordinate the one-sided probability of deviation above $r$ from linear interpolation is $\exp(-2r^2/l)$ by reflection at $r$ and the ratio of Brownian densities at $2r$ and zero at time $l$. Thus the failure probability for two coordinates and both signs is at most $4\exp(-2r^2/l)$ without removing correlation.
Skip a segment if all four distances exceed $r$ at both ends. Otherwise bisect. At the depth limit retain candidate intervals up to the first observed outside point and enlarge endpoint arclength ranges by $r$ on both sides. Flag ambiguity if multiple labels remain or an in-band exit cannot be distinguished from survival. With $r=\sqrt{22l}$ and selection before inspecting the segment interior, a union bound gives at most $4K e^{-44}$ for any envelope failure in the first $K$ tests. This finite-depth reference is an approximation.

\subsection{Necessity of the time component in a repeated contact formula}
Take planar Brownian motion in the unit disk from zero, with a free end or pinned at zero. Let $P(x_1,x_2)=(-x_2,x_1)$ and $0\ne f\in C_c^\infty(0,T)$. Use $\mathsf V_1(t,x)=f(t)Px$ twice. Since $P^\top=-P$, \eqref{eq:CP} holds and $S_1=I(f'Px,0)$. Tangency removes both contacts. The line coefficient in \eqref{eq:pull350} is $ff'(P^2+P^\top P)x=0$. The time coefficient is $|f'Px|^2$. For $F=1$, \eqref{eq:repeat350} gives
\[
 \mathfrak d_1 S_1=\int_0^T(f'(t))^2|X_t|^2dt,\qquad
 \mathbb{E}_{Q_e}[S_1^2]=\mathbb{E}_{Q_e}\int_0^T(f'(t))^2|X_t|^2dt .
\]
Thus even the constant test detects omission of the time component for nonzero $f$. The right side is positive because the law at each interior time has a density.

\section{Mathematical facts used in this paper}\label{app:facts}

We state the results used in the proofs in the notation of this paper.
Each setting introduced here applies only within its subsection.

\subsection{Weak Rellich identity on Lipschitz domains}\label{app:facts-rellich393}
\begin{fact}[Rellich identity for zero trace (Ancona for $d\ge2$)]\label{fact:rellich393}
For an open set $D\subset\mathbb R^d$, use the space $H^1(D)$ of square integrable functions with square integrable weak first derivatives, with
$\|u\|_{H^1(D)}^2=\int_D(|u(x)|^2+|\nabla u(x)|^2)\,dx$.
Let $H_0^1(D)$ be the closure of $C_c^\infty(D)$ in this norm. In a boundary integral an $H^1$ test denotes its trace.
Let $D\subset\mathbb R^d$, $d\ge1$, be bounded and Lipschitz, $\nu(x)$ its outward unit normal, $dS=d\mathcal H^{d-1}|_{\partial D}$ and $\sigma:\mathbb R^d\to\mathbb R^{d\times d_{\mathrm W}}$ such that $\sigma\sigma^{\mathsf T}$ is Lipschitz with $\lambda I\le (\sigma\sigma^{\mathsf T})(x)\le\Lambda I$, $0<\lambda\le\Lambda<\infty$. Put $B_tu=\operatorname{div}(\sigma\sigma^{\mathsf T}\nabla u)$ (the index $t$ is fixed). If $u\in H_0^1(D)$ and $B_tu\in L^2(D)$ then $N_tu\in L^2(\partial D,dS)$ is characterized by
\[
 -\int_{\partial D}(\nu^{\mathsf T}\sigma\sigma^{\mathsf T}\nu)(x)N_tu(x)\phi(x)\,dS(x)
 =\int_D(\phi(x)B_tu(x)+\nabla\phi(x)^{\mathsf T}(\sigma\sigma^{\mathsf T})(x)\nabla u(x))\,dx
 \quad(\phi\in H^1(D)).
\]
For $u,v$ satisfying these conditions and $X\in C_c^1(\mathbb R^d;\mathbb R^d)$ one has
\begin{equation}\label{eq:rel340}
\begin{aligned}
 \int_{\partial D}(X\cdot\nu)(\nu^{\mathsf T}\sigma\sigma^{\mathsf T}\nu)N_tu\,N_tv\,dS
 &=\int_D\{(X\cdot\nabla v)B_tu+(X\cdot\nabla u)B_tv
 +\nabla u^\top M_X\nabla v\}\,dx,\\
 M_X&=DX\,\sigma\sigma^{\mathsf T}+\sigma\sigma^{\mathsf T}(DX)^\top\\
 &\quad-(X\cdot\nabla)(\sigma\sigma^{\mathsf T})-(\operatorname{div}X)\sigma\sigma^{\mathsf T} .
\end{aligned}
\end{equation}
\end{fact}
For $d\ge2$, use Ancona~\cite[Corollaries 1, 2 and Remark 5.2]{An340}. The right side of the conormal identity above vanishes on zero-trace tests and depends only on the trace. With zero Dirichlet values the boundary gradient in the Rellich formula is the outward conormal divided by $(\nu^{\mathsf T}\sigma\sigma^{\mathsf T}\nu)$ times $\nu$, namely $-\nu N_tu$. Thus the quadratic boundary factor is $(\nu^{\mathsf T}\sigma\sigma^{\mathsf T}\nu)(N_tu)^2$. Subtract the identities for $u+v$ and $u-v$ and divide by four to get \eqref{eq:rel340} without assuming pointwise gradient limits.

For $d=1$, the bounded Lipschitz open set is a finite union of intervals. On each interval, $((\sigma\sigma^{\mathsf T})u')'=B_tu\in L^2$ gives $(\sigma\sigma^{\mathsf T})u'\in H^1$ and hence $u'\in H^1$, since $1/(\sigma\sigma^{\mathsf T})$ is Lipschitz. Likewise $v'\in H^1$. The endpoint traces yield $N_tu=-\nu u'$ and the conormal identity by integration by parts. Integrating
\[
 \big(X(\sigma\sigma^{\mathsf T})u'v'\big)'=Xv'\big((\sigma\sigma^{\mathsf T})u'\big)'+Xu'\big((\sigma\sigma^{\mathsf T})v'\big)'+\big((\sigma\sigma^{\mathsf T})X'-X(\sigma\sigma^{\mathsf T})'\big)u'v'
\]
on the intervals gives \eqref{eq:rel340} with counting measure on the endpoints.

\subsection{Weak solutions and martingale problems (Kurtz\texorpdfstring{~\cite{Kurtz2011}}{})}\label{app:facts-MP}

\begin{fact}[Weak solution laws for a fixed drift and diffusion matrix]\label{fact:MP}
Let $b:[0,T]\times\mathbb R^d\to\mathbb R^d$ and
$\sigma:[0,T]\times\mathbb R^d\to\mathbb R^{d\times d_{\mathrm W}}$ be Borel measurable.
For each $R>0$, assume that some nonnegative $m_R\in L^1(0,T)$ satisfies, for almost every $t$,
\[
 |b(t,y)|+\|\sigma(t,y)\|_{\rm HS}^2\le m_R(t)
 \qquad (|y|\le R).
\]
In particular, locally bounded coefficients suffice. Fix $0\le s<T$ and $x\in\mathbb R^d$. On the space of continuous paths
$\PathSp{[s,T]}=C([s,T];\mathbb R^d)$ let $X_v(w)=w(v)$. Use the generator
\[
 L_tf(y)=b(t,y)\cdot\nabla f(y)
   +\tfrac12\operatorname{tr}\big[(\sigma\sigma^{\mathsf T})(t,y)D^2 f(y)\big].
\]
A probability measure $P$ on $\PathSp{[s,T]}$ is called
a \emph{solution of the martingale problem for $L$ starting from $(s,x)$} if $P(X_s=x)=1$ and,
for all $f\in C^2_c(\mathbb R^d;\mathbb R)$,
\[
 f(X_v)-f(X_s)-\int_s^v(L_tf)(X_t)\,dt\qquad(s\le v\le T)
\]
is a $P$-martingale with respect to the filtration generated by the coordinate process.
Then the following hold.
\begin{enumerate}[label=(\roman*)]
\item A probability measure $P$ on $\PathSp{[s,T]}$ is a solution of the martingale problem
for $L$ starting from $(s,x)$ if and only if $P$ is the law of some weak solution of
\eqref{eq:physSDE} with $X_s=x$.
\item Hence uniqueness in law of weak solutions of \eqref{eq:physSDE} with $X_s=x$ is
equivalent to uniqueness of solutions of the martingale problem for $L$ starting from $(s,x)$.
In particular, for any Borel measurable
$\widetilde\sigma:[0,T]\times\mathbb R^d\to\mathbb R^{d\times\widetilde d_{\mathrm W}}$
($\widetilde d_{\mathrm W}$ arbitrary) with
$\widetilde\sigma\,\widetilde\sigma^{\mathsf T}=\sigma\sigma^{\mathsf T}$, existence of weak
solutions and uniqueness in law for $\sigma$ are equivalent to those for $\widetilde\sigma$,
and the laws of the weak solutions for both coincide.
\end{enumerate}
\end{fact}

\noindent\emph{Correspondence with the source.} Theorem~1.1 and Corollary~1.3 of
Kurtz~\cite{Kurtz2011} state (i) and the first half of (ii) for time-independent locally
bounded coefficients $\sigma(x)\in\mathbb R^{d\times m}$, $b(x)$ and the domain
$C^2_c(\mathbb R^d)$ of the generator (regardless of the relative sizes of $m$ and $d$).
For completeness we verify the finite-horizon assertion directly. For a weak solution, apply It\^o's formula. If $\operatorname{supp}f\subseteq\{|y|\le R\}$, the expected bracket of the stochastic integral is bounded by
$\|\nabla f\|_\infty^2\int_0^T m_R(t)\,dt$.
Thus the martingale is square integrable, including in the smaller coordinate filtration. Conversely, test the coordinates and their products with compact cutoffs
up to exits from balls. This gives a continuous local martingale
\[
 M_t=X_t-x-\int_s^t b(l,X_l)\,dl,\quad
 \langle M\rangle_t=\int_s^t(\sigma\sigma^{\mathsf T})(l,X_l)\,dl,
 \qquad s\le t\le T .
\]
Along the path put
\[
 H_t=\lim_{\epsilon\downarrow0}\sigma(t,X_t)^{\mathsf T}
 \big[(\sigma\sigma^{\mathsf T})(t,X_t)+\epsilon I_d\big]^{-1},
 \qquad P_t=H_t\sigma(t,X_t).
\]
By singular value decomposition, $H_t$ is the Moore--Penrose inverse
and $P_t$ and $\sigma(t,X_t)H_t$ are orthogonal projections.
The limit is Borel, so the integrands below are predictable.
On a product extension with an independent $d_{\mathrm W}$-dimensional Brownian motion $B$ put
\[
 W_t=\int_s^t H_l\,dM_l+\int_s^t(I_{d_{\mathrm W}}-P_l)\,dB_l
 \qquad(s\le t\le T).
\]
The bracket rates are
$H_t(\sigma\sigma^{\mathsf T})(t,X_t)H_t^{\mathsf T}=P_t$ and
$I_{d_{\mathrm W}}-P_t$, with zero cross bracket.
This proves integrability even for unbounded $H_t$.
By L\'evy's characterization $W$ is Brownian starting at time $s$.
Since $\sigma(t,X_t)(I_{d_{\mathrm W}}-P_t)=0$ and
$(I_d-\sigma(t,X_t)H_t)\sigma(t,X_t)=0$,
$M_t-\int_s^t\sigma(l,X_l)\,dW_l$ starts at zero and has zero bracket.
This proves (i). Both claims in (ii) follow because the martingale problem
depends only on $b(t,x)$ and $(\sigma\sigma^{\mathsf T})(t,x)$.
The same $m_R$ works for each factor since its squared Hilbert--Schmidt norm is the trace of this matrix.

\subsection{Green functions of the first boundary value problem for uniformly parabolic equations}\label{app:facts-dirichlet}

\begin{setting}[Uniformly parabolic operators on bounded smooth domains]\label{set:dirichlet}
Let $d\in\mathbb N$ and $0<T_0<\infty$, and let $\Omega\subset\mathbb R^d$ be a bounded open
set with $C^\infty$ boundary; that is, for each $z\in\partial\Omega$, there exist a
neighborhood $U_z$, a rotation of coordinates $\mathcal R_z$ and a $C^\infty$ function
$\psi_z:\mathbb R^{d-1}\to\mathbb R$ such that
$\mathcal R_z(\Omega\cap U_z)=\{(y',y_d):y_d>\psi_z(y')\}\cap\mathcal R_z(U_z)$.
For a matrix field $\sigma(t,x)\in\mathbb R^{d\times d_{\mathrm W}}$,
suppose that the entries of $(\sigma\sigma^{\mathsf T})(t,x)$, the functions
$\beta_j(t,x)$, $1\le j\le d$, and $\gamma(t,x)$ are smooth with all derivatives
bounded on a neighborhood of $[0,T_0]\times\overline\Omega$.
Suppose that for some $\nu_0>0$,
\[
 \tfrac12 \xi^{\mathsf T}(\sigma\sigma^{\mathsf T})(t,x)\xi
 \ge \nu_0|\xi|^2
 \qquad ((t,x)\in[0,T_0]\times\overline\Omega,\ \xi\in\mathbb R^d).
\]
This notation covers every symmetric uniformly positive definite leading
matrix. Indeed, one may take $d_{\mathrm W}=d$ and choose $\sigma(t,x)$
to be the positive square root of twice that matrix.
Define
\[
 \begin{aligned}
 (\mathfrak L u)(t,x)
 &=\partial_tu(t,x)
  -\tfrac12\sum_{j,k=1}^d(\sigma\sigma^{\mathsf T})_{jk}(t,x)\,
              \partial_{x_j}\partial_{x_k}u(t,x)\\
 &\quad-\sum_{j=1}^d\beta_j(t,x)\partial_{x_j}u(t,x)-\gamma(t,x)u(t,x).
 \end{aligned}
\]
A function $\Gamma(t,x;\tau,\xi)$ ($0\le\tau<t\le T_0$, $x,\xi\in\overline\Omega$) is called
the \emph{Green function of the first boundary value problem} for $\mathfrak L$ if, taking the
version continuous in the interior pole variable at positive time differences and assigning
zero to poles on the boundary, for each $\tau\in[0,T_0)$ and each
$\varphi\in C(\overline\Omega;\mathbb R)$ vanishing on $\partial\Omega$,
\[
 u(t,x)=\int_\Omega\Gamma(t,x;\tau,\xi)\varphi(\xi)\,d\xi\quad(\tau<t\le T_0),\qquad u(\tau,x)=\varphi(x)
\]
satisfies $u\in C^{1,2}((\tau,T_0]\times\Omega)\cap C([\tau,T_0]\times\overline\Omega)$,
$\mathfrak Lu=0$ (on $(\tau,T_0]\times\Omega$) and $u(t,x)=0$ ($\tau<t\le T_0$,
$x\in\partial\Omega$).
\end{setting}

\begin{fact}[Existence of Green functions, regularity up to the boundary and Gaussian estimates]\label{fact:dirichlet}
Under Setting~\ref{set:dirichlet}, the following hold.
\begin{enumerate}[label=(\roman*)]
\item There exists a unique Green function $\Gamma$ of the first boundary value problem for
$\mathfrak L$. For each fixed $(\tau,\xi)\in[0,T_0)\times\overline\Omega$,
$(t,x)\mapsto\Gamma(t,x;\tau,\xi)$ is continuously differentiable once in $t$ and twice in $x$
on $(\tau,T_0]\times\Omega$, $\Gamma$, $\nabla_x\Gamma$, $D_x^2\Gamma$ and $\partial_t\Gamma$ extend to continuous functions on
$(\tau,T_0]\times\overline\Omega$, and $\Gamma(t,x;\tau,\xi)=0$ for $x\in\partial\Omega$.
\item There exist constants $M_\Omega<\infty$ and $\eta_\Omega>0$ such that, for
$0\le\tau<t\le T_0$ and $x,\xi\in\overline\Omega$,
\[
 |\Gamma(t,x;\tau,\xi)|\le M_\Omega(t-\tau)^{-d/2}e^{-\eta_\Omega\frac{|x-\xi|^2}{t-\tau}},\qquad
 |\nabla_x\Gamma(t,x;\tau,\xi)|\le M_\Omega(t-\tau)^{-(d+1)/2}e^{-\eta_\Omega\frac{|x-\xi|^2}{t-\tau}},
\]
\[
 |\partial_t\Gamma(t,x;\tau,\xi)|+\|D_x^2\Gamma(t,x;\tau,\xi)\|_{\mathrm{op}}\le M_\Omega(t-\tau)^{-(d+2)/2}e^{-\eta_\Omega\frac{|x-\xi|^2}{t-\tau}} .
\]
\end{enumerate}
\end{fact}

\noindent\emph{Correspondence with the source.} We use the construction of Green matrices and
the derivative estimates of Ivasishen~\cite[Theorems~4.1 and~4.3, (4.2), (4.7), (4.16) and \S7.5]{Iva1982} for operators with one unknown
function, second order in space and first order in time.
The uniform ellipticity of Setting~\ref{set:dirichlet} gives parabolicity, and the Dirichlet
boundary condition of order zero satisfies the complementing condition (if the boundary value
of a solution decaying in the normal direction is zero, its coefficient is zero).
In the notation of that paper, $b=n_1=1$ and $n_{11}=m_{11}=0$ for the Dirichlet operator. Thus $\rho_0=-2$ and $\pi_0=-1$. Theorem~4.1 applies directly to zero initial data. In (4.16) with homogeneous equation and zero boundary values only the initial kernel $G_0(P;0,\xi)$ remains. There are no boundary distributions acting on the initial data. Compactness of the smooth fixed boundary gives a finite cover by boundary charts with uniform bounds; the smooth coefficients and charts satisfy every finite H\"older regularity order needed in the cited estimates.
For the integral kernel acting on initial values, taking $j$ spatial derivatives and $i$ time
derivatives, the power of the time difference is $-(d+j+2i)/2$ and the spatial decay is
$\exp(-c|x-\xi|^2/(t-\tau))$ in the second-order case; $(j,i)=(0,0),(1,0),(0,1),(2,0)$ give (ii) after increasing the constant.
The boundary values in (i) follow from the continuity of the derivatives at positive time
differences and the zero boundary condition. For the uniqueness of the representation, we use
the maximum principle and continuity in the interior pole. Start with smooth compactly supported initial data so that all corner compatibility conditions hold. For existence before using the representation, subtract a time polynomial with these initial data as constant term. Determine successive coefficients recursively from the equation at the initial time to make the residual vanish there to any prescribed finite order. All coefficients remain compactly supported in space. The zero-initial-data Green operator applied to the negative residual supplies the correction. Approximate continuous data vanishing on the boundary uniformly by such functions. The maximum principle after exponential damping gives uniform convergence up to the initial time. Away from that time the kernel estimates (also with $j=2,i=0$) permit passage through all derivatives in the equation. Time translation of the initial slice uses the same coefficient bounds and charts and an interval of length at most $T_0$.

\paragraph{Smooth dependence on parameters on a fixed cylinder.}
\label{par:green399}
Suppose that the coefficients in Setting~\ref{set:dirichlet} depend smoothly
on a finite-dimensional parameter $\lambda$ near $\lambda_*$, with locally
uniform bounds on all derivatives and a common ellipticity constant.
Use zero lateral values and smooth initial data depending smoothly on
$\lambda$ with support in a common compact subset of $\Omega$.
The solution depends smoothly on $\lambda$ up to the boundary in any
prescribed finite order of space and time differentiation.

Indeed, translate the initial time to zero. Fix an even integer $m\ge2$
and $0<\alpha<1$. Use the parabolic H\"older spaces of order $j+\alpha$,
counting $\partial_t$ twice. Derivatives of order $j$ are $\alpha$-H\"older
in $|x-y|+|t-s|^{1/2}$ and those of order $j-1$ are
$(1+\alpha)/2$-H\"older in time. Restrict to functions whose zero extension
to earlier times has this regularity. Let $Y$ be this space for $j=m$,
and $X$ the space for $j=m+2$ with zero lateral trace.
The zero-initial-data operator in \cite[(4.7)]{Iva1982} gives a bounded
inverse $S_*:Y\to X$ of $\mathfrak L_{\lambda_*}$, by uniqueness.
The product rule gives smooth dependence of
$\mathfrak L_\lambda:X\to Y$ in operator norm. Hence, for $\lambda$
sufficiently close to $\lambda_*$,
\[
 S_\lambda=S_*\bigl[I+(\mathfrak L_\lambda-\mathfrak L_{\lambda_*})S_*\bigr]^{-1}
\]
is smooth by the norm-convergent geometric series. For nonzero initial
data choose the time polynomial $P_\lambda$ above through degree $m/2+1$.
Its coefficients depend smoothly on $\lambda$ and vanish near the boundary.
All time derivatives of $\mathfrak L_\lambda P_\lambda$ through order $m/2$
vanish at zero. Thus $P_\lambda-S_\lambda\mathfrak L_\lambda P_\lambda$
has the required dependence. Increase $m$ as needed.
The constants here can depend on the cylinder.

\subsection{Tightness of probability measures on spaces of continuous paths}\label{app:facts-tight}

\begin{fact}[Tightness and Prokhorov's theorem]\label{fact:tight}
Let $0<T_0<\infty$, and equip $\PathSp{[0,T_0]}=C([0,T_0];\mathbb R^d)$ with the topology of
the uniform norm and the Borel $\sigma$-field. Let $\{P_n\}_{n\in\Lambda}$ be a family of
probability measures on it, and write
$\omega(w,\delta)=\sup\{|w(t)-w(t')|:t,t'\in[0,T_0],\ |t-t'|\le\delta\}$.
The family is called \emph{tight} if, for any $\epsilon>0$, there exists a compact set
$\mathsf K_\epsilon\subset\PathSp{[0,T_0]}$ with $\inf_{n\in\Lambda}P_n(\mathsf K_\epsilon)\ge1-\epsilon$,
and \emph{relatively compact} if every sequence in the family has a weakly convergent
subsequence.
\begin{enumerate}[label=(\roman*)]
\item If there exist positive constants $\nu,\alpha,\beta,M,C$ such that
$\mathbb{E}_{P_n}[|X_0|^\nu]\le M$ and $\mathbb{E}_{P_n}[|X_t-X_s|^\alpha]\le C|t-s|^{1+\beta}$ for all
$n\in\Lambda$ and $s,t\in[0,T_0]$, then $\{P_n\}_{n\in\Lambda}$ is tight.
\item A tight family is relatively compact.
\item A relatively compact family is tight ($\PathSp{[0,T_0]}$ is a complete separable metric
space).
\item A sequence $\{P_n\}_{n\in\mathbb N}$ is tight if and only if the following two
conditions both hold: (a) for any $\eta>0$, there exists $M_\eta$ with
$\sup_{n\ge1}P_n(|X_0|\ge M_\eta)\le\eta$; (b) for any $\epsilon>0$,
$\lim_{\delta\downarrow0}\limsup_{n\to\infty}P_n(\omega(X,\delta)\ge\epsilon)=0$.
\end{enumerate}

Explicitly, relative compactness requires that every sequence $(P_{n_j})$ admit a subsequence and a probability $P$ such that
\[
 \lim_{k\to\infty}\int_{\PathSp{[0,T_0]}}\phi\,dP_{n_{j_k}}=\int_{\PathSp{[0,T_0]}}\phi\,dP
 \quad\text{for all }\phi\in C_b(\PathSp{[0,T_0]};\mathbb R).
\]
\end{fact}

\noindent\emph{Source and derivation.} Applying the compactness theorem of
Prokhorov~\cite[Chapters~1 and~2]{Prokhorov1956} to the complete separable path space gives
(ii) and (iii). Indeed, tightness gives finite spatial nets of any radius $r>0$ missing at most mass $r$ uniformly. Sending covered paths to net points and the remainder to a fixed point costs at most $r$ in the Prokhorov metric. Compactness of the finite simplex and completeness of the probability space in that metric give (ii). Conversely, cover the family by finitely many metric balls of radius $r$. For each center cover all but mass $r$ by finitely many spatial balls of radius $r$ using separability. The union enlarged to closed balls of radius $2r$ misses at most mass $2r$ for any member by the metric inequality. Intersect these closed unions over $r_j\downarrow0$ with $\sum_{j\ge1}2r_j<\epsilon$. This gives a complete totally bounded set as required in (iii). Assertion (iv) follows from the Arzel\`a--Ascoli theorem.
By (a), choose $M$ so that $\sup_{n\ge1}P_n(|X_0|\ge M)\le\epsilon/2$.
By (b), choose $\delta_j\downarrow0$ so that
$\sup_{n\ge1}P_n(\omega(X,\delta_j)\ge1/j)\le\epsilon 2^{-j-1}$ for $j\ge1$.
Indeed, first make the limit superior strictly smaller, then decrease $\delta_j$
to handle finitely many indices by path continuity.
Thus $|w(0)|\le M$ and $\omega(w,\delta_j)\le1/j$ for all $j\ge1$
hold on a closed set of probability at least $1-\epsilon$ under every $P_n$. That closed set is uniformly bounded and
equicontinuous. The converse follows from uniform continuity on compact sets.
For (i), choose $0<\theta<\beta/\alpha$. The probability that the maximum of the adjacent
increments on the dyadic grid of width $T_0 2^{-j}$ exceeds $2^{-j\theta}$ is at most
$C'2^{-j(\beta-\alpha\theta)}$ by Markov's inequality and the union bound.
Summing over $j\ge J$ and chaining between grid points, we obtain
$\omega(w,T_0 2^{-J})\le C_\theta 2^{-J\theta}$ outside this exceptional set.
Finally $\sup_{n\in\Lambda}P_n(|X_0|\ge R)\le M R^{-\nu}$ for $R>0$.

\subsection{Integration by parts for Brownian motion and Brownian bridges between two curves (Funaki and Ishitani\texorpdfstring{~\cite{FIibpf57}}{})}\label{app:facts-FI}

\begin{setting}[Two curves and Wiener measures]\label{set:FI}
Let the time interval be $[0,1]$, and let $g^\pm\in W^{1,p}(0,1)$ for some $p>2$ with
$g^-(t)<g^+(t)$ ($0\le t\le1$). Let
$G(t)=(g^-(t),g^+(t))$, $K_{\rm cl}(G)=\{w\in C([0,1];\mathbb R):g^-(t)\le w(t)\le g^+(t)\ (0\le t\le1)\}$, let
$a\in(g^-(0),g^+(0))$ be an interior point, and let $e=\star$ or an interior point
$c\in(g^-(1),g^+(1))$. With a one-dimensional standard Brownian motion $W$, let
$\mathbb W_\star=\mathcal L((a+W_t)_{0\le t\le1})$,
$\mathbb W_c=\mathcal L((a+t(c-a)+W_t-tW_1)_{0\le t\le1})$ and
$\mu_e(F)=\int_{K_{\rm cl}(G)}F(w)\,\mathbb W_e(dw)$. The direction $h$ is absolutely continuous with
$\dot h\in L^2(0,1)$, $h(0)=0$, and, if $e=c$, also $h(1)=0$; let $D_hF(w)=DF(w)[h]$ and
$X_t(w)=w(t)$. The index $\eta=+1$ represents the upper wall $g^+$, and $\eta=-1$ the lower
wall $g^-$. Let $p_1(t;x,y)=(2\pi t)^{-1/2}e^{-(y-x)^2/(2t)}$, and let $\mathbb W^{s,t}_{x,y}$
be the law of the free Brownian bridge fixed at $x$ at time $s$ and at $y$ at time $t$ (with
mean $x+(u-s)(y-x)/(t-s)$ and centered part $W_{u-s}-\frac{u-s}{t-s}W_{t-s}$).

The covariance of the pinned law is
\[
 \mathbb{E}_{\mathbb W_c}[(X_s-a-s(c-a))(X_t-a-t(c-a))]
 =\min(s,t)-st\qquad(0\le s,t\le1).
\]
\end{setting}

\begin{fact}[Funaki and Ishitani~\cite{FIibpf57}, Theorems~1.1 and~1.2 and Remark~3.2]\label{fact:FI}
Under Setting~\ref{set:FI}, with $z=g^\eta(r)$ and
$K_{[s,t]}=\{w:g^-(u)\le w(u)\le g^+(u),\ s\le u\le t\}$, the limits
\[
 \kappa^{\rm L}_\eta(r)=\lim_{\delta\downarrow0}\frac{\mathbb W^{0,r}_{a,z-\eta\delta}(K_{[0,r]})}{\delta},\qquad
 \kappa^{\rm R}_{\eta,c}(r)=\lim_{\delta\downarrow0}\frac{\mathbb W^{r,1}_{z-\eta\delta,c}(K_{[r,1]})}{\delta}
\]
exist for $0<r<1$. For the free right endpoint put $q=1-r$ and define
$v(u)=\eta(g^\eta)'(r+u)$ for almost every $u\in(0,q)$.
Let $P_{\mathrm{mea},q}$ be the Brownian meander law on $C([0,q];\mathbb R)$, and set
\[
 M_v(w)=\exp\left\{\int_0^q v(u)\,dw(u)-\tfrac12\int_0^q |v(u)|^2\,du\right\},
\]
where the integral is the Wiener-type integral under the meander law (Section 8 of the cited paper; $v\in L^p(0,q)$, $p>2$).
With
\[
 E_r=\{w\in C([0,q];\mathbb R): w(u)\le g^+(r+u)-g^-(r+u)\text{ for all }u\in[0,q]\},
\]
put
\[
 \kappa^{\rm R}_{\eta,\star}(r)=\sqrt{\frac{2}{\pi q}}\int_{E_r} M_v(w)\,P_{\mathrm{mea},q}(dw).
\]
This is the product of the free-end one-wall coefficient and the opposite-wall survival probability in Theorem~1.2 of the cited paper. Defining the contact densities by
\[
 \lambda^\eta_c(r)=\frac{p_1(r;a,z)\,p_1(1-r;z,c)}{2p_1(1;a,c)}\kappa^{\rm L}_\eta(r)\kappa^{\rm R}_{\eta,c}(r),\qquad
 \lambda^\eta_\star(r)=\tfrac12p_1(r;a,z)\,\kappa^{\rm L}_\eta(r)\kappa^{\rm R}_{\eta,\star}(r)
\]
we have, for $F\in C^1_b(L^2(0,1);\mathbb R)$,
\begin{equation}\label{eq:fact-FI}
 \mu_e(D_hF)=\mu_e\Bigl(F\int_0^1\dot h(t)\,dX_t\Bigr)+\sum_{\eta\in\{+1,-1\}}\eta\int_0^1h(r)\,\lambda^\eta_e(r)\,\mathbb{E}^{\eta,r}_e[F]\,dr .
\end{equation}
Here $\mathbb{E}^{\eta,r}_e[F]=\mathbb{E}[F(X_L\cat rX_R)]$. Put $z_\delta=z-\eta\delta$.
The laws of the independent pieces $X_L,X_R$ are the weak limits as $\delta\downarrow0$
of the Brownian bridge from $a$ to $z_\delta$ conditioned on $K_{[0,r]}$ and
the Brownian bridge from $z_\delta$ to $c$ (Brownian motion from $z_\delta$ for $e=\star$)
conditioned on $K_{[r,1]}$, respectively.
We write $\mathbb W^\eta_{{\rm L},r}$ and $\mathbb W^\eta_{{\rm R},r}$ for the laws of these
pieces. Moreover, $\int_0^1|h(r)|\lambda^\eta_e(r)\,dr<\infty$.
For the time interval $[0,T]$, by Brownian scaling $w(t)=\sqrt T\,\bar w(t/T)$, the same
formula holds with $\lambda^\eta_e(r)$ replaced by $T^{-3/2}\bar\lambda^\eta_e(r/T)$.
Here $\bar\lambda$ uses the curves $g^\pm(T\cdot)/\sqrt T$ and starting point $a/\sqrt T$.
The terminal point is $c/\sqrt T$ when pinned and remains free otherwise.
Indeed $\bar h(u)=h(Tu)/\sqrt T$ and $du=dr/T$ give the stated factor.
\end{fact}

\begin{fact}[Funaki and Ishitani~\cite{FIibpf57}, Sections~6 and~8: centered integrals of pieces touching the boundary]\label{fact:FI-BL}
Let $q>0$ and $d_0>0$, and let $\varrho$ be the three-dimensional Bessel bridge of length $q$
from $0$ to $d_0$ ($\varrho_u=|B_u-(u/q)B_q+(u/q)d_0e_1|$ with a three-dimensional standard
Brownian motion $B$ and $e_1=(1,0,0)$), or the Brownian meander of length $q$ started from $0$
(the law obtained by mixing the terminal radius $d_0$ of the former with density
$(d_0/q)e^{-d_0^2/(2q)}$). Let $\bar\varrho(u)=\E[\varrho_u]$, and, for smooth
$f:[0,q]\to\mathbb R$, let $I^{\rm cen}(f)=\int_0^qf(u)\,d(\varrho_u-\bar\varrho(u))$.
Then, for any $v\in\mathbb R$,
\[
 \E\bigl[\exp(v\,I^{\rm cen}(f))\bigr]\le\exp\Bigl(\frac{v^2}{2}\int_0^q f(u)^2\,du\Bigr)
\]
(by a Brascamp--Lieb-type comparison on grids and Brownian scaling).
For $x>0$ and $\|f\|_2>0$, $P(|I^{\rm cen}(f)|>x)\le2\exp(-x^2/(2\|f\|^2_{L^2(0,q)}))$. For $f=0$ the centered integral is zero. Thus $I^{\rm cen}$
extends to a continuous linear map from $L^2(0,q)$ to any $L^k$ ($1\le k<\infty$).
For the bridge, the variance bound improves to
\[
 \mathbb E[|I^{\rm cen}(f)|^2]\le
 \int_0^q f(u)^2\,du-\frac1q\left(\int_0^q f(u)\,du\right)^2 .
\]
Indeed the centered integral of a constant is zero since both endpoints are fixed. Apply the preceding estimate to $f-q^{-1}\int_0^q f(u)\,du$. This agrees with the bridge estimate in~\cite[Section~4, following (4.10)]{comb:FHY2}. The subtraction is unavailable for the meander since its terminal value has variance $(2-\pi/2)q$ by the density above.
\end{fact}

\noindent\emph{Conditions for the convex comparison.}
Proposition~4.1 and Theorem~4.2 of \cite{comb:FHY2} apply to the centered exponential moment above.
For the three-dimensional Bessel process on the unit interval, the drift $b_{\rm Bes}(x)=1/x$ ($x>0$) satisfies $b'_{\rm Bes}(x)=-1/x^2\le0$ and $b_{\rm Bes}(x)^2+b'_{\rm Bes}(x)=0$. Zero is an entrance boundary. These are their conditions (A.1), (A.2).
For the bridge fix the terminal point. For the meander use the parameters $(\delta',\delta)=(1,3)$ of their generalized meander; equality holds in $0<\delta'\le(\delta-1)/2$. With the convex test $z\mapsto\exp(vz)$, Brownian scaling gives the displayed estimate on $[0,q]$. For the bridge, removing the constant component improves the variance factor of the exponential estimate to $\int_0^q f(u)^2\,du-q^{-1}(\int_0^q f(u)\,du)^2$. No assertion on powers from Part~I~\cite{comb:FHY1} is needed for this comparison.

\paragraph{Passage to a contact endpoint.}
We give details for Facts~\ref{fact:FI} and~\ref{fact:FI-BL}. Corollaries~2.3 and~5.2 of~\cite{FIibpf57} concern the weak limits of conditional laws. Such limits alone do not determine the first-order masses in Remark~3.2(1) and Theorem~1.2 of that paper. We verify the normalization for the Sobolev walls of Setting~\ref{set:FI}, including the free right piece.

Orient each piece away from contact at $r$, writing $t=r+\theta u$ with $\theta=-1$ on the left and $\theta=1$ on the right. Its length $q$ is $r$ or $1-r$, respectively. The distance coordinate $\eta(g^\eta(t)-X_t)$ starts at $\delta>0$. Define
\[
 v(u)=\eta\theta\dot g^\eta(r+\theta u),\qquad
 M_v(w)=\exp\left\{\int_0^q v(u)\,dw_u-\tfrac12\int_0^q v(u)^2\,du\right\}.
\]
Let $P_\delta$ be Brownian motion started at $\delta$ or its bridge to the prescribed distance $d_0>0$, and $P_\delta^+$ its conditional law given positivity. With $E_r^\theta=\{w_u\le (g^+-g^-)(r+\theta u),\ 0\le u\le q\}$, the original probability of remaining in the band, divided by $\delta$, equals
\[
 \frac{P_\delta(\min_{0\le t\le q}w(t)>0)}{\delta}\,
 \frac{\mathbb E_{P_\delta^+}[M_v\mathbf1_{E_r^\theta}]}
      {\mathbb E_{P_\delta}[M_v]} .
\]
Indeed, deterministic translation gives $M_v$ before pinning. Gaussian conditioning gives the denominator
\[
 \mathbb E_{P_\delta}[M_v]=
 \exp\left\{\frac{d_0-\delta}{q}\int_0^q v(u)\,du
             -\frac{1}{2q}\left(\int_0^q v(u)\,du\right)^2\right\}
\]
for the bridge and one for the free end. By reflection the first factor is $(1-e^{-2\delta d_0/q})/\delta$ or $(2\Phi(\delta/\sqrt q)-1)/\delta$, where $\Phi$ is the standard normal distribution function. The limits are $2d_0/q$ and $\sqrt{2/(\pi q)}$, respectively.

For the bridge, $P_\delta^+$ is the radial bridge of three-dimensional Brownian motion. Indeed integration over the sphere gives the radial transition density $(y/x)[p_1(u;x,y)-p_1(u;x,-y)]$ for $x,y>0$, and the ratios telescope on pinning. Conditional on its terminal direction, the vector bridge has endpoints of norms $\delta,d_0$. Rotating the terminal vector to $d_0e_1$ changes no radius, and dropping the initial vector changes every radius by at most $\delta$ in the same bridge realization. For the free end the terminal density
\[
 \frac{p_1(q;\delta,y)-p_1(q;\delta,-y)}{2\Phi(\delta/\sqrt q)-1}
 \le C_q y e^{-y^2/(4q)}\qquad(y>0,\ 0<\delta\le1)
\]
converges to $(y/q)e^{-y^2/(2q)}$ by differentiation. The bound follows from $1-e^{-2\delta y/q}\le2\delta y/q$. This proves both flat weak limits. The limiting laws give zero mass to the boundary of $E_r^\theta$. On compact interior intervals they are locally absolutely continuous with respect to Brownian motion by the reflected kernel. A touch without crossing has probability zero by deterministic Cameron--Martin translation and the reflection principle. The initial gap is positive, and the other endpoint is either strictly inside or has a density.

To pass the weights to the limit, fix $q$ and, for a bridge, $d_0$. For a smooth $f$ let $L_f(w)=\int_0^q f\,dw$. On a grid use its polygonal approximation. Restrict the Gaussian vector to positive coordinates. For any linear statistic $L$ of this vector, completing the square shows that the logarithm of its conditional moment generating function minus $s^2\operatorname{Var}_{\rm free}(L)/2$ is concave in the tilt $s$. Here the variance is before restriction. Indeed the remaining term is affine plus the log of the Gaussian mass of a translated convex set.
For completeness, integration in one coordinate preserves log concavity. For two nonzero sections with integrals $m_0,m_1$, let $x_i(a)$ be their normalized quantiles, $0<a<1$. At $(1-\alpha)x_0(a)+\alpha x_1(a)$ the intermediate section is at least $\prod_{i=0}^1(m_i/x_i'(a))^{\alpha_i}$, where $\alpha_0=1-\alpha$, $\alpha_1=\alpha$, $0<\alpha<1$. The Jacobian is at least $\prod_i x_i'(a)^{\alpha_i}$ by the arithmetic-geometric mean inequality. Integration proves the assertion, and iteration covers all nonfixed coordinates.
The tangent at zero and the free variance bound $\|f\|_2^2$ (averaging $f$ on cells and, for a bridge, removing the constant component) yield
\[
 \mathbb E_{P_\delta^+}
 \exp\{s(L_f-\mathbb E_{P_\delta^+}L_f)\}
 \le \exp(s^2\|f\|_2^2/2).
\]
Here we passed to dense nested grids for fixed $\delta>0$ by integration by parts and Gaussian supremum bounds, since positivity has positive probability and the minimum has no atom at zero.

The conditional mean radius at $u$ is a mixture of means of $|m(u)+\sqrt{u(q-u)/q}\,N|$, where $N$ is standard normal in three dimensions and $m$ interpolates the two vectors. Its derivative in absolute value is at most
\[
 (d_0+\delta)/q+C\bigl(u^{-1/2}+(q-u)^{-1/2}\bigr)
\]
before mixing, by the triangle inequality. For the free end integrate this bound using the terminal density above. Thus $|\mathbb E_{P_\delta^+}L_f|\le C\|f\|_p$ uniformly in $0<\delta\le1$ since $p>2$. The same bounds at $\delta=0$ follow for smooth $f$ by weak convergence and uniform exponential integrability. This also proves the centered estimate in Fact~\ref{fact:FI-BL}.
Approximate $v$ in $L^p$ by smooth functions. The centered bound and the mean estimate give convergence of the logarithms in $L^2$ uniformly in $\delta$, and the exponentials are uniformly bounded in $L^2$. Hence the weights converge in $L^1$ uniformly by $|e^x-e^y|\le |x-y|(e^x+e^y)$. For smooth velocities integration by parts makes the logarithm continuous in the path. We may therefore take the weak limit with the opposite-wall indicator and any bounded continuous path test. The limiting mass is positive by full support of the vector bridge around a radial path with strict clearance from the opposite wall. For a free end integrate over terminal distances inside the band. Division by this mass identifies the conditional piece law.

\paragraph{Contact at a single flat wall.}
For comparison with \cite{BonaccorsiZambotti2004,Zambotti2002} and the preprint \cite[Proposition~4.8 and Remark~4.9]{BDT331}, we derive the two contact terms on a common class of tests. Take only the lower wall zero. Let $\nu$ be the law on $[0,1]$ of the Brownian meander ($\mathrm{mea}$) or of the excursion ($\mathrm{exc}$), the norm of a three-dimensional Brownian bridge from zero to zero. Write $X$ for the coordinate process. Take
\[
 F(X)=\prod_{i=1}^n f_i(X_{t_i}),\quad
 0<t_1<\cdots<t_n<1,\quad
 f_i\in C_c^\infty(0,\infty)\cup\{1\},\quad h\in C_c^\infty(0,1).
\]
Use the killed kernel and its inward derivative
\[
 p^+(u;x,y)=p_1(u;x,y)-p_1(u;x,-y),\qquad
 q^+(u,y)=\partial_x p^+(u;0,y)=2y p_1(u;0,y)/u .
\]
Put $c_0=\int_0^\infty q^+(1,y)\,dy=\partial_y q^+(1,0)=\sqrt{2/\pi}$.
For $t$ off the observation times define $R_F(t,x)$ by evolving $q^+(t,x)/c_0$ forward, and $H_{F,\nu}(t,x)$ by evolving $\int_0^\infty p^+(1-t;x,y)\,dy$ (meander) or $q^+(1-t,x)$ (excursion) backward. More precisely, use these expressions up to the first observation encountered in each direction. At each observation multiply by $f_i$ and continue with $p^+$ over the next interval.
Then $R_F H_{F,\nu}$ is the density of $B\mapsto\mathbb E_\nu[F\,\mathbf1_B(X_t)]$ on $\mathcal B((0,\infty))$ with respect to $dx$. Indeed the radial ratios above telescope. For a pinned end $y$ the normalizing divisor before scaling $R_F$ is $q^+(1,y)$. Mixing with density $q^+(1,y)/c_0$ gives the meander. Dividing numerator and denominator by $y$ and letting $y\downarrow0$ gives the excursion by Gaussian domination, consistently with dropping the terminal vector in the bridge.
Set $m_{F,\nu}(t)=\mathbb E_\nu[F X_t]$. Between observations the forward and backward heat equations give
\[
 \begin{aligned}
 m_{F,\nu}'(t)&=\int_0^\infty R_F(t,x)\,\partial_x H_{F,\nu}(t,x)\,dx,\\
 m_{F,\nu}''(t)&=\tfrac12
 [\partial_x R_F\,\partial_x H_{F,\nu}-R_F\,\partial_{xx}H_{F,\nu}]_{x=0}^{x=\infty}
 =-\tfrac12\partial_x R_F(t,0)\,\partial_x H_{F,\nu}(t,0).
 \end{aligned}
\]
Indeed integrate twice by parts in the term with $x\partial_{xx}R_F$ and differentiate again. Both functions vanish at zero. On compact time intervals between observations the differentiated kernels have Gaussian bounds, with Gaussian decay of the left factor at infinity. The one-sided limits follow by odd reflection since multiplication by $f_i$ preserves smooth odd extensions. The function $m_{F,\nu}$ is continuous and $m_{F,\nu}'(t_i-)-m_{F,\nu}'(t_i+)=\mathbb E_\nu[\partial_i F]$, since on the left the derivative also acts on $f_i$. Here $\partial_i F$ replaces $f_i$ by $f_i'$.

For $F=1$ the two inward derivatives are $t^{-3/2}$ and $c_0(1-t)^{-\alpha_\nu}$, where $\alpha_{\mathrm{mea}}=1/2$ and $\alpha_{\mathrm{exc}}=3/2$. Dividing the product for $F$ by that for $1$ gives $\mathbb E_{\nu}^{t}[F]$ by the same kernel normalization on each interval. This expectation joins an excursion of length $t$ to an independent path of law $\nu$ rescaled by Brownian scaling to length $1-t$. Integrating against $-h''$ piecewise and using $D_h F=\sum_{i=1}^n h(t_i)\partial_i F$ gives
\[
 \mathbb E_\nu[D_h F]
 =-\mathbb E_\nu\!\left[F\int_0^1 h''(t)X_t\,dt\right]
 -\int_0^1\frac{h(t)\,\mathbb E_\nu^t[F]}
 {\sqrt{2\pi}\,t^{3/2}(1-t)^{\alpha_\nu}}\,dt .
\]

\begin{fact}[Laws of bridges touching two walls]\label{fact:FI-house}
In Setting~\ref{set:FI}, let the two walls be of class $C^2$, and let $0<r<s<1$, $z=g^-(r)$
and $y=g^+(s)$. Let $\mathbb W^{r,s}_{z,y}$ be the law of the Brownian bridge before
conditioning, and let $K^\epsilon=\{g^- -\epsilon\le X\le g^+ +\epsilon\text{ on }[r,s]\}$.
By Ishitani, Hatakenaka and Suzuki~\cite[Theorem~3.1]{audit:IHS},
\[
 \mathbb W^{r,s}_{z,y}(\,\cdot\mid K^\epsilon)\ \Longrightarrow\ \mathcal L(H_{[r,s]}^{g^-\to g^+})\qquad(\epsilon\downarrow0).
\]
This law lives on continuous paths with $X_r=z$, $X_s=y$ and $g^-(t)<X_t<g^+(t)$ ($r<t<s$).
To pass to the representation of the original paper on the unit interval starting at zero, set
$t=r+(s-r)v$ and $Y_v=(X_t-z)/\sqrt{s-r}$, and transfer the walls by the same transformation. The strict inequalities simultaneously in time follow from the two-cut decomposition in that theorem. On each compact inner interval with rational endpoints the middle piece is a bridge between interior points conditioned to stay in the band. Contact without crossing has probability zero by local absolute continuity with respect to Brownian motion and immediate crossing at a smooth wall. Take a countable exhaustion.
For the case from the upper wall to the lower wall, take $X\mapsto-X$ and replace the walls by
$(-g^+,-g^-)$.
\end{fact}

\subsection{Integration by parts for Brownian bridges in fixed multidimensional domains (Hariya\texorpdfstring{~\cite{HariyaIbpf57}}{})}\label{app:facts-Hariya}

\begin{setting}[Fixed domains and Brownian bridges]\label{set:Hariya}
Let $D\subset\mathbb R^d$ be a bounded domain for which the divergence theorem holds,
$a,c\in D$ and $\mathcal C=C([0,1];\mathbb R^d)$. With a $d$-dimensional standard Brownian
motion $B$, let $\mathbb W_c=\mathcal L((a+t(c-a)+B_t-tB_1)_{0\le t\le1})$,
$G(t)=D,\ K(G)=\{w\in\mathcal C:w(t)\in D\ (0\le t\le1)\}$ and
$\mu_c(F)=\int_{\mathcal C}\mathbf1_{K(G)}(w)F(w)\,\mathbb W_c(dw)$.
Let $k_D(t;x,y)\,dy=P_x(B_t\in dy,\ t<\tau_D)$ ($\tau_D=\inf\{t\ge0:B_t\notin D\}$, $B_0=x$
under $P_x$) be the Dirichlet heat kernel, $p_d(t;x,y)=(2\pi t)^{-d/2}e^{-|x-y|^2/(2t)}$ and
$c_c=p_d(1;a,c)$. Then $\mu_c(1)=k_D(1;a,c)/c_c$. Let $\nin(z)$ be the inward unit normal and
$\mathcal H^{d-1}$ the surface measure on the boundary, and set
$q_x(v,z)=\nin(z)\cdot\nabla_yk_D(v;x,y)|_{y=z}$. The test functionals are
$F(w)=f(\ell_1(w),\ldots,\ell_N(w))$ with $f\in C^1_b(\mathbb R^N;\mathbb R)$ and bounded
linear functionals $\ell_j$ on $\mathcal C$, and the directions are
$h(t)=\int_0^t\dot h(r)\,dr$ with $\dot h\in L^2((0,1);\mathbb R^d)$ and $h(1)=0$.
For the coordinate process $X_t(w)=w(t)$ put
$D_h F=\sum_{j=1}^N(\partial_jf)(\ell_1,\ldots,\ell_N)\ell_j(h)$ and
$I(h)=\int_0^1\dot h(v)\cdot dX_v$.
In the bridge realization the latter equals $\int_0^1\dot h(v)\cdot dB_v$ since $\int_0^1\dot h(v)\,dv=0$.

With the inward normal, the divergence formula reads for smooth vector fields $V$ near $\overline D$,
\[
 \int_D\operatorname{div}V(x)\,dx
 =-\int_{\partial D}V(y)\cdot\nin(y)\,\mathcal H^{d-1}(dy).
\]
\end{setting}

\begin{assumption}[Conditions (A0)--(A2) of Hariya]\label{as:Hariya}
\begin{enumerate}[label=(A\arabic*),start=0]
\item Assume that the Dirichlet fundamental solution $k_D$ exists. For $P^D_tf(x)=\int_Dk_D(t;x,y)f(y)\,dy$, we have
\[
 \partial_tP^D_tf(x)=\tfrac12\Delta P^D_tf(x),\qquad
 \partial_x^\gamma P^D_tf(x)=\int_D\partial_x^\gamma k_D(t;x,y)f(y)\,dy
\]
for $1\le|\gamma|\le2$, $t>0$, $x\in D$ and $f\in C(D)$ for which the integrals exist.
\item For each $t>0$ and $y\in D$, $k_D(t;\cdot,y)\in C^1(\overline D)$.
\item
$\overline{\{u|_{\partial D}:u\in C^2(D)\cap C^1(\overline D),\ \Delta u=0\}}^{\,\|\cdot\|_{\infty,\partial D}}=C(\partial D)$.
\end{enumerate}
\end{assumption}

\begin{fact}[Hariya~\cite{HariyaIbpf57}, (1.4), Theorem~1.1 and (1.5)]\label{fact:Hariya}
Under Setting~\ref{set:Hariya} and Assumption~\ref{as:Hariya}, the following hold.
\begin{enumerate}[label=(\roman*)]
\item The joint density of the time and position of the first exit of Brownian motion started
at $x\in D$ is
$P_x(\tau_D\in dv,\ B_{\tau_D}\in dz)=\frac12q_x(v,z)\,dv\,\mathcal H^{d-1}(dz)$.
\item Let $\Pi^x_{v,z}$ be the conditional law of the path $t\mapsto B_{t\wedge\tau_D}$
stopped at the first exit from $x$, given the time and position $(v,z)$ of the first exit.
Choosing the two pieces from $a$ and $c$ independently and connecting them by
$\gamma_v(u,u')(t)=u(t)$ ($t\le v$), $=u'(1-t)$ ($t\ge v$), let
$\mathcal B_{v,z}=(\gamma_v)_\#(\Pi^a_{v,z}\otimes\Pi^c_{1-v,z})$.
Then
\[
 \mu_c(D_hF)=\mu_c(F\,I(h))-\frac{1}{2c_c}\int_0^1\!\!\int_{\partial D}\bigl(h(v)\cdot\nin(z)\bigr)\,\mathcal B_{v,z}(F)\,q_a(v,z)\,q_c(1-v,z)\,\mathcal H^{d-1}(dz)\,dv.
\]
\item Let $\mathcal Z_\partial(z)=\int_0^1q_a(v,z)q_c(1-v,z)\,dv$.
For $0<\mathcal Z_\partial(z)<\infty$, set
\[
 P^{a,z,c}_{[0,1]}=\frac{1}{\mathcal Z_\partial(z)}
 \int_0^1\mathcal B_{v,z}\,q_a(v,z)q_c(1-v,z)\,dv.
\]
For $\mathcal H^{d-1}$-almost every such $z$, under this law, the path visits $z$ exactly once, at the interior time
$S_z(w)=\inf\{0<t<1:w(t)=z\}$. The boundary term of (ii) is equal to
\[
 -\frac{1}{2c_c}\int_{\partial D}\mathcal Z_\partial(z)\,
 \mathbb{E}_{P^{a,z,c}_{[0,1]}}\bigl[(\nin(z)\cdot h(S_z))F\bigr]\,\mathcal H^{d-1}(dz).
\]
At points where $\mathcal Z_\partial(z)=0$, $q_a(v,z)q_c(1-v,z)=0$ for $dv$-a.e.\ $v$,
so that the choice of the conditional law does not affect the value.
\end{enumerate}
\end{fact}

\noindent\emph{Finiteness and versions in (iii).}
We verify $\mathcal Z_\partial\in L^1(\partial D,\mathcal H^{d-1})$.
Fix $x\in\{a,c\}$ and a closed ball $K\subset D$ centered at $x$ with positive radius. For $1/2\le v\le1$,
\[
 k_D(v;x,y)\le C_x\int_{1/4}^v\!\int_K k_D(r;\xi,y)\,d\xi\,dr
 \le C'_x k_D(2;x,y)\qquad(y\in D).
\]
Indeed multiply the caloric function $k_D(r;\xi,y)$ by a smooth cutoff supported in $K$ in space, zero up to time $1/4$ and one near $[1/2,1]\times\{x\}$. Apply the free heat kernel to the resulting source and integrate the gradient term by parts. All derivatives of the cutoff are separated from $(v,x)$, so the kernel and its gradient there are bounded uniformly in $v$. The second inequality follows by the semigroup identity since $k_D(2-r;x,\xi)$ is bounded below by a positive constant on $[1/4,1]\times K$.
Both sides vanish at the boundary. By (A1) and symmetry,
$|\nabla_y k_D(v;x,z)|\le C'_x\|\nabla_y k_D(2;x,\cdot)\|_\infty$.
Indeed, if the left gradient is nonzero, move from interior points tending to $z$ in its unit direction. For a common short distance the derivative is positive by continuity, so no such segment can exit. Compare the two kernels at the far ends, let the starting points tend to $z$ and then let the distance decrease to zero. This bounds $|q_x(v,z)|$ as well.
Split the integral at $1/2$. Bound the later factor as above and integrate the earlier one by (i). This proves finiteness.
The product density in (ii) is absolutely continuous with respect to either exit law after reversing the second time. Hence changing a conditional law on an exit null set has no effect. Each stopped piece stays inside before its exit, so the joined path touches the boundary only at the joining time. Disintegration in $z$ gives (iii).

\subsection{Interior regularity of distributional solutions}
\begin{fact}[A full-rank case of H\"ormander's theorem]\label{fact:interior399}
For an open set $U$, write $\mathcal D'(U)$ for the distributions on $U$. The square $Y_j^2$ denotes composition of the first-order differential operator $Y_j$ with itself.
Let $U\subset\mathbb R^{d+1}$ be open. Let $Y_0,\ldots,Y_m$ be smooth real vector fields on $U$ and $c\in C^\infty(U;\mathbb R)$. If the vectors $Y_0(y),\ldots,Y_m(y)$ span $\mathbb R^{d+1}$ at each $y\in U$, then
\[
 u\in\mathcal D'(U),\qquad
 \Bigl(\sum_{j=1}^m Y_j^2+Y_0+c\Bigr)u\in C^\infty(U)
 \quad\Longrightarrow\quad u\in C^\infty(U).
\]
Indeed the rank condition in H\"ormander~\cite[Theorem~1.1]{Hor334} already holds before taking brackets.
\end{fact}

\pdfbookmark[1]{References}{references}

\clearpage
\section{Further examples of directional differentiation}\label{app:397examples}

\begin{example}[The same active direction for two free diffusions]\label{uni397:sing}
Take $d=2$, $d_{\mathrm W}=1$, $\mathcal D_G=S$, $x_0=0$ and observe
only at $T$. For $h_1(t,x)=t e_2$, $e_2=(0,1)^\top$, compare
\[
 X_t=(W_t,0),\qquad \widehat X_t=\left(W_t,\int_0^t s\,dW_s\right).
\]
Both have smooth coefficients and $p(t)=1$ for $t>0$.
For the first process the displaced terminal law is supported on
$\{y\in\mathbb R^2:y_2=vT\}$. For $v\ne0$ this line is disjoint from the original supporting line.
Thus the two laws have distance $d_{\mathrm{TV}}=1$, and the norm of their difference is $2$
(Definition~\ref{def:measures}). For the second the terminal covariance is
\[
 \begin{pmatrix} T&T^2/2\\ T^2/2&T^3/3\end{pmatrix},
 \qquad \det=T^4/12>0 .
\]
If $g$ is its Gaussian density, the displaced density is $g(y-vTe_2)$.
All its derivatives are integrable. Each difference quotient is an
average of translates of the next derivative, and translations are
continuous in $L^1$. Hence every order of differentiation exists in
variation. The count alone does not ensure that the noise reaches
the displaced coordinate.
\end{example}

\begin{example}[Infinitely many changes of the active indices]\label{uni397:switch}
Let $T=1$, $x_0=0$, $k=3$. Choose two nonzero nonnegative functions
$\psi,\widetilde\psi\in C_c^\infty((1/2,1);\mathbb R)$ with disjoint
supports, extended by zero. Put
\[
 u_a(t)=\sum_{\substack{n\ge0\\n\equiv a\pmod3}}2^{-n^2}\psi(2^nt)
 \quad(a=0,1,2),\qquad
 \eta(t)=\sum_{n\ge0}2^{-n^2}\widetilde\psi(2^nt).
\]
These functions are smooth since each derivative of order $j$ has
summands bounded by $C_j2^{-n^2+nj}$. At most one of the four
functions is nonzero at a time. For a nonnegative
$\chi\in C_c^\infty(\mathbb R;\mathbb R)$ equal to one near zero put
$r_j(z)=\chi(z)(\max(z,0))^j$ for $j=2,3$.
Then $r_j$ has Lipschitz derivatives of order $j-1$ and lacks the
classical derivative of order $j$ at zero. Use coordinate vectors $e_i$
and write $\partial_i=\partial_{x_i}$. In each case take
$G(t)=\{x\in\mathbb R^d:x_d>-1\}$.
\begin{enumerate}[label=\textup{(\roman*)}]
\item For $d=4$ take zero drift and noise fields
\[
 \partial_1,\qquad -\sin x_1\,\partial_2+\cos x_1\,\partial_3,\qquad
 (1+r_3(x_4)+\eta(t)r_2(x_4))\partial_4 .
\]
Set $h_i=u_{i-1}e_4$. The first two fields, their bracket and the
last field span uniformly, so $r=2$ suffices. At active times $p(t)=1$.
The second order part of each nonzero commutator uses at most two
derivatives of the squared fourth coefficient, and these are Lipschitz.
The first order term is $u_{i-1}'\partial_4$ at the first step.
One integration by parts gives \eqref{hyp397:form} since the noise
controls $\partial_4$. When $\eta>0$ no field is active, so
$C_b^{1,1}$ in \eqref{hyp397:orders} suffices for the volatility.
\item For $d=2$ take $\sigma=(1,t)^\top$ and $b=a(t,x_2)\sigma$,
where $a(t,z)=r_3(z)+\eta(t)r_2(z)$. Put $V=\partial_1+t\partial_2$,
$f_i=u_{i-1}$ and $h_i=(f_i',tf_i'-f_i)^\top$. Then
\[
 [\partial_t+aV,V]=\partial_2-t(\partial_2 a)V,\qquad
 C_i=(f_i''-(tf_i'-f_i)\partial_2 a)V .
\]
The two columns for the spanning condition have determinant one and
bounded entries, so $r=3$ suffices. Further commutations only
differentiate the scalar coefficient with a minus sign. Since
$p(t)\le1$, at most two derivatives are needed on active times,
where $\eta=0$. The form bound follows directly from control of $V$.
Where $\eta>0$, \eqref{hyp397:orders} requires only $C_b^{1,1}$ for
the drift. The time derivative required at weight two for $b$ is bounded
and continuous.
\item For $d=3$ take zero drift and noise fields
\[
 \partial_1,\qquad \sin x_1\,\partial_2,\qquad
 (1+u_0(t)r_3(x_3)+\eta(t)r_2(x_3))\partial_3 .
\]
Put $h_1=(u_0+u_1+u_2)e_3$, $h_2=u_1e_3$, $h_3=u_2e_3$.
The bracket of the first two noise fields is $\cos x_1\,\partial_2$,
so $r=2$ suffices. Where $u_0>0$ we have $p(t)=1$ and the form
estimate follows as in \textup{(i)}. Where $p(t)=2$ the last noise
coefficient is one, and only the time derivative in the first
commutator remains. Where $\eta>0$ we have $p(t)=0$.
Thus the spatial regularity of the last noise coefficient can change
with $p(t)$ even within the first interval of every finite partition.
\end{enumerate}
The time conditions in Assumption~\ref{hyp397:ass} follow in all cases
from the smooth scalar time factors. Each index occurs arbitrarily
close to zero. Theorem~\ref{hyp397:main} applies even though a count
by the union of the indices on the first interval would require more
spatial regularity.
\end{example}

\begin{example}[An intervening transition without a density]\label{uni397:gap}
Take $T=3$, $d=2$, $d_{\mathrm W}=1$, $G(t)=\{x:x_2>-1\}$ and $x_0=0$.
On $[0,1]$ and $[2,3]$ use $b=0$ and $\sigma=(1,t)^\top$.
Choose nonzero smooth functions $f_1,f_2$ compactly supported in
$(1/4,3/4)$ and $(9/4,11/4)$, respectively, and use the fields of
Example~\ref{uni397:switch}\textup{(ii)} with these functions.
The same bracket and commutator computations with $a=0$ apply.
On $[1,2]$ take
\[
 X_t^1=X_1^1\exp(W_t-W_1-(t-1)/2),\qquad X_t^2=X_1^2 .
\]
This gives a Borel path kernel from every point, with unbounded
volatility and no two-dimensional transition density. Both fields
vanish there, so Proposition~\ref{uni397:join} applies.
\end{example}

\begin{example}[Re-entry with two changes of drift]\label{par397:exreturn}
Let $X=W$ be a standard one-dimensional Brownian motion,
$G(t)=(-\infty,a)$, $a>0$, $k=2$, $h_1(t,x)=h_2(t,x)=t$ and
$\lambda(\mathbf v)=c_1v_1+c_2v_2$ with nonzero real $c_1,c_2$.
Take $\theta(u,t,x)=u$. The auxiliary drift is constant in space,
so Assumption~\ref{par397:ass} holds by Assumption~\ref{dir397:ass}.
In \eqref{par397:PB}, $P_{\{1,2\}}=c_1c_2(W_T^2-T)$.
The drift in \eqref{par397:match} is $m_*=(1+c_1)v_1+(1+c_2)v_2$.
Write $\varphi$ and $N$ for the standard normal density and distribution
function. The probability of re-entry is
\[
 \int_{-\infty}^a e^{m_*y-m_*^2T/2}
       \varphi((2a-y)/\sqrt T)\,\frac{dy}{\sqrt T}
   = e^{2am_*}N((-a-m_*T)/\sqrt T).
\]
Indeed, for zero drift reflection after the first hit of $a$ sends the
terminal value $y<a$ to $2a-y$. Inserting the drift density and completing
the square gives the equality. The mixed derivative to be subtracted
at zero in Corollary~\ref{par397:ret}, for payoff one, is therefore
\[
 (1+c_1)(1+c_2)
 \left\{4a^2N(-a/\sqrt T)-3a\sqrt T\,\varphi(a/\sqrt T)\right\}.
\]
The four terms in the prefactor correspond to the four subsets in
\eqref{par397:mainform}.
\end{example}

\begin{example}[One active direction and several simultaneous drift changes]\label{par397:exrank}
Let $T=1$, $x_0=0\in\mathbb R^2$, $G(t)=\{x:x_2>-1\}$, $b=0$,
$\sigma(t,x)=(1,t)^\top$ and $k\ge2$. Extend a nonzero
$\psi\in C_c^\infty((0,1);\mathbb R)$ by zero and set
$h_i(t,x)=q_i(t)\psi(x_2)e_1$, $e_1=(1,0)^\top$, where the nonzero
smooth $q_i$ on $[0,1]$ have disjoint supports. Take
$\lambda(\mathbf v)=\mathbf v$ and
\[
 g(t,x)=e^{(t-1)/2}\cos x_1,\qquad
 \theta(u,t,x)=\sum_{i=1}^k\frac{u_i\partial_1g(t,x)}{1+u_i g(t,x)}
 \quad(|u_i|<1/2).
\]
Here $\mathfrak Lg=0$. The product of any two first variations of
$\theta$ at zero is $(\partial_1g)^2$ throughout the time interval.
For $V_1=\partial_1+t\partial_2$ and $V_0=\partial_t+\theta V_1$,
\[
 [V_0,V_1]=\partial_2-(V_1\theta)V_1 .
\]
The two spatial columns have determinant one and bounded entries.
This gives \eqref{hyp397:brackets} at weight three. All coefficient
derivatives are bounded at each order and all fields vanish near the
boundary. Thus Assumption~\ref{par397:ass} holds via
Assumption~\ref{hyp397:ass}. The transformed noise column is
$(1+t\sum_{i=1}^k v_iq_i(t)\psi'(x_2),t)^\top$. Here $p(t)\le1$ even though
all $k$ parameters enter the residual on the same interval.
\end{example}

\begin{example}[Residuals with only $k$ continuous parameter derivatives]\label{par397:exjet}
Let $T=1$, $x_0=0$, $U=(-2,2)$, $k\ge2$ and
$\lambda(\mathbf v)=\sum_{i=1}^k v_i$. Set
\[
 d_k(u,t)=|u-t|^{k+1/2}-t^{k+1/2}.
\]
The derivative of order $k+1$ in $u$ fails to exist at $u=t$.
The derivatives through order $k$ are bounded and those through order
$k-1$ are continuously differentiable in $t$. Each of the following
choices satisfies Assumption~\ref{par397:jetass}.
\begin{enumerate}[label=\textup{(\roman*)}]
\item For one-dimensional Brownian motion take $G(t)=(-\infty,1)$,
$h_i(t,x)=t$ and $\theta(u,t,x)=t^{-1/4}d_k(u,t)$ for $t>0$, zero at
$t=0$. The drifts $\widehat b_{u,w}$ are constant in space and bounded
by $C_Kt^{-1/4}$, which is square integrable in time.
\item For two-dimensional Brownian motion take $G(t)=\{x:|x|<1\}$,
$h_i(t,x)=(t\cos x_2,0)^\top$ and
$\theta(u,t,x)=d_k(u,t)(\sin x_1,\cos x_2)^\top$.
Every spatial derivative of $\widehat b_{u,w}$ is uniformly bounded
at each fixed order. In both cases the covariance is the identity and
\eqref{dir397:bounds} holds.
\item Retain the diffusion, domain and directions of
Example~\ref{par397:exrank}, and take $\theta(u,t,x)=d_k(u,t)\sin x_1$.
Then $\widehat b_{u,w}=(1,t)^\top F_{u,w}$ where
$F_{u,w}=(d_k+\sum_{a=1}^{k-1}w_a\partial_u^a d_k)\sin x_1$.
Its bounded continuous time derivative suffices for the time regularity
at weight three. Replacing $\theta$ by $F_{u,w}$ in the bracket of
Example~\ref{par397:exrank} again gives determinant one. Thus
Assumption~\ref{hyp397:ass} applies.
\end{enumerate}
All three choices fail condition \textup{(i)} of
Assumption~\ref{par397:ass}. Conversely, that assumption places no
separate directional condition on the drifts $\widehat b_{u,w}$.
\end{example}

\begin{example}[A displacement at an endpoint]\label{par397:exend}
In Setting~\ref{par397:set} take one-dimensional Brownian motion from
$x_0=0$ and any domain with $0\in G(0)$. Let $k=2$, $D_0=\{1\}$,
$a_1=0$, $d_1=T$, $u_1(t,x)=e^{(t-T)/2}\cos x$,
$h_1(t,x)=t(T-t)$ and $h_2(t,x)=t/T$. Then $n_1(T)=1$.
The inverse terminal flow sends $y_T$ to $y_T-v_2$. Hence
\[
 z(\mathbf v,y)=\frac{1+v_1\cos(y_T-v_2)}{1+v_1e^{-T/2}},
 \qquad z_{\{1,2\}}(y)=-\partial_xu_1(T,y_T)=\sin y_T .
\]
This term in \eqref{par397:ratweight} vanishes if $h_2$ also vanishes at $T$.
\end{example}

\begin{example}[Changes of covariance on disjoint intervals]\label{par397:exsplit}
Take $T=1$, $x_0=0$, $k\ge2$, $a_i=(i-1)/k$, $d_i=i/k$ and
$\eta_i(t)=(t-a_i)^+(d_i-t)^+$, where $y^+=\max(y,0)$.
Use \eqref{par397:match} in each case.
\begin{enumerate}[label=\textup{(\roman*)}]
\item In dimension one take $G(t)=(-2,2+t)$ and a nonnegative
$\chi\in C_c^\infty(\mathbb R;\mathbb R)$ equal to one near zero. Put
\[
 (\sigma\sigma^{\mathsf T})(t,x)=1+\chi(x)(x^+)^3,\qquad
 b(t,x)=t^{-1/3}\chi(x)(x^+)^2\quad(t>0),\qquad b(0,x)=0 .
\]
With $D_0=\varnothing$, $h_i(t,x)=\eta_i(t)$ and
$Q_{\mathbf v}(t)=\sum_{i=1}^k v_i\eta_i(t)$ we obtain
\[
 \begin{aligned}(\sigma^{\mathbf v}(\sigma^{\mathbf v})^{\mathsf T})(t,y)&=(\sigma\sigma^{\mathsf T})(t,y-Q_{\mathbf v}(t)),\\
 b^{\mathbf v}(t,y)&=b(t,y-Q_{\mathbf v}(t))+Q'_{\mathbf v}(t)\end{aligned}
\]
away from the partition points. Here $p(t)\le1$. The weak spatial
derivatives through order three of $\sigma\sigma^{\mathsf T}$ are bounded and those through
order two of $b$ have square integrable time bounds.
Corollary~\ref{dir397:count} applies for every $k$.
\item For one-dimensional Brownian motion take $G(t)=(-1,2)$,
$D_0=\mathcal N$, $h_i(t,x)=\eta_i(t)\sin x$ and
$u_i(t,x)=e^{(t-d_i)/2}\cos x$. The backward heat equation holds, and
the spatial derivative of the flow at zero is $e^{v_i\eta_i(t)}$
for $a_i<t<d_i$. Hence on this interval
\[
 (\sigma^{\mathbf v}(\sigma^{\mathbf v})^{\mathsf T})(t,0)=e^{2v_i\eta_i(t)},\qquad
 R^{\mathbf v}(t,x)=\frac{-v_i e^{(t-d_i)/2}\sin x}{1+v_i e^{(t-d_i)/2}\cos x}.
\]
\item For the diffusion and domain in Example~\ref{par397:exrank},
take $D_0=\mathcal N$, $q_i=\eta_i$ and $u_i(t,x)=e^{(t-d_i)/2}\sin x_1$.
Here $\mathfrak L u_i=0$, $[\partial_t,V_1]=\partial_2$ and the fields
vanish near the boundary. On $(a_i,d_i)$ the transformed noise column
is $(1+tv_i\eta_i(t)\psi'(x_2),t)^\top$ and $R^{\mathbf v}$ is a scalar
multiple of $(1,t)^\top$. Theorem~\ref{par397:ratio} applies via
Assumption~\ref{hyp397:ass}.
\end{enumerate}
\end{example}

\begin{example}[A nonlinear change of the diffusion coefficient]\label{coord397:example}
For a smooth lower wall $g$ take
\[
 \Phi_v(t,z)=g(t)+(1+v)z+v\sin z,\qquad d_v=1+v,\qquad
 \beta_u(t,z)=u\sin z .
\]
For $|v|<1/4$ one has $1/2\le\partial_z\Phi_v\le3/2$.
Let $x_\lambda=\Phi_\lambda(0,d_\lambda)$ and, at
$z=\Psi_\lambda(t,x)$, set
\[
 \sigma_\lambda(t,x)=1+\lambda+\lambda\cos z,\qquad
 b_\lambda(t,x)=g'(t)+\lambda\sin z\,(1+\lambda+\lambda\cos z)
                          -\tfrac12\lambda\sin z .
\]
Inverting the first identity gives $\partial_x\Psi_\lambda=1/\sigma_\lambda$.
The second identity gives the specified $\beta_\lambda$ in
\eqref{coord397:map}. All bounds in Assumption~\ref{coord397:ass}
hold, so \eqref{coord397:diag} includes this state-dependent volatility.
\end{example}

\subsection{An interior maximum with a quadratic spatial term}
\begin{setting}[A quadratic maximum in the interior]\label{max397:model}
Let $T=1$, $t_*=1/2$, $h=1/4$, $s=t-t_*$ and $0<e<h^4/4$.
Let $W,B$ be independent standard Brownian motions of dimensions
$c\ge1$ and one. Fix $z_0,v\in\mathbb R^c$, $b\in\mathbb R$ and a
positive definite quadratic form $P$ on $\mathbb R^c$. Choose
$\psi\in C_c^\infty((0,h);\mathbb R)$ of $L^2$ norm one and a smooth
$\chi:[0,1]\to[0,1]$ with $\chi(0)=0$ and $\chi=1$ on $[h,1]$.
Use the domain $G(t)=\mathbb R^c\times(-\infty,0)$ and the direction
$\chi(t)(b+s)$ in the last coordinate of the diffusion
\begin{equation}\label{max397:X}
 \begin{aligned}
 Z_t&=z_0+vt+\int_0^t(r-t_*)\,dW_r,\qquad
 N_t=\int_0^t\psi(r)\,dB_r,\\
 Y_t[u]&=e\tanh N_t-s^2(P(Z_t)+s^2)+u\chi(t)(b+s),\qquad
 X[u]=(Z,Y[u]).
 \end{aligned}
\end{equation}
Use $\mathcal J_F,D_F$ as in Setting~\ref{max397:set} for
$F\in C_b^2(C([0,1];\mathbb R^{c+1});\mathbb R)$, including smooth bounded
cylindrical tests with bounded derivatives. Write $S_*=e\tanh N_h$
and $\bar D_F(u)=\E[F(X[u])\mathbf1_{[0,\infty)}(S_*+ub)]$.
Let $p_*,\varphi$ be the densities of $Z_{t_*},S_*$.
With $C_t=\int_0^{t\wedge t_*}(r-t_*)^2dr$, $J_t=\int_0^t\psi(r)^2dr$,
form $X^{z,x}[u]$ by substituting in \eqref{max397:X}
\[
 Z_t^z=Z_t+\frac{C_t}{C_{t_*}}(z-Z_{t_*}),\qquad
 N_t^x=N_t+J_t(\operatorname{arctanh}(x/e)-N_h),\quad |x|<e.
\]
For $z,\xi\in\mathbb R^c$ and $\delta\in\{-1,1\}$ put
$W_F(z)=p_*(z)\varphi(0)\E[F(X^{z,0}[0])]$ and define
\[
 H_\delta(\xi)=\sup_{l\ge0}\{l-l^2(P(\xi+\delta vl)+l^2)\}.
\]
\end{setting}

\begin{thm}[Three orders of the correction]\label{max397:peak}
In Setting~\ref{max397:model} the terminal point is inside the domain
for all sufficiently small $|u|$, and $D_1(0)=1/2$.
The functions $\bar D_F,D_F$ are $C^2,C^1$, respectively, near zero.
Define $\Psi(a)$ and $C_\delta(F)$ by the following table, with surface
measure on the unit circle.
\begin{equation}\label{max397:table}
 \renewcommand{\arraystretch}{1.45}
 \begin{array}{c|c|l}
  & \Psi(a)& C_\delta(F)\\ \hline
 c=1&a^{5/3}& W_F(0)\displaystyle\int_{\mathbb R}H_\delta(\xi)\,d\xi\\[2pt]
 c=2&a^2\log(1/a)&
 \displaystyle\frac{W_F(0)}{12}\int_{|\omega|=1}\frac{d\omega}{P(\omega)}\\[3pt]
 c>2&a^2&\displaystyle\int_{\mathbb R^c}\frac{W_F(z)}{4P(z)}\,dz
 \end{array}
\end{equation}
These integrals converge absolutely, $C_+(F)=C_-(F)$ and $C_+(1)>0$.
For $\alpha=5/3$ if $c=1$ and $\alpha=2$ otherwise, as $a\downarrow0$,
\begin{align*}
 D_F(\delta a)-\bar D_F(\delta a)&=\Psi(a)\{C_\delta(F)+o(1)\},\\
 \frac{d}{da}\{D_F(\delta a)-\bar D_F(\delta a)\}
    &=\frac{\Psi(a)}a\{\alpha C_\delta(F)+o(1)\}.
\end{align*}
In particular the survival probability $\mathcal J_1$ has a classical
second derivative at zero exactly when $c>2$.
\end{thm}
\begin{proof}[Proof of Theorem~\ref{max397:peak}]
The variable $x=e\tanh N_t$ is recovered from $(t,Z_t,Y_t[u])$ by
\eqref{max397:X}. Its drift and diffusion coefficient are
$-x(1-x^2/e^2)\psi(t)^2$ and $e(1-x^2/e^2)\psi(t)$, respectively,
so It\^o's formula gives a diffusion with a common interior start.
For $|u|(|b|+1)<e$, the last coordinate is negative for $|s|\ge h$.
For $|s|\le h$ the random height is $S_*$. Thus $D_1(0)=1/2$ by
symmetry, with the critical time $t_*$. Gaussian orthogonal projection
gives the conditional paths of Setting~\ref{max397:model}. In particular
\[
 \varphi(x)=\frac{\exp\{-\operatorname{arctanh}(x/e)^2/2\}}
                  {\sqrt{2\pi}\,e(1-x^2/e^2)},\qquad |x|<e .
\]
For $u=\delta a$, only the side $s=\delta t$ can increase the
maximum over its value at $t_*$. Define
\[
 G_z(a)=\max_{0\le t\le h}
       \{at-t^2(P(Z^z_{t_*+\delta t})+t^2)\}.
\]
This is positive for $a>0$, and its maximizing times are at most
$\epsilon=a^{1/3}$. Hence
\begin{equation}\label{max397:slice}
 D_F(u)-\bar D_F(u)=
 \int_{\mathbb R^c}p_*(z)\E\int_{-ub-G_z(a)}^{-ub}
                    \varphi(x)F(X^{z,x}[u])\,dx\,dz .
\end{equation}
Near $x=0$ the first two derivatives of the path in $x$ are uniformly
bounded. The displacement in $u$ is deterministic and bounded.
Integration from $-ub$ to $e$ therefore gives a $C^2$ function
$\bar D_F$, since $x$ derivatives are needed only near the moving end.

\emph{Uniqueness of the maximizing time.}
First use the unconditioned $Z$. On a closed time interval strictly
on the candidate side of $t_*$ the maximum of
$a|s|-s^2(P(Z_t)+s^2)$ has no atom, also when conditioning at a
strictly earlier time. Indeed the endpoint values are nonconstant
polynomials of Gaussian vectors with densities. At the first interior
hit of a given level $y$, vanishing of $Z_t$ would require
$a|s|-s^4=y$. This gives only finitely many deterministic times,
at each of which $Z_t=0$ has probability zero. At any other hit,
the noise coefficient $-s^3\nabla P(Z_t)$ is nonzero. Immediately
after the hit, the local martingale has quadratic variation increasing
at a rate bounded above and below by positive constants, and the drift
is locally bounded. The Brownian time change of the martingale
therefore exceeds the drift bound arbitrarily soon. Indeed Brownian
motion from zero crosses every line of positive integer slope
immediately by reflection and absolute continuity under constant drift.
An interior first hit cannot be a maximum at level $y$.
For two separated intervals with rational endpoints, condition at the
end of the earlier one in the original time order. Given the past,
both the starting position and the earlier maximum are fixed. The
future increments are independent of that past, and the preceding
argument applies to every such position and level, since the gap gives
a positive Gaussian variance. Their maxima thus differ almost surely. Countability and $0<t\le\epsilon<h$ at a
maximizer give uniqueness, which transfers to almost every conditional
law at each fixed $a$. As in Theorem~\ref{max397:general},
$G_z'(a)$ is the maximizing time and lies in $[0,\epsilon]$.
The same convergence of maximizing times proves $C^1$ regularity
of \eqref{max397:slice} away from zero, and this bound gives continuity
of the derivative at zero.

\emph{Two rescalings.}
With $r=|z|$, there is one random variable $R\ge1$ having moments
of all orders such that for $|s|\le h$,
\[
 |Z^z_{t_*+s}-z-vs|\le R|s|^{5/4}+C r|s|^3 .
\]
Indeed the stochastic integral over an interval of length $l$ on
either side has variance $l^3/3$ per coordinate. The $L^p$ norm
of its maximum absolute increment for $|s|\le2^{-j}$ is at most
$C_p2^{-3j/2}$ by the martingale maximal inequality, reversing
the increments on the left. Multiply by $2^{5j/4}$ and sum.
The projection correction uses $1-C_{t_*+s}/C_{t_*}=O(|s|^3)$.

At a maximizing time $t$ one has
$t(P(Z^z_{t_*+\delta t})+t^2)\le a$. Since $P$ is positive definite,
the increment bound gives $t(r^2+t^2)\le C(1+R)^2a$ for small $a$.
In particular
\begin{equation}\label{max397:maj}
 G_z(a)+aG_z'(a)\le C(1+R)^2\min(\epsilon^4,a^2/r^2),
\end{equation}
with the first bound at $r=0$. For $z=\epsilon\xi$ put $t=\epsilon l$.
Uniform convergence of the rescaled objective on $0\le l\le1$ gives
$G_{\epsilon\xi}(a)/\epsilon^4\to H_\delta(\xi)$.
If $r/\epsilon\to\infty$ and $z/r\to\omega$, put $t=(a/r^2)l$.
The maximizing $l$ stays bounded pathwise, and on bounded $l$-intervals
$t/r\to0$ and $Z^z_{t_*+\delta t}/r\to\omega$ uniformly. Consequently
\[
 \frac{G_z(a)}{a^2/r^2}\longrightarrow
       \sup_{l\ge0}(l-P(\omega)l^2)=\frac1{4P(\omega)} .
\]

\emph{The correction and its derivative.}
Replace the integrand in \eqref{max397:slice} by
$Q_z=\varphi(0)F(X^{z,0}[0])$ and call the resulting integral
$R_F(a)=\int_{\mathbb R^c} p_*(z)\E[Q_zG_z(a)]\,dz$.
For $c=1$ use $z=\epsilon\xi$ and dominate by a constant times
$(1+R)^2\min(1,|\xi|^{-2})$ after normalization. For $c>2$ use
$p_*(z)(1+R)^2/|z|^2$. For $c=2$ the regions $r\le\epsilon$ and
$r\ge1$ each contribute $O(a^2)$ by \eqref{max397:maj}. In the
remaining annulus set $r=\epsilon^\theta$. Then
$|dr|/r=\log(1/a)\,d\theta/3$ and the second rescaling applies
for $0<\theta<1$. The pathwise continuity of $Q_z$ and dominated
convergence prove $R_F(a)/\Psi(a)\to C_\delta(F)$ in all cases.
Evenness of $P$ gives $H_-(\xi)=H_+(-\xi)$, and the integrals for
$F=1$ are strictly positive.

Integrating \eqref{max397:maj} against $p_*(z)\,dz$ and taking
expectations gives $O(\Psi(a))$. The error in the integrand replacement
is $O(a)$ throughout the short interval, so the integrated error is
$O(a\Psi(a))$. Its derivative is $O(\Psi(a))$ by differentiating the width
and the integrand after measuring distance from $-ub$.
For $F\ge0$, $R_F$ is convex. The secant argument in the proof of
Theorem~\ref{max397:general}, with $\Psi(ta)/\Psi(a)\to t^\alpha$
for fixed $t>0$, gives $a R_F'(a)/\Psi(a)\to\alpha C_\delta(F)$.
For signed $F$ subtract a constant from a nonnegative test. This
proves both asymptotics and the criterion for the survival probability.
\end{proof}
\begin{example}[A direction changing the order of the re-entry term]\label{max397:example}
Take $P(z)=|z|^2$ in Setting~\ref{max397:model}.
The displacement $uH(t)$, $H(t)=\chi(t)(b+t-t_*)$, also gives a
coefficient parameter. If $\mu(t,z,y),\sigma(t,z,y)$ are the drift
and diffusion row of the last coordinate at zero, use
\[
 \mu(t,z,y-uH(t))+uH'(t),\qquad \sigma(t,z,y-uH(t)).
\]
Subtracting $uH$ recovers the original equation. If $\chi$ starts
increasing after the support of $\psi$, the diffusion row is unchanged.
Indeed the noise from $B$ has then ceased, and the remaining noise
coefficient depends only on $t,z$.

For $c=1,2,3$ the respective orders of $D_1(u)-\bar D_1(u)$ in
Theorem~\ref{max397:peak} are
\[
 |u|^{5/3},\qquad u^2\log(1/|u|),\qquad u^2 .
\]
For $c=1$ the coefficient uses the integral of
$\sup_{l\ge0}\{l-l^2((\xi+\delta vl)^2+l^2)\}$ over $\xi$,
retaining the velocity $v$. For $c=2,3$ the coefficients are
$\pi p_*(0)\varphi(0)/6$ and
$\varphi(0)\E[|Z_{t_*}|^{-2}]/4$, respectively.
Since $\bar D_1(u)=\int_{-ub}^e\varphi(x)\,dx$, when $b=0$ these
orders describe $D_1(u)-D_1(0)$ itself. When $b\ne0$ the leading
term is $b\varphi(0)u$.
\end{example}

\end{document}